\documentclass[11pt,letterpaper]{article}
\usepackage[margin=1in]{geometry}
\usepackage[T1]{fontenc}
\usepackage{amsmath,amsthm,amssymb}
\usepackage{lmodern}
\usepackage{mathtools,microtype,bm,mathrsfs}
\usepackage{booktabs,longtable,array,enumitem}
\usepackage{tikz}
\usepackage[authoryear,round]{natbib}
\usepackage{xcolor}
\usepackage{hyperref}
\hypersetup{colorlinks=true,allcolors=blue}
\usepackage{aliascnt}
\usepackage[nameinlink,noabbrev]{cleveref}
\numberwithin{equation}{section}
\newtheorem{theorem}{Theorem}[section]
\newaliascnt{lemma}{theorem}
\newtheorem{lemma}[lemma]{Lemma}
\aliascntresetthe{lemma}
\newaliascnt{proposition}{theorem}
\newtheorem{proposition}[proposition]{Proposition}
\aliascntresetthe{proposition}
\newaliascnt{corollary}{theorem}
\newtheorem{corollary}[corollary]{Corollary}
\aliascntresetthe{corollary}
\theoremstyle{definition}
\newaliascnt{definition}{theorem}

\aliascntresetthe{definition}
\theoremstyle{definition}
\newtheorem{remark}{Remark}[section]
\crefname{remark}{Remark}{Remarks}
\crefname{definition}{Definition}{Definitions}
\crefname{corollary}{Corollary}{Corollaries}
\crefname{proposition}{Proposition}{Propositions}
\crefname{lemma}{Lemma}{Lemmas}
\crefname{theorem}{Theorem}{Theorems}
\newcommand{\R}{\mathbb R}
\newcommand{\C}{\mathbb C}
\newcommand{\Z}{\mathbb Z}
\newcommand{\N}{\mathbb N}
\newcommand{\E}{\mathbb E}
\newcommand{\PP}{\mathbb P}
\newcommand{\1}{\mathbf1}
\newcommand{\Var}{\operatorname{Var}}
\newcommand{\Cov}{\operatorname{Cov}}
\newcommand{\He}{\operatorname{He}}
\newcommand{\Per}{\operatorname{Per}}
\newcommand{\pv}{\operatorname{pv}}
\newcommand{\Ree}{\operatorname{Re}}
\newcommand{\Imm}{\operatorname{Im}}
\newcommand{\dd}{\,\mathrm d}
\newcommand{\Dcal}{\mathcal D}
\newcommand{\Lcal}{\mathcal L}
\newcommand{\Tcal}{\mathcal T}
\newcommand{\Fcal}{\mathcal F}
\DeclareMathOperator{\crad}{crad}
\DeclareMathOperator{\Tr}{Tr}

\allowdisplaybreaks[1]
{\hypersetup{pdftitle={Exact asymptotic density of the magnetization in the two-dimensional critical Ising model}}}
\hypersetup{pdfauthor={Song-Hao Liu, Qi-Man Shao, Hao Shi, Jing-Yu Xu, Zhuo-Song Zhang},pdfsubject={Geometric free energy, corner and curvature terms, and exact density representations}}
\title{Exact asymptotic density of the magnetization in
the two-dimensional critical Ising model}
\author{Song-Hao Liu$^{1}$ \and Qi-Man Shao$^{2}$ \and Hao Shi$^{3}$ \and Jing-Yu Xu$^{3}$ \and Zhuo-Song Zhang$^{3}$}
\date{}

\begin{document}
\maketitle
\vspace{-1.5em}
\begin{center}
\small
\begin{minipage}{0.98\textwidth}
\centering
$^{1}$School of Mathematical Sciences, Dalian University of Technology,\\
Dalian, Liaoning, China\\[0.4em]
$^{2}$Department of Statistics and Data Science,\\
Shenzhen International Center for Mathematics,\\
Southern University of Science and Technology,\\
Shenzhen, Guangdong, 518055, China\\[0.4em]
$^{3}$Department of Statistics and Data Science,\\
Southern University of Science and Technology,\\
Shenzhen, Guangdong, 518055, China%
{\\[0.7em]
\href{mailto:liusonghao@dlut.edu.cn}{\texttt{liusonghao@dlut.edu.cn}};\quad
\href{mailto:shaoqm@sustech.edu.cn}{\texttt{shaoqm@sustech.edu.cn}}}%
{\\
\href{mailto:Hao.Shi@link.cuhk.edu.hk}{\texttt{Hao.Shi@link.cuhk.edu.hk}};\quad
\href{mailto:12131253@mail.sustech.edu.cn}{\texttt{12131253@mail.sustech.edu.cn}};\quad
\href{mailto:zhangzs3@sustech.edu.cn}{\texttt{zhangzs3@sustech.edu.cn}}}
\end{minipage}
\end{center}

\begin{abstract}
We determine the limiting probability density of the magnetization observed in a unit
square $Q$ for the two-dimensional critical Ising model on $\Z^2$ at
zero external field. Normalized to have unit variance, the limiting density takes the form
\[
 p_Q(x)=q_Q|x|^{58/9}
 \exp\!\left(-c_{16,Q}x^{16}-c_{8,Q}x^8\right)R_Q(x),
 \qquad x\in\R,
\]
where the right-hand side at $x=0$ is defined by continuity, $q_Q,c_{16,Q},c_{8,Q}\in(0,\infty)$ and
\[
 R_Q(x)=1+O\!\left(|x|^{-1/2}(\log|x|)^{31/16}\right)
 \qquad \text{as } |x|\to\infty.
\]
We further establish analogous density representations when the magnetization
is observed in a bounded convex polygon or a bounded simply connected domain
$\Omega$ with $C^3$ Jordan boundary, where the power-law exponent and constants
depend on the geometry of $\Omega$.
Our approach applies a localized magnetic field inside $\Omega$, relates
the near-boundary magnetization drop to the geometry-dependent terms in
the free energy, and recovers the density via Fourier inversion.
\end{abstract}
\medskip

\section{Introduction}\label{main:introduction}

We consider the nearest-neighbor Ising model on $\Z^2$ at zero external
field. In a finite box $V\subset\Z^2$, the spins
$\sigma=(\sigma_i)_{i\in V}\in\{-1,1\}^V$ have the Gibbs law with free boundary conditions
\[
 \PP^{\mathrm{free}}_{V,\beta}(\sigma)
 =Z_{V,\beta}^{-1}e^{-\mathcal H_{V,\beta}(\sigma)},
\]
where the Hamiltonian is
\begin{equation}\label{main:ising-hamiltonian}
\mathcal H_{V,\beta}(\sigma)
 =-\beta\sum_{\substack{\{i,j\}\subset V\\ i\sim j}}
       \sigma_i\sigma_j,
\end{equation}
$i\sim j$ means that the Euclidean distance $|i-j|$ is one, $\beta\ge0$ is the inverse temperature, and $Z_{V,\beta}$ is the
partition function. The sum counts each nearest-neighbor edge in
$V$ once. The critical inverse temperature is
\[
 \beta_c=\frac12\log(1+\sqrt2),
\]
which was predicted by the duality of \citet{KW1941} and established
by the exact free energy of \citet{Onsager1944}.
We define the full-plane Ising measure at zero field by
\begin{equation}\label{intro:full_plane_measure}
 \PP_\beta=\lim_{V\uparrow\Z^2}\PP^{\mathrm{free}}_{V,\beta},
\end{equation}
where the limit is taken in the sense of finite-dimensional distributions.
We write $\E_\beta$ and $\Var_\beta$ for expectation and variance
under $\PP_\beta$.

Consider the spins on a unit square $Q=(-\tfrac12,\tfrac12)^2$. Set
\begin{equation}\label{intro:square_magnetization}
 S_{n,Q}=\sum_{i\in nQ\cap\Z^2}\sigma_i,\qquad
 B_{n,Q}=\sqrt{\Var_\beta(S_{n,Q})},\qquad n\ge1.
\end{equation}
Here \(Q\) is an observation window in the full-plane Ising model. The spins in \(nQ\cap\mathbb Z^2\) interact with those outside the window, in contrast to the Ising model on \(nQ\cap\mathbb Z^2\) with free boundary conditions.

For $0\le\beta<\beta_c$, the Gibbs state is unique and its spin
correlations are summable
\citep{ABF1987}, and the central limit theorem of \citet{Newman1980}
gives
\[
 B_{n,Q}\asymp n,\qquad
 \frac{S_{n,Q}}{B_{n,Q}}\Longrightarrow\mathcal N(0,1),
\]
where $\asymp$ means that $cn\le B_{n,Q}\le Cn$ for all
sufficiently large $n$, with constants $0<c\le C<\infty$ that may
depend on $\beta$. For the same square window and each fixed $0<\beta<\beta_c$,
\citet[Theorem~2.1 and Corollary~2.7]{GW2018} give
\[
 W_1\!\left(\operatorname{Law}(S_{n,Q}/B_{n,Q}),\mathcal N(0,1)\right)
 \le C_\beta n^{-1/3},
\]
where $W_1$ is the Wasserstein distance and
$\operatorname{Law}(Z)$ denotes the distribution of $Z$. For sufficiently small $\beta$, \citet[Proposition~49]{FMN2019}
give the Berry--Esseen bound
\[
 \sup_{x\in\R}\left|
 \PP_\beta(S_{n,Q}/B_{n,Q}\le x)
 -\frac1{\sqrt{2\pi}}\int_{-\infty}^x e^{-u^2/2}\dd u
 \right|\le C_\beta n^{-1}.
\]
For the Ising model $\PP^{\mathrm{free}}_{V_n,\beta}$ defined on finite square $V_n=nQ\cap\Z^2$ with free boundary conditions,
\citet[Corollary~1.2]{FXZ2026} show that, when $4\beta<1$, \[
 W_2\!\left(\operatorname{Law}(X_n),\mathcal N(0,\Var(X_n))\right)
 \longrightarrow 0 \qquad\text{as } n\to\infty,
\]
where $X_n=S_{n,Q}/\sqrt{|V_n|}$ and $W_2$ denotes the Wasserstein-$2$ distance.

For $\beta>\beta_c$, $\PP_\beta$ is the equal mixture of the limits
with all boundary spins fixed to $+1$ and $-1$, respectively
\citep{Aizenman1980}. Their mean spins are $\pm m(\beta)$, with
$m(\beta)=[1-\sinh^{-4}(2\beta)]^{1/8}$ \citep{Yang1952}.
The law of large numbers in each phase gives
\[
 B_{n,Q}\sim m(\beta)n^2,\qquad
 \frac{S_{n,Q}}{B_{n,Q}}\Longrightarrow\tfrac12\delta_{-1}+\tfrac12\delta_1,
\]
where $\sim$ means that
$B_{n,Q}/(m(\beta)n^2)\to1$ as $n\to\infty$, and $\delta_u$ is the unit point mass at $u$.

At $\beta=\beta_c$, the standard deviation $B_{n,Q}$ is of order
$n^{15/8}$, intermediate between the orders $n$ and $n^2$ in the two
regimes above. At this temperature, the basic fermionic observables
\citep{Smirnov2010,CS2012} and spin correlations
\citep{CHIspin} have conformally covariant scaling limits.
To describe the limiting distribution of \(S_{n,Q}/B_{n,Q}\), we use the critical magnetization field of the full-plane Ising model at zero field,
\[
\Phi=c_{\rm lat}^{-1}\Phi^\infty,
\qquad
c_{\rm lat}=2^{5/48}e^{\frac32\zeta'(-1)},
\]
where \(\Phi^\infty\) is the scaling limit constructed by \citet[Theorem~1.2]{CGN1} and \(\zeta\) denotes the Riemann zeta function.\ The value of \(c_{\rm lat}\) follows from
\citet[Eq.~(1.8)]{CHIprimary} after rescaling to unit lattice spacing.

The field $\Phi$ is a random distribution. For a smooth real-valued function $f$ with compact support in $\R^2$,
we write
\[
 \Phi(f)=\langle\Phi,f\rangle=\int_{\R^2}f(z)\sigma(z)\dd^2z,
\]
where $\sigma$ denotes the continuum spin field in the sense of
distributions and $\dd^2z$ denotes planar Lebesgue measure. For a bounded Borel set $D\subset\R^2$, the magnetization in $D$ is
given by
\[
 X_D=\Phi(\1_D)=\int_D\sigma(z)\dd^2z,
\]
where $\1_D$ is the indicator of $D$ and $\Phi(\1_D)$ is defined by
mean-square approximation as described in Section~\ref{main:proofs}.

For the unit square $Q$, the field convergence and moment bounds of
\citet[Theorem~1.2 and Proposition~3.5]{CGN1} give
\begin{equation}\label{intro:critical_limit}
 B_{n,Q}\asymp n^{15/8},\qquad
 \frac{S_{n,Q}}{B_{n,Q}}\Longrightarrow Y_Q,
\end{equation}
where $Y_Q=X_Q/v_Q$ and $v_Q=\sqrt{\Var(X_Q)}$.

\citet[Theorem~1.2]{CGN2} showed that the magnetizations in the unit
square with plus and minus boundary conditions have the same leading
logarithmic tail. By monotonicity in the boundary spins, the upper tail
of $X_Q$ lies between these two tails, i.e.
\begin{equation}\label{intro:critical_tail}
 -\log\PP(Y_Q>x)\sim c_{16,Q}x^{16},
 \qquad x\to\infty,\quad c_{16,Q}>0.
\end{equation}
The Fourier argument of \citet[Theorem~1.3 and Section~3]{CGN2}
applies to the full-plane magnetization in $Q$ and implies that the density $p_Q$ of $Y_Q$
extends to an entire function.
In addition, boundary effects on density corrections were also studied by \citet{CEDP}.

In this paper, we study the density \(p_Q\) of the magnetization \(Y_Q\) in the critical full-plane Ising model. We refine \eqref{intro:critical_tail}
by giving the following expression (see Theorem~\ref{main:square_density})
{\[
 p_Q(x)=q_Q|x|^{58/9}e^{-c_{16,Q}x^{16}-c_{8,Q}x^8}R_Q(x),
 \qquad x\ne0,
\]
where $q_Q,c_{16,Q},c_{8,Q}>0$ and
\[
 R_Q(x)\longrightarrow1 \qquad\text{as } |x|\to\infty.
\]
The product $|x|^{58/9}R_Q(x)$ can be extended continuously to $x=0$ and }
the power $58/9$ reflects the geometry of $Q$.

In addition to the square case, we also consider the more general domains.
Let $\Omega$ be a
 bounded
nondegenerate convex polygon or a bounded simply connected domain with
$C^3$ Jordan boundary. We call such observation windows admissible and use
translation invariance to place the origin in their interior.
For each admissible window $\Omega$, let
\[
 Y_\Omega=\frac{X_\Omega}{\sqrt{\Var(X_\Omega)}}.
\] Theorem~\ref{main:B} gives\ the following representation for the density
$p_\Omega$ of $Y_\Omega$,
\[
 p_\Omega(x)=q_\Omega|x|^{\gamma_\Omega}
      e^{-c_{16,\Omega}x^{16}-c_{8,\Omega}x^8}R_\Omega(x),
 \qquad x\ne0,
\]
where $q_\Omega,c_{16,\Omega}$ and $c_{8,\Omega}$ are positive constants,
and $R_\Omega$ is a positive even correction factor satisfying
\[
 R_\Omega(x)\longrightarrow1 \qquad\text{as } |x|\to\infty.
\]
The exponent $\gamma_\Omega$ depends on the geometry of the observation window.
For a polygon let $N$ be the number of vertices and
$\theta_1,\ldots,\theta_N$ the interior angles. Then
\[
 \gamma_\Omega=
 \begin{cases}
  \displaystyle\frac{19}{3}+\frac16\sum_{j=1}^N
    \frac{(\pi-\theta_j)^2}{\pi(2\pi-\theta_j)},
          &\Omega\text{ polygonal},\\[6pt]
  \displaystyle\frac{19}{3},&\Omega\text{ smooth}.
 \end{cases}
\]
Equation~\eqref{main:R_infinity} gives the convergence rate for $R_\Omega$ in each case.

In fact, how the density depends on the shape of the observation window can be traced to the free energy.
In Theorem~\ref{main:A}, we derive its geometric expansion.
Using this expansion and Fourier inversion, we obtain an exact formula for the
limiting magnetization density in Theorem~\ref{main:B}.
As a consequence, we show in Corollary~\ref{main:hermite_corollary} that this density
admits an absolutely and uniformly convergent Hermite expansion.

\noindent\textbf{Notation.}
We identify $\C$ with $\R^2$ and write $\dd^2z$ for planar Lebesgue
measure. Write $B_T(a)=\{z\in \mathbb{C}:|z-a|<T\}$ and $B_T=B_T(0)$. For a domain $D$, we denote by $|D|$, $\Per(D)$, and $\1_D$ its area,
perimeter, and indicator. For a finite set \(V\), we write \(|V|\) for its cardinality. The symbol $\Longrightarrow$ denotes
convergence in distribution. For the window $\Omega$, we use \(X_\Omega,Y_\Omega\) and \(p_\Omega\) to denote the
window-dependent quantities. When the observation window \(\Omega\) is fixed, we sometimes omit the subscript \(\Omega\) and write, for example, \(X,Y\) and \(p\) for \(X_\Omega,Y_\Omega\) and \(p_\Omega\), respectively.
For a random variable $Z$, write $\|Z\|_r=(\E|Z|^r)^{1/r}$;
For a measurable function \(g\) on a domain \(D\subset\mathbb R^d\), we write \(\|g\|_r\) for its \(L^r(D)\) norm with respect to Lebesgue measure. For a bounded function \(g\) on a set \(A\), we write
\(
\|g\|_\infty=\sup_{z\in A}|g(z)|.
\)
For positive functions \(f\) and \(g\), we write \(f\asymp g\) if
\(
cg\le f\le Cg
\)
for some constants \(0<c\le C<\infty\), and \(f\sim g\) if \(f/g\to1\) in the limit under consideration. Throughout the paper, \(c\) and \(C\) denote positive constants that may take different values at different occurrences. Unless otherwise stated, all asymptotic estimates are for a fixed observation window \(\Omega\), and the implicit constants in \(O(\cdot)\) may depend on \(\Omega\). Any additional uniformity is stated explicitly.

\noindent\textbf{Organization.}
Section~\ref{main:results} gives the limiting density first for the square and then for general windows,
the geometric free-energy expansion, and the Hermite series.
Section~\ref{main:proofs} proves the free-energy expansion first and then derives the density and the Hermite series.
Sections~\ref{technical:section}--\ref{proof:hermite_estimates} {establish
the results used in Sections~\ref{main:proof_free_energy}--\ref{main:proof_hermite},
respectively}.
Appendix~\ref{app:auxiliary} contains the auxiliary proofs.

\section{Main results}\label{main:results}
Fix an admissible window $\Omega$ and work under $\PP_{\beta_c}$\ as defined in~\eqref{intro:full_plane_measure}, where admissible means $\Omega$ is a
 bounded
nondegenerate convex polygon or a bounded simply connected domain with
$C^3$ Jordan boundary.
As in \eqref{intro:square_magnetization}, define
\begin{equation}\label{main:lattice_magnetization}
 S_n=\sum_{i\in n\Omega\cap\Z^2}\sigma_i,\qquad
 B_n=\sqrt{\Var_{\beta_c}(S_n)}
\end{equation}
and
\begin{equation}
\label{eq:2001}
       v_\Omega^2=\Var(X_\Omega)
 =\int_{\Omega^2}|z-w|^{-1/4}\dd^2z\dd^2w.
\end{equation}
The field convergence and moment bounds in \citet{CGN1,CGN2} give
\begin{equation}\label{main:lattice_limit}
 c_{\rm lat}^{-1}n^{-15/8}S_n\Longrightarrow X_\Omega=\Phi(\1_\Omega)=
 \int_\Omega\sigma(z)\dd^2z,\qquad
 B_n\sim c_{\rm lat}v_\Omega n^{15/8},
\end{equation}
where $c_{\rm lat}$ is the lattice spin normalization constant introduced in Section~\ref{main:introduction}. In fact, by \citet{CIM2023}, $c_{\rm lat}$ relate to the critical two-point function
\[
 \E_{\beta_c}[\sigma_0\sigma_i]\sim c_{\rm lat}^2|i|^{-1/4},
 \qquad |i|\to\infty.
\]
It follows from \eqref{main:lattice_limit} that
\begin{equation}\label{main:random_variables}
\frac{S_n}{B_n}\Longrightarrow Y_\Omega,\qquad
 Y_\Omega=\frac{X_\Omega}{v_\Omega}.
\end{equation}
 For $\Omega=Q$, this
agrees with \eqref{intro:critical_limit}. Write
\begin{equation}\label{main:transforms}
 M_\Omega(z)=\E e^{zY_\Omega},\qquad
 K_\Omega(t)=\log M_\Omega(t),\qquad z\in\C,\quad t\ge0.
\end{equation}
Here $\E$ denotes expectation in the critical zero-field scaling limit.

\subsection{The limiting magnetization density}
For a bounded Borel set $D$, weighting the full-plane zero-field law by
$e^{X_D}/\E e^{X_D}$ gives the law with magnetic field $\1_D$.
The mean magnetization density $\mu_D$ is the continuous function satisfying
\begin{equation}\label{main:region_source_mean}
 \int_A\mu_D(z)\dd^2z
 =\frac{\E[X_Ae^{X_D}]}{\E e^{X_D}}
 \qquad\text{for every bounded Borel set }A.
\end{equation}
For unbounded Borel $D$, define
$\mu_D(z)=\lim_{R\to\infty}\mu_{D\cap B_R(0)}(z)$.

For the unit field $\1_{\R^2}$ on the whole plane, let
\begin{equation}
\label{eq:2002}
      B=\mu_{\R^2}(0),\qquad
\end{equation}
be the mean
magnetization density at the origin. Let $H=\{z\in \mathbb{C}:\Imm z>0\}$ denote the upper half-plane.
When the field is $\1_H$, $\mu_H(ir)$ is the mean magnetization density at the point $ir$.
Set
\begin{equation}\label{main:flat_profile}
 r_0=\int_0^\infty[B-\mu_H(ir)]\dd r.
\end{equation}
Both $B$ and $r_0$ are finite, positive and independent of $\Omega$.
The amplitude $B$ has an explicit formula in integrable field theory
(Remark~\ref{rem:explicit_formula}).

We first state the density result for the square window $Q$.
With $v_Q$ given by \eqref{eq:2001} for $\Omega=Q$, define
\[
 c_{16,Q}=\frac{v_Q^{16}}{16B^{15}},\qquad
 c_{8,Q}=\frac{15r_0v_Q^8}{2B^8}.
\]

\begin{theorem}\label{main:square_density}
The law of $Y_Q$ has a strictly positive even density $p_Q$ that extends
to an entire function. There is a unique $q_Q>0$ for which a positive even
function $R_Q$ on $\R\setminus\{0\}$ satisfies
\begin{align}
 p_Q(x)&=q_Q|x|^{58/9}
  e^{-c_{16,Q}x^{16}-c_{8,Q}x^8}R_Q(x),
       &&x\ne0,\label{main:square_density_formula}\\
 R_Q(x)&=1+O\!\left(|x|^{-1/2}(\log|x|)^{31/16}\right),
       &&|x|\to\infty.\label{main:square_density_error}
\end{align}
\end{theorem}
In fact, the density for the square window is a special case of the general admissible window $\Omega$.
Set
\begin{equation}\label{main:density_constants}
 c_{16,\Omega}=\frac{v_\Omega^{16}}{16(B|\Omega|)^{15}},
 \qquad c_{8,\Omega}=
 \frac{15r_0\Per(\Omega)v_\Omega^8}{8(B|\Omega|)^8},
\end{equation}where \(|\Omega|\) and \(\operatorname{Per}(\Omega)\) denote the area and perimeter of \(\Omega\), respectively.
The density exponent is
\begin{equation}\label{main:turning}
 \gamma_\Omega=\begin{cases}
 \displaystyle\frac{19}{3}+\frac16\sum_{j=1}^N
 \frac{(\pi-\theta_j)^2}{\pi(2\pi-\theta_j)},
       &\vcenter{\hbox{\strut$\Omega$ is a polygon}
        \hbox{\strut with $N$ interior angles $\theta_1,\ldots,\theta_N$,}}\\[5pt]
 \displaystyle\frac{19}{3},&\Omega\text{ has a $C^3$ Jordan boundary}.
 \end{cases}
\end{equation}
{Recall $M_\Omega$ and $K_\Omega$ from \eqref{main:transforms}.}
{
For $x\ne0$, let $t_x>0$ be
the unique solution to the equation $K_\Omega'(t_x)=|x|$, and set
\begin{equation}\label{main:saddle}
 a_\Omega=(16c_{16,\Omega})^{-1/15}.
\end{equation}
For $t\ge0$, define
\begin{equation}\label{main:tilted_fourier}
 \Lcal_\Omega(t)=\frac1{\sqrt{2\pi}}\int_\R
 e^{-iuK_\Omega'(t)/\sqrt{K_\Omega''(t)}}
 \frac{M_\Omega\!\left(t+iu/\sqrt{K_\Omega''(t)}\right)}
      {M_\Omega(t)}\dd u.
\end{equation}
}

We are now ready to give the density result for general admissible windows.
\begin{theorem}\label{main:B}
The law of $Y_\Omega$ has an even density $p_\Omega:\R\to(0,\infty)$,
which extends to an entire function with all derivatives bounded on $\R$.
There is a constant $q_\Omega>0$ such that, for every $x\in\R$,
\begin{equation}\label{main:exact_density}
 p_\Omega(x)=
 \begin{cases}
 q_\Omega|x|^{\gamma_\Omega}
 e^{-c_{16,\Omega}x^{16}-c_{8,\Omega}x^8}R_\Omega(x),&x\ne0,\\[5pt]
 \displaystyle\frac1\pi\int_0^\infty M_\Omega(iu)\dd u,&x=0.
 \end{cases}
\end{equation}
The integral at zero converges absolutely, and $p_\Omega(0)>0$.
For $x\ne0$, the positive even correction factor is given by
\begin{equation}\label{main:R_saddle}
 \begin{aligned}
 R_\Omega(x)
 ={}&\sqrt{\frac{a_\Omega}
 {15(|x|/a_\Omega)^{14}K_\Omega''(t_x)}}\,\Lcal_\Omega(t_x)\\
 &\times\exp\!\left\{
 c_{16,\Omega}x^{16}+c_{8,\Omega}x^8
 +(7-\gamma_\Omega)\log(|x|/a_\Omega)\right.\\
 &\hspace{20mm}\left.
 +\log\frac{\sqrt{15/(2\pi a_\Omega)}}{q_\Omega a_\Omega^{\gamma_\Omega}}
 +K_\Omega(t_x)-|x|t_x\right\}
 \end{aligned}
\end{equation}
and under $|x|\to\infty$,
\begin{equation}\label{main:R_infinity}
 R_\Omega(x)-1=
 \begin{cases}
 O\!\left(|x|^{-1/2}(\log|x|)^{31/16}\right),
       &\Omega\text{ polygonal},\\
 O\!\left(|x|^{-8/3}(\log|x|)^m\right),
       &\Omega\text{ smooth},
 \end{cases}
\end{equation}
with some finite $m=m_\Omega\ge0$ for each smooth window.

\medskip
As $x\to0$,
\begin{align}
 p_\Omega(x)&=p_\Omega(0)+\frac12p_\Omega''(0)x^2+O(x^4),
       \label{main:p_origin}\\
 R_\Omega(x)&=\frac{|x|^{-\gamma_\Omega}}{q_\Omega}
 \left[p_\Omega(0)+\frac12p_\Omega''(0)x^2+O(x^4)\right].
       \label{main:R_origin}
\end{align}
Thus $R_\Omega(x)\to+\infty$ as $x\to0$.
The product $|x|^{\gamma_\Omega}R_\Omega(x)$ extends to an even entire function
with value $p_\Omega(0)/q_\Omega$ at zero.
\end{theorem}

{
\noindent\begin{minipage}{\linewidth}
The following table lists \(\gamma_\Omega\) for several common windows.
\begin{center}
\renewcommand{\arraystretch}{1.6}
\begin{tabular}{@{}lc@{}}
\toprule
Window & $\gamma_\Omega$\\
\midrule
Equilateral triangle & $\dfrac{97}{15}$\\[4pt]
Rectangle & $\dfrac{58}{9}$\\[4pt]
Regular hexagon & $\dfrac{77}{12}$\\[4pt]
Equiangular convex $N$-gon ($N\ge3$) & $\dfrac{19}{3}+\dfrac2{3(N+2)}$\\[4pt]
Smooth window & $\dfrac{19}{3}$\\
\bottomrule
\end{tabular}
\end{center}
\end{minipage}
}

\begin{remark}
With $c_{16,\Omega}$, $c_{8,\Omega}$ and $\gamma_\Omega$ fixed as above,
the normalization $R_\Omega(x)\to1$ as $|x|\to\infty$ uniquely determines
$q_\Omega$, including $q_Q$ for the unit square. Formula~\eqref{main:q}
expresses $q_\Omega$ in terms of the constant term $\widetilde C_\Omega$
in the free-energy expansion of Theorem~\ref{main:A}.
\end{remark}

\begin{remark}[Explicit value of $B$]\label{rem:explicit_formula}
In a uniform field of strength $h>0$, the mean magnetization density is
$Bh^{1/15}$. Using the same spin normalization,
\citet[Eqs.~(5), (8) and~(13)]{Delfino1998}%
\footnote{See \citet{Delfino2001} for the erratum to \citet{Delfino1998}.} obtains from integrable field theory
\[
\begin{aligned}
 B
 &=\frac{32\sin^2(\pi/5)\Gamma(1/5)^2}
 {15\bigl[\sin(2\pi/3)+\sin(2\pi/5)+\sin(\pi/15)\bigr]
       \Gamma(2/3)^2\Gamma(8/15)^2}\\
 &\quad\times
 \left[\frac{4\pi^2\Gamma(3/4)\Gamma(13/16)^2}
 {\Gamma(1/4)\Gamma(3/16)^2}\right]^{8/15}
 \approx 1.27758227605119.
\end{aligned}
\]
\end{remark}

\subsection{The geometric free-energy expansion}
The proof of the critical density follows from an explicit free energy expansion which is of independent interest. For \(L>0\), let
\[
L\Omega=\{Lz:z\in\Omega\}.
\]
We define the free energy of the unit magnetic field supported on \(L\Omega\) by
\begin{equation}\label{main:physical_free_energy}
 \Fcal_\Omega(L)=\log\E e^{X_{L\Omega}},\qquad L>0.
\end{equation}
Define
\begin{equation}\label{main:geometric_coefficient}
 b_\Omega=
 \begin{cases}
 \displaystyle\frac1{48}\sum_{j=1}^N
 \left(\frac{2\pi-\theta_j}{\pi}
       -\frac{\pi}{2\pi-\theta_j}\right),
       &\vcenter{{\hbox{\strut$\Omega$ is a polygon}
        \hbox{\strut with $N$ interior angles $\theta_1,\ldots,\theta_N$,}}}\\[5pt]
 \displaystyle\frac1{12},&\Omega\text{ is smooth}.
 \end{cases}
\end{equation}

\begin{theorem}\label{main:A}
The constants $B$ and $r_0$ are finite and positive.
For every admissible $\Omega$, there is a finite constant
$\widetilde C_\Omega$ such that
\begin{align}
 \Fcal_\Omega(L)
 ={}&\frac{15B}{16}|\Omega|L^2
 -\frac{15r_0}{8}\Per(\Omega)L
 -b_\Omega\log L+\widetilde C_\Omega\nonumber\\
 &+\begin{cases}
 O\!\left(L^{-1/16}(\log L)^{31/16}\right),
       &\Omega\text{ polygonal},\\
 O\!\left(L^{-1/3}(\log L)^m\right),
       &\Omega\text{ smooth},
 \end{cases}
 \qquad L\to\infty,\label{main:free_energy_expansion}
\end{align}
where $m\ge0$ is finite and may depend on the smooth window.
\end{theorem}

Scale covariance gives $K_\Omega(t)=\Fcal_\Omega((t/v_\Omega)^{8/15})$ for $t>0$. The area and perimeter terms in Theorem~\ref{main:A} determine
the coefficients of $x^{16}$ and $x^8$. Its logarithmic term determines
the power $\gamma_\Omega$.
The formula for $q_\Omega$ also involves the constant term $\widetilde C_\Omega$. In the notation of Theorem~\ref{main:B}, the two identities are
\begin{align}
 \gamma_\Omega&=7-8b_\Omega,\label{main:power_log}\\
 q_\Omega&=\sqrt{\frac{15}{2\pi}}\,
 (16c_{16,\Omega})^{(2\gamma_\Omega+1)/30}v_\Omega^{8b_\Omega/15}
 \exp\!\left(\widetilde C_\Omega
       -\frac{2c_{8,\Omega}^2}{15c_{16,\Omega}}\right).
 \label{main:q}
\end{align}

For a convex polygon, the turning angles satisfy
$\sum_{j=1}^N(\pi-\theta_j)=2\pi$. Using this identity in
\eqref{main:geometric_coefficient} and substituting into
$\gamma_\Omega=7-8b_\Omega$ from \eqref{main:power_log} gives \eqref{main:turning}.

\subsection{Hermite expansion}\label{main:hermite}
Define the Gaussian density $\varphi$ and the Hermite polynomials $\He_n$ by
\begin{equation}\label{he:generating}
 \varphi(x)=\frac{e^{-x^2/2}}{\sqrt{2\pi}},\qquad
 e^{tx-t^2/2}=\sum_{n=0}^\infty\He_n(x)\frac{t^n}{n!}.
\end{equation}

\begin{corollary}\label{main:hermite_corollary}
The density in Theorem~\ref{main:B} has the expansion
\begin{equation}\label{he:series}
 p_\Omega(x)=\sum_{m=0}^\infty
       \frac{\E\He_{2m}(Y_\Omega)}{(2m)!}\,\varphi(x)\He_{2m}(x),\qquad x\in\R,
\end{equation}
with coefficients
\begin{equation}\label{he:coefficients}
 \frac{\E\He_{2m}(Y_\Omega)}{(2m)!}
 =\sum_{j=0}^m
 \frac{(-1)^j\E Y_\Omega^{2m-2j}}{2^jj!(2m-2j)!},\qquad m\ge0.
\end{equation}
The series \eqref{he:series} converges absolutely and uniformly on $\R$.
\end{corollary}

\begin{remark}
Since $Y_\Omega=X_\Omega/v_\Omega$, the full-plane spin correlation formula
\eqref{model:correlation} and the moment identity \eqref{model:correlation_integrals}
give, for $k\ge1$,
\[
 \E Y_\Omega^{2k}
 =\frac{1}{v_\Omega^{2k}}\int_{\Omega^{2k}}
 \left[
  2^{-k}\!
  \sum_{\substack{\varepsilon\in\{-1,1\}^{2k}\\
                  \varepsilon_1+\cdots+\varepsilon_{2k}=0}}
  \prod_{1\le i<j\le 2k}|z_i-z_j|^{\varepsilon_i\varepsilon_j/2}
 \right]^{1/2}\prod_{\ell=1}^{2k}\dd^2z_\ell .
\]
The zeroth moment is one, and all odd moments vanish by spin-flip symmetry.
Since $\E Y_\Omega^2=1$, the coefficient of $\He_2$ vanishes.
The coefficient of $\He_4$ is $(\E Y_\Omega^4-3)/24$.
\end{remark}

\section{Proofs of the main results}\label{main:proofs}

We start with the free-energy expansion.
Fourier inversion then gives the density, and its tail and derivative
bounds give the Hermite expansion.

The free-energy proof compares mean magnetization densities under different
fields. We first extend \eqref{main:region_source_mean} from the indicator
$\1_D$ to a bounded, compactly supported field.

Recall that $\Phi=c_{\rm lat}^{-1}\Phi^\infty$, where $\Phi^\infty$ is the
full-plane critical magnetization field at zero external field constructed by
\citet[Theorem~1.2]{CGN1}. For a bounded, compactly supported real
Borel function $f$, write $\Phi(f)=\langle\Phi,f\rangle$.%
\footnote{For each smooth test
$u\in C_c^\infty(\C)$, the field convergence of \citet[Theorem~1.2]{CGN1} gives
$\langle\Phi^a,u\rangle\Rightarrow\langle\Phi^\infty,u\rangle$ as $a\downarrow0$.
Here we extend the limiting pairing to bounded, compactly supported Borel $f$. Mollify $f$
to obtain smooth $f_\varepsilon$ with $\|f_\varepsilon-f\|_1\to0$. The
approximations are uniformly bounded and have a common compact support for
$0<\varepsilon\le1$, so the two-point kernel gives
$\E|\Phi(f_\varepsilon)-\Phi(f_\delta)|^2\le C_f\|f_\varepsilon-f_\delta\|_1$.
Their mean-square limit defines $\Phi(f)$ independently of the mollifier.
With cell averages of $f$ on the lattice, the uniform lattice
two-point bound gives convergence in law to the same $\Phi(f)$.
For a bounded smooth domain $D$, \citet[Theorem~1.2]{CGN2} use the pairing
$\langle\Phi^\infty,\1_D\rangle$ for the limiting magnetization in $D$.}
In particular, $\Phi(\1_D)=X_D$ for bounded Borel $D$
\citep[see][Eq.~(3.6)]{CGN1}.
For a general $f$, weight the full-plane zero-field law by $e^{\Phi(f)}/\E e^{\Phi(f)}$.
For the corresponding change of measure in a bounded domain
with prescribed boundary conditions and a constant positive field, see
\citet[proof of Proposition~1.5]{CGN2}.
For $\E[|\mathcal O|e^{\Phi(f)}]<\infty$ and bounded Borel $A$, the
expectation under this field and its continuous mean magnetization density
$\mu_f$ satisfy
\begin{equation}\label{proof:general_source_mean}
 \langle\mathcal O\rangle_f
   =\frac{\E[\mathcal O e^{\Phi(f)}]}{\E e^{\Phi(f)}}, \qquad
 \int_A\mu_f(z)\dd^2z=\langle X_A\rangle_f .
\end{equation}
For $f=\1_D$ this gives $\mu_{\1_D}=\mu_D$. To compare two nonnegative
fields, we use the following continuum GKS inequalities.

\begin{lemma}
\label{proof:continuum_gks}
Let $f\ge0$ be a bounded, compactly supported Borel function. For nonnegative, bounded,
compactly supported Borel functions $u_1,\ldots,u_m,v_1,\ldots,v_n$, put
$U=\prod_{i=1}^m\Phi(u_i)$ and $V=\prod_{j=1}^n\Phi(v_j)$. Then
\[
 \langle U\rangle_f\ge0,\qquad
 \langle UV\rangle_f-\langle U\rangle_f\langle V\rangle_f\ge0.
\]
In particular, if $f,g$ are bounded and compactly supported and
$0\le f\le g$ almost everywhere, then
\[
 0\le\mu_f(z)\le\mu_g(z)\qquad (z\in\C).
\]
\end{lemma}
The proof is given in Appendix~\ref{app:field_sources}.

For a nonnegative Borel field $f$ of unbounded support or amplitude, set
\begin{equation}\label{proof:field_truncation}
 f_R=(f\wedge R)\1_{B_R(0)},\qquad
 \mu_f(z)=\lim_{R\to\infty}\mu_{f_R}(z).
\end{equation}
For $R\le R'$ we have $f_R\le f_{R'}$, so Lemma~\ref{proof:continuum_gks}
gives $\mu_{f_R}(z)\uparrow\mu_f(z)\in[0,\infty]$.
For $f=\1_D$ and $R\ge1$, the truncation is $\1_{D\cap B_R(0)}$,
as in Section~\ref{main:results}.

\subsection{Proof of Theorem~\ref{main:A}}\label{main:proof_free_energy}
Fix an admissible window $\Omega$. We prove the free-energy expansion
by estimating the magnetization lost near the boundary and then
integrating an exact identity for $\Fcal_\Omega'$.
The half-plane profile gives the perimeter contribution, and corners
or curvature give the next term in the deficit.
Taking $D=L\Omega$ in \eqref{main:region_source_mean} gives
\begin{equation}\label{model:mean_density}
 \int_A\mu_{L\Omega}(z)\dd^2z
 =\frac{\E[X_Ae^{X_{L\Omega}}]}{\E e^{X_{L\Omega}}}.
\end{equation}
Both expectations on the right are under the critical zero-field law.

To differentiate $\Fcal_\Omega$ with respect to $L$, we use critical
scaling. Under a dilation by $L$, each spin in a critical correlation
contributes a factor $L^{-1/8}$ \citep{CHIspin}.
Integration over a planar window contributes $L^2$, giving the
exponent $2-1/8=15/8$. The scaling law for the limiting field
\citep{CGN1} therefore gives, for $L>0$,
\begin{equation}\label{model:scaling}
 X_{L\Omega}\overset d=L^{15/8}X_\Omega,
 \qquad
 \Fcal_\Omega(L)=\log\E e^{L^{15/8}X_\Omega}.
\end{equation}
Finite exponential moments justify differentiating \eqref{model:scaling}.
Then taking $A=L\Omega$ in \eqref{model:mean_density} gives
\begin{align}
 L\Fcal_\Omega'(L)
 &=\frac{15}{8}
 \frac{\E[L^{15/8}X_\Omega e^{L^{15/8}X_\Omega}]}
      {\E e^{L^{15/8}X_\Omega}}\nonumber\\
 &=\frac{15}{8}
 \frac{\E[X_{L\Omega}e^{X_{L\Omega}}]}
      {\E e^{X_{L\Omega}}}
 =\frac{15}{8}\int_{L\Omega}\mu_{L\Omega}(z)\dd^2z.
 \label{model:free_energy_mean}
\end{align}

\noindent\textbf{The perimeter term.}
Use $H,B,r_0$ from \eqref{main:flat_profile}, and write
\begin{equation}\label{main:flat_deficit_profile}
 \rho(r)=B-\mu_H(ir),\qquad r\ge0.
\end{equation}
Here $r$ is the inward distance from $\partial H$.The following proposition establishes finiteness and strict positivity of the integrated deficit $r_0$.

\begin{proposition}\label{main:flat_positive}
The bulk mean, the contact value on the straight boundary, and the
integrated half-plane deficit satisfy
\[
 0<B<\infty,\qquad \mu_H(0)=15B/16,\qquad 0<r_0<\infty.
\]
\end{proposition}

By translation invariance along $\partial H$, this integral is the
magnetization lost per unit length of a straight interface. We now
compare it with the total loss in $L\Omega$.
Apply Lemma~\ref{proof:continuum_gks} to $\1_{L\Omega}$ and the unit
field on a disk containing $L\Omega$, then let the disk increase to $\R^2$.
By \eqref{proof:field_truncation} and translation invariance of the full-plane
mean, we obtain
\begin{equation}\label{model:mean_density_bound}
 0\le\1_{L\Omega}\le\1_{\R^2}
 \quad\Longrightarrow\quad
 0\le\mu_{L\Omega}(z)\le\mu_{\R^2}(z)=B
 \quad\text{for almost every }z.
\end{equation}
For a finite square, \citet[Eqs.~(3.13)--(3.17)]{CEDP} compare the mean
magnetization under a boundary condition with the bulk mean.
Here the field is supported on $L\Omega$ in the full plane, and its
total magnetization deficit is
\begin{equation}\label{model:deficit}
 \begin{aligned}
 \Dcal_\Omega(L)
 &=\int_{L\Omega}[B-\mu_{L\Omega}(z)]\dd^2z\\
 &=B|\Omega|L^2-\int_{L\Omega}\mu_{L\Omega}(z)\dd^2z\ge0.
 \end{aligned}
\end{equation}
Combining \eqref{model:free_energy_mean} with \eqref{model:deficit} gives
\begin{equation}\label{model:physical_meanidentity}
 \frac{8L}{15}\Fcal_\Omega'(L)
 =B|\Omega|L^2-\Dcal_\Omega(L).
\end{equation}

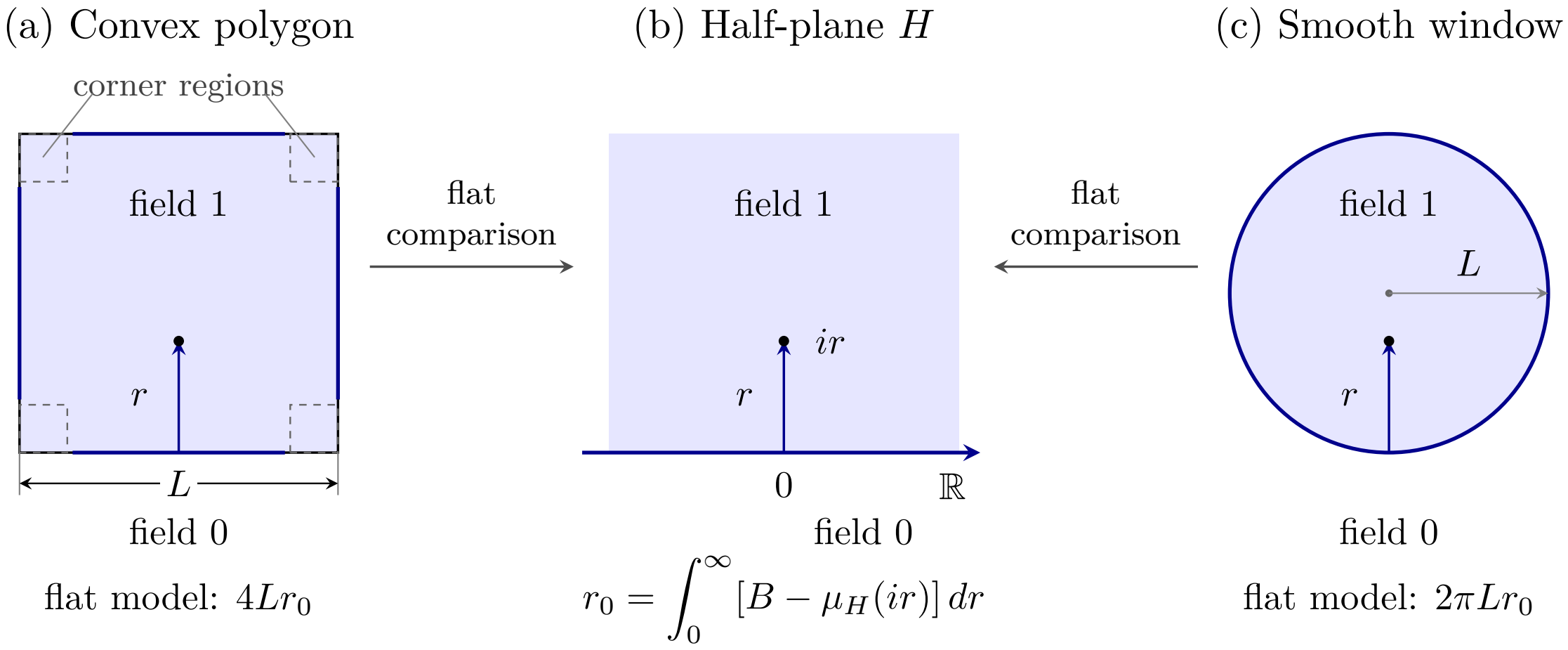
\begin{figure}[htbp]
 \centering
 {%
\begin{tikzpicture}[
  x=1cm,y=1cm,
  font=\small,
  >=stealth,
  field/.style={fill=blue!10,draw=none},
  flat/.style={draw=blue!55!black,line width=1pt},
  normal/.style={->,draw=blue!55!black,line width=.65pt},
  corner/.style={draw=black!60,line width=.45pt,dash pattern=on 2pt off 1.8pt},
  guide/.style={draw=black!50,line width=.4pt},
  panel/.style={font=\normalsize},
  comparison/.style={font=\footnotesize,align=center}
]
\path[use as bounding box] (-.25,-2.05) rectangle (14.65,4.3);

\path[field] (0,0) rectangle (3,3);
\draw[line width=.65pt] (0,0) rectangle (3,3);
\draw[flat] (.5,0)--(2.5,0);
\draw[flat] (.5,3)--(2.5,3);
\draw[flat] (0,.5)--(0,2.5);
\draw[flat] (3,.5)--(3,2.5);
\draw[corner] (0,0) rectangle (.45,.45);
\draw[corner] (2.55,0) rectangle (3,.45);
\draw[corner] (0,2.55) rectangle (.45,3);
\draw[corner] (2.55,2.55) rectangle (3,3);
\node[panel] at (1.5,4) {(a) Convex polygon};
\node[font=\footnotesize,text=black!75] at (1.5,3.43)
  {corner regions};
\draw[guide] (.22,2.78)--(.69,3.38);
\draw[guide] (2.78,2.78)--(2.31,3.38);
\node at (1.5,2.35) {field $1$};
\draw[normal] (1.5,0)--(1.5,1.05);
\fill (1.5,1.05) circle (1.4pt);
\node[anchor=east] at (1.35,.52) {$r$};
\draw[guide] (0,0)--(0,-.4);
\draw[guide] (3,0)--(3,-.4);
\draw[<->,line width=.45pt] (0,-.29)--(3,-.29);
\node[fill=white,inner sep=1.5pt] at (1.5,-.29) {$L$};
\node at (1.5,-.74) {field $0$};
\node at (1.5,-1.38) {flat model: $4Lr_0$};

\draw[->,line width=.65pt,draw=black!70] (3.3,1.75)--(5.22,1.75);
\node[comparison] at (4.26,2.23) {flat\\comparison};
\draw[->,line width=.65pt,draw=black!70] (11.1,1.75)--(9.18,1.75);
\node[comparison] at (10.14,2.23) {flat\\comparison};

\path[field] (5.55,0) rectangle (8.85,3);
\draw[flat,->] (5.3,0)--(9.05,0);
\node[panel] at (7.2,4) {(b) Half-plane $H$};
\node at (7.2,2.35) {field $1$};
\node at (7.95,-.74) {field $0$};
\draw[normal] (7.2,0)--(7.2,1.05);
\fill (7.2,1.05) circle (1.4pt);
\node[anchor=east] at (7.05,.52) {$r$};
\node[anchor=west] at (7.36,1.05) {$ir$};
\node[anchor=north] at (7.2,-.06) {$0$};
\node[anchor=north east] at (9.05,-.06) {$\mathbb R$};
\node at (7.2,-1.38)
  {$\displaystyle r_0=\int_0^\infty[B-\mu_H(ir)]\,dr$};

\path[field] (12.9,1.5) circle (1.5);
\draw[flat] (12.9,1.5) circle (1.5);
\node[panel] at (12.9,4) {(c) Smooth window};
\node at (12.9,2.35) {field $1$};
\draw[normal] (12.9,0)--(12.9,1.05);
\fill (12.9,1.05) circle (1.4pt);
\node[anchor=east] at (12.75,.52) {$r$};
\fill[black!60] (12.9,1.5) circle (1pt);
\draw[guide,->] (12.9,1.5)--(14.4,1.5);
\node[anchor=south] at (13.65,1.53) {$L$};
\node at (12.9,-.74) {field $0$};
\node at (12.9,-1.38) {flat model: $2\pi Lr_0$};
\end{tikzpicture} %
 }
 \caption{Polygonal and smooth windows with their common half-plane
 comparison. The magnetic field is one in each shaded region and
 zero outside. The square has side length $L$ and the disk has
 radius $L$. Their flat-profile contributions are $4Lr_0$ and
 $2\pi Lr_0$; corners and curvature determine the next terms.}
 \label{fig:square_halfplane}
\end{figure}

We now prove the leading perimeter term; Figure~\ref{fig:square_halfplane}
illustrates the local comparison with the half-plane.
Fix $T>0$ and define the boundary layer
\begin{equation}\label{main:boundary_layer}
 A_{L,T}=\{z\in L\Omega:
             \operatorname{dist}(z,\partial(L\Omega))\le T\}.
\end{equation}
The deficit splits as
\begin{equation}\label{main:layer_split}
 \Dcal_\Omega(L)
 =\int_{A_{L,T}}[B-\mu_{L\Omega}(z)]\dd^2z
 +\int_{L\Omega\setminus A_{L,T}}[B-\mu_{L\Omega}(z)]\dd^2z.
\end{equation}
We first estimate the boundary-layer integral.
Write $\zeta(s)$ for the point at counterclockwise arclength $s$
along $\partial\Omega$,
where $0\le s<\Per(\Omega)$, and $n(s)$ for its inward unit normal.
The local normal coordinates are
\begin{equation}\label{main:boundary_coordinates}
 z=L\zeta(s)+rn(s),\qquad 0\le r\le T.
\end{equation}
For a convex polygon, use \eqref{main:boundary_coordinates} on each open side,
where the area element is exactly $L\dd s\,\dd r$.
Trim a segment of length $CT$ from each end of every side of $L\Omega$.
The omitted vertex regions form a set $V_{L,T}\subset A_{L,T}$ with
\begin{equation}\label{main:vertex_layer_error}
 |V_{L,T}|\le CT^2,\qquad
 0\le\frac1L\int_{V_{L,T}}[B-\mu_{L\Omega}(z)]\dd^2z
 \le\frac{CBT^2}{L}\longrightarrow0.
\end{equation}
For a smooth window, let $\kappa(s)$ be signed curvature,
positive on convex arcs. Since \(\zeta\) is parametrized by arc length $s$,
\[
 |\zeta'(s)|=|n(s)|=1,\qquad
 \zeta'(s)\perp n(s),\qquad n'(s)=-\kappa(s)\zeta'(s).
\]
The compact $C^3$ boundary has a tubular radius $\tau>0$: every
point at distance less than $\tau$ has a unique nearest boundary point.
Dilation gives the same property up to distance $L\tau$ from
$\partial(L\Omega)$. Thus for $T<L\tau$, \eqref{main:boundary_coordinates} parametrizes
$A_{L,T}$, with
\[
 \partial_s z=(L-r\kappa(s))\zeta'(s),\qquad
 \partial_r z=n(s).
\]
Since $\zeta'(s)$ and $n(s)$ are orthonormal and
$L>T\|\kappa\|_\infty$, the area element and its relative error are
\begin{equation}\label{main:normal_coordinates}
 \begin{aligned}
 \dd^2z
 &=\bigl|\det(\partial_s z,\partial_r z)\bigr|\dd s\,\dd r
 =(L-r\kappa(s))\dd s\,\dd r,\\
 \sup_{s,\,0\le r\le T}
 \left|\frac{L-r\kappa(s)}L-1\right|
 &\le\frac{T\|\kappa\|_\infty}{L}=O(T/L).
 \end{aligned}
\end{equation}
We now return to the decomposition in \eqref{main:layer_split}. For the boundary-layer term{, the following lemma gives the half-plane limit of $\mu_{L\Omega}(L\zeta(s)+rn(s))$ at fixed depth $r>0$, namely $\mu_H(ir)$.
For the interior term, it gives an exponential bound on the deficit $B-\mu_{L\Omega}(z)$ in terms of the distance to the boundary}.

\begin{lemma}\label{main:boundary_comparison}
The mean densities admit continuous representatives such that, for
each $s$ with $\zeta(s)$ away from polygonal vertices and each fixed $r>0$,
\begin{equation}\label{main:boundary_local_limit}
 \mu_{L\Omega}(L\zeta(s)+rn(s))\longrightarrow\mu_H(ir),
 \qquad L\to\infty.
\end{equation}
There are $c,C>0$, depending on the fixed window but not on $L\ge1$,
such that
\begin{equation}\label{main:boundary_decay}
 0\le B-\mu_{L\Omega}(z)
 \le Ce^{-c\,\operatorname{dist}(z,\partial(L\Omega))},
 \qquad z\in L\Omega.
\end{equation}
\end{lemma}
Using \eqref{main:vertex_layer_error} for polygons and
\eqref{main:normal_coordinates} for smooth windows, we obtain
\begin{align}\label{main:perimeter_layer}
 \frac1L\int_{A_{L,T}}[B-\mu_{L\Omega}(z)]\dd^2z
 ={}&\int_0^{\Per(\Omega)}\!\int_0^T
 [B-\mu_{L\Omega}(L\zeta(s)+rn(s))]\dd r\,\dd s
 +O(T^2/L)\nonumber\\
 &\longrightarrow
 \Per(\Omega)\int_0^T\rho(r)\dd r.
\end{align}
The limit follows from \eqref{main:boundary_local_limit} and
dominated convergence, using \eqref{model:mean_density_bound}.
For some fixed $\delta>0$, the distance level curves within
$\delta L$ of the boundary have length at most $CL$.
For convex polygons, this follows because the inner parallel sets
are convex and have perimeter at most $L\Per(\Omega)$.
For smooth windows, {%
applying \eqref{main:normal_coordinates} to the level curve $z_r(s)=L\zeta(s)+rn(s)$
at depth $0\le r\le\delta L<L\tau$ gives
\[
 \begin{aligned}
 \int_0^{\Per(\Omega)} |z_r'(s)|\dd s
 &=\int_0^{\Per(\Omega)} |(L-r\kappa(s))\zeta'(s)|\dd s
  =\int_0^{\Per(\Omega)} |L-r\kappa(s)|\dd s\\
 &
  \le L\bigl(1+\delta\|\kappa\|_\infty\bigr)\Per(\Omega).
 \end{aligned}
\]}
The remaining interior has area at most $|\Omega|L^2$.
Integrating \eqref{main:boundary_decay} over these level curves gives
\begin{align*}
 \frac1L\int_{L\Omega\setminus A_{L,T}}
 [B-\mu_{L\Omega}(z)]\dd^2z
 &\le C\int_T^{\delta L}e^{-cr}\dd r+CL e^{-c\delta L}\\
 &\le Ce^{-cT}+CL e^{-c\delta L}.
\end{align*}
In \eqref{main:layer_split}, first let $L\to\infty$ and then
$T\to\infty$. Combining the estimate over $L\Omega\setminus A_{L,T}$
with \eqref{main:perimeter_layer} and \eqref{main:flat_profile} gives
\begin{equation}\label{main:perimeter_law}
 \frac{\Dcal_\Omega(L)}L\longrightarrow r_0\Per(\Omega),
 \qquad
 \Dcal_\Omega(L)=r_0L\Per(\Omega)+o(L).
\end{equation}
To obtain the logarithmic term in the free energy, we determine the limit of this remainder
and estimate its rate of convergence. We treat vertices and curvature separately.

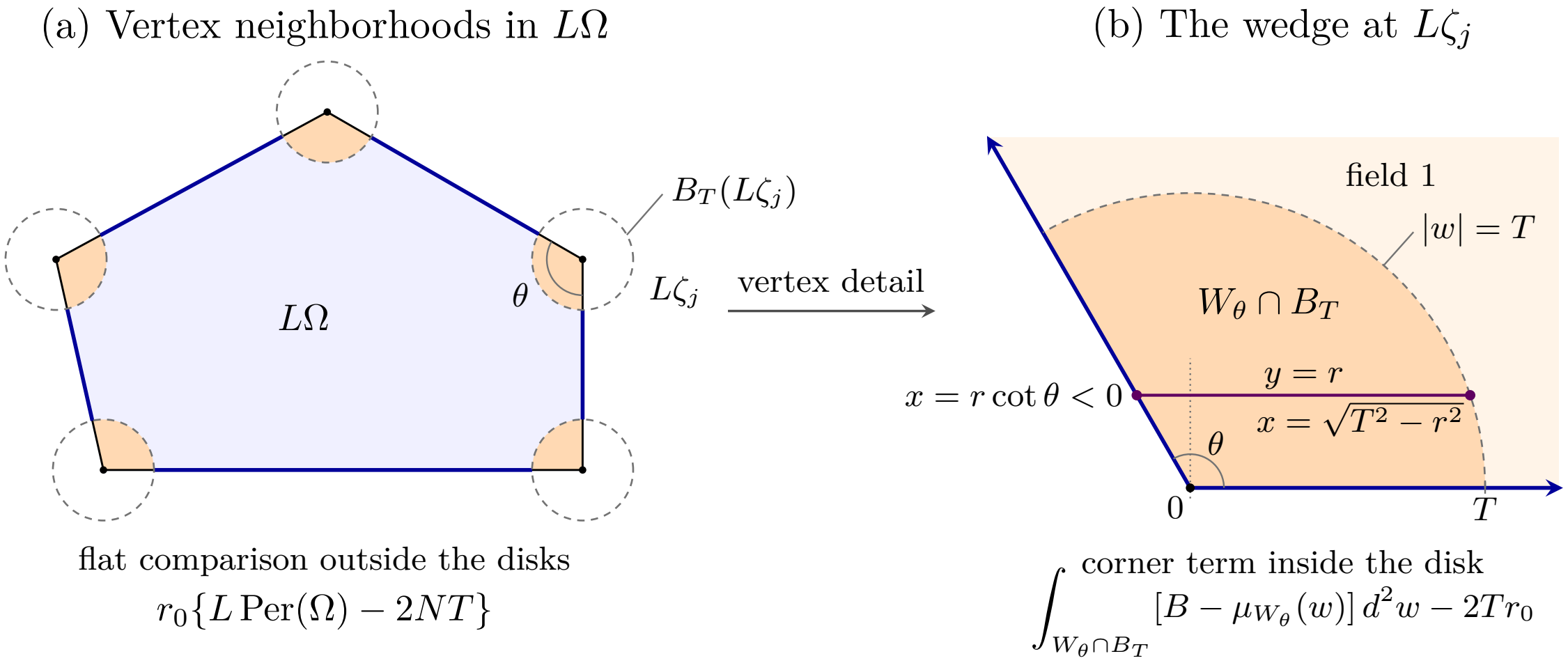
\begin{figure}[htbp]
 \centering
 {%
\begin{tikzpicture}[
  x=1cm,y=1cm,font=\small,>=stealth,
  flat/.style={draw=blue!60!black,line width=1.05pt},
  disk/.style={draw=black!55,line width=.5pt,dash pattern=on 2pt off 1.7pt},
  guide/.style={draw=black!55,line width=.45pt},
  slice/.style={draw=violet!75!black,line width=.8pt},
  labeltext/.style={font=\footnotesize,inner sep=1.5pt},
  panel/.style={font=\normalsize}
]
\path[use as bounding box] (-.3,-1.52) rectangle (15.1,4.82);
\def\CornerAngle{120}

\coordinate (va) at (.8,.35);
\coordinate (vb) at (5.35,.35);
\coordinate (vj) at (5.35,2.35);
\path (vj) ++({270-\CornerAngle}:2.8) coordinate (vd);
\coordinate (ve) at (.35,2.35);
\def\PolygonPath{(va)--(vb)--(vj)--(vd)--(ve)--cycle}
\path[fill=blue!6] \PolygonPath;
\begin{scope}
  \clip \PolygonPath;
  \foreach \vertex in {va,vb,vj,vd,ve}
    \fill[orange!30] (\vertex) circle (.48);
\end{scope}
\draw[line width=.55pt] \PolygonPath;
\foreach \start/\finish in {va/vb,vb/vj,vj/vd,vd/ve,ve/va}
  \draw[flat,shorten <=.48cm,shorten >=.48cm] (\start)--(\finish);
\foreach \vertex in {va,vb,vj,vd,ve} {
  \draw[disk] (\vertex) circle (.48);
  \fill (\vertex) circle (1pt);
}
\node[panel] at (2.9,4.55) {(a) Vertex neighborhoods in $L\Omega$};
\node at (2.7,1.80) {$L\Omega$};
\begin{scope}[shift={(vj)}]
  \draw[guide] ({270-\CornerAngle}:.34)
    arc[start angle={270-\CornerAngle},end angle=270,radius=.34];
  \node[labeltext] at ({270-\CornerAngle/2}:.68) {$\theta$};
  \node[labeltext,anchor=west] at (.57,-.31) {$L\zeta_j$};
  \draw[guide] (29:.48)--(.76,.62);
  \node[labeltext,anchor=west] at (.78,.64) {$B_T(L\zeta_j)$};
\end{scope}
\node[labeltext] at (2.9,-.52) {flat comparison outside the disks};
\node at (2.9,-.99) {$r_0\{L\operatorname{Per}(\Omega)-2NT\}$};

\draw[->,line width=.65pt,draw=black!70] (6.73,1.86)--(8.70,1.86);
\node[labeltext] at (7.71,2.15) {vertex detail};

\begin{scope}[shift={(11.12,.18)}]
  \def\CutoffRadius{2.8}
  \def\SliceHeight{.88}
  \pgfmathsetmacro{\LeftX}{\SliceHeight*cos(\CornerAngle)/sin(\CornerAngle)}
  \pgfmathsetmacro{\RightX}{sqrt(\CutoffRadius^2-\SliceHeight^2)}
  \begin{scope}
    \clip (-2.04,0) rectangle (3.50,3.33);
    \fill[orange!9] (0,0)--(12,0)--(\CornerAngle:12)--cycle;
    \fill[orange!30] (0,0)--(\CutoffRadius,0)
      arc[start angle=0,end angle=\CornerAngle,radius=\CutoffRadius]--cycle;
  \end{scope}
  \draw[flat,->] (0,0)--(3.54,0);
  \draw[flat,->] (0,0)--(\CornerAngle:3.86);
  \draw[disk] (\CutoffRadius,0)
    arc[start angle=0,end angle=\CornerAngle,radius=\CutoffRadius];
  \draw[guide] (49:\CutoffRadius)--(2.12,2.43);
  \node[labeltext,anchor=west] at (2.13,2.45) {$|w|=T$};
  \node[labeltext] at (1.91,2.98) {field $1$};
  \node at (.75,1.75) {$W_\theta\cap B_T$};

  \draw[guide,densely dotted] (0,-.10)--(0,1.23);
  \draw[guide] (.32,0) arc[start angle=0,end angle=\CornerAngle,radius=.32];
  \node[labeltext] at ({\CornerAngle/2}:.49) {$\theta$};
  \fill (0,0) circle (1.2pt);
  \node[labeltext,anchor=north east] at (0,-.03) {$0$};
  \draw[guide] (\CutoffRadius,-.055)--(\CutoffRadius,.055);
  \node[labeltext,anchor=north] at (\CutoffRadius,-.03) {$T$};

  \draw[slice] (\LeftX,\SliceHeight)--(\RightX,\SliceHeight);
  \fill[violet!75!black] (\LeftX,\SliceHeight) circle (1.4pt)
                         (\RightX,\SliceHeight) circle (1.4pt);
  \node[labeltext,above] at (1.08,\SliceHeight) {$y=r$};
  \node[labeltext,left=2pt] at (\LeftX,\SliceHeight) {$x=r\cot\theta<0$};
  \node[labeltext,below left] at (\RightX,\SliceHeight)
    {$x=\sqrt{T^2-r^2}$};
\end{scope}
\node[panel] at (12.0,4.55) {(b) The wedge at $L\zeta_j$};
\node[labeltext] at (12.0,-.52) {corner term inside the disk};
\node[font=\footnotesize] at (12.0,-1.00)
  {$\displaystyle\int_{W_\theta\cap B_T}[B-\mu_{W_\theta}(w)]\,d^2w-2Tr_0$};
\end{tikzpicture} %
 }
 \caption{The two comparisons used to isolate the corner contribution.
 In (a), the blue boundary portions outside the vertex disks have total
 length $L\Per(\Omega)-2NT$. In (b), the source is $\1_{W_\theta}$ on the
 whole wedge; the darker sector $W_\theta\cap B_T$ is the integration
 region. Each of its straight sides has length $T$, so we subtract
 the flat-boundary comparison $2Tr_0$.}
 \label{fig:polygon_corners}
\end{figure}

\noindent\textbf{The corner contribution.}
Suppose $\Omega$ is polygonal, with vertices
$\zeta_1,\ldots,\zeta_N$ and interior angles
$\theta_1,\ldots,\theta_N\in(0,\pi)$.
We show that
$\Dcal_\Omega(L)-r_0L\Per(\Omega)$ converges to a sum of corner contributions,
each determined by the corresponding interior angle.
Choose $4\le T\le cL$, with $c>0$ small enough that the vertex
disks $B_T(L\zeta_j)$ are disjoint and each meets only the two sides
incident to its vertex. We split $L\Omega$ into the orange
vertex neighborhoods in Figure~\ref{fig:polygon_corners}(a) and the
region outside them.

Inside each disk, the two incident sides are straight.
Translate $L\zeta_j$ to the origin and rotate one side onto the positive
real axis. The part of the polygon in this disk then becomes
$W_{\theta_j}\cap B_T$, where
\begin{equation}\label{main:wedge_domain}
 W_\theta=\{re^{i\phi}:r>0,\ 0<\phi<\theta\},\qquad 0<\theta<\pi.
\end{equation}
This is the wedge shown in Figure~\ref{fig:polygon_corners}(b).

Splitting the deficit and the perimeter term between the vertex disks and their complement gives the exact identity
\begin{align}\label{pg:vertex_partition}
 \Dcal_\Omega(L)-r_0L\Per(\Omega)
 ={}&\underbrace{\left[
 \int_{L\Omega\setminus\bigcup_{j=1}^N B_T(L\zeta_j)}
       [B-\mu_{L\Omega}(w)]\dd^2w-r_0\{L\Per(\Omega)-2NT\}
 \right]}_{\text{outside the vertex disks}}\nonumber\\
 &+\sum_{j=1}^N\underbrace{\left[
 \int_{L\Omega\cap B_T(L\zeta_j)}[B-\mu_{L\Omega}(w)]\dd^2w-2Tr_0
 \right]}_{\text{near the vertex }L\zeta_j}\\ \nonumber
 :=&I+II.
\end{align}
{The half-plane profile \eqref{main:flat_deficit_profile} gives the
comparison for one straight segment of length $T$:
\[
 \int_0^T\int_0^\infty\rho(r)\dd r\,\dd s=Tr_0.
\]}
Removing a segment of length $T$ from each end of every side leaves a total boundary length of
$L\Per(\Omega)-2NT$ outside the vertex disks. Each vertex disk contains two such
segments, so its share of the perimeter term is $2Tr_0$. In the coordinates of \eqref{main:wedge_domain},
$L\Omega\cap B_T=W_{\theta_j}\cap B_T$, although their external fields differ farther away.
The next proposition estimates $I$ using the half-plane profile and compares each summand of $II$ with its wedge counterpart.

\begin{proposition}\label{pg:polygon_comparison}
If $\Omega$ is polygonal, there is $c>0$ such that,
for all sufficiently large $L$, uniformly over $4\le T\le cL$,
\begin{equation}\label{pg:side_comparison}
 \int_{L\Omega\setminus\bigcup_{j=1}^N B_T(L\zeta_j)}
       [B-\mu_{L\Omega}(w)]\dd^2w-r_0\{L\Per(\Omega)-2NT\}
 =O\!\left(T^{-1}(\log T)^{23/8}\right),
\end{equation}
and, for $1\le j\le N$,
\begin{align}\label{pg:vertex_comparison}
 0\le{}&\int_{L\Omega\cap B_T(L\zeta_j)}[B-\mu_{L\Omega}(w)]\dd^2w
       -\int_{W_{\theta_j}\cap B_T}[B-\mu_{W_{\theta_j}}(w)]\dd^2w
       \nonumber\\
 &\hspace{35mm}\le CTL^{-1/8}\log L.
\end{align}
The constants may depend on $\Omega$.
\end{proposition}
For both polygonal and smooth windows, we seek the limit
\[
 \Dcal_\Omega(L)-r_0L\Per(\Omega)\longrightarrow\frac8{15}b_\Omega,
 \qquad L\to\infty,
\]
with an error integrable against $\dd L/L$, as required when
integrating \eqref{model:physical_meanidentity}.
For a polygon, \eqref{pg:side_comparison} bounds the contribution from
outside the vertex disks in \eqref{pg:vertex_partition}.
By \eqref{pg:vertex_comparison}, the $j$th summand in
\eqref{pg:vertex_partition} satisfies
\[
 \begin{aligned}
 &\int_{L\Omega\cap B_T(L\zeta_j)}
        [B-\mu_{L\Omega}(w)]\dd^2w-2Tr_0\\
 &\qquad=\int_{W_{\theta_j}\cap B_T}
        [B-\mu_{W_{\theta_j}}(w)]\dd^2w-2Tr_0
        +O\!\left(TL^{-1/8}\log L\right).
 \end{aligned}
\]
The next proposition gives the limit of the wedge integral minus
$2Tr_0$ as $T\to\infty$.

\begin{proposition}\label{pg:deficit}
For each fixed $0<\theta<\pi$, as $T\to\infty$,
\begin{align}\label{pg:truncated_mass}
 \int_{W_\theta\cap B_T}[B-\mu_{W_\theta}(w)]\dd^2w-2Tr_0
 ={}&\frac1{90}\left(\frac{2\pi-\theta}{\pi}
                    -\frac{\pi}{2\pi-\theta}\right)\nonumber\\
 &+O\!\left(T^{-1}(\log T)^{23/8}\right).
\end{align}
\end{proposition}

In \eqref{pg:vertex_partition}, apply \eqref{pg:side_comparison}
to the outside term $I$ and \eqref{pg:vertex_comparison}
to each summand of $II$.
Summing \eqref{pg:truncated_mass} over the $N$ angles then gives
\begin{align}\label{pg:cutoff_deficit}
 \Dcal_\Omega(L)-r_0\Per(\Omega)L
 ={}&\frac1{90}\sum_{j=1}^N
 \left(\frac{2\pi-\theta_j}{\pi}
       -\frac{\pi}{2\pi-\theta_j}\right)\nonumber\\
 &+O\!\left(TL^{-1/8}\log L+T^{-1}(\log T)^{23/8}\right).
\end{align}
By \eqref{main:geometric_coefficient}, the angle sum equals
\[
 \frac1{90}\sum_{j=1}^N
 \left(\frac{2\pi-\theta_j}{\pi}
       -\frac{\pi}{2\pi-\theta_j}\right)=\frac8{15}b_\Omega.
\]
Choose $T$ so that the two error terms in \eqref{pg:cutoff_deficit}
have the same order:
\[
 T=L^{1/16}(\log L)^{15/16}.
\]
This choice satisfies $T/L\to0$ and $\log T\sim\frac1{16}\log L$.
For large $L$ it lies in the required range, and
\begin{align*}
 TL^{-1/8}\log L
 &=L^{-1/16}(\log L)^{31/16},\\
 T^{-1}(\log T)^{23/8}
 &=O\!\left(L^{-1/16}(\log L)^{31/16}\right).
\end{align*}
Substitution in \eqref{pg:cutoff_deficit} gives
\begin{equation}\label{pg:deficit_expansion}
 \Dcal_\Omega(L)=r_0\Per(\Omega)L+\frac8{15}b_\Omega
 +O\!\left(L^{-1/16}(\log L)^{31/16}\right).
\end{equation}

\noindent\textbf{The curvature contribution.}
Suppose $\Omega$ has a $C^3$ Jordan boundary.
We obtain the limit of $\Dcal_\Omega(L)-r_0L\Per(\Omega)$ by
integrating the first curvature correction along $\partial\Omega$.
Take $T=A\log L$ in \eqref{main:boundary_layer}, with $A>0$ to be
chosen below. Since $T/L\to0$, the layer lies within the tubular
radius $L\tau$ for large $L$. In terms of arc length $s$ on
$\partial\Omega$ and inward depth $r$, \eqref{main:boundary_coordinates}
and \eqref{main:normal_coordinates} give
\[
 z=L\zeta(s)+rn(s),\qquad
 \dd^2z=L\left(1-r\frac{\kappa(s)}{L}\right)\dd s\,\dd r.
\]
Here $\kappa(s)/L$ is the curvature at $L\zeta(s)$. For a straight
boundary the length element is $L\dd s$ at every depth, so the
half-plane profile \eqref{main:flat_deficit_profile} gives
\[
 r_0L\Per(\Omega)
 =\int_{\partial\Omega}\!\dd s\int_0^\infty L\rho(r)\dd r,
 \qquad \rho(r)=B-\mu_H(ir).
\]
By Lemma~\ref{main:boundary_comparison} and $|L\Omega|=L^2|\Omega|$, we obtain the two tail bounds
\[
 \begin{aligned}
 \int_{L\Omega\setminus A_{L,T}}[B-\mu_{L\Omega}(z)]\dd^2z
   &=O(L^2e^{-cT}),\\
 L\Per(\Omega)\int_T^\infty\rho(r)\dd r
   &=O(Le^{-cT}).
 \end{aligned}
\]
Subtracting the flat contribution over $0\le r\le T$ gives
\begin{align}\label{main:smooth_deficit_split}
 \Dcal_\Omega(L)-r_0L\Per(\Omega)
 ={}&\int_{\partial\Omega}\!\dd s\int_0^T
 \bigl\{(L-r\kappa(s))
 [B-\mu_{L\Omega}(L\zeta(s)+rn(s))]-L\rho(r)\bigr\}\dd r\nonumber\\
 &+O(L^2e^{-cT}).
\end{align}
In \eqref{main:smooth_deficit_split}, curvature
affects both the local mean deficit
$B-\mu_{L\Omega}(L\zeta(s)+rn(s))$ and the area factor $L-r\kappa(s)$.

\begin{figure}[htbp]
 \centering
 {%
\begin{tikzpicture}[
  x=1cm,y=1cm,
  font=\small,
  >=stealth,
  boundary/.style={draw=blue!60!black,line width=.9pt},
  guide/.style={draw=black!50,line width=.4pt},
  normal/.style={->,draw=blue!60!black,line width=.7pt},
  lower/.style={draw=orange!80!black,line width=.65pt,dash pattern=on 3pt off 2pt},
  upper/.style={draw=blue!65!black,line width=.65pt,dash pattern=on 3pt off 2pt},
  panel/.style={font=\normalsize},
  comparison/.style={font=\footnotesize,align=center}
]
\path[use as bounding box] (-.25,-1.25) rectangle (15.2,4.65);

\path[fill=orange!22]
  plot[domain=0:360,samples=181,smooth,variable=\t]
  ({3.25-2.2*cos(\t)-1.05*cos(2*\t)},{1.95-1.5*sin(\t)})--cycle;
\path[fill=blue!5]
  plot[domain=0:360,samples=181,smooth,variable=\t]
  ({3.25-2.2*cos(\t)-1.05*cos(2*\t)
     +.14*1.5*cos(\t)/sqrt((2.2*sin(\t)+2.1*sin(2*\t))^2+(1.5*cos(\t))^2)},
   {1.95-1.5*sin(\t)
     +.14*(2.2*sin(\t)+2.1*sin(2*\t))/sqrt((2.2*sin(\t)+2.1*sin(2*\t))^2+(1.5*cos(\t))^2)})--cycle;
\draw[boundary]
  plot[domain=0:360,samples=181,smooth,variable=\t]
  ({3.25-2.2*cos(\t)-1.05*cos(2*\t)},{1.95-1.5*sin(\t)});
\draw[draw=orange!75!black,line width=.35pt,dash pattern=on 1.7pt off 1.5pt]
  plot[domain=0:360,samples=181,smooth,variable=\t]
  ({3.25-2.2*cos(\t)-1.05*cos(2*\t)
     +.14*1.5*cos(\t)/sqrt((2.2*sin(\t)+2.1*sin(2*\t))^2+(1.5*cos(\t))^2)},
   {1.95-1.5*sin(\t)
     +.14*(2.2*sin(\t)+2.1*sin(2*\t))/sqrt((2.2*sin(\t)+2.1*sin(2*\t))^2+(1.5*cos(\t))^2)});
\node[panel] at (2.7,4.35) {(a) A smooth window $L\Omega$};
\node at (2.4,1.95) {$L\Omega$};
\fill (4.4,1.95) circle (.8pt);
\draw[draw=blue!60!black,line width=.45pt] (4.4,1.95)--(4.29,1.95);
\path[fill=blue!60!black] (4.29,1.95)--(4.32,1.975)--(4.32,1.925)--cycle;
\fill (4.29,1.95) circle (.8pt);
\draw[guide] (4.29,1.95)--(3.86,1.65);
\node[anchor=north east,inner sep=2pt] at (3.86,1.65) {$z$};
\draw[guide] (4.345,1.975)--(4.02,2.23);
\node[anchor=south,inner sep=2pt] at (4.02,2.23) {$r$};
\draw[guide] (4.43,1.88)--(4.64,1.62);
\node[anchor=west,inner sep=1pt] at (4.65,1.57) {$L\zeta(s)$};
\draw[guide] (4.45,2.01)--(4.82,2.32);
\node[anchor=west,font=\footnotesize,inner sep=1pt] at (4.82,2.36)
  {$\kappa(s)<0$};
\fill (4.3,3.45) circle (1pt);
\draw[guide] (4.28,3.48)--(3.94,3.76);
\node[anchor=east,font=\footnotesize,inner sep=1pt] at (3.94,3.80)
  {$\kappa>0$};
\draw[guide] (2.69,.72)--(2.35,.30);
\node[anchor=north east,font=\footnotesize,align=right,inner sep=1pt] at (2.35,.27)
  {boundary layer\\of width $T$};
\node at (2.7,-.78) {$\mathrm d^2z=(L-r\kappa(s))\,\mathrm ds\,\mathrm dr$};

\draw[->,line width=.65pt,draw=black!70] (6.15,1.95)--(9.05,1.95);
\node[comparison] at (7.60,2.40) {local circle\\comparison};

\begin{scope}[shift={(11.7,1.7)}]
  \path[fill=blue!5] (-1.9,1.72)--(1.9,1.72)
    --plot[domain=1.9:-1.9,samples=81,smooth,variable=\u]
      (\u,{-.19*(\u)^2+.018*(\u)^3})--cycle;
  \draw[guide,->] (-2.15,0)--(2.42,0);
  \draw[guide,->] (0,-1.10)--(0,2.03);
  \node[anchor=north west,inner sep=2pt] at (2.42,0) {$u$};
  \node[anchor=south,inner sep=2pt] at (0,2.03) {$v$};
  \node[anchor=north east,inner sep=2pt] at (0,0) {$0$};
  \draw[lower]
    plot[domain=-1.7:1.7,samples=81,smooth,variable=\u]
      (\u,{-2*(1-sqrt(1-.25*(\u)^2))});
  \draw[upper]
    plot[domain=-1.7:1.7,samples=81,smooth,variable=\u]
      (\u,{-(1-sqrt(1-.0729*(\u)^2))/.27});
  \draw[black,line width=.85pt]
    plot[domain=-1.9:1.9,samples=81,smooth,variable=\u]
      (\u,{-.19*(\u)^2+.018*(\u)^3});
  \node[anchor=east,inner sep=2pt] at (-1.76,-.39) {$k_+$};
  \node[anchor=east,inner sep=2pt] at (-1.76,-.94) {$k_-$};
  \draw[normal] (0,0)--(0,.86);
  \fill (0,.86) circle (1.2pt);
  \node[anchor=west,inner sep=3pt] at (0,.86) {$ir$};
  \node[anchor=east,inner sep=3pt] at (0,.43) {$r$};
  \node[font=\footnotesize] at (1.21,1.25) {field $1$};
  \draw[guide] (1.9,-.5624)--(1.9,-.91);
  \node[anchor=north,font=\footnotesize,inner sep=1pt] at (1.9,-.96)
    {actual boundary};
\end{scope}
\node[panel] at (12.0,4.35) {(b) Near the boundary point};
\node[font=\footnotesize] at (13.23,3.76) {$\kappa(s)<0$};
\node at (12.0,-.78) {$\displaystyle\rho(r)+\frac{\kappa(s)}L\psi(r)$};
\end{tikzpicture} %
 }
 \caption{The local comparison and area correction for a smooth window.
 In (a), $r$ is inward distance from $\partial(L\Omega)$ and the boundary
 layer has width $T$; the signed curvature $\kappa(s)$ is measured on
 $\partial\Omega$. In (b), the two dashed circle arcs have curvatures
 $k_-<\kappa(s)/L<k_+$ and bound the local boundary. The illustrated
 arc has negative curvature. The circle comparison changes the mean
 deficit, while the factor $L-r\kappa(s)$ changes the area element.}
 \label{fig:smooth_curvature}
\end{figure}
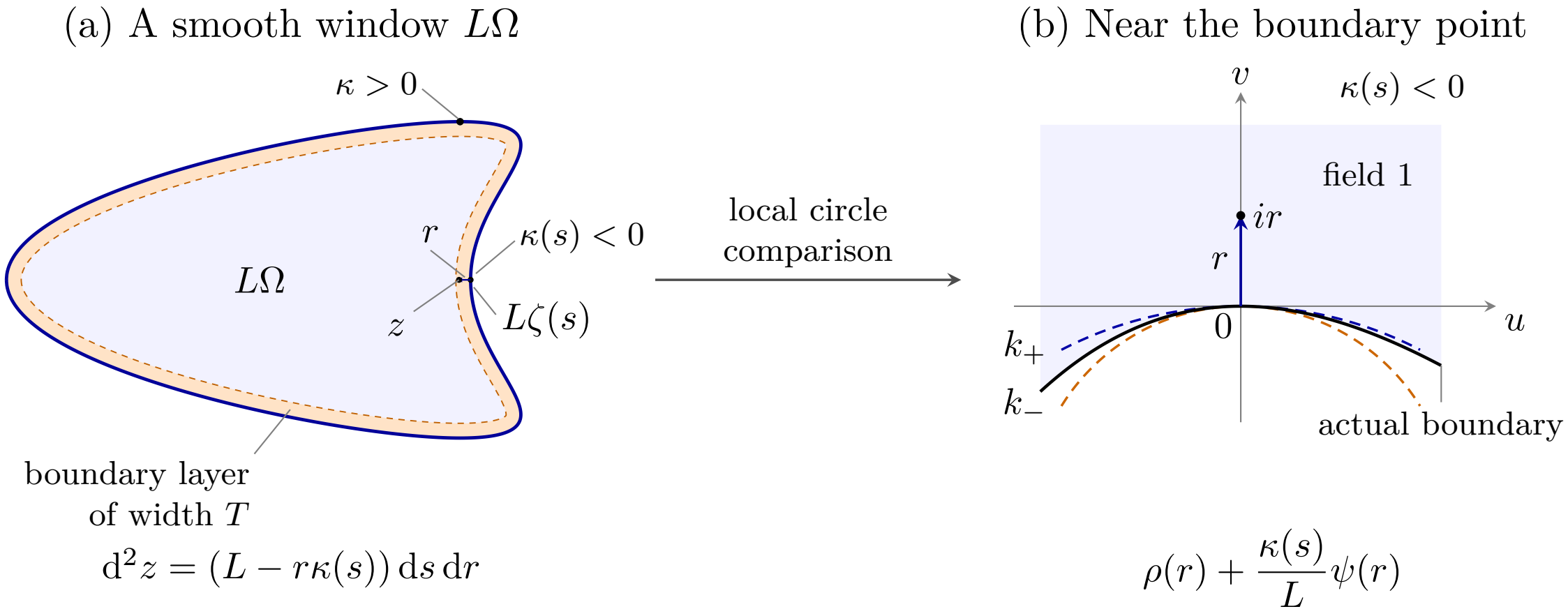

To estimate the mean deficit, we compare a short boundary arc with
circle models of nearby curvature, as in
Figure~\ref{fig:smooth_curvature}.
The circle model with signed curvature $k$ at the origin is
\begin{equation}\label{main:circle_domain}
 D_k=\{u+iv:v>\tfrac{k}{2}(u^2+v^2)\},\qquad D_0=H.
\end{equation}
For $k>0$ it is a disk, and for $k<0$ it is the exterior of a disk.
The magnetic field is $\1_{D_k}$ on the whole model domain.
At fixed inward depth $r$, we define the curvature response
$\psi(r)$ by differentiating the mean deficit with respect to $k$ at $k=0$.
\begin{equation}\label{main:curvature_response}
 \psi(r)=\left.\frac{\partial}{\partial k}
               [B-\mu_{D_k}(ir)]\right|_{k=0}.
\end{equation}
The circle response $\psi(r)$ gives the first correction to the
half-plane profile at a point of curvature $\kappa(s)/L$.
To integrate that correction, we need an error bound uniform along
the boundary and throughout the layer $0\le r\le A\log L$.

\begin{proposition}\label{sm:deficit}\label{sm:cumulant}
The derivative in \eqref{main:curvature_response} exists for $r\ge0$,
and $0\le\psi(r)\le Ce^{-cr}$.
For every fixed $A>0$, there is a finite $M\ge0$ such that, uniformly
in $s$ and $0\le r\le A\log L$,
\begin{equation}\label{sm:localcurve}
 B-\mu_{L\Omega}(L\zeta(s)+rn(s))
 =\rho(r)+\frac{\kappa(s)}L\psi(r)
   +O\!\left(L^{-4/3}(\log L)^M\right).
\end{equation}
\end{proposition}

Multiply the first two terms in \eqref{sm:localcurve} by
$L-r\kappa(s)$, then subtract $L\rho(r)$:
\begin{align*}
 \left[\rho(r)+\frac{\kappa(s)}L\psi(r)\right]
       (L-r\kappa(s))-L\rho(r)
 ={}&\kappa(s)\left[
       \underbrace{\psi(r)}_{\text{mean deficit}}
       -\underbrace{r\rho(r)}_{\text{area element}}\right]\\
 &-\frac{\kappa(s)^2}{L}r\psi(r).
\end{align*}
Thus the first curvature term contains $\psi-r\rho$.
{The integral of the last term is $O(L^{-1})$ in absolute value.
Indeed, since $\kappa$ is bounded on $\partial\Omega$ and
Proposition~\ref{sm:deficit} gives $0\le\psi(r)\le Ce^{-cr}$, we have
\[
 \frac1L\int_{\partial\Omega}\kappa(s)^2\dd s\int_0^T r\psi(r)\dd r
 \le \frac{C\Per(\Omega)\|\kappa\|_\infty^2}{L}
     \underbrace{\int_0^\infty r e^{-cr}\dd r}_{=\,1/c^2}
 = O(L^{-1}).
\]}
Integrating the error term in \eqref{sm:localcurve} over the
boundary layer of area $O(LT)$ gives
\[
 O\!\left(L^{-4/3}(\log L)^M\right)\,O(LT)
 =O\!\left(L^{-1/3}(\log L)^{M+1}\right).
\]
Since $T=A\log L$, taking $cA\ge3$ gives $L^2e^{-cT}=L^{2-cA}\le L^{-1}$ for $L\ge1$.
By the exponential decay of $\rho$ and $\psi$, we can extend the
integrals from $T$ to infinity. Equation~\eqref{main:smooth_deficit_split}
then becomes
\begin{align}\label{main:smooth_profile_integral}
 \Dcal_\Omega(L)-r_0L\Per(\Omega)
 ={}&{       \underbrace{\int_{\partial\Omega}\kappa(s)\dd s}_{I_1}
       \times
       \underbrace{\int_0^\infty[\psi(r)-r\rho(r)]\dd r}_{I_2}}
       +O\!\left(L^{-1/3}(\log L)^{M+1}\right).
\end{align}
The following proposition evaluates $I_2$.

\begin{proposition}\label{sm:flux}
The curvature response satisfies
\begin{equation}\label{sm:fluxvalue}
 \int_0^\infty[\psi(r)-r\rho(r)]\dd r=\frac1{45\pi}.
\end{equation}
\end{proposition}

Combining \eqref{sm:fluxvalue} with
\eqref{main:smooth_profile_integral} gives, with $m=M+1$,
\begin{equation}\label{sm:curvature_deficit}
 \Dcal_\Omega(L)=r_0L\Per(\Omega)
 +\frac1{45\pi}\int_{\partial\Omega}\kappa(s)\dd s
 +O\!\left(L^{-1/3}(\log L)^{m}\right).
\end{equation}
Finally, the total signed curvature of a simple closed boundary is
$2\pi$. Hence
\[
 \int_{\partial\Omega}\kappa(s)\dd s=2\pi,\qquad
 \frac1{45\pi}\int_{\partial\Omega}\kappa(s)\dd s
 =\frac2{45}=\frac8{15}b_\Omega.
\]
This proves
\begin{equation}\label{sm:deficitexpansion}
 \Dcal_\Omega(L)=r_0L\Per(\Omega)+\frac2{45}
 +O\!\left(L^{-1/3}(\log L)^{m}\right).
\end{equation}

\noindent\textbf{Integration of the deficit.}
The angle sum in \eqref{pg:cutoff_deficit} and the total curvature
in \eqref{sm:curvature_deficit} give the claimed limit $8b_\Omega/15$.
Write
\begin{equation}\label{main:deficit_error}
 \Dcal_\Omega(L)=r_0\Per(\Omega)L+\frac8{15}b_\Omega+E_\Omega(L).
\end{equation}
Equations \eqref{pg:deficit_expansion} and \eqref{sm:deficitexpansion} give
\begin{equation}\label{main:window_error}
 E_\Omega(L)=
 \begin{cases}
 O\!\left(L^{-1/16}(\log L)^{31/16}\right),
       &\Omega\text{ polygonal},\\
 O\!\left(L^{-1/3}(\log L)^m\right),
       &\Omega\text{ smooth},
 \end{cases}
\end{equation}

We now integrate the deficit estimate. The area term in
\eqref{model:physical_meanidentity} gives $15B|\Omega|L^2/16$.
Combining \eqref{main:deficit_error} with
\eqref{model:physical_meanidentity} gives
\begin{equation}\label{main:free_energy_derivative}
 \frac{\dd}{\dd L}
 \left[\Fcal_\Omega(L)-\frac{15B}{16}|\Omega|L^2
 +\frac{15r_0}{8}\Per(\Omega)L+b_\Omega\log L\right]
 =-\frac{15}{8}\frac{E_\Omega(L)}L.
\end{equation}
It remains to integrate the error in \eqref{main:window_error}.
For every $\alpha>0$ and $k\ge0$,
\begin{equation}\label{main:integrated_error_bound}
 \int_L^\infty s^{-1-\alpha}(\log s)^k\dd s
 =O\!\left(L^{-\alpha}(\log L)^k\right).
\end{equation}
The two cases use $(\alpha,k)=(1/16,31/16)$ and $(1/3,m)$.
Since the derivative in \eqref{main:free_energy_derivative} is also
locally bounded,
\[
 \int_1^\infty\frac{|E_\Omega(s)|}{s}\dd s<\infty.
\]
We may therefore define the finite constant
\begin{equation}\label{main:spatial_finite_constant}
 \widetilde C_\Omega
 =\Fcal_\Omega(1)-\frac{15B}{16}|\Omega|
 +\frac{15r_0}{8}\Per(\Omega)
 -\frac{15}{8}\int_1^\infty\frac{E_\Omega(s)}s\dd s.
\end{equation}
Integrating \eqref{main:free_energy_derivative} gives the exact remainder
as a tail integral:
\begin{align}
 \Fcal_\Omega(L)
 ={}&\frac{15B}{16}|\Omega|L^2
 -\frac{15r_0}{8}\Per(\Omega)L
 -b_\Omega\log L+\widetilde C_\Omega\nonumber\\
 &+\frac{15}{8}\int_L^\infty\frac{E_\Omega(s)}s\dd s.
 \label{main:free_energy_tail_integral}
\end{align}
Applying \eqref{main:integrated_error_bound} with the exponents in
\eqref{main:window_error} gives the stated remainder and proves
Theorem~\ref{main:A}.

\subsection{Proof of Theorem~\ref{main:B}}
\label{main:proof_density}\label{main:cumulant_estimates}
Fix $\Omega$ throughout this proof. We retain the subscripts on
$\gamma_\Omega,c_{16,\Omega},c_{8,\Omega}$ and omit the other window subscripts.
We first express the geometric free energy in terms of $K$.
The scaling relation \eqref{model:scaling} gives
\begin{equation}\label{an:scaled_free_energy}
 K(t)=\Fcal\!\left((t/v)^{8/15}\right).
\end{equation}
The coefficient $a$ from \eqref{main:saddle} and the scaled perimeter
and constant coefficients are
\begin{equation}\label{main:coefficients}
 \begin{aligned}
 a&=(16c_{16,\Omega})^{-1/15}=\frac{B|\Omega|}{v^{16/15}},\\
 \Sigma&=c_{8,\Omega}a^8=\frac{15r_0\Per(\Omega)}{8v^{8/15}},\\
 \widehat C&=\widetilde C+\frac{8b}{15}\log v.
 \end{aligned}
\end{equation}
Substituting $L=(t/v)^{8/15}$ into the expansion in
Theorem~\ref{main:A} yields
\begin{equation}\label{main:K}
 K(t)=\frac{15a}{16}t^{16/15}-\Sigma t^{8/15}
 -\frac{8b}{15}\log t+\widehat C
 +O\!\left(t^{-\delta}(\log t)^m\right).
\end{equation}
In \eqref{main:K}, the four explicit terms come from area, perimeter,
the logarithmic term, and the constant. The remainder has exponent
\begin{equation}\label{main:spatial_rates}
 \delta=
 \begin{cases}
 1/30,&\Omega\text{ polygonal},\\
 8/45,&\Omega\text{ smooth},
 \end{cases}
\end{equation}
with $m=31/16$ for polygons and $m$ as in Theorem~\ref{main:A}
for smooth windows.

\noindent\textbf{Fourier inversion.}
The expansion \eqref{main:K} describes the growth of $M(t)=e^{K(t)}$
as $t\to+\infty$.
To control the characteristic function $M(iu)$ on the
imaginary axis, we use the following product representation of $M$ in
terms of its Lee--Yang zeros \citep{LY1952,Newman1975}.
\begin{lemma}\label{an:ising-product}
The bilateral Laplace transform
 of $Y$, defined by
$M(z)=\E[e^{zY}]$ for $z\in\C$, admits the following
locally uniformly convergent product representation.
\begin{equation}\label{an:ising-LY}
 M(z)=\prod_{j\ge1}\left(1+\frac{z^2}{r_j^2}\right),
 \qquad r_j>0,\qquad \sum_jr_j^{-2}=\frac12,
\end{equation}
where zeros are counted with multiplicity.
\end{lemma}
Comparing coefficients of $z^2$ gives
$\sum_j r_j^{-2}=M''(0)/2=\E Y^2/2=1/2$. On the imaginary axis,
\eqref{an:ising-LY} becomes
\[
 \E e^{iuY}=M(iu)
 =\prod_{j\ge1}\left(1-\frac{u^2}{r_j^2}\right),
 \qquad u\in\R.
\]
To use Fourier inversion, we need $M(i\,\cdot)\in L^1(\R)$.
The product \eqref{an:ising-LY} and the growth in \eqref{main:K} give a high-frequency bound
for inversion and a uniform bound for the saddle-point estimate as $t\to\infty$.
\begin{lemma}\label{an:fourier}
Fix $C_0>\tan(15\pi/32)$. There exist constants $c,R_0,t_0>0$,
such that the following statements hold.

\noindent\textup{(i)} For every $t\ge0$,
\begin{equation}\label{an:fourier_decay}
 \left|\frac{M(t+iu)}{M(t)}\right|
 \le \exp(-c|u|^{16/15}),\qquad |u|\ge\max\{C_0t,R_0\}.
\end{equation}
\textup{(ii)} For every $t\ge t_0$ and $u\in\R$,
\begin{equation}\label{an:fourier_uniform}
 \left|\frac{M(t+iu)}{M(t)}\right|
 \le
 \begin{cases}
 \exp(-ct^{-14/15}u^2), & |u|\le C_0t,\\
 \exp(-c|u|^{16/15}), & |u|>C_0t.
 \end{cases}
\end{equation}\end{lemma}
For fixed $t\ge0$, put $U_t=\max\{C_0t,R_0\}$. Since
$|M(t+iu)|\le\E|e^{(t+iu)Y}|=M(t)$, \eqref{an:fourier_decay} gives
\[
 \int_{\R}\left|\frac{M(t+iu)}{M(t)}\right|\dd u
 \le 2U_t+2\int_{U_t}^\infty e^{-cu^{16/15}}\dd u<\infty .
\]
In particular, $M(i\,\cdot)\in L^1(\R)$ at $t=0$.
Fourier inversion therefore gives a continuous density on $\R$:
\begin{equation}\label{an:density_fourier}
 \begin{aligned}
 p(x)&=\frac1{2\pi}\int_\R e^{-iux}M(iu)\dd u\\
 &=\frac1\pi\int_0^\infty\cos(ux)
       \prod_{j\ge1}\left(1-\frac{u^2}{r_j^2}\right)\dd u.
 \end{aligned}
\end{equation}
The cosine integral in \eqref{an:density_fourier} shows that $p$ is even.

\noindent\textbf{The exact density formula.}
For $t\ge0$, the tilted law $\PP_{\Omega,t}$ assigns each measurable event $A$
the probability
\[
 \PP_{\Omega,t}(A)=\frac{\E[\1_A e^{tY}]}{M(t)}.
\]
Under this law, $Y$ has density $e^{tx-K(t)}p(x)$, with mean and variance
\[
 \E_{\Omega,t}Y=K'(t),\qquad \Var_{\Omega,t}(Y)=K''(t)>0.
\]
The variance is positive because the tilt preserves nondegeneracy.
The tilted characteristic function $M(t+iu)/M(t)$ is integrable by
the estimate following Lemma~\ref{an:fourier}. Fourier inversion gives
\begin{equation}\label{an:tilted_inversion}
 e^{tx-K(t)}p(x)
 =\frac1{2\pi}\int_\R e^{-iux}\frac{M(t+iu)}{M(t)}\dd u.
\end{equation}
For a prescribed $x>0$, we choose $t$ so that $x$ is the tilted mean,
as in \citet[Eq.~(2.3)]{Daniels1954}. To see that $K'(t)$ reaches
every $x>0$, apply the chain rule to \eqref{an:scaled_free_energy}.
With $t=vL^{15/8}$, \eqref{model:physical_meanidentity} gives
\begin{equation}\label{model:meanidentity}
 tK'(t)=\frac{8L}{15}\Fcal'(L)
 =B|\Omega|L^2-\Dcal(L).
\end{equation}
Using $a=B|\Omega|/v^{16/15}$ from \eqref{main:coefficients},
the deficit estimates \eqref{main:deficit_error} and
\eqref{main:window_error} give
\begin{equation}\label{an:mean-bound}
 K'(t)=at^{1/15}+O(t^{-7/15}),\qquad t\to\infty.
\end{equation}
Thus $K'$ increases strictly from $K'(0)=0$ to infinity. For every
$x>0$ there is a unique $t_x>0$ with $K'(t_x)=x$. Set $t=t_x$ in
\eqref{an:tilted_inversion} and change variables to $w=u\sqrt{K''(t_x)}$.
By the definition of $\Lcal$ in \eqref{main:tilted_fourier}, this gives
the exact identity
\begin{equation}\label{an:exact-inversion}
 p(x)=\frac{e^{K(t_x)-xt_x}}{\sqrt{2\pi K''(t_x)}}\Lcal(t_x),
 \qquad x>0.
\end{equation}
Here $\Lcal(t_x)/\sqrt{2\pi}$ is the density at zero of
$(Y-x)/\sqrt{K''(t_x)}$ under $\PP_{\Omega,t_x}$.
Factoring out $qx^{\gamma_\Omega}e^{-c_{16,\Omega}x^{16}-c_{8,\Omega}x^8}$
in \eqref{an:exact-inversion} leaves exactly the expression
\eqref{main:R_saddle} for $R(x)$. Thus
\begin{equation}\label{an:density}
 p(x)=qx^{\gamma_\Omega}e^{-c_{16,\Omega}x^{16}-c_{8,\Omega}x^8}R(x),
 \qquad x>0.
\end{equation}
Evenness gives \eqref{main:exact_density} for $x<0$.

\noindent\textbf{The relative tail estimate.}
We estimate the exponent, variance, and Fourier integral in
\eqref{an:exact-inversion} to bound $R(x)-1$.
First, \eqref{an:mean-bound} at $t=t_x$ gives
$t_x^{1/15}\sim x/a$ and then
\begin{equation}\label{an:saddle-location}
 t_x^{1/15}=\frac xa+O(x^{-7}),\qquad
 t_x=(x/a)^{15}\{1+O(x^{-8})\}.
\end{equation}
To estimate the exponent, we compare the maximum of $xt-K(t)$
with the maximum for the four explicit terms of $K$ in
\eqref{main:K}. Define
\begin{equation}\label{an:phase_definitions}
 \begin{aligned}
 J(x)&=\max_{t\ge0}\{xt-K(t)\}=xt_x-K(t_x),\\
 K_0(t)&=\frac{15a}{16}t^{16/15}-\Sigma t^{8/15}
        -\frac{8b}{15}\log t+\widehat C.
 \end{aligned}
\end{equation}
Since $a,\Sigma,b>0$, we have $K_0''(t)>0$ for $t>0$, and $K_0'$
increases from $-\infty$ to $\infty$. Write the unique maximizer of
$xt-K_0(t)$ as $u_x^{15}$, with $u_x>0$, to remove the fractional powers
in $K_0$. Denote the maximum by $J_0(x)$. Then
\begin{equation}\label{an:explicit_phase}
 \begin{aligned}
 K_0'(u_x^{15})&=x,\qquad u_x>0,\\
 J_0(x)&=x\,u_x^{15}-K_0(u_x^{15})\\
       &=x\,u_x^{15}-\frac{15a}{16}u_x^{16}+\Sigma u_x^8+8b\log u_x-\widehat C.
 \end{aligned}
\end{equation}
The equation $K_0'(u_x^{15})=x$ in \eqref{an:explicit_phase} gives
$u_x\sim x/a$. Evaluating each maximum at the other maximizer gives
\[
 K_0(u_x^{15})-K(u_x^{15})
 \le J(x)-J_0(x)
 \le K_0(t_x)-K(t_x).
\]
At both maximizers $t\sim(x/a)^{15}$, so the bound on $K-K_0$
in \eqref{main:K} gives
\begin{equation}\label{an:phase-comparison}
 |J(x)-J_0(x)|
 \le\max_{t\in\{t_x,u_x^{15}\}}|K(t)-K_0(t)|
 =O\!\left(x^{-15\delta}(\log x)^m\right).
\end{equation}
Since $J(x)-J_0(x)=o(1)$ by \eqref{an:phase-comparison},
the expansion of $J_0(x)$ determines that of $J(x)$ through its constant term.
To expand $J_0(x)$, the equation $K_0'(u_x^{15})=x$ in
\eqref{an:explicit_phase} gives
\begin{equation}\label{an:explicit_saddle_location}
 \begin{aligned}
 u_x&=\frac xa+\frac{8\Sigma}{15a}u_x^{-7}+\frac{8b}{15a}u_x^{-15},\\
 u_x&=\frac xa+\frac{8\Sigma}{15a}(x/a)^{-7}+O(x^{-15}).
 \end{aligned}
\end{equation}
We expand the last line of \eqref{an:explicit_phase} about $u=x/a$,
using \eqref{an:explicit_saddle_location} to evaluate the correction terms.
The derivative of $xu^{15}-(15a/16)u^{16}$ vanishes at $u=x/a$,
so the first two terms together give
\[
 \begin{aligned}
 xu_x^{15}-\frac{15a}{16}u_x^{16}
 &=\frac a{16}(x/a)^{16}-\frac{15a}{2}(x/a)^{14}(u_x-x/a)^2+O(x^{-8})\\
 &=\frac a{16}(x/a)^{16}-\frac{32\Sigma^2}{15a}+O(x^{-8}).
 \end{aligned}
\]
Expanding the third term to first order gives
\[
 \begin{aligned}
 \Sigma u_x^8
 &=\Sigma(x/a)^8+8\Sigma(x/a)^7(u_x-x/a)+O(x^{-8})\\
 &=\Sigma(x/a)^8+\frac{64\Sigma^2}{15a}+O(x^{-8}).
 \end{aligned}
\]
For the fourth term, $(u_x-x/a)/(x/a)=O(x^{-8})$, so
\[
 \begin{aligned}
 8b\log u_x
 &=8b\log(x/a)+8b\,\frac{u_x-x/a}{x/a}+O(x^{-16})\\
 &=8b\log(x/a)+O(x^{-8}).
 \end{aligned}
\]
Adding these three expansions in \eqref{an:explicit_phase} and applying
\eqref{an:phase-comparison} gives
\begin{equation}\label{an:saddle-phase}
 \begin{aligned}
 J(x)={}&\frac a{16}(x/a)^{16}+\Sigma(x/a)^8+8b\log(x/a)
        +\frac{32\Sigma^2}{15a}-\widehat C\\
 &+O\!\left(x^{-15\delta}(\log x)^m+x^{-8}\right).
 \end{aligned}
\end{equation}
Since $e^{K(t_x)-xt_x}=e^{-J(x)}$, the phase estimate
\eqref{an:saddle-phase} determines the exponential factor in
\eqref{an:exact-inversion}.
To estimate the two remaining factors in \eqref{an:exact-inversion},
we use the following bounds on the tilted variance $K''(t_x)$
and the Fourier integral $\Lcal(t_x)$.
\begin{proposition}\label{an:factorization}\label{an:saddle}
As $x\to\infty$,
\begin{align}
 K''(t_x)&=\frac a{15}(x/a)^{-14}\{1+O(x^{-16/3})\},
 \label{an:saddle-variance}\\
 \Lcal(t_x)&=1+O(x^{-16}).\label{an:local_integral_error}
\end{align}
\end{proposition}
In \eqref{an:exact-inversion}, \eqref{an:saddle-variance} gives the
factor $(x/a)^7$, and the logarithmic term in
\eqref{an:saddle-phase} gives $(x/a)^{-8b}$.
Hence the power of $x$ in \eqref{an:density} is $\gamma_\Omega=7-8b$.
The coefficients in \eqref{main:density_constants} and \eqref{main:q}
can be written as
\begin{equation}\label{an:tail_constants}
 c_{16,\Omega}=\frac1{16a^{15}},\qquad c_{8,\Omega}=\frac{\Sigma}{a^8},\qquad
 q=\sqrt{\frac{15}{2\pi a}}\,a^{-\gamma_\Omega}
       \exp\!\left(\widehat C-\frac{32\Sigma^2}{15a}\right).
\end{equation}
Dividing \eqref{an:exact-inversion} by
$q\,x^{\gamma_\Omega}\exp(-c_{16,\Omega}x^{16}-c_{8,\Omega}x^8)$
gives $R(x)$ by \eqref{an:density}.
The three factors below come from the variance \eqref{an:saddle-variance},
the exponent \eqref{an:saddle-phase}, and the integral \eqref{an:local_integral_error}:
\begin{align}
 R(x)
 &=\bigl[1+O(x^{-16/3})\bigr]
   \bigl[1+O(x^{-15\delta}(\log x)^m+x^{-8})\bigr]
   \bigl[1+O(x^{-16})\bigr]\nonumber\\
 &=1+O\!\left(x^{-15\delta}(\log x)^m\right).
   \label{an:Rtail-general}
\end{align}
The remainder in \eqref{an:Rtail-general} follows from
\eqref{main:spatial_rates}, since
\[
 15\delta=
 \begin{cases}
 1/2,&\Omega\text{ polygonal},\\
 8/3,&\Omega\text{ smooth},
 \end{cases}
\]
which is smaller than the other error exponents in both cases.
Evenness gives \eqref{main:R_infinity}, and the exact formula
\eqref{an:density} yields
\begin{equation}\label{main:p_infinity}
 p(x)\sim q|x|^{\gamma_\Omega}e^{-c_{16,\Omega}x^{16}-c_{8,\Omega}x^8},
 \qquad |x|\to\infty.
\end{equation}
All coefficients in this formula are invariant under dilation of the
window. Indeed, $v_{d\Omega}=d^{15/8}v_\Omega$ and
$\Fcal_{d\Omega}(L)=\Fcal_\Omega(dL)$ give
$\widetilde C_{d\Omega}=\widetilde C_\Omega-b_\Omega\log d$ for $d>0$.
The two changes cancel in $\widehat C=\widetilde C+(8b/15)\log v$.

\noindent\textbf{Regularity.}
{For $s>0$ and $|u|\ge\max\{R_0,(2s/c)^{15}\}$, we have
$s|u|\le(c/2)|u|^{16/15}$. Applying \eqref{an:fourier_decay} at $t=0$ gives
\[
 e^{s|u|}|M(iu)|
 \le e^{s|u|-c|u|^{16/15}}
 \le e^{-(c/2)|u|^{16/15}}.
\]}
Since $16/15>1$, integration gives
\begin{equation}\label{an:weighted_fourier}
 \int_\R e^{s|u|}|M(iu)|\dd u<\infty,\qquad s>0.
\end{equation}
The bound $|e^{-iuz}|\le e^{|\Imm z||u|}$ and
\eqref{an:weighted_fourier} make the integral in
\eqref{an:density_fourier} locally uniformly convergent on $\C$.
Hence $p$ is entire. For real $x$ and every integer $j\ge0$,
the inequality $|u|^j\le j!e^{|u|}$ also gives
\begin{equation}\label{an:density_derivatives}
 \begin{aligned}
 p^{(j)}(x)
 &=\frac1{2\pi}\int_\R(-iu)^j e^{-iux}M(iu)\dd u,\\
 \|p^{(j)}\|_\infty
 &\le\frac1{2\pi}\int_\R |u|^j|M(iu)|\dd u<\infty.
 \end{aligned}
\end{equation}

\noindent\textbf{Strict positivity and the origin.}
The tail estimate \eqref{main:p_infinity} gives $p(x)>0$ for
sufficiently large $|x|$. The following proposition
extends this positivity to all $x\in\R$.
\begin{proposition}\label{pos:positive}
The density $p$ is strictly positive on $\R$.
\end{proposition}
By Proposition~\ref{pos:positive} and
\eqref{an:density}, we get $R(x)>0$ for $x\ne0$.
Using the evenness of $p$ and \eqref{an:density_derivatives}, we obtain the Taylor expansion
of $p$. Equation~\eqref{an:density} then yields, as $x\to0$,
\begin{align*}
 p(x)&=p(0)+\frac12p''(0)x^2+O(x^4),\\
 R(x)&=\frac{|x|^{-\gamma_\Omega}}q
       \left[p(0)+\frac12p''(0)x^2+O(x^4)\right].
\end{align*}
This proves \eqref{main:p_origin} and \eqref{main:R_origin}.
Set $j=0,2$ and $x=0$ in \eqref{an:density_derivatives}.
\begin{equation}\label{main:origin_coefficients}
 p(0)=\frac1{2\pi}\int_\R M(iu)\dd u,\qquad
 p''(0)=-\frac1{2\pi}\int_\R u^2M(iu)\dd u.
\end{equation}
At $t=0$, $K'(0)=0$ and $K''(0)=1$. Comparing the integral in \eqref{main:tilted_fourier}
with the first identity in \eqref{main:origin_coefficients}, we obtain
\begin{equation}\label{main:L_origin}
 \Lcal(0)=\frac1{\sqrt{2\pi}}\int_\R M(iu)\dd u
         =\sqrt{2\pi}\,p(0)>0.
\end{equation}
Moreover, $|x|^{\gamma_\Omega}R(x)$ extends to the even entire function
$q^{-1}e^{c_{16,\Omega}z^{16}+c_{8,\Omega}z^8}p(z)$, with value $p(0)/q$ at zero.
For polygons, $\gamma_\Omega\ge19/3$ by \eqref{main:turning}.
For smooth windows, $b_\Omega=1/12$ in \eqref{main:geometric_coefficient},
so $\gamma_\Omega=19/3$. Thus \eqref{main:R_origin} and $p(0)>0$ imply
$R(x)\to+\infty$ as $x\to0$.
\hfill\(\square\)

\begin{proof}[Proof of Theorem~\ref{main:square_density}]
      For the unit square $Q$, the exponent is $\gamma_Q=7-8b_Q=58/9$, since $b_Q=5/72$.
With $|Q|=1$ and $\Per(Q)=4$, the coefficients in \eqref{main:density_constants}
reduce to those in Theorem~\ref{main:square_density}.
The square density and its relative error now follow from
\eqref{an:density} and \eqref{an:Rtail-general}.
\end{proof}

\subsection{Proof of Corollary~\ref{main:hermite_corollary}}
\label{main:proof_hermite}\label{he:section}
Fix $\Omega$ and omit window subscripts. The tail formula
\eqref{main:p_infinity} and the derivative bounds
\eqref{an:density_derivatives} give
\begin{equation}\label{he:density_bounds}
 0\le p(x)\le Ce^{-c|x|^{16}},\qquad
 \|p^{(r)}\|_\infty<\infty\quad(0\le r\le5).
\end{equation}
Use the Gaussian density and Hermite polynomials from
\eqref{he:generating}. Set
\begin{equation}\label{he:functions}
 u(x)=\frac{p(x)}{\sqrt{\varphi(x)}},\qquad
 h_n(x)=\frac{\He_n(x)\sqrt{\varphi(x)}}{\sqrt{n!}},\qquad n\ge0.
\end{equation}
The functions $(h_n)_{n\ge0}$ form an orthonormal basis of $L^2(\R)$.
The tail bound in \eqref{he:density_bounds} gives $u\in L^2(\R)$.
Its inner products with $h_n$ are the required coefficients under this basis:
\begin{equation}\label{he:coefficient_pairing}
 \langle u,h_n\rangle
 =\frac1{\sqrt{n!}}\int_\R p(x)\He_n(x)\dd x
 =\frac{\E\He_n(Y)}{\sqrt{n!}}.
\end{equation}

To obtain the uniform convergence, we prove that the coefficients in \eqref{he:coefficient_pairing} satisfy $|\langle u,h_n\rangle|\le C(n+1/2)^{-2}$ for all $n\ge0$. We first extend the tail bound for $p$ in \eqref{he:density_bounds} to its first four derivatives.
\begin{lemma}\label{he:derivative_decay_input}
For each integer $0\le r\le4$, there are $c_r,C_r>0$ such that
\begin{equation}\label{he:derivative_decay}
 |p^{(r)}(x)|\le C_r e^{-c_r|x|^{16}},\qquad x\in\R.
\end{equation}
\end{lemma}
The following lemma recalls the orthonormality and eigenvalues
of the Hermite functions \citep{Szego1975,Thangavelu1993}
and gives the supremum bound used below.
\begin{lemma}\label{he:oscillator}
The functions $h_n$ in \eqref{he:functions} form an orthonormal basis
of $L^2(\R)$ and satisfy, for $n\ge0$,
\begin{equation}\label{he:oscillator_bounds}
 \left(-\partial_x^2+\frac{x^2}{4}\right)h_n
 =(n+1/2)h_n,\qquad
 \|h_n\|_\infty\le C(n+1)^{1/4}.
\end{equation}
\end{lemma}
To estimate \eqref{he:coefficient_pairing}, write
\begin{equation}\label{he:oscillator_operator}
 \mathscr A=-\partial_x^2+x^2/4.
\end{equation}
By \eqref{he:derivative_decay}, $\mathscr A^2u\in L^2(\R)$.
Integrating the second derivative term by parts twice on $[-R,R]$ gives
\[
 \int_{-R}^R f\,\mathscr A h_n\,\dd x
 =\int_{-R}^R (\mathscr A f)\,h_n\,\dd x
  +\bigl[f'h_n-fh_n'\bigr]_{-R}^R.
\]
For both $f=u$ and $f=\mathscr A u$, by \eqref{he:derivative_decay} and the boundedness of $h_n$ and $h_n'$
$\bigl[f'h_n-fh_n'\bigr]_{-R}^R$ vanishes as $R\to\infty$. Thus,
\begin{equation}\label{he:integration_by_parts}
 \int_{-\infty}^{\infty} f\,\mathscr A h_n\,\dd x
 =\int_{-\infty}^{\infty} (\mathscr A f)\,h_n\,\dd x.
\end{equation}
Then \eqref{he:integration_by_parts}, the eigenvalue equation in \eqref{he:oscillator_bounds}, the Cauchy--Schwarz inequality and $\|h_n\|_2=1$ yield
\begin{equation}\label{he:coefficient_bound}
 \begin{aligned}
 \frac{\E\He_n(Y)}{\sqrt{n!}}
 &=\frac{\langle\mathscr A u,h_n\rangle}{n+1/2}
 =\frac{\langle\mathscr A^2u,h_n\rangle}{(n+1/2)^2},\\
 \frac{|\E\He_n(Y)|}{\sqrt{n!}}
 &\le\frac{\|\mathscr A^2u\|_2}{(n+1/2)^2}
 \le C(n+1)^{-2}.
 \end{aligned}
\end{equation}
Combining \eqref{he:coefficient_bound} with the supremum bound in
\eqref{he:oscillator_bounds} yields
\begin{equation}\label{he:uniform_summability}
 \sum_{n=0}^\infty\frac{|\E\He_n(Y)|}{\sqrt{n!}}\|h_n\|_\infty
 \le C\sum_{n=0}^\infty(n+1)^{-7/4}<\infty.
\end{equation}
By \eqref{he:uniform_summability}, the series
$\sum_{n\ge0}\langle u,h_n\rangle h_n$ converges absolutely and uniformly on $\R$.
Lemma~\ref{he:oscillator} also gives convergence to $u$ in $L^2(\R)$.
The uniform limit therefore agrees with $u$ almost everywhere.
Both functions are continuous, so equality holds at every real $x$:
\begin{equation}\label{he:uniform_criterion}
 u(x)=\sum_{n=0}^\infty\frac{\E\He_n(Y)}{\sqrt{n!}}h_n(x),
 \qquad x\in\R.
\end{equation}
Multiplying \eqref{he:uniform_criterion} by the bounded function
$\sqrt\varphi$ preserves absolute uniform convergence and gives
\[
 p(x)=\sum_{n=0}^\infty
             \frac{\E\He_n(Y)}{n!}\,\varphi(x)\He_n(x).
\]
Since $p$ is even, $\E\He_{2m+1}(Y)=0$.
Keeping only the even indices gives \eqref{he:series}.

\noindent\textbf{The moment formula.}
The generating function \eqref{he:generating} gives
\begin{equation}\label{he:polynomial_formula}
 \He_{2m}(y)=(2m)!\sum_{j=0}^m
 \frac{(-1)^j y^{2m-2j}}{2^jj!(2m-2j)!},\qquad m\ge0.
\end{equation}
Taking expectations in \eqref{he:polynomial_formula} and dividing by
$(2m)!$ proves \eqref{he:coefficients}.
\hfill\(\square\)

\section{Proofs of the results used in Section \ref{main:proof_free_energy}}
\label{technical:section}\label{proof:geometric}\label{sp:section}
\label{ct:section}\label{pg:section}\label{sec:magnetic}\label{sec:smooth}
We prove the six geometric estimates in their order of use.
The auxiliary lemmas are stated within these proofs; their proofs
are collected in Appendix~\ref{app:auxiliary}.

\subsection{Proof of Proposition~\ref{main:flat_positive}}
\label{proof:flat_positive}\label{model:section}
We bound the bulk mean $B$, then use the mean at a straight boundary
to prove that the integrated deficit $r_0$ is positive.
Recall from \eqref{main:flat_profile} and
\eqref{main:flat_deficit_profile} that
\[
 B=\mu_{\R^2}(0),\qquad
 \rho(r)=B-\mu_H(ir),\qquad r_0=\int_0^\infty\rho(r)\dd r.
\]
Here $B$ is the mean density under a unit magnetic field on the whole plane.

\noindent\textbf{Finiteness and positivity of $B$.}
For bounded $D$, the mean density $\mu_D$ is given by \eqref{main:region_source_mean}. To prove that the limits in \eqref{proof:field_truncation}
are finite for $D=H$ and $D=\R^2$, we need a bound independent of the
size of $D$.

Let $D\subset\R^2$ be a bounded Borel set and take the continuum
magnetic field to be $\1_D$.
Since many of the available estimates are stated for the Ising model on
$a\Z^2$, we choose a lattice field whose rescaled, piecewise constant profile
converges to $\1_D$ in $L^1(\R^2)$ as $a\downarrow0$. Write $\E_{D,a}$ for expectation in the full-plane Ising model on $a\Z^2$
at critical coupling with the corresponding lattice field. At site $ai$
this field is
\[
 c_{\rm lat}^{-1}a^{15/8}
 \frac{|D\cap(ai+[0,a)^2)|}{a^2},
\]
where the area ratio is the average of $\1_D$ over the lattice cell.

\begin{lemma}\label{aux:mean_bounds}
The local spin bound is
\begin{equation}\label{sp:local_mean_bound}
 0\le\E_{D,a}[\sigma_i]\le Ca^{1/8},
\end{equation}
with $C$ independent of $D$. More generally, fix a square $S\subset\R^2$ and constants $h_1,\delta>0$.
Suppose the lattice magnetic field takes values in $[0,h_1a^{15/8}]$ inside $S$
and arbitrary nonnegative values outside $S$. At every site $ai\in S$ with
$\operatorname{dist}(ai,\partial S)\ge\delta$, the mean spin lies between
$0$ and $Ca^{1/8}$, where $C$ depends only on $S$, $h_1$, and $\delta$.

For bounded $D$ and sites $i_a\in\Z^2$ with $ai_a\to z$,
\begin{equation}\label{sp:pointwise_mean_limit}
 c_{\rm lat}^{-1}a^{-1/8}\E_{D,a}[\sigma_{i_a}]
 \longrightarrow\mu_D(z)\qquad(a\downarrow0).
\end{equation}
Monotonicity gives
\begin{equation}\label{sp:domain_order}
 D\subset E\quad\Longrightarrow\quad0\le\mu_D\le\mu_E.
\end{equation}
\end{lemma}
Multiplying \eqref{sp:local_mean_bound} by $c_{\rm lat}^{-1}a^{-1/8}$
and applying the pointwise limit \eqref{sp:pointwise_mean_limit} gives
\begin{equation}\label{sp:continuum_mean_bound}
 0\le\mu_D(z)\le c_{\rm lat}^{-1}C,\qquad D\text{ bounded},\quad z\in\R^2.
\end{equation}
The bound is uniform in $D$. For an unbounded $D$,
\eqref{sp:domain_order} therefore gives the finite limit
\begin{equation}\label{sp:domain_limits}
 \mu_{D\cap B_R(0)}(z)\uparrow\mu_D(z)\qquad(R\to\infty).
\end{equation}
Replacing the disks in \eqref{sp:domain_limits} by expanding squares
gives the same limit by \eqref{sp:domain_order}.
For $D=\R^2$, translation invariance makes the
limit constant and equal to $B$. The order \eqref{sp:domain_order}
passes to the limits, so
\begin{equation}\label{sp:finite_bulk}
 0\le\mu_D(z)\le B\le C<\infty.
\end{equation}
For any admissible window $\Omega$, integrate \eqref{sp:finite_bulk}
over $\Omega$ and use \eqref{main:region_source_mean} with $D=\Omega$ to obtain
\begin{equation}\label{sp:bulk_positive}
 B|\Omega|\ge\int_\Omega\mu_\Omega(z)\dd^2z
 =\frac{\E[X_\Omega e^{X_\Omega}]}{\E e^{X_\Omega}}
 =\frac{\E[X_\Omega\sinh X_\Omega]}{\E\cosh X_\Omega}>0.
\end{equation}
The last equality uses spin-flip symmetry, $X_\Omega\overset d=-X_\Omega$.
By \eqref{main:random_variables}, $\Var(X_\Omega)>0$. Since $x\sinh x>0$
for $x\ne0$ and $\cosh x\ge1$, the ratio is strictly positive. Thus $B>0$.

\noindent\textbf{Finiteness of $r_0$.}
To integrate $\rho(r)=B-\mu_H(ir)$, we need to estimate the tail of $\rho(r)$.
For magnetic regions $D$ and $E$, define their symmetric difference
$D\triangle E=(D\setminus E)\cup(E\setminus D)$.
\begin{lemma}\label{aux:domain_comparison}
For a half-plane, a fixed-angle wedge, a polygon, or a dilation
$D=L\Omega$ of a fixed smooth window, the mean has a continuous
representative satisfying
\begin{align}
 |\mu_D(z)-\mu_D(w)|&\le C|z-w|^{1/7},\qquad |z-w|\le1,
 \label{sp:holder}\\
 0\le B-\mu_D(z)&\le Ce^{-c\operatorname{dist}(z,D^c)},
 \qquad z\in D.
 \label{sp:pointwise_screening}
\end{align}
The constants in \eqref{sp:holder} and \eqref{sp:pointwise_screening}
are uniform when the number and directions of polygonal sides are
fixed, and under dilations $L\ge1$ of a fixed smooth window.
If $\overline{B_\delta(z_0)}\subset\operatorname{int}D$ and the field is set
to zero on $B_\delta(z_0)$, the mean $\mu_{D\setminus B_\delta(z_0)}$
is continuous across $\partial B_\delta(z_0)$.

For fixed $D$ and $E$ and almost every $z$,
the change in the mean at $z$ satisfies
\begin{equation}\label{sp:response}
 \begin{aligned}
 |\mu_D(z)-\mu_E(z)|
 &\le\int_{\R^2}|\1_D(w)-\1_E(w)|\,|z-w|^{-1/4}\dd^2w\\
 &=\int_{D\triangle E}|z-w|^{-1/4}\dd^2w,
 \end{aligned}
\end{equation}
whenever the integral is finite. If $D$ and $E$ agree in $B_R(z)$,
with $R\ge2$, the remote comparison is
\begin{equation}\label{sp:remote_bound}
 |\mu_D(z)-\mu_E(z)|\le CR^{-1/8},
\end{equation}
uniformly in the two exterior domains.
If $\mu_D$ and $\mu_E$ are taken to be their continuous representatives,
as in \eqref{sp:holder}, the estimate holds at every such $z$.
\end{lemma}
For $D=H$ and $z=ir$, \eqref{sp:pointwise_screening} gives
\begin{equation}\label{sp:rho_decay}
 0\le\rho(r)\le Ce^{-cr},\qquad
 0\le r_0=\int_0^\infty\rho(r)\dd r\le\frac Cc<\infty.
\end{equation}
By continuity, it suffices to prove $\rho(0)=B-\mu_H(0)>0$.

\noindent\textbf{The contact value.}
For fixed $L$ and $\varepsilon>0$, put
\begin{equation}\label{sp:square_shell}
 S_\varepsilon=(L+\varepsilon)Q\setminus LQ,\qquad
 X_{(L+\varepsilon)Q}=X_{LQ}+X_{S_\varepsilon}.
\end{equation}
\begin{lemma}\label{aux:shell_moments}
Fix $L,\varepsilon>0$ and $s\in[0,1]$, with $S_\varepsilon$ as in \eqref{sp:square_shell}.
For lattice spacing $a>0$, define the magnetization of $D$ by
\[
 X_D^{(a)}=c_{\rm lat}^{-1}a^{15/8}\sum_{i\in\Z^2}
 \frac{|D\cap(ai+[0,a)^2)|}{a^2}\,\sigma_i,
 \qquad D\in\{LQ,(L+\varepsilon)Q,S_\varepsilon\}.
\]
For $k=1,2$,
\[
 \begin{aligned}
 \lim_{a\downarrow0}\E_{0,a}[(X_{S_\varepsilon}^{(a)})^k]
 &=\E[X_{S_\varepsilon}^k],\\
 \lim_{a\downarrow0}\E_{\1_{LQ}+s\1_{S_\varepsilon},a}[(X_{S_\varepsilon}^{(a)})^k]
 &=\frac{\E[X_{S_\varepsilon}^k e^{X_{LQ}+sX_{S_\varepsilon}}]}
         {\E e^{X_{LQ}+sX_{S_\varepsilon}}}.
 \end{aligned}
\]
\end{lemma}
\begin{proof}
{Fix $L,\varepsilon>0$.
We first prove that
\[
 (X_{LQ}^{(a)},X_{(L+\varepsilon)Q}^{(a)})
 \Longrightarrow (X_{LQ},X_{(L+\varepsilon)Q})
 \qquad (a\downarrow0).
\]

To apply the field convergence theorem of \citet{CGN1}, we introduce notation
for the lattice magnetization field and its action on test functions.
For $a>0$, let $\sigma_i\in\{-1,1\}$ be the spin at $ai\in a\Z^2$ under the
critical zero-field law, and let $\delta_{ai}$ be the unit point mass at $ai$.
With the normalization in \eqref{main:lattice_limit}, define the lattice
magnetization field $\Phi_a$ as the locally finite random signed measure
\[
 \Phi_a:=c_{\rm lat}^{-1}a^{15/8}\sum_{i\in\Z^2}\sigma_i\,\delta_{ai}.
\]
For any bounded, compactly supported Borel function $f$, write
\[
 \Phi_a(f):=\int_{\R^2}f(z)\,\Phi_a(\dd z)
 =c_{\rm lat}^{-1}a^{15/8}\sum_{i\in\Z^2}f(ai)\sigma_i .
\]
Write $\Phi$ for the limiting random distribution as $a\downarrow0$.
For either square $D$, $\Phi_a(\1_D)$ counts the spin at $ai$ with weight
$\1_D(ai)$, whereas $X_D^{(a)}$ uses the fraction
$|D\cap(ai+[0,a)^2)|/a^2$ of the cell covered by $D$. The weights agree
except on the $O_D(a^{-1})$ cells meeting $\partial D$, where they differ
by at most one. Since $|\sigma_i|=1$,
\[
 |X_D^{(a)}-\Phi_a(\1_D)|\le C_D a^{15/8}a^{-1}=C_D a^{7/8}.
\]
It therefore suffices to prove joint convergence for the two square indicators
evaluated at lattice sites.

For either square $D$ and $0<\delta<L/2$, choose $f_\delta\in C_c^\infty(D)$
with $0\le f_\delta\le1$ and $f_\delta=1$ at points of $D$ at distance
at least $\delta$ from $\partial D$. In the sums below, $R$ ranges over
the four closed rectangular strips of width $\delta$ along the inner sides
of $D$. Then $0\le\1_D-f_\delta\le\sum_R\1_R$ at every lattice site.
Expanding the square and using $\E_{0,a}[\sigma_i\sigma_j]\ge0$ bounds
the second moment of the cutoff error by that of the sum over the strips.
The triangle inequality in $L^2$ gives
\[
 \bigl(\E_{0,a}|\Phi_a(\1_D)-\Phi_a(f_\delta)|^2\bigr)^{1/2}
 \le \sum_R \bigl(\E_{0,a}|\Phi_a(\1_R)|^2\bigr)^{1/2}.
\]
For fixed $\delta$, each $R$ is a rectangle, so the variance limit
in \eqref{main:lattice_limit}--\eqref{main:random_variables} applies.
Indeed, with $n=\lfloor a^{-1}\rfloor$, the sums over $a^{-1}R$ and $nR$
differ only at $O_{D,\delta}(a^{-1})$ sites along the boundary, and $an\to1$.
Including the boundary sites likewise changes the normalized sum by only
$O_{D,\delta}(a^{7/8})$.
Since the zero-field spins have mean zero, it follows that
\[
 \limsup_{a\downarrow0}
 \bigl(\E_{0,a}|\Phi_a(\1_D)-\Phi_a(f_\delta)|^2\bigr)^{1/2}
 \le \sum_R
 \left(\iint_{R\times R}|z-w|^{-1/4}\dd^2z\,\dd^2w\right)^{1/2}.
\]
The positive continuum covariance kernel gives the same bound for
$\bigl(\E|X_D-\Phi(f_\delta)|^2\bigr)^{1/2}$. The area of each strip
tends to zero with $\delta$, and the kernel is integrable on $D\times D$.
Thus all four integrals tend to zero as $\delta\downarrow0$.

For fixed $\delta$, evaluation on the two smooth cutoffs, one for each
square, is a continuous map from distributions to $\R^2$. Hence the field
convergence in \citet[Theorem~1.2]{CGN1} gives joint convergence of the
two cutoff magnetizations. In any bounded Lipschitz test
of the resulting vector, the error from restoring the indicators is
bounded by the Lipschitz constant times the sum of the two $L^2$ errors.
Letting first $a\downarrow0$ and then $\delta\downarrow0$ proves the
claimed joint convergence. Applying the continuous map
$(u,v)\mapsto(u,v-u)$ now gives
\[
 (X_{LQ}^{(a)},X_{S_\varepsilon}^{(a)})
 \Longrightarrow (X_{LQ},X_{S_\varepsilon}).
\]}
{For $k=0,1,2$, the lattice shell identity gives
\[
 |X_{S_\varepsilon}^{(a)}|^{2k}
 \bigl(1+e^{2X_{LQ}^{(a)}+2sX_{S_\varepsilon}^{(a)}}\bigr)
 \le C\bigl(e^{4|X_{LQ}^{(a)}|}+e^{4|X_{(L+\varepsilon)Q}^{(a)}|}\bigr).
\]}
The right-hand side has uniformly bounded lattice expectations
\citep[Proposition~3.5]{CGN1}. Joint convergence and uniform integrability give
\[
 \E_{0,a}\!\left[(X_{S_\varepsilon}^{(a)})^k e^{X_{LQ}^{(a)}+sX_{S_\varepsilon}^{(a)}}\right]
 \longrightarrow \E\!\left[X_{S_\varepsilon}^{k}e^{X_{LQ}+sX_{S_\varepsilon}}\right],
 \qquad k=0,1,2,
\]
and likewise with the exponential omitted. For $k=1,2$,
\[
 \begin{aligned}
 \E_{\1_{LQ}+s\1_{S_\varepsilon},a}[(X_{S_\varepsilon}^{(a)})^k]
 &=\frac{\E_{0,a}[(X_{S_\varepsilon}^{(a)})^k e^{X_{LQ}^{(a)}+sX_{S_\varepsilon}^{(a)}}]}
        {\E_{0,a}[e^{X_{LQ}^{(a)}+sX_{S_\varepsilon}^{(a)}}]}\\
 &\xrightarrow[a\downarrow0]{}
 \frac{\E[X_{S_\varepsilon}^k e^{X_{LQ}+sX_{S_\varepsilon}}]}
      {\E[e^{X_{LQ}+sX_{S_\varepsilon}}]}.
 \end{aligned}\qedhere
\]
\end{proof}
Differentiate $\log\E e^{X_{LQ}+sX_{S_\varepsilon}}$ using
\eqref{proof:general_source_mean} with $f=\1_{LQ}+s\1_{S_\varepsilon}$. At
$s=0$ the first derivative is the mean of $X_{S_\varepsilon}$ under
$\1_{LQ}$, and the second derivative at $s$ is its variance under $f$.
\[
 \begin{aligned}
 \left.\frac{\dd}{\dd s}\log\E e^{X_{LQ}+sX_{S_\varepsilon}}\right|_{s=0}
 &=\frac{\E[X_{S_\varepsilon}e^{X_{LQ}}]}{\E e^{X_{LQ}}}
 =\int_{S_\varepsilon}\mu_{LQ}(z)\dd^2z,\\
 \frac{\dd^2}{\dd s^2}\log\E e^{X_{LQ}+sX_{S_\varepsilon}}
 &=\Var_{\1_{LQ}+s\1_{S_\varepsilon}}(X_{S_\varepsilon}),\qquad 0\le s\le1.
 \end{aligned}
\]
Furthermore, we bound this second derivative by the zero-field variance of $X_{S_\varepsilon}$.
\[
 \begin{aligned}
 \Var_{\1_{LQ}+s\1_{S_\varepsilon}}(X_{S_\varepsilon})
 &=\lim_{a\downarrow0}\Var_{\1_{LQ}+s\1_{S_\varepsilon},a}\!\left(
 c_{\rm lat}^{-1}a^{15/8}\sum_{i\in\Z^2}
 \frac{|S_\varepsilon\cap(ai+[0,a)^2)|}{a^2}\,\sigma_i\right)\\
 &\overset{\rm GHS}{\le}\lim_{a\downarrow0}\Var_{0,a}\!\left(
 c_{\rm lat}^{-1}a^{15/8}\sum_{i\in\Z^2}
 \frac{|S_\varepsilon\cap(ai+[0,a)^2)|}{a^2}\,\sigma_i\right)\\
 &=\Var(X_{S_\varepsilon}).
 \end{aligned}
\]
Here the lattice Griffiths--Hurst--Sherman (GHS) variance bound follows by integrating
the three-spin inequality \citep[Theorem~2, equations~(2.8) and~(2.10)]{GHS1970}
along the field from zero to $\1_{LQ}+s\1_{S_\varepsilon}$.
Lemma~\ref{aux:shell_moments} gives the first and last equalities.
Using \eqref{main:random_variables} with $\Omega=S_\varepsilon$ we obtain
\begin{equation}\label{sp:shell_variance}
 \begin{aligned}
 0\le G''(s)
 &=\Var_{\1_{LQ}+s\1_{S_\varepsilon}}(X_{S_\varepsilon})\\
 &\le\Var(X_{S_\varepsilon})
 =\iint_{S_\varepsilon^2}|z-w|^{-1/4}\dd^2z\dd^2w .
 \end{aligned}
\end{equation}
{For each $z\in\R^2$, choose the disk $B_R(z)$ centered at $z$
with the same area as $S_\varepsilon$, so $R=\sqrt{|S_\varepsilon|/\pi}$.
Since $|z-w|^{-1/4}$ decreases with distance from $z$,
\[
 \int_{S_\varepsilon}|z-w|^{-1/4}\dd^2w
 \le \int_{B_R(z)}|z-w|^{-1/4}\dd^2w .
\]
Using polar coordinates about $z$, we have
\[
 \int_{B_R(z)}|z-w|^{-1/4}\dd^2w
 =2\pi\int_0^R r^{-1/4}r\,\dd r
 =\frac{8\pi}{7}R^{7/4}
 =\frac{8\pi}{7}\left(\frac{|S_\varepsilon|}{\pi}\right)^{7/8}.
\]}
By Taylor's formula and \eqref{sp:shell_variance}, it follows that
\begin{equation}\label{sp:shell_remainder}
 \begin{aligned}
 0\le{}&\Fcal_Q(L+\varepsilon)-\Fcal_Q(L)
       -\int_{S_\varepsilon}\mu_{LQ}(z)\dd^2z\\
 ={}&\int_0^1(1-s)G''(s)\dd s\\
 \le{}&\frac12\iint_{S_\varepsilon^2}|z-w|^{-1/4}\dd^2z\dd^2w
 \le C|S_\varepsilon|^{15/8}=o(\varepsilon).
 \end{aligned}
\end{equation}
By the upper bound in \eqref{sp:finite_bulk}, and the continuity in
\eqref{sp:holder}, we have
\begin{equation}\label{sp:square_boundary_limit}
 \begin{aligned}
 \lim_{\varepsilon\downarrow0}\frac1\varepsilon
       \int_{S_\varepsilon}\mu_{LQ}(z)\dd^2z
 &=\int_0^L\mu_{LQ}(L+iy)\dd y
   +\int_0^L\mu_{LQ}(x+iL)\dd x\\
 &=2\int_0^L\mu_{LQ}(L+iy)\dd y.
 \end{aligned}
\end{equation}
Equations~\eqref{sp:shell_remainder} and
\eqref{sp:square_boundary_limit} yield
\[
 \Fcal_Q'(L)=2\int_0^L\mu_{LQ}(L+iy)\dd y .
\]
Combining this identity with \eqref{model:free_energy_mean} gives
\begin{equation}\label{sp:shape_ward}
 2\int_0^L\mu_{LQ}(L+iy)\dd y
 =\frac{15}{8L}\int_{LQ}\mu_{LQ}(z)\dd^2z.
\end{equation}
Dividing \eqref{sp:shape_ward} by $2L$ expresses the side average in
terms of the bulk deficit:
\begin{equation}\label{sp:square_side_average}
 \frac1L\int_0^L\mu_{LQ}(L+iy)\dd y
 =\frac{15}{16}\left\{B-\frac1{L^2}
               \int_{LQ}[B-\mu_{LQ}(z)]\dd^2z\right\}.
\end{equation}

To estimate the area average in \eqref{sp:square_side_average},
we integrate over $LQ=(0,L)^2$ according to the distance from its boundary.
For $0<r<L/2$, the points at distance $r$ from $\partial(LQ)$ form the
boundary of the inner square $[r,L-r]^2$, whose perimeter is $4(L-2r)$.
On this inner boundary, \eqref{sp:pointwise_screening} bounds the
magnetization deficit $B-\mu_{LQ}(z)$ by $Ce^{-cr}$.
Integrating from the outer boundary to the center, we obtain
\begin{equation}\label{sp:square_bulk_error}
 0\le\frac1{L^2}\int_{LQ}[B-\mu_{LQ}(z)]\dd^2z
 {\begin{aligned}[t]
 &\le \frac{C}{L^2}\int_0^{L/2}4(L-2r)e^{-cr}\dd r\le \frac{4C}{L}\int_0^\infty e^{-cr}\dd r=\frac{4C}{cL}.
 \end{aligned}}
\end{equation}
{Thus the area average of $\mu_{LQ}$ converges to $B$ with error $O(L^{-1})$. }
The bound \eqref{sp:remote_bound} for
$0\le\mu_{LQ},\mu_H\le B$ yield
\begin{equation}\label{sp:square_side_error}
 \left|\frac1L\int_0^L\mu_{LQ}(L+iy)\dd y-\mu_H(0)\right|
 \le\frac CL\int_0^L
       \min\{1,\min(y,L-y)^{-1/8}\}\dd y
 =O(L^{-1/8}).
\end{equation}
Substituting \eqref{sp:square_bulk_error} and
\eqref{sp:square_side_error} into \eqref{sp:square_side_average},
then letting $L\to\infty$, proves
\begin{equation}\label{sp:contact_value}
 \mu_H(0)=\frac{15B}{16},\qquad \rho(0)=\frac B{16}>0.
\end{equation}
By continuity, $\rho$ is positive on an interval $[0,\varepsilon]$.
Since $\rho\ge0$ everywhere, \eqref{sp:rho_decay} now gives
$0<r_0<\infty$ and completes the proof.
\hfill\(\square\)

\subsection{Proof of Lemma~\ref{main:boundary_comparison}}
\label{proof:boundary_comparison}
Take the continuous representatives of the means given by \eqref{sp:holder}.
For $D=L\Omega$ and $z\in D$, we have
$\operatorname{dist}(z,D^c)=\operatorname{dist}(z,\partial D)$.
Thus \eqref{sp:pointwise_screening} gives \eqref{main:boundary_decay}
with constants uniform in $L\ge1$.

To prove the half-plane limit \eqref{main:boundary_local_limit}, fix a depth
$r>0$ and a boundary point $\zeta(s)$, on an open side if $\Omega$ is a polygon.
Choose a rotation $U$ taking the inward normal $n(s)$ to $i$.
Write $D_L$ for the window in these coordinates. Translation and rotation covariance give
\begin{equation}\label{sp:aligned_window}
 D_L=UL(\Omega-\zeta(s)),\qquad
 \mu_{L\Omega}(L\zeta(s)+rn(s))=\mu_{D_L}(ir).
\end{equation}
The tangent half-plane is $H=\{u+iv:v>0\}$, so it suffices to show
$\mu_{D_L}(ir)\to\mu_H(ir)$. Fix $R\ge2(1+r)$, write
$B_{2R}=B_{2R}(0)$, and set
\begin{equation}\label{sp:intermediate_region}
 \widetilde D=(D_L\cap B_{2R})\cup(H\setminus B_{2R}).
\end{equation}
By construction, the two symmetric differences satisfy
\[
 D_L\triangle\widetilde D=(D_L\triangle H)\setminus B_{2R},\qquad
 \widetilde D\triangle H=(D_L\triangle H)\cap B_{2R}=:A_{L,R}.
\]
For $z\in B_{1/2}(ir)$, we have $|z|+R<r+1/2+R<2R$,
so $D_L$ and $\widetilde D$ agree throughout $B_R(z)$.
Applying \eqref{sp:remote_bound} to this pair and \eqref{sp:response}
to $\widetilde D,H$ gives, for almost every such $z$,
\begin{equation}\label{sp:split_mean_difference}
 \begin{aligned}
 |\mu_{D_L}(z)-\mu_H(z)|
 &\le |\mu_{D_L}(z)-\mu_{\widetilde D}(z)|
       +|\mu_{\widetilde D}(z)-\mu_H(z)|\\
 &\le CR^{-1/8}
       +\int_{A_{L,R}}|z-w|^{-1/4}\dd^2w.
 \end{aligned}
\end{equation}
Choose $b$ so that the disk $B_b(z)$ has area $\pi b^2=|A_{L,R}|$.
Since the kernel decreases with distance from $z$, integration over this disk gives
\[
 \begin{aligned}
 \int_{A_{L,R}}|z-w|^{-1/4}\dd^2w
 &\le\int_{B_b(z)}|z-w|^{-1/4}\dd^2w\\
 &=2\pi\int_0^b t^{3/4}\dd t
 =\frac{8\pi}{7}\left(\frac{|A_{L,R}|}{\pi}\right)^{7/8}.
 \end{aligned}
\]
This bound is independent of $z$. Let $z\to ir$ through points where
\eqref{sp:split_mean_difference} holds. By continuity of $\mu_{D_L}$
and $\mu_H$, we obtain
\begin{equation}\label{sp:half_plane_comparison}
 |\mu_{D_L}(ir)-\mu_H(ir)|
 \le CR^{-1/8}+C|A_{L,R}|^{7/8}.
\end{equation}

Keep $R$ fixed. Near the origin, $U(\Omega-\zeta(s))$ lies above a
graph $v=g(u)$ with $g(0)=g'(0)=0$. For sufficiently large $L$, the
boundary of $D_L$ in $B_{2R}$ is therefore the graph $v=Lg(u/L)$.
On an open polygonal side, $g$ vanishes near the origin, so $|A_{L,R}|=0$
for all such $L$. For a smooth boundary, boundedness of $g''$
and Taylor's formula give $|Lg(u/L)|\le Cu^2/L$ for $|u|\le2R$.
The vertical section of $A_{L,R}$ at $u$ lies between $v=0$ and
$v=Lg(u/L)$, so
\begin{equation}\label{sp:local_area_error}
 \begin{aligned}
 |A_{L,R}|
 &\le\int_{-2R}^{2R}|Lg(u/L)|\dd u\\
 &\le\frac CL\int_{-2R}^{2R}u^2\dd u
 \le\frac{CR^3}{L}.
 \end{aligned}
\end{equation}
In both cases $|A_{L,R}|\to0$ as $L\to\infty$ at fixed $R$.
Taking the upper limit in \eqref{sp:half_plane_comparison} gives
\begin{equation}\label{sp:half_plane_limit_error}
 \limsup_{L\to\infty}|\mu_{D_L}(ir)-\mu_H(ir)|\le CR^{-1/8}.
\end{equation}
The constant in the remote comparison is independent of $R$.
Letting $R\to\infty$ in \eqref{sp:half_plane_limit_error} gives
$\mu_{D_L}(ir)\to\mu_H(ir)$, which proves \eqref{main:boundary_local_limit}
by \eqref{sp:aligned_window}.
\hfill\(\square\)

\subsection{Proof of Proposition~\ref{pg:polygon_comparison}}
\label{proof:polygon_comparison}
We first prove the vertex estimate \eqref{pg:vertex_comparison} and then the side estimate \eqref{pg:side_comparison}.
Fix the polygon $\Omega$ and take $4\le T\le c_0L$ in
\eqref{pg:vertex_partition}. Choose $c_0>0$ small enough that the disks
$B_{2c_0L}(L\zeta_j)$ are disjoint and each meets only the two sides
incident to its vertex. Write
\[
 U_T=L\Omega\setminus\bigcup_{j=1}^N B_T(L\zeta_j)
\]
for the part of the polygon outside the vertex disks in
Figure~\ref{fig:polygon_corners}(a). Constants may depend on $\Omega$.

\noindent\textbf{The vertex comparison.}
Translate
$L\zeta_j$ to the origin and rotate the polygon so that its two sides at this vertex
lie on the rays $\arg w=0$ and $\arg w=\theta_j$ that bound $W_{\theta_j}$ in \eqref{main:wedge_domain}.
Convexity puts the polygon inside this wedge, and the choice of $c_0$ gives
\[
 L\Omega\subset W_{\theta_j},\qquad
 L\Omega\cap B_{2c_0L}=W_{\theta_j}\cap B_{2c_0L}.
\]
For $w\in W_{\theta_j}\cap B_T$, the fields agree on
$B_{c_0L}(w)\subset B_{2c_0L}$. The remote comparison
\eqref{sp:remote_bound} bounds the difference of their means by $CL^{-1/8}$.
The distance $r$ from $w$ to the wedge boundary is at most $|w|\le T$.
The distance from $w$ to any side of $L\Omega$
other than the two meeting at $L\zeta_j$ is at least $2c_0L-|w|\ge T$,
so $r=\operatorname{dist}(w,\partial(L\Omega))$.
Domain order \eqref{sp:domain_order} and screening \eqref{sp:pointwise_screening}
therefore give, for some $\kappa>0$,
\[
 0\le\mu_{W_{\theta_j}}(w)-\mu_{L\Omega}(w)
 \le\min\{CL^{-1/8},B-\mu_{L\Omega}(w)\}
 \le C\min\{L^{-1/8},e^{-\kappa r}\}.
\]
Inside $B_T$, each level set of $r$ consists of at most two segments
parallel to the wedge sides, with total length at most $4T$.
Since $|\nabla r|=1$ almost everywhere, the coarea formula
{yields
\[
 \begin{aligned}
 &\int_{W_{\theta_j}\cap B_T}\min\{L^{-1/8},e^{-\kappa r(w)}\}\,\dd^2w\\
 &\quad=\int_0^\infty \min\{L^{-1/8},e^{-\kappa t}\}\,
   \operatorname{length}\{w\in W_{\theta_j}\cap B_T:r(w)=t\}\,\dd t\\
 &\quad\le 4T\int_0^\infty \min\{L^{-1/8},e^{-\kappa t}\}\,\dd t.
 \end{aligned}
\]}
Splitting at
$r_*=(\log L)/(8\kappa)$, where the two bounds agree, gives
\[
 \int_0^\infty\min\{L^{-1/8},e^{-\kappa r}\}\dd r
 =r_*L^{-1/8}+\kappa^{-1}e^{-\kappa r_*}
 =L^{-1/8}\left(\frac{\log L}{8\kappa}+\frac1\kappa\right).
\]
The integration regions in the vertex comparison coincide after translation
and rotation. Integrating the difference of the means yields
\begin{equation}\label{pg:vertex_error_integral}
 \begin{aligned}
 0\le{}&\int_{L\Omega\cap B_T(L\zeta_j)}[B-\mu_{L\Omega}(w)]\dd^2w
       -\int_{W_{\theta_j}\cap B_T}[B-\mu_{W_{\theta_j}}(w)]\dd^2w\\
 \le{}&CT\int_0^\infty\min\{L^{-1/8},e^{-\kappa r}\}\dd r
 \le CTL^{-1/8}\log L.
 \end{aligned}
\end{equation}
This proves \eqref{pg:vertex_comparison}.

\noindent\textbf{The side comparison.}
Set $\zeta_{N+1}=\zeta_1$.
For $j=1,\ldots,N$, write $e=[\zeta_j,\zeta_{j+1}]$ and let
$H_e\supset L\Omega$ be the supporting half-plane along $Le$.
Translate and rotate $H_e$ onto $H$, placing $w$ on the imaginary axis.
Then by \eqref{main:flat_deficit_profile},
\begin{equation}\label{pg:side_profile}
 r_e(w)=\operatorname{dist}(w,\partial H_e),\qquad
 B-\mu_{H_e}(w)=\rho(r_e(w)),\qquad w\in L\Omega.
\end{equation}
In the integral for $I$ in
\eqref{pg:vertex_partition}, adding and subtracting $\sum_e\rho(r_e(w))$ yields
\[
 \begin{aligned}
 I={}&\left[\int_{U_T}\sum_e\rho(r_e(w))\dd^2w
             -r_0\{L\Per(\Omega)-2NT\}\right]\\
    &+\int_{U_T}\left[B-\mu_{L\Omega}(w)-\sum_e\rho(r_e(w))\right]\dd^2w:=I_1+I_2.
 \end{aligned}
\]
\par\noindent
Since $U_T=L\Omega\setminus\bigcup_{j=1}^N B_T(L\zeta_j)$ and the vertex disks are disjoint,
the integral in $I_1$ can be written as
\[
 \int_{U_T}\sum_e\rho(r_e(w))\,\dd^2w
 =\int_{L\Omega}\sum_e\rho(r_e(w))\,\dd^2w
 -\sum_{j=1}^N\int_{L\Omega\cap B_T(L\zeta_j)}\sum_e\rho(r_e(w))\,\dd^2w.
\]
We retain the endpoint contributions in both integrals on the right, since they cancel
in the difference. By \eqref{sp:rho_decay}, $0\le \rho(r)\le Ce^{-cr}$ and
$r_0=\int_0^\infty\rho(r)\dd r$. In particular,
\begin{equation}\label{pg:first_flat_moment}
 m_1=\int_0^\infty r\rho(r)\dd r<\infty.
\end{equation}
\par\noindent\textbf{Integral over the polygon.}
For $e=[\zeta_j,\zeta_{j+1}]$, place $Le=[0,L|e|]\times\{0\}$ and write $w=(x,r)$,
with $r$ measured inward. Let $\theta_j$ be the interior angle at $\zeta_j$, with cyclic
indices. For $0<r\le c_0L$, after decreasing $c_0$, the slice between the two adjacent sides is given by
\[
 r\cot\theta_j\le x\le L|e|-r\cot\theta_{j+1}.
\]
\par\noindent
An obtuse endpoint angle has negative cotangent, so the slice extends past that endpoint.
For $r>c_0L$, the slice has length at most $L\operatorname{diam}(\Omega)$.
Extending the linear expression for its length to all depths therefore costs at most
$C\int_{c_0L}^\infty(L+r)\rho(r)\dd r=O(e^{-cL})$. Thus
\begin{equation}\label{pg:flat_integral}
 \begin{aligned}
 \int_{L\Omega}\rho(r_e(w))\dd^2w
 &=\int_0^\infty[L|e|-r(\cot\theta_j+\cot\theta_{j+1})]\rho(r)\dd r
   +O(e^{-cL})\\
 &=L|e|r_0-m_1(\cot\theta_j+\cot\theta_{j+1})+O(e^{-cL}).
 \end{aligned}
\end{equation}

\par\noindent\textbf{Integral in a vertex disk.}
Place the vertex at $0$ and one of its sides on the positive real axis, as in Figure~\ref{fig:polygon_corners}(b). Inside $B_T$
the polygon agrees with the wedge $W_\theta$ of interior angle $\theta$.
Write $w=x+ir$, so the profile of this side is $\rho(r)$. Set $h_\theta=(T/2)\sin\theta$
and split the integral at this height to obtain
\begin{equation}\label{pg:sector_height_split}
 \begin{aligned}
 \int_{W_\theta\cap B_T}\rho(\Imm w)\,\dd^2w
 &=\int_{W_\theta\cap B_T\cap\{\Imm w>h_\theta\}}\rho(\Imm w)\,\dd^2w\\
 &\quad+\int_{W_\theta\cap B_T\cap\{0<\Imm w\le h_\theta\}}\rho(\Imm w)\,\dd^2w.
 \end{aligned}
\end{equation}
\par\noindent
Above $h_\theta$ every slice has length at most $2T$. Since $h_\theta/T>0$ is fixed, \eqref{sp:rho_decay} implies
\begin{equation}\label{pg:sector_tail_bound}
 0\le\int_{W_\theta\cap B_T\cap\{\Imm w>h_\theta\}}\rho(\Imm w)\,\dd^2w
 \le 2T\int_{h_\theta}^\infty\rho(r)\,\dd r
 \le CT e^{-c h_\theta}=o(T^{-1}).
\end{equation}
\par\noindent
For $0<r\le h_\theta$, the point $(r/\sin\theta)e^{i\theta}=r\cot\theta+ir$ on the other side is at distance
$r/\sin\theta\le T/2$ from the vertex. The slice therefore runs from $x=r\cot\theta$
to $x=\sqrt{T^2-r^2}$, and
\begin{equation}\label{pg:sector_horizontal_slice}
 \begin{aligned}
 \int_{W_\theta\cap B_T\cap\{0<\Imm w\le h_\theta\}}\rho(\Imm w)\,\dd^2w
 &=\int_0^{h_\theta}\int_{r\cot\theta}^{\sqrt{T^2-r^2}}\rho(r)\,\dd x\,\dd r\\
 &=\int_0^{h_\theta}(\sqrt{T^2-r^2}-r\cot\theta)\rho(r)\,\dd r.
 \end{aligned}
\end{equation}
\par\noindent
To evaluate \eqref{pg:sector_horizontal_slice}, replace the circular endpoint by $T$ and then extend
the integral to infinity. By \eqref{sp:rho_decay} the respective errors satisfy
\begin{gather}
 0\le\int_0^{h_\theta}(T-\sqrt{T^2-r^2})\rho(r)\dd r
 =\int_0^{h_\theta}\frac{r^2\rho(r)}{T+\sqrt{T^2-r^2}}\dd r
 \le\frac1T\int_0^\infty r^2\rho(r)\dd r=O(T^{-1}),\label{pg:sector_arc_error}\\
 \left|\int_{h_\theta}^\infty(T-r\cot\theta)\rho(r)\,\dd r\right|
 \le C_\theta\int_{h_\theta}^\infty(T+r)e^{-cr}\,\dd r
 =O_\theta(Te^{-ch_\theta})=o(T^{-1}).\label{pg:linear_profile_tail_bound}
\end{gather}
\par\noindent
Substituting \eqref{pg:sector_arc_error} and \eqref{pg:linear_profile_tail_bound} in \eqref{pg:sector_horizontal_slice} and using \eqref{sp:rho_decay} and \eqref{pg:first_flat_moment}, we obtain
\begin{equation}\label{pg:sector_linear_extension}
 \begin{aligned}
 \int_{W_\theta\cap B_T\cap\{0<\Imm w\le h_\theta\}}\rho(\Imm w)\,\dd^2w
 &=\int_0^\infty(T-r\cot\theta)\rho(r)\,\dd r+O(T^{-1})\\
 &=Tr_0-m_1\cot\theta+O(T^{-1}).
 \end{aligned}
\end{equation}
\par\noindent
Combining the two parts \eqref{pg:sector_tail_bound} and \eqref{pg:sector_linear_extension} of \eqref{pg:sector_height_split}, we conclude that
\begin{align}\label{pg:flat_sector}
 \int_{W_\theta\cap B_T}\rho(\Imm w)\dd^2w
 &=o(T^{-1})+\bigl[Tr_0-m_1\cot\theta+O(T^{-1})\bigr]\nonumber\\
 &=Tr_0-m_1\cot\theta+O(T^{-1}).
\end{align}
\par\noindent
By symmetry, \eqref{pg:flat_sector} applies to both sides meeting at $L\zeta_j$, so
\[
 \sum_{e:\,\zeta_j\in e}\int_{L\Omega\cap B_T(L\zeta_j)}\rho(r_e(w))\,\dd^2w
 =2Tr_0-2m_1\cot\theta_j+O(T^{-1}).
\]
\par\noindent
For any other side $e$, the vertex $\zeta_j$ has positive distance from the line
through $e$. Choosing $c_0$ small enough for all such pairs, we have, for
$w\in L\Omega\cap B_T(L\zeta_j)$,
\[
 r_e(w)\ge r_e(L\zeta_j)-T\ge 2c_0L-T\ge c_0L.
\]
By \eqref{sp:rho_decay} and $T\le c_0L$, for some $c'>0$,
\[
 0\le\int_{L\Omega\cap B_T(L\zeta_j)}\rho(r_e(w))\,\dd^2w
 \le C\pi T^2 e^{-cc_0L}=O(e^{-c'L}).
\]
\par\noindent\textbf{Subtracting the vertex disks.}
Sum \eqref{pg:flat_integral} over the sides. Each vertex is an endpoint of two sides, so
$\sum_{j=1}^N(\cot\theta_j+\cot\theta_{j+1})=2\sum_{j=1}^N\cot\theta_j$, where $\theta_{N+1}=\theta_1$. Thus
\begin{equation}\label{pg:whole_polygon_profiles}
 \int_{L\Omega}\sum_e\rho(r_e(w))\dd^2w
 =r_0L\Per(\Omega)-2m_1\sum_{j=1}^N\cot\theta_j+O(e^{-cL}).
\end{equation}
\par\noindent
Summing the two contributions from \eqref{pg:flat_sector} at each vertex and the
$O(e^{-c'L})$ contributions of the remaining sides, we obtain
\begin{equation}\label{pg:flat_endpoint_corrections}
 \sum_{j=1}^N\int_{L\Omega\cap B_T(L\zeta_j)}\sum_e\rho(r_e(w))\dd^2w
 =2NTr_0-2m_1\sum_{j=1}^N\cot\theta_j+O(T^{-1})+O(e^{-cL}).
\end{equation}
\par\noindent
Subtract \eqref{pg:flat_endpoint_corrections} from \eqref{pg:whole_polygon_profiles}. The common term
$-2m_1\sum_{j=1}^N\cot\theta_j$ cancels, and $e^{-cL}=O(T^{-1})$ for $T\le c_0L$. Consequently,
\begin{equation}\label{pg:flat_outside_vertices}
 \int_{U_T}\sum_e\rho(r_e(w))\dd^2w
 =r_0\{L\Per(\Omega)-2NT\}+O(T^{-1}).
\end{equation}
\par\noindent
By the definition of $I_1$, \eqref{pg:flat_outside_vertices} proves
\begin{equation}\label{pg:first_side_error}
 I_1=O(T^{-1}).
\end{equation}

It remains to estimate
\[
 I_2=\int_{U_T}\left[B-\mu_{L\Omega}(w)-\sum_{e'}\rho(r_{e'}(w))\right]\,\dd^2w.
\]
For $w\in U_T$, choose a side $e=[\zeta_j,\zeta_{j+1}]$ attaining the minimum
\[
 r=r_e(w)=\min_{e'}r_{e'}(w).
\]
If another side $e'\ne e$ attains the minimum, then $r_{e'}(w)=r_e(w)$.
By \eqref{pg:side_profile}, for each pair of sides this equality holds on at most two lines.
Since there are finitely many pairs of sides, these points form a set of area zero and contribute nothing to the integral defining $I_2$. Recall that $H_e$ in \eqref{pg:side_profile} is the half-plane
bounded by the line through $Le$ and containing $L\Omega$.
Let $p$ be the orthogonal projection of $w$ onto $\partial H_e$. Then
\[
 \overline{B_r(w)}\subset\bigcap_{e'}\overline{H_{e'}}=\overline{L\Omega},\qquad
 p\in\overline{B_r(w)}\cap\partial H_e\subset\overline{L\Omega}\cap\partial H_e=Le.
\]
With $s=\min\{|p-L\zeta_j|,|p-L\zeta_{j+1}|\}$, the following lemma bounds
$\mu_{H_e}(w)-\mu_{L\Omega}(w)$ for $r\le cs$.
\begin{lemma}\label{aux:boundary_localization}
For the fixed polygon $\Omega$, there are $c,C>0$, uniform in $L$ and
rotations, with the following property. If $w\in L\Omega$ projects
orthogonally onto $Le$, let $s$ be the distance from that projection
to the nearer endpoint. For $r_e(w)\le cs$,
\begin{equation}\label{sp:tangent_bound}
 0\le\mu_{H_e}(w)-\mu_{L\Omega}(w)
 \le C(1+s)^{-2}\log^{15/8}(2+s).
\end{equation}
\end{lemma}
\par\noindent
For $w\in U_T$, choose a nearest side $Le$ and let $p\in Le$ be the
orthogonal projection of $w$. On each half of $Le$, measure $s$ along the
side from the nearer endpoint to $p$, and $r$ along the inward normal from $p$ to $w$. Then
\begin{equation}\label{pg:side_coordinates}
 r=r_e(w)=\operatorname{dist}(w,\partial(L\Omega)),\qquad
 \dd^2w=\dd s\,\dd r.
\end{equation}
\par\noindent
Since $w$ lies outside the vertex disks, $s^2+r^2\ge T^2$.
Split $U_T$ into $U_T\cap\{r\le cs\}$ and $U_T\cap\{r>cs\}$, as in Figure~\ref{fig:polygon_side_coordinates}.
Taking $c\le1$ in Lemma~\ref{aux:boundary_localization}, we have
\begin{equation}\label{pg:side_regions}
 \parbox{.91\linewidth}{\centering
 {\(\displaystyle \begin{aligned}
   s&\ge T/\sqrt{1+c^2}\ge T/\sqrt2 &&\text{on } U_T\cap\{r\le cs\},\\
   s&< r/c,\qquad r\ge T/\sqrt{1+c^{-2}} &&\text{on } U_T\cap\{r>cs\}.
 \end{aligned}\)\par}}
\end{equation}
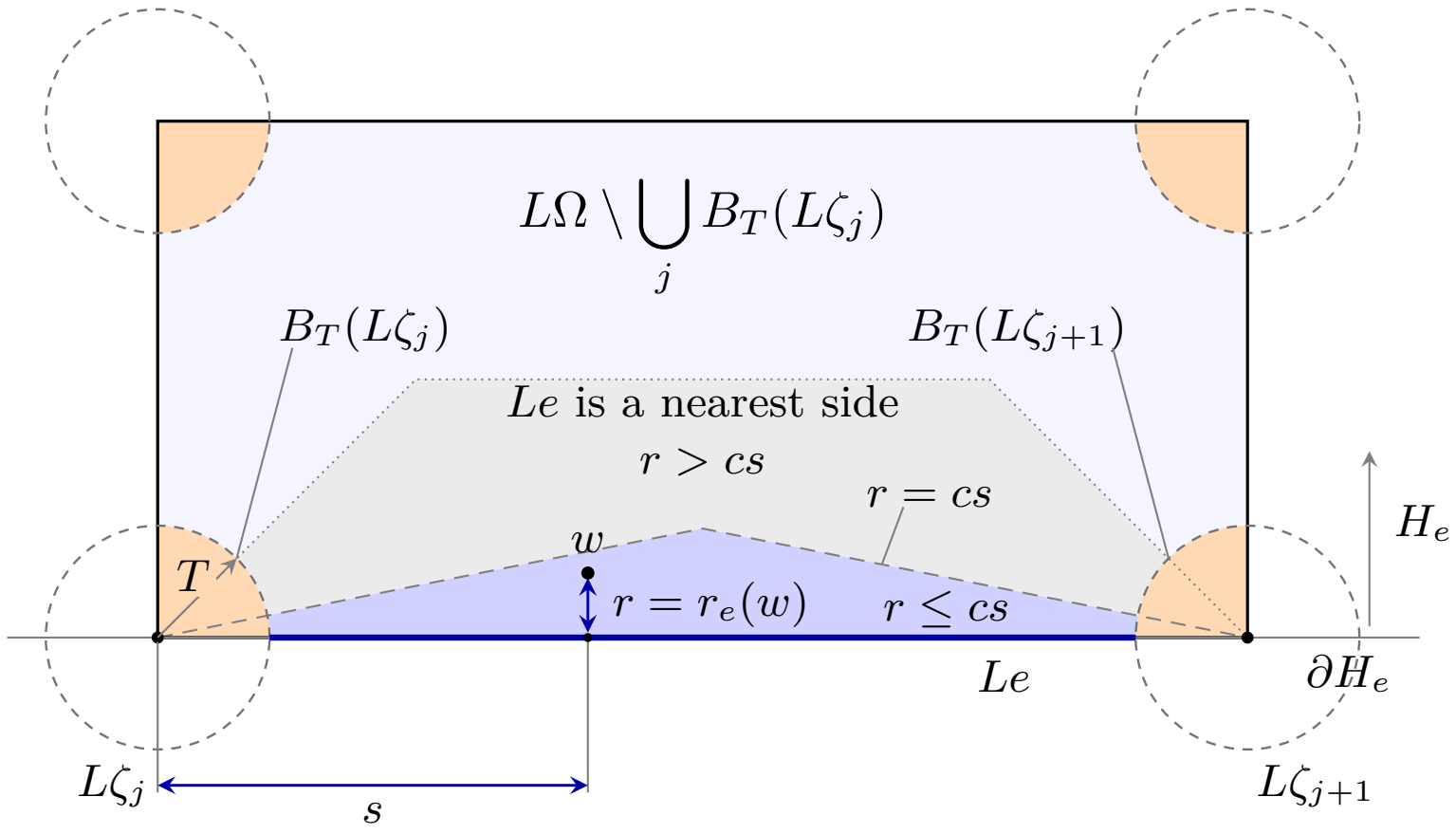
\begin{figure}[htbp]
 \centering
 {%
\begin{tikzpicture}[
  x=1cm,y=1cm,font=\small,>=stealth,
  guide/.style={draw=black!50,line width=.4pt},
  disk/.style={draw=black!55,line width=.45pt,dash pattern=on 2pt off 1.7pt},
  dim/.style={draw=blue!65!black,line width=.55pt,<->},
  labeltext/.style={font=\footnotesize,inner sep=1pt}
]
\path[use as bounding box] (-1.25,-1.4) rectangle (9.4,4.5);

\path[fill=blue!4] (0,0) rectangle (7.6,3.6);
\path[fill=black!8] (0,0)--(7.6,0)--(5.8,1.8)--(1.8,1.8)--cycle;
\path[fill=blue!18] (0,0)--(3.8,.76)--(7.6,0)--cycle;
\begin{scope}
  \clip (0,0) rectangle (7.6,3.6);
  \foreach \x/\y in {0/0,7.6/0,7.6/3.6,0/3.6}
    \path[fill=orange!30] (\x,\y) circle (.78);
\end{scope}
\draw[guide,densely dotted] (0,0)--(1.8,1.8)--(5.8,1.8)--(7.6,0);
\draw[guide,densely dashed] (0,0)--(3.8,.76)--(7.6,0);
\draw[line width=.6pt] (0,0) rectangle (7.6,3.6);
\foreach \x/\y in {0/0,7.6/0,7.6/3.6,0/3.6}
  \draw[disk] (\x,\y) circle (.78);

\draw[guide] (-1.05,0)--(8.8,0);
\draw[draw=blue!65!black,line width=1.2pt] (.78,0)--(6.82,0);
\node[labeltext,anchor=north] at (5.9,-.12) {$Le$};
\draw[guide,->] (8.45,.08)--(8.45,1.3);
\node[labeltext,anchor=west] at (8.58,.8) {$H_e$};
\node[labeltext,anchor=north east] at (8.65,-.08) {$\partial H_e$};

\fill (0,0) circle (1.2pt);
\fill (7.6,0) circle (1.2pt);
\node[labeltext,anchor=north east] at (-.02,-.84) {$L\zeta_j$};
\node[labeltext,anchor=north west] at (7.62,-.84) {$L\zeta_{j+1}$};
\draw[guide,->] (0,0)--(.5515,.5515);
\node[labeltext,fill=orange!30] at (.25,.43) {$T$};
\node[labeltext,anchor=west] at (.8,2.15) {$B_T(L\zeta_j)$};
\draw[guide] (.94,2.02)--(.55,.55);
\node[labeltext,anchor=east] at (6.8,2.15) {$B_T(L\zeta_{j+1})$};
\draw[guide] (6.66,2.02)--(7.05,.55);
\draw[guide] (0,-.03)--(0,-1.08);
\draw[guide] (3,-.03)--(3,-1.08);
\draw[dim] (0,-1.03)--(3,-1.03);
\node[labeltext,anchor=north] at (1.5,-1.11) {$s$};

\fill (3,.45) circle (1.3pt);
\node[labeltext,anchor=south] at (3,.55) {$w$};
\fill (3,0) circle (.9pt);
\draw[dim] (3,.035)--(3,.415);
\node[labeltext,anchor=west] at (3.13,.23) {$r=r_e(w)$};

\node[labeltext] at (5.5,.2) {$r\le cs$};
\node[labeltext,anchor=west] at (4.9,.98) {$r=cs$};
\draw[guide] (5.2,.91)--(5.05,.51);
\node[labeltext] at (3.8,1.22) {$r>cs$};
\node[labeltext] at (3.8,1.65) {$Le$ is a nearest side};
\node at (3.8,2.8)
  {$\displaystyle L\Omega\setminus\bigcup_j B_T(L\zeta_j)$};
\end{tikzpicture} %
 }
 \caption[Coordinates for the bottom side of a rectangle.]{Coordinates for the bottom side of a rectangle. Outside the vertex disks,
 the blue and gray parts of its nearest-side region correspond to $r\le cs$ and $r>cs$, respectively.}
 \label{fig:polygon_side_coordinates}
\end{figure}
\par\noindent\textbf{The region $r\le cs$.}
In the integrand of $I_2$, separate the term for $e$ and use \eqref{pg:side_profile} to write
\[
 B-\mu_{L\Omega}(w)-\sum_{e'}\rho(r_{e'}(w))
 =\mu_{H_e}(w)-\mu_{L\Omega}(w)-\sum_{e'\ne e}\rho(r_{e'}(w)).
\]
For the first difference, \eqref{sp:domain_order}, \eqref{sp:pointwise_screening}, and \eqref{sp:tangent_bound} imply
\begin{equation}\label{pg:side_pointwise_error}
 0\le\mu_{H_e}(w)-\mu_{L\Omega}(w)
 \le C\min\{e^{-\alpha r},s^{-2}\log^{15/8}(2+s)\}.
\end{equation}
For a side $Le'$ meeting $Le$ at angle $\theta$, place their common endpoint at the
origin and $Le$ on the positive horizontal axis, so that $p=(t,0)$ and
$w=(t,r)$ with $t\ge s$. For $c\le\tfrac12\min_j\sin\theta_j$,
\[
 r_{e'}(w)=t\sin\theta-r\cos\theta
 \ge s\sin\theta-r\ge\tfrac12 s\sin\theta .
\]
For every other $e'\ne e$, the segment $e$ has distance at least $\delta>0$
from the line through $e'$ in the fixed polygon. Since $r\le cs$ and
$s\le L|e|/2$, reducing $c$ if necessary yields
\[
 r_{e'}(w)\ge\delta L-r\ge\delta L/2\ge\delta s/|e|.
\]
By \eqref{sp:rho_decay}, $\sum_{e'\ne e}\rho(r_{e'}(w))\le Ce^{-\alpha s}$ for a common $\alpha>0$.
Applying the triangle inequality to the integrand of $I_2$, we obtain
\begin{equation}\label{pg:profile_pointwise_error}
 \Bigl|B-\mu_{L\Omega}(w)-\sum_{e'}\rho(r_{e'}(w))\Bigr|
 \le\mu_{H_e}(w)-\mu_{L\Omega}(w)+Ce^{-\alpha s}.
\end{equation}
\par\noindent
Fix $s$ on one half of $Le$. In the coordinates of \eqref{pg:side_coordinates},
let $w=w(s,r)$ be the point at distance $r$ along the inward normal from the corresponding foot $p$. Set
\[
 I_s=\bigl\{r\in[0,cs]: w(s,r)\in U_T,\quad
                  r=\min_{e'}r_{e'}(w(s,r))\bigr\}.
\]
Since $I_s\subset[0,cs]$, we have $|I_s|\le cs$. Integrating
\eqref{pg:profile_pointwise_error} over $I_s$ and using \eqref{pg:side_pointwise_error}, we obtain
\begin{equation}\label{pg:normal_error_integral}
 \begin{aligned}
 \int_{I_s}{\Bigl|B-\mu_{L\Omega}(w)-\sum_{e'}\rho(r_{e'}(w))\Bigr|}\dd r
 &\le C\int_0^\infty
      \min\{e^{-\alpha r},s^{-2}\log^{15/8}(2+s)\}\dd r
      +Cs e^{-\alpha s}.
 \end{aligned}
\end{equation}
\par\noindent
For $s\ge T/\sqrt2\ge2$, split the integral in \eqref{pg:normal_error_integral} at
$r_*=(2/\alpha)\log s$. On $[0,r_*]$ use the bound independent of $r$.
On $[r_*,\infty)$ use $\int_{r_*}^\infty e^{-\alpha r}\dd r=\alpha^{-1}s^{-2}$.
Thus
\begin{equation}\label{pg:normal_logarithm}
 \begin{aligned}
 \int_{I_s}{\Bigl|B-\mu_{L\Omega}(w)-\sum_{e'}\rho(r_{e'}(w))\Bigr|}\dd r
 &\le C r_* s^{-2}\log^{15/8}(2+s)
        +C s^{-2}+Cs e^{-\alpha s}\\
 &\le Cs^{-2}\log^{23/8}(2+s).
 \end{aligned}
\end{equation}
Integrate \eqref{pg:normal_logarithm} along each half-side, starting at $s=T/\sqrt2$
by \eqref{pg:side_regions}, and sum over the sides.
\par\noindent
With $s=Tu/\sqrt2$, this yields
\begin{equation}\label{pg:near_side_integral}
 \begin{aligned}
 \int_{U_T\cap\{r\le cs\}}\Bigl|B-\mu_{L\Omega}(w)-\sum_{e'}\rho(r_{e'}(w))\Bigr|\dd^2w
 &\le C\int_{T/\sqrt2}^\infty s^{-2}\log^{23/8}(2+s)\dd s\\
 &\le C T^{-1}(\log T)^{23/8}
       \int_1^\infty u^{-2}(1+\log u)^{23/8}\dd u\\
 &\le C T^{-1}(\log T)^{23/8}.
 \end{aligned}
\end{equation}
\par\noindent\textbf{The region $r>cs$.}
Here $r_{e'}(w)\ge r$ for every side $e'$.
By \eqref{sp:pointwise_screening} and \eqref{sp:rho_decay},
\[
 0\le B-\mu_{L\Omega}(w)\le Ce^{-\alpha r},
 \qquad
 0\le \sum_{e'}\rho(r_{e'}(w))\le Ce^{-\alpha r}.
\]
At fixed $r$, \eqref{pg:side_regions} restricts $s$ on each half-side to a set of
length at most $r/c$, and $r\ge T/\sqrt{1+c^{-2}}$. Integrating first in
$s$ and summing over the half-sides, we obtain, for some $\beta>0$,
\begin{equation}\label{pg:interior_error}
 \parbox{.91\linewidth}{\centering
 {\(\displaystyle \int_{U_T\cap\{r>cs\}}\Bigl|B-\mu_{L\Omega}(w)-\sum_{e'}\rho(r_{e'}(w))\Bigr|\dd^2w
 \le C\int_{T/\sqrt{1+c^{-2}}}^\infty r e^{-\alpha r}\dd r
 \le Ce^{-\beta T}.\)\par}}
\end{equation}
\par\noindent
Adding the bounds \eqref{pg:near_side_integral} and \eqref{pg:interior_error} on the two regions gives
\begin{equation}\label{pg:integrated_profile_error}
 \parbox{.91\linewidth}{\centering
 {\(\displaystyle \begin{aligned}
 |I_2|&\le\int_{U_T}\Bigl|B-\mu_{L\Omega}(w)-\sum_{e'}\rho(r_{e'}(w))\Bigr|\dd^2w\\
 &\le CT^{-1}(\log T)^{23/8}+Ce^{-\beta T}
 \le CT^{-1}(\log T)^{23/8}.
 \end{aligned}\)\par}}
\end{equation}
\par\noindent
Combining \eqref{pg:first_side_error} with \eqref{pg:integrated_profile_error} in
$I=I_1+I_2$ proves \eqref{pg:side_comparison}.
\hfill\(\square\)

\subsection{Proof of Proposition~\ref{pg:deficit}}\label{proof:wedge}
Fix $0<\theta<\pi$ and recall $W_\theta$ from
\eqref{main:wedge_domain}. We seek the limit of
\[
 \int_{W_\theta\cap B_T}[B-\mu_{W_\theta}(w)]\dd^2w-2Tr_0
\]
as $T\to\infty$, with a bound for the error at finite $T$.
 Write
\begin{equation}\label{pg:wedge_geometry}
 \begin{gathered}
 \vartheta=2\pi-\theta,\qquad E_\theta=\C\setminus\overline{W_\theta},\\
 r_1(w)=\Imm w,\qquad r_2(w)=-\Imm(e^{-i\theta}w),\qquad w\in W_\theta.
 \end{gathered}
\end{equation}
Thus $\vartheta$ is the opening angle of the exterior wedge $E_\theta$,
and $r_1,r_2$ are distances to the two supporting lines.

\noindent\textbf{The corner excess.}
Let $s>0$ denote arclength from the vertex along either ray.
With the half-plane profile $\rho$ from \eqref{main:flat_deficit_profile},
the excess in the wedge and the deficit relative to $\mu_H(0)=15B/16$ (see Proposition~\ref{main:flat_positive}) on a ray are
\begin{align}
 \Delta_\theta(w)
 &=B-\mu_{W_\theta}(w)-\rho(r_1(w))-\rho(r_2(w)),
 \label{pg:excess}\\
 \tau_\theta(s)
 &=\frac{15B}{16}-\mu_{W_\theta}(s)
  =\frac{15B}{16}-\mu_{W_\theta}(e^{i\theta}s),\qquad s>0.
 \label{pg:boundary_trace}
\end{align}
Since we need to consider the limit as $T\to\infty$,
we give the following lemma to control the decay of $\Delta_\theta$ and $\tau_\theta$.

\begin{lemma}\label{geo:wedge_input}
The excess $\Delta_\theta$ is absolutely integrable, and
\begin{equation}\label{pg:corner_tail}
 \int_{W_\theta\setminus B_T}|\Delta_\theta(w)|\dd^2w
 \le CT^{-1}(\log T)^{23/8},\qquad T\ge4.
\end{equation}
The trace $\tau_\theta$ is nonincreasing and satisfies
\begin{equation}\label{pg:tau_bound}
 0\le\tau_\theta(s)\le C(1+s)^{-2}\log^{15/8}(2+s).
\end{equation}
For each fixed $z\in W_\theta$, as $R\to\infty$,
\begin{equation}\label{pg:scaled_bulk_limit}
 R^2\pv\int_{W_\theta}\frac{\Delta_\theta(w)}{(Rz-w)^2}\dd^2w
 \longrightarrow\frac1{z^2}\int_{W_\theta}\Delta_\theta(w)\dd^2w.
\end{equation}
For each fixed \(R\), we take the principal value by integrating over \(W_\theta\setminus B_\delta(Rz)\) and then letting \(\delta\downarrow0\).
\end{lemma}
By \eqref{pg:flat_sector} and
\eqref{pg:first_flat_moment}, it follows that
\[
 \int_{W_\theta\cap B_T}\bigl[\rho(r_1(w))+\rho(r_2(w))\bigr]\dd^2w
 =2Tr_0-2m_1\cot\theta+O(T^{-1}).
\]
Thus, with
\begin{equation}\label{pg:corner_def}
 c(\theta)=\int_{W_\theta}\Delta_\theta(w)\dd^2w-2m_1\cot\theta,
\end{equation}
integrating \eqref{pg:excess} and using \eqref{pg:corner_tail} gives
\begin{equation}\label{pg:truncated_corner_reduction}
 \begin{aligned}
 &\int_{W_\theta\cap B_T}[B-\mu_{W_\theta}(w)]\dd^2w-2Tr_0\\
 &\qquad=\int_{W_\theta\cap B_T}\Delta_\theta(w)\dd^2w-2m_1\cot\theta
   +O(T^{-1})\\
 &\qquad=c(\theta)+O\!\left(T^{-1}(\log T)^{23/8}\right).
 \end{aligned}
\end{equation}

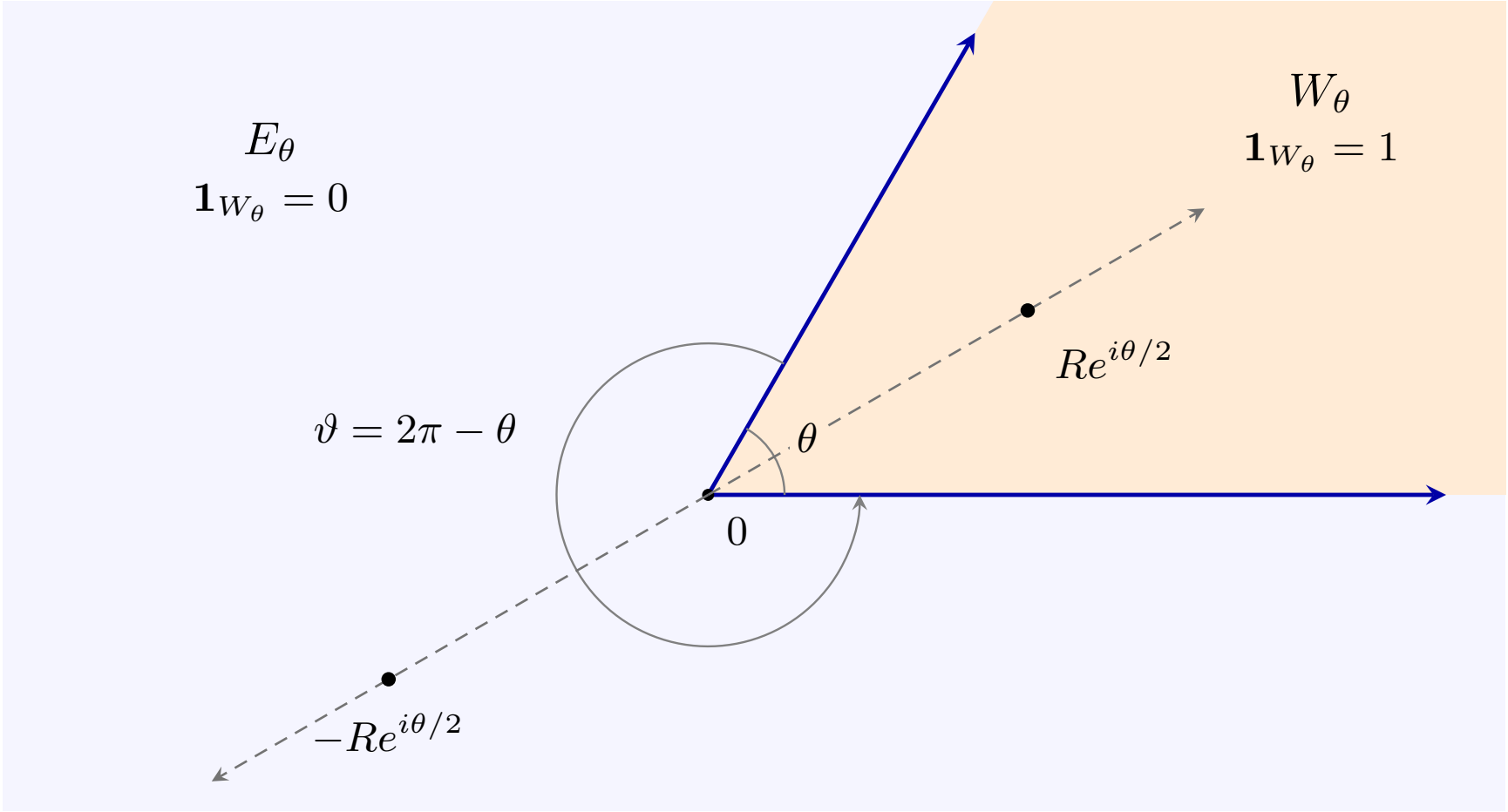
\begin{figure}[htbp]
 \centering
 {%
\begin{tikzpicture}[
  x=1cm,y=1cm,font=\small,>=stealth,
  ray/.style={draw=blue!65!black,line width=.9pt,->},
  guide/.style={draw=black!50,line width=.45pt},
  bisector/.style={draw=black!55,line width=.5pt,dash pattern=on 3pt off 2pt,->},
  labeltext/.style={font=\footnotesize,inner sep=1.5pt}
]
\path[use as bounding box] (-5.35,-2.4) rectangle (6.05,3.75);

\begin{scope}
  \clip (-5.35,-2.4) rectangle (6.05,3.75);
  \path[fill=blue!4] (-5.35,-2.4) rectangle (6.05,3.75);
  \path[fill=orange!16] (0,0)--(20,0)--(20,34.641016)--cycle;
\end{scope}
\draw[ray] (0,0)--(5.6,0);
\draw[ray] (0,0)--(60:4.05);
\fill (0,0) circle (1.3pt);
\node[labeltext,anchor=north west] at (.08,-.12) {$0$};

\draw[guide] (.58,0) arc[start angle=0,end angle=60,radius=.58];
\draw[guide,->] (60:1.15)
  arc[start angle=60,end angle=360,radius=1.15];
\node[labeltext,anchor=east] at (-1.39,.49)
  {$\vartheta=2\pi-\theta$};

\draw[bisector] (0,0)--(30:4.35);
\draw[bisector] (0,0)--(210:4.35);
\node[labeltext,fill=orange!16] at (30:.87) {$\theta$};
\fill (30:2.8) circle (1.55pt);
\fill (210:2.8) circle (1.55pt);
\node[labeltext,anchor=north west] at (2.57,1.24)
  {$Re^{i\theta/2}$};
\node[labeltext,anchor=north] at (-2.43,-1.59)
  {$-Re^{i\theta/2}$};

\node at (4.65,3.05) {$W_\theta$};
\node[labeltext] at (4.65,2.60) {$\1_{W_\theta}=1$};
\node at (-3.32,2.68) {$E_\theta$};
\node[labeltext] at (-3.32,2.22) {$\1_{W_\theta}=0$};
\end{tikzpicture} %
 }
 \caption{The unit field fills $W_\theta$. The points
 $-Re^{i\theta/2}$ and $Re^{i\theta/2}$ lie on the exterior and
 interior bisectors, respectively. Both are at distance $R$ from the vertex.}
 \label{fig:wedge_stress_geometry}
\end{figure}

To evaluate $c(\theta)$, we use the two bisectors in
Figure~\ref{fig:wedge_stress_geometry}. We shall prove that
$A_\theta=\lim_{s\to\infty}s^2\tau_\theta(s)$ exists and that, with
$\kappa_\vartheta=(1-\pi^2/\vartheta^2)/48$,
\begin{equation}\label{pg:corner_equations}
 \begin{aligned}
 \kappa_\vartheta&=\frac{15}{16}c(\theta)+\frac{\theta}{2}A_\theta
      &&\text{(exterior)},\\
 0&=\frac{15}{16}c(\theta)-\frac{\vartheta}{2}A_\theta
      &&\text{(interior)}.
 \end{aligned}
\end{equation}
Eliminating the common trace coefficient $A_\theta$ then determines $c(\theta)$.

To establish the exterior and interior equations in \eqref{pg:corner_equations},
we need two formulas for the field $\1_{W_\theta}$, one for $z\in E_\theta$
and one for $z\in W_\theta$ (see Lemma~\ref{geo:stress_input}). We derive these
formulas from the conformal Ward identity for zero-field spin correlations
\citep[Eq.~(3.10)]{BPZ1984}. We first introduce the notation needed to state them.

For the wedge, take $f=\1_{W_\theta}$ and use the compact truncations in
\eqref{proof:field_truncation}. To expand the weight in
\eqref{proof:general_source_mean} for each truncation, we use the following
bound. For every bounded, compactly supported real $f$, there is a finite
$C_f$ such that
\begin{equation}\label{model:source_exponential_moments}
 \E e^{t|\Phi(f)|}\le
 2e^{C_ft^2},\qquad t\ge0,
\end{equation}
which is proved in Appendix~\ref{app:source_exponential_moments}.
To identify the boundary term in the Ward identity for the wedge, we compute the distributional derivative of its indicator.

Write $w=x+iy$, $\partial=(\partial_x-i\partial_y)/2$, and
$\bar\partial=(\partial_x+i\partial_y)/2$.
{Let $u$ be a distribution on an open set $U\subset\R^2$, with the pairing
linear in the test function $\varphi$. Following
\citet[\S~2, p.~61]{Schwartz1945} and
\citet[\S~3.1.1, Eq.~(3.2)]{Dyatlov2026}, we use
\begin{equation}\label{ward:distribution_derivative}
 \langle Lu,\varphi\rangle:=-\langle u,L\varphi\rangle,\qquad
 \varphi\in C_c^\infty(U;\C),\quad
 L\in\{\partial_x,\partial_y,\partial,\bar\partial\}.
\end{equation}}
For a measurable $D\subset\R^2$ and $\varphi\in C_c^\infty(\R^2)$,
\[
 \langle\1_D,\varphi\rangle=\int_D\varphi(w)\,\dd^2w.
\]
Taking
$u=\1_D$ and $L=\partial$ in \eqref{ward:distribution_derivative} gives
\begin{equation}\label{ward:indicator_derivative}
 \langle\partial\1_D,\varphi\rangle
 =-\langle\1_D,\partial\varphi\rangle=
 -\int_D\partial\varphi(w)\,\dd^2w,
 \qquad \varphi\in C_c^\infty(\R^2).
\end{equation}
\begin{lemma}\label{ward:indicator_lemma}
Let $D$ be a bounded polygon or a wedge, possibly with finitely many
pairwise disjoint closed disks removed from its interior. Write
$n=(n_x,n_y)$ for the outward unit normal and $\dd\ell$ for arclength
on $\partial D$. Then $\partial\1_D$ is a locally finite complex measure, with
\begin{equation}\label{ward:indicator_measure}
 \partial\1_D=-\tfrac12(n_x-i n_y)\,\dd\ell\big|_{\partial D},
 \qquad
 |\partial\1_D|=\tfrac12\,\dd\ell\big|_{\partial D}.
\end{equation}
\end{lemma}

Within spin correlations, define the angular pair by
\begin{equation}\label{ct:angular}
 \langle \mathcal S_\varepsilon(z)\mathcal O\rangle_f
 =4\varepsilon^{-7/4}\int_0^{2\pi}e^{-2i\phi}
   \langle\sigma(z)\sigma(z+\varepsilon e^{i\phi})\mathcal O\rangle_f
   \frac{\dd\phi}{2\pi},\qquad \mathcal S_\varepsilon=\mathcal S_\varepsilon(0),
\end{equation}
where $\mathcal O$ denotes any additional separated spin insertions.
The weight $e^{-2i\phi}$ selects angular mode $2$, whose critical
stress term has order $\varepsilon^{-1/4}\varepsilon^2=\varepsilon^{7/4}$.
\par
We take $\mathcal O=1$ in \eqref{ct:angular}.%
\footnote{For the unit wedge field $f=\1_{W_\theta}$,
the truncation in \eqref{proof:field_truncation} is
$f_L=\1_{W_\theta\cap B_L(0)}$ for $L\ge1$. At fixed $\varepsilon>0$ and $\phi$,
we let $L\to\infty$ in
$\langle\sigma(z)\sigma(z+\varepsilon e^{i\phi})\rangle_{f_L}$.
This restores the field on the whole wedge while the two spins remain a
distance $\varepsilon$ apart. We take the angular average in
\eqref{ct:angular} with this limiting correlation and then let $\varepsilon\downarrow0$.} If the magnetic field
$f\ge0$ vanishes on $B_R(z)$ for some $R>0$, write
\[
 \langle T(z)\rangle_f:=\lim_{\varepsilon\downarrow0}
       \langle\mathcal S_\varepsilon(z)\rangle_f.
\]
{For $z\in E_\theta$, take $f=\1_{W_\theta}$ and write
\[
 \Tcal_\theta(z):=\langle T(z)\rangle_{\1_{W_\theta}}.
\]}
For $z\in W_\theta$, set the field to zero on $B_\delta(z)$. As this disk
shrinks, we call the limiting mean the filled stress and write
\[
 \widetilde{\Tcal}_\theta(z):=\lim_{\delta\downarrow0}
       \langle T(z)\rangle_{\1_{W_\theta\setminus B_\delta(z)}}.
\]

We now express $\Tcal_\theta(z)$ for $z\in E_\theta$
and $\widetilde{\Tcal}_\theta(z)$ for $z\in W_\theta$ in terms of
$B-\mu_{W_\theta}$ on $W_\theta$ and $15B/16-\mu_{W_\theta}$ on $\partial W_\theta$.
Both formulas follow by integrating the zero-field spin
Ward identity \citep[Eq.~(2.35)]{DFSZ1987} against the magnetic-field expansion
in \eqref{proof:general_source_mean}.

\begin{lemma}\label{geo:stress_input}
Fix $0<\theta<\pi$.

\noindent\textup{(i)} For each $z\in E_\theta=\C\setminus\overline{W_\theta}$,
the limit defining $\Tcal_\theta(z)$
exists and satisfies
\begin{equation}\label{pg:exterior_wedge_ward}
 \Tcal_\theta(z)
 =\frac{15}{16}\int_{W_\theta}\frac{B-\mu_{W_\theta}(w)}{(z-w)^2}\,\dd^2w
  +\int_{\partial W_\theta}\frac{15B/16-\mu_{W_\theta}(w)}{z-w}\,
           \partial\1_{W_\theta}(\dd w).
\end{equation}
\noindent\textup{(ii)} For each $z\in W_\theta$, the limit defining
$\widetilde{\Tcal}_\theta(z)$ exists and satisfies
\begin{equation}\label{pg:interior_filled_ward}
 \widetilde{\Tcal}_\theta(z)
 =\frac{15}{16}\pv\int_{W_\theta}\frac{B-\mu_{W_\theta}(w)}{(z-w)^2}\dd^2w
 +\int_{\partial W_\theta}\frac{15B/16-\mu_{W_\theta}(w)}{z-w}\,
     \partial\1_{W_\theta}(\dd w).
\end{equation}
As in \eqref{pg:scaled_bulk_limit}, we take the principal value by integrating
over $W_\theta\setminus B_\delta(z)$ and then letting $\delta\downarrow0$.

On the interior bisector,
\begin{equation}\label{geo:filled_stress_decay}
 R^2\widetilde{\Tcal}_\theta(Rz)\longrightarrow0,\qquad R\to\infty
 ,\quad z=e^{i\theta/2}.
\end{equation}
\end{lemma}

For the critical Ising model at zero field in the wedge $E_\theta$
of angle $\vartheta=2\pi-\theta$, with $+$ boundary conditions on both rays,
the calculation of \citet{CP} gives
$\langle T(z)\rangle_{E_\theta;+}=\kappa_\vartheta/z^2$.
The next lemma shows that, for the full-plane model with magnetic field
$\1_{W_\theta}$, $R^2\Tcal_\theta(Rz)$ tends to $\kappa_\vartheta/z^2$.
\begin{lemma}\label{geo:exterior_stress_input}
For each fixed $z\in E_\theta$, the exterior stress satisfies
\begin{equation}\label{pg:kappa}
 R^2\Tcal_\theta(Rz)\longrightarrow\frac{\kappa_\vartheta}{z^2},
 \qquad R\to\infty.
\end{equation}
\end{lemma}

With Lemmas~\ref{geo:stress_input} and~\ref{geo:exterior_stress_input},
we are now ready to establish the exterior and interior equations in
\eqref{pg:corner_equations}.

\noindent\textbf{The exterior equation.}\par
\noindent The outward normals
to the lower and upper rays are $(0,-1)$ and $(-\sin\theta,\cos\theta)$,
respectively. Substituting them into \eqref{ward:indicator_measure}, we find
\[
 \partial\1_{W_\theta}(\dd w)=-\frac i2\dd s,
 \qquad
 \partial\1_{W_\theta}(\dd w)=\frac i2e^{-i\theta}\dd s.
\]
Insert these measures and \eqref{pg:boundary_trace} in
\eqref{pg:exterior_wedge_ward}. Then expand the bulk numerator by \eqref{pg:excess} to obtain
\begin{equation}\label{pg:wedge_ward_boundary}
 \begin{aligned}
 \Tcal_\theta(z)
 &=\frac{15}{16}\int_{W_\theta}
       \frac{B-\mu_{W_\theta}(w)}{(z-w)^2}\dd^2w-\frac i2\int_0^\infty\tau_\theta(s)
       \left(\frac1{z-s}-\frac{e^{-i\theta}}{z-e^{i\theta}s}\right)\dd s\\
 &{\begin{aligned}[t]
   ={}&\frac{15}{16}\int_{W_\theta}\frac{\Delta_\theta(w)}{(z-w)^2}\dd^2w
   +\frac{15}{16}\sum_{j=1}^{2}
      \int_{W_\theta}\frac{\rho(r_j(w))}{(z-w)^2}\dd^2w\\
   &-\frac i2\int_0^\infty\tau_\theta(s)
       \left(\frac1{z-s}-\frac{e^{-i\theta}}{z-e^{i\theta}s}\right)\dd s.
 \end{aligned}}
 \end{aligned}
\end{equation}
To integrate $\rho(r_j(w))/(z-w)^2$ over $W_\theta$ for $j=1,2$, use
\[
 w=u+e^{i\theta}v,\quad u,v>0,\qquad (r_1,r_2)=(v,u)\sin\theta,\qquad
 \dd^2w=\sin\theta\,\dd u\,\dd v .
\]
Since $\partial_u(z-w)^{-1}=e^{-i\theta}\partial_v(z-w)^{-1}=(z-w)^{-2}$,
integration along $u$ for $r_1$ and along $v$ for $r_2$ gives
\begin{equation}\label{pg:flat_lower_integral}
 \int_{W_\theta}\frac{\rho(r_1(w))}{(z-w)^2}\dd^2w
 =-\sin\theta\int_0^\infty
       \frac{\rho(s\sin\theta)}{z-e^{i\theta}s}\dd s,
\end{equation}
\begin{equation}\label{pg:flat_upper_integral}
 \int_{W_\theta}\frac{\rho(r_2(w))}{(z-w)^2}\dd^2w
 =-e^{-i\theta}\sin\theta\int_0^\infty
       \frac{\rho(s\sin\theta)}{z-s}\dd s.
\end{equation}
\begin{samepage}
\noindent Evaluating the two profile integrals by
\eqref{pg:flat_lower_integral} and \eqref{pg:flat_upper_integral}, respectively,
we obtain
\begin{equation}\label{pg:ward}
 \begin{aligned}
 \Tcal_\theta(z)
 &=\underbrace{\frac{15}{16}\int_{W_\theta}
       \frac{\Delta_\theta(w)}{(z-w)^2}\dd^2w}_{{\mathrm{I}(z)\quad}\text{bulk excess at the corner}}\\[.5ex]
 &\quad\underbrace{-\frac{15}{16}\sin\theta\int_0^\infty\rho(s\sin\theta)
       \left(\frac{e^{-i\theta}}{z-s}
             +\frac1{z-e^{i\theta}s}\right)\dd s}_{{\mathrm{II}(z)\quad}\text{half-plane profiles for the two sides}}\\[.5ex]
 &\quad\underbrace{-\frac i2\int_0^\infty\tau_\theta(s)
       \left(\frac1{z-s}
             -\frac{e^{-i\theta}}{z-e^{i\theta}s}\right)\dd s}_{{\mathrm{III}(z)\quad}\text{boundary deficit on the two rays}}.
 \end{aligned}
\end{equation}
\end{samepage}
For every compact $K\subset E_\theta$, all three distances
$|z-w|$, $|z-s|$, and $|z-e^{i\theta}s|$ are bounded below by
$\operatorname{dist}(K,\overline{W_\theta})>0$ for $z\in K$, $w\in W_\theta$,
and $s\ge0$. By \eqref{pg:corner_tail}, \eqref{sp:rho_decay}, and
\eqref{pg:tau_bound}, respectively, the tails of the three integrals in
\eqref{pg:ward} therefore tend to zero uniformly on $K$.

\noindent%
Fix $z\in E_\theta$. Write \eqref{pg:ward} as
$\Tcal_\theta(Rz)=\mathrm{I}(Rz)+\mathrm{II}(Rz)+\mathrm{III}(Rz)$.
By \eqref{pg:kappa},
\[
 Rz\,\Tcal_\theta(Rz)\longrightarrow0,\qquad
 (Rz)^2\Tcal_\theta(Rz)\longrightarrow\kappa_\vartheta .
\]
We first compare the terms of order $R^{-1}$ in \eqref{pg:ward} to determine
$\int_0^\infty\tau_\theta(s)\dd s$. We then compare the terms of order $R^{-2}$.

\noindent\emph{Term $\mathrm{I}$.}
For $w\in W_\theta$, the point $w/R$ remains in $W_\theta$, so
\[
 \frac{R^2}{(Rz-w)^2}\longrightarrow\frac1{z^2},\qquad
 \frac{R^2}{|Rz-w|^2}\le\operatorname{dist}(z,W_\theta)^{-2}.
\]
Since $\Delta_\theta\in L^1(W_\theta)$ by Lemma~\ref{geo:wedge_input},
dominated convergence yields
\begin{equation}\label{pg:exterior_bulk_expansion}
 {\mathrm{I}(Rz)=}\frac{15}{16}\int_{W_\theta}
       \frac{\Delta_\theta(w)}{(Rz-w)^2}\dd^2w
 =\frac{15}{16R^2z^2}\int_{W_\theta}\Delta_\theta(w)\dd^2w
   +o(R^{-2}).
\end{equation}
\noindent\emph{Term $\mathrm{II}$.}
For any fixed $z$ off the two rays, the kernel in $\mathrm{II}(Rz)$ has the expansion
\[
 \frac{e^{-i\theta}}{Rz-s}+\frac{1}{Rz-e^{i\theta}s}
 =\frac{1+e^{-i\theta}}{Rz}+\frac{2s\cos\theta}{R^2z^2}
   +O_z(s^2R^{-3}).
\]
The remainder is integrable against $\rho(s\sin\theta)$ by
\eqref{sp:rho_decay}. Setting $r=s\sin\theta$ in the moment formulas \eqref{sp:rho_decay}
and \eqref{pg:first_flat_moment}, we find
\[
 \sin\theta\int_0^\infty\rho(s\sin\theta)\dd s=r_0,\qquad
 \sin^2\theta\int_0^\infty s\rho(s\sin\theta)\dd s=m_1.
\]
Substituting both moments into $\mathrm{II}(Rz)$, we obtain
\begin{equation}\label{pg:flat_stress_expansion}
 \begin{aligned}
 &\mathrm{II}(Rz)= -\frac{15}{16}\sin\theta\int_0^\infty\rho(s\sin\theta)
   \left(\frac{e^{-i\theta}}{Rz-s}
         +\frac1{Rz-e^{i\theta}s}\right)\dd s\\
 &\qquad=-\frac{15(1+e^{-i\theta})r_0}{16Rz}
         -\frac{15m_1\cot\theta}{8R^2z^2}+O(R^{-3}).
 \end{aligned}
\end{equation}
\noindent\emph{Term $\mathrm{III}$ at order $R^{-1}$.}
Multiply \eqref{pg:ward} at $Rz$ by $Rz$. By \eqref{pg:kappa} and
\eqref{pg:exterior_bulk_expansion}, both $Rz\,\Tcal_\theta(Rz)$ and
$Rz\,\mathrm{I}(Rz)$ tend to zero. In $\mathrm{III}(Rz)$ the ratios
$Rz/(Rz-s)$ and $Rz/(Rz-e^{i\theta}s)$ are uniformly bounded for $R>0$,
$s\ge0$, and tend to $1$ for fixed $s$. Since $\tau_\theta$ is integrable
by \eqref{pg:tau_bound}, dominated convergence identifies the limit of
$Rz\,\mathrm{III}(Rz)$. It must cancel the leading contribution from
$\mathrm{II}(Rz)$ in \eqref{pg:flat_stress_expansion}, so
\begin{equation}\label{pg:tau_mass}
 \begin{aligned}
 -\frac{15}{16}(1+e^{-i\theta})r_0
 -\frac i2(1-e^{-i\theta})\int_0^\infty\tau_\theta(s)\dd s&=0,\\
 \int_0^\infty\tau_\theta(s)\dd s
 &=\frac{15}{8}\cot(\theta/2)r_0.
 \end{aligned}
\end{equation}

\noindent\emph{Terms $\mathrm{I}$ and $\mathrm{II}$ at order $R^{-2}$.}
By \eqref{pg:exterior_bulk_expansion}, \eqref{pg:flat_stress_expansion}, and
\eqref{pg:corner_def}, the coefficient of $(Rz)^{-2}$ in their sum is
\begin{equation}\label{pg:a}
 \frac{15}{16}\int_{W_\theta}\Delta_\theta(w)\dd^2w
 -\frac{15}{8}m_1\cot\theta=\frac{15}{16}c(\theta).
\end{equation}
\noindent\emph{The remainder of term $\mathrm{III}$.}
To subtract the term of order $R^{-1}$ using only the mass
\eqref{pg:tau_mass}, we use the following identity for $z$ off the two rays
and $s\ge0$,
\begin{equation}\label{pg:ray_subtraction}
 \frac1{z-s}-\frac{e^{-i\theta}}{z-e^{i\theta}s}
 -\frac{1-e^{-i\theta}}z
 =\frac{(1-e^{i\theta})s^2}{z(z-s)(z-e^{i\theta}s)}.
\end{equation}

Substituting
\eqref{pg:ray_subtraction} at $Rz$ into $\mathrm{III}(Rz)$ and using
\eqref{pg:tau_mass}, we obtain
\[
 \mathrm{III}(Rz)
 =\frac{15(1+e^{-i\theta})r_0}{16Rz}
 -\frac{i(1-e^{i\theta})}{2Rz}
  \int_0^\infty\frac{s^2\tau_\theta(s)}
  {(Rz-s)(Rz-e^{i\theta}s)}\dd s .
\]

\noindent\emph{Combining terms $\mathrm{I}$, $\mathrm{II}$, and $\mathrm{III}$.}
The $(Rz)^{-1}$ term of $\mathrm{III}(Rz)$ cancels that of
$\mathrm{II}(Rz)$ in \eqref{pg:flat_stress_expansion}. Substituting the remainder and the
coefficient \eqref{pg:a} into \eqref{pg:ward}, we find
\[
 (Rz)^2\Tcal_\theta(Rz)=\frac{15}{16}c(\theta)
 -\frac{i}{2}(1-e^{i\theta})Rz
  \int_0^\infty\frac{s^2\tau_\theta(s)}
  {(Rz-s)(Rz-e^{i\theta}s)}\dd s+o(1).
\]
We now take $z=-e^{i\theta/2}$ on the exterior bisector. The denominator becomes
\begin{equation}\label{pg:bisector_denominator}
 (Rz-s)(Rz-e^{i\theta}s)
 =e^{i\theta}R^2\{1+2(s/R)\cos(\theta/2)+(s/R)^2\}.
\end{equation}
Substitute
\eqref{pg:bisector_denominator} into the expansion of
$(Rz)^2\Tcal_\theta(Rz)$ at $z=-e^{i\theta/2}$ and use
$\tfrac i2e^{-i\theta/2}(1-e^{i\theta})=\sin(\theta/2)$. Hence
\begin{equation}\label{pg:exterior_balance}
 \begin{aligned}
 e^{i\theta}R^2\Tcal_\theta(-Re^{i\theta/2})
 ={}&\frac{15}{16}c(\theta)\\
 &+\frac{\sin(\theta/2)}R\int_0^\infty
  \frac{s^2\tau_\theta(s)}
       {1+2(s/R)\cos(\theta/2)+(s/R)^2}\dd s+o(1).
 \end{aligned}
\end{equation}
Here $z^2=e^{i\theta}$, so the left-hand side of
\eqref{pg:exterior_balance} tends to $\kappa_\vartheta$ by \eqref{pg:kappa}.
Solving for the weighted integral, we obtain
\begin{equation}\label{pg:tau_average}
 \frac1R\int_0^\infty
  \frac{s^2\tau_\theta(s)}
       {1+2(s/R)\cos(\theta/2)+(s/R)^2}\dd s
 \longrightarrow
 \frac{\kappa_\vartheta-(15/16)c(\theta)}{\sin(\theta/2)}.
\end{equation}
It remains to recover the pointwise limit of $s^2\tau_\theta(s)$
from the weighted average in \eqref{pg:tau_average}.
\begin{lemma}\label{geo:tauberian_input}
Suppose $\tau_\theta$ is nonnegative, nonincreasing, and bounded near
zero. Assume that for some finite $\ell$,
\[
 \lim_{R\to\infty}\frac1R\int_0^\infty
 \frac{s^2\tau_\theta(s)}
      {1+2(s/R)\cos(\theta/2)+(s/R)^2}\dd s=\ell.
\]
Then
\[
 \lim_{s\to\infty}s^2\tau_\theta(s)
 =\frac{2\sin(\theta/2)}{\theta}\,\ell.
\]
\end{lemma}
By Lemma~\ref{geo:wedge_input}, $\tau_\theta$ is nonnegative,
nonincreasing and bounded. Applying
Lemma~\ref{geo:tauberian_input} to the limit in \eqref{pg:tau_average}, we find
\[
 A_\theta=\frac{2\sin(\theta/2)}{\theta}
 \frac{\kappa_\vartheta-(15/16)c(\theta)}{\sin(\theta/2)} .
\]
Thus the pointwise limit exists and satisfies the exterior equation in
\eqref{pg:corner_equations},
\begin{equation}\label{pg:A}
 \lim_{s\to\infty}s^2\tau_\theta(s)=A_\theta,
 \qquad
 \kappa_\vartheta=\frac{15}{16}c(\theta)+\frac\theta2A_\theta.
\end{equation}
The limit \eqref{pg:A} and the bound \eqref{pg:tau_bound} give
$\sup_{s>0}s^2\tau_\theta(s)<\infty$.

\noindent\textbf{The interior equation.}
Fix $0<\theta<\pi$, put $\vartheta=2\pi-\theta$, and write
$W_\theta=\{w:0<\arg w<\theta\}$. We prove the second equality in \eqref{pg:corner_equations},
\[
  0=\frac{15}{16}c(\theta)-\frac{\vartheta}{2}A_\theta,
  \qquad A_\theta=\lim_{s\to\infty}s^2\tau_\theta(s) \quad\text{by \eqref{pg:A}.}
\]
Our main method is to compute $\lim_{R\to\infty} R^2\Tcal_\theta^{\mathrm{pv}}(Re^{i\theta/2})$ in two ways. For $z\in W_\theta$, define
\[
  \Tcal_\theta^{\mathrm{pv}}(z)=\mathrm I(z)+\mathrm{II}(z)+\mathrm{III}(z),
\]
where
\[
\begin{aligned}
 \mathrm I(z)
 &=\frac{15}{16}\lim_{\varepsilon\downarrow0}
 \int_{W_\theta\setminus B_\varepsilon(z)}
 \frac{\Delta_\theta(w)}{(z-w)^2}\dd^2w,\\[5pt]
 \mathrm{II}(z)
 &=-\frac{15}{16}\sin\theta\int_0^\infty\rho(s\sin\theta)
 \left(\frac{e^{-i\theta}}{z-s}+\frac{1}{z-e^{i\theta}s}\right)\dd s,\\[5pt]
 \mathrm{III}(z)
 &=-\frac{i}{2}\int_0^\infty\tau_\theta(s)
 \left(\frac{1}{z-s}-\frac{e^{-i\theta}}{z-e^{i\theta}s}\right)\dd s .
\end{aligned}
\]
On the interior bisector, \eqref{geo:filled_stress_decay} states that
\[
 \lim_{R\to\infty}R^2\widetilde{\Tcal}_\theta(Re^{i\theta/2})=0.
\]
{By \eqref{pg:excess} and
\eqref{pg:interior_filled_ward}, it follows that
\begin{equation}\label{1001}
       \begin{aligned}
       \frac{15}{16}\pv\int_{W_\theta}\frac{B-\mu_{W_\theta}(w)}{(z-w)^2}\,\dd^2w
       = \mathrm I(z)+\frac{15}{16}\pv\int_{W_\theta}
            \frac{\rho(r_1(w))}{(z-w)^2}\,\dd^2w
       +\frac{15}{16}\pv\int_{W_\theta}
            \frac{\rho(r_2(w))}{(z-w)^2}\,\dd^2w .
       \end{aligned}
\end{equation}
For the boundary integral, parametrize each ray by its arclength $s>0$.
The outward normals and the measure
$\partial\1_{W_\theta}=-\tfrac12(n_x-i n_y)\,\dd s$ give
\[
 \begin{alignedat}{3}
 w&=s,            &\qquad n&=(0,-1),                  &\qquad
 \partial\1_{W_\theta}(\dd w)&=-\tfrac i2\,\dd s,\\
 w&=e^{i\theta}s, &\qquad n&=(-\sin\theta,\cos\theta), &\qquad
 \partial\1_{W_\theta}(\dd w)&=\tfrac i2 e^{-i\theta}\,\dd s .
 \end{alignedat}
\]
By \eqref{pg:boundary_trace}, the numerator on each ray equals $\tau_\theta(s)$.
Adding the two ray integrals gives
\[
 \begin{aligned}
 &\int_{\partial W_\theta}\frac{15B/16-\mu_{W_\theta}(w)}{z-w}\,
       \partial\1_{W_\theta}(\dd w)\\
 &\quad=-\frac i2\int_0^\infty\frac{\tau_\theta(s)}{z-s}\,\dd s
       +\frac{i e^{-i\theta}}2\int_0^\infty
              \frac{\tau_\theta(s)}{z-e^{i\theta}s}\,\dd s\\
 &\quad=-\frac i2\int_0^\infty\tau_\theta(s)
       \left(\frac1{z-s}-\frac{e^{-i\theta}}{z-e^{i\theta}s}\right)\dd s
       =\mathrm{III}(z).
 \end{aligned}
\]}
It remains to deal with the integral related to $\rho$ in \eqref{1001}.

\noindent\emph{Integration by parts for $\rho(r_1)$.}
Set $z=a+ib\in W_\theta$. In horizontal coordinates the wedge is
\[
 W_\theta=\{(x,y):y>0,\ x>y\cot\theta\},\qquad r_1(w)=y.
\]
Choose $0<\varepsilon<\operatorname{dist}(z,\partial W_\theta)$.
For sufficiently large $M$, the closed disk $\overline{B_\varepsilon(z)}$ lies in the parallelogram
\[
 P_M=\{x+iy:0<y<M,\quad y\cot\theta<x<y\cot\theta+M\}.
\]
Set $D_{M,\varepsilon}=P_M\setminus\overline{B_\varepsilon(z)}$.
Apply the Gauss--Green formula in the $x$ direction to
$F=(\rho(y)/(z-w),0)$.
 Indeed, on each horizontal slice $\rho(y)$ is constant,
and for the outward unit normal $n=(n_x,n_y)$,
\[
 \operatorname{div} F=\frac{\rho(y)}{(z-w)^2},\qquad
 F\cdot n=\frac{\rho(y)}{z-w}\,n_x,
\]
and
\[
 \begin{aligned}
 \int_{D_{M,\varepsilon}}\frac{\rho(y)}{(z-w)^2}\dd^2w
 &=\int_{\partial D_{M,\varepsilon}}\frac{\rho(y)}{z-w}\,n_x\dd\ell\\
 &=\underbrace{\int_{\partial P_M}\frac{\rho(y)}{z-w}\,n_x\dd\ell}_{H_1(z)}
   +\underbrace{\int_{\partial B_\varepsilon(z)}\frac{\rho(y)}{z-w}\,n_x\dd\ell}_{H_2(z)}\\
 &=H_1(z)+H_2(z).
 \end{aligned}
\]
Here $H_1(z)$ depends on $M$ and $H_2(z)$ on $\varepsilon$.
The normal $n$ points out of $P_M$ on the four straight sides and toward $z$ on the circle.

\textit{The outer boundary term $H_1(z)$.}
On $y=0,M$ we have $n_x=0$. On the left and right slanted sides,
$n_x\dd\ell=-\dd y$ and $+\dd y$, respectively, when both integrals
are parametrized by increasing $y$. Thus
\[
 H_1(z)=-\int_0^M\frac{\rho(y)}{z-y\cot\theta-iy}\dd y
 +\int_0^M\frac{\rho(y)}{z-M-y\cot\theta-iy}\dd y .
\]
The line containing the right side is at distance $M\sin\theta$ from the
 origin. By \eqref{sp:rho_decay}, we have
\[
 \left|\int_0^M\frac{\rho(y)}{z-M-y\cot\theta-iy}\dd y\right|
 \le \frac{r_0}{M\sin\theta-|z|}\longrightarrow0 .
\]
On the left side put $y=s\sin\theta$, so $y\cot\theta+iy=se^{i\theta}$.
It follows that
\begin{equation}\label{pg:outer_parallelogram_flux}
 \lim_{M\to\infty}H_1(z)
 =-\sin\theta\int_0^\infty\frac{\rho(s\sin\theta)}{z-e^{i\theta}s}\dd s .
\end{equation}

\textit{The inner circle term $H_2(z)$.}
On the inner circle the outward normal of $D_{M,\varepsilon}$ points toward $z$ and has
$n_x=-\cos\phi$. Using continuity of $\rho$ from \eqref{sp:holder}, we obtain
\begin{equation}\label{pg:inner_circle_flux}
 H_2(z)=\int_0^{2\pi}\rho(b+\varepsilon\sin\phi)e^{-i\phi}\cos\phi\dd\phi
 \xrightarrow{\varepsilon\downarrow0}\pi\rho(b).
\end{equation}
For fixed $\varepsilon$, the integral over $W_\theta\setminus B_\varepsilon(z)$
is absolutely convergent. Indeed, on each horizontal slice, splitting at
$|x-a|=\varepsilon$ gives
\[
 \int_{\{x:\,|x+iy-z|>\varepsilon\}}\frac{\dd x}{|x+iy-z|^2}
 \le \frac{2\varepsilon}{\varepsilon^2}
   +2\int_\varepsilon^\infty\frac{\dd v}{v^2}=\frac4\varepsilon .
\]
Multiplying by $\rho(y)$ and integrating in $y$ bounds the absolute integral
by $4r_0/\varepsilon$. Taking $M\to\infty$ and then $\varepsilon\downarrow0$,
we obtain from \eqref{pg:outer_parallelogram_flux} and \eqref{pg:inner_circle_flux}
\begin{equation}\label{pg:interior_lower_profile}
 \pv\int_{W_\theta}\frac{\rho(r_1(w))}{(z-w)^2}\dd^2w
 =-\sin\theta\int_0^\infty\frac{\rho(s\sin\theta)}{z-e^{i\theta}s}\dd s
    +\pi\rho(r_1(z)).
\end{equation}

Rotating $w$ and $z$ by $-\theta$ and repeating the integration by parts
used for $\rho(r_1)$, we obtain
\begin{equation}\label{pg:interior_upper_profile}
 \pv\int_{W_\theta}\frac{\rho(r_2(w))}{(z-w)^2}\dd^2w
 =-e^{-i\theta}\sin\theta\int_0^\infty\frac{\rho(s\sin\theta)}{z-s}\dd s
     +\pi e^{-2i\theta}\rho(r_2(z)).
\end{equation}

\noindent\emph{The limit on the interior bisector.}
Multiplying the sum of the first terms on the right of
\eqref{pg:interior_lower_profile} and \eqref{pg:interior_upper_profile} by $15/16$, we obtain
\begin{equation}\label{pg:interior_profile_ray_sum}
 \frac{15}{16}\left[
 -\sin\theta\int_0^\infty\frac{\rho(s\sin\theta)}{z-e^{i\theta}s}\dd s
 -e^{-i\theta}\sin\theta\int_0^\infty\frac{\rho(s\sin\theta)}{z-s}\dd s
 \right]=\mathrm{II}(z).
\end{equation}
Combining \eqref{pg:interior_lower_profile}--\eqref{pg:interior_profile_ray_sum}
with the bulk decomposition \eqref{1001} and the boundary term $\mathrm{III}(z)$, we obtain
\begin{equation}\label{pg:contact_correction}
 \widetilde{\Tcal}_\theta(z)-\Tcal_\theta^{\mathrm{pv}}(z)
 =\frac{15\pi}{16}
   \{\rho(r_1(z))+e^{-2i\theta}\rho(r_2(z))\}.
\end{equation}

At $Re^{i\theta/2}$ both distances in \eqref{pg:contact_correction}
equal $R\sin(\theta/2)$. The exponential decay of $\rho$ in
\eqref{sp:rho_decay} and the filled-stress limit
\eqref{geo:filled_stress_decay} therefore give
\begin{equation}\label{pg:interior_vanishing}
 \begin{aligned}
 R^2\bigl|\widetilde{\Tcal}_\theta(Re^{i\theta/2})
       -\Tcal_\theta^{\mathrm{pv}}(Re^{i\theta/2})\bigr|
 &\le CR^2e^{-cR},\\
 R^2\Tcal_\theta^{\mathrm{pv}}(Re^{i\theta/2})&\longrightarrow0.
 \end{aligned}
\end{equation}

\noindent\emph{Evaluation of the interior limit from $\mathrm I,\mathrm{II},\mathrm{III}$.}
Fix $z\in W_\theta$.
\par

\noindent\emph{Term $\mathrm I$.}
The pole $w=Rz$ now lies in the domain of integration. Choose
$0<\eta<\operatorname{dist}(z,\partial W_\theta)/2$ and split the integral
at $|w-Rz|=\eta R$. Write $w=Rz+re^{i\phi}$, so $(Rz-w)^{-2}=r^{-2}e^{-2i\phi}$.
For $0<\delta<\eta R$,
\begin{equation}\label{pg:interior_center_annulus}
 \int_{\delta<|w-Rz|<\eta R}\frac{\Delta_\theta(Rz)}{(Rz-w)^2}\,\dd^2w
 =\Delta_\theta(Rz)\int_\delta^{\eta R}\frac{\dd r}{r}
       \int_0^{2\pi}e^{-2i\phi}\,\dd\phi=0 .
\end{equation}
For $w\in B_{\eta R}(Rz)$, the choice of $\eta$ gives
\[
 \min\{r_1(w),r_2(w)\}=\operatorname{dist}(w,W_\theta^c)
 \ge R\operatorname{dist}(z,\partial W_\theta)-|w-Rz|>\eta R.
\]
Equations \eqref{sp:pointwise_screening}, \eqref{sp:rho_decay}, and \eqref{pg:excess} give
\begin{equation}\label{pg:interior_disk_decay}
 \sup_{w\in B_{\eta R}(Rz)}|\Delta_\theta(w)|\le Ce^{-cR}.
\end{equation}
Since $|r_j(w)-r_j(Rz)|\le r=|w-Rz|$, \eqref{sp:holder} and \eqref{pg:excess} give
\begin{equation}\label{pg:interior_disk_increment}
 |\Delta_\theta(w)-\Delta_\theta(Rz)|\le Cr^{1/7},
 \qquad w\in B_{\eta R}(Rz),\quad r\le1 .
\end{equation}
By \eqref{pg:interior_center_annulus}, subtracting $\Delta_\theta(Rz)$ from the
numerator $\Delta_\theta(w)$ leaves the integral over $\delta<|w-Rz|<\eta R$ unchanged.
By \eqref{pg:interior_disk_increment}, the resulting integrand is $O(r^{-2+1/7})$
near $r=0$. Letting $\delta\downarrow0$ gives
\[
 \pv\int_{B_{\eta R}(Rz)}\frac{\Delta_\theta(w)}{(Rz-w)^2}\,\dd^2w
 =\int_{B_{\eta R}(Rz)}
      \frac{\Delta_\theta(w)-\Delta_\theta(Rz)}{(Rz-w)^2}\,\dd^2w .
\]
For large $R$, split the radial integral at $r_*=e^{-7cR}<\min\{1,\eta R\}$.
Equations \eqref{pg:interior_disk_increment} for $0<r<r_*$ and
\eqref{pg:interior_disk_decay} for $r_*<r<\eta R$ give
\[
 \begin{aligned}
 \left|\int_{B_{\eta R}(Rz)}
      \frac{\Delta_\theta(w)-\Delta_\theta(Rz)}{(Rz-w)^2}\,\dd^2w\right|
 &\le C\int_0^{r_*}r^{1/7}\frac{\dd r}{r}
      +Ce^{-cR}\int_{r_*}^{\eta R}\frac{\dd r}{r}\\
 &=Ce^{-cR}\bigl(7+7cR+\log(\eta R)\bigr)=o(R^{-2}).
 \end{aligned}
\]
On the complement of the disk, $R^2/|Rz-w|^2\le\eta^{-2}$. Each fixed $w$
eventually lies in this complement, where $R^2/(Rz-w)^2\to z^{-2}$.
Since $\Delta_\theta\in L^1(W_\theta)$, dominated convergence gives
\[
 \mathrm I(Rz)=\frac{15}{16(Rz)^2}\int_{W_\theta}\Delta_\theta(w)\,\dd^2w
 +o(R^{-2}).
\] \noindent This coefficient agrees with the exterior expansion \eqref{pg:exterior_bulk_expansion}.\par

\noindent\emph{Term $\mathrm{II}$.}
\noindent{ For $\lambda\in\{1,e^{i\theta}\}$ and $s\ge0$,
\[
 \begin{aligned}
 |Rz-\lambda s|&\ge R\,\operatorname{dist}(z,\lambda[0,\infty))>0,\\
 \frac1{Rz-\lambda s}
 &=\frac1{Rz}+\frac{\lambda s}{(Rz)^2}
   +\frac{\lambda^2s^2}{(Rz)^2(Rz-\lambda s)} .
 \end{aligned}
\]
Hence, uniformly in $s\ge0$,
\[
 \frac{e^{-i\theta}}{Rz-s}+\frac1{Rz-e^{i\theta}s}
 =\frac{1+e^{-i\theta}}{Rz}
  +\frac{(e^{-i\theta}+e^{i\theta})s}{(Rz)^2}
  +O_z\!\left(\frac{s^2}{R^3}\right).
\]
By \eqref{sp:rho_decay}, \eqref{pg:first_flat_moment} and \eqref{pg:interior_profile_ray_sum} it follows that
\[
 \begin{aligned}
 \mathrm{II}(Rz)
 &=-\frac{15\sin\theta}{16}
   \left(\frac{1+e^{-i\theta}}{Rz}\frac{r_0}{\sin\theta}
    +\frac{2\cos\theta}{(Rz)^2}\frac{m_1}{\sin^2\theta}\right)
    +O_z(R^{-3})\\
 &=-\frac{15(1+e^{-i\theta})r_0}{16Rz}
   -\frac{15m_1\cot\theta}{8(Rz)^2}+O_z(R^{-3}).
 \end{aligned}
\]
By \eqref{pg:corner_def}, the coefficient of $(Rz)^{-2}$ in
$\mathrm I(Rz)+\mathrm{II}(Rz)$ is therefore
\[
 \frac{15}{16}\int_{W_\theta}\Delta_\theta(w)\dd^2w
 -\frac{15}{8}m_1\cot\theta=\frac{15}{16}c(\theta).
\]

\noindent\emph{Term $\mathrm{III}$.}
At $s=0$ the ray kernel equals
\[
 \left.\left(\frac1{Rz-s}-\frac{e^{-i\theta}}{Rz-e^{i\theta}s}\right)\right|_{s=0}
 =\frac{1-e^{-i\theta}}{Rz}.
\]
Adding and subtracting this value gives
\[
 \begin{aligned}
 \mathrm{III}(Rz)
 &=\underbrace{-\frac{i(1-e^{-i\theta})}{2Rz}
       \int_0^\infty\tau_\theta(s)\,\dd s}_{H_3(Rz)}\\
 &\quad+\underbrace{\left(-\frac i2\right)\int_0^\infty\tau_\theta(s)
       \left(\frac1{Rz-s}-\frac{e^{-i\theta}}{Rz-e^{i\theta}s}
                    -\frac{1-e^{-i\theta}}{Rz}\right)\dd s}_{H_4(Rz)}\\
 &=H_3(Rz)+H_4(Rz).
 \end{aligned}
\]
By \eqref{pg:boundary_trace}, the boundary trace $\tau_\theta(s)$ is independent
of the observation point $z$, thus
\eqref{pg:tau_mass} can be applied in the interior region here, and then
\[
 H_3(Rz)=\frac{15(1+e^{-i\theta})r_0}{16Rz}.
\]
This cancels the $(Rz)^{-1}$ term of $\mathrm{II}(Rz)$.
For $H_4(Rz)$, \eqref{pg:ray_subtraction} and the substitution $s=Ru$ give}
\begin{equation}\label{pg:scaled_ray_term}
R^2 H_4(Rz)=%
 -\frac i2\int_0^\infty(Ru)^2\tau_\theta(Ru)
       \frac{1-e^{i\theta}}{z(z-u)(z-e^{i\theta}u)}\dd u.
\end{equation}
For fixed $z$ off the two rays, the factor
$(1-e^{i\theta})/[z(z-u)(z-e^{i\theta}u)]$ in \eqref{pg:scaled_ray_term} is bounded near
zero and is $O_z(u^{-2})$ at infinity.

For fixed $u>0$, $Ru\to\infty$ as $R\to\infty$.
Equations \eqref{pg:A} and \eqref{pg:tau_bound} give
\begin{equation}\label{pg:ray_domination}
 \begin{gathered}
 (Ru)^2\tau_\theta(Ru)\longrightarrow A_\theta\quad(u>0),\qquad
 \sup_{R,u>0}(Ru)^2\tau_\theta(Ru)<\infty,\\
 \int_0^\infty
   \left|\frac{1-e^{i\theta}}{z(z-u)(z-e^{i\theta}u)}\right|\dd u<\infty.
 \end{gathered}
\end{equation}
Dominated convergence therefore replaces $(Ru)^2\tau_\theta(Ru)$
by $A_\theta$ in \eqref{pg:scaled_ray_term}.

To evaluate this integral, take the logarithm continuous along $u\ge0$
with value zero at $u=0$. Its derivative is
\[
 \frac{\dd}{\dd u}\log\frac{z-e^{i\theta}u}{z-u}
 =\frac1{z-u}-\frac{e^{i\theta}}{z-e^{i\theta}u}
 =\frac{z(1-e^{i\theta})}{(z-u)(z-e^{i\theta}u)} .
\]
Dividing by $z^2$ and integrating in $u$ gives
\begin{equation}\label{pg:ray_kernel}
 \begin{aligned}
 \int_0^\infty\frac{1-e^{i\theta}}
      {z(z-u)(z-e^{i\theta}u)}\dd u
 &=\frac1{z^2}
    \left[\log\frac{z-e^{i\theta}u}{z-u}\right]_{u=0}^{u=\infty}\\
 &=\frac i{z^2}
   \begin{cases}
    \theta,&z\in E_\theta,\\
    -\vartheta,&z\in W_\theta.
   \end{cases}
 \end{aligned}
\end{equation}

Put $\alpha=\theta/2$ and take the continuous argument starting at zero.
On the two bisectors, as $u\to\infty$,
\[
 \begin{aligned}
 z=e^{i\alpha}:\quad
 \arg\frac{1-ue^{i\alpha}}{1-ue^{-i\alpha}}
 &=2\arg(1-ue^{i\alpha})\longrightarrow 2(\alpha-\pi)=-\vartheta,\\
 z=-e^{i\alpha}:\quad
 \arg\frac{1+ue^{i\alpha}}{1+ue^{-i\alpha}}
 &=2\arg(1+ue^{i\alpha})\longrightarrow 2\alpha=\theta .
 \end{aligned}
\]
Since the ratio tends to $e^{i\theta}$, its limiting argument lies in
$\theta+2\pi\Z$ and, by continuity in $z$, is constant on each sector. \par

For $z\in W_\theta$, \eqref{pg:scaled_ray_term}--\eqref{pg:ray_kernel} give
\[
 \lim_{R\to\infty}R^2H_4(Rz)
 =-\frac{iA_\theta}{2}\,\frac{-i\vartheta}{z^2}
 =-\frac{\vartheta A_\theta}{2z^2}.
\]
Together with \eqref{pg:scaled_bulk_limit} and \eqref{pg:a}, this yields
\begin{equation}\label{pg:interior_coeff}
 R^2\Tcal_\theta^{\mathrm{pv}}(Rz)\longrightarrow
 \frac1{z^2}\left(\frac{15}{16}c(\theta)
                       -\frac\vartheta2A_\theta\right),
 \qquad z\in W_\theta.
\end{equation}
Set $z=e^{i\theta/2}$ in \eqref{pg:interior_coeff} and use
\eqref{pg:interior_vanishing}. Multiplying by $z^2=e^{i\theta}$, we obtain
\[
 0=\frac{15}{16}c(\theta)-\frac{\vartheta}{2}A_\theta,
\]
the second equation in \eqref{pg:corner_equations}.
Multiply the two equations in \eqref{pg:corner_equations} by
$\vartheta$ and $\theta$, respectively. Adding eliminates $A_\theta$:
\[
 \vartheta\kappa_\vartheta=\frac{15}{16}(\theta+\vartheta)c(\theta)
 =\frac{15\pi}{8}c(\theta).
\]
Substituting $\kappa_\vartheta=(1-\pi^2/\vartheta^2)/48$ gives
\begin{equation}\label{pg:angle_value}
 c(\theta)=\frac{8\vartheta}{15\pi}\kappa_\vartheta
 =\frac1{90}\left(\frac\vartheta\pi-\frac\pi\vartheta\right).
\end{equation}
Substitution into \eqref{pg:truncated_corner_reduction} proves
\eqref{pg:truncated_mass}.
\hfill\(\square\)

\subsection{Proof of Proposition~\ref{sm:deficit}}\label{proof:curvature_local}
For the circle domains $D_k$ of \eqref{main:circle_domain}, we first
prove that the two one-sided limits of
\[
 \frac{\mu_H(ir)-\mu_{D_k}(ir)}{k}
\]
agree for each $r\ge0$. We denote their common value by $\psi(r)$ and prove that
$0\le\psi(r)\le Ce^{-cr}$. To obtain the expansion on the full layer
$0\le r\le A\log L$ in \eqref{sm:localcurve}, we keep the circle
remainder uniform for $0\le r\le A\log(1/|k|)$. We then compare
$L\Omega$ near each boundary point with two circle domains whose
curvatures bracket $\kappa(s)/L$.

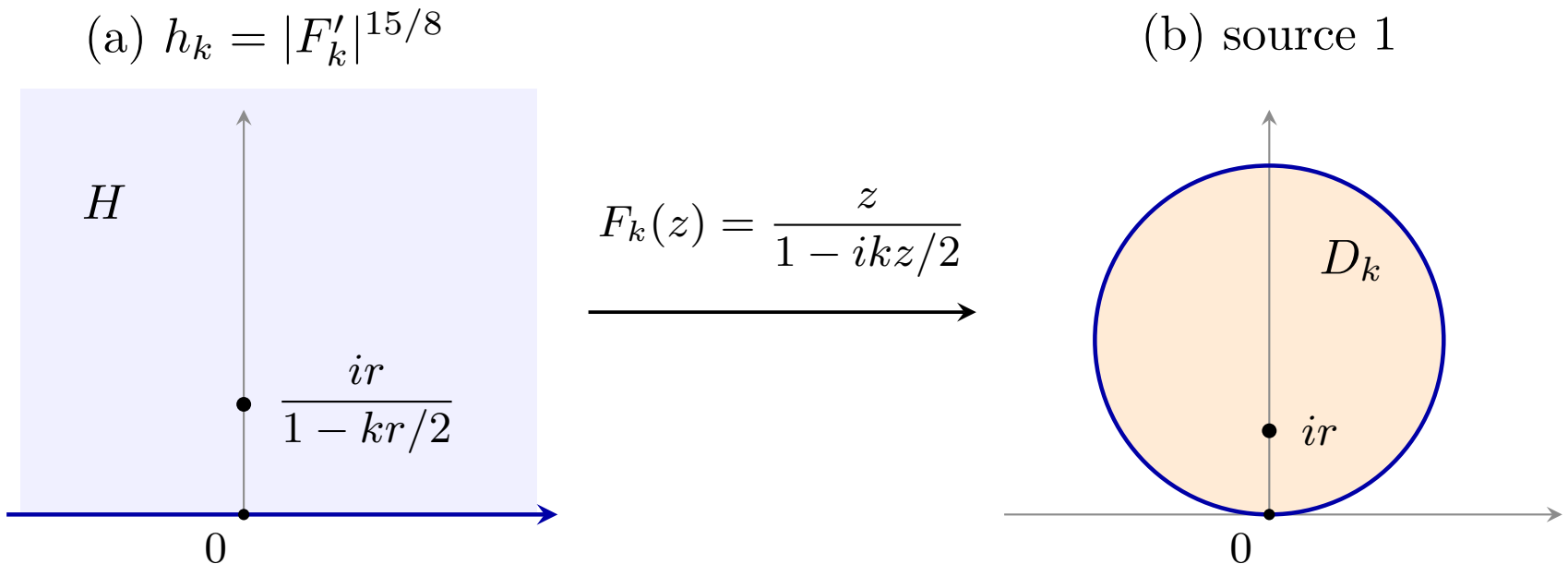
\begin{figure}[htbp]
 \centering
 {%
\begin{tikzpicture}[
  x=1cm,y=1cm,font=\small,>=stealth,
  boundary/.style={draw=blue!65!black,line width=.85pt},
  guide/.style={draw=black!45,line width=.4pt},
  labeltext/.style={font=\footnotesize,inner sep=1.5pt},
  panel/.style={font=\small,inner sep=2pt}
]
\path[use as bounding box] (-.4,-.55) rectangle (11,3.7);

\path[fill=blue!6] (-.25,0) rectangle (3.45,3.05);
\draw[boundary,->] (-.35,0)--(3.6,0);
\draw[guide,->] (1.35,0)--(1.35,2.9);
\fill (1.35,0) circle (1.15pt);
\node[labeltext,anchor=north east] at (1.29,-.08) {$0$};
\fill (1.35,.789473684) circle (1.5pt);
\node[labeltext,anchor=west] at (1.52,.789473684)
  {$\displaystyle\frac{ir}{1-kr/2}$};
\node at (.35,2.24) {$H$};
\node[panel] at (1.5,3.42)
  {(a) $h_k=|F_k'|^{15/8}$};

\draw[->,line width=.7pt] (3.82,1.45)--(6.6,1.45);
\node[labeltext] at (5.21,2.02)
  {$\displaystyle F_k(z)=\frac{z}{1-ikz/2}$};

\path[fill=orange!16] (8.7,1.25) circle (1.25);
\draw[guide,->] (6.8,0)--(10.8,0);
\draw[guide,->] (8.7,0)--(8.7,2.9);
\draw[boundary] (8.7,1.25) circle (1.25);
\fill (8.7,0) circle (1.15pt);
\node[labeltext,anchor=north east] at (8.64,-.08) {$0$};
\fill (8.7,.6) circle (1.5pt);
\node[labeltext,anchor=west] at (8.87,.6) {$ir$};
\node at (9.29,1.82) {$D_k$};
\node[panel] at (8.7,3.42) {(b) source $1$};
\end{tikzpicture} %
 }
 \caption{For $k>0$, $F_k$ maps the half-plane source $h_k$ and
 observation point $ir/(1-kr/2)$ to the unit source on $D_k$ and
 observation point $ir$.}
 \label{fig:circle_pullback}
\end{figure}

\noindent\textbf{The circle source.}
To compute the quotient, we pull the field and the observation point back to $H$ using the M\"obius map
\begin{equation}\label{sm:circlemap}
 F_k(w)=\frac{w}{1-ikw/2},\qquad
 F_k^{-1}(ir)=\frac{ir}{1-kr/2},\qquad |kr|\le1/2 .
\end{equation}
For $w=u+iv$ away from the pole, direct calculation gives
\[
 \Imm F_k(w)-\frac{k}{2}|F_k(w)|^2=\frac{v}{|1-ikw/2|^2}.
\]
Since $F_k^{-1}=F_{-k}$, {it follows from \eqref{main:circle_domain} that
\[
 F_k(H)=D_k\quad(k>0),\qquad
 F_k\bigl(H\setminus\{-2i/k\}\bigr)=D_k\quad(k<0).
\]}
Figure~\ref{fig:circle_pullback} shows the two observation
points when $k>0$.

{To pull back the unit magnetic field on $D_k$, take $K$
compactly contained in $D_k$ and set $z=F_k(w)$ in the integrated spin
$X_K=\int_K\sigma(z)\dd^2z$. }
{For distinct $z_1,\ldots,z_n\in\C$, let
$\langle\sigma_{z_1}\cdots\sigma_{z_n}\rangle_{\C}$ denote the full-plane
spin correlation at criticality and zero magnetic field
\citep[see][Remark~1.4, Eq.~(1.6)]{CHIspin}. Taking $n=2$ in that formula gives
$\langle\sigma_a\sigma_b\rangle_{\C}=|a-b|^{-1/4}$.
For odd $n$, the correlation vanishes by spin-flip symmetry.
Substituting $z_j=F_k(w_j)$ in the full-plane formula gives
\[
 \langle\sigma_{F_k(w_1)}\cdots\sigma_{F_k(w_n)}\rangle_{\C}
 =\left(\prod_{j=1}^{n}|F_k'(w_j)|^{-1/8}\right)
  \langle\sigma_{w_1}\cdots\sigma_{w_n}\rangle_{\C}.
\]}
In the preceding identity, reading off the factor corresponding to $w_j=w$ gives
\[
 \sigma(F_k(w))\ \longmapsto\ |F_k'(w)|^{-1/8}\sigma(w).
\]
For the area element, the Jacobian of $F_k$ gives
\[
 \dd^2z=|\det DF_k(w)|\dd^2w=|F_k'(w)|^2\dd^2w .
\]
Thus, the change of variables in $X_K$ yields
\[
 \int_K \sigma(z)\dd^2z
 \ \longmapsto\
 \int_{F_k^{-1}(K)} \sigma(w)\,
 \underbrace{|F_k'(w)|^{-1/8}}_{\text{spin}}\,
 \underbrace{|F_k'(w)|^2}_{\text{area}}\dd^2w .
\]
The product of these factors is the magnetic field density
$h_k(w)=|F_k'(w)|^{2-1/8}$ on $F_k^{-1}(K)$.
Differentiating $F_k$ in \eqref{sm:circlemap} gives
$F_k'(w)=(1-ikw/2)^{-2}$. For $w=u+iv$,
\[
 \left|1-\frac{ikw}{2}\right|^2
 =\left(1+\frac{kv}{2}\right)^2+\frac{k^2u^2}{4}
 =1+kv+\frac{k^2|w|^2}{4}.
\]
To expand $h_k$ at $k=0$, put $x=kv+k^2|w|^2/4$.
For $|kw|\le1/2$, we have $x^2=O(k^2|w|^2)$ since $|v|\le|w|$.
The Taylor expansion $(1+x)^{-15/8}=1-\tfrac{15}{8}x+O(x^2)$ then gives
\begin{equation}\label{sm:pullbacksource}
 \begin{aligned}
 h_k(w)&=|F_k'(w)|^{15/8}
       =(1+kv+k^2|w|^2/4)^{-15/8},\\
 h_k(w)&=1-\frac{15}{8}kv+O(k^2|w|^2),\qquad |kw|\le 1/2.
 \end{aligned}
\end{equation}
\par
Fix the observation point $p=F_k(w)$ and set $A=F_k^{-1}(K)$.
We write $\E[\sigma(p)Y]$ for the continuous density at $p$ of the measure
$U\mapsto\E[X_UY]$. Taking $D=K$ in \eqref{main:region_source_mean}
and passing to the density at $p$%
\footnote{Take $A=B_\varepsilon(p)$ and $D=K$ in
\eqref{main:region_source_mean} and divide by the area of the disk. This gives
\[
 \frac{1}{\pi\varepsilon^2}\int_{B_\varepsilon(p)}\mu_K(z)\dd^2z
 =\frac{1}{\E e^{X_K}}\,
   \frac{\E[X_{B_\varepsilon(p)}e^{X_K}]}{\pi\varepsilon^2}.
\]
As $\varepsilon\downarrow0$, the disk average on the left tends to $\mu_K(p)$
by continuity. The last quotient on the right tends to $\E[\sigma(p)e^{X_K}]$,
the continuous density at $p$ of $U\mapsto\E[X_Ue^{X_K}]$.} gives
\[
 \mu_K(p)=\frac{\E[\sigma(p)e^{X_K}]}{\E e^{X_K}} .
\]
We first transform the denominator and use the convention $\langle 1\rangle_{\C}=1$. In the $n$th moment of
$X_K$, set $z_j=F_k(u_j)$ for $1\le j\le n$. At each integrated point
the spin factor and the Jacobian multiply to $h_k(u_j)$ by
\eqref{sm:pullbacksource}. Thus
\[
 \begin{aligned}
 \E[X_K^n]
 &=\int_{K^n}{\langle\sigma_{z_1}\cdots\sigma_{z_n}\rangle_{\C}}\prod_{j=1}^n\dd^2z_j\\
 &=\int_{A^n}{\langle\sigma_{u_1}\cdots\sigma_{u_n}\rangle_{\C}}
   \prod_{j=1}^n\bigl[|F_k'(u_j)|^{-1/8}|F_k'(u_j)|^2\dd^2u_j\bigr]\\
 &=\int_{A^n}{\langle\sigma_{u_1}\cdots\sigma_{u_n}\rangle_{\C}}
   \prod_{j=1}^n h_k(u_j)\dd^2u_j\\
 &=\E\!\left[\left(\int_A h_k(u)\sigma(u)\dd^2u\right)^n\right].
 \end{aligned}
\]
Multiplying by $1/n!$ and summing over $n\ge0$ gives
\[
 \E e^{X_K}=\E\!\left[\exp\!\left(\int_A h_k(u)\sigma(u)\dd^2u\right)\right].
\]

The numerator has one additional spin at the fixed point $p$.
Under the same substitution, conformal covariance gives
{\[
 \langle\sigma_{F_k(w)}\sigma_{F_k(u_1)}\cdots\sigma_{F_k(u_n)}\rangle_{\C}
 = |F_k'(w)|^{-1/8}\left(\prod_{j=1}^n|F_k'(u_j)|^{-1/8}\right)
   \langle\sigma_w\sigma_{u_1}\cdots\sigma_{u_n}\rangle_{\C}.
\]}
Only $u_1,\ldots,u_n$ are integrated. Taking the factor at $w$ outside
the integral, we obtain
\[
 \begin{aligned}
 \E[\sigma(p)X_K^n]
 &=\int_{K^n}{\langle\sigma_p\sigma_{z_1}\cdots\sigma_{z_n}\rangle_{\C}}\prod_{j=1}^n\dd^2z_j\\
 &=|F_k'(w)|^{-1/8}\int_{A^n}{\langle\sigma_w\sigma_{u_1}\cdots\sigma_{u_n}\rangle_{\C}}
    \prod_{j=1}^n h_k(u_j)\dd^2u_j\\
 &=|F_k'(w)|^{-1/8}
   \E\!\left[\sigma(w)\left(\int_A h_k(u)\sigma(u)\dd^2u\right)^n\right].
 \end{aligned}
\]
The factor at $w$ is the same for every $n$. To sum with weights $1/n!$,
first integrate the fixed insertion over a bounded set, where
\eqref{model:source_exponential_moments} justifies expanding the exponential
under the expectation. Taking continuous densities gives
\[
 \E[\sigma(p)e^{X_K}]
 =|F_k'(w)|^{-1/8}
  \E\!\left[\sigma(w)\exp\!\left(\int_A h_k(u)\sigma(u)\dd^2u\right)\right].
\]
Dividing by $\E e^{X_K}$ and taking $f=h_k\1_{F_k^{-1}(K)}$ in
\eqref{proof:general_source_mean}, we obtain
\[
 \mu_K(F_k(w))
   =|F_k'(w)|^{-1/8}\mu_{h_k\1_{F_k^{-1}(K)}}(w).
\]
{ Take compact $K_m\uparrow D_k$. Their preimages exhaust $H$ except for the
pole when $k<0$, so
\[
 \1_{K_m}\uparrow\1_{D_k},\qquad
 h_k\1_{F_k^{-1}(K_m)}\uparrow h_k\1_H \quad\text{almost everywhere}.
\]
For either sequence $f_m\uparrow f$, fix $R>0$ and set
$f^{(R)}=(f\wedge R)\1_{B_R(0)}$ as in \eqref{proof:field_truncation}. Then
\[
 \mu_{f^{(R)}}(z)=\lim_{m\to\infty}\mu_{f_m\wedge f^{(R)}}(z)
 \le \lim_{m\to\infty}\mu_{f_m}(z)\le\mu_f(z),
\]
where the equality follows by monotone convergence of the nonnegative
numerator and denominator series in \eqref{proof:general_source_mean} as
$f_m\wedge f^{(R)}\uparrow f^{(R)}$ almost everywhere.
The first inequality follows from Lemma~\ref{proof:continuum_gks} applied to
$f_m\wedge f^{(R)}\le f_m$.
The second inequality holds since each bounded, compactly supported $f_m$
lies below $f^{(S)}$ for some $S=S(m)$, giving
$\mu_{f_m}(z)\le\mu_{f^{(S)}}(z)\le\mu_f(z)$ by the same lemma
and \eqref{proof:field_truncation}.
Letting $R\to\infty$ gives $\mu_{f_m}(z)\uparrow\mu_f(z)$ by
\eqref{proof:field_truncation}. The pullback identity therefore becomes
\[
 \mu_{D_k}(F_k(w))=|F_k'(w)|^{-1/8}\mu_{h_k\1_H}(w).
\]}
At $w=F_k^{-1}(ir)$ the remaining factor is $(1-kr/2)^{-1/4}$, giving
\begin{equation}\label{sm:insertionfactor}
 \mu_{D_k}(ir)
 =(1-kr/2)^{-1/4}
   \mu_{h_k\1_H}\!\left(\frac{ir}{1-kr/2}\right).
\end{equation}
To compare the half-plane mean in \eqref{sm:insertionfactor} with
$\mu_H(ir)$, add and subtract the mean in the unit field at the
pulled-back observation point. This gives
\begin{equation}\label{sm:pullback_mean_split}
 \begin{aligned}
 &\mu_{h_k\1_H}\!\left(\frac{ir}{1-kr/2}\right)-\mu_H(ir)\\
 &\quad=
 \underbrace{\mu_{h_k\1_H}\!\left(\frac{ir}{1-kr/2}\right)
             -\mu_H\!\left(\frac{ir}{1-kr/2}\right)}_{\text{change of field at the same point}}\\
 &\qquad+
 \underbrace{\mu_H\!\left(\frac{ir}{1-kr/2}\right)-\mu_H(ir)}
            _{\text{change of height in the unit field}} .
 \end{aligned}
\end{equation}
We estimate the first difference by linear response and the second by
Taylor expansion, then multiply the resulting mean by the spin factor
in \eqref{sm:insertionfactor}.

\noindent\textbf{The curvature response.}
For the field difference in \eqref{sm:pullback_mean_split}, we need the
response of the mean to a change of field at a prescribed point. We first
derive this response for bounded fields of compact support, then apply
it to truncations of the half-plane field.
{For bounded windows $U_1,U_2$, the two-spin bracket is determined by
\begin{equation}\label{sm:two_spin_windows}
 \int_{U_1\times U_2}\langle\sigma(z_1)\sigma(z_2)\rangle_f
      \dd^2z_1\dd^2z_2=\langle X_{U_1}X_{U_2}\rangle_f.
\end{equation}}
Under the tilted law \eqref{proof:general_source_mean}, the spin covariance is
\begin{equation}\label{model:source_kernels}
 C_f(z,w)=\langle\sigma(z)\sigma(w)\rangle_f-\mu_f(z)\mu_f(w).
\end{equation}
Let $f,g$ be bounded real functions of compact support with
$f+s g\ge0$ for $\alpha\le s\le\beta$. For a bounded measurable set $U$, the exponential moments
in \eqref{model:source_exponential_moments} allow differentiation of
\eqref{proof:general_source_mean} under the expectation. By \eqref{sm:two_spin_windows},
\[
 \frac{\dd}{\dd s}\langle X_U\rangle_{f+sg}
 =\Cov_{f+sg}(X_U,\Phi(g))
 =\int_U\int_{\R^2}g(w)C_{f+sg}(z,w)\dd^2w\,\dd^2z.
\]
Fix $s\in[\alpha,\beta]$ and put $h=f+sg\ge0$. At mesh $a$, let
$h_k^{(a)}\ge0$ be the site fields of $h$ and write
$\widehat\sigma_i=\sigma_i-\E_{th,a}[\sigma_i]$. By lattice GHS
\citep[Theorem~2, Eqs.~(2.8) and~(2.10)]{GHS1970},
\[
 \frac{\dd}{\dd t}\Cov_{th,a}(\sigma_i,\sigma_j)
 =\sum_k h_k^{(a)}\E_{th,a}[\widehat\sigma_i\widehat\sigma_j\widehat\sigma_k]
 \le0,\qquad 0\le t\le1.
\]
Integrating in $t$ and summing with the nonnegative cell weights of the bounded
windows $U,V$, as in the proof of \eqref{sp:shell_variance}, gives
\[
 \begin{aligned}
 0\le\Cov_h(X_U,X_V)
 &=\lim_{a\downarrow0}\Cov_{h,a}(X_U^{(a)},X_V^{(a)})\\
 &\le\lim_{a\downarrow0}\Cov_{0,a}(X_U^{(a)},X_V^{(a)})
   =\Cov_0(X_U,X_V)\\
 &=\int_{U\times V}|z-w|^{-1/4}\dd^2z\,\dd^2w .
 \end{aligned}
\]
The lower bound follows from Lemma~\ref{proof:continuum_gks} with tests
$\1_U,\1_V$. The limits use joint convergence and uniform integrability as in
its proof, and the last equality is \eqref{main:random_variables}.
Taking $U,V$ to be shrinking squares of equal side length in
\eqref{sm:two_spin_windows}--\eqref{model:source_kernels} gives, by Lebesgue differentiation,
\[
 0\le C_{f+sg}(z,w)\le |z-w|^{-1/4}\qquad\text{for almost every }(z,w).
\]
Since $g$ is bounded with compact support, local integrability of this bound
and Fubini's theorem give, for $\alpha\le\lambda\le\beta$,
\[
 \int_U\!\big[\mu_{f+\lambda g}(z)-\mu_{f+\alpha g}(z)\big]\dd^2z
 =\int_U\!\left[\int_\alpha^\lambda\!\int_{\R^2}g(w)C_{f+sg}(z,w)
                    \dd^2w\,\dd s\right]\dd^2z .
\]
Equality of the integrals for every $U$ gives equality of the two
functions of $z$ almost everywhere.

To pass from this almost-everywhere identity to a prescribed observation
point, we use the following continuity lemma.

\begin{lemma}[Continuity of the mean and covariance]\label{sm:source_joint_continuity}
Let $f,g$ be bounded, compactly supported real Borel functions on $\C$,
with $f+sg\ge0$ for every $s\in[\alpha,\beta]$. Then
$(z,s)\mapsto\mu_{f+sg}(z)$ is continuous on $\C\times[\alpha,\beta]$,
and $(z,w,s)\mapsto C_{f+sg}(z,w)$ is continuous for
$z,w\in\C$, $z\ne w$, and $s\in[\alpha,\beta]$.
\end{lemma}
The proof is given in Appendix~\ref{app:source_joint_continuity}.

By Lemma~\ref{sm:source_joint_continuity}, the almost-everywhere bound
$0\le C_{f+sg}(z,w)\le |z-w|^{-1/4}$ extends to every $z\ne w$.
Hence, for each fixed $z$,
\[
 \int_{|w-z|<\eta}|g(w)|C_{f+sg}(z,w)\dd^2w
 \le \frac{8\pi}{7}\|g\|_\infty\eta^{7/4}.
\]
Dominated convergence on $|w-z|\ge\eta$ and the uniform bound on the
discarded disk give continuity of the full integral in $(z,s)$.
The integrated identity therefore holds at every $z$,
\[
 \mu_{f+\lambda g}(z)-\mu_{f+\alpha g}(z)
 =\int_\alpha^\lambda\!\int_{\R^2}g(w)C_{f+sg}(z,w)\dd^2w\,\dd s .
\]
Differentiating in $\lambda$ gives
\begin{equation}\label{model:linear_response}
 \frac{\dd}{\dd\lambda}\mu_{f+\lambda g}(z)
 =\int g(w)C_{f+\lambda g}(z,w)\dd^2w,
 \qquad \alpha<\lambda<\beta.
\end{equation}
The same formula gives the one-sided derivatives at the endpoints.

We first evaluate the response at $ir$, the observation point for $k=0$.
For fixed $w=u+iv\in H$, differentiating \eqref{sm:pullbacksource} gives
$\left.\partial_k h_k(w)\right|_{k=0}=-15v/8$.
For $D=H\cap B_T(0)$, take $f=\1_D$ and
$g(w)=-\tfrac{15}{8}v\,\1_D(w)$ in \eqref{model:linear_response}.
At the observation point $ir$, this gives
\[
 \left.\frac{\dd}{\dd\lambda}\mu_{f+\lambda g}(ir)\right|_{\lambda=0}
 =\int_D g(w)C_{\1_D}(ir,w)\dd^2w
 =-\frac{15}{8}\int_D v\,C_{\1_D}(ir,w)\dd^2w.
\]
To pass from $D$ to $H$ as $T\to\infty$, we need to control
{\begin{equation}\label{sm:half_plane_source_response}
 \int_H \left.\partial_k h_k(w)\right|_{k=0} C_{\1_H}(ir,w)\dd^2w
 =-\frac{15}{8}\int_H v C_{\1_H}(ir,w)\dd^2w.
\end{equation}}
To bound this integral we use the total covariance in part~\textup{(i)}
of the following lemma and the tail estimate in part~\textup{(ii)}.
The derivative bounds in part~\textup{(i)} also apply to the height
difference in \eqref{sm:pullback_mean_split}.
\begin{lemma}\label{geo:circle_input}
\textup{(i) Mean derivatives.}
For each compact $I\subset(0,\infty)$ and each integer $j\ge0$,
\begin{align}
 \sup_{h\in I,\ r\ge0}|\partial_h^j\mu_{h\1_H}(ir)|&<\infty,
 \label{sm:ampbound}\\
 \partial_h\mu_{h\1_H}(ir)&=\int_H C_{h\1_H}(ir,w)\dd^2w,
 \label{sm:ampresponse}\\
 \mu_{h\1_H}(ir)&=h^{1/15}\mu_H(ih^{8/15}r).
 \label{sm:ampscaling}
\end{align}
The deficit $\rho(r)=B-\mu_H(ir)$ from \eqref{main:flat_deficit_profile} is smooth for $r>0$, with
\begin{equation}\label{sm:weighted_derivatives}
 \sup_{r>0}\{|r\rho'(r)|+|r^2\rho''(r)|\}<\infty,
 \qquad r^2\rho'(r)\longrightarrow0\quad(r\downarrow0).
\end{equation}
\textup{(ii) Weighted covariances.}
For $h\in I$ and $T\ge C_1(1+r)$, the tails about $0$ and $ir$ satisfy
\begin{equation}\label{sm:tailfirst}
 \begin{aligned}
 \int_{H\cap\{|w|>T\}}|w|C_{h\1_H}(ir,w)\dd^2w
 &\le CT^{-1}\log^p(2+T),\\
 \int_{H\cap\{|w-ir|>T\}}|w-ir|C_{h\1_H}(ir,w)\dd^2w
 &\le CT^{-1}\log^p(2+T).
 \end{aligned}
\end{equation}
The truncated second moment satisfies
\begin{equation}\label{sm:truncatedsecond}
 \int_{H\cap\{|w|\le T\}}|w|^2C_{h\1_H}(ir,w)\dd^2w
 \le C(1+r)^2+C\log^{p+1}(2+T),
\end{equation}
where the constants $C_1,C,p<\infty$ depend on $I$.
\end{lemma}
The integral in \eqref{sm:half_plane_source_response} equals $-15J(r)/8$,
so it suffices to bound
\[
 J(r)=\int_H v\,C_{\1_H}(ir,u+iv)\dd u\dd v .
\]
By Lemma~\ref{proof:continuum_gks}, the covariance of two window
magnetizations is nonnegative under $\1_{H\cap B_R(0)}$. Shrinking the
windows to $ir$ and $w\ne ir$ and using Lemma~\ref{sm:source_joint_continuity}
gives $C_{\1_{H\cap B_R(0)}}(ir,w)\ge0$. Passing to the limit in the
one- and two-spin expectations in \eqref{model:source_kernels} gives
\[
 C_{\1_H}(ir,w)=\lim_{R\to\infty}C_{\1_{H\cap B_R(0)}}(ir,w)\ge0 .
\]
Since $v\ge0$ on $H$, this gives $J(r)\ge0$.
For the upper bound, take $T=C_1(1+r)$. Using $v\le T$ on $H\cap B_T(0)$
and $v\le |w|$ on $H\setminus B_T(0)$, we obtain
\[
 \begin{aligned}
 J(r)&\le T\int_H C_{\1_H}(ir,w)\dd^2w
       +\int_{H\setminus B_T(0)} |w|C_{\1_H}(ir,w)\dd^2w\\
     &\le CT+CT^{-1}\log^p(2+T).
 \end{aligned}
\]
For the second inequality, \eqref{sm:ampresponse} and \eqref{sm:ampbound}
bound the first integral uniformly in $r$, and \eqref{sm:tailfirst}
bounds the second. Since $T=C_1(1+r)$ and $T^{-1}\log^p(2+T)$ is bounded
for $T\ge C_1$, we conclude that
\begin{equation}\label{sm:weighted_covariance}
 0\le J(r)=\int_H v C_{\1_H}(ir,u+iv)\dd u\dd v\le C(1+r).
\end{equation}

The calculation at $ir$
in \eqref{sm:half_plane_source_response} suggests the first-order term
$-15kJ(r)/8$, which is $O(|k|(1+r))$ by \eqref{sm:weighted_covariance}.
The following lemma proves this expansion for the field difference in
\eqref{sm:pullback_mean_split} at $ir/(1-kr/2)$, with a remainder uniform
for $0\le r\le A\log(1/|k|)$ that includes the contribution from $|kw|>1/2$.
\begin{lemma}\label{geo:source_remainder}
For each fixed $A>0$, there is a finite $M\ge0$ such that, uniformly for
$0\le r\le A\log(1/|k|)$ as $k\to0$ through nonzero values,
\begin{equation}\label{geo:source_combined_bound}
 \mu_{h_k\1_H}\!\left(\frac{ir}{1-kr/2}\right)
 =\mu_H\!\left(\frac{ir}{1-kr/2}\right)-\frac{15}{8}kJ(r)
  +O_A\!\left(|k|^{4/3}\log^M(1/|k|)\right).
\end{equation}
\end{lemma}
{ Equation~\eqref{geo:source_combined_bound} gives the first difference
in \eqref{sm:pullback_mean_split} with its uniform remainder.
In the second difference only the observation height changes.
For $0<r\le A\log(1/|k|)$ and small $|k|$,
\[
 \frac r2\le\frac r{1-kr/2}\le 2r,\qquad
 \frac r{1-kr/2}-r=\frac{kr^2}{2(1-kr/2)}
                  =\frac{kr^2}{2}+O(k^2r^3).
\]
The height increment gives the coefficient
\[
 \left.\frac{\dd}{\dd k}\mu_H\!\left(\frac{ir}{1-kr/2}\right)\right|_{k=0}
 =-\rho'(r)\left.\partial_k\frac{r}{1-kr/2}\right|_{k=0}
 =-\frac{r^2}{2}\rho'(r).
\]
To bound the remainder uniformly in $r$, Taylor's formula and
\eqref{sm:weighted_derivatives} on $[r/2,2r]$ give
\[
 \left|\mu_H\!\left(\frac{ir}{1-kr/2}\right)-\mu_H(ir)
                  +\frac{kr^2}{2}\rho'(r)\right|
 \le \frac C r\,k^2r^3+\frac C{r^2}(kr^2)^2\le Ck^2r^2 .
\]}
The remaining factor in \eqref{sm:insertionfactor} has derivative
$\left.\partial_k(1-kr/2)^{-1/4}\right|_{k=0}=r/8$.
Its Taylor expansion and the preceding height estimate give
\begin{equation}\label{sm:circle_taylor}
 \begin{aligned}
 \mu_H\!\left(\frac{ir}{1-kr/2}\right)
 &=\mu_H(ir)-\frac{kr^2}{2}\rho'(r)+O(k^2(1+r)^2),\\
 (1-kr/2)^{-1/4}&=1+\frac{kr}{8}+O(k^2r^2).
 \end{aligned}
\end{equation}
Adding the field and height differences in \eqref{sm:pullback_mean_split}
to $\mu_H(ir)$ gives the bracket below, by \eqref{geo:source_combined_bound}
and \eqref{sm:circle_taylor}. Multiplying by the spin factor as in
\eqref{sm:insertionfactor} gives
\[
 \begin{aligned}
 \mu_{D_k}(ir)
 ={}&\bigl(1+kr/8+O(k^2r^2)\bigr)\\
 &{}\times\left[\mu_H(ir)-\tfrac{15}{8}kJ(r)-\tfrac{kr^2}{2}\rho'(r)
               +O_A\!\left(|k|^{4/3}\log^M(1/|k|)\right)\right].
 \end{aligned}
\]
By \eqref{sm:weighted_derivatives} and \eqref{sm:weighted_covariance}, the
quadratic products are $O(k^2(1+r)^2)$ throughout the layer.
Since $B-\mu_{D_k}(ir)-\rho(r)=\mu_H(ir)-\mu_{D_k}(ir)$, subtraction
and division by $k$ give
\begin{equation}\label{sm:circle_mean_expansion}
 \begin{aligned}
 \frac{B-\mu_{D_k}(ir)-\rho(r)}{k}
 &=\frac{15}{8}J(r)+\frac{r^2}{2}\rho'(r)-\frac r8\mu_H(ir)\\
 &\quad+O_A\!\left(|k|^{1/3}\log^M(1/|k|)\right).
 \end{aligned}
\end{equation}
{At $r=0$ the observation point stays at the origin and the spin factor
equals one. Thus only the field difference remains, and
\eqref{sm:insertionfactor} and \eqref{geo:source_combined_bound} give
\[
 \frac{B-\mu_{D_k}(0)-\rho(0)}{k}
 =\frac{\mu_H(0)-\mu_{h_k\1_H}(0)}{k}
 =\frac{15}{8}J(0)+O_A\!\left(|k|^{1/3}\log^M(1/|k|)\right).
\]}
Since $|k|^{1/3}\log^M(1/|k|)\to0$, the derivative
\eqref{main:curvature_response} exists and is given by
\begin{equation}\label{sm:Jpsi}
 \begin{aligned}
 \psi(r)&=\frac{15}{8}J(r)+\frac{r^2}{2}\rho'(r)-\frac r8\mu_H(ir),
                  &&r>0,\\
 \psi(0)&=\frac{15}{8}J(0).
 \end{aligned}
\end{equation}
Thus uniformly for $0\le r\le A\log(1/|k|)$,
\begin{equation}\label{sm:circleexpansion}
 B-\mu_{D_k}(ir)=\rho(r)+k\psi(r)
       +O_A\!\left(|k|^{4/3}\log^M(1/|k|)\right).
\end{equation}

\noindent\textbf{Positivity and decay.}
The coefficient in \eqref{sm:circleexpansion} is the limit of the
circle difference quotient. To determine its sign, we compare the
circle domains before taking that limit. Domain monotonicity
\eqref{sp:domain_order} gives
\[
 k_1<k_2\quad\Longrightarrow\quad D_{k_2}\subset D_{k_1}
 \quad\Longrightarrow\quad\mu_{D_{k_2}}\le\mu_{D_{k_1}}.
\]
Since $D_0=H$, the quotient $(\mu_H(ir)-\mu_{D_k}(ir))/k$ is nonnegative
for either sign of $k$. Taking the limit gives $\psi(r)\ge0$ for each $r\ge0$.

To bound this nonnegative response for large $r$, we estimate the circle
deficit $B-\mu_{D_k}(ir)$ by screening and use it in
\eqref{sm:circleexpansion}. For $0<k\le1$, \eqref{main:circle_domain}
gives $D_k=k^{-1}D_1$, the disk of radius $1/k$ centered at $i/k$.
Thus for $0<kr\le1$,
\[
 \operatorname{dist}(ir,D_k^c)=\frac1k-\left|r-\frac1k\right|=r.
\]
By \eqref{sp:pointwise_screening}, $B-\mu_{D_k}(ir)\le Ce^{-cr}$,
with $C,c$ independent of $k$ since $D_k$ is a dilation of $D_1$.
Fix $A\ge2/c$. For sufficiently small $k>0$, suppose that
\begin{align}
 0<r &\le A\log(1/k), \label{sm:decay_range_r}\\
 kr &\le 1. \label{sm:decay_range_kr}
\end{align}
Then \eqref{sm:circleexpansion} gives
\[
 \begin{aligned}
 0\le k\psi(r)
 &\le B-\mu_{D_k}(ir)-\rho(r)+C_A k^{4/3}\log^M(1/k)\\
 &\le Ce^{-cr}+C_A k^{4/3}\log^M(1/k),
 \end{aligned}
\]
where the last inequality uses screening and $\rho(r)\ge0$.

Dividing by $k$ gives
\[
 \psi(r)\le C\frac{e^{-cr}}{k}+C_A k^{1/3}\log^M(1/k).
\]
Since $\psi(r)$ is independent of $k$, we can choose $k=e^{-cr/2}$ to
make both terms decay exponentially in $r$. Indeed,
$A\log(1/k)=(Ac/2)r\ge r$ verifies \eqref{sm:decay_range_r} for every
$r>0$, and $kr=r e^{-cr/2}\to0$ verifies \eqref{sm:decay_range_kr}
for all sufficiently large $r$. Substitution gives
\[
 \psi(r)\le Ce^{-cr/2}+C_A e^{-cr/6}(cr/2)^M\le Ce^{-cr/12},
\]
since $r^M e^{-cr/12}$ is bounded.

For bounded $r>0$, the three terms of \eqref{sm:Jpsi} are controlled by
\[
 J(r)\le C(1+r),\qquad r\mu_H(ir)\le Br,\qquad
 r^2|\rho'(r)|=r\,|r\rho'(r)|\le Cr
\]
using \eqref{sm:weighted_covariance}, $0\le\mu_H(ir)\le B$, and
\eqref{sm:weighted_derivatives}, respectively. At $r=0$,
\eqref{sm:Jpsi} gives $\psi(0)=15J(0)/8<\infty$.
Increasing $C$ to cover the bounded interval and renaming the decay rate
gives
\begin{equation}\label{sm:profilesexp}
 0\le\psi(r)\le Ce^{-cr},\qquad r\ge0.
\end{equation}

\noindent\textbf{The general smooth boundary.}
We now use the circle expansion \eqref{sm:circleexpansion} to prove
\eqref{sm:localcurve} for $L\Omega$. Fix the arclength $s$ on $\partial\Omega$.
Translate $L\zeta(s)$ to the origin and rotate the unit tangent $\zeta'(s)$
to $1$. Since $\partial\Omega$ is oriented counterclockwise, the inward
normal $n(s)=i\zeta'(s)$ then points along the positive imaginary axis.
In these coordinates the observation point in \eqref{main:boundary_coordinates}
has $u=0$ and $v=r$.
\[
 \begin{gathered}
 z=L\zeta(s)+u\zeta'(s)+vn(s)\ \longmapsto\ u+iv,\qquad
 L\zeta(s)+rn(s)\ \longmapsto\ ir .\\[4pt]
 
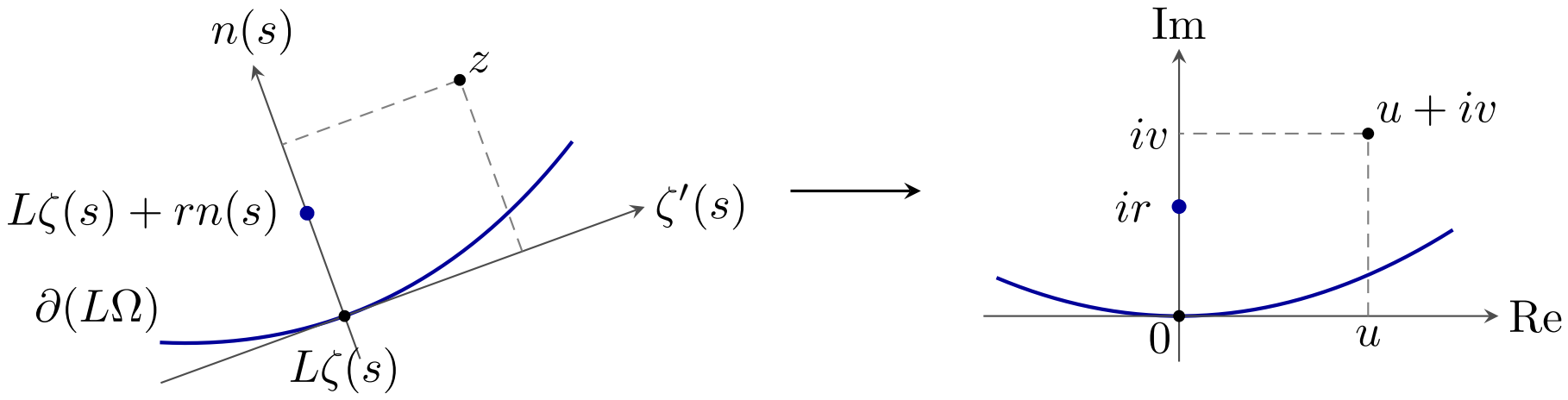
{%
\begin{tikzpicture}[x=1cm,y=1cm,>=stealth,font=\small,color=black,
  axis/.style={->,black!70,thin},
  arc/.style={blue!60!black,thick},
  observed/.style={fill=blue!60!black},
  projection/.style={densely dashed,black!50,thin}]
  \foreach \offset/\angle in {0/20,6.4/0}{
    \begin{scope}[shift={(\offset,0)},rotate=\angle]
      \draw[arc] plot[domain=-1.4:2.1,samples=40] (\x,{.15*\x*\x});
      \draw[axis] (-1.5,0)--(2.45,0);
      \draw[axis] (0,-.35)--(0,2.05);
      \draw[projection] (1.45,0)--(1.45,1.4)--(0,1.4);
      \fill (0,0) circle (1.3pt);
      \fill[observed] (0,.84) circle (1.6pt);
      \fill (1.45,1.4) circle (1.3pt);
    \end{scope}
  }
  \begin{scope}[rotate=20]
    \node[below=3pt] at (0,0) {$L\zeta(s)$};
    \node[left=2pt] at (0,.84) {$L\zeta(s)+rn(s)$};
    \node[above right,inner sep=1.5pt] at (1.45,1.4) {$z$};
    \node[right,inner sep=2pt] at (2.45,0) {$\zeta'(s)$};
    \node[above,inner sep=2pt] at (0,2.05) {$n(s)$};
    \node[above left,inner sep=2pt] at (-1.32,.261) {$\partial(L\Omega)$};
  \end{scope}
  \draw[->,semithick] (3.42,.96)--(4.42,.96);
  \begin{scope}[shift={(6.4,0)}]
    \node[below left,inner sep=1.5pt] at (0,0) {$0$};
    \node[left=2pt] at (0,.84) {$ir$};
    \node[above right,inner sep=1.5pt] at (1.45,1.4) {$u+iv$};
    \node[below,inner sep=2pt] at (1.45,0) {$u$};
    \node[left,inner sep=2pt] at (0,1.4) {$iv$};
    \node[right,inner sep=2pt] at (2.45,0) {$\mathrm{Re}$};
    \node[above,inner sep=2pt] at (0,2.05) {$\mathrm{Im}$};
  \end{scope}
\end{tikzpicture} %
 }
 \end{gathered}
\]
At this observation point we compare
\[
 \mu_{L\Omega}\bigl(L\zeta(s)+rn(s)\bigr)
 \quad\text{with}\quad
 \mu_{D_{k_+}}(ir)\quad\text{and}\quad\mu_{D_{k_-}}(ir),
 \qquad k_-<\frac{\kappa(s)}{L}<k_+ .
\]
Take
\begin{equation}\label{sm:circle_comparison_scales}
 R=L^{2/3},\qquad R^{-2}=R/L^2=L^{-4/3}.
\end{equation}
Near $u=0$, the branch of $\partial D_k$ through the origin in
\eqref{main:circle_domain} is
\[
 v=\frac{ku^2}{1+\sqrt{1-k^2u^2}}
   =\frac{k}{2}u^2+O(|k|^3u^4),\qquad |ku|\le 1/2 .
\]
The $C^3$ Taylor bound for $\partial\Omega$ is uniform in $s$.
For the dilated boundary
$\partial(L\Omega)$ on $|u|\le4R$, this bound gives
\begin{equation}\label{sm:dilated_boundary_graph}
 v=\frac{\kappa(s)}{2L}u^2+O(|u|^3/L^2).
\end{equation}
For the circle boundary $\partial D_k$, take $|u|\le4R$ and
$|k|\le(\|\kappa\|_\infty+1)/L$. Then
\[
 |ku|\le4(\|\kappa\|_\infty+1)R/L\longrightarrow0,\qquad
 |k|^3u^4\le16(\|\kappa\|_\infty+1)^3\,\frac{R^2u^2}{L^3}.
\]
The remainders for $\partial(L\Omega)$ and $\partial D_k$ are thus bounded by
$C|u|^3/L^2$ and $CR^2u^2/L^3$, respectively, with $C$ depending only on
$\Omega$. Choose $C_0\ge10C$, then take $L$ large enough that $C_0R/L\le1$.
Both curvatures $\kappa(s)/L\pm C_0R/L^2$ then satisfy the bound on $|k|$.
Substituting them in the circle expansion gives
\begin{equation}\label{sm:circle_comparison_geometry}
 k_\pm=\frac{\kappa(s)}L\pm\frac{C_0R}{L^2},\qquad
 \partial D_{k_\pm}:\quad
 v=\frac{k_\pm}{2}u^2+O(R^2u^2/L^3),\qquad |u|\le4R.
\end{equation}
{
For $|u|\le4R$, the two graph errors in
\eqref{sm:dilated_boundary_graph} and \eqref{sm:circle_comparison_geometry}
together are bounded by
\[
 C\frac{|u|^3}{L^2}+C\frac{R^2u^2}{L^3}
 \le C(4+R/L)\frac{Ru^2}{L^2}
 \le \frac{C_0Ru^2}{2L^2}
 =\frac12\left|k_\pm-\frac{\kappa(s)}L\right|u^2 .
\]
Thus, on $|u|\le4R$, the graph of $\partial(L\Omega)$
lies above $\partial D_{k_-}$ and below $\partial D_{k_+}$. For large $L$, we
have $4R<L\tau$ and $4R|k_\pm|\to0$, where $\tau$ is the tubular radius of
$\partial\Omega$, so no other part of $\partial(L\Omega)$ or $\partial D_{k_\pm}$
enters $B_{4R}$. Since each region lies above its boundary graph, this ordering
yields (Figure~\ref{fig:smooth_curvature}(b))}
\begin{equation}\label{sm:circle_patch_order}
 \begin{gathered}
 D_{k_+}\cap B_{4R}\subset L\Omega\cap B_{4R}
                         \subset D_{k_-}\cap B_{4R},\\
 L\Omega\cap D_{k_+}\subset L\Omega\subset L\Omega\cup D_{k_-},\\
 \1_{L\Omega\cap D_{k_+}}=\1_{D_{k_+}},\qquad
 \1_{L\Omega\cup D_{k_-}}=\1_{D_{k_-}}\qquad\text{on } B_{4R}.
 \end{gathered}
\end{equation}
By domain monotonicity \eqref{sp:domain_order}, in these coordinates,
\[
 \mu_{L\Omega\cap D_{k_+}}(ir)
 \le\mu_{L\Omega}(ir)
 \le\mu_{L\Omega\cup D_{k_-}}(ir).
\]
By \eqref{sm:circle_patch_order}, the lower and upper fields agree
with the respective circle fields on $B_{4R}$. It remains to bound
the effect at $ir$ of their differences outside $B_{4R}$.
\begin{lemma}\label{geo:tangent_localization}
For each fixed $A>0$, there are $C,M<\infty$ such that, uniformly in
boundary arclength $s$ and $0\le r\le A\log L$, for all sufficiently large $L$,
\begin{align}
 \mu_{D_{k_+}}(ir)-CR^{-2}\log^M R
 &\le\mu_{L\Omega}(L\zeta(s)+rn(s))\notag\\
 &\le\mu_{D_{k_-}}(ir)+CR^{-2}\log^M R.
 \label{sm:tangent_circle_comparison}
\end{align}
Here $R$ and $k_\pm$ are given by \eqref{sm:circle_comparison_scales} and
\eqref{sm:circle_comparison_geometry}.
\end{lemma}
By \eqref{sm:tangent_circle_comparison}, we have
\begin{equation}\label{sm:circle_deficit_bounds}
 \begin{aligned}
 B-\mu_{D_{k_-}}(ir)-CR^{-2}\log^M R
 &\le B-\mu_{L\Omega}(L\zeta(s)+rn(s))\\
 &\le B-\mu_{D_{k_+}}(ir)+CR^{-2}\log^M R .
 \end{aligned}
\end{equation}
For $0<|k_\pm|\le C/L$ and large $L$, we have
$r\le A\log L\le 2A\log(1/|k_\pm|)$. Thus \eqref{sm:circleexpansion}
with layer constant $2A$ applies to both nonzero curvatures.
Since $u^{4/3}\log^M(1/u)$ is increasing for all sufficiently small $u>0$,
\begin{equation}\label{sm:uniform_circle_remainder}
 \sup_{0<|k|\le C/L}|k|^{4/3}\log^M(1/|k|)
 \le CL^{-4/3}(\log L)^M.
\end{equation}
At $k_\pm=0$ the half-plane profile is exact. For either sign,
\eqref{sm:circle_comparison_geometry} and \eqref{sm:profilesexp} give
\[
 \left|k_\pm-\frac{\kappa(s)}L\right|\psi(r)
  =\frac{C_0R}{L^2}\psi(r)\le C\frac R{L^2}.
\]
Apply the circle expansion
\eqref{sm:circleexpansion} with $k=k_-$ and $k=k_+$ to the lower and upper
bounds in \eqref{sm:circle_deficit_bounds}, respectively. Using \eqref{sm:uniform_circle_remainder}
and the bound on $|k_\pm-\kappa(s)/L|\psi(r)$ gives
\begin{equation}\label{sm:local_error_balance}
 \begin{aligned}
 &\left|B-\mu_{L\Omega}(L\zeta(s)+rn(s))
           -\rho(r)-\frac{\kappa(s)}L\psi(r)\right|\\
 &\qquad\le C\left\{R^{-2}\log^M R+\frac R{L^2}
                         +L^{-4/3}(\log L)^M\right\}.
 \end{aligned}
\end{equation}
With $R=L^{2/3}$, the right-hand side of \eqref{sm:local_error_balance}
is $O(L^{-4/3}(\log L)^M)$ uniformly throughout the layer.
This proves \eqref{sm:localcurve}.
\hfill\(\square\)

\subsection{Proof of Proposition~\ref{sm:flux}}\label{proof:curvature_flux}
For a constant field of strength $h>0$ on the whole plane, take $f=h\1_{\R^2}$ in \eqref{model:source_kernels}.
To evaluate the profile integral in \eqref{sm:fluxvalue}, we prove in turn
\[
 \int_0^\infty[\psi(r)-r\rho(r)]\dd r
 =\frac{15}{32}\int_{\R^2}|z|^2C_{\1_{\R^2}}(z,0)\dd^2z,\qquad
 \int_{\R^2}|z|^2C_{\1_{\R^2}}(z,0)\dd^2z=\frac{32}{675\pi}.
\]

\noindent\textbf{The profile integral.}
The scaling relation
\eqref{sm:ampscaling} reads
\[
 \mu_{h\1_H}(ir)=h^{1/15}\mu_H(ih^{8/15}r),\qquad h>0.
\]
For fixed $r>0$, differentiating at $h=1$ and using $\mu_H(ir)=B-\rho(r)$ from \eqref{main:flat_deficit_profile} gives
\[
 \left.\partial_h\bigl[h^{1/15}\mu_H(ih^{8/15}r)\bigr]\right|_{h=1}
 =\frac1{15}\mu_H(ir)-\frac8{15}r\rho'(r).
\]
Using \eqref{sm:ampresponse} for the field derivative and multiplying by $15/8$, we obtain
\begin{equation}\label{sm:profile_response}
 \frac{15}{8}\int_H C_{\1_H}(ir,u+iv)\dd u\dd v
 =\frac18\mu_H(ir)-r\rho'(r).
\end{equation}
In \eqref{sm:Jpsi}, insert $J(r)$ from \eqref{sm:weighted_covariance}
and substitute for $r\mu_H(ir)/8$ using \eqref{sm:profile_response}. Then
\begin{equation}\label{sm:profile_covariance_formula}
 \psi(r)=\frac{15}{8}\int_H(v-r)C_{\1_H}(ir,u+iv)\dd u\dd v
                  -\frac{r^2}{2}\rho'(r).
\end{equation}

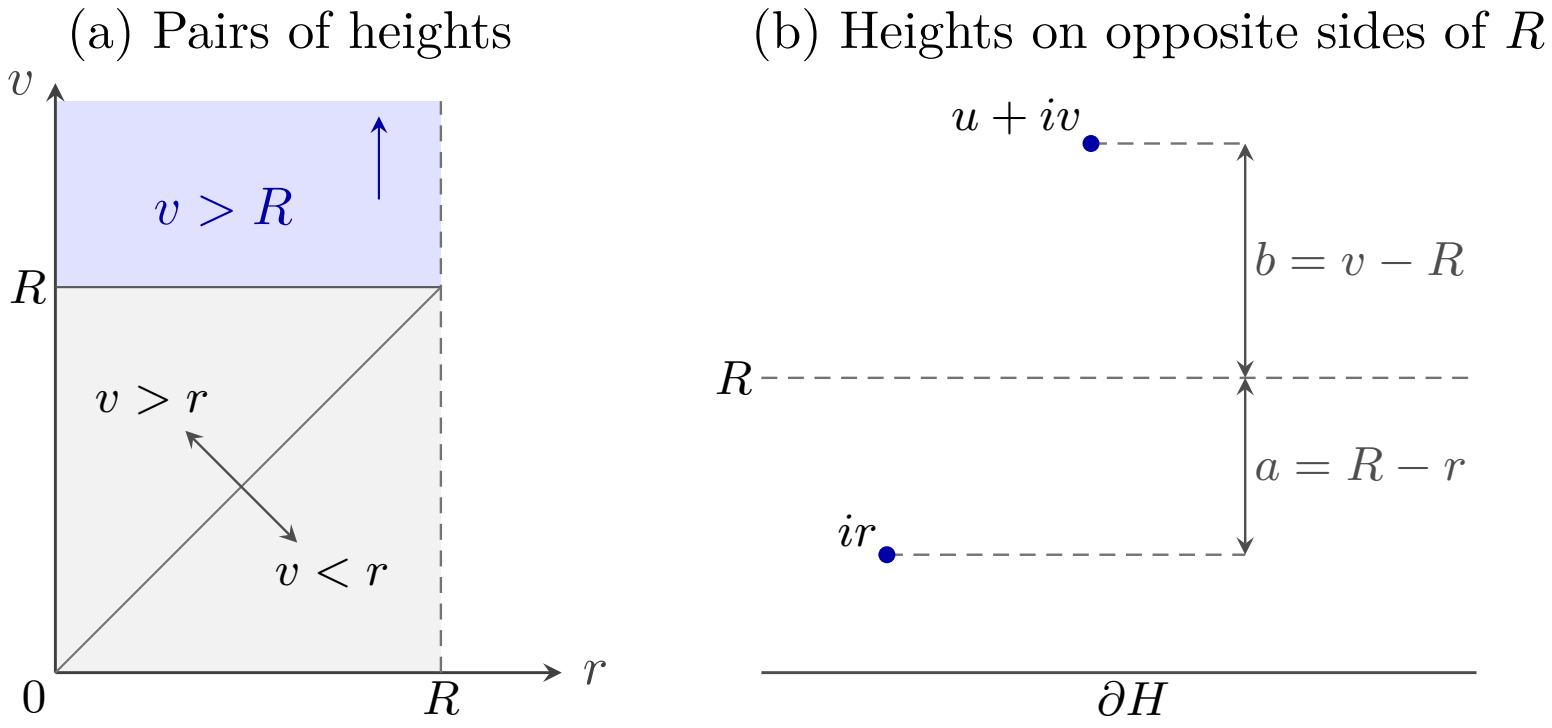
\begin{figure}[htbp]
 \centering
 {%
\begin{tikzpicture}[
  x=1cm,y=1cm,>=stealth,font=\small,
  axis/.style={->,black!75,line width=.55pt},
  guide/.style={black!55,densely dashed,line width=.45pt},
  measure/.style={<->,black!70,line width=.45pt},
  surviving/.style={blue!65!black},
  labeltext/.style={font=\footnotesize,inner sep=1.5pt}
]
  \node at (1.55,4.22) {(a) Pairs of heights};
  \path[fill=black!5] (0,0) rectangle (2.55,2.55);
  \path[fill=blue!12] (0,2.55) rectangle (2.55,3.78);
  \draw[axis] (0,0)--(3.35,0) node[right] {$r$};
  \draw[axis] (0,0)--(0,3.90) node[left] {$v$};
  \draw[guide] (2.55,0)--(2.55,3.78);
  \draw[black!65] (0,2.55)--(2.55,2.55);
  \draw[black!55] (0,0)--(2.55,2.55);
  \node[labeltext,below left] at (0,0) {$0$};
  \node[labeltext,left] at (0,2.55) {$R$};
  \node[labeltext,below] at (2.55,0) {$R$};
  \node[labeltext] at (.64,1.80) {$v>r$};
  \node[labeltext] at (1.83,.66) {$v<r$};
  \draw[measure] (.86,1.60)--(1.60,.86);
  \node[surviving] at (1.11,3.08) {$v>R$};
  \draw[surviving,->] (2.14,3.13)--(2.14,3.68);

  \begin{scope}[shift={(5.05,0)}]
    \node at (2.18,4.22) {(b) Heights on opposite sides of $R$};
    \draw[black!70,line width=.55pt] (-.38,0)--(4.35,0);
    \node[labeltext,below] at (2.08,0) {$\partial H$};
    \draw[guide] (-.38,1.95)--(4.35,1.95);
    \node[labeltext,left] at (-.38,1.95) {$R$};
    \draw[guide] (.45,.78)--(2.82,.78);
    \draw[guide] (1.80,3.50)--(2.82,3.50);
    \fill[surviving] (.45,.78) circle (1.6pt) (1.80,3.50) circle (1.6pt);
    \node[labeltext,above left] at (.45,.78) {$ir$};
    \node[labeltext,above left] at (1.80,3.50) {$u+iv$};
    \draw[measure] (2.82,.78)--(2.82,1.95)
      node[midway,right,labeltext] {$a=R-r$};
    \draw[measure] (2.82,1.95)--(2.82,3.50)
      node[midway,right,labeltext] {$b=v-R$};
  \end{scope}
\end{tikzpicture} %
 }
 \caption{(a) The exchange $(r,v,u)\mapsto(v,r,-u)$ pairs the two triangles
 across $r=v$ and reverses the sign of $v-r$.
 The blue strip is $0\le r<R<v$. (b) In the physical half-plane,
 the two spin insertions lie at distances $a=R-r$ and $b=v-R$ below
 and above the integration cutoff, respectively.}
 \label{fig:covariance_height_pairs}
\end{figure}

To evaluate the integral in \eqref{sm:fluxvalue}, we first integrate
\eqref{sm:profile_covariance_formula} over $0\le r\le R$ and then let $R\to\infty$.
For the covariance term, write $w=u+iv$. Since $C_{\1_H}\ge0$ and
$|v-r|\le v+r$ on $H$, \eqref{sm:weighted_covariance},
\eqref{sm:ampresponse}, and \eqref{sm:ampbound} imply
\[
 \int_H |v-r|C_{\1_H}(ir,w)\dd^2w
 \le J(r)+r\left.\partial_h\mu_{h\1_H}(ir)\right|_{h=1}\le C(1+r).
\]
 We may therefore interchange the integrals for finite $R$. Exchanging the two
spins and translating along the real axis gives
$C_{\1_H}(ir,u+iv)=C_{\1_H}(iv,-u+ir)$. On $0\le r,v\le R$ the substitution
$(r,v,u)\mapsto(v,r,-u)$ reverses the sign of $v-r$, so
\begin{equation}\label{sm:profile_antisymmetry}
 \int_0^R\int_0^R\int_\R
             (v-r)C_{\1_H}(ir,u+iv)\dd u\dd v\dd r=0.
\end{equation}
 By \eqref{sm:profile_antisymmetry}, only the blue strip $0\le r<R<v$ in
Figure~\ref{fig:covariance_height_pairs}(a) %
contributes. Thus
\begin{equation}\label{sm:cutoff_covariance_flux}
 \begin{aligned}
 I_R&:=\int_0^R\int_H(v-r)C_{\1_H}(ir,w)\dd^2w\dd r\\
 &=\int_0^R\int_R^\infty\int_\R
                   (v-r)C_{\1_H}(ir,u+iv)\dd u\dd v\dd r.
 \end{aligned}
\end{equation}

For the term $-r^2\rho'(r)/2$ in \eqref{sm:profile_covariance_formula},
integrate
by parts on $[\varepsilon,R]$ {to obtain
\[
 -\frac12\int_\varepsilon^R r^2\rho'(r)\dd r
 =-\frac{R^2}{2}\rho(R)+\frac{\varepsilon^2}{2}\rho(\varepsilon)
                    +\int_\varepsilon^Rr\rho(r)\dd r.
\]}
By \eqref{sm:weighted_derivatives}, $|r\rho'(r)|\le C$, and
$0\le\rho\le B$ by \eqref{sp:finite_bulk} and \eqref{main:flat_deficit_profile}.
Thus $r^2\rho'$ is integrable at zero and $\varepsilon^2\rho(\varepsilon)\to0$.
Letting $\varepsilon\downarrow0$ and integrating
\eqref{sm:profile_covariance_formula} over $[0,R]$ with
\eqref{sm:cutoff_covariance_flux}, we obtain
\begin{equation}\label{sm:finiteflux}
 \int_0^R[\psi(r)-r\rho(r)]\dd r
 =\frac{15}{8}I_R-\frac{R^2}{2}\rho(R).
\end{equation}
By \eqref{sp:rho_decay} and \eqref{sm:profilesexp},
\[
 0\le R^2\rho(R)\le CR^2e^{-cR}\longrightarrow0,\qquad
 |\psi(r)-r\rho(r)|\le C(1+r)e^{-cr}.
\]
Since $(1+r)e^{-cr}$ is integrable on $(0,\infty)$, letting $R\to\infty$
in \eqref{sm:finiteflux} gives
\begin{equation}\label{sm:profile_flux_limit}
 \int_0^\infty[\psi(r)-r\rho(r)]\dd r
 =\frac{15}{8}\lim_{R\to\infty}I_R.
\end{equation}

\noindent\textbf{From the half-plane to the whole plane.}
{
To compute the limit of $I_R$ in \eqref{sm:cutoff_covariance_flux}, we will show that
\[
 \left|I_R-\int_0^R\int_R^\infty\int_\R
 (v-r)C_{\1_{\R^2}}(ir,u+iv)\dd u\dd v\dd r\right|\longrightarrow0
 \qquad(R\to\infty).
\]
To apply the homogeneous-field estimates of \citet{CJN} to $C_{\1_{\R^2}}$, we first
compare the disk tilts in \eqref{proof:general_source_mean} with the
homogeneous lattice-field limit of \citet{CGN2}. We write
$\Phi^{h/c_{\rm lat}}$ for their full-plane magnetization field
at parameter $h/c_{\rm lat}$ for $h>0$. In our normalization the lattice site
field is $c_{\rm lat}^{-1}a^{15/8}h=a^{15/8}(h/c_{\rm lat})$, and the
magnetization pairing carries the additional factor $c_{\rm lat}^{-1}$.

\goodbreak
\begin{lemma}\label{sm:homogeneous_identification}
Fix $h>0$. Let $m\ge1$ be an integer and let $g_1,\ldots,g_m\in C_c^\infty(\R^2)$
be real-valued. Under the disk fields $h\1_{B_\ell}$,
\begin{equation}\label{sm:homogeneous_joint_law}
 (\Phi(g_j))_{j=1}^m \xrightarrow[\ell\to\infty]{\rm law}
 c_{\rm lat}^{-1}\big(\Phi^{h/c_{\rm lat}}(g_j)\big)_{j=1}^m .
\end{equation}
For every polynomial $P$ on $\R^m$,
\begin{equation}\label{sm:disk_polynomial_moments}
\begin{aligned}
 &\lim_{\ell\to\infty}
 \big\langle P\big(\Phi(g_1),\ldots,\Phi(g_m)\big)\big\rangle_{h\1_{B_\ell}}\\
 &\qquad=\E P\big(c_{\rm lat}^{-1}\Phi^{h/c_{\rm lat}}(g_1),\ldots,
                  c_{\rm lat}^{-1}\Phi^{h/c_{\rm lat}}(g_m)\big).
\end{aligned}
\end{equation}
The mean density $\mu_{h\1_{\R^2}}$ is constant. For every real
$g\in C_c^\infty(\R^2)$,
\begin{equation}\label{proof:whole_plane_mean}
 c_{\rm lat}^{-1}\E\Phi^{h/c_{\rm lat}}(g)
 =\mu_{h\1_{\R^2}}(0)\int_{\R^2}g(z)\dd^2z .
\end{equation}
For $z\ne w$, the covariances $C_{h\1_{B_\ell}}(z,w)$ decrease as
$\ell\to\infty$ to a translation-invariant kernel $C_{h\1_{\R^2}}(z,w)$ that is continuous off the diagonal.
For real $g_1,g_2\in C_c^\infty(\R^2)$,
\begin{equation}\label{proof:whole_plane_covariance}
\begin{aligned}
 &\iint_{\R^2\times\R^2}g_1(z)g_2(w)C_{h\1_{\R^2}}(z,w)\dd^2z\,\dd^2w\\
 &\qquad=c_{\rm lat}^{-2}\Cov\big(\Phi^{h/c_{\rm lat}}(g_1),\Phi^{h/c_{\rm lat}}(g_2)\big).
\end{aligned}
\end{equation}
\end{lemma}}

We now use the integral representations
\eqref{proof:whole_plane_mean} and \eqref{proof:whole_plane_covariance}
in Lemma~\ref{sm:homogeneous_identification} to determine how the mean density
and the covariance kernel scale with $h$. The covariance scaling relation
will allow us to extend the bound at unit field strength to every $h>0$.

\goodbreak
\begin{lemma}\label{sm:homogeneous_scaling}
For every $h>0$ and $z\in\R^2$,
\begin{equation}\label{model:homogeneous_mean_scaling}
 \mu_{h\1_{\R^2}}(z)=Bh^{1/15}.
\end{equation}
Moreover, for every $h>0$ and $z,w\in\R^2$ with $z\ne w$,
\begin{equation}\label{model:homogeneous_covariance_scaling}
 C_{h\1_{\R^2}}(z,w)
 =h^{2/15}C_{\1_{\R^2}}\bigl(h^{8/15}z,h^{8/15}w\bigr).
\end{equation}
\end{lemma}
The proofs of Lemmas~\ref{sm:homogeneous_identification}
and~\ref{sm:homogeneous_scaling} are given in Appendix~\ref{app:homogeneous_field}.

We now return to $I_R$ in \eqref{sm:cutoff_covariance_flux} and relate its limit to the second moment of $C_{\1_{\R^2}}$. To evaluate $\lim_{R\to\infty}I_R$ in \eqref{sm:profile_flux_limit}, we need
$\int_{\R^2}|z|^2 C_{\1_{\R^2}}(z,0)\dd^2z<\infty$.
{We first bound $C_{\1_{\R^2}}(z,0)$ and then use \eqref{model:homogeneous_covariance_scaling} in Lemma~\ref{sm:homogeneous_scaling}
to extend the bound to $C_{h\1_{\R^2}}(z,0)$ for $h>0$.

For $z\ne0$ and $0<\varepsilon<|z|/4$, choose nonnegative
$g_1,g_2\in C_c^\infty(\R^2)$ with
\[
 \int_{\R^2}g_1(x)\dd^2x=\int_{\R^2}g_2(y)\dd^2y=1,\qquad
 \operatorname{supp}g_1\subset B_\varepsilon(z),\quad
 \operatorname{supp}g_2\subset B_\varepsilon(0).
\]
Then
\[
\begin{aligned}
 0&\le\iint_{\R^2\times\R^2}g_1(x)g_2(y)C_{\1_{\R^2}}(x,y)\dd^2x\,\dd^2y\\
  &=c_{\rm lat}^{-2}\Cov\bigl(\Phi^{1/c_{\rm lat}}(g_1),
                               \Phi^{1/c_{\rm lat}}(g_2)\bigr)\\
  &\le C\iint_{\R^2\times\R^2}
      g_1(x)g_2(y)|x-y|^{-1/4}e^{-c|x-y|}\dd^2x\,\dd^2y ,
\end{aligned}
\]
where the first inequality follows from $C_{\1_{B_\ell}}\ge0$ by taking
$\ell\to\infty$, the equality uses \eqref{proof:whole_plane_covariance} for $g_1,g_2$
at $h=1$, and the last inequality follows from
\citet[Theorem~1.4, p.~1376]{CJN} at field strength $1/c_{\rm lat}$.

Both kernels are continuous at $(z,0)$. Letting $\varepsilon\downarrow0$
and then applying \eqref{model:homogeneous_covariance_scaling} with $w=0$, we obtain
\[
\begin{aligned}
 0\le C_{\1_{\R^2}}(z,0)&\le C|z|^{-1/4}e^{-c|z|},\\
 0\le C_{h\1_{\R^2}}(z,0)
 &\le Ch^{2/15}|h^{8/15}z|^{-1/4}e^{-ch^{8/15}|z|}
  = C|z|^{-1/4}e^{-ch^{8/15}|z|}.
\end{aligned}
\]}
On each compact subinterval of $(0,\infty)$, $h^{8/15}$ is bounded
away from zero. Adjusting $c$ gives
\begin{equation}\label{sp:bulk_cov}
 0\le C_{h\1_{\R^2}}(z,0)\le C|z|^{-1/4}e^{-c|z|},\qquad z\ne0,
\end{equation}
uniformly for $h$ in a fixed compact positive interval.

\noindent\emph{Replacing the covariance in $I_R$.}
On the strip $0\le r<R<v$ in \eqref{sm:cutoff_covariance_flux},
$0<v-r\le |w-ir|$ for $w=u+iv$. To replace $C_{\1_H}$ by $C_{\1_{\R^2}}$
in $I_R$, we use the following bound on the integral of their difference with weight $|w-ir|$.
\begin{lemma}\label{geo:bulk_covariance_comparison}
For $r\ge0$ and $w\in H\setminus\{ir\}$,
$C_{\1_H}(ir,w)\ge C_{\1_{\R^2}}(ir,w)$. There are $C,c>0$, independent of $r$, such that
\begin{equation}\label{sm:Efirst}
 \int_H|w-ir|\,[C_{\1_H}(ir,w)-C_{\1_{\R^2}}(ir,w)]\dd^2w\le Ce^{-cr}.
\end{equation}
\end{lemma}
The proof of Lemma~\ref{geo:bulk_covariance_comparison} is in
Appendix~\ref{app:bulk_covariance_comparison}.

By \eqref{sm:cutoff_covariance_flux}, the error in replacing $C_{\1_H}$
by $C_{\1_{\R^2}}$ is the integral over $[0,\infty)\times H$ of
\[
 \1_{\{0\le r<R<v\}}(v-r)
 \bigl[C_{\1_H}(ir,w)-C_{\1_{\R^2}}(ir,w)\bigr],\qquad w=u+iv .
\]
We set the integrand equal to zero outside the strip.
For fixed $r,w$ it vanishes once $R\ge v$.
On $0\le r<R<v$ we have $0<v-r\le |w-ir|$, and the covariance
difference is nonnegative by Lemma~\ref{geo:bulk_covariance_comparison}.
Thus \eqref{sm:Efirst} supplies an integrable majorant, since
\begin{equation}\label{sm:covariance_majorant}
 \int_0^\infty\int_H |w-ir|\bigl[C_{\1_H}(ir,w)-C_{\1_{\R^2}}(ir,w)\bigr]
    \dd^2w\dd r
 \le C\int_0^\infty e^{-cr}\dd r<\infty .
\end{equation}
The integral of this majorant over $v>R$ tends to zero by \eqref{sm:covariance_majorant} and dominated
convergence. Thus
\begin{equation}\label{sm:covariance_replacement}
 \begin{aligned}
 &\left|I_R-\int_0^R\int_R^\infty\int_\R
                       (v-r)C_{\1_{\R^2}}(ir,u+iv)\dd u\dd v\dd r\right|\\
 &\quad\le\begin{aligned}[t]
 &\int_0^\infty\int_{\{v>R\}}|w-ir|\times\bigl[C_{\1_H}(ir,w)-C_{\1_{\R^2}}(ir,w)\bigr]\dd^2w\dd r
 \end{aligned}\\
 &\quad\longrightarrow0.
 \end{aligned}
\end{equation}

In the integral in \eqref{sm:covariance_replacement}, write
$w-ir=u+i(v-r)$ and use the
distances $a=R-r\in[0,R]$ and $b=v-R\ge0$ in
Figure~\ref{fig:covariance_height_pairs}(b). The vertical separation
is $v-r=a+b$. Since the absolute Jacobian is one,
\[
\begin{aligned}
 &\int_0^R\int_R^\infty\int_\R
        (v-r)C_{\1_{\R^2}}(ir,u+iv)\dd u\dd v\dd r\\
 &\quad=\int_0^R\int_0^\infty\int_\R
       (a+b)C_{\1_{\R^2}}(u+i(a+b),0)\dd u\dd b\dd a .
\end{aligned}
\]
By \eqref{sp:bulk_cov} the integrand is nonnegative. As $R\to\infty$,
$[0,R]\uparrow[0,\infty)$, so \eqref{sm:covariance_replacement} and
monotone convergence yield
\[
 \lim_{R\to\infty}I_R
 =\int_{a,b\ge0}\int_\R(a+b)C_{\1_{\R^2}}(u+i(a+b),0)\dd u\dd b\dd a.
\]
At fixed $s=a+b$, $b=s-a$ and $0\le a\le s$. By Tonelli's theorem, integration over $a$ contributes $\int_0^s\dd a=s$.
 Thus
\[
 \lim_{R\to\infty}I_R
 =\int_0^\infty\int_\R s\,C_{\1_{\R^2}}(u+is,0)
    \left(\int_0^s\dd a\right)\dd u\dd s .
\]
By reflection in the real axis,
\[
 \lim_{R\to\infty}I_R
 =\int_0^\infty\int_\R s^2 C_{\1_{\R^2}}(u+is,0)\dd u\dd s
 =\frac12\int_{\R^2}(\Imm z)^2 C_{\1_{\R^2}}(z,0)\dd^2z.
\]
{The second moment is finite by \eqref{sp:bulk_cov}, since
\[
 0\le\int_{\R^2}|z|^2C_{\1_{\R^2}}(z,0)\dd^2z
 \le C\int_0^\infty r^{11/4}e^{-cr}\dd r<\infty .
\]}
Rotation by $\pi/2$ makes the integrals for $(\Ree z)^2$ and
$(\Imm z)^2$ equal. Hence
\[
\begin{aligned}
 2\int_{\R^2}(\Imm z)^2 C_{\1_{\R^2}}(z,0)\dd^2z
 &=\int_{\R^2}\bigl[(\Ree z)^2+(\Imm z)^2\bigr]C_{\1_{\R^2}}(z,0)\dd^2z\\
 &=\int_{\R^2}|z|^2C_{\1_{\R^2}}(z,0)\dd^2z .
\end{aligned}
\]
Substituting into the formula for $\lim_{R\to\infty}I_R$, we obtain
\begin{equation}\label{sm:bulk_flux_limit}
 \lim_{R\to\infty}I_R=\frac14\int_{\R^2}|z|^2 C_{\1_{\R^2}}(z,0)\dd^2z.
\end{equation}
 \par\noindent
Substituting \eqref{sm:bulk_flux_limit} into \eqref{sm:profile_flux_limit}
and using $\frac{15}{8}\cdot\frac14=\frac{15}{32}$, we obtain
\begin{equation}\label{sm:flux_reduction}
 \int_0^\infty[\psi(r)-r\rho(r)]\dd r
 =\frac{15}{32}\int_{\R^2}|z|^2C_{\1_{\R^2}}(z,0)\dd^2z.
\end{equation}

\noindent\textbf{The homogeneous covariance moment.} {By \eqref{sm:flux_reduction}, it remains to show that
\[
 \int_{\R^2}|z|^2 C_{\1_{\R^2}}(z,0)\dd^2z=\frac{32}{675\pi}.
\]}
From the $c$-theorem of \citet{Zamolodchikov1986},
\citet[Eqs.~(3)--(7)]{CardySum}
derived a sum rule for the stress tensor trace. In the magnetic
Ising theory of \citet{Zamolodchikov1989},
the trace is proportional to the spin field, giving a sum rule
for the second moment of the spin covariance
\citep[Eqs.~(3.8) and~(5.1)]{DelfinoMussardo1995}.

Rotation invariance gives
\[
 C_{\1_{\R^2}}(z,0)=C_{\1_{\R^2}}(|z|,0),\qquad z\ne0.
\]
In polar coordinates,
\[
\begin{aligned}
 \int_{\R^2}|z|^2 C_{\1_{\R^2}}(z,0)\dd^2z
 &=\int_0^\infty\int_0^{2\pi}r^3 C_{\1_{\R^2}}(r,0)\dd\theta\,\dd r\\
 &=2\pi\int_0^\infty r^3 C_{\1_{\R^2}}(r,0)\dd r .
\end{aligned}
\]
We use two Ward identities to compute the last integral.
Recall that for $f$ vanishing near $z$ we defined
$\langle T(z)\rangle_f$ by taking $\mathcal O=1$ and letting
$\varepsilon\downarrow0$. Here we take $f=h\1_{\R^2}$ with $h>0$.
For $z\ne0$, the two correlations in the Ward identities are defined by
\begin{align}
 \langle T_h(z)\sigma(0)\rangle_{h\1_{\R^2}}
 &:=\lim_{\varepsilon\downarrow0}
     \langle\mathcal S_\varepsilon(z)\sigma(0)\rangle_{h\1_{\R^2}},
    \label{mag:stress_spin_limit}\\
 \langle T_h(z)T_h(0)\rangle_{h\1_{\R^2}}
 &:=\lim_{\varepsilon,\delta\downarrow0}
     \langle\mathcal S_\varepsilon(z)\mathcal S_\delta(0)\rangle_{h\1_{\R^2}},
    \label{mag:stress_pair_limit}
\end{align}
whenever these limits exist.
The following lemma gives the useful Ward identities.
\begin{lemma}\label{geo:magnetic_stress}
For the constant field $h\1_{\R^2}$ with $h>0$, {{the limits in
\eqref{mag:stress_spin_limit} and \eqref{mag:stress_pair_limit} exist for every $z\ne0$.
}
Moreover, for every $z\ne0$ and $\alpha\in\R$,
\begin{align}
 \Bigl\langle T_h(e^{i\alpha}z)\sigma(0)\Bigr\rangle_{h\1_{\R^2}}
 &=e^{-2i\alpha}\Bigl\langle T_h(z)\sigma(0)\Bigr\rangle_{h\1_{\R^2}},
    \label{mag:stress_spin_rotation}\\
 \langle T_h(e^{i\alpha}z)T_h(0)\rangle_{h\1_{\R^2}}
 &=e^{-4i\alpha}\langle T_h(z)T_h(0)\rangle_{h\1_{\R^2}}.
    \label{mag:stress_pair_rotation}
\end{align}
For every $z\in\C$,
\[
 \lim_{\varepsilon\downarrow0}
 \langle\mathcal S_\varepsilon(z)\rangle_{h\1_{\R^2}}
 =\langle T_h(z)\rangle_{h\1_{\R^2}}=0.
\]}
 {Moreover,
\postdisplaypenalty=10000 
\begin{equation}\label{mag:local_integrability}
 \langle T_h(\cdot)\sigma(0)\rangle_{h\1_{\R^2}},\quad
 \langle T_h(\cdot)T_h(0)\rangle_{h\1_{\R^2}}
 \in L^1_{\rm loc}(\C\setminus\{0\}).%
{\footnotemark
\AddToHookNext{env/equation/after}{%
  \footnotetext{For an open set $U\subset\R^d$, a measurable function $g$
  belongs to $L^1_{\rm loc}(U)$ if $\int_K |g(x)|\dd x<\infty$ for every
  compact set $K\subset U$. In particular, $g\in L^1_{\rm loc}(0,\infty)$
  if and only if $\int_a^b|g(r)|\dd r<\infty$ for every $0<a<b<\infty$.}}}
\end{equation}
On $\C\setminus\{0\}$, with derivatives as in \eqref{ward:distribution_derivative}},
\begin{gather}
 \bar\partial\langle T_h(z)\sigma(0)\rangle_{h\1_{\R^2}}
  =\frac{15\pi h}{16}\,\partial C_{h\1_{\R^2}}(z,0),
       \label{mag:wardspin}\\
 \bar\partial\langle T_h(z)T_h(0)\rangle_{h\1_{\R^2}}
  =\frac{15\pi h}{16}\,
                   \partial\langle\sigma(z)T_h(0)\rangle_{h\1_{\R^2}}.
       \label{mag:wardstress}
\end{gather}
For each fixed $h>0$, there are $C,c>0$ such that, for sufficiently large $|z|$,
\begin{equation}\label{mag:stressmass}
 |\langle T_h(z)T_h(0)\rangle_{h\1_{\R^2}}|
 +|\langle T_h(z)\sigma(0)\rangle_{h\1_{\R^2}}|
       \le Ce^{-c|z|}.
\end{equation}
The short-distance normalization is
\begin{equation}\label{mag:UVlimit}
 \lim_{r\downarrow0}r^4\langle T_h(r)T_h(0)\rangle_{h\1_{\R^2}}=\frac14.
\end{equation}
\end{lemma}
The proof of Lemma~\ref{geo:magnetic_stress} is in
Appendix~\ref{app:geo_magnetic_stress}.
The coefficient $1/4$ in \eqref{mag:UVlimit} is also the coefficient of $z^{-4}$ in
the zero-field expansion of $T(z)T(0)$ in \citet[Corollary~6.8]{CIK}.

Set $h=1$ and $r=|z|$. We write \eqref{mag:wardspin}--\eqref{mag:wardstress} in radial form.
 By \eqref{mag:stress_spin_rotation} and \eqref{mag:stress_pair_rotation}
with $h=1$, the products
$z^2\langle T_1(z)\sigma(0)\rangle_{\1_{\R^2}}$ and
$z^4\langle T_1(z)T_1(0)\rangle_{\1_{\R^2}}$
are invariant under rotations and hence depend only on $r$.
Thus, for $z\ne0$, we can define $f$ and $F$ by
\begin{equation}\label{mag:radial_correlations}
 \langle T_1(z)\sigma(0)\rangle_{\1_{\R^2}}=\frac{f(r)}{z^2},\qquad
 \langle T_1(z)T_1(0)\rangle_{\1_{\R^2}}=\frac{F(r)}{z^4}.
\end{equation}
 {Fix $0<a<b<\infty$. By \eqref{mag:local_integrability} in
Lemma~\ref{geo:magnetic_stress} with $h=1$, both correlations in
\eqref{mag:radial_correlations} are integrable on the compact annulus
$a\le |z|\le b$. Using $r\le b$ and $\dd^2z=r\,\dd\theta\,\dd r$, we obtain
\[
\begin{aligned}
 \int_a^b |f(r)|\dd r
 &\le b\int_a^b\frac{|f(r)|}{r}\dd r
 =\frac{b}{2\pi}\int_{a\le |z|\le b}
   \bigl|\langle T_1(z)\sigma(0)\rangle_{\1_{\R^2}}\bigr|\dd^2z<\infty,\\
 \int_a^b |F(r)|\dd r
 &\le b^3\int_a^b\frac{|F(r)|}{r^3}\dd r
 =\frac{b^3}{2\pi}\int_{a\le |z|\le b}
   \bigl|\langle T_1(z)T_1(0)\rangle_{\1_{\R^2}}\bigr|\dd^2z<\infty.
\end{aligned}
\]
Thus $f,F\in L^1_{\rm loc}(0,\infty)$.

We compute $\int_0^\infty rf(r)\dd r$ in two ways.
\[
\begin{aligned}
 \int_0^\infty rf(r)\dd r
 &=\frac{8}{45\pi}\left(\lim_{r\downarrow0}F(r)-\lim_{r\to\infty}F(r)\right)
   =\frac{2}{45\pi},\\
 \int_0^\infty rf(r)\dd r
 &=\frac{15\pi}{8}\int_0^\infty r^3 C_{\1_{\R^2}}(r,0)\dd r.
\end{aligned}
\]
We prove these two identities in turn.

To put \eqref{mag:wardstress} in terms of $f$, translate by $-z$ and
use \eqref{mag:radial_correlations} at $-z$. This gives
\[
 \langle\sigma(z)T_1(0)\rangle_{\1_{\R^2}}
 =\langle T_1(-z)\sigma(0)\rangle_{\1_{\R^2}}
 =\frac{f(r)}{(-z)^2}=\frac{f(r)}{z^2}.
\]}
{Since $z\bar z=r^2$,
\begin{equation}\label{mag:radial_coordinate_derivatives}
 \partial r=\frac{\bar z}{2r}=\frac{r}{2z},\qquad
 \bar\partial r=\frac{z}{2r}.
\end{equation}}
 Using \eqref{mag:radial_coordinate_derivatives} and applying the chain and product rules in the sense of distributions on $\C\setminus\{0\}$, with derivatives defined by \eqref{ward:distribution_derivative}, we obtain
\[
 \begin{aligned}
 \bar\partial\!\left(\frac{f(r)}{z^2}\right)&=\frac{f'(r)}{2rz},
 &\partial C_{\1_{\R^2}}(z,0)&=\frac{r}{2z}\frac{\dd}{\dd r}C_{\1_{\R^2}}(r,0),\\
 \bar\partial\!\left(\frac{F(r)}{z^4}\right)&=\frac{F'(r)}{2rz^3},
 &\partial\!\left(\frac{f(r)}{z^2}\right)
   &=\frac{r^2f'(r)-4rf(r)}{2rz^3}.
 \end{aligned}
\]
Substitute these formulas into \eqref{mag:wardspin} and \eqref{mag:wardstress}
at $h=1$. Multiplying by $2rz$ and $2rz^3$, respectively, we obtain on
$(0,\infty)$
\begin{equation}\label{mag:radial_ward_equations}
 f'=\frac{15\pi}{16}r^2\frac{\dd}{\dd r}C_{\1_{\R^2}}(r,0),\qquad
 F'=\frac{15\pi}{16}(r^2f'-4rf).
\end{equation}
 By the product rule,
\[
\begin{aligned}
 r^2\frac{\dd}{\dd r} C_{\1_{\R^2}}(r,0)
   &=\bigl(r^2 C_{\1_{\R^2}}(r,0)\bigr)'-2r C_{\1_{\R^2}}(r,0),\\
 r^2 f'-4rf&=(r^2f)'-6rf .
\end{aligned}
\]
Substitution in \eqref{mag:radial_ward_equations} gives
\begin{gather}
 \left(f-\frac{15\pi}{16}r^2C_{\1_{\R^2}}(r,0)\right)'
       =-\frac{15\pi}{8}r C_{\1_{\R^2}}(r,0),
       \label{mag:radial_spin_identity}\\
 \left(F-\frac{15\pi}{16}r^2f\right)'
       =-\frac{45\pi}{8}rf.
       \label{mag:radial_stress_identity}
\end{gather}

By \eqref{sp:bulk_cov}, $r C_{\1_{\R^2}}(r,0)$ is integrable on $(0,\infty)$.
Equation~\eqref{mag:radial_spin_identity} therefore implies that
$f(r)-\frac{15\pi}{16}r^2C_{\1_{\R^2}}(r,0)$ has a locally absolutely
continuous representative. Integrating
\eqref{mag:radial_spin_identity} on $[r,R]$  with $0<r<R$ outside the exceptional null set, we obtain
\[
 \left[f(s)-\frac{15\pi}{16}s^2C_{\1_{\R^2}}(s,0)\right]_r^R
 =-\frac{15\pi}{8}\int_r^R sC_{\1_{\R^2}}(s,0)\dd s .
\]
By \eqref{mag:radial_correlations}, \eqref{mag:stressmass} and \eqref{sp:bulk_cov},
\[
 |f(R)|+R^2 C_{\1_{\R^2}}(R,0)
 \le C\bigl(R^2+R^{7/4}\bigr)e^{-cR}\longrightarrow0 .
\]
Letting $R\to\infty$ outside the null set and solving for $f(r)$, we obtain
for almost every $r>0$
\begin{equation}\label{mag:radial_mixed_solution}
 f(r)=\frac{15\pi}{16}
       \left[r^2C_{\1_{\R^2}}(r,0)+2\int_r^\infty s C_{\1_{\R^2}}(s,0)\dd s\right].
\end{equation}

To integrate \eqref{mag:radial_stress_identity} over $(0,\infty)$,
we need the integrability of $rf(r)$ and the limits of $r^2f(r)$.
By \eqref{mag:radial_mixed_solution} and \eqref{sp:bulk_cov}, for almost every $r>0$,
\[
 0\le f(r)\le C\left(r^{7/4}e^{-cr}
                  +\int_r^\infty s^{3/4}e^{-cs}\dd s\right).
\]
Hence $rf\in L^1(0,\infty)$, and outside the same null set
\[
 \lim_{r\downarrow0}r^2f(r)=\lim_{r\to\infty}r^2f(r)=0.
\]
It now follows from \eqref{mag:radial_stress_identity} that
$F(r)-\frac{15\pi}{16}r^2f(r)$ has a locally absolutely continuous representative.
By \eqref{mag:radial_correlations},
$F(r)=r^4\langle T_1(r)T_1(0)\rangle_{\1_{\R^2}}$. Thus
\eqref{mag:UVlimit} and \eqref{mag:stressmass} give, respectively,
\[
 \lim_{r\downarrow0}F(r)=\frac14,\qquad
 \lim_{r\to\infty}F(r)=0.
\]
 For $0<\varepsilon<R$ outside both exceptional null sets,
we integrate \eqref{mag:radial_stress_identity} over $[\varepsilon,R]$ to obtain
\[
 \frac{45\pi}{8}\int_\varepsilon^R rf(r)\dd r
 =F(\varepsilon)-F(R)
  -\frac{15\pi}{16}\bigl[\varepsilon^2 f(\varepsilon)-R^2 f(R)\bigr].
\]
As $\varepsilon\downarrow0$ and $R\to\infty$ through such points,
the right-hand side tends to $1/4$. Hence
\[
 \frac14=\frac{45\pi}{8}\int_0^\infty rf(r)\dd r.
\]

 We next compute the same integral from
\eqref{mag:radial_mixed_solution}. Multiplying by $r$ and integrating, we obtain
\[
 \int_0^\infty rf(r)\dd r
 =\frac{15\pi}{16}\left[
   \int_0^\infty r^3 C_{\1_{\R^2}}(r,0)\dd r
   +2\int_0^\infty\int_r^\infty rsC_{\1_{\R^2}}(s,0)\dd s\,\dd r\right].
\]
By \eqref{sp:bulk_cov} the integrand is nonnegative.
Applying Tonelli's theorem on $0<r<s$, we obtain
\[
\begin{aligned}
 2\int_0^\infty \int_r^\infty rs C_{\1_{\R^2}}(s,0)\dd s\,\dd r
 &=\int_0^\infty s C_{\1_{\R^2}}(s,0)\left(2\int_0^s r\dd r\right)\dd s\\
 &=\int_0^\infty s^3C_{\1_{\R^2}}(s,0)\dd s .
\end{aligned}
\]
Thus each term in brackets equals $\int_0^\infty r^3 C_{\1_{\R^2}}(r,0)\dd r$, and
\[
 \int_0^\infty rf(r)\dd r
 =\frac{15\pi}{8}\int_0^\infty r^3 C_{\1_{\R^2}}(r,0)\dd r .
\]
Substituting into $\frac14=\frac{45\pi}{8}\int_0^\infty rf(r)\dd r$ gives
\begin{equation}\label{mag:radial_moment_balance}
\begin{aligned}
 \frac14&=\frac{45\pi}{8}{\cdot\frac{15\pi}{8}}
             \int_0^\infty r^3C_{\1_{\R^2}}(r,0)\dd r\\
         &=\frac{675\pi^2}{64}\int_0^\infty r^3C_{\1_{\R^2}}(r,0)\dd r.
\end{aligned}
\end{equation}
{Solving \eqref{mag:radial_moment_balance} for the radial integral, we obtain
\[
 \int_0^\infty r^3 C_{\1_{\R^2}}(r,0)\dd r
 =\frac{64}{675\pi^2}\cdot\frac14=\frac{16}{675\pi^2}.
\]}
Polar integration with this value now yields
\begin{equation}\label{mag:Qvalue}
 \int_{\R^2}|z|^2C_{\1_{\R^2}}(z,0)\dd^2z
 =2\pi\int_0^\infty r^3C_{\1_{\R^2}}(r,0)\dd r=\frac{32}{675\pi}.
\end{equation}

Finally, substituting \eqref{mag:Qvalue} into \eqref{sm:flux_reduction} yields
\[
 \int_0^\infty[\psi(r)-r\rho(r)]\dd r
   =\frac{15}{32}\,\frac{32}{675\pi}=\frac1{45\pi},
\]%
as claimed in \eqref{sm:fluxvalue}. The value $32/(675\pi)$ in \eqref{mag:Qvalue} agrees with the prediction
of magnetic Ising field theory. It follows there by combining
Eqs.~(5.1) and~(5.7) of \citet{DelfinoMussardo1995} at $h=1$.
\hfill\(\square\)

\section[Proofs of the auxiliary results in Section~\ref{main:proof_density}]{Proofs of the auxiliary results in Section~\ref{main:proof_density}}
\label{density:auxiliary_proofs}\label{an:section}\label{pos:section}
This section proves the Lee--Yang product representation of the moment
generating function, the Fourier inversion and factorization estimates for the
tilted density, and the strict positivity of the limiting density; the auxiliary
lemmas used below are proved in
Sections~\ref{app:complex_growth}--\ref{app:conditional_fourier} of
Appendix~\ref{app:auxiliary}.

\subsection{Proof of Lemma~\ref{an:ising-product}}\label{proof:lee_yang_product}
Fix $\Omega$ and write $X=X_\Omega$, $v=\sqrt{\Var(X)}>0$, $Y=X/v$, and
$M(z)=\E e^{zY}$ as in \eqref{main:random_variables}--\eqref{main:transforms}.

For Hadamard factorization\ \citep[Chapter~5, Theorem~5.1]{SteinShakarchi2003}, we need a growth bound for $M$ and the
location of its zeros.

\noindent\textbf{The transform estimates.}

For distinct $w_1,\ldots,w_{2k}$, write
$G_{2k}(w_1,\ldots,w_{2k})=\langle\sigma_{w_1}\cdots\sigma_{w_{2k}}\rangle_\C$
for the full-plane critical spin correlation at zero field used in
Section~\ref{proof:curvature_local}. With the normalization
in \eqref{main:random_variables}, the formulas of
\citet[Remark~1.4, Eq.~(1.6)]{CHIspin} for $G_{2k}$ and
\citet[Eq.~(2.23a)]{DFSZ1987} for $G_{2k}^2$ yield
\begin{equation}\label{model:correlation}
 G_{2k}(w_1,\ldots,w_{2k})
 =\left[
 2^{-k}\!\sum_{\substack{e\in\{-1,1\}^{2k}\\\sum_j e_j=0}}
 \prod_{1\le i<j\le 2k}|w_i-w_j|^{e_ie_j/2}
 \right]^{1/2},\qquad k\ge1.
\end{equation}

For $k=1$, the two choices $(1,-1)$ and $(-1,1)$ give
$G_2(z,w)=|z-w|^{-1/4}$.

We compute the limit of $\E_{\beta_c}[\Phi_{1/n}(\1_\Omega)^{2k}]$
in two ways. Recall from Section~\ref{proof:flat_positive} that
\[
 \Phi_{1/n}(\1_\Omega)=c_{\rm lat}^{-1}n^{-15/8}S_n .
\]

\noindent\emph{Convergence of the moments.}
For lattice sites $u_1,\ldots,u_{2m}$, the random-current pairing
inequality \citep[Proposition~12.1]{Aizenman} gives
\[
 0\le\E_{\beta_c}\!\left[\prod_{j=1}^{2m}\sigma_{u_j}\right]
 \le\sum_\pi\prod_{\{i,j\}\in\pi}
           \E_{\beta_c}[\sigma_{u_i}\sigma_{u_j}],
\]
where $\pi$ ranges over the pairings of $\{1,\ldots,2m\}$.
If $u_i=u_j$, we cancel $\sigma_{u_i}\sigma_{u_j}=1$ on the left-hand side and
retain only the pairings containing $\{i,j\}$ on the right-hand side, since the
omitted terms are nonnegative by GKS\ \citep[Theorem~3.20]{FriedliVelenik2017}.

Summing over the sites in the window and using $\E_{\beta_c}S_n=0$, we find
{\begin{equation}\label{model:lattice_moment_bound}
 \begin{aligned}
 \E_{\beta_c} S_n^{2m}
 &\le \sum_\pi\prod_{\{i,j\}\in\pi}
       \left(\sum_{u,w\in n\Omega\cap\Z^2}\E_{\beta_c}[\sigma_u\sigma_w]\right)\\
 &=(2m-1)!!\,B_n^{2m}.
 \end{aligned}
\end{equation}}
For $m=k+1$, \eqref{main:lattice_limit} therefore gives
\[
 \E_{\beta_c}|\Phi_{1/n}(\1_\Omega)|^{2k+2}
 \le (2k+1)!!\,(c_{\rm lat}^{-1}n^{-15/8}B_n)^{2k+2}\le C_k .
\]
Thus the $2k$th powers are uniformly integrable, so convergence in
law in \eqref{main:lattice_limit} gives
\[
 \E_{\beta_c}[\Phi_{1/n}(\1_\Omega)^{2k}]
 \longrightarrow \E X^{2k}.
\]

\noindent\emph{Integration over lattice cells.}
We next compute the limit of
$\E_{\beta_c}[\Phi_{1/n}(\1_\Omega)^{2k}]$
by integrating the spin correlations over lattice cells. For this, we first
need the full-plane scaling limit of the spin correlations at distinct points.

The bulk limit in \citet[Remark~1.4]{CHIspin} is stated for $+$ boundary
conditions, whereas we define $\PP_{\beta_c}$ as the infinite-volume limit
with free boundary conditions. We first show that the two boundary conditions
give the same limiting spin correlations.

{Fix $i_1,\ldots,i_{2k}\in\Z^2$ and let $V$ be a square centered at the
origin containing these sites. With the exterior spins fixed at $+1$, the
density of the $+$ law with respect to the free law is proportional to
\[
 \exp\left(
 \beta_c\sum_{\substack{i\in V,\ j\notin V\\ i\sim j}}\sigma_i
 \right).
\]
Since this function is increasing, the FKG inequality
\citep[Proposition~1]{FKG1971} implies that
\[
 \E^+_{V,\beta_c}F\geq\E^{\mathrm{free}}_{V,\beta_c}F
\]
for every increasing function $F$ of the spins in $V$.

Note that both functions
\[
 \sum_{j=1}^{2k}\sigma_{i_j}
 \pm\prod_{j=1}^{2k}\sigma_{i_j}
\]
are increasing. Indeed, flipping any spin occurring in the product from
$-1$ to $+1$ increases the sum by at least $2$ and changes the product by
at most $2$. Applying the above inequality to these two functions, we obtain
\[
 \begin{aligned}
 \pm\left(
 \E^{\mathrm{free}}_{V,\beta_c}\prod_{j=1}^{2k}\sigma_{i_j}
 -\E^+_{V,\beta_c}\prod_{j=1}^{2k}\sigma_{i_j}
 \right)\leq\sum_{j=1}^{2k}
 \left(\E^+_{V,\beta_c}\sigma_{i_j}
 -\E^{\mathrm{free}}_{V,\beta_c}\sigma_{i_j}\right).
 \end{aligned}
\]}
By spin-flip symmetry,
$\E^{\mathrm{free}}_{V,\beta_c}\sigma_{i_j}=0$. Hence
\[
 \begin{aligned}
 &\left|\E^+_{V,\beta_c}\prod_{j=1}^{2k}\sigma_{i_j}
       -\E^{\mathrm{free}}_{V,\beta_c}\prod_{j=1}^{2k}\sigma_{i_j}\right|\le\sum_{j=1}^{2k}\E^+_{V,\beta_c}\sigma_{i_j}
 .
 \end{aligned}
\]
To bound the right-hand side, let $L$ be the side length of $V$ and rescale
$V$ to the unit square $Q$. The lattice spacing is then $1/L$, and
$i_j/L\to0$ for each $j$. By \citet[Theorem~1.2 with $n=1$]{CHIspin},
the rescaled one-point functions converge uniformly on compact subsets of
$Q$. Since the limiting one-point function is continuous at the origin, we have
\[
 \E^+_{V,\beta_c}\sigma_{i_j}=O(L^{-1/8}),\qquad j=1,\ldots,2k.
\]
It follows that
\[
 \begin{aligned}
 &\left|\E^+_{V,\beta_c}\prod_{j=1}^{2k}\sigma_{i_j}
       -\E^{\mathrm{free}}_{V,\beta_c}\prod_{j=1}^{2k}\sigma_{i_j}\right|\\
 &\qquad\leq 2kCL^{-1/8}\longrightarrow0
 \end{aligned}
\]
as $L\to\infty$. Thus, by the definition of $\PP_{\beta_c}$,
\[
 \lim_{V\uparrow\Z^2}
 \E^+_{V,\beta_c}\left[\prod_{j=1}^{2k}\sigma_{i_j}\right]
 =
 \E_{\beta_c}\left[\prod_{j=1}^{2k}\sigma_{i_j}\right].
\]

Now let $i_j=i_j(n)$ satisfy $i_j/n\to w_j$, where $w_1,\ldots,w_{2k}$ are distinct.%
\footnote{In a centered square of side $Rn$ with $+$ boundary conditions,
\citet[Theorem~1.2]{CHIspin} gives the same rescaled limit for any two
approximations of the $w_j$ for fixed large $R$, since the points stay
apart and away from the boundary after rescaling.
To compare with the full plane, condition on the spins outside disjoint
squares of side $\varepsilon n$ about the sites, for fixed small $\varepsilon>0$.
The interiors are then independent. By FKG, spin-flip symmetry and the
one-point estimate, the conditional means increase with the exterior spins
and are bounded in absolute value by $Cn^{-1/8}$. The preceding FKG comparison applies to these means divided by $Cn^{-1/8}$,
since $\sum_j x_j\pm\prod_j x_j$ are increasing on $[-1,1]^{2k}$.
The spin means vanish in the plane and are $O((Rn)^{-1/8})$ in the large square.
The rescaled error is at most
\[
 Cn^{k/4}(n^{-1/8})^{2k-1}(Rn)^{-1/8}
 =CR^{-1/8}\longrightarrow0\qquad(R\to\infty).
\]} For each fixed $n$,
use the preceding limit to choose a square $V$ centered at the origin
with side length at least $2n^2$ so that {\[
 n^{k/4}\left|
 \E^+_{V,\beta_c}\!\left[\prod_{j=1}^{2k}\sigma_{i_j}\right]
 -\E_{\beta_c}\!\left[\prod_{j=1}^{2k}\sigma_{i_j}\right]
 \right|\le n^{k/4}n^{-1-k/4}=n^{-1}.
\]} Since $V/n$ exhausts the plane and the scaled error is at most $n^{-1}$,
the bulk limit in \citet[Remark~1.4, Eq.~(1.6)]{CHIspin} gives
\[
 n^{k/4}\,
 \E_{\beta_c}\!\left[\prod_{j=1}^{2k}\sigma_{i_j}\right]
 \longrightarrow C^{2k}_{\rm spin}G_{2k}(w_1,\ldots,w_{2k}).
\]
{In the notation of \citet[Eq.~(1.8)]{CHIprimary},
$C_\sigma=2^{1/6}e^{\frac32\zeta'(-1)}$ and the mesh size $\delta$
is half the diagonal of a lattice square. Since the nearest-neighbor
spacing here is $1/n$, we have $\sqrt2\,\delta=1/n$. The factor $n^{k/4}$
above contributes $n^{1/8}$ for each of the $2k$ spins. Hence
\[
 C_{\rm spin}=n^{1/8}C_\sigma\delta^{1/8}
 =2^{-1/16}C_\sigma
 =2^{5/48}e^{\frac32\zeta'(-1)}.
\]}
For $a\downarrow0$ with $ai_j\to w_j$, take $n=\lfloor1/a\rfloor$.
Then \[
 1-a<an\le1,\qquad
 \frac{i_j}{n}=\frac{ai_j}{an}\longrightarrow w_j,\qquad
 \frac{a^{-k/4}}{n^{k/4}}=(an)^{-k/4}\longrightarrow1.
\]
Thus the same limit holds with $a^{-k/4}$ in place of $n^{k/4}$.

Taking $k=1$ gives {\[
 0\le \E_{\beta_c}[\sigma_i\sigma_j]
 \le C(1+|i-j|)^{-1/4},\qquad i,j\in\Z^2.
\]}
If the upper bound failed, we could choose $|i-j|\to\infty$ with
$|i-j|^{1/4}\E_{\beta_c}[\sigma_i\sigma_j]\to\infty$, since $|\sigma_i\sigma_j|=1$.
Set $a=|i-j|^{-1}$ and use compactness of the unit circle to take a subsequence with $a(j-i)\to u$, $|u|=1$.
Translation invariance and the two-point limit give
{\[
 |i-j|^{1/4}\E_{\beta_c}[\sigma_i\sigma_j]
 =a^{-1/4}\E_{\beta_c}[\sigma_0\sigma_{j-i}]
 \longrightarrow C_{\rm spin}^2G_2(0,u)=C_{\rm spin}^2,
\]}
a contradiction.

For each $w_j$, let $i_j$ be the unique site with $w_j\in i_j/n+[0,1/n)^2$.
A fixed disk $B_T$ contains all cells based in the bounded set $\Omega$.
Integrating $n^{1/8}\sigma_{i_j}$ over its cell gives
{\[
 \int_{i_j/n+[0,1/n)^2} n^{1/8}\sigma_{i_j}\dd^2w_j
 =n^{-2}n^{1/8}\sigma_{i_j}=n^{-15/8}\sigma_{i_j}.
\]} Thus, expanding $S_n^{2k}$, we obtain
\[
 \begin{aligned}
 &\E_{\beta_c}[\Phi_{1/n}(\1_\Omega)^{2k}]\\
 &\quad=\int_{B_T^{2k}} c_{\rm lat}^{-2k}n^{k/4}
      \E_{\beta_c}\!\left[\prod_{j=1}^{2k}\sigma_{i_j}\right]
      \prod_{j=1}^{2k}\1_\Omega(i_j/n)\,\dd^2w_j .
 \end{aligned}
\]
For $w\ne w'$ in the cells based at $i/n,j/n$,
\[
 n|w-w'|\le |i-j|+\sqrt2\le\sqrt2(1+|i-j|).
\]
The two-point bound therefore yields, even when $i=j$,
\[
 n^{1/4}\E_{\beta_c}[\sigma_i\sigma_j]
 \le C\left(\frac{n}{1+|i-j|}\right)^{1/4}
 \le 2^{1/8}C|w-w'|^{-1/4}.
\]
We absorb the fixed factors into $C$.
Applying the pairing inequality of \citet{Aizenman} with $m=k$ and
$u_j=i_j$, and using the preceding two-point bound for each pair, we obtain
\[
 \begin{aligned}
 n^{k/4}\E_{\beta_c}\!\left[\prod_{j=1}^{2k}\sigma_{i_j}\right]
 \le \sum_\pi\prod_{\{r,s\}\in\pi}
     \left(n^{1/4}\E_{\beta_c}[\sigma_{i_r}\sigma_{i_s}]\right)\le C^k\sum_\pi\prod_{\{r,s\}\in\pi}|w_r-w_s|^{-1/4}.
 \end{aligned}
\]
Since $\1_\Omega\le1$, the same bound holds for the integrand
after absorbing $c_{\rm lat}^{-2}$ into $C$.
Each variable occurs once, so each product has integral
\[
 \begin{aligned}
 \int_{B_T^{2k}}\prod_{\{i,j\}\in\pi}|w_i-w_j|^{-1/4}
                       \prod_{j=1}^{2k}\dd^2w_j
 &=\left(\int_{B_T^2}|w-w'|^{-1/4}\dd^2w\dd^2w'\right)^k\\
 &\le\left(2\pi |B_T|\int_0^{2T}r^{3/4}\dd r\right)^k<\infty,
 \end{aligned}
\]
where Tonelli's theorem\ \citep[Theorem~B.43]{FriedliVelenik2017} separates the pairs. For the inequality,
we integrate in polar coordinates about $w'$ and use $|w-w'|\le 2T$.

Since $i_j/n\to w_j$, the correlation limit holds off the diagonals and
$\1_\Omega(i_j/n)\to\1_\Omega(w_j)$ for $w_j\notin\partial\Omega$.
Both the diagonals and the sets where $w_j\in\partial\Omega$
have measure zero in $B_T^{2k}$.
Dominated convergence \citep[Theorem~B.40]{FriedliVelenik2017}
and the moment limit above give
\[
 \E X^{2k}=\left(\frac{C_{\rm spin}}{c_{\rm lat}}\right)^{2k}
 \int_{\Omega^{2k}}G_{2k}(w_1,\ldots,w_{2k})\prod_{j=1}^{2k}\dd^2w_j .
\]
For $k=1$, spin-flip symmetry, $G_2(z,w)=|z-w|^{-1/4}$ and
\eqref{main:random_variables} give {\[
 v^2=\E X^2
 =\left(\frac{C_{\rm spin}}{c_{\rm lat}}\right)^2
 \int_{\Omega^2}|z-w|^{-1/4}\dd^2z\dd^2w
 =\left(\frac{C_{\rm spin}}{c_{\rm lat}}\right)^2v^2>0.
\]}
Thus $C_{\rm spin}=c_{\rm lat}$ and
\begin{equation}\label{model:correlation_integrals}
 \E X^{2k}=\int_{\Omega^{2k}}G_{2k}(w_1,\ldots,w_{2k})
                             \prod_{j=1}^{2k}\dd^2w_j.
\end{equation}

To expand $M(z)$, we first bound the moments in
\eqref{model:correlation_integrals}. Taking $m=k$ in\ \eqref{model:lattice_moment_bound} and using convergence of the even moments, we obtain
\[
 \begin{aligned}
 \E X^{2k}
 &=\lim_{n\to\infty}\E_{\beta_c}
      \left(c_{\rm lat}^{-1}n^{-15/8}S_n\right)^{2k}\\
 &\le (2k-1)!!\lim_{n\to\infty}
      \left(c_{\rm lat}^{-1}n^{-15/8}B_n\right)^{2k}
 =(2k-1)!!v^{2k},
 \end{aligned}
\]
where the last equality follows from \eqref{main:lattice_limit}.
Spin-flip symmetry passes to the limit in law, so $X$ and $-X$ have
the same distribution. Since the even moments are finite, the odd
moments exist and vanish. Thus
\begin{equation}\label{model:moments}
 \E X^{2k-1}=0,\qquad \E X^{2k}\le(2k-1)!!v^{2k},\qquad k\ge1.
\end{equation}

Since $Y=X/v$, \eqref{model:moments} implies
\[
 \frac{\E Y^{2k}}{(2k)!}\le\frac{(2k-1)!!}{(2k)!}
 =\frac{1}{2^k k!},\qquad k\ge1.
\]
For $R>0$, apply monotone convergence\ \citep[Theorem~B.39]{FriedliVelenik2017} to the nonnegative series for
$\cosh(RY)$ to obtain
\[
 \E e^{R|Y|}\le 2\E\cosh(RY)
 =2\sum_{k=0}^{\infty}\frac{R^{2k}\E Y^{2k}}{(2k)!}
 \le 2e^{R^2/2}.
\]

For $|z|\le R$,
\[
 \sum_{m=0}^\infty\frac{|zY|^m}{m!}\le e^{R|Y|}.
\]
The right-hand side is integrable, so we can take expectations term by
term, with uniform convergence on each such disk. By symmetry,
\[
 M(z)=\sum_{m=0}^\infty\frac{z^m}{m!}\E Y^m
 =1+\sum_{k=1}^\infty\frac{z^{2k}}{(2k)!\,v^{2k}}\E X^{2k}.
\]
Substituting \eqref{model:correlation_integrals}, we obtain
\begin{equation}\label{main:explicit_transform}
 M(z)=1+\sum_{k=1}^\infty
 \frac{z^{2k}}{(2k)!\,v^{2k}}
 \int_{\Omega^{2k}}G_{2k}(w_1,\ldots,w_{2k})
                  \prod_{j=1}^{2k}\dd^2w_j.
\end{equation}
Thus $M$ is entire and even, with $M(0)=M''(0)=1$.
 The nonnegative coefficients in \eqref{main:explicit_transform}
and the moment bound \eqref{model:moments} yield
\[
 |M(z)|\le M(|z|)\le
 \sum_{k=0}^\infty\frac{(|z|^2/2)^k}{k!}=e^{|z|^2/2}.
\]
To rule out a quadratic term in the exponent in Hadamard's factorization\ \citep[Chapter~5, Theorem~5.1]{SteinShakarchi2003},
we use \eqref{main:K}, which gives
\[
 \log M(t)=\frac{15a}{16}t^{16/15}+O(t^{8/15})
 \qquad(t\to\infty).
\]
Together with continuity on bounded intervals, this yields
\begin{equation}\label{model:transform}
 |M(z)|\le M(|z|)\le Ce^{C|z|^{16/15}},\qquad z\in\C.
\end{equation}

\noindent\textbf{The location of the zeros.}

{Having established the growth bound \(\eqref{model:transform}\), we now show that all zeros of \(M\) lie on the imaginary axis. Since \(M\) is even, it suffices to show that \(M(z)\ne 0\) for \(\operatorname{Re}z>0\). Fix $n$ and let
$V$ be a finite box containing $n\Omega\cap\Z^2$. The full-plane
standard deviation $B_n$ in \eqref{main:lattice_magnetization}
is independent of $V$. Since $0\in\Omega$, spin-flip symmetry and
nonnegative correlations give
\[
 B_n^2=\sum_{i,j\in n\Omega\cap\Z^2}\E_{\beta_c}[\sigma_i\sigma_j]
 \ge \sum_{i\in n\Omega\cap\Z^2}\E_{\beta_c}\sigma_i^2
 =|n\Omega\cap\Z^2|\ge1.
\]
For a magnetic field $h=(h_i)_{i\in V}$,
the free-boundary partition function corresponding to
\eqref{main:ising-hamiltonian} is
\[
 Z_V(h)=\sum_{\sigma\in\{-1,1\}^{V}}
 \exp\left\{-\mathcal H_{V,\beta_c}(\sigma)+\sum_{i\in V}h_i\sigma_i\right\}.
\]}
Multiplying the zero-field weight by $e^{zS_n/B_n}$ adds a field
$z/B_n$ at each site in $n\Omega\cap\Z^2$ and leaves the field zero
elsewhere. To apply the multivariate Lee--Yang theorem\ \citep[Theorem~8.1(a)]{BB}, we need every
field to have strictly positive real part. We therefore fix
$\varepsilon>0$ and set
\begin{equation}\label{an:product_lattice_fields}
 h_i(z,\varepsilon)=
 \begin{cases}
 z/B_n,&i\in n\Omega\cap\Z^2,\\
 \varepsilon,&i\in V\setminus(n\Omega\cap\Z^2).
 \end{cases}
\end{equation}

For $\Ree z>0$, the real parts in \eqref{an:product_lattice_fields}
are $\Ree z/B_n>0$ and $\varepsilon>0$. The nearest-neighbor couplings
are ferromagnetic, with $\beta_c/2$ for each orientation of an edge in
the\ sum over ordered pairs. The theorem therefore excludes
zeros in this half-plane. At $z=0$ all weights are positive. Thus
\begin{equation}\label{an:product_nonvanishing}
 Z_V(h(z,\varepsilon))\ne0\quad(\Ree z>0),\qquad
 Z_V(h(0,\varepsilon))>0.
\end{equation}

To pass zero-freeness to $M$, we next prove local uniform convergence in $z$
at each of the three limits:
\begin{align}
 \frac{Z_V(h(z,\varepsilon))}{Z_V(h(0,\varepsilon))}
 &\xrightarrow[\varepsilon\downarrow0]{}
     \E^{\mathrm{free}}_{V,\beta_c}e^{zS_n/B_n}
     \label{an:product_finite_transform}\\
 &\xrightarrow[V\uparrow\Z^2]{}\E_{\beta_c}e^{zS_n/B_n}\label{an:product_full_plane_transform}\\
 &\xrightarrow[n\to\infty]{}M(z).
     \label{an:product_lattice_limits}
\end{align}

Fix $R>0$. For fixed $n,V$, divide both partition functions
in \eqref{an:product_finite_transform} by $Z_V(0)$. For the numerator,
\[
 \frac{Z_V(h(z,\varepsilon))}{Z_V(0)}
 =\E^{\mathrm{free}}_{V,\beta_c}
 \exp\left\{\frac{zS_n}{B_n}
      +\varepsilon\sum_{i\in V\setminus(n\Omega\cap\Z^2)}\sigma_i\right\}.
\]
Since both spin sums are bounded in absolute value by $|V|$,
\[
 \sup_{|z|\le R}\left|
 \frac{Z_V(h(z,\varepsilon))}{Z_V(0)}
 -\E^{\mathrm{free}}_{V,\beta_c}e^{zS_n/B_n}\right|
 \le e^{R|V|/B_n}(e^{\varepsilon|V|}-1)
 \longrightarrow0\qquad(\varepsilon\downarrow0).
\]
At $z=0$ this shows that $Z_V(h(0,\varepsilon))/Z_V(0)\to1$,
proving \eqref{an:product_finite_transform} uniformly on $|z|\le R$.

Next keep $n$ fixed and let $V\uparrow\Z^2$. The sum $S_n$ depends
only on the finitely many spins in $n\Omega\cap\Z^2$. Thus
\[
 \begin{aligned}
 &\sup_{|z|\le R}\left|\E^{\mathrm{free}}_{V,\beta_c}e^{zS_n/B_n}
                      -\E_{\beta_c}e^{zS_n/B_n}\right|\\
 &\quad\le\sum_s e^{R|s|/B_n}
 \left|\PP^{\mathrm{free}}_{V,\beta_c}(S_n=s)-\PP_{\beta_c}(S_n=s)\right|
 \longrightarrow0,
 \end{aligned}
\]
since the sum over $s$ is finite and each probability converges by
the definition of $\PP_{\beta_c}$. We have therefore established \eqref{an:product_full_plane_transform} uniformly on $|z|\le R$.

For the last limit in \eqref{an:product_lattice_limits}, weak
convergence alone does not suffice when $\Ree z\ne0$, since
$x\mapsto e^{zx}$ is then unbounded. To apply Vitali's theorem\ \citep[Theorem~B.25]{FriedliVelenik2017}, we
need a bound uniform in $n$ on each disk.{\ Taking $m=k$ in \eqref{model:lattice_moment_bound},
dividing by $B_n^{2k}$, and using spin-flip symmetry}, we obtain for real $t$
\[
 \E_{\beta_c}e^{tS_n/B_n}
 =1+\sum_{k=1}^\infty\frac{t^{2k}}{(2k)!}
       \E_{\beta_c}(S_n/B_n)^{2k}
 \le\sum_{k=0}^\infty\frac{(t^2/2)^k}{k!}=e^{t^2/2}.
\]
Thus, taking $t=\Ree z$, we have
\begin{equation}\label{an:product_lattice_majorant}
 \begin{gathered}
 \E_{\beta_c}(S_n/B_n)^{2k}\le(2k-1)!!\qquad(k\ge1),\\
 \left|\E_{\beta_c}e^{zS_n/B_n}\right|
 \le \E_{\beta_c}e^{(\Ree z)S_n/B_n}
 \le e^{(\Ree z)^2/2}\qquad(z\in\C).
 \end{gathered}
\end{equation}
 Since $S_n/B_n\Longrightarrow Y$ by \eqref{main:lattice_limit} and
\eqref{main:random_variables}, the transforms converge to $M$ on $i\R$.

For each real $u$, the function $x\mapsto e^{iux}$ is
bounded and continuous, so
\[
 \E_{\beta_c}e^{iuS_n/B_n}\longrightarrow \E e^{iuY}=M(iu).
\]
Each transform is entire because $S_n$ takes only finitely many
values. By \eqref{an:product_lattice_majorant} all are bounded by
$e^{R^2/2}$ on $|z|\le R$. Since $0$ is an accumulation point of
$i\R$ in $\C$, Vitali's theorem gives locally uniform convergence on
$\C$. The limit agrees with $M$ on $i\R$, hence everywhere by the
identity theorem\ \citep[Chapter~2, Corollary~4.9]{SteinShakarchi2003}.

The ratio in (5.9) has no zeros in the right half-plane. Since each of the three limits is locally uniform, Hurwitz's theorem\ \citep[Theorem~B.26]{FriedliVelenik2017} implies that at each step the limit either has no zeros in this half-plane or vanishes identically. We exclude the latter case by evaluating
at the interior point $z=1$, where
\[
 \E^{\mathrm{free}}_{V,\beta_c}e^{S_n/B_n}>0,\qquad
 \E_{\beta_c}e^{S_n/B_n}>0,\qquad M(1)=\E e^Y>0.
\]
Hence $M(z)\ne0$ for $\Ree z>0$.
Evenness excludes zeros on $\Ree z<0$, and $M(0)=1$ excludes the origin.

\noindent\textbf{The paired product and its normalization.}
Write the zeros as $\pm ir_j$, with $r_j>0$, counted with multiplicity.
By \eqref{model:transform} the order of $M$ is at most $16/15<2$.

Since $a>0$, the asymptotic formula for $\log M(t)$ in \eqref{main:K}
rules out any smaller order. As $\lfloor 16/15\rfloor=1$, Hadamard's
factorization theorem \citep[Chapter~5, Theorem~5.1]{SteinShakarchi2003}
gives an exponential factor of the form $e^{\alpha z+\beta}$
for some $\alpha,\beta\in\C$. Taking $s=2>16/15$ in
\citet[Chapter~5, Theorem~2.1(ii)]{SteinShakarchi2003} gives
\[
 \sum_j\bigl(|ir_j|^{-2}+|-ir_j|^{-2}\bigr)=2\sum_j r_j^{-2}<\infty.
\]
We may therefore use the canonical factors of genus one
\citep[see also the proof of Proposition~13 in][]{NW}.
The factors for $\pm ir_j$
combine to yield
\begin{equation}\label{an:paired_zero_factors}
 \left(1-\frac{z}{ir_j}\right)e^{z/(ir_j)}
 \left(1+\frac{z}{ir_j}\right)e^{-z/(ir_j)}
 =1+\frac{z^2}{r_j^2}.
\end{equation}

For every $R>0$,
\[
 \sum_j\sup_{|z|\le R}\left|\frac{z^2}{r_j^2}\right|
 =R^2\sum_jr_j^{-2}<\infty.
\]
Hence the product in
\[
 M(z)=e^{\alpha z+\beta}\prod_j\left(1+\frac{z^2}{r_j^2}\right)
\]
converges locally uniformly. The product is even and equals $1$ at the origin,
so its derivative there vanishes. Evaluating $M$ and $M'$ at the
origin, we obtain
\[
 1=M(0)=e^\beta,\qquad 0=M'(0)=\alpha e^\beta.
\]
Thus $\alpha=0$ and the exponential factor is identically $1$.
This recovers the Lee--Yang product of
\citet[Proposition~2, Eq.~(2.2)]{Newman1975} with Gaussian coefficient zero.

Since $\Var(Y)=1$, we have $\PP(|Y|>0)>0$ and $\E Y^{2k}>0$ for every
$k\ge1$. Thus $M$ is not a polynomial and has infinitely many pairs of zeros.
In the finite product, a term of degree two comes from
choosing $z^2/r_j^2$ in one factor and $1$ in all the others.
{Write $P_N(z)=\prod_{j=1}^N(1+z^2/r_j^2)$, so that
$P_N''(0)/2=\sum_{j=1}^N r_j^{-2}$. Since $P_N-M$ is entire,
Cauchy's integral formula \citep[Chapter~2, Corollary~4.2]{SteinShakarchi2003}
on the positively oriented unit circle gives
\[
 \frac{P_N''(0)-M''(0)}{2}
 =\frac{1}{2\pi i}\int_{|\zeta|=1}
       \frac{P_N(\zeta)-M(\zeta)}{\zeta^3}\dd\zeta.
\]
The right-hand side is bounded in modulus by
$\sup_{|\zeta|=1}|P_N(\zeta)-M(\zeta)|$, which tends to zero by
local uniform convergence. Thus
\[
 \sum_{j=1}^N r_j^{-2}\longrightarrow \frac12 M''(0)=\frac12\E Y^2=\frac12.
\]}
This proves \eqref{an:ising-LY}.
\hfill\(\square\)

\subsection{Proofs of Lemma~\ref{an:fourier} and Proposition~\ref{an:factorization}}
\label{proof:fourier_decay}

Fix $\Omega$ and omit the window subscripts. We first prove the two Fourier bounds in Lemma~\ref{an:fourier}
and then estimate $K''(t)$ and $\Lcal(t)$ as $t\to\infty$. Both arguments use the product \eqref{an:ising-LY} and
the growth of $K$ on the positive real axis. By
\eqref{main:coefficients} and \eqref{main:K},
\[
 a=\frac{B|\Omega|}{v^{16/15}}>0,\qquad
 K(t)\sim\frac{15a}{16}t^{16/15}\quad(t\to\infty).
\]
The next lemma, proved in Appendix~\ref{app:complex_growth}, extends
this asymptotic to the right half-plane.

\begin{lemma}\label{an:regular-variation}
By \eqref{an:ising-LY}, $M$ has no zeros in $\Ree z>0$.
Choose its analytic logarithm $K$ to be real on the positive axis.
As $t\to\infty$,
\begin{equation}\label{an:complex-growth}
 t^{-16/15}K(tz)\longrightarrow\frac{15a}{16}z^{16/15}
 \quad\text{locally uniformly in }\Ree z>0,
\end{equation}
where the power uses the branch $|\arg z|<\pi/2$. In particular,
\begin{equation}\label{an:derivatives}
 \begin{gathered}
 K''(t)\sim\frac a{15}t^{-14/15},\qquad
 K^{(3)}(t)=O(t^{-29/15}),\\
 \sup_{|z-t|\le t/2}|K^{(4)}(z)|=O(t^{-44/15}).
 \end{gathered}
\end{equation}
On the closed sector $0\le\theta\le\pi/2$, we have
\begin{equation}\label{an:indicator}
 \limsup_{R\to\infty}\sup_{0\le\theta\le\pi/2}
 \left\{R^{-16/15}\log|M(Re^{i\theta})|
             -\frac{15a}{16}\cos\frac{16\theta}{15}\right\}\le0.
\end{equation}
At zeros of $M$, $\log|M|=-\infty$.
\end{lemma}

\noindent\textbf{Proof of Lemma~\ref{an:fourier}.}
\textup{(i)} For $t\ge0$, symmetry of $Y$ and complex conjugation give
\begin{equation}\label{an:fourier_symmetry}
 M(t)=\E\cosh(tY)\ge1,\qquad
 M(t-iu)=\overline{M(t+iu)}.
\end{equation}
It suffices to consider $u\ge0$. Since $\arg(t+iu)\to\pi/2$ as
$u\to\infty$, we use \eqref{an:indicator}. For $0\le\theta\le\pi/2$,
\[
 \cos(16\theta/15)<0
 \quad\Longleftrightarrow\quad \theta>15\pi/32.
\]
For $u\ge C_0t$ and $u>0$, including
$t=0$ when $\arg(t+iu)=\pi/2$, we have
\[
 \arctan C_0\le\arg(t+iu)\le\frac\pi2,\qquad
 \cos\!\left(\frac{16}{15}\arg(t+iu)\right)
 \le\cos\!\left(\frac{16}{15}\arctan C_0\right)<0.
\]

Set $c=-(15a/32)\cos((16/15)\arctan C_0)>0$.
By \eqref{an:indicator}, there exists $R_0>0$ such that for $R\ge R_0$
and $\arctan C_0\le\theta\le\pi/2$,
\[
 R^{-16/15}\log|M(Re^{i\theta})|
 \le \frac{15a}{16}\cos\frac{16\theta}{15}+c\le-2c+c=-c.
\]
Both $c$ and $R_0$ are independent of $t$. Taking $Re^{i\theta}=t+iu$
and using $M(t)\ge1$, we obtain
\begin{equation}\label{an:large_frequency_decay}
 \frac{|M(t+iu)|}{M(t)}\le |M(t+iu)|
 \le e^{-c|t+iu|^{16/15}}\le e^{-cu^{16/15}},
 \qquad u\ge\max\{C_0t,R_0\}.
\end{equation}
By \eqref{an:fourier_symmetry}, this proves \eqref{an:fourier_decay} for both signs of $u$.

\noindent\textup{(ii)} For $t\ge R_0/C_0$, \eqref{an:fourier_decay} already
covers $|u|>C_0t$. By symmetry it remains to treat $0\le u\le C_0t$.
For $t>0$, use the analytic logarithm from Lemma~\ref{an:regular-variation}
to write
\[
 f_t(u)=\log\left|\frac{M(t+iu)}{M(t)}\right|
       =\Ree\{K(t+iu)-K(t)\}.
\]
The first two derivatives with respect to $u$ are
\[
 f_t'(u)=-\Imm K'(t+iu),\qquad f_t''(u)=-\Ree K''(t+iu).
\]
We have $f_t(0)=0$ and $f_t'(0)=0$ since $K'(t)$ is real.
For a quadratic upper bound on $f_t$, it suffices to find a uniform
lower bound on $\Ree K''(t+iv)$ for $0\le v\le C_0t$ and integrate twice.

We estimate the second derivative of the error in \eqref{an:complex-growth}
on a fixed vertical segment. Write
\[
 E_t(z)=t^{-16/15}K(tz)-\frac{15a}{16}z^{16/15},
 \qquad S=\{1+is:0\le s\le C_0\}.
\]
The closed $1/2$-neighborhood $D$ of $S$ is compact and lies in
$\{\Ree z>0\}$. Thus $E_t$ is analytic on a neighborhood of $D$ and
$\sup_{\zeta\in D}|E_t(\zeta)|\to0$ by \eqref{an:complex-growth}.
For $z\in S$ the closed disk $|\zeta-z|\le1/2$ lies in $D$.
Cauchy's integral formula \citep[Chapter~2, Corollary~4.2]{SteinShakarchi2003}
therefore gives
\[
 \begin{aligned}
 E_t''(z)&=\frac{2!}{2\pi i}\int_{|\zeta-z|=1/2}
                  \frac{E_t(\zeta)}{(\zeta-z)^3}\dd\zeta,\\
 \sup_{z\in S}|E_t''(z)|
 &\le\frac{2!}{2\pi}\frac{\pi}{(1/2)^3}
       \sup_{\zeta\in D}|E_t(\zeta)|
 =8\sup_{\zeta\in D}|E_t(\zeta)|=o(1).
 \end{aligned}
\]
By the chain rule,
\[
 E_t''(z)=t^{14/15}K''(tz)-\frac a{15}z^{-14/15}.
\]
Substituting $z=1+iv/t\in S$ yields, uniformly for $0\le v\le C_0t$,
\[
 t^{14/15}K''(t+iv)=\frac a{15}(1+iv/t)^{-14/15}+o(1).
\]
For $0\le s\le C_0$ we have $0\le(14/15)\arctan s\le(14/15)\arctan C_0<\pi/2$.
Hence
\[
 \Ree(1+is)^{-14/15}
 =\frac{\cos((14/15)\arctan s)}{(1+s^2)^{7/15}}
 \ge\frac{\cos((14/15)\arctan C_0)}{(1+C_0^2)^{7/15}}
 =:m_0>0.
\]
Choose $t_0\ge R_0/C_0$ so that the uniform error has modulus at most
$am_0/30$ for $t\ge t_0$. For $s=v/t$, the leading term has real part
at least $am_0/15$. Hence
\[
 t^{14/15}\Ree K''(t+iv)
 \ge \frac{am_0}{15}-\frac{am_0}{30}=\frac{am_0}{30},
 \qquad 0\le v\le C_0t.
\]
We now integrate twice from $0$ to $u$. Both initial values vanish, so
\[
 \begin{aligned}
 f_t(u)&=-\int_0^u(u-v)\Ree K''(t+iv)\dd v\\
 &\le -\frac{am_0}{30}t^{-14/15}\int_0^u(u-v)\dd v
 =-\frac{am_0}{60}t^{-14/15}u^2.
 \end{aligned}
\]
We exponentiate this inequality and use \eqref{an:fourier_symmetry}
to extend the Gaussian bound to $|u|\le C_0t$. Taking the smaller of $am_0/60$ and the constant
in \eqref{an:large_frequency_decay} as $c$ proves both
\eqref{an:fourier_decay} and \eqref{an:fourier_uniform}.\hfill\(\square\)

\noindent\textbf{Proof of Proposition~\ref{an:factorization}.}
Since $t_x\to\infty$ by \eqref{an:saddle-location}, we can use
\eqref{an:fourier_uniform} to control the Fourier integral at $t=t_x$. We first estimate the
tilted variance $K''(t_x)$ in \eqref{an:saddle-variance} and then
the standardized integral $\Lcal(t_x)$ in \eqref{an:local_integral_error}.

\noindent\emph{The tilted variance.}
By \eqref{an:derivatives}, $K''(t)\sim(a/15)t^{-14/15}$.
To obtain the relative error in \eqref{an:saddle-variance} without
differentiating the remainder in \eqref{an:mean-bound}, we take a
symmetric difference quotient of $K'$. Uniformly for $0<h\le t/2$,
\[
 K'(s)=as^{1/15}+O(t^{-7/15}),\qquad
 s=t\pm h\in[t/2,3t/2].
\]
Subtracting the expansion at $t-h$ from that at $t+h$ and dividing by $2h$ gives
\[
 \frac{K'(t+h)-K'(t-h)}{2h}
 =a\frac{(t+h)^{1/15}-(t-h)^{1/15}}{2h}+O(h^{-1}t^{-7/15}).
\]
For $g\in C^3([t-h,t+h])$, Taylor's formula yields
\[
 \left|\frac{g(t+h)-g(t-h)}{2h}-g'(t)\right|
 \le\frac{h^2}{6}\sup_{|s-t|\le h}|g'''(s)|.
\]
For $g=K'$, \eqref{an:derivatives} bounds $|g'''(s)|=|K^{(4)}(s)|$
by $Ct^{-44/15}$ throughout the interval. For $g(s)=as^{1/15}$,
\[
 g'(t)=\frac a{15}t^{-14/15},\qquad
 g'''(s)=\frac a{15}\left(-\frac{14}{15}\right)
                 \left(-\frac{29}{15}\right)s^{-44/15}
         =O(t^{-44/15}).
\]
Each difference quotient differs from the corresponding derivative by
$O(h^2t^{-44/15})$. Thus
\begin{equation}\label{an:variance_difference_quotient}
 K''(t)=\frac a{15}t^{-14/15}
       +O(h^2t^{-44/15}+h^{-1}t^{-7/15}).
\end{equation}

To balance the errors in \eqref{an:variance_difference_quotient}, we solve
\[
 h^2t^{-44/15}=h^{-1}t^{-7/15}
 \quad\Longleftrightarrow\quad h^3=t^{37/15}
 \quad\Longleftrightarrow\quad h=t^{37/45}.
\]
With this choice,
\[
 \frac ht=t^{-8/45}\to0,\qquad
 h^2t^{-44/15}=h^{-1}t^{-7/15}=t^{-58/45}.
\]
Since $t^{-58/45}/t^{-14/15}=t^{-16/45}$, we obtain
\begin{equation}\label{an:quantitative_variance}
 K''(t)=\frac a{15}t^{-14/15}\{1+O(t^{-16/45})\}.
\end{equation}
By \eqref{an:saddle-location}, $t_x=(x/a)^{15}\{1+O(x^{-8})\}$, so
\[
 t_x^{-16/45}=O(x^{-16/3}),\qquad
 t_x^{-14/15}=(x/a)^{-14}\{1+O(x^{-8})\}.
\]
Substituting in \eqref{an:quantitative_variance} proves
\eqref{an:saddle-variance}, since $x^{-8}=o(x^{-16/3})$.

\noindent\emph{The standardized Fourier integral.}
Since $t_x\asymp x^{15}$ by \eqref{an:saddle-location}, it suffices
for \eqref{an:local_integral_error} to prove
\[
 \Lcal(t)=1+O(t^{-16/15})\qquad(t\to\infty).
\]
Under $\PP_{\Omega,t}$, let $\sigma_t$ be the standard deviation of $Y$
and $\chi_t$ the characteristic function of $Y-K'(t)$. Thus
\begin{equation}\label{an:tilted_statistics}
 \sigma_t=\sqrt{K''(t)},\qquad
 \chi_t(u)=e^{-iuK'(t)}\frac{M(t+iu)}{M(t)},\qquad t\ge0.
\end{equation}
With $w=\sigma_t u$ as in the derivation of \eqref{an:exact-inversion},
the characteristic function of the standardized variable satisfies
\[
 \E_{\Omega,t}\exp\!\left(iw\frac{Y-K'(t)}{\sigma_t}\right)
 =\chi_t(w/\sigma_t).
\]
In this notation, \eqref{main:tilted_fourier} reads
\begin{equation}\label{an:standardized_fourier_integral}
 \Lcal(t)=\frac1{\sqrt{2\pi}}\int_\R\chi_t(w/\sigma_t)\dd w.
\end{equation}

To expand $\log\chi_t(w/\sigma_t)$ near $w=0$, we use
$\sigma_t\asymp t^{-7/15}$ from \eqref{an:quantitative_variance}
and the derivative bounds in \eqref{an:derivatives}. As $t\to\infty$,
\begin{equation}\label{an:tilted_scales}
 \begin{aligned}
 t\sigma_t&\asymp t^{8/15},\\
 \frac{K^{(3)}(t)}{\sigma_t^3}
 &=O(t^{-29/15+21/15})=O(t^{-8/15}),\\
 \sup_{|z-t|\le t/2}\frac{|K^{(4)}(z)|}{\sigma_t^4}
 &=O(t^{-44/15+28/15})=O(t^{-16/15}).
 \end{aligned}
\end{equation}
We split at $|w|=\log t$ so that the cubic term is uniformly small
on the central interval and the Gaussian tail is negligible. Indeed,
for each fixed $\lambda>0$,
\[
 t^{-8/15}(\log t)^3=o(1),\qquad
 e^{-\lambda(\log t)^2}=o(t^{-16/15}).
\]
For $t>1$, \eqref{an:standardized_fourier_integral} becomes
\begin{equation}\label{an:fourier_split}
 \Lcal(t)=\frac1{\sqrt{2\pi}}\int_{|w|\le\log t}\chi_t(w/\sigma_t)\dd w
         +\frac1{\sqrt{2\pi}}\int_{|w|>\log t}\chi_t(w/\sigma_t)\dd w.
\end{equation}

\noindent\emph{Central range, $|w|\le\log t$.}
By \eqref{an:tilted_scales},
\[
 \sup_{|w|\le\log t}\frac{|w|}{t\sigma_t}
 =\frac{\log t}{t\sigma_t}\longrightarrow0.
\]
Thus for large $t$ the segment from $t$ to $t+iw/\sigma_t$ lies in
$|z-t|\le t/2$. With the branch of $K$ in Lemma~\ref{an:regular-variation},
the logarithm normalized by $\log\chi_t(0)=0$ satisfies
\[
 \log\chi_t(w/\sigma_t)
 =K(t+iw/\sigma_t)-K(t)-iwK'(t)/\sigma_t.
\]
Expand $s\mapsto K(t+isw/\sigma_t)$ at $s=0$ through order three
and evaluate at $s=1$. The linear term cancels, and
$\tfrac12 K''(t)(iw/\sigma_t)^2=-w^2/2$ by \eqref{an:tilted_statistics}.
By \eqref{an:tilted_scales}, the absolute remainder is at most
\[
 \frac{|w|^4}{24}
 \sup_{|z-t|\le t/2}\frac{|K^{(4)}(z)|}{\sigma_t^4}
 =O(t^{-16/15}|w|^4).
\]
Hence, uniformly for $|w|\le\log t$,
\begin{equation}\label{an:central_fourier_expansion}
 \log\chi_t(w/\sigma_t)
 =-\frac{w^2}{2}+\frac{K^{(3)}(t)}{6\sigma_t^3}(iw)^3
                   +O(t^{-16/15}|w|^4).
\end{equation}

To exponentiate \eqref{an:central_fourier_expansion}, put
$z=\log\chi_t(w/\sigma_t)+w^2/2$. Since $t^{-8/15}|w|\le
t^{-8/15}\log t\to0$, \eqref{an:tilted_scales} gives
\[
 |z|\le Ct^{-8/15}|w|^3\le Ct^{-8/15}(\log t)^3=o(1).
\]
The remainder after the linear term in the exponential series satisfies
\[
 |e^z-1-z|\le\tfrac12 e^{|z|}|z|^2=O(t^{-16/15}|w|^6).
\]
Combining this $O(t^{-16/15}|w|^6)$ error with the
$O(t^{-16/15}|w|^4)$ remainder in \eqref{an:central_fourier_expansion},
we obtain
\begin{equation}\label{an:central_fourier_approximation}
 \chi_t(w/\sigma_t)=e^{-w^2/2}
 \left[1+\frac{K^{(3)}(t)}{6\sigma_t^3}(iw)^3
       +O\!\left(t^{-16/15}(|w|^4+|w|^6)\right)\right].
\end{equation}
The cubic term is odd in $w$, so
\[
 \int_{-\log t}^{\log t}(iw)^3e^{-w^2/2}\dd w=0.
\]
Consequently, \eqref{an:central_fourier_approximation} implies
\[
 \left|\int_{-\log t}^{\log t}
   \bigl(\chi_t(w/\sigma_t)-e^{-w^2/2}\bigr)\dd w\right|
 \le Ct^{-16/15}\int_{\R}(|w|^4+|w|^6)e^{-w^2/2}\dd w
 =O(t^{-16/15}).
\]

For fixed $\lambda>0$ and $t>1$, the Gaussian tail satisfies
\begin{equation}\label{an:gaussian_log_tail}
 \int_{|w|>\log t} e^{-\lambda w^2}\dd w
 \le \frac{2}{\log t}\int_{\log t}^\infty w e^{-\lambda w^2}\dd w
 =\frac{e^{-\lambda(\log t)^2}}{\lambda\log t}
 =o(t^{-16/15}).
\end{equation}
Taking $\lambda=1/2$ in \eqref{an:gaussian_log_tail} and using
$\int_\R e^{-w^2/2}\dd w=\sqrt{2\pi}$, we conclude that
\begin{equation}\label{an:central_fourier_integral}
 \frac1{\sqrt{2\pi}}\int_{-\log t}^{\log t}\chi_t(w/\sigma_t)\dd w
 =1+O(t^{-16/15}).
\end{equation}

\noindent\emph{Tail range, $|w|>\log t$.}
{Fix $C_0>\tan(15\pi/32)$ and take $c$ and $t_0$ from Lemma~\ref{an:fourier}.
The centering factor in \eqref{an:tilted_statistics} has modulus one, so
\[
 |\chi_t(u)|=\left|\frac{M(t+iu)}{M(t)}\right|.
\]
For $t\ge t_0$, the substitution $u=w/\sigma_t$ in \eqref{an:fourier_uniform}
splits the tail at $|w|=C_0t\sigma_t$. By \eqref{an:tilted_scales},
$t\sigma_t\asymp t^{8/15}$, so $\log t<C_0t\sigma_t$ for large $t$.
On $\log t<|w|\le C_0t\sigma_t$, the first bound takes the form
\[
 |\chi_t(w/\sigma_t)|
 \le \exp\!\left(-\frac{ct^{-14/15}}{\sigma_t^2}w^2\right).
\]
By \eqref{an:quantitative_variance}, $ct^{-14/15}/\sigma_t^2\to15c/a$,
so this coefficient is at least $15c/(2a)$ for large $t$.
It follows from \eqref{an:gaussian_log_tail} with $\lambda=15c/(2a)$ that
\[
 \int_{\log t<|w|\le C_0t\sigma_t}|\chi_t(w/\sigma_t)|\dd w
 \le\int_{|w|>\log t}e^{-15cw^2/(2a)}\dd w=o(t^{-16/15}).
\]}
For $|w|>C_0t\sigma_t$, return to $u$ and use
$|\chi_t(-u)|=|\chi_t(u)|$ to write
\[
 \int_{|w|>C_0t\sigma_t}|\chi_t(w/\sigma_t)|\dd w
 =2\sigma_t\int_{C_0t}^\infty|\chi_t(u)|\dd u.
\]
By the second bound in \eqref{an:fourier_uniform} and $1\le u^{1/15}$
for $u>C_0t>1$,
\[
 \begin{aligned}
 2\sigma_t\int_{C_0t}^\infty|\chi_t(u)|\dd u
 &\le 2\sigma_t\int_{C_0t}^\infty e^{-cu^{16/15}}\dd u\\
 &\le 2\sigma_t\int_{C_0t}^\infty u^{1/15}e^{-cu^{16/15}}\dd u
 =\frac{15\sigma_t}{8c}e^{-c(C_0t)^{16/15}}.
 \end{aligned}
\]
Since $\sigma_t\asymp t^{-7/15}$, the last bound is $o(t^{-16/15})$.
Summing over the two ranges, we conclude that
\begin{equation}\label{an:fourier_tail_integral}
 \int_{|w|>\log t}|\chi_t(w/\sigma_t)|\dd w=o(t^{-16/15}).
\end{equation}

Returning to \eqref{an:fourier_split}, we apply
\eqref{an:central_fourier_integral} to the central integral and
\eqref{an:fourier_tail_integral} to the absolute value of the tail.
Thus
\[
 \begin{aligned}
 |\Lcal(t)-1|
 &\le \left|\frac1{\sqrt{2\pi}}\int_{|w|\le\log t}
       \chi_t(w/\sigma_t)\dd w-1\right|
      +\frac1{\sqrt{2\pi}}\int_{|w|>\log t}|\chi_t(w/\sigma_t)|\dd w\\
 &=O(t^{-16/15})+o(t^{-16/15})=O(t^{-16/15}).
 \end{aligned}
\]
Finally, $t_x\asymp x^{15}$ by \eqref{an:saddle-location}, so
\[
 \Lcal(t_x)=1+O(t_x^{-16/15})=1+O(x^{-16}).
\]
This proves \eqref{an:local_integral_error} and completes the proof of
Proposition~\ref{an:factorization}.
\hfill\(\square\)

\subsection{Proof of Proposition~\ref{pos:positive}}
\label{proof:strict_positive}
Fix $\Omega$ and omit the window subscripts. Write $X=X_\Omega$,
$v=\sqrt{\Var(X)}>0$ and $Y=X/v$ as in \eqref{main:random_variables}.
Let $p$ be the continuous density of $Y$ in \eqref{an:density_fourier}.

A bounded real-analytic probability density can vanish only at isolated
points. The convolution of two such densities is therefore strictly
positive everywhere. We obtain the two densities in the scaling limit
by conditioning on the spins outside two disjoint squares in $\Omega$.

\noindent\textbf{Conditional independence in two squares.}
Choose open squares $Q_1,Q_2$ with sides parallel to the coordinate
axes and disjoint closures contained in $\Omega$. We take $a=1/n$
and write $\PP_{0,a}$ and $\E_{0,a}$ for the full-plane critical
zero-field lattice law and its expectation. Recall from
Section~\ref{proof:flat_positive} that the lattice magnetization field is
\begin{equation}\label{model:lattice_field}
 \Phi_a=c_{\rm lat}^{-1}a^{15/8}\sum_{j\in\Z^2}\sigma_j\delta_{aj}.
\end{equation}
For each open square $Q$, we use the site weights $\1_Q(aj)$ in place
of the cell averages in Lemma~\ref{aux:shell_moments}. Thus
\begin{equation}\label{pos:square_mass}
 X_{Q,a}=\Phi_a(\1_Q)
 =c_{\rm lat}^{-1}a^{15/8}\sum_{j:\,aj\in Q}\sigma_j.
\end{equation}

Let $\mathcal F_a=\sigma(\sigma_j:aj\notin Q_1\cup Q_2)$.
The contribution $W_a$ from the rest of $\Omega$ includes any spins on
the square boundaries and is $\mathcal F_a$-measurable. We have
\begin{equation}\label{pos:mass_split}
 \begin{aligned}
 W_a&=\Phi_a(\1_{\Omega\setminus(Q_1\cup Q_2)}),\\
 X_a&:=\Phi_a(\1_\Omega)=X_{Q_1,a}+X_{Q_2,a}+W_a.
 \end{aligned}
\end{equation}
For $i=1,2$, set $\nu_{i,a}=\operatorname{Law}(X_{Q_i,a}\mid\mathcal F_a)$.
When $a<\operatorname{dist}(Q_1,Q_2)$, no nearest-neighbor edge joins
the squares. Given the exterior spins, the Gibbs weight factors over
$Q_1$ and $Q_2$, so
\[
 \operatorname{Law}\bigl((X_{Q_1,a},X_{Q_2,a})\mid\mathcal F_a\bigr)
 =\nu_{1,a}\otimes\nu_{2,a}.
\]
Adding the two magnetizations and the shift $W_a$ in \eqref{pos:mass_split}
now gives
\begin{equation}\label{pos:conditional_convolution}
 \operatorname{Law}(X_a\mid\mathcal F_a)=\delta_{W_a}*\nu_{1,a}*\nu_{2,a}.
\end{equation}

\noindent\textbf{A joint subsequential limit.}
By \eqref{main:lattice_magnetization} and \eqref{main:lattice_limit},
\[
 X_a=c_{\rm lat}^{-1}n^{-15/8}S_n\Longrightarrow X.
\]
Spin-flip symmetry and the asymptotic for $B_n$ in
\eqref{main:lattice_limit} give
\[
 \E_{0,a}X_a^2=c_{\rm lat}^{-2}n^{-15/4}B_n^2\longrightarrow v^2.
\]
We use this second moment to prove tightness of
$(W_a,\nu_{1,a},\nu_{2,a})$. By conditional expectation,
\[
 \E_{0,a}\int_\R y^2\,\dd\nu_{i,a}(y)
 =\E_{0,a}\bigl[\E_{0,a}(X_{Q_i,a}^2\mid\mathcal F_a)\bigr]
 =\E_{0,a}X_{Q_i,a}^2,\qquad i=1,2.
\]
Squaring the decomposition of $X_a$ in \eqref{pos:mass_split} produces
cross terms with nonnegative expectations, since GKS gives
$\E_{0,a}[\sigma_j\sigma_k]\ge0$ under the full-plane zero-field law. Thus
\[
 \begin{aligned}
 &\E_{0,a}X_a^2-\E_{0,a}W_a^2-\sum_{i=1}^2\E_{0,a}X_{Q_i,a}^2\\
 &\qquad=2\E_{0,a}[X_{Q_1,a}X_{Q_2,a}]
        +2\sum_{i=1}^2\E_{0,a}[W_aX_{Q_i,a}]\ge0.
 \end{aligned}
\]
Substituting the conditional second moments, we obtain
\begin{equation}\label{pos:conditional_tightness}
 \E_{0,a}\!\left[W_a^2+\sum_{i=1}^2\int_\R y^2\,\dd\nu_{i,a}(y)\right]
 \le\E_{0,a}X_a^2\le C.
\end{equation}

Equip the space $\mathcal P(\R)$ of probability measures with the weak
topology. For $R>0$, put
\[
 K_R=[-\sqrt R,\sqrt R]\times
 \left\{\nu\in\mathcal P(\R):\int_\R y^2\,\dd\nu(y)\le R\right\}^{2}.
\]
The second moment is weakly lower semicontinuous, since
\[
 \int_\R y^2\,\dd\nu(y)
 =\sup_{m\ge1}\int_\R(y^2\wedge m)\,\dd\nu(y)
\]
is a supremum of weakly continuous functions. The measures with
second moment at most $R$ thus form a closed set. They are tight by
$\nu(\{|y|>K\})\le R/K^2$, so $K_R$ is compact by Prokhorov's theorem.
Applying Markov's inequality to \eqref{pos:conditional_tightness}, we get
\[
 \PP_{0,a}\bigl((W_a,\nu_{1,a},\nu_{2,a})\notin K_R\bigr)
 \le\PP_{0,a}\!\left(W_a^2+\sum_{i=1}^2\int_\R y^2\,\dd\nu_{i,a}(y)>R\right)
 \le\frac CR.
\]
The laws of the triples are therefore tight on the Polish space
$\R\times\mathcal P(\R)^2$. By Prokhorov's theorem, along a subsequence
still denoted by $a\downarrow0$,
\begin{equation}\label{pos:joint_limit}
 (W_a,\nu_{1,a},\nu_{2,a})\Longrightarrow(W,\nu_1,\nu_2).
\end{equation}
Since $X_a\Longrightarrow X$ along the full sequence, one such
subsequence suffices to represent the law of $X$. We also write
$\E$ for expectation under the limiting law of the triple.

For $u\in\R$, write $\widehat\nu(u)=\int_\R e^{iuy}\dd\nu(y)$.
Integrating $y\mapsto e^{iuy}$ against the conditional law in
\eqref{pos:conditional_convolution} gives
\[
 \E_{0,a}[e^{iuX_a}\mid\mathcal F_a]
 =e^{iuW_a}\widehat\nu_{1,a}(u)\widehat\nu_{2,a}(u).
\]
For fixed $u$, the map
$(w,\nu_1,\nu_2)\mapsto e^{iuw}\widehat\nu_1(u)\widehat\nu_2(u)$
is bounded and continuous. Taking expectations and using
\eqref{pos:joint_limit}, we find
\[
 \E_{0,a}e^{iuX_a}
 =\E_{0,a}\!\left[e^{iuW_a}\widehat\nu_{1,a}(u)\widehat\nu_{2,a}(u)\right]
 \longrightarrow\E\!\left[e^{iuW}\widehat\nu_1(u)\widehat\nu_2(u)\right].
\]
By \eqref{main:lattice_limit}, the same limit is $\E e^{iuX}$. Thus
\begin{equation}\label{pos:limit-characteristic}
 \E e^{iuX}=\E\!\left[e^{iuW}\widehat\nu_1(u)\widehat\nu_2(u)\right],
 \qquad u\in\R.
\end{equation}

\noindent\textbf{Analyticity of the limiting densities.}
To show that $\nu_1$ and $\nu_2$ have analytic densities, we need
Fourier decay uniform over the exterior boundary spins. The following
estimate is proved in Appendix~\ref{app:conditional_fourier}.

\begin{lemma}\label{pos:mixed-cluster}\label{pos:uniform-fourier}
For a fixed open square $Q$, let $\E_Q^\eta$ denote the critical
zero-field Ising expectation inside $Q$ with fixed exterior boundary
spins $\eta$. There are $c,u_0>0$, depending only on $Q$, such that
for each fixed $u$ with $|u|\ge u_0$,
\begin{equation}\label{pos:uniform-characteristic}
 \limsup_{a\downarrow0}\sup_\eta
       \left|\E_Q^\eta e^{iuX_{Q,a}}\right|
       \le e^{-c|u|^{16/15}}.
\end{equation}
\end{lemma}

Apply Lemma~\ref{pos:uniform-fourier} to $Q_1$ and $Q_2$, taking the
smaller $c$ and the larger $u_0$. Fix $i\in\{1,2\}$ and a rational
$u$ with $|u|\ge u_0$. For $a<\operatorname{dist}(Q_1,Q_2)$, all
exterior neighbors of $Q_i\cap a\Z^2$ lie outside both squares.
Their spins $\eta_{i,a}$ are therefore $\mathcal F_a$-measurable.
By the domain Markov property, almost surely,
\[
 \begin{aligned}
 |\widehat\nu_{i,a}(u)|
 &=\left|\E_{0,a}[e^{iuX_{Q_i,a}}\mid\mathcal F_a]\right|\\
 &=\left|\E_{Q_i}^{\eta_{i,a}}e^{iuX_{Q_i,a}}\right|
 \le\sup_\eta\left|\E_{Q_i}^\eta e^{iuX_{Q_i,a}}\right|.
 \end{aligned}
\]
Write $r_+=\max\{r,0\}$. The map
$\nu\mapsto(|\widehat\nu(u)|-e^{-c|u|^{16/15}})_+$
is bounded and weakly continuous. By \eqref{pos:joint_limit},
\[
 \E\bigl(|\widehat\nu_i(u)|-e^{-c|u|^{16/15}}\bigr)_+
 =\lim_{a\downarrow0}\E_{0,a}
   \bigl(|\widehat\nu_{i,a}(u)|-e^{-c|u|^{16/15}}\bigr)_+.
\]
Replacing $|\widehat\nu_{i,a}(u)|$ by the supremum over $\eta$ and
using \eqref{pos:uniform-characteristic}, we bound the limit by
\[
 \limsup_{a\downarrow0}
 \left(\sup_\eta\left|\E_{Q_i}^\eta e^{iuX_{Q_i,a}}\right|
                         -e^{-c|u|^{16/15}}\right)_+=0.
\]
Hence $|\widehat\nu_i(u)|\le e^{-c|u|^{16/15}}$ almost surely for
this $i$ and $u$. Intersecting the probability-one events over both
indices and all such rational $u$, we obtain by continuity in $u$
\begin{equation}\label{pos:limit-bound}
 \max_{i=1,2}|\widehat\nu_i(u)|\le e^{-c|u|^{16/15}}
 \qquad\text{for all } |u|\ge u_0
\end{equation}
on a single event of probability one.

On this event, $|\widehat\nu_i|\le1$ and \eqref{pos:limit-bound}
give, for every $s\ge0$,
\begin{equation}\label{pos:weighted_fourier}
 \int_\R e^{s|u|}|\widehat\nu_i(u)|\dd u
 \le 2\int_0^{u_0}e^{su}\dd u
    +2\int_{u_0}^\infty e^{su-cu^{16/15}}\dd u<\infty.
\end{equation}
Since $|e^{-iuz}|\le e^{s|u|}$ for $|\Imm z|\le s$, the integral
\begin{equation}\label{pos:conditional_densities}
 f_i(z)=\frac1{2\pi}\int_\R e^{-iuz}\widehat\nu_i(u)\dd u,
 \qquad z\in\C,
\end{equation}
converges absolutely and locally uniformly in $z$ and defines an entire
function. On $\R$, Fourier inversion identifies $f_i$ as a density of
$\nu_i$. Continuity extends its nonnegativity to every point, and
\eqref{pos:weighted_fourier} with $s=0$ bounds both densities by a
deterministic constant $C$. Thus
\[
 \dd\nu_i(y)=f_i(y)\dd y,\qquad
 \int_\R f_i(y)\dd y=1,\qquad
 0\le f_i(y)\le C\quad(y\in\R).
\]

\noindent\textbf{Strict positivity of the convolution.}
Since each $f_i$ integrates to one, neither entire function vanishes
identically. Each has only isolated real zeros. For any $r\in\R$,
the set
\[
 \{y:f_1(y)f_2(r-y)=0\}
 =\{y:f_1(y)=0\}\cup\{y:f_2(r-y)=0\}
\]
is therefore countable. Thus $f_1(y)f_2(r-y)>0$ for almost every $y$, and
\begin{equation}\label{pos:positive_convolution}
 0<(f_1*f_2)(r)=\int_\R f_1(y)f_2(r-y)\dd y
 \le\|f_1\|_\infty\le C,\qquad r\in\R.
\end{equation}

To recover $p$, substitute $u=vt$ in the first integral in
\eqref{an:density_fourier}.
Since $M(ivt)=\E e^{itX}$,
\[
 p(x)=\frac v{2\pi}\int_\R e^{-itvx}\E e^{itX}\dd t.
\]
We now use \eqref{pos:limit-characteristic} and interchange expectation
and integration. The map $(\nu,t)\mapsto\widehat\nu(t)$ is measurable
by continuity in each variable, and \eqref{pos:limit-bound} gives
\[
 \int_\R\E\left|\widehat\nu_1(t)\widehat\nu_2(t)\right|\dd t
 \le 2u_0+2\int_{u_0}^{\infty}e^{-ct^{16/15}}\dd t<\infty.
\]
Fubini's theorem therefore yields
\begin{equation}\label{pos:inverse_product}
 p(x)=v\,\E\!\left[\frac1{2\pi}\int_\R e^{-it(vx-W)}
          \widehat\nu_1(t)\widehat\nu_2(t)\dd t\right].
\end{equation}

To evaluate the inner integral, write
$\widehat\nu_1(t)=\int_\R e^{ity}f_1(y)\dd y$.
On the event in \eqref{pos:limit-bound}, \eqref{pos:weighted_fourier}
with $s=0$ gives
\[
 \int_\R\!\int_\R f_1(y)|\widehat\nu_2(t)|\dd y\dd t
 =\int_\R|\widehat\nu_2(t)|\dd t<\infty.
\]
Applying Fubini's theorem and then
\eqref{pos:conditional_densities}, we obtain for all $r\in\R$
\[
 \begin{aligned}
 &\frac1{2\pi}\int_\R e^{-itr}\widehat\nu_1(t)\widehat\nu_2(t)\dd t\\
 &\quad=\int_\R f_1(y)
   \left[\frac1{2\pi}\int_\R e^{-it(r-y)}\widehat\nu_2(t)\dd t\right]\dd y\\
 &\quad=\int_\R f_1(y)f_2(r-y)\dd y=(f_1*f_2)(r).
 \end{aligned}
\]
Evaluating this identity at $r=vx-W$ in \eqref{pos:inverse_product}
and applying \eqref{pos:positive_convolution}, we conclude that
\begin{equation}\label{pos:mixture_density}
 p(x)=v\,\E[(f_1*f_2)(vx-W)]>0,\qquad x\in\R.
\end{equation}
This proves Proposition~\ref{pos:positive}.
\hfill\(\square\)

\section{Proofs of the lemmas in \texorpdfstring{Section}{Section}~\ref{main:proof_hermite}}
\label{proof:hermite_estimates}
We deduce Lemma~\ref{he:derivative_decay_input} from
\eqref{he:density_bounds} by finite differences and prove
Lemma~\ref{he:oscillator} from the generating function
\eqref{he:generating}.

\subsection{Proof of Lemma~\ref{he:derivative_decay_input}}
\label{proof:he_derivative_decay}
Fix $\Omega$ and omit window subscripts. For $r=0$,
\eqref{he:derivative_decay} follows from \eqref{he:density_bounds}.
Fix $1\le r\le4$. Since $p$ is even and smooth by
\eqref{an:density_fourier} and \eqref{an:density_derivatives},
\[
 p^{(r)}(-x)=(-1)^r p^{(r)}(x).
\]
It therefore suffices to consider $x\ge0$.

We use a forward difference so that all evaluation points lie in
$[x,\infty)$. For $0<h\le1$ and $j=0,\ldots,r$, the first bound in
\eqref{he:density_bounds} gives
\[
 0\le p(x+jh)\le Ce^{-c(x+jh)^{16}}\le Ce^{-cx^{16}}.
\]
Since $r+1\le5$, the second bound in \eqref{he:density_bounds} gives
$\|p^{(r+1)}\|_\infty<\infty$. Taylor's formula at $x$ then yields,
uniformly in $x$ and $j$,
\[
 \left|p(x+jh)-\sum_{k=0}^r\frac{(jh)^k}{k!}\,p^{(k)}(x)\right|
 \le\frac{(jh)^{r+1}}{(r+1)!}\|p^{(r+1)}\|_\infty
 \le Ch^{r+1}.
\]

We choose the weights to cancel all Taylor terms of degree less than $r$.
By the binomial theorem and $e^t-1=t+O(t^2)$,
\[
 \sum_{j=0}^r(-1)^{r-j}\binom rj e^{jt}
 =(e^t-1)^r=t^r+O(t^{r+1}),\qquad t\to0.
\]
Comparing coefficients of $t^k/k!$ yields
\[
 \sum_{j=0}^r(-1)^{r-j}\binom rj j^k
 =\begin{cases}
 0,&0\le k<r,\\
 r!,&k=r.
 \end{cases}
\]
Multiply the Taylor expansion of $p(x+jh)$ by $(-1)^{r-j}\binom rj$
and sum over $j$. The absolute value of the combined remainder is at most
\[
 Ch^{r+1}\sum_{j=0}^r\binom rj=2^rCh^{r+1}\le16Ch^{r+1}.
\]
Only the term with $k=r$ remains in the polynomial part, so
\begin{equation}\label{he:finite_difference_identity}
 \begin{aligned}
 &\sum_{j=0}^r(-1)^{r-j}\binom rj p(x+jh)\\
 &\quad=\sum_{k=0}^r\frac{h^k}{k!}\,p^{(k)}(x)
          \sum_{j=0}^r(-1)^{r-j}\binom rj j^k+O(h^{r+1})\\
 &\quad=h^rp^{(r)}(x)+O(h^{r+1}).
 \end{aligned}
\end{equation}

By the triangle inequality in \eqref{he:finite_difference_identity}
and the bound on $p(x+jh)$,
\[
 \begin{aligned}
 h^r|p^{(r)}(x)|
 &\le\sum_{j=0}^r\binom rj p(x+jh)+Ch^{r+1}\\
 &\le Ce^{-cx^{16}}\sum_{j=0}^r\binom rj+Ch^{r+1}
 =2^rCe^{-cx^{16}}+Ch^{r+1}.
 \end{aligned}
\]
Dividing by $h^r$ and absorbing $2^r$ into $C$, we obtain
\begin{equation}\label{he:finite_difference}
 |p^{(r)}(x)|\le C\bigl(h^{-r}e^{-cx^{16}}+h\bigr).
\end{equation}
The two terms in \eqref{he:finite_difference} balance when
\[
 h^{-r}e^{-cx^{16}}=h
 \quad\Longleftrightarrow\quad h^{r+1}=e^{-cx^{16}}
 \quad\Longleftrightarrow\quad h=e^{-cx^{16}/(r+1)}\in(0,1].
\]
Substitution in \eqref{he:finite_difference} gives
\[
 |p^{(r)}(x)|\le 2C e^{-cx^{16}/(r+1)},\qquad x\ge0.
\]
Since $|p^{(r)}(-x)|=|p^{(r)}(x)|$, the bound holds on $\R$.
This proves \eqref{he:derivative_decay} with $c_r=c/(r+1)$ and
$C_r=2C$ for $1\le r\le4$.
\hfill\(\square\)

\subsection{Proof of Lemma~\ref{he:oscillator}}
\label{proof:he_oscillator}
\noindent\textbf{Orthonormality.}
Recall from \eqref{he:functions} that
\[
 h_n(x)=\frac{\He_n(x)\sqrt{\varphi(x)}}{\sqrt{n!}},\qquad n\ge0.
\]
We expand $\varphi(x-t)$ in powers of $t$ in two ways.
Taylor's formula gives
\[
 \varphi(x-t)=\sum_{n=0}^\infty(-1)^n\varphi^{(n)}(x)\frac{t^n}{n!}.
\]
The definitions of $\varphi$ and $\He_n$ in \eqref{he:generating} give
\[
 \varphi(x-t)=\varphi(x)e^{tx-t^2/2}
             =\varphi(x)\sum_{n=0}^\infty\He_n(x)\frac{t^n}{n!}.
\]
Comparing coefficients of $t^n/n!$, we obtain
\begin{equation}\label{he:gaussian_derivatives}
 \He_n(x)\varphi(x)=(-1)^n\varphi^{(n)}(x).
\end{equation}
To identify the leading coefficient of $\He_m$, write
\[
 e^{tx-t^2/2}
 =\left(\sum_{k=0}^\infty\frac{x^kt^k}{k!}\right)
  \left(\sum_{j=0}^\infty\frac{(-1)^jt^{2j}}{2^jj!}\right).
\]
Among the terms with $k+2j=m$, the highest power of $x$ comes from
$k=m$ and $j=0$. Its coefficient in $\He_m(x)/m!$ is $1/m!$, so
$\He_m$ is monic of degree $m$.

By symmetry, suppose $m\le n$. Using \eqref{he:functions} and
\eqref{he:gaussian_derivatives}, we find
\[
 \begin{aligned}
 \sqrt{n!m!}\,\langle h_n,h_m\rangle
 &=\int_\R\He_m(x)\He_n(x)\varphi(x)\dd x\\
 &=(-1)^n\int_\R\He_m(x)\varphi^{(n)}(x)\dd x.
 \end{aligned}
\]
For $n\ge1$, we transfer the $n$ derivatives from $\varphi$ to
$\He_m$ by integration by parts. By \eqref{he:gaussian_derivatives},
each product at the endpoints is a polynomial times $\varphi$, so
\[
 \left[\He_m^{(j)}(x)\varphi^{(n-1-j)}(x)\right]_{-\infty}^{\infty}=0,
 \qquad 0\le j<n.
\]
The $n$ integrations cancel the factor $(-1)^n$. Thus, including $n=0$,
\begin{equation}\label{he:orthogonality}
 \sqrt{n!m!}\,\langle h_n,h_m\rangle
 =\int_\R\He_m^{(n)}(x)\varphi(x)\dd x.
\end{equation}
Since $\He_m$ is monic of degree $m$,
\[
 \He_m^{(n)}(x)=
 \begin{cases}0,&m<n,\\ n!,&m=n.\end{cases}
\]
Substituting in \eqref{he:orthogonality} and using $\int_\R\varphi(x)\dd x=1$,
we obtain $\langle h_n,h_m\rangle=\1_{\{m=n\}}$.

\noindent\textbf{Completeness.}
Suppose $g\in L^2(\R)$ is orthogonal to every $h_n$. We show that the
Fourier transform of $g\sqrt\varphi$ vanishes. Since $h_0=\sqrt\varphi$,
\[
 \int_\R |g(x)|\sqrt{\varphi(x)}\dd x
 \le\|g\|_2\|h_0\|_2=\|g\|_2<\infty.
\]
For fixed $x$, the generating function in \eqref{he:generating} is
entire in $t$. Taking $t=i\xi$ for $\xi\in\R$, we obtain
\[
 e^{i\xi x+\xi^2/2}
 =\sum_{n=0}^\infty\He_n(x)\frac{(i\xi)^n}{n!}.
\]
Multiplying by $e^{-\xi^2/2}\sqrt{\varphi(x)}$ and using
\eqref{he:functions} yields
\begin{equation}\label{he:completeness_transform}
 e^{i\xi x}\sqrt{\varphi(x)}
 =e^{-\xi^2/2}\sum_{n=0}^\infty\frac{(i\xi)^n}{\sqrt{n!}}h_n(x).
\end{equation}

To justify integration against $g$ term by term in
\eqref{he:completeness_transform}, we apply Cauchy--Schwarz.
Since $\|h_n\|_2=1$,
\begin{equation}\label{he:completeness_transform_bound}
 \sum_{n=0}^\infty\frac{|\xi|^n}{\sqrt{n!}}
     \int_\R |g(x)h_n(x)|\dd x
 \le\|g\|_2\sum_{n=0}^\infty\frac{|\xi|^n}{\sqrt{n!}}<\infty.
\end{equation}
For fixed $\xi\ne0$, the ratio of successive terms in the last series
is $|\xi|/\sqrt{n+1}\to0$. At $\xi=0$ only the first term remains.
By \eqref{he:completeness_transform_bound}, Fubini's theorem gives
\[
 \int_\R e^{i\xi x}g(x)\sqrt{\varphi(x)}\dd x
 =e^{-\xi^2/2}\sum_{n=0}^\infty\frac{(i\xi)^n}{\sqrt{n!}}
     \int_\R g(x)h_n(x)\dd x=0,
\]
where each integral in the sum vanishes by orthogonality.
Fourier uniqueness implies $g\sqrt\varphi=0$ almost everywhere.
Since $\varphi>0$, we have $g=0$ almost everywhere, proving completeness.

\noindent\textbf{The eigenvalue equation.}
To obtain the factor $n$ in the equation for $\He_n$, we use
\[
 t\partial_t\left(\frac{t^n}{n!}\right)=n\frac{t^n}{n!}.
\]
Differentiating the generating function in \eqref{he:generating} gives
\[
 \begin{aligned}
 t\partial_t e^{tx-t^2/2}&=(xt-t^2)e^{tx-t^2/2},\\
 \partial_x e^{tx-t^2/2}&=te^{tx-t^2/2},\qquad
 \partial_x^2 e^{tx-t^2/2}=t^2e^{tx-t^2/2}.
 \end{aligned}
\]
Thus $t\partial_t e^{tx-t^2/2}=(-\partial_x^2+x\partial_x)e^{tx-t^2/2}$.
Expanding both sides by \eqref{he:generating}, we find
\[
 \sum_{n=0}^\infty n\He_n(x)\frac{t^n}{n!}
 =\sum_{n=0}^\infty\bigl[-\He_n''(x)+x\He_n'(x)\bigr]\frac{t^n}{n!}.
\]
Comparing coefficients gives the Hermite equation
\[
 -\He_n''(x)+x\He_n'(x)=n\He_n(x).
\]

For the Gaussian factor in $h_n$ from \eqref{he:functions}, we have
\[
 (\sqrt\varphi)'=-\frac{x}{2}\sqrt\varphi,\qquad
 (\sqrt\varphi)''=\left(\frac{x^2}{4}-\frac12\right)\sqrt\varphi.
\]
The product rule gives
\[
 \sqrt{n!}\,h_n''
 =\left[\He_n''-x\He_n'+\left(\frac{x^2}{4}-\frac12\right)\He_n\right]\sqrt\varphi.
\]
Substituting the formula for $h_n''$ into $\mathscr A h_n$ in
\eqref{he:oscillator_operator}, we see that the terms in $x^2/4$ cancel.
Thus
\[
 \mathscr A h_n=-h_n''+\frac{x^2}{4}h_n
 =\left(-\He_n''+x\He_n'+\tfrac12\He_n\right)
   \frac{\sqrt\varphi}{\sqrt{n!}}.
\]
The Hermite equation now yields
\begin{equation}\label{he:eigenvalue_calculation}
 \mathscr A h_n
 =\left(n+\tfrac12\right)\He_n\frac{\sqrt\varphi}{\sqrt{n!}}
 =\left(n+\tfrac12\right)h_n.
\end{equation}

\noindent\textbf{The supremum bound.}
Both $h_n$ and $h_n'$ are polynomials times $e^{-x^2/4}$, so
$h_n'\in L^2(\R)$ and $h_n(y)\to0$ as $y\to-\infty$.
Integrating $(h_n^2)'=2h_nh_n'$ and applying Cauchy--Schwarz, we find
\[
 |h_n(x)|^2=2\int_{-\infty}^x h_n(y)h_n'(y)\dd y
 \le 2\|h_n\|_2\|h_n'\|_2=2\|h_n'\|_2.
\]
It remains to bound $\|h_n'\|_2$. Taking the inner product of
\eqref{he:eigenvalue_calculation} with $h_n$ and using $\|h_n\|_2=1$,
we obtain
\[
 n+\tfrac12=\langle\mathscr A h_n,h_n\rangle
 =-\int_\R h_n''(x)h_n(x)\dd x+\tfrac14\|xh_n\|_2^2.
\]
Since $[h_n'h_n]_{-\infty}^{\infty}=0$, integration by parts gives
\[
 -\int_\R h_n''(x)h_n(x)\dd x=\|h_n'\|_2^2.
\]
Substituting $\|h_n'\|_2^2$ for the integral term, we obtain
\begin{equation}\label{he:energy_identity}
 n+\tfrac12=\|h_n'\|_2^2+\tfrac14\|xh_n\|_2^2\ge\|h_n'\|_2^2.
\end{equation}
Taking the supremum over $x$ in the bound for $|h_n(x)|^2$ and using
\eqref{he:energy_identity}, we conclude that
\[
 \|h_n\|_\infty^2\le2\|h_n'\|_2\le2(n+\tfrac12)^{1/2}.
\]
Hence $\|h_n\|_\infty\le\sqrt2\,(n+1/2)^{1/4}\le\sqrt2\,(n+1)^{1/4}$.
This proves the supremum bound in \eqref{he:oscillator_bounds} with $C=\sqrt2$.
\hfill\(\square\)

\appendix
\section{Proofs of the auxiliary lemmas}
\label{app:auxiliary}\label{app:additional_lemmas}
Sections~\ref{app:field_sources}--\ref{app:indicator_measure} establish
the local magnetic-field estimates and the boundary formulas. We use them below
to derive the Ward identities and the geometric error bounds. Sections~\ref{app:complex_growth} and~\ref{app:conditional_fourier} prove the analytic and Fourier estimates for the magnetization density.

\subsection{Continuum GKS inequalities, local mean bounds and domain comparison}
\label{app:field_sources}\label{app:mean_bounds}

We first bound the mean spin using only the field near the observation
site. We then pass to the continuum, first for integrals of the field
and then for the mean at a point. These two limits yield
Lemmas~\ref{proof:continuum_gks} and~\ref{aux:mean_bounds} and allow us
to compare the means in Lemma~\ref{aux:domain_comparison}.
Write $\E$ and $\E_{0,a}$ for critical zero-field expectation in the
continuum and on $a\Z^2$, respectively, and $\PP$ for the continuum law.

\noindent\emph{(i) The local lattice bound.}
Recall the lattice magnetization field $\Phi_a$ from \eqref{model:lattice_field},
with the normalization fixed in \eqref{main:lattice_limit}. For a bounded,
compactly supported real field $f$, define its cell averages on $a\Z^2$ and
the associated site fields by
\begin{equation}\label{model:lattice_source}
 \begin{gathered}
 f_a(ai)=\frac1{a^2}\int_{ai+[0,a)^2}f(z)\dd^2z,
 \qquad h_i^{(a)}(f)=c_{\rm lat}^{-1}a^{15/8}f_a(ai),\\
 \sum_i h_i^{(a)}(f)\sigma_i=\Phi_a(f_a).
 \end{gathered}
\end{equation}
For $f=\1_D$, the average $f_a(ai)=a^{-2}|D\cap(ai+[0,a)^2)|$
recovers the site field introduced before Lemma~\ref{aux:mean_bounds}.
For a bounded observable $U$, the full-plane lattice expectation in this field is
\begin{equation}\label{sp:tilted_lattice_law}
 \E_{f,a}[U]=
 \frac{\E_{0,a}[Ue^{\Phi_a(f_a)}]}{\E_{0,a}e^{\Phi_a(f_a)}} .
\end{equation}
For a bounded, compactly supported test function $u$, we use the same
cell averages $u_a$ as in \eqref{model:lattice_source}.

Fix a square $S\subset\R^2$ and an observation site $ai\in S$ with
$\operatorname{dist}(ai,\partial S)\ge\delta>0$, and suppose $0\le f\le h_1$
on $S$ and $f\ge0$ outside $S$. Define the interior lattice square and its
exterior vertex boundary by
\[
 S^a=\{aj\in a\Z^2:aj+[0,a)^2\subset S\},\qquad
 \partial_{\rm ext}S^a=\{ak\in a\Z^2\setminus S^a:\operatorname{dist}(ak,S^a)=a\}.
\]
We claim that
\[
 0\le\E_{f,a}[\sigma_i]\le C_{S,h_1,\delta}\,a^{1/8},
\]
with a constant independent of the field outside $S$.
Suppose first that $a/\delta$ is sufficiently small, so $ai\in S^a$.
For $0\le s\le1$, let $\E_{S,+,sf,a}$ and $\Cov_{S,+,sf,a}$ denote the
expectation and covariance in $S^a$ with site fields $h_j^{(a)}(sf)$
and all spins on $\partial_{\rm ext}S^a$ fixed to $+1$.
By GKS \citep{Griffiths1967a,Griffiths1967b,KS1968}, the mean is
nonnegative and increases when we raise the fields on $\partial_{\rm ext}S^a$
to infinity. This fixes the boundary spins to $+1$, so the domain Markov
property yields
\[
 0\le\E_{f,a}[\sigma_i]\le\E_{S,+,f,a}[\sigma_i].
\]

Differentiating $\E_{S,+,sf,a}[\sigma_i]$ with respect to $s$ on $S^a$ gives
\[
 \frac{\dd}{\dd s}\E_{S,+,sf,a}[\sigma_i]
 =\sum_{aj\in S^a}h_j^{(a)}(f)\Cov_{S,+,sf,a}(\sigma_i,\sigma_j).
\]
To bound the derivative, we first show that for $ai,aj\in S^a$ and $0\le s\le1$,
\begin{equation}\label{sp:lattice_covariance_comparison}
 0\le\Cov_{S,+,sf,a}(\sigma_i,\sigma_j)
 \le\Cov_{S,+,0,a}(\sigma_i,\sigma_j)
 \le\E_{0,a}[\sigma_i\sigma_j].
\end{equation}
GKS gives the lower bound. By GHS \citep{GHS1970}, removing the
nonnegative field $sf$ can only increase the covariance. For the last
inequality, let $\Cov_\lambda$ and $\E_\lambda$ denote covariance and expectation
on the free-boundary graph induced by $S^a\cup\partial_{\rm ext}S^a$ with site
field $\lambda\ge0$ on $\partial_{\rm ext}S^a$ and zero elsewhere. Sending
$\lambda\uparrow\infty$ pins $\partial_{\rm ext}S^a$ to $+1$, while GHS makes
$\Cov_\lambda(\sigma_i,\sigma_j)$ nonincreasing in $\lambda\ge0$, so
\[
 \Cov_{S,+,0,a}(\sigma_i,\sigma_j)
 =\lim_{\lambda\uparrow\infty}\Cov_\lambda(\sigma_i,\sigma_j)
 \le\Cov_{\lambda=0}(\sigma_i,\sigma_j).
\]
At zero field the one-point means vanish by spin-flip symmetry, and restoring
the bonds to the rest of $a\Z^2$ increases the two-point function by GKS:
\[
 \Cov_{\lambda=0}(\sigma_i,\sigma_j)
 =\E_{\lambda=0}[\sigma_i\sigma_j]\le\E_{0,a}[\sigma_i\sigma_j].
\]
This proves \eqref{sp:lattice_covariance_comparison}. Rescaling the critical full-plane bound
$\E_{0,a}[\sigma_i\sigma_j]\le C(1+|i-j|)^{-1/4}$ from
Section~\ref{proof:lee_yang_product} \citep{CHIspin} gives
\begin{equation}\label{model:two_point_bound}
 \E_{0,a}[\sigma_i\sigma_j]
 \le Ca^{1/4}(|ai-aj|+a)^{-1/4}.
\end{equation}
For $aj\in S^a$, the cell $aj+[0,a)^2$ lies in $S$, so
$0\le h_j^{(a)}(f)\le c_{\rm lat}^{-1}h_1a^{15/8}$. Every $z$ in this cell satisfies
\[
 |z-ai|\le |ai-aj|+\sqrt2\,a\le\sqrt2(|ai-aj|+a).
\]
Integrating over the cells yields
\[
 a^2\sum_{aj\in S^a}(|ai-aj|+a)^{-1/4}
 \le 2^{1/8}\int_S |z-ai|^{-1/4}\dd^2z\le C_S,
\]
with $C_S$ depending only on the side length of $S$.
Substituting the two covariance bounds and the cell estimate into the derivative, we find
\[
 0\le\frac{\dd}{\dd s}\E_{S,+,sf,a}[\sigma_i]
 \le C_Sh_1a^{15/8+1/4-2}=C_Sh_1a^{1/8}.
\]

It remains to estimate the mean at $s=0$. The square of side $\delta/2$
centered at $ai$ has all its lattice sites in $S^a$, since
$\sqrt2\,\delta/4+\sqrt2\,a<\delta$ for $a\le\delta/3$.
Pinning its exterior neighbors to $+1$ increases the mean. Rescaling
this square to unit side and applying \citet[Theorem~1.2, $n=1$]{CHIspin} yields
\[
 \E_{S,+,0,a}[\sigma_i]\le C(a/\delta)^{1/8}.
\]
Integrating the derivative from $0$ to $1$ now gives
\begin{equation}\label{sp:lattice_local_calculation}
 \begin{aligned}
 0\le\E_{f,a}[\sigma_i]
 &\le\E_{S,+,0,a}[\sigma_i]
    +\int_0^1\frac{\dd}{\dd s}\E_{S,+,sf,a}[\sigma_i]\,\dd s\\
 &\le C(a/\delta)^{1/8}+C_Sh_1a^{1/8}
 \le C_{S,h_1,\delta}a^{1/8}.
 \end{aligned}
\end{equation}
When $a/\delta$ is bounded below, $|\sigma_i|\le1$ suffices after
increasing the constant.

The upper bound used only $0\le h_j^{(a)}\le\tilde h_1a^{15/8}$ in $S^a$,
where $\tilde h_1=c_{\rm lat}^{-1}h_1$ for the fields in \eqref{model:lattice_source}.
For arbitrary nonnegative exterior fields the lower bound also persists.
Indeed, in any larger square the mean dominates the zero-field mean with
minus boundary. By spin reversal and the same one-point estimate, the
latter tends to zero as the square grows.

\noindent\emph{(ii) Field convergence and exponential moments.}

For $v\in C_c^\infty(\R^2)$, Taylor's formula gives
$\|v_a-v\|_{\ell^\infty(a\Z^2)}\le C_va$. Summing over the $O_v(a^{-2})$ cells
meeting $\operatorname{supp}v$ yields
\[
 |\Phi_a(v_a)-\Phi_a(v)|\le C_va^{15/8}a\,a^{-2}=O_v(a^{7/8}),
\]
so $\Phi_a(v_a)\Longrightarrow\Phi(v)$ follows from the convergence for
smooth tests \citep{CGN1,CCK2019}.

To approximate a bounded Borel function, we need a second moment bound
uniform in the mesh. Write $z^{(a)}$ for the lower-left corner of the cell
containing $z$. If $z^{(a)}=ai$ and $w^{(a)}=aj$, then
$|z-w|\le |ai-aj|+\sqrt2\,a$. Thus \eqref{model:two_point_bound} gives
\[
 c_{\rm lat}^{-2}a^{-1/4}\E_{0,a}[\sigma_i\sigma_j]\le C|z-w|^{-1/4}
 \qquad (z\ne w).
\]
Writing the cell averages as integrals, we obtain for $u$ supported in a compact set $K$,
\[
 \begin{aligned}
 \E_{0,a}|\Phi_a(u_a)|^2
 &\le\E_{0,a}[\Phi_a((|u|)_a)^2]\\
 &\le C\iint_{K^2}|u(z)u(w)|\,|z-w|^{-1/4}\dd^2z\dd^2w
 \le C_K\|u\|_\infty\|u\|_1.
 \end{aligned}
\]
The same estimate holds for $\E|\Phi(u)|^2$ by the continuum two-point kernel.

Choose $f_k\in C_c^\infty(\R^2)$ with $\|f_k\|_\infty\le\|f\|_\infty$,
$\|f_k-f\|_1\to0$ and supports in a fixed compact neighborhood of
$\operatorname{supp}f$. For a bounded Lipschitz function $F$, insert
the two expectations for $f_k$ and use convergence for smooth tests.
The two approximation errors, by Cauchy--Schwarz with $u=f-f_k$, satisfy
\[
 \limsup_{a\downarrow0}
 \big|\E_{0,a}F(\Phi_a(f_a))-\E F(\Phi(f))\big|
 \le C_f\operatorname{Lip}(F)\|f-f_k\|_1^{1/2}.
\]
Letting $k\to\infty$ proves $\Phi_a(f_a)\Longrightarrow\Phi(f)$.

To control the weight $e^{\Phi_a(f_a)}$, we use the pairing
inequality of \citet{Aizenman} as in Section~\ref{proof:lee_yang_product}. For
$x_1,\ldots,x_{2n}\in\Z^2$,
\begin{equation}\label{model:pairing}
 0\le\E_{0,a}\prod_{j=1}^{2n}\sigma_{x_j}
 \le\sum_{\pi}\prod_{\{i,j\}\in\pi}\E_{0,a}[\sigma_{x_i}\sigma_{x_j}],
\end{equation}
where $\pi$ runs over all $(2n-1)!!$ pairings of $\{1,\ldots,2n\}$. Repeated
sites can be paired first since $\sigma_i^2=1$ and every term is
nonnegative. In the expansion of $\Phi_a(f_a)^{2n}$, take absolute
values of the weights. Each pair is bounded by the preceding second
moment estimate for $|f|$, since $|f_a|\le (|f|)_a$. Thus
\[
 \begin{gathered}
 c_{\rm lat}^{-2}a^{15/4}\sum_{i,j}|f_a(ai)f_a(aj)|\,\E_{0,a}[\sigma_i\sigma_j]
 \le 2C_f,\\
 \E_{0,a}[\Phi_a(f_a)^{2n}]\le(2n-1)!!\,(2C_f)^n,\qquad n\ge1.
 \end{gathered}
\]
Here $C_f>0$ depends only on a compact set $K$ containing
$\operatorname{supp} f$ and an upper bound on $\|f\|_\infty$.
Using
\[
 e^{T|x|}\le e^{Tx}+e^{-Tx}=2\sum_{n\ge0}\frac{(Tx)^{2n}}{(2n)!},\qquad
 \frac{(2n-1)!!}{(2n)!}=\frac1{2^n n!},
\]
we obtain
\begin{equation}\label{model:compact_exponential_bound}
 \sup_{0<a\le1}\E_{0,a} e^{T|\Phi_a(f_a)|}\le2e^{C_fT^2},
 \qquad T\ge0,\qquad \E e^{T|\Phi(f)|}\le 2e^{C_fT^2}.
\end{equation}
For the continuum estimate, apply the Portmanteau theorem to the
nonnegative continuous function $x\mapsto e^{T|x|}$.

Let $f,u_1,\ldots,u_m$ be bounded, compactly supported real functions.
Convergence for their linear combinations gives joint convergence by
the Cram\'er--Wold device. For $m\ge0$, H\"older's inequality and
\eqref{model:compact_exponential_bound} give
\[
 \sup_{0<a\le1}\E_{0,a}\!\left[
 e^{2\Phi_a(f_a)}\prod_{j=1}^m|\Phi_a((u_j)_a)|^2\right]<\infty.
\]
The numerator and denominator in \eqref{sp:tilted_lattice_law} are
therefore expectations of uniformly integrable variables. The denominator
converges to $Z(f)=\E e^{\Phi(f)}>0$. For the ratio we obtain
\begin{equation}\label{sp:weighted_mean_limit}
 \E_{f,a}\prod_{j=1}^m\Phi_a((u_j)_a)
 \longrightarrow
 \frac{\E[e^{\Phi(f)}\prod_{j=1}^m\Phi(u_j)]}{Z(f)}
 =\left\langle\prod_{j=1}^m\Phi(u_j)\right\rangle_f .
\end{equation}

\noindent\emph{(iii) The pointwise correlation series and its lattice limit.}
Let $G_n$ be the critical zero-field $n$-spin kernel from
\eqref{model:correlation}, with $G_n=0$ for odd $n$. Suppose
$f$ is real, bounded, and supported in a compact set $K$.
For $m=1$, \eqref{sp:weighted_mean_limit} identifies the mean against
test functions. We now show that its continuous density is given by the
absolutely convergent series
\begin{equation}\label{sp:mean_source_series}
 Z(f)\mu_f(z)=\sum_{n\ge0}\frac1{n!}
   \int_{K^n} G_{n+1}(z,w_1,\ldots,w_n)
                  \left(\prod_{j=1}^nf(w_j)\right)\prod_{j=1}^n\dd^2w_j.
\end{equation}
For distinct points, the scaling limit in Section~\ref{proof:lee_yang_product}
\citep{CHIspin,CHIprimary} takes \eqref{model:pairing} to
\begin{equation}\label{sp:continuum_pairing}
 0\le G_{2m}(x_1,\ldots,x_{2m})
 \le\sum_\pi\prod_{\{i,j\}\in\pi}|x_i-x_j|^{-1/4}.
\end{equation}
In \eqref{sp:mean_source_series}, only $n=2m-1$ contributes. Each
pairing matches $z$ with one variable and the other $2m-2$ variables
with one another. Using
\[
 \frac{(2m-1)!!}{(2m-1)!}=\frac{1}{2^{m-1}(m-1)!},
\]
we sum over $m\ge1$ and bound the absolute series in
\eqref{sp:mean_source_series} uniformly in $z\in\R^2$ by
\[
 \left(\int_K |f(w)|\,|z-w|^{-1/4}\dd^2w\right)
 \exp\!\left(\frac12\iint_{K\times K} |f(w)f(v)|\,|w-v|^{-1/4}
                         \dd^2w\dd^2v\right)\le C_{K,\|f\|_\infty}.
\]

For $ai_a\to z$, take $U=\sigma_{i_a}$ in \eqref{sp:tilted_lattice_law}.
By \eqref{model:compact_exponential_bound}, we may expand the weighted spin expectation as
\[
 c_{\rm lat}^{-1}a^{-1/8}\E_{0,a}[\sigma_{i_a}e^{\Phi_a(f_a)}]
 =\sum_{n\ge0}\frac{c_{\rm lat}^{-1}a^{-1/8}}{n!}
       \E_{0,a}[\sigma_{i_a}\Phi_a(f_a)^n].
\]
For lattice indices $x_0,\ldots,x_n$, put
\[
 G_{n+1}^{(a)}(ax_0,\ldots,ax_n)
 =c_{\rm lat}^{-(n+1)}a^{-(n+1)/8}
  \E_{0,a}[\sigma_{x_0}\cdots\sigma_{x_n}].
\]

Each cell integral replaces $a^{15/8}f_a(aj)$ by
$a^{-1/8}\int_{aj+[0,a)^2} f(w)\dd^2w$, since $15/8-2=-1/8$.
Thus the $n$th lattice term is
\[
 \frac1{n!}\int_{K^n} G_{n+1}^{(a)}\bigl(ai_a,w_1^{(a)},\ldots,w_n^{(a)}\bigr)
 \left(\prod_{p=1}^n f(w_p)\right)\prod_{p=1}^n\dd^2w_p.
\]

Fix $n$ and $\varepsilon>0$. Excise the collision set where
$|w_p-z|<\varepsilon$ for some $p$ or $|w_p-w_q|<\varepsilon$ for some
$p\ne q$. In each pairing, integrate first in $w_p$, keeping the
other variables fixed. Its partner $y$ can be the observation site or
another lattice point. Since $|w-y|\le\sqrt2(|w^{(a)}-y|+a)$,
\[
 \begin{aligned}
 \int_{B_\varepsilon(z_0)} (|w^{(a)}-y|+a)^{-1/4}\dd^2w
 &\le 2^{1/8}\int_{B_\varepsilon(z_0)}|w-y|^{-1/4}\dd^2w\\
 &\le 2^{1/8}\frac{8\pi}{7}\varepsilon^{7/4}.
 \end{aligned}
\]
Centering the disk at $y$ maximizes the integral of the decreasing
radial kernel. Polar coordinates give the bound uniformly in $y$ and
in $z_0=z$ or $w_q$.

If the partner is an integration variable, integrating its remaining
weight costs at most $\|f\|_1$. There is no such factor for the fixed
observation site. Each remaining pair has a bounded integral on $K^2$, or on $K$ if it contains the fixed spin.
Thus the discarded part is $O_{n,K,f}(\varepsilon^{7/4})$ for both
the lattice and continuum kernels.

Outside these disks, the separation of the lattice points is at least
\[
 \varepsilon-2\sqrt2\,a-|ai_a-z|\ge\varepsilon/2
\]
for all sufficiently small $a$. The separated-point limit in
Section~\ref{proof:lee_yang_product} applies along every convergent
sequence of such configurations. Compactness and continuity of $G_{n+1}$
off the diagonals therefore give uniform convergence of $G_{n+1}^{(a)}$
to $G_{n+1}$ there. Letting first $a\downarrow0$ and then
$\varepsilon\downarrow0$ proves convergence of the
$n$th lattice term to the $n$th term in \eqref{sp:mean_source_series}.

The same excision and continuity of $G_{n+1}$ off the diagonals
show that each term of \eqref{sp:mean_source_series} is continuous in $z$.
To sum over $n=2m-1$, we use the pair integrals in
\eqref{sp:continuum_pairing} and their lattice bounds in part~\textup{(ii)}.
For some $C$ depending only on $K$ and $\|f\|_\infty$, the absolute
value of either term of order $2m-1$ is at most
\[
 C^m\frac{(2m-1)!!}{(2m-1)!}=\frac{C^m}{2^{m-1}(m-1)!}.
\]
This summable bound is uniform in $ai_a$ and $0<a\le1$.
Passing to the limit in the series and dividing by
$\E_{0,a}e^{\Phi_a(f_a)}\to Z(f)>0$ gives a continuous function
$\mu_f$ defined by \eqref{sp:mean_source_series}, with
\begin{equation}\label{sp:lattice_mean_limit}
 c_{\rm lat}^{-1}a^{-1/8}\E_{f,a}[\sigma_{i_a}]
 \longrightarrow\mu_f(z),\qquad ai_a\longrightarrow z,
\end{equation}
together with the uniform bound
$c_{\rm lat}^{-1}a^{-1/8}|\E_{f,a}[\sigma_j]|\le C_f$ for all small $a$ (since
$\E_{0,a}e^{\Phi_a(f_a)}\ge Z(f)/2$). For any bounded, compactly supported
test $u$, rewriting the cell averages gives
\[
 \E_{f,a}[\Phi_a(u_a)]
 =\int_{\R^2}u(w)\,c_{\rm lat}^{-1}a^{-1/8}
          \E_{f,a}[\sigma_{w^{(a)}/a}]\dd^2w.
\]
By \eqref{sp:weighted_mean_limit} with $m=1$ and dominated convergence
on the right with majorant $C_f|u|$, we conclude that
\[
 \langle\Phi(u)\rangle_f=\int_{\R^2} u(w)\mu_f(w)\dd^2w .
\]
For $f\ge0$, \eqref{sp:lattice_local_calculation} and
\eqref{sp:lattice_mean_limit} also bound $\mu_f$ on any compact set
in terms of the field on a fixed neighborhood of that set.

For $m$ bounded real tests $u_1,\ldots,u_m$ supported in $K$, take $f=0$
in \eqref{sp:weighted_mean_limit}. In the cell integral for the product,
the region where
$|w_i-w_j|<\varepsilon$ for some $i<j$ contributes $O(\varepsilon^{7/4})$ for
$a\le\varepsilon$ by the preceding pairing estimate. Off this set,
$G_m^{(a)}\to G_m$ uniformly. Letting $a\downarrow0$ and then
$\varepsilon\downarrow0$ yields the mixed moments
\begin{equation}\label{sp:zero_mixed_moments}
 \E\prod_{j=1}^m\Phi(u_j)
 =\int_{K^m} G_m(w_1,\ldots,w_m)
              \prod_{j=1}^m u_j(w_j)\,\dd^2w_j .
\end{equation}
Both sides vanish for odd $m$ by spin-flip symmetry. Taking $m=2k$ and
$u_1=\cdots=u_{2k}=\1_\Omega$ recovers \eqref{model:correlation_integrals}.

\smallskip
\noindent\emph{Two fixed spins.}
We next construct the kernel in \eqref{sm:two_spin_windows}. Let $f,g$ be
bounded, compactly supported real fields. Choose a compact set $K$ containing
their supports and the two bounded windows $U_1,U_2$.
For real $s$, H\"older's inequality and
\eqref{model:compact_exponential_bound} justify the expansion
\[
 Z(f+sg)\langle X_{U_1}X_{U_2}\rangle_{f+sg}
 =\sum_{n\ge0}\frac{\E[X_{U_1}X_{U_2}\Phi(f+sg)^n]}{n!}.
\]
Applying \eqref{sp:zero_mixed_moments} to $\1_{U_1},\1_{U_2}$ and $n$ copies
of $f+sg$ leads to the following series for $z\ne w$,
\[
 \begin{aligned}
 Z(f+sg)\langle\sigma(z)\sigma(w)\rangle_{f+sg}
 &=\sum_{\substack{n\ge0\\ n\text{ even}}}\frac1{n!}
   \int_{K^n}G_{n+2}(z,w,w_1,\ldots,w_n)\\
 &\qquad\qquad\qquad\times\left(\prod_{j=1}^n(f+sg)(w_j)\right)\prod_{j=1}^n\dd^2w_j.
 \end{aligned}
\]
Only even $n$ contribute by spin-flip symmetry. In \eqref{sp:continuum_pairing},
the $(n-1)!!$ pairings that match $z$ with $w$ carry the factor $|z-w|^{-1/4}$,
whereas in each of the remaining $n(n-1)(n-3)!!$ pairings ($n\ge2$) the points
$z$ and $w$ pair with distinct integration variables, whose two integrals are
bounded as in \eqref{sp:mean_source_series}. After division by $n!$, the
corresponding combinatorial coefficients are
\[
 \frac{(n-1)!!}{n!}=\frac1{2^{n/2}(n/2)!},\qquad
 \frac{n(n-1)(n-3)!!}{n!}=\frac1{2^{n/2-1}(n/2-1)!}\quad(n\ge2),
\]
with the convention $(-1)!!=1$. Bounding each factor $|f+sg|$ by $|f|+R|g|$ for
$|s|\le R$ and summing the two contributions yields
\[
 \sum_{\substack{n\ge0\\n\ {\rm even}}}
 \sup_{|s|\le R}\frac{1}{n!}
 \int_{K^n}G_{n+2}(z,w,w_1,\ldots,w_n)
       \prod_{j=1}^n |(f+sg)(w_j)|\,\dd^2w_j
 \le C_R(1+|z-w|^{-1/4}).
\]
Since this majorant is integrable on $U_1\times U_2$, we may integrate the
series term by term and, for real $s$, divide by $Z(f+sg)>0$ to obtain
\eqref{sm:two_spin_windows}. Moreover, for every $R,\delta>0$ the series
converges uniformly on $\{|s|\le R,\ |z-w|\ge\delta\}$, and each summand is
continuous off the diagonal by the collision estimate used to prove
\eqref{sp:mean_source_series}. For real $s$, the normalized kernel is
therefore continuous off the diagonal.

The two series also extend \eqref{model:linear_response} to signed real
fields. The unnormalized series in \eqref{sp:mean_source_series} with
$f+sg$ in place of $f$ converges locally uniformly for complex $s$, by
the bound with $|f|+R|g|$ on $|s|\le R$. On differentiating the term of order $n\ge1$, symmetry gives $n$ identical integrals, one for each
factor replaced by $g$. Since $n/n!=1/(n-1)!$, the remaining sum is
the two-spin series. The bound $C_R|g(w)|(1+|z-w|^{-1/4})$ permits
integration term by term. Thus for real $s$,
\[
 \frac{1}{Z(f+sg)}\frac{\dd}{\dd s}[Z(f+sg)\mu_{f+sg}(z)]
 =\int g(w)\langle\sigma(z)\sigma(w)\rangle_{f+sg}\dd^2w.
\]
Differentiating the normalizing factor under the expectation by
\eqref{model:compact_exponential_bound} yields
\[
 \frac{\dd}{\dd s}\log Z(f+sg)=\langle\Phi(g)\rangle_{f+sg}
 =\int g(w)\mu_{f+sg}(w)\dd^2w.
\]
Subtracting $\mu_{f+sg}(z)$ times the last integral and using
\eqref{model:source_kernels}, we obtain
\[
 \frac{\dd}{\dd s}\mu_{f+sg}(z)=\int g(w)C_{f+sg}(z,w)\dd^2w .
\]

\noindent\textbf{Proof of Lemma~\ref{proof:continuum_gks}.}
For $f,u_i,v_j$ as in the lemma, set
\[
 U_a=\prod_i\Phi_a((u_i)_a),\qquad V_a=\prod_j\Phi_a((v_j)_a).
\]
All cell weights are nonnegative. Applying lattice GKS
\citep{Griffiths1967a,Griffiths1967b,KS1968} to each spin product yields
\[
 \E_{f,a}[U_a]\ge0,\qquad
 \E_{f,a}[U_aV_a]\ge\E_{f,a}[U_a]\E_{f,a}[V_a].
\]
Taking $a\downarrow0$ in the three expectations by
\eqref{sp:weighted_mean_limit} proves both continuum inequalities.

For the comparison of means, let $0\le f\le g$ almost everywhere and set
$f_s=f+s(g-f)$ for $0\le s\le1$. The continuum exponential bound in
\eqref{model:compact_exponential_bound} justifies differentiating
\eqref{proof:general_source_mean}. For every bounded Borel set $A$, the
covariance inequality yields
\[
 \frac{\dd}{\dd s}\langle X_A\rangle_{f_s}
 =\Cov_{f_s}\bigl(X_A,\Phi(g-f)\bigr)\ge0 .
\]
Integrating over $s\in[0,1]$ shows that $\int_A\mu_f(z)\dd^2z\le\int_A\mu_g(z)\dd^2z$.
Taking $A=B_\delta(z)$, dividing by $|B_\delta(z)|$, and letting $\delta\downarrow0$
yields $\mu_f(z)\le\mu_g(z)$ by the continuity established in part~\textup{(iii)}.
Setting $f=0$ and using spin-flip symmetry then shows $0=\mu_0(z)\le\mu_g(z)$.
\hfill\(\square\)

\noindent\textbf{Proof of Lemma~\ref{aux:mean_bounds}.}
By part~\textup{(i)}, the local bound \eqref{sp:lattice_local_calculation}
applies whenever the site fields in $S^a$ lie in $[0,\tilde h_1a^{15/8}]$,
uniformly over nonnegative fields outside $S$. Taking $f=\1_D$ in the unit
square centered at $ai$ establishes \eqref{sp:local_mean_bound}, while
\eqref{sp:lattice_mean_limit} yields \eqref{sp:pointwise_mean_limit} for bounded $D$.

For $D\subset E$ and $R\ge1$, the indicators of $D\cap B_R$ and $E\cap B_R$
are bounded, compactly supported, and ordered, so Lemma~\ref{proof:continuum_gks}
orders their means at every $z$. Combining this order with
\eqref{sp:local_mean_bound} and \eqref{sp:lattice_mean_limit} yields, with a
constant $C$ independent of $R$,
\[
 0\le\mu_{D\cap B_R}(z)\le\mu_{E\cap B_R}(z)
 \le c_{\rm lat}^{-1}C .
\]
Since both means are nondecreasing in $R$ by Lemma~\ref{proof:continuum_gks},
letting $R\to\infty$ via \eqref{proof:field_truncation} yields
$0\le\mu_D(z)\le\mu_E(z)$, proving \eqref{sp:domain_order}.
\hfill\(\square\)

\noindent\textbf{Response to changes in the magnetic field.}
To compare two magnetic regions, we first estimate the effect of adding
the same nonnegative field to two different backgrounds.
Let $u,v,f,g$ be nonnegative, bounded and compactly supported.
For $s\ge0$ and a test function $\ell$, write
$\widehat\Phi_s(\ell)=\Phi(\ell)-\langle\Phi(\ell)\rangle_{f+sg}$.
Differentiating the covariance by \eqref{proof:general_source_mean} yields
\[
 \frac{\dd}{\dd s}\Cov_{f+sg}(\Phi(u),\Phi(v))
 =\bigl\langle\widehat\Phi_s(u)\widehat\Phi_s(v)\widehat\Phi_s(g)\bigr\rangle_{f+sg}.
\]
Expanding the corresponding lattice product produces a nonnegative linear
combination of centered three-spin expectations, each nonpositive by the
lattice GHS inequality \citep{GHS1970}. Applying
\eqref{sp:weighted_mean_limit} to products of at most three fields
preserves this sign. Together with Lemma~\ref{proof:continuum_gks}, this gives
\begin{equation}\label{sp:integrated_source_derivatives}
 \begin{gathered}
 \frac{\dd}{\dd s}\langle\Phi(u)\rangle_{f+sg}
 =\Cov_{f+sg}(\Phi(u),\Phi(g))\ge0,\\
 \frac{\dd}{\dd s}\Cov_{f+sg}(\Phi(u),\Phi(v))\le0,
 \qquad s\ge0.
 \end{gathered}
\end{equation}
For fixed $s\in[0,1]$, the second inequality in \eqref{sp:integrated_source_derivatives},
applied along $t\mapsto sg+tf$, makes
$t\mapsto\Cov_{sg+tf}(\Phi(u),\Phi(g))$ nonincreasing.
Comparing $t=1$ and $t=0$, we obtain
\[
 0\le\Cov_{f+sg}(\Phi(u),\Phi(g))\le\Cov_{sg}(\Phi(u),\Phi(g)).
\]
By the first identity in \eqref{sp:integrated_source_derivatives},
\[
 \langle\Phi(u)\rangle_{f+g}-\langle\Phi(u)\rangle_f
 =\int_0^1\Cov_{f+sg}(\Phi(u),\Phi(g))\,\dd s .
\]
Integrating the covariance comparison and using $\langle\Phi(u)\rangle_0=0$ yields
\begin{equation}\label{sp:diminishing}
 0\le\langle\Phi(u)\rangle_{f+g}-\langle\Phi(u)\rangle_f
 \le\langle\Phi(u)\rangle_g.
\end{equation}

For arbitrary nonnegative $f,g$, write $f\wedge g$ and $f\vee g$ for their pointwise
minimum and maximum. Since $f\vee g=f\wedge g+|f-g|$, monotonicity and
\eqref{sp:diminishing} imply
\[
 \begin{aligned}
 |\langle\Phi(u)\rangle_f-\langle\Phi(u)\rangle_g|
 &\le\langle\Phi(u)\rangle_{f\vee g}-\langle\Phi(u)\rangle_{f\wedge g}\\
 &\le\langle\Phi(u)\rangle_{|f-g|}.
 \end{aligned}
\]
Starting at zero field, \eqref{sp:integrated_source_derivatives} gives
\[
 \begin{aligned}
 \langle\Phi(u)\rangle_{|f-g|}
 &=\int_0^1\Cov_{t|f-g|}(\Phi(u),\Phi(|f-g|))\,\dd t\\
 &\le\Cov_0(\Phi(u),\Phi(|f-g|)).
 \end{aligned}
\]
Taking $m=2$ in \eqref{sp:zero_mixed_moments} with tests $u,|f-g|$ and
using $G_2(z,w)=|z-w|^{-1/4}$ yields
\begin{equation}\label{sp:source_response}
 |\langle\Phi(u)\rangle_f-\langle\Phi(u)\rangle_g|
 \le\iint_{\R^2\times\R^2} u(z)|f(w)-g(w)|\,|z-w|^{-1/4}\dd^2z\dd^2w.
\end{equation}

We will need the comparison at a fixed point. For the moment, $f,g$
are still bounded, nonnegative and compactly supported. Take
$u=\1_{B_\varepsilon(z)}/|B_\varepsilon(z)|$ in the preceding inequalities.
For $|x-z|<\delta/2$, the kernel satisfies
\[
 \begin{gathered}
 \int_{B_\delta(z)}|x-w|^{-1/4}\dd^2w\le C\delta^{7/4},\\
 |x-w|^{-1/4}\le2^{1/4}|z-w|^{-1/4}
 \qquad (|w-z|\ge\delta).
 \end{gathered}
\]
Thus the integral against $|f-g|$ is continuous at $z$ by dominated
convergence outside $B_\delta(z)$ followed by $\delta\downarrow0$.
Letting $\varepsilon\downarrow0$ and using continuity of the means, we obtain
\begin{equation}\label{sp:local_source_average}
 \begin{aligned}
 0&\le\mu_{f+g}(z)-\mu_f(z)\le\mu_g(z),\\
 |\mu_f(z)-\mu_g(z)|&\le\mu_{|f-g|}(z)
 \le\int_{\R^2}|f(w)-g(w)|\,|z-w|^{-1/4}\dd^2w .
 \end{aligned}
\end{equation}

\noindent\textbf{Fields of unbounded support or amplitude.}
For a nonnegative Borel field $f$ bounded in a neighborhood of $z$,
recall the truncations in \eqref{proof:field_truncation},
\[
 f_R=(f\wedge R)\1_{B_R},\qquad
 f_R\le f_{R'}\quad(R\le R').
\]

By Lemma~\ref{proof:continuum_gks}, $\mu_{f_R}(z)$ is nondecreasing in $R$.
Choose a square centered at $z$ on which $f$ is bounded. Applying
\eqref{sp:lattice_local_calculation} there and taking the pointwise limit
\eqref{sp:lattice_mean_limit} bounds $\mu_{f_R}(z)$ independently of $R$.
Thus
\begin{equation}\label{sp:pointwise_source_exhaustion}
 0\le\mu_{f_R}(z)\uparrow\mu_f(z)\le C_{f,z}<\infty\qquad(R\to\infty).
\end{equation}
If $u\ge0$ is bounded and compactly supported and $f$ is bounded
near $\operatorname{supp}u$, cover that support by finitely many squares
whose doubles lie in the same neighborhood. The local bound on each
double is uniform on the smaller square. By monotone convergence,
\[
 \langle\Phi(u)\rangle_{f_R}\uparrow
 \int u(z)\mu_f(z)\dd^2z=:\langle\Phi(u)\rangle_f<\infty.
\]

We next verify that the limit in \eqref{sp:pointwise_source_exhaustion}
is independent of the truncations. Let $g_n\uparrow f$ almost everywhere,
with each $g_n$ nonnegative, bounded and compactly supported. Fixing $R$,
we apply \eqref{sp:local_source_average} to $f_R$ and $g_n\wedge f_R$.
Since $f_R(w)|z-w|^{-1/4}$ is integrable,
\[
 0\le\mu_{f_R}(z)-\mu_{g_n\wedge f_R}(z)
 \le\int_{\R^2}(f_R-g_n\wedge f_R)(w)|z-w|^{-1/4}\dd^2w\longrightarrow0
 \qquad(n\to\infty)
\]
by dominated convergence. For each fixed $n$, boundedness and compact
support give $g_n\le f_{R'}$ almost everywhere for all sufficiently
large $R'$. The cell averages preserve this order, so monotonicity gives
\[
 \mu_{f_R}(z)=\lim_{n\to\infty}\mu_{g_n\wedge f_R}(z)
 \le\lim_{n\to\infty}\mu_{g_n}(z)\le\mu_f(z),
\]
and letting $R\to\infty$ proves $\lim_{n\to\infty}\mu_{g_n}(z)=\mu_f(z)$.

For $f,g\ge0$ bounded near $z$, the common truncations satisfy
\[
 f_R+g_R\uparrow f+g,\qquad |f_R-g_R|\uparrow |f-g|.
\]
Indeed, for $a_1\ge a_2\ge0$, $(a_1\wedge R)-(a_2\wedge R)$ increases
to $a_1-a_2$. By independence of the truncations and monotone convergence,
\eqref{sp:local_source_average} holds also for these $f,g$.
Integration against $u\ge0$ extends \eqref{sp:diminishing} and
\eqref{sp:source_response} whenever both fields are bounded near
$\operatorname{supp}u$.

Translations and rotations of an increasing exhaustion give exhaustions
of the transformed field. Thus the transformation rule for the means under these
maps in \eqref{sp:mean_source_series} persists in the limit. In particular,
$\mu_{\1_{\R^2}}$ is constant and equal to $B$.
For $h>0$ let $\lambda=h^{8/15}$. In the $n$th integral in
\eqref{sp:mean_source_series} for $f=h\1_{B_R}$, the change of variables
$w_j\mapsto\lambda w_j$ and homogeneity in \eqref{model:correlation}
produce the factor
\[
 h^n\lambda^{(n+1)/8-2n}
 =\lambda^{1/8}(h\lambda^{-15/8})^n=\lambda^{1/8}.
\]
Since \eqref{model:scaling} gives $Z(h\1_{B_R})=Z(\1_{B_{\lambda R}})$, we have
\[
 \mu_{h\1_{B_R}}(z)
   =\lambda^{1/8}\mu_{\1_{B_{\lambda R}}}(\lambda z).
\]
Letting $R\to\infty$ gives $\mu_{h\1_{\R^2}}=Bh^{1/15}$.
By monotonicity,
\[
 0\le \mu_f(z)\le Bh^{1/15}\qquad\text{whenever }0\le f\le h.
\]

\noindent\textbf{Proof of Lemma~\ref{aux:domain_comparison}.}

\noindent\emph{(i) Local and remote field changes.}
Taking $f=\1_D$ and $g=\1_E$ in \eqref{sp:local_source_average} gives
\[
 |\mu_D(z)-\mu_E(z)|\le\mu_{D\triangle E}(z)
 \le\int_{D\triangle E}|z-w|^{-1/4}\dd^2w,
\]
which proves \eqref{sp:response}. If $D$ and $E$ agree on $B_R(z)$,
the integral may be infinite. In this case we estimate the middle
term using a square on which the field vanishes.

In fact, let $f\ge0$ vanish on $B_R(z)$ with $R\ge2$. For a bounded
compactly supported truncation of $f$, the field is zero on
$S=z+[-R/2,R/2]^2$. Pinning $\partial_{\rm ext}S^a$ to $+1$ bounds the
mean at $ai_a\to z$ by $\E_{S,+,0,a}[\sigma_{i_a}]$.
For small $a$ the distance to $\partial S$ is at least $R/4$.
Taking $\delta=R/4$ in the zero-field term of
\eqref{sp:lattice_local_calculation} gives
\[
 \E_{S,+,0,a}[\sigma_{i_a}]\le C(a/R)^{1/8}.
\]
By \eqref{sp:lattice_mean_limit}, followed by
\eqref{sp:pointwise_source_exhaustion}, this proves
\begin{equation}\label{sp:source_remote_bound}
 0\le\mu_f(z)\le CR^{-1/8}\qquad(f=0\text{ on } B_R(z)).
\end{equation}
Taking $f=\1_{D\triangle E}$ proves \eqref{sp:remote_bound} with
$C$ independent of both exterior regions.

\noindent\emph{(ii) Continuity.}
For a compact set $K\subset B_M$ and $R'>R\ge2M+4$, the two regions
$D\cap B_{R'}$ and $D\cap B_R$ agree on $B_{R/2}(z)$ for every $z\in K$.
Hence \eqref{sp:remote_bound} gives
\[
 \sup_{z\in K}|\mu_{D\cap B_{R'}}(z)-\mu_{D\cap B_R}(z)|
 \le C(R/2)^{-1/8}.
\]
The continuous means of bounded regions converge locally uniformly
to $\mu_D$. This argument applies to every Borel set $D$, in particular
to $D\setminus B_\delta(z_0)$, so its mean is continuous across
$\partial B_\delta(z_0)$.

\noindent\emph{(iii) The H\"older estimate.}
To prove \eqref{sp:holder}, fix $0<\eta=|w-z|\le1$ and put
$E=D\triangle(D-(w-z))$. By translation covariance and
\eqref{sp:local_source_average},
\[
 \begin{aligned}
 |\mu_D(w)-\mu_D(z)|
 &=|\mu_{D-(w-z)}(z)-\mu_D(z)|\\
 &\le\mu_E(z)
 \le\mu_{E\cap B_R(z)}(z)+\mu_{E\setminus B_R(z)}(z).
 \end{aligned}
\]
Comparing each field with zero, we use \eqref{sp:response} inside the disk
and \eqref{sp:source_remote_bound} outside. For $R\ge2$ this yields
\[
 |\mu_D(w)-\mu_D(z)|
 \le\int_{E\cap B_R(z)}|z-v|^{-1/4}\dd^2v+CR^{-1/8}.
\]

We bound the integral by estimating the area swept out by the boundary.
Each line segment or ray meets $B_s(x)$ in length at most $2s$.
For a smooth window, a finite cover of $\partial\Omega$ by graphs of
bounded slope gives $\ell(\partial\Omega\cap B_s(x))\le Cs$, where
$\ell$ denotes length. Under dilation,
\[
 \ell(\partial(L\Omega)\cap B_s(x))
 =L\ell(\partial\Omega\cap B_{s/L}(x/L))\le Cs .
\]
For $t\ge\eta$, every point of $E\cap B_t(z)$ lies on a segment of
length $\eta$ swept out by some point of $\partial D\cap B_{t+\eta}(z)$.
Integrating along this boundary by arclength gives
\[
 |E\cap B_t(z)|\le\eta\,\ell(\partial D\cap B_{t+\eta}(z))\le C\eta t .
\]
The constant depends only on the number of sides for polygons and on
$\Omega$ for its smooth dilates.

The integral over $B_\eta(z)$ is at most $8\pi\eta^{7/4}/7$.
On $t<|v-z|\le2t$ the bound is $t^{-1/4}|E\cap B_{2t}(z)|\le C\eta t^{3/4}$.
Summing over $t=2^j\eta$ gives
\[
 \int_{E\cap B_R(z)} |z-v|^{-1/4}\dd^2v
 \le C\eta^{7/4}
   +C\eta\sum_{j\ge0:\,2^j\eta\le R}(2^j\eta)^{3/4}
 \le C\eta R^{3/4}.
\]
For $R=\max\{2,\eta^{-8/7}\}$, we conclude that
\begin{equation}\label{sp:domain_continuity_calculation}
 |\mu_D(w)-\mu_D(z)|\le C(\eta R^{3/4}+R^{-1/8})\le C\eta^{1/7},
\end{equation}
as required in \eqref{sp:holder}.

\noindent\emph{(iv) Decay inside the magnetic region.}
It remains to prove \eqref{sp:pointwise_screening}. Fix $z\in D$ with
$r=\operatorname{dist}(z,D^c)$ finite and sufficiently large, and set
$S_r=z+[-r/2,r/2]^2\subset D$. Let $ai_a$ be a lattice site nearest
to $z$. We will bound the effect of the exterior field by comparing the
free and plus boundary means at $ai_a$ in $S_r^a$.

Write $\E_{S_r,b,a}$ for the Ising expectation and $\PP_{S_r,b,a}$
for the Fortuin--Kasteleyn (FK) law on $S_r^a$ with unit magnetic field
(site field $c_{\rm lat}^{-1}a^{15/8}$) and boundary $b=\mathrm{free}$ or $+$.
For plus boundary the exterior neighbors are fixed to $+1$ and wired to
the positive ghost $\mathfrak g$. In the Edwards--Sokal coupling
\citep{EdwardsSokal1988}, the ghost cluster has spin $+1$ and all other
clusters receive independent symmetric signs. Consequently,
\[
 \E_{S_r,b,a}[\sigma_{i_a}\mid\text{FK edges}]
 =\1_{\{ai_a\leftrightarrow\mathfrak g\}},\qquad
 \E_{S_r,b,a}[\sigma_{i_a}]
 =\PP_{S_r,b,a}(ai_a\leftrightarrow\mathfrak g).
\]

For $Q_s=ai_a+[-s,s]^2$ and $L=r/8>1$, we have
\[
 Q_{2L}\cap a\Z^2\subset S_r^a,\qquad
 Q_{2L}\setminus Q_L\subset Q_{2L}\setminus Q_1
\]
for all small $a$. Let $G_a$ be the event that $Q_{2L}\setminus Q_L$
contains a nearest-neighbor circuit surrounding $Q_L$ whose vertices
all connect to $\mathfrak g$ through that same annulus and its incident
ghost edges. The edges along the circuit need not be open.

Condition on the edges outside the larger annulus $Q_{2L}\setminus Q_1$.
For every induced boundary condition,
\citet[Definition~3.2 and Proposition~3.3, Eq.~(3.2)]{CJN}
bound the conditional probability of $G_a^c$ by $e^{-cL}$ for field
parameter $1/c_{\rm lat}$, all large $L$ and all small $a$.
Averaging and substituting $L=r/8$ yields
\[
 \limsup_{a\downarrow0}\PP_{S_r,\mathrm{free},a}(G_a^c)\le Ce^{-cr}.
\]

On $G_a$, let $\Gamma$ be the outermost such circuit. Any path from
$ai_a$ to the exterior meets $\Gamma$, and all vertices of $\Gamma$
connect to $\mathfrak g$. Thus on the event that $\Gamma$ is selected,
$ai_a\leftrightarrow\mathfrak g$ is equivalent to reaching $\Gamma$
or $\mathfrak g$ from inside. We include the final edge into $\Gamma$
and the ghost edges incident to interior sites. The conditional comparison of
\citet[Eq.~(3.8) in the proof of Lemma~3.13 and Remark~3.14]{CJN}
applied to this increasing interior event gives
\[
 \PP_{S_r,\mathrm{free},a}
   (ai_a\leftrightarrow\mathfrak g\mid\Gamma\text{ outermost})
 \ge \E_{\operatorname{int}\Gamma,+,a}[\sigma_{i_a}].
\]
Pinning $\Gamma$ to $+1$ in the larger square only increases the mean,
so $\E_{\operatorname{int}\Gamma,+,a}[\sigma_{i_a}]
\ge\E_{S_r,+,a}[\sigma_{i_a}]$. Summing over the disjoint choices of
$\Gamma$ and dropping the contribution from $G_a^c$, we obtain
\[
 \E_{S_r,\mathrm{free},a}[\sigma_{i_a}]
 \ge \PP_{S_r,\mathrm{free},a}(G_a)\,\E_{S_r,+,a}[\sigma_{i_a}].
\]

Fix $M$ with $S_r\subset B_M$. The two fields $\1_{B_M}$ and
$\1_{D\cap B_M}$ agree on $S_r$. Pinning the exterior neighbors
in the first model increases the mean. In the second, deleting the
bonds across the boundary decreases the mean by GKS. Hence
\begin{equation}\label{sp:lattice_screening_comparison}
 \begin{aligned}
 0&\le\E_{\1_{B_M},a}[\sigma_{i_a}]
        -\E_{\1_{D\cap B_M},a}[\sigma_{i_a}]\\
 &\le\E_{S_r,+,a}[\sigma_{i_a}]-\E_{S_r,\mathrm{free},a}[\sigma_{i_a}]\\
 &\le\PP_{S_r,\mathrm{free},a}(G_a^c)\,\E_{S_r,+,a}[\sigma_{i_a}].
 \end{aligned}
\end{equation}
Applying \eqref{sp:lattice_local_calculation} in the square of side $2$
centered at $z$, with $\delta=1/2$, bounds the last mean by $Ca^{1/8}$
independently of $r$ and $M$. Multiplying
\eqref{sp:lattice_screening_comparison} by $c_{\rm lat}^{-1}a^{-1/8}$
and letting $a\downarrow0$ at fixed $M$ in \eqref{sp:lattice_mean_limit} yields
\[
 0\le\mu_{B_M}(z)-\mu_{D\cap B_M}(z)\le Ce^{-cr}.
\]
Letting $M\to\infty$ in \eqref{sp:pointwise_source_exhaustion} proves
\begin{equation}\label{sp:normal}
 0\le B-\mu_D(z)\le Ce^{-cr}.
\end{equation}
The bound $0\le B-\mu_D(z)\le B$ covers bounded $r$ after increasing $C$.
For $D=\R^2$ the difference vanishes. This proves
\eqref{sp:pointwise_screening} and completes the proof of
Lemma~\ref{aux:domain_comparison}.
\hfill\(\square\)

\subsection{A magnetic-band comparison}
\label{app:magnetic_band}
We compare two magnetic fields that agree on a region $V$ and are
bounded below by a positive constant on a band $\mathcal B$ across $V$.
The comparison uses a nearest-neighbor lattice path whose vertices are
all connected to the ghost $\mathfrak g$ by open FK edges. We call this a
\emph{ghost-vertex path}. Consecutive vertices of the path need not be
joined by an open edge.

\begin{lemma}\label{aux:magnetic_band_general}
Fix $h_0,h_1>0$. There are constants $w_0,C,c,\delta_0>0$ with the following
property. Let $R\ge20w\ge20w_0$ and $\gamma\in C^2([-R,R])$ satisfy
\[
 \gamma(0)=0,\qquad\|\gamma'\|_\infty\le2,
 \qquad R\|\gamma''\|_\infty\le\delta_0.
\]
In coordinates $z=u+iv$, set
\[
 \begin{gathered}
 V=\{-R<u<R,\ \gamma(u)-3w<v<4R\},\\
 \mathcal B=\{-R\le u\le R,\ \gamma(u)-2w\le v\le\gamma(u)-w\}.
 \end{gathered}
\]
Suppose $f,g\ge0$ agree on $V$, are at least $h_0$ on $\mathcal B$,
and are at most $h_1$ within distance $3$ of the unit observation
square $U$ centered at $0$. Then
\begin{equation}\label{sp:curved_bound}
 |\mu_f(z)-\mu_g(z)|\le Cw^{15/8}R^{-2}+CR e^{-cw},\qquad z\in U.
\end{equation}
The constants are uniform in $\gamma$ and in the exterior values of $f$ and $g$.

For every measurable $E\subset U$,
\[
 \left|\int_E[\mu_f(z)-\mu_g(z)]\dd^2z\right|
 \le C|E|\bigl(w^{15/8}R^{-2}+R e^{-cw}\bigr).
\]

We also give a crossing estimate for a rectangle. Fix $h_{\rm lat}>0$.
Let $\phi_{\rm rect}$ be the FK law in an axis-aligned rectangle of length
$\ell$ and width $w$, with any induced boundary partition and site fields
at least $h_{\rm lat}a^{15/8}$. There are constants $w_0,C,c>0$ depending
only on $h_{\rm lat}$ such that, for $\ell\ge w\ge w_0$,
\begin{equation}\label{sp:strip_crossing}
 \begin{aligned}
 &\limsup_{a\downarrow0}\phi_{\rm rect}(\text{no ghost-vertex crossing joining the two short sides})\\
 &\qquad\le C\ell e^{-cw}.
 \end{aligned}
\end{equation}
For a horizontal crossing the short sides are the two extreme columns of
retained vertices, and for a vertical crossing they are the two extreme
rows. The connections to $\mathfrak g$ must use only edges inside the
rectangle and its incident ghost edges. The bound is uniform over the
induced partitions and bounded rounding errors in lattice units.
\end{lemma}

\begin{proof}
We begin with bounded, compactly supported $f$ and $g$.
We bound the difference of their means by a zero-field boundary term
and a term proportional to the probability that no ghost-vertex path
crosses $\mathcal B$. We estimate these terms in turn, proving
\eqref{sp:strip_crossing} along the way, and then remove the restrictions
on $f$ and $g$.

\noindent\textbf{(i) Splitting the boundary difference.}
We retain the sites whose entire cells lie in $V$ and write
\[
 V^a=\{ai\in a\Z^2:ai+[0,a)^2\subset V\},\qquad
 \partial_{\rm in}V^a=\{x\in V^a:\operatorname{dist}(x,a\Z^2\setminus V^a)=a\}
\]
for the retained sites and their inner boundary. By \eqref{model:lattice_source},
$h_i^{(a)}(f)=h_i^{(a)}(g)$ for $ai\in V^a$.

For $D=V$ or a region cut off by a lattice path in $V^a$, let $D^a$
denote its sites. In the Fortuin--Kasteleyn representation
\citep{FK1972,Grimmett2006} with the coupling of \citet{EdwardsSokal1988},
we retain all nearest-neighbor bonds in $D^a$ and one ghost edge per site.
Write $\langle\cdot\rangle_{D,b}$ for the Ising expectation with the
common site fields and boundary condition $b$. On $V^a$, $+$ pins
$\partial_{\rm in}V^a$ to $+1$ and $\mathrm{free}$ pins no sites. Set
\begin{equation}\label{sp:lattice_boundary_mean}
 m^{(a)}_{D,b}(z)=c_{\rm lat}^{-1}a^{-1/8}
       \langle\sigma_{z/a}\rangle_{D,b},\qquad z\in D^a,
\end{equation}
and write $m^{(a,0)}_{D,b}$ for the corresponding mean when the site fields on all of
$D^a$, including unpinned boundary sites, are set to zero.

Fix $z\in U\cap a\Z^2$. For small $a$, $z$ lies in
$V^a\setminus\partial_{\rm in}V^a$.
For either $q\in\{f,g\}$, deleting the bonds between $V^a$ and its exterior
lowers the mean by GKS, whereas pinning $\partial_{\rm in}V^a$ to $+1$ raises
it. Thus
\begin{equation}\label{sp:band_mean_squeeze}
 m^{(a)}_{V,\mathrm{free}}(z)
 \le c_{\rm lat}^{-1}a^{-1/8}\E_{q,a}[\sigma_{z/a}]
 \le m^{(a)}_{V,+}(z).
\end{equation}
Since $f$ and $g$ induce the same site fields in $V^a$,
\[
 c_{\rm lat}^{-1}a^{-1/8}
 \big|\E_{f,a}[\sigma_{z/a}]-\E_{g,a}[\sigma_{z/a}]\big|
 \le m^{(a)}_{V,+}(z)-m^{(a)}_{V,\mathrm{free}}(z).
\]

To estimate the right-hand side, let $\phi$ denote the FK law on $V^a$
with the common site fields and free boundary. Define
\[
 G=\{\text{a ghost-vertex path in }\mathcal B\cap V^a
       \text{ joins the extreme columns of }V^a\}.
\]
On $G$, follow such a path up to its first visit to the rightmost
column. Erasing loops from the segment starting at its last preceding visit
to the leftmost column leaves a simple crosscut $\Gamma$.
For sufficiently small $a$, the band stays away from the upper
and lower sides of $V^a$, so $\Gamma$ meets
$\partial_{\rm in}V^a$
only at its two endpoints and separates $U\cap V^a$ from the lower boundary of
$V^a$.

Let $D_\Gamma^a$ consist of $\Gamma$ and the component of
$V^a\setminus\Gamma$ containing $U\cap V^a$. We compare two boundary conditions
on $D_\Gamma^a$. Set
\[
 A=(D_\Gamma^a\cap\partial_{\rm in}V^a)\setminus\Gamma .
\]
Write $\Gamma+;A\mathrm{free}$ and $\Gamma+;A+$ for pinning to $+1$
precisely $\Gamma$ and $\Gamma\cup A$, respectively. Both pin every vertex of
$\Gamma$, including turns with all four neighbors in $D_\Gamma^a$.
We will show that
\begin{equation}\label{sp:loss}
 \begin{aligned}
 0&\le m^{(a)}_{V,+}(z)-m^{(a)}_{V,\mathrm{free}}(z)\\
 &\le\sup_\Gamma
   \left[m^{(a,0)}_{D_\Gamma,\Gamma+;A+}(z)
       -m^{(a,0)}_{D_\Gamma,\Gamma+;A\mathrm{free}}(z)\right]
       +\phi(G^c)m^{(a)}_{V,+}(z).
 \end{aligned}
\end{equation}
The supremum is over the simple crosscuts just described
(Figure~\ref{fig:interface_comparison}(a,b)).

\begin{figure}[htbp]
 \centering
 {%
\begin{tikzpicture}[
  x=1cm,y=1cm,font=\small,>=stealth,
  common/.style={fill=blue!5},
  magnetic/.style={fill=orange!27},
  cut/.style={draw=red!65!black,line width=1.15pt},
  free/.style={draw=blue!65!black,line width=1.05pt},
  guide/.style={draw=black!50,line width=.4pt},
  panel/.style={font=\normalsize},
  smalllabel/.style={font=\footnotesize,inner sep=1pt}
]
\path[use as bounding box] (-.15,-3.55) rectangle (15.1,5.15);

\begin{scope}[shift={(3.05,2.1)}]
  \path[common] (-2.7,2.1)--(2.7,2.1)--(2.7,-1.51)
    .. controls (.9,-1.895) and (-.9,-1.895) .. (-2.7,-1.51)--cycle;
  \path[magnetic] (-2.7,-.31)
    .. controls (-.9,-.695) and (.9,-.695) .. (2.7,-.31)
    --(2.7,-.91)
    .. controls (.9,-1.295) and (-.9,-1.295) .. (-2.7,-.91)--cycle;
  \draw[guide] (-2.7,-1.51)--(-2.7,2.1)--(2.7,2.1)--(2.7,-1.51)
    .. controls (.9,-1.895) and (-.9,-1.895) .. (-2.7,-1.51);
  \draw[guide,densely dashed] (-2.7,.29)
    .. controls (-.9,-.095) and (.9,-.095) .. (2.7,.29);
  \draw[cut] (-2.7,-.65)--(-2.28,-.81)--(-1.87,-.78)
    --(-1.45,-.94)--(-1.01,-.87)--(-.55,-1.04)--(-.12,-.94)
    --(.35,-1.03)--(.77,-.88)--(1.19,-.96)--(1.63,-.79)
    --(2.04,-.83)--(2.36,-.65)--(2.7,-.61);
  \draw[line width=.55pt,fill=white] (-.2,-.2) rectangle (.2,.2);
  \fill (.04,.04) circle (1.15pt);
  \node[smalllabel,anchor=south west] at (.08,.09) {$z$};
  \node[smalllabel,anchor=east] at (-.28,.02) {$U$};
  \node at (0,1.15) {$V:\ f=g$};
  \node[smalllabel,anchor=north] at (0,2.1) {$v=4R$};
  \node[smalllabel,anchor=north] at (-2.7,-1.61) {$u=-R$};
  \node[smalllabel,anchor=north] at (2.7,-1.61) {$u=R$};
  \node[smalllabel,anchor=west] at (1.17,.45) {$v=\gamma(u)$};
  \draw[guide] (1.43,.40)--(1.54,.10);
  \node[smalllabel,anchor=north] at (-1.18,-1.33)
    {$\mathcal B:\ f,g\ge h_0$};
  \draw[guide] (-1.18,-1.30)--(-1.18,-1.05);
  \node[smalllabel,text=red!65!black,fill=white,anchor=south]
    at (1.63,-.82) {$\Gamma$};
  \draw[guide,<->] (2.35,-.39)--(2.35,-.99);
  \node[smalllabel,anchor=east,fill=orange!27] at (2.29,-.50) {$w$};
\end{scope}
\node[panel] at (3.05,4.78) {(a) A crossing in the magnetic band};

\begin{scope}[shift={(11.85,2.1)}]
  \path[fill=black!2] (-2.7,-.65)--(-2.28,-.81)--(-1.87,-.78)
    --(-1.45,-.94)--(-1.01,-.87)--(-.55,-1.04)--(-.12,-.94)
    --(.35,-1.03)--(.77,-.88)--(1.19,-.96)--(1.63,-.79)
    --(2.04,-.83)--(2.36,-.65)--(2.7,-.61)
    --(2.7,2.1)--(-2.7,2.1)--cycle;
  \draw[free] (-2.7,-.65)--(-2.7,2.1)--(2.7,2.1)--(2.7,-.61);
  \draw[cut] (-2.7,-.65)--(-2.28,-.81)--(-1.87,-.78)
    --(-1.45,-.94)--(-1.01,-.87)--(-.55,-1.04)--(-.12,-.94)
    --(.35,-1.03)--(.77,-.88)--(1.19,-.96)--(1.63,-.79)
    --(2.04,-.83)--(2.36,-.65)--(2.7,-.61);
  \draw[line width=.55pt,fill=white] (-.2,-.2) rectangle (.2,.2);
  \fill (.04,.04) circle (1.15pt);
  \node[smalllabel,anchor=south west] at (.08,.09) {$z$};
  \node[smalllabel,anchor=east] at (-.28,.02) {$U$};
  \node at (0,1.15) {$D_\Gamma$};
  \node[smalllabel] at (0,.78) {zero bulk field};
  \node[smalllabel,text=blue!65!black,anchor=south] at (0,2.14)
    {$A=\partial D_\Gamma\setminus\Gamma\quad\text{(free)}$};
  \node[smalllabel,text=red!65!black,anchor=north] at (0,-1.17)
    {$\Gamma\quad\text{(plus)}$};
\end{scope}
\node[panel] at (11.85,4.78) {(b) The observer component};

\draw[->,line width=.65pt] (6.13,2.65)--(8.57,2.65);
\node[smalllabel,align=center] at (7.35,3.13) {boundary\\comparison};

\node[panel] at (7.45,-.45) {(c) Selecting the outer envelope};
\begin{scope}[shift={(3.45,-2.83)}]
  \coordinate (switch) at (4,.90);
  \def\firstleft{(0,1.23)--(1.22,1.23)--(1.22,.90)--(switch)}
  \def\firstright{--(5.38,.90)--(5.38,.58)--(6.92,.58)--(6.92,.36)--(8,.36)}
  \def\secondleft{(0,.32)--(1.68,.32)--(1.68,.51)--(4,.51)--(switch)}
  \def\secondright{--(4,1.36)--(6.28,1.36)--(6.28,1.17)--(8,1.17)}
  \path[fill=orange!12] (0,.08) rectangle (8,1.52);
  \draw[guide] (0,.08)--(0,1.52) (8,.08)--(8,1.52);
  \draw[line width=.55pt,fill=white] (1.88,1.67) rectangle (2.14,1.93);
  \node[smalllabel,anchor=west] at (2.20,1.80) {$U$};
  \draw[draw=red!65!black,line width=3.2pt] \secondleft\firstright;
  \draw[black,line width=.55pt] \firstleft\firstright;
  \draw[blue!75!black,line width=.70pt,densely dashed] \secondleft\secondright;
  \fill (switch) circle (1.6pt);
  \node[smalllabel,anchor=east] at (-.12,1.23) {candidate 1};
  \node[smalllabel,anchor=east] at (-.12,.32) {candidate 2};
  \draw[guide,->] (4.47,1.13)--(4.07,.95);
  \node[smalllabel,anchor=west] at (4.48,1.14) {switch};
  \draw[guide,->] (6.08,.04)--(6.08,.47);
  \node[smalllabel,anchor=north,text=red!65!black] at (6.08,.03)
    {outer envelope};
\end{scope}
\end{tikzpicture} %
 }
 \caption{(a) The fields $f$ and $g$ agree on $V$ and are at least $h_0$ on
 $\mathcal B$. Each vertex of the crosscut $\Gamma$ is connected to the ghost.
 (b) The component $D_\Gamma$ contains $U$. In the critical comparison,
 $\Gamma$ is pinned plus and the sites $A$ on the outer boundary are free.
 (c) The highlighted boundary farther from $U$ switches paths at a common vertex. Consecutive vertices along either
 path need not share an open edge.}
 \label{fig:interface_comparison}
\end{figure}
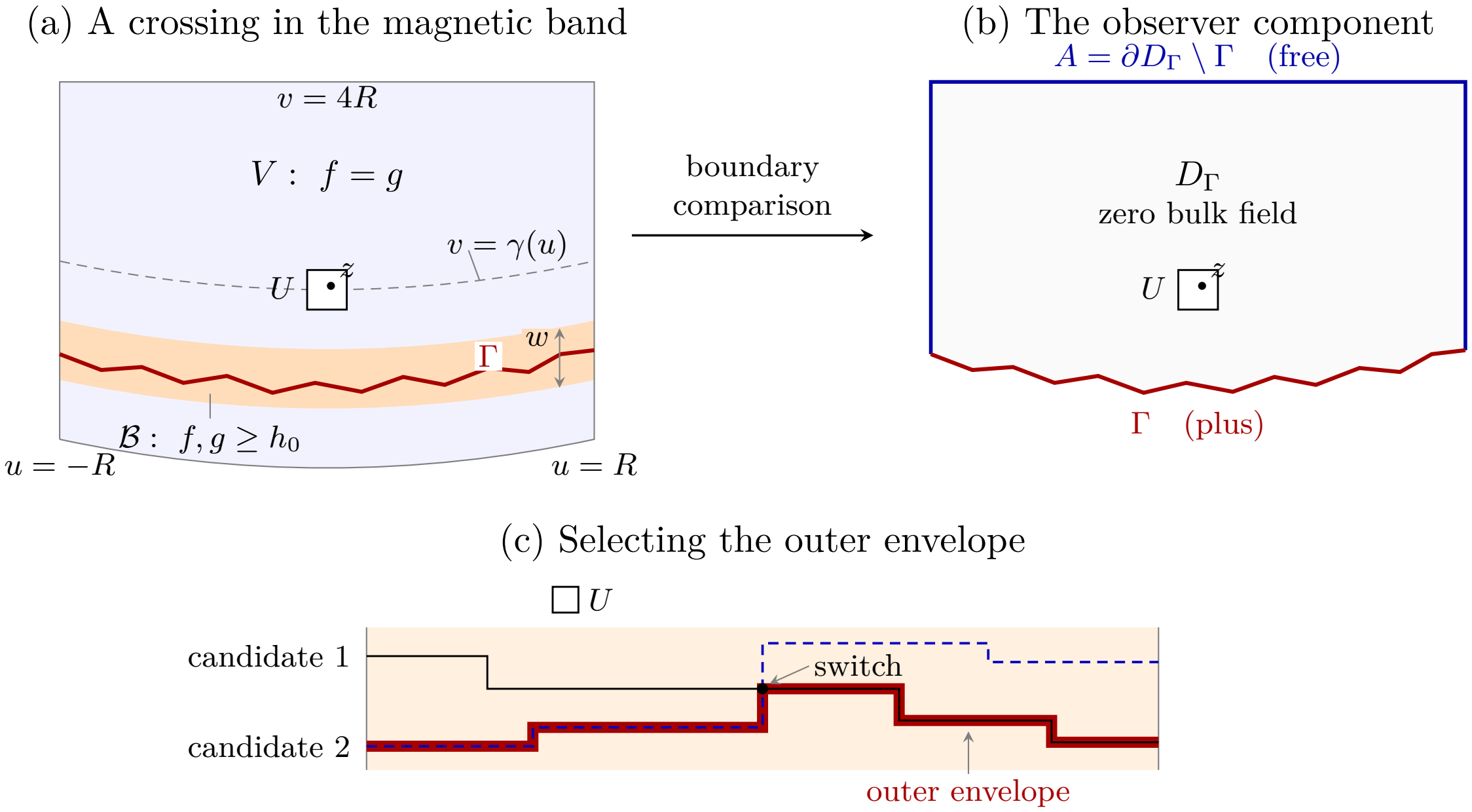

To condition on a crossing, we must specify how to select $\Gamma$ on $G$.
Call a crosscut \emph{eligible} if all its vertices connect to $\mathfrak g$.
Order the eligible crosscuts by inclusion of the sets of lattice faces
on the side containing $U$. Each such face set determines its crosscut.

For two eligible crosscuts, trace the boundary of the union of these
face sets on the side farther from $U$, switching paths at common vertices
as in Figure~\ref{fig:interface_comparison}(c). After erasing loops, the
resulting crosscut uses only vertices of the two paths and encloses both
face sets on the side of $U$. It is therefore eligible. Since the family
is finite, it has a unique outermost member, which we select.

For a fixed candidate $\Gamma$, let $E_{\rm in}(\Gamma)$ consist of
the physical edges with both ends in $D_\Gamma^a$ and the ghost edges
incident to $D_\Gamma^a$. Its complement $E_{\rm out}(\Gamma)$ includes
the bonds from $\Gamma$ to $V^a\setminus D_\Gamma^a$. Define
\[
 E_\Gamma=\bigcap_{v\in\Gamma}\{v\leftrightarrow\mathfrak g\},
\]
using the original open edges. Consider simple crosscuts $\Gamma'$ in
$\mathcal B\cap V^a$ on or below $\Gamma$ whose sets of faces on the side of $U$
strictly contain that of $\Gamma$. Let $F_\Gamma$ be the event that no such
$\Gamma'$ satisfies
\[
 v\longleftrightarrow\Gamma\cup\{\mathfrak g\}
 \quad\text{by open edges in }E_{\rm out}(\Gamma)
 \qquad\text{for every }v\in\Gamma'\setminus\Gamma .
\]
The test uses only $E_{\rm out}(\Gamma)$, so $F_\Gamma$ is determined
before revealing the interior edges. On $E_\Gamma$ the test is equivalent
to eligibility of $\Gamma'$.
Indeed, an open path from the exterior to $\mathfrak g$ either stays outside
or first enters $D_\Gamma^a$ at a vertex of $\Gamma$, already connected to
$\mathfrak g$. If any eligible crosscut encloses a face outside the region
of $\Gamma$, its outer envelope with $\Gamma$ passes the test. Thus
\begin{equation}\label{sp:crosscut_selection}
 \{\text{selected crosscut}=\Gamma\}=E_\Gamma\cap F_\Gamma,
 \qquad
 F_\Gamma\in\sigma\bigl(E_{\rm out}(\Gamma)\bigr).
\end{equation}

We next bound the free mean conditional on the choice of $\Gamma$.
Fix $\Gamma$ with $\phi(E_\Gamma\cap F_\Gamma)>0$ and let $\phi^\Gamma$
be the FK law on $V^a$ with $\Gamma$ wired to $\mathfrak g$. Under both
laws we test $E_\Gamma$ using only the original open edges. On $E_\Gamma$
the wiring leaves the cluster count unchanged, so the FK weights are
proportional there. In particular,
\[
 \phi(\,\cdot\mid E_\Gamma\cap F_\Gamma)
 =\phi^\Gamma(\,\cdot\mid E_\Gamma\cap F_\Gamma).
\]
Let $\mathcal E$ be the event that $z$ connects to $\Gamma$ or $\mathfrak g$
using only edges in $E_{\rm in}(\Gamma)$. Fix the exterior configuration $\xi\in F_\Gamma$ with
$\phi^\Gamma(E_\Gamma\mid\xi)>0$. All physical edges entering $D_\Gamma^a$
from outside meet $\Gamma$, which is already wired to $\mathfrak g$.
Thus, under $\phi^\Gamma$ given $\xi$, the domain Markov property leaves
$A$ free. Both $\mathcal E$ and $E_\Gamma$ are increasing in the remaining
edges, so by FKG \citep{FKG1971},
\begin{equation}\label{sp:crosscut_conditioning}
 \phi^\Gamma(\mathcal E\mid\xi,E_\Gamma)
 \ge\phi^\Gamma(\mathcal E\mid\xi)
 =\phi_{D_\Gamma,\Gamma+;A\mathrm{free}}(\mathcal E).
\end{equation}
The same inequality holds for any increasing event in $E_{\rm in}(\Gamma)$
in place of $\mathcal E$. Since $F_\Gamma$ is determined by the exterior
edges, averaging \eqref{sp:crosscut_conditioning} over
$\phi^\Gamma(\dd\xi\mid E_\Gamma\cap F_\Gamma)$ gives
\[
 \phi^\Gamma(\mathcal E\mid E_\Gamma\cap F_\Gamma)
 \ge\phi_{D_\Gamma,\Gamma+;A\mathrm{free}}(\mathcal E).
\]
On $E_\Gamma$, the event $\mathcal E$ implies $z\leftrightarrow\mathfrak g$
through the original edges. By the equality of conditional laws,
\[
 \phi(z\leftrightarrow\mathfrak g\mid E_\Gamma\cap F_\Gamma)
 \ge\phi^\Gamma(\mathcal E\mid E_\Gamma\cap F_\Gamma).
\]
By the Edwards--Sokal relation,
$\phi_{D_\Gamma,\Gamma+;A\mathrm{free}}(\mathcal E)
=\langle\sigma_{z/a}\rangle_{D_\Gamma,\Gamma+;A\mathrm{free}}$.
Multiplying by $c_{\rm lat}^{-1}a^{-1/8}$ yields
\[
 c_{\rm lat}^{-1}a^{-1/8}
 \phi(z\leftrightarrow\mathfrak g\mid E_\Gamma\cap F_\Gamma)
 \ge m^{(a)}_{D_\Gamma,\Gamma+;A\mathrm{free}}(z).
\]

By \eqref{sp:crosscut_selection}, the events $E_\Gamma\cap F_\Gamma$
partition $G$. Dropping the nonnegative contribution from $G^c$, we get
\[
 m^{(a)}_{V,\mathrm{free}}(z)
 \ge\sum_\Gamma\phi(E_\Gamma\cap F_\Gamma)
        m^{(a)}_{D_\Gamma,\Gamma+;A\mathrm{free}}(z).
\]
Under the plus law on $V^a$, pinning $\Gamma$ as well can only
increase the mean at $z$. Every path from $z$ to $V^a\setminus D_\Gamma^a$
meets $\Gamma$, so the domain Markov property gives
\[
 m^{(a)}_{V,+}(z)\le m^{(a)}_{D_\Gamma,\Gamma+;A+}(z).
\]
Since $\sum_\Gamma\phi(E_\Gamma\cap F_\Gamma)=1-\phi(G^c)$, it follows that
\[
 \begin{aligned}
 m^{(a)}_{V,+}(z)-m^{(a)}_{V,\mathrm{free}}(z)
 &\le\sum_\Gamma\phi(E_\Gamma\cap F_\Gamma)
       \left[m^{(a)}_{D_\Gamma,\Gamma+;A+}(z)
       -m^{(a)}_{D_\Gamma,\Gamma+;A\mathrm{free}}(z)\right]\\
 &\qquad+\phi(G^c)m^{(a)}_{V,+}(z).
 \end{aligned}
\]

To remove the field from the difference in brackets, keep $\Gamma$ pinned
to $+1$ and add a field $\lambda\ge0$ at each site of $A$. Write
$m_{f,\lambda}(z)$ for the resulting rescaled mean and
$m_{0,\lambda}(z)$ for the same mean with the original site fields set to
zero. For $f\ge0$ and $\lambda\ge0$, GHS gives
\[
 \partial_\lambda m_{f,\lambda}(z)
 =c_{\rm lat}^{-1}a^{-1/8}\sum_{x\in A}
      \Cov_{f,\lambda}(\sigma_{z/a},\sigma_{x/a})
 \le \partial_\lambda m_{0,\lambda}(z).
\]

At $\lambda=0$ the sites of $A$ are unpinned, and as $\lambda\to\infty$
they become pinned to $+1$. Thus
\[
 m_{f,0}(z)=m^{(a)}_{D_\Gamma,\Gamma+;A\mathrm{free}}(z),\qquad
 \lim_{\lambda\to\infty}m_{f,\lambda}(z)=m^{(a)}_{D_\Gamma,\Gamma+;A+}(z).
\]
Setting $f=0$ identifies the corresponding endpoints for $m_{0,\lambda}$, and integrating the derivative inequality
over $[0,\infty)$ yields
\[
 \begin{aligned}
 &m^{(a)}_{D_\Gamma,\Gamma+;A+}(z)-m^{(a)}_{D_\Gamma,\Gamma+;A\mathrm{free}}(z)\\
 &\quad\le m^{(a,0)}_{D_\Gamma,\Gamma+;A+}(z)-m^{(a,0)}_{D_\Gamma,\Gamma+;A\mathrm{free}}(z).
 \end{aligned}
\]
The zero-field difference is nonnegative by GKS. Bounding it by its
supremum over $\Gamma$ and using $\phi(G)\le1$ proves \eqref{sp:loss}.

\noindent\textbf{(ii) The critical boundary contribution.}
To bound the supremum in \eqref{sp:loss} uniformly in $\Gamma$, compare each
$D_\Gamma$ with the fixed domain $V$ in
Figure~\ref{fig:interface_comparison}(a). Let $S$ denote the lower boundary
$v=\gamma(u)-3w$ of $V$ and $A_0$ the union of its other three sides.
For each column $i$ of $V^a$, let $b_i$ be the height of its lowest site.
The lower staircase includes the vertical parts of each step. Thus
\[
 S_a=\{x\in V^a: |x-(ai,y)|=a\text{ for some column }i
                    \text{ and }y\in a\Z,\ y<b_i\},\qquad
 A_{0,a}=\partial_{\rm in}V^a\setminus S_a .
\]
For $J\subset V^a$, let
$M_a(J;z)$ be the rescaled zero-field mean on $V^a$ with precisely the sites
in $J$ pinned to $+1$. Since $\Gamma$ separates $z$ from $S_a$ and
$A=(A_{0,a}\cap D_\Gamma^a)\setminus\Gamma$, the domain Markov property gives
\[
 \begin{aligned}
 m^{(a,0)}_{D_\Gamma,\Gamma+;A+}(z)
   &= M_a(S_a\cup\Gamma\cup A_{0,a};z),\\
 m^{(a,0)}_{D_\Gamma,\Gamma+;A\mathrm{free}}(z)
   &= M_a(S_a\cup\Gamma;z).
 \end{aligned}
\]
Keep $S_a$ pinned and increase the field on $A_{0,a}$ from
zero to infinity. The derivative of the mean at $z$ is no larger with $\Gamma$ pinned,
by GHS (sites already pinned have zero covariance). Subtracting the two identities
and integrating as in part~\textup{(i)} yields
\begin{equation}\label{sp:fixed_domain_boundary_comparison}
 m^{(a,0)}_{D_\Gamma,\Gamma+;A+}(z)-m^{(a,0)}_{D_\Gamma,\Gamma+;A\mathrm{free}}(z)
 \le M_a(S_a\cup A_{0,a};z)-M_a(S_a;z).
\end{equation}

We now bound the two means on the right of
\eqref{sp:fixed_domain_boundary_comparison} by means with spins pinned
just outside the lattice domain, as in \citet[Section~2.1]{CHIprimary}.

For the inner domain $V_{\rm in}^a$, discard the two extreme columns
and the top row of $V^a$. For the outer domain $V_{\rm out}^a$, keep all
columns and the original top row. In each case, group consecutive columns
in pairs, using three for the last group if needed.

Within a group $J$, retain all rows from the top down to the height
\[
 b_J^{\rm in}=\max_{i\in J}b_i+4a,\qquad
 b_J^{\rm out}=\min_{i\in J}b_i-a .
\]
Since $|b_{i+1}-b_i|\le3a$ by the slope bound, every site of $V_{\rm in}^a$ has
all four neighbors in $V^a$, and in particular
\[
 V_{\rm in}^a\subset V^a\setminus\partial_{\rm in}V^a,\qquad
 V^a\subset V_{\rm out}^a .
\]
Let $m_{\rm in}^{(a)}$ be the rescaled zero-field mean on $V_{\rm in}^a$ with
all exterior neighbors pinned to $+1$. Pinning these same neighbors under the
plus law on $V^a$, we obtain from GKS and the domain Markov property that
\[
 M_a(S_a\cup A_{0,a};z)\le m_{\rm in}^{(a)}(z).
\]

On $V_{\rm out}^a$, pin to $+1$ only the exterior neighbors below the staircase
(namely, in each group $J$, the sites $(ai,y)$ with $i\in J$ and
$y<b_J^{\rm out}$ adjacent to $V_{\rm out}^a$), leave the remaining sides free,
and denote the resulting rescaled zero-field mean by $m_{\rm out}^{(a)}$.
Every bond from $V^a$ to an added site or a pinned exterior neighbor meets
$S_a$, so by the domain Markov property pinning $S_a$ to $+1$ yields the mean
$M_a(S_a;z)$, and GKS gives
\[
 m_{\rm out}^{(a)}(z)\le M_a(S_a;z).
\]

We check the boundary conditions needed for convergence. In each domain
the columns are vertical intervals with a common top row, so the dual
boundary is a simple loop. Grouping the columns ensures that every edge
of the complement belongs to a lattice square in the complement.

For a horizontal edge above the top row, use the square one row
above it. Below the staircase use the square one row below it.
For a vertical edge, use the next column in the same group or,
beyond the extreme columns, the next column outwards.

Since both staircases track $S$ within $O(a)$, including its endpoints, both
domains converge to $V$ in the Carath\'eodory sense together with their
prescribed boundary arcs. By
\citet[Section~2.1, Definition~3.1 and Theorem~1.3]{CHIprimary}, uniformly for
$z\in\overline U\cap a\Z^2$, the limiting means in $V$ satisfy
\[
 m_{\rm in}^{(a)}(z)\longrightarrow m^0_{V,+}(z),\qquad
 m_{\rm out}^{(a)}(z)\longrightarrow m^0_{V,S+;A_0\mathrm{free}}(z).
\]

It remains to estimate the loss when $A_0$ changes from plus to free.
Write $\omega_V(z,A_0)$ for the harmonic measure of $A_0$ in $V$ seen from $z$.
Map $V$ conformally onto the upper half-plane with $z\mapsto i$
and $A_0$ sent to $[-t,t]$. Integrating the Poisson kernel shows that
\[
 \omega_V(z,A_0)=\int_{-t}^t\frac{1}{\pi(1+x^2)}\dd x
                =\frac2\pi\arctan t.
\]
For the free endpoints $-t,t$ and spin at $i$, the cross-ratio
and its fourth root continued from $1$ at $t=0$ are
\[
 \chi=\left(\frac{t+i}{t-i}\right)^2=e^{-4i\arctan t},
 \qquad \chi^{1/4}=e^{-i\arctan t}.
\]
Dividing the one-spin formula of \citet[Theorem~7.1, Eq.~(7.3)]{CHIprimary}
by its all-plus case cancels the conformal factors and gives
\[
 \left(\frac{m^0_{V,S+;A_0\mathrm{free}}(z)}{m^0_{V,+}(z)}\right)^2
 =\frac{\chi^{1/4}+\chi^{-1/4}}2=\cos(\arctan t).
\]
Taking the positive square root, as in
\citet[Eqs.~(2.28) and~(2.35)]{BE2021}, we obtain
\begin{equation}\label{sp:mixed_ratio}
 \frac{m^0_{V,S+;A_0\mathrm{free}}(z)}{m^0_{V,+}(z)}
 =(1+t^2)^{-1/4}=\sqrt{\cos(\pi\omega_V(z,A_0)/2)}.
\end{equation}
Let $\crad_V(z)$ denote the conformal radius of $V$ at $z$. By conformal
covariance, $m^0_{V,+}(z)\le C\crad_V(z)^{-1/8}$. Applying
$1-\sqrt{\cos x}\le1-\cos x\le x^2/2$ at
$x=\pi\omega_V(z,A_0)/2\in[0,\pi/2]$ in \eqref{sp:mixed_ratio}, we get
\begin{equation}\label{sp:mixed_loss}
 \begin{aligned}
 m^0_{V,+}(z)-m^0_{V,S+;A_0\mathrm{free}}(z)
 &=m^0_{V,+}(z)\bigl(1-\sqrt{\cos(\pi\omega_V(z,A_0)/2)}\bigr)\\
 &\le C\crad_V(z)^{-1/8}\omega_V(z,A_0)^2 .
 \end{aligned}
\end{equation}

For $z=u+iv\in U$, $|u|,|v|\le1$ in any orientation of the unit
square. Taking $w_0\ge3$ and using $\gamma(0)=0$ and
$\|\gamma'\|_\infty\le2$, we have
\[
 2w\le3w-3\le v-\gamma(u)+3w\le3w+3\le4w .
\]
The function $u+iv\mapsto v-\gamma(u)+3w$ vanishes on $S$ and has
Lipschitz constant at most $\sqrt5$. Thus
\[
 \operatorname{dist}(z,S)\ge\frac{2w}{\sqrt5},\qquad
 \operatorname{dist}(z,A_0)\ge R-1 .
\]
In particular $B_{cw}(z)\subset V$, so $\crad_V(z)\ge cw$.

To bound the harmonic measure, rescale $V$ by $R^{-1}$. The rescaled lower
boundary is the graph of
\[
 \widetilde\gamma(x)=R^{-1}\gamma(Rx)-3w/R,\qquad
 \|\widetilde\gamma'\|_\infty\le2,\qquad
 \|\widetilde\gamma''\|_\infty\le\delta_0.
\]
The vertical segment from $S$ to $z$ stays at distance at least $1/2$
from $A_0$ in the rescaled coordinates. Since $\omega_V(\cdot,A_0)$
vanishes on $S$ and is bounded by $1$, the boundary gradient estimate
on this uniformly $C^{1,1}$ part of the rescaled domain gives
$|\nabla\omega_V(\cdot,A_0)|\le C/R$ along the original segment.
Integrating over this segment of length at most $4w$, we obtain
\begin{equation}\label{sp:band_harmonic_comparison}
 \begin{aligned}
 \crad_V(z)&\ge cw,\qquad z=u+iv\in U,\\
 \omega_V(z,A_0)
 &=\int_{\gamma(u)-3w}^v \partial_y\omega_V(u+iy,A_0)\dd y\\
 &\le\frac C R\,(v-\gamma(u)+3w)\le \frac{Cw}{R}.
 \end{aligned}
\end{equation}
Substituting \eqref{sp:band_harmonic_comparison} into \eqref{sp:mixed_loss}
and using \eqref{sp:fixed_domain_boundary_comparison}, we obtain
\begin{equation}\label{sp:critical_boundary_loss}
 \begin{aligned}
 &\limsup_{a\downarrow0}\sup_{\Gamma,\ z\in U\cap a\Z^2}
 \left[m^{(a,0)}_{D_\Gamma,\Gamma+;A+}(z)
       -m^{(a,0)}_{D_\Gamma,\Gamma+;A\mathrm{free}}(z)\right]\\
 &\qquad\le\sup_{z\in U}
 [m^0_{V,+}(z)-m^0_{V,S+;A_0\mathrm{free}}(z)]
 \le Cw^{-1/8}(w/R)^2=Cw^{15/8}R^{-2}.
 \end{aligned}
\end{equation}

\noindent\textbf{(iii) A crossing that reaches both short sides.}
To estimate $\phi(G^c)$ and prove \eqref{sp:strip_crossing}, we first
construct a crossing of a single rectangle. Given $h_{\rm lat}>0$
and $0<\varepsilon<1$, let $\phi_{\rm block}$ denote the law in
\eqref{sp:strip_crossing} on a $3s_0$-by-$s_0$ rectangle. We seek
$s_0=s_0(\varepsilon,h_{\rm lat})$ such that for all small $a$,
\[
 \phi_{\rm block}(\text{a ghost-vertex path joins the extreme columns})
 \ge1-\varepsilon .
\]
A crossing within one mesh of a short side can miss the last column.
We shift the two outer sides by half a mesh and join the crossings
by a third path.

Let $R_\ell$ be a closed axis-aligned $3\ell$-by-$\ell$ rectangle with a
lattice corner. Translate this corner to the origin and reflect the
coordinate axes as needed so the rectangle extends to the right and up.
Dilation by $1/\ell$ gives $[0,3]\times[0,1]$ at mesh $a/\ell$.
Applying \citet[Lemma~3.7 with $N=1$ and tolerance $\varepsilon/6$]{CJN}
produces $K=K(\varepsilon)$ such
that, for all sufficiently small $a/\ell$, the free zero-field FK law assigns
probability at least $1-\varepsilon/6$ to a chain of physical clusters
$\mathcal C_1,\ldots,\mathcal C_k$ satisfying
\begin{equation}\label{sp:terminal_cluster_chain}
 \begin{gathered}
 k\le K,\qquad
 a^{15/8}\min_j\#\mathcal C_j\ge\ell^{15/8}/K,\qquad
 \operatorname{dist}(\mathcal C_j,\mathcal C_{j+1})=a\quad(j<k),\\
 \operatorname{dist}(\mathcal C_1,\text{left side})\le a,\qquad
 \operatorname{dist}(\mathcal C_k,\text{right side})\le a .
 \end{gathered}
\end{equation}
The endpoint distances are measured from the geometric sides of $R_\ell$.
Erasing loops when a cluster repeats leaves a chain of distinct clusters
satisfying \eqref{sp:terminal_cluster_chain}. Opening physical edges can
only merge clusters. Their sizes can only increase and their endpoint
distances can only decrease. After repeated clusters are removed,
successive clusters are still adjacent.

Thus existence of such a chain is increasing in the physical edges.
By FK monotonicity its probability is at least $1-\varepsilon/6$ also
under the free law $\phi_{\rm free}$ with constant site field
$h_{\rm lat}a^{15/8}$. Whenever a chain exists, choose one by a fixed
ordering using only the physical edges. Conditional on these edges, the
distinct clusters attach to the ghost independently. By
\citet[Lemma~2.4, Eq.~(2.4)]{CJN} and \eqref{sp:terminal_cluster_chain},
\[
 \begin{aligned}
 &\phi_{\rm free}(\text{all chosen clusters attach}\mid\text{physical edges})\\
 &\qquad=\prod_{j=1}^k\tanh\!\left(h_{\rm lat}a^{15/8}\#\mathcal C_j\right)
 \ge\tanh(h_{\rm lat}\ell^{15/8}/K)^K .
 \end{aligned}
\]
Choose $\ell_0$ so that for $\ell\ge\ell_0$,
\[
 \tanh(h_{\rm lat}\ell^{15/8}/K)^K\ge1-\varepsilon/6.
\]
When the clusters attach, joining nearest vertices across
each gap produces a ghost-vertex path with the stated endpoint distances,
whose ghost connections use only physical edges in $R_\ell$ and incident
ghost edges. Under the free law such a path occurs with probability at least
$(1-\varepsilon/6)^2\ge1-\varepsilon/3$. Because the existence of a path with
these internal connections is increasing in the edges, boundary and field
monotonicity extend this lower bound to every induced FK boundary partition
and all site fields $h_i\ge h_{\rm lat}a^{15/8}$.

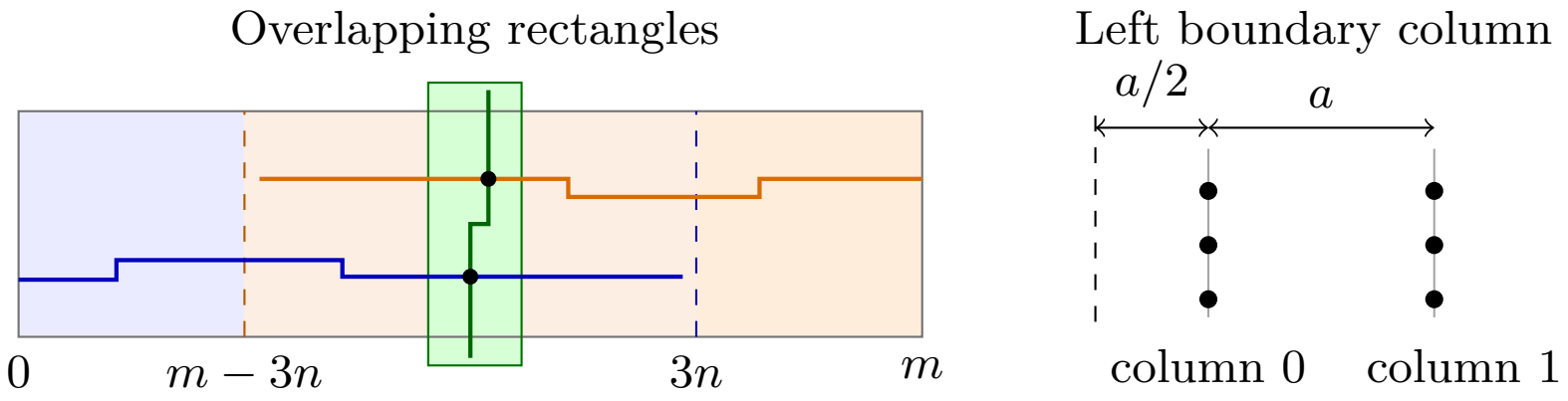
\begin{figure}[htbp]
 \centering
 {%
\begin{tikzpicture}[x=1cm,y=1cm,font=\footnotesize]
  \fill[blue!8] (0,.35) rectangle (4.5,1.85);
  \fill[orange!14] (1.5,.35) rectangle (6,1.85);
  \fill[blue!9!orange!12] (1.5,.35) rectangle (4.5,1.85);
  \fill[green!16] (2.72,.16) rectangle (3.34,2.04);
  \draw[black!55] (0,.35) rectangle (6,1.85);
  \draw[orange!70!black,dashed] (1.5,.35)--(1.5,1.85);
  \draw[blue!65!black,dashed] (4.5,.35)--(4.5,1.85);
  \draw[green!45!black] (2.72,.16) rectangle (3.34,2.04);
  \draw[blue!75!black,thick] (0,.73)--(.65,.73)--(.65,.86)
     --(2.15,.86)--(2.15,.75)--(4.41,.75);
  \draw[orange!85!black,thick] (1.6,1.4)--(3.65,1.4)--(3.65,1.28)
     --(4.92,1.28)--(4.92,1.4)--(6,1.4);
  \draw[green!40!black,thick] (3,.21)--(3,1.1)--(3.12,1.1)--(3.12,1.99);
  \fill (3,.75) circle (1.5pt);
  \fill (3.12,1.4) circle (1.5pt);
  \node[below] at (0,.35) {$0$};
  \node[below] at (1.5,.35) {$m-3n$};
  \node[below] at (4.5,.35) {$3n$};
  \node[below] at (6,.35) {$m$};
  \node[above] at (3.03,2.1) {Overlapping rectangles};
  \begin{scope}[shift={(7.15,0)}]
    \node[above] at (1.45,2.1) {Left boundary column};
    \draw[dashed] (0,.45)--(0,1.90);
    \foreach \x in {.75,2.25} {
      \draw[black!35] (\x,.48)--(\x,1.6);
      \foreach \y in {.60,.96,1.32} \fill (\x,\y) circle (1.7pt);
    }
    \draw[<->] (0,1.74)--node[above] {$a/2$} (.75,1.74);
    \draw[<->] (.75,1.74)--node[above] {$a$} (2.25,1.74);
    \node[below] at (.75,.40) {column \(0\)};
    \node[below] at (2.45,.40) {column \(1\)};
  \end{scope}
\end{tikzpicture} %
 }
 \caption{The dots mark where the vertical path meets the two horizontal
 paths. The detail on the right shows the half-mesh offset at column $0$.}
 \label{fig:terminal_crossing}
\end{figure}

We now place two horizontal rectangles so that the one-mesh bound
forces their outer endpoints onto the extreme columns
(Figure~\ref{fig:terminal_crossing}). Fix $s_0>4\ell_0$. In lattice units, label the retained columns of the
$3s_0$-by-$s_0$ block from $0$ to $m$. In each auxiliary rectangle we use
all lattice vertices it contains, the physical edges between them and
their incident ghost edges. The choice
\[
 n=3\lfloor m/12\rfloor=m/4+O(1),\qquad
 \#\{\text{rows in the block}\}=m/3+O(1)
\]
leaves room for rows $-3,\ldots,n+3$ for small $a$.
Take the horizontal rectangles
\[
 [-\tfrac12,3n]\times[0,n+\tfrac16],\qquad
 [m-3n,m+\tfrac12]\times[0,n+\tfrac16].
\]
The inner corners $(3n,0)$ and $(m-3n,0)$ are lattice sites.
For the left rectangle we use the reflected coordinate $3n-x$.
Both rectangles have aspect ratio
$(3n+1/2)/(n+1/6)=3$, and all their lattice vertices lie in the block.

In physical units the distances from columns $m$ and $m-1$ to
the right side are $a/2$ and $3a/2$, respectively. Thus the
one-mesh bound in \eqref{sp:terminal_cluster_chain} forces the outer
endpoints onto the extreme columns. In lattice units,
\[
 x+\tfrac12\le1\ \Longrightarrow\ x=0,\qquad
 m+\tfrac12-x\le1\ \Longrightarrow\ x=m
 \qquad(x\in\{0,\ldots,m\}).
\]
At the inner ends the left path reaches $x\ge3n-1$ and the right path
reaches $x\le m-3n+1$. Between them, place a vertical aspect-ratio-$3$
rectangle
\[
 [x_-,x_+]\times[-3,n+3],\qquad
 m-3n+2\le x_-<x_+\le3n-2,\qquad
 x_+-x_-=\frac{n+6}{3}.
\]
Integer columns $x_\pm$ exist because
$3$ divides $n$ and $(n+6)/3=m/12+O(1)$ fits in the available width
$6n-m-4=m/2+O(1)$.

Since $[x_-,x_+]\subset[m-3n+2,3n-2]$, each horizontal path has a left-to-right
crossing of $[x_-,x_+]\times[0,n]$. The vertical path reaches $y\le-2$
and $y\ge n+2$, so it crosses the same rectangle from bottom to top.
It therefore meets each horizontal crossing at a lattice vertex.

In physical units the widths tend to $3s_0/4$ for the horizontal rectangles
and $s_0/4$ for the vertical one. Both limits exceed $\ell_0$.
For each rectangle, conditioning on the exterior edges induces a boundary
partition, so the probability of failure is at most $\varepsilon/3$
even after conditioning. By a union bound, all three paths exist with
probability at least $1-\varepsilon$. Joining them and erasing loops
yields
\begin{equation}\label{sp:ghost_block_bound}
 \phi_{\rm block}(\text{a ghost-vertex crossing of the }3s_0\text{-by-}s_0
           \text{ rectangle})\ge1-\varepsilon ,
\end{equation}
with all ghost connections confined to the block, uniformly in the induced
partition, translations, quarter-turns, and bounded mesh rounding.

\noindent\textbf{(iv) The probability of a failed crossing.}
We show that failure of a crossing forces a long chain of blocks
in which the crossings from part~\textup{(iii)} fail to form a circuit
or a crosscut. Take a lattice rectangle with the same extreme columns as
$V^a$. Let its bottom and top rows lie below and above $\mathcal B$,
respectively. Because $v-\gamma(u)$
varies by at most $3a$ across a cell, for $3a<w$ every site of this rectangle
in $\mathcal B$ belongs to $V^a$.

Mark precisely the sites of $\mathcal B\cap V^a$ connected to $\mathfrak g$.
On $G^c$ there is no marked left-to-right nearest-neighbor crossing of the
rectangle, so planar site duality produces an unmarked bottom-to-top star path
with successive vertices $u_j+iv_j$, each step of which satisfies
\[
 \max\{|\Delta u|,|\Delta v|\}=a,\qquad
 |\Delta(v-\gamma(u))|\le|\Delta v|+2|\Delta u|\le3a .
\]
Let $j_+$ be the first index at which the path rises above the band, and $j_-$
the last index before $j_+$ at which it lies below the band. Thus
\[
 \begin{aligned}
 j_+&=\min\{j:v_j-\gamma(u_j)>-w\},\\
 j_-&=\max\{j<j_+:v_j-\gamma(u_j)<-2w\}.
 \end{aligned}
\]
Because a single step changes $v-\gamma(u)$ by at most $3a<w$, it cannot span
the band. Hence $j_+\ge j_-+2$, and the intervening path satisfies
\[
 \pi^*=(u_j+iv_j)_{j_-<j<j_+}\subset\mathcal B\cap V^a .
\]
Every vertex of $\pi^*$ is unmarked and hence disconnected from $\mathfrak g$,
and applying the step bound from $j_-$ to $j_-+1$ and from $j_+-1$ to $j_+$
yields the endpoint height bounds
\[
 \begin{aligned}
 -2w&\le v_{j_-+1}-\gamma(u_{j_-+1})\le-2w+3a,\\
 -w-3a&\le v_{j_+-1}-\gamma(u_{j_+-1})\le-w .
 \end{aligned}
\]

Let $s=4s_0$, with $s_0$ chosen below. Divide $[-R,R]$ into columns
of widths in $[s,2s]$, and subdivide the resulting strip into horizontal
rows of height $s$. We call the resulting rectangles \emph{blocks}.
Two blocks are star neighbors if they share a side or corner.
The \emph{support} of a block consists of its $3\times3$ neighborhood,
trimmed to two columns at either end. We use only lattice sites between
the two extreme columns of $V^a$, inclusive.

An interior block $Q$ is \emph{good} if its support contains a ghost-vertex
circuit surrounding $Q$, while in an end column we require a three-sided
ghost-vertex crosscut that, together with the boundary column, encloses the
sites of $Q$ (Figure~\ref{fig:appendix_magnetic_blocks}(a,b)).
In both cases all ghost connections must use only the support and
its incident ghost edges. We call all other blocks \emph{bad}. Thus
\[
 \{Q\text{ is good}\}\in
 \sigma(\text{physical edges in the support of }Q\text{ and its incident ghost edges}).
\]

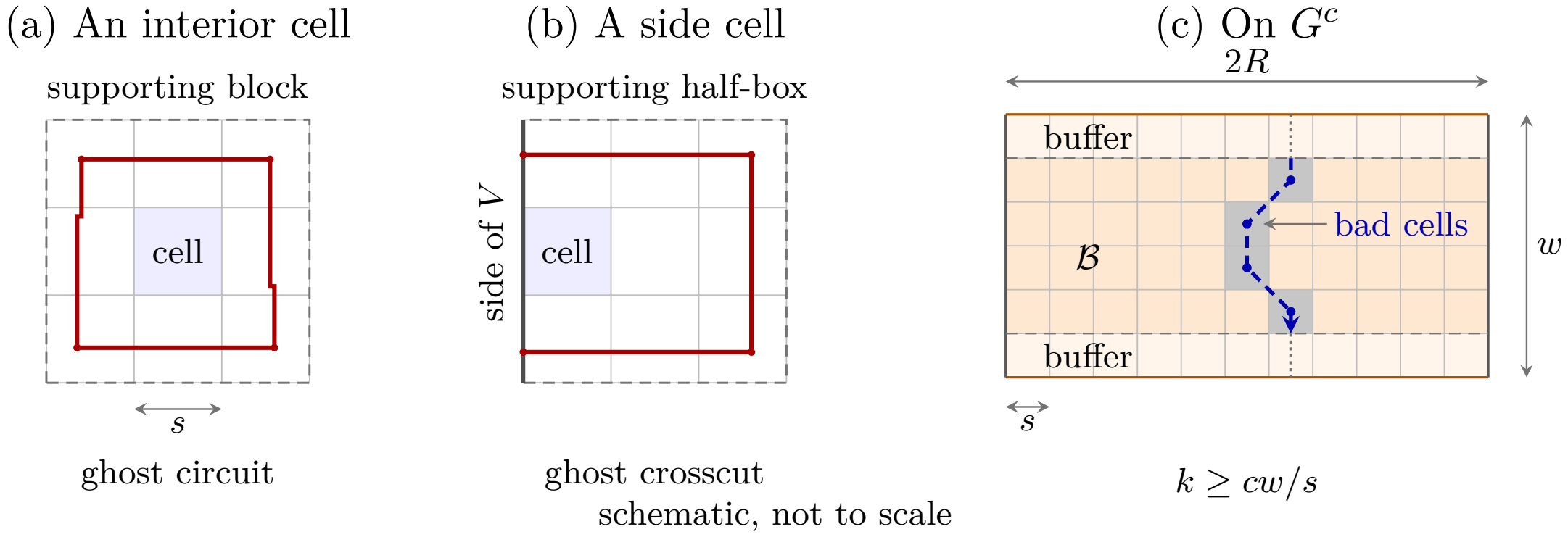
\begin{figure}[htbp]
 \centering
 {%
\begin{tikzpicture}[
  x=1cm,y=1cm,font=\small,>=stealth,
  gridline/.style={draw=black!25,line width=.35pt},
  support/.style={draw=black!55,densely dashed,line width=.55pt},
  ghostpath/.style={draw=red!65!black,line width=1.15pt},
  badpath/.style={draw=blue!70!black,densely dashed,line width=1pt},
  guide/.style={draw=black!55,line width=.45pt},
  panel/.style={font=\normalsize},
  smalllabel/.style={font=\footnotesize,inner sep=1pt}
]
\path[use as bounding box] (0,-1.25) rectangle (15,3.65);

\begin{scope}[shift={(.85,.1)},scale=.8]
  \path[fill=blue!7] (1,1) rectangle (2,2);
  \draw[step=1,gridline] (0,0) grid (3,3);
  \draw[support] (0,0) rectangle (3,3);
  \draw[ghostpath]
    (.35,.4)--(2.6,.4)--(2.6,1.1)--(2.55,1.1)
    --(2.55,2.55)--(.4,2.55)--(.4,1.9)--(.35,1.9)--cycle;
  \foreach \x/\y in {.35/.4,2.6/.4,2.55/2.55,.4/2.55}
    \fill[red!65!black] (\x,\y) circle (1.2pt);
  \node[smalllabel] at (1.5,1.5) {cell};
  \node[smalllabel,anchor=south] at (1.5,3.12) {supporting block};
  \draw[guide,<->] (1,-.3)--(2,-.3);
  \node[smalllabel,anchor=north] at (1.5,-.35) {$s$};
  \node[smalllabel,anchor=north] at (1.5,-.82) {ghost circuit};
\end{scope}
\node[panel] at (2.05,3.35) {(a) An interior cell};

\begin{scope}[shift={(5.2,.1)},scale=.8]
  \path[fill=blue!7] (0,1) rectangle (1,2);
  \draw[step=1,gridline] (0,0) grid (3,3);
  \draw[support] (0,0) rectangle (3,3);
  \draw[black!70,line width=1pt] (0,0)--(0,3);
  \draw[ghostpath] (0,.35)--(2.6,.35)--(2.6,2.6)--(0,2.6);
  \foreach \x/\y in {0/.35,2.6/.35,2.6/2.6,0/2.6}
    \fill[red!65!black] (\x,\y) circle (1.2pt);
  \node[smalllabel] at (.5,1.5) {cell};
  \node[smalllabel,rotate=90,anchor=south] at (-.18,1.5)
    {side of $V$};
  \node[smalllabel,anchor=south] at (1.5,3.12) {supporting half-box};
  \node[smalllabel,anchor=north] at (1.5,-.82) {ghost crosscut};
\end{scope}
\node[panel] at (6.4,3.35) {(b) A side cell};

\begin{scope}[shift={(9.6,.15)}]
  \path[fill=orange!18] (0,0) rectangle (4.4,2.4);
  \path[fill=orange!8] (0,0) rectangle (4.4,.4);
  \path[fill=orange!8] (0,2) rectangle (4.4,2.4);
  \foreach \x/\y in {2.4/1.6,2/1.2,2/.8,2.4/.4}
    \path[fill=gray!45] (\x,\y) rectangle +(.4,.4);
  \draw[step=.4,gridline] (0,0) grid (4.4,2.4);
  \draw[black!65,line width=.65pt] (0,0)--(0,2.4) (4.4,0)--(4.4,2.4);
  \draw[orange!65!black,line width=.6pt] (0,0)--(4.4,0)
    (0,2.4)--(4.4,2.4);
  \draw[guide,densely dashed] (0,.4)--(4.4,.4) (0,2)--(4.4,2);
  \draw[black!55,densely dotted,line width=.8pt]
    (2.6,2.4)--(2.6,2) (2.6,.4)--(2.6,0);
  \draw[badpath,->] (2.6,2)--(2.6,1.8)--(2.2,1.4)
    --(2.2,1)--(2.6,.6)--(2.6,.4);
  \foreach \x/\y in {2.6/1.8,2.2/1.4,2.2/1,2.6/.6}
    \fill[blue!70!black] (\x,\y) circle (1.2pt);
  \node[smalllabel] at (.75,1.1) {$\mathcal B$};
  \node[smalllabel] at (.75,.2) {buffer};
  \node[smalllabel] at (.75,2.2) {buffer};
  \node[smalllabel,anchor=west,text=blue!70!black] at (2.95,1.4)
    {bad cells};
  \draw[guide,->] (2.93,1.4)--(2.35,1.4);
  \draw[guide,<->] (0,2.7)--(4.4,2.7);
  \node[smalllabel,anchor=south] at (2.2,2.74) {$2R$};
  \draw[guide,<->] (4.75,0)--(4.75,2.4);
  \node[smalllabel,anchor=west] at (4.8,1.2) {$w$};
  \draw[guide,<->] (0,-.27)--(.4,-.27);
  \node[smalllabel,anchor=north] at (.2,-.31) {$s$};
  \node[smalllabel,anchor=north] at (2.2,-.77) {$k\ge cw/s$};
\end{scope}
\node[panel] at (11.8,3.35) {(c) On $G^c$};

\node[smalllabel] at (7.5,-1.12) {schematic, not to scale};
\end{tikzpicture} %
 }
 \caption{The block construction in the magnetic band.
 (a) A ghost-vertex circuit surrounds an interior block.
 (b) A ghost-vertex crosscut separates a side block from the other
 sides of its support.
 (c) On $G^c$, removing the two end buffers leaves a star-connected
 path of bad blocks, with $k\ge c_1w/s$.
 Red curves join ghost-connected vertices. Consecutive physical
 edges need not be open.}
 \label{fig:appendix_magnetic_blocks}
\end{figure}

To construct the circuit or crosscut, we use a bounded number of
rectangles as in \eqref{sp:ghost_block_bound}. In units of $s_0$,
$Q$ has height $4$ and width between $4$ and $8$. Place strips of width
$1$ at distance $2$ from its sides, extending them across the corner
squares where adjacent strips meet.

At an end column, omit the outer
vertical strip and run the horizontal strips up to the boundary column.
When rounding to the lattice, we use the same grid line for each
shared coordinate and the extreme columns at the two ends.

Cover each strip by $3$-by-$1$ rectangles along its length, with successive
overlaps of length at least $1$. Join successive crossings by a transverse
crossing of a $3$-by-$1$ rectangle centered across the overlap. Each rectangle extends at most $4$ units beyond $Q$ and fits in its support.

At a corner the perpendicular crossings meet in the common unit
square. For an interior block they form a circuit. At an end column,
\eqref{sp:ghost_block_bound} takes both horizontal crossings to the
boundary column. Follow the joined path from the upper arm to the
lower one. Keep the portion from its last boundary visit on the
upper arm to its first boundary visit on the lower arm. Erasing loops
gives a simple crosscut. The number $N$ of rectangles is bounded
uniformly because the strip lengths are bounded.

Color the blocks by their row and column indices modulo $4$.
Two distinct blocks of the same color are at least four rows or four
columns apart, so their supports share no physical or ghost edges.
With $K_0=16$ colors, choose the parameters so that
\[
 8\varepsilon^{1/K_0}<\frac12,\qquad
 s_0=s_0\bigl(\varepsilon/N,c_{\rm lat}^{-1}h_0\bigr),\qquad s=4s_0.
\]

When the lattice cells of all sites in a support lie inside $\mathcal B$,
each site field is at least $c_{\rm lat}^{-1}h_0a^{15/8}$.
Fix the configuration $\xi$ outside that support. For each rectangle
in the construction, condition further on all edges outside the
rectangle. By \eqref{sp:ghost_block_bound}, its conditional probability
of failure is at most $\varepsilon/N$ for every induced partition.
Averaging over the extra edges and summing over the rectangles yields
\[
 \phi(Q\text{ is bad}\mid\xi)\le N(\varepsilon/N)=\varepsilon.
\]

We next locate a chain of bad blocks along $\pi^*$ for which this
estimate applies. Since $\|\gamma'\|_\infty\le2$, any two points $u+iv,u'+iv'$ in
the support of one block and its incident $a\times a$ lattice cells satisfy
\[
 |(v-\gamma(u))-(v'-\gamma(u'))|
 \le|v-v'|+2|u-u'|\le Cs.
\]
Choose $C_1>C$ and set $w_0:=10C_1s$. For $w\ge w_0$, the buffered sub-band
\[
 -2w+C_1s\le v-\gamma(u)\le-w-C_1s
\]
is nonempty of vertical width $w-2C_1s\ge\tfrac45 w$, and every block meeting
it has its entire support (together with all incident lattice cells) contained
in $\mathcal B$. Join consecutive vertices of $\pi^*$ by straight segments,
with one step per unit of time. By the endpoint bounds and continuity of
$v(t)-\gamma(u(t))$, for small $a$ we may set
\[
 \begin{aligned}
 t_+&=\min\{t:v(t)-\gamma(u(t))=-w-C_1s\},\\
 t_-&=\max\{t<t_+:v(t)-\gamma(u(t))=-2w+C_1s\}.
 \end{aligned}
\]
The segment $\pi^*([t_-,t_+])$ lies in the buffered sub-band. Select the
blocks containing the successive vertices
\[
 \pi^*(j),\qquad \lfloor t_-\rfloor\le j\le\lceil t_+\rceil ,
\]
assigning any vertex on a block boundary to one incident block.
Rounding each endpoint changes $v-\gamma(u)$ by at most $3a$, so for
$6a<(C_1-C)s$ the height $v-\gamma(u)$ throughout each selected support
and its incident cells lies strictly between $-2w+3a$ and $-w-3a$.
In particular, the supports lie in $\mathcal B$ and contain neither
endpoint of $\pi^*$.

If a selected block were good, $\pi^*$ would have to cross its circuit
or three-sided crosscut. Even a diagonal star step can meet such a
nearest-neighbor path only at a lattice vertex. That vertex would be
connected to $\mathfrak g$, contradicting the choice of $\pi^*$.
Thus every selected block is bad.

For $a<s$, consecutive vertices select equal or star-neighboring blocks, so
erasing repetitions and loops leaves a chain of $k$ distinct bad blocks. Since
$v-\gamma(u)$ varies by at most $C_2s$ between neighboring blocks, comparing the
first and last vertices gives
\[
 k C_2s\ge w-2C_1s-6a,\qquad
 k\ge c_1w/s \quad(w\ge10C_1s,\ a\text{ sufficiently small}).
\]
Now fix any candidate chain $Q_1,\ldots,Q_k$ of distinct blocks satisfying
the support restrictions above. Let $J$ index a most frequent color in the chain, so
$|J|\ge k/K_0$. For $j\in J$, the bad-block events for $J\setminus\{j\}$ are
measurable outside the support of $Q_j$. Conditioning on those exterior
edges one block at a time gives
\[
 \phi\Bigl(\bigcap_{i=1}^k\{Q_i\text{ is bad}\}\Bigr)
 \le\phi\Bigl(\bigcap_{j\in J}\{Q_j\text{ is bad}\}\Bigr)
 \le\varepsilon^{|J|}\le\varepsilon^{k/K_0}.
\]
The first selected vertex lies within vertical distance $3a$ of the lower
buffer edge. That edge varies by at most $4s$ across a column, so there
are at most $CR/s$ starting blocks and $8^k$ chains from each. Taking the
union bound and using $8\varepsilon^{1/K_0}<1/2$, we obtain
\begin{equation}\label{sp:band_failure_bound}
 \limsup_{a\downarrow0}\phi(G^c)
 \le\frac{CR}{s}\sum_{k\ge c_1w/s}
       \bigl(8\varepsilon^{1/K_0}\bigr)^k
 \le\frac{2CR}{s}\,2^{-c_1w/s}
 \le CR e^{-cw}.
\end{equation}
For a straight $\ell$-by-$w$ rectangle with site fields at least
$h_{\rm lat}a^{15/8}$, take
$s_0=s_0(\varepsilon/N,h_{\rm lat})$ and place the end crosscuts on
its two short sides. Mark only vertices connected to $\mathfrak g$
within the rectangle and through its incident ghost edges.
If the horizontal crossing fails, take the full unmarked star path
$\pi^*$ between the bottom and top rows. With the lower side at $-2w$,
the upper side at $-w$ and bounded rounding in lattice units, its
endpoint heights satisfy
\[
 v_{\rm first}=-2w+O(a),\qquad v_{\rm last}=-w+O(a).
\]
Removing the same end buffers leaves at least $c_1w/s$ bad blocks.
There are at most $C\ell/s$ possible starting blocks. By the uniform
bound over boundary partitions in \eqref{sp:ghost_block_bound},
the sum in \eqref{sp:band_failure_bound} becomes
\[
 \phi_{\rm rect}(\text{no crossing})\le
 \frac{C\ell}{s}\sum_{k\ge c_1w/s}(8\varepsilon^{1/K_0})^k
 \le C\ell e^{-cw},
\]
which proves \eqref{sp:strip_crossing}.

\noindent\textbf{(v) Completing the field comparison.}
For bounded, compactly supported $f,g$, take $z_a\in U\cap a\Z^2$
with $z_a\to z\in U$. Pinning the exterior neighbors of a unit square
centered at $z_a$ and applying \eqref{sp:lattice_local_calculation} with
field bound $h_1$ gives $m^{(a)}_{V,+}(z_a)\le C$. By
\eqref{sp:band_mean_squeeze} and \eqref{sp:lattice_mean_limit},
\[
 |\mu_f(z)-\mu_g(z)|
 \le \limsup_{a\downarrow0}
    \bigl[m^{(a)}_{V,+}(z_a)-m^{(a)}_{V,\mathrm{free}}(z_a)\bigr].
\]
Substituting the uniform bound on $m^{(a)}_{V,+}$ and the estimates
\eqref{sp:critical_boundary_loss} and \eqref{sp:band_failure_bound}
into \eqref{sp:loss}, we obtain
\[
 |\mu_f(z)-\mu_g(z)|
 \le Cw^{15/8}R^{-2}
       +C\limsup_{a\downarrow0}\phi(G^c)
 \le Cw^{15/8}R^{-2}+CR e^{-cw}.
\]

For general $f,g\ge0$, take $n\ge h_0$ large enough that
$\overline V\subset B_n$ and set
\[
 f_n=(f\wedge n)\1_{B_n},\qquad g_n=(g\wedge n)\1_{B_n}.
\]
The two fields still agree on $V$, are at least $h_0$ on $\mathcal B$
and at most $h_1$ near $U$. Applying the bound to $f_n,g_n$ and letting
$n\to\infty$ by \eqref{sp:pointwise_source_exhaustion} proves
\eqref{sp:curved_bound}. Integration over $E\subset U$ gives the
claimed integral estimate.
\end{proof}

\subsection{Proofs of Lemmas~\ref{aux:boundary_localization} and~\ref{geo:tangent_localization}}
\label{app:boundary_localization}
We use Lemma~\ref{aux:magnetic_band_general} with $h_0=h_1=1$, first
with a flat band along a polygonal side and then with a curved band
near a smooth boundary. Write $c_b$ for the exponential decay
constant in \eqref{sp:curved_bound} and retain $w_0$ from the lemma.
Choose $C_1$ so that $c_bC_1\ge3$. For $w=C_1\log R$ and large $R$ we
have $w_0\le w\le R/20$ and $Re^{-c_bw}=R^{1-c_bC_1}\le R^{-2}$. Thus
the two terms in \eqref{sp:curved_bound} satisfy
\begin{equation}\label{sp:localization_scale_bound}
 w=C_1\log R,\qquad
 w^{15/8}R^{-2}+Re^{-c_bw}
 \le CR^{-2}(\log R)^{15/8},\qquad R\text{ sufficiently large}.
\end{equation}

\noindent\textbf{Proof of Lemma~\ref{aux:boundary_localization}.}
Recall the supporting half-plane $H_e$ and inward distance $r_e$ from
\eqref{pg:side_profile}. Fix $z\in L\Omega$ whose orthogonal projection
$z_0$ onto the line along $Le$ lies on $Le$ at distance $s$ from
its nearer endpoint, and set $r=r_e(z)$, as in
Figure~\ref{fig:polygon_side_coordinates}.

We first find a disk about $z$ in which $L\Omega$ agrees with $H_e$.
If $Le'$ meets $Le$ at $P$ with interior angle $\theta_j$, the
distance from $z_0$ to the line through $Le'$ is $|z_0-P|\sin\theta_j$.
Nonadjacent closed sides of $\Omega$ have positive separation.
Since $|z_0-P|\ge s$ and $2s\le L|e|$, we obtain
\[
 \operatorname{dist}(z_0,Le')\ge
 \begin{cases}
 s\min_j\sin\theta_j,& e'\text{ adjacent to }e,\\
 c_\Omega L\ge 2c_\Omega s/|e|,& e'\text{ nonadjacent to }e.
 \end{cases}
\]
Hence we may choose $0<c_0\le1$, depending only on $\Omega$, so that
every other side lies at distance at least $11c_0s$ from $z_0$.
Take $c=c_0$ in the lemma and $R=c_0s$. If $r\le R$, then
\[
 \operatorname{dist}\bigl(z,\partial(L\Omega)\setminus Le\bigr)
 \ge11c_0s-r\ge10R.
\]

In particular, $L\Omega\cap B_{5R}(z)=H_e\cap B_{5R}(z)$.
By translation and rotation covariance we may move $z$ to $0$ and
rotate the outward normal to $+i$. In these coordinates
$H_e=\{u+iv:v<r\}$.

Take $\gamma=0$ and choose $w$ by \eqref{sp:localization_scale_bound}.
For large $s$, $\overline V\subset B_{5R}$, and the whole band
$\mathcal B$ lies below $v=r$ since $v\le-w$ there. Thus
\[
 \begin{gathered}
 R\ge20w\ge20w_0,\qquad
 V=\{-R<u<R,\ -3w<v<4R\}\subset B_{5R},\\
 \left.\1_{L\Omega}\right|_V=\left.\1_{H_e}\right|_V,\qquad
 \mathcal B=\{-R\le u\le R,\ -2w\le v\le-w\}
       \subset L\Omega\cap H_e.
 \end{gathered}
\]
Convexity gives $L\Omega\subset H_e$, so \eqref{sp:domain_order}
determines the sign of the difference. Applying \eqref{sp:curved_bound}
at $0$ and returning to the original coordinates, we find
\[
 0\le\mu_{H_e}(z)-\mu_{L\Omega}(z)
 \le CR^{-2}(\log R)^{15/8}
 \le Cs^{-2}(\log s)^{15/8}
\]
for large $s$. Since $0\le\mu_{H_e}-\mu_{L\Omega}\le B$ by
\eqref{sp:finite_bulk}, increasing $C$ yields
\[
 0\le\mu_{H_e}(z)-\mu_{L\Omega}(z)
 \le C(1+s)^{-2}(\log(2+s))^{15/8},\qquad s\ge0,
\]
which proves \eqref{sp:tangent_bound}.
\hfill\(\square\)

\noindent\textbf{Proof of Lemma~\ref{geo:tangent_localization}.}
Fix $A>0$ and a boundary point $\zeta(s)$ parametrized by arclength.
Use the tangent-normal coordinates of Section~\ref{proof:curvature_local}
at $L\zeta(s)$, with the inward normal pointing toward $+i$. The
observation point is $ir$, where $0\le r\le A\log L$. For the domains
$D_k$ of \eqref{main:circle_domain}, recall from
\eqref{sm:circle_comparison_scales} and \eqref{sm:circle_comparison_geometry}
that
\[
 R=L^{2/3},\qquad k_\pm=\frac{\kappa(s)}L\pm\frac{C_0R}{L^2}.
\]

The inclusions between $L\Omega$ and the two circle domains in the
first line of \eqref{sm:circle_patch_order} hold inside $B_{4R}$.
To apply \eqref{sp:domain_order} on the whole plane, we use the second line,
\begin{equation}\label{sm:localization_source_order}
 L\Omega\cap D_{k_+}\subset L\Omega
 \subset L\Omega\cup D_{k_-}.
\end{equation}
It suffices to bound the change in the mean at $ir$ for each pair
\[
 (\1_{D_{k_+}},\,\1_{L\Omega\cap D_{k_+}}),\qquad
 (\1_{L\Omega\cup D_{k_-}},\,\1_{D_{k_-}}).
\]
By the last line of \eqref{sm:circle_patch_order}, the two fields in
each pair agree on $B_{4R}$ (Figure~\ref{fig:smooth_curvature}(b)).

We construct a band contained in all three domains. Center the
coordinates $\xi=u+iv$ at $ir$ and orient them so that $+i$ points
outward. Set
\begin{equation}\label{sm:localization_observer_coordinates}
 \xi=ir-z,\qquad
 \gamma(u)=-\frac{\kappa(s)}{2L}u^2,\qquad |u|\le R/10.
\end{equation}
In the original tangent-normal coordinates $z=x+iy$ this means
$x=-u$ and $y=r-v$. Substituting in the graph formulas
\eqref{sm:dilated_boundary_graph} and \eqref{sm:circle_comparison_geometry}
and using $|k_\pm-\kappa(s)/L|=C_0R/L^2$, we find that, on each of
the three graphs with $|u|\le R/10$,
\[
 \begin{aligned}
 |v-r-\gamma(u)|
 &\le C\left(\frac{|u|^3}{L^2}+\frac{Ru^2}{L^2}
                   +\frac{R^2u^2}{L^3}\right)\\
 &\le C\left(\frac{R^3}{L^2}+\frac{R^4}{L^3}\right)=O(1),
 \end{aligned}
\]
where we used $R^3=L^2$. The magnetic regions lie below their
respective graphs. Differentiating
$\gamma$ in \eqref{sm:localization_observer_coordinates} gives
\[
 \|\gamma'\|_\infty+\frac{R}{10}\|\gamma''\|_\infty\le\frac{CR}{L}\longrightarrow0.
\]

Thus the derivative bounds of Lemma~\ref{aux:magnetic_band_general}
hold for large $L$ at horizontal scale $R/10$. Take
$w=C_1\log(R/10)$. Since
\[
 r+w+\|\gamma\|_\infty\le C\bigl(\log L+R^2/L\bigr)=o(R),
\]
every $\xi=u+iv\in \overline V$ satisfies
\[
 |ir-\xi|\le r+|u|+|v|\le\frac{R}{10}+4\cdot\frac{R}{10}+o(R)<4R
\]
for large $L$. Let $C$ bound the three graph errors above. For $w>C$ and
$\xi\in\mathcal B$ we have
\[
 v\le\gamma(u)-w<r+\gamma(u)-C,
\]
so $ir-\xi$ is on the magnetic side of all three graphs. This proves
\begin{equation}\label{sm:localization_band_geometry}
 ir-\overline V\subset B_{4R},\qquad
 ir-\mathcal B\subset L\Omega\cap D_{k_+}\cap D_{k_-}.
\end{equation}
For each of the two pairs, \eqref{sm:circle_patch_order} and
\eqref{sm:localization_band_geometry} show that the fields agree on
$ir-V$ and equal $1$ on $ir-\mathcal B$.
We can therefore apply \eqref{sp:curved_bound} at $\xi=0$. By
\eqref{sp:localization_scale_bound} at scale $R/10$,
\[
 w^{15/8}(R/10)^{-2}+(R/10)e^{-c_bw}
 \le C(R/10)^{-2}(\log(R/10))^{15/8}
 \le CR^{-2}(\log R)^{15/8}.
\]
Returning to $ir$ by translation and rotation covariance and using
\eqref{sp:domain_order} for the signs, we obtain
\begin{equation}\label{sm:circle_patch_localization}
 \begin{gathered}
 0\le\mu_{D_{k_+}}(ir)-\mu_{L\Omega\cap D_{k_+}}(ir)
     \le CR^{-2}(\log R)^{15/8},\\
 0\le\mu_{L\Omega\cup D_{k_-}}(ir)-\mu_{D_{k_-}}(ir)
     \le CR^{-2}(\log R)^{15/8}.
 \end{gathered}
\end{equation}
Combining \eqref{sm:circle_patch_localization} with domain monotonicity in
\eqref{sm:localization_source_order} yields
\[
 \mu_{D_{k_+}}(ir)-CR^{-2}(\log R)^{15/8}
 \le\mu_{L\Omega}(ir)
 \le\mu_{D_{k_-}}(ir)+CR^{-2}(\log R)^{15/8},
\]
with constants uniform in $s$ and $0\le r\le A\log L$ by the uniform $C^3$ and tubular-neighborhood
bounds on $\partial\Omega$. This proves
\eqref{sm:tangent_circle_comparison} with $M=15/8$.
\hfill\(\square\)

\subsection{A local-law comparison}
\label{app:local_law_comparison}
Let $U\Subset V$ be concentric disks or squares with center $x$.
To measure the separation between their boundaries, set
\[
 \lambda=\inf\{t>0:U\subset x+t(V-x)\}<1 .
\]
For disks this is the radius ratio. For squares with parallel sides it is
the side length ratio.

\begin{lemma}\label{aux:local_law_comparison}
Let $P_0^U$ be the law of $\Phi$ on $U$ at criticality and zero field.
For bounded, compactly supported $f\ge0$ vanishing on $V$, let $P_f^U$
be its law under the tilt \eqref{proof:general_source_mean}. For general
$f\ge0$ vanishing on $V$, set $f_n=(f\wedge n)\1_{B_n}$. Then $P_{f_n}^U$
converges weakly to a unique limit $P_f^U$. There is a constant $c>0$
depending only on $\lambda$ such that
\begin{equation}\label{sp:RN}
 cP_0^U(E)\le P_f^U(E)\le c^{-1}P_0^U(E),
 \qquad E\text{ a local Borel event}.
\end{equation}
For bounded, compactly supported $f\ge0$ vanishing on $V$, the spin
marginals on $U^a=U\cap a\Z^2$ in sufficiently large free-boundary
boxes satisfy
\[
 cP_{0,a}^U(E)\le P_{f,a}^U(E)\le c^{-1}P_{0,a}^U(E),
 \qquad a\le c_0\operatorname{dist}(U,\partial V),
\]
where $c_0>0$ depends only on $\lambda$. In particular, if $\E_f$
denotes expectation under $P_f^U$, then for every $U$-measurable
functional $F$ and $p>0$,
\[
 \E_f|F|^p\le c^{-1}\E|F|^p
\]
whenever the right-hand side is finite.
\end{lemma}

\begin{proof}
We first bound the density of the lattice spin marginal on $U^a$
by comparing two partition functions in the annulus between $U$ and $V$.
We then pass to the continuum for bounded, compactly supported fields
and prove uniqueness of the limit under truncation.

Suppose first that $f\ge0$ is bounded, compactly supported and zero on
$V$. Work in a finite free-boundary box $\Lambda\subset a\Z^2$ containing
\[
 V^a=\{y\in a\Z^2:y+[0,a)^2\subset V\},
\]
its exterior neighbors and all sites with $h_i^{(a)}(f)>0$. Until we
let $\Lambda\uparrow a\Z^2$, all lattice laws and expectations refer to
this box.

Let $r$ be the inradius of $V$. For a disk of radius $r$, the largest
distance from $x$ to $\overline U$ is $\lambda r$. For a square of
inradius $r$, the analogous maximum in the coordinates parallel to its
sides is $\lambda r$ in the supremum norm. Thus in either case
\[
 d:=\operatorname{dist}(U,\partial V)=(1-\lambda)r.
\]
Choose $c_0$ small enough that $a\le c_0d$ implies
$(1+\sqrt2)a<d$. Then all sites in $U^a$ and their nearest neighbors
belong to $V^a$. In particular, no bond joins $U^a$ directly to
$a\Z^2\setminus V^a$. By \eqref{model:lattice_source},
$h_i^{(a)}(f)=0$ for every $ai\in V^a$.

\noindent\textbf{(i) The local density and its extreme configurations.}
Write $\sigma_U=(\sigma_{x/a})_{x\in U^a}$ and $\tau=(\tau_x)_{x\in U^a}$.
For any spin configuration $\tau$ on $U^a$, the Radon--Nikodym derivative of
$P_{f,a}^U$ with respect to $P_{0,a}^U$ is
\begin{equation}\label{sp:local_lattice_density}
 g_{f,a}(\tau)
 :=\frac{\dd P_{f,a}^U}{\dd P_{0,a}^U}(\tau)
 =\frac{\E_{0,a}[e^{\Phi_a(f_a)}\mid\sigma_U=\tau]}
        {\E_{0,a}e^{\Phi_a(f_a)}}.
\end{equation}
Fixing $\sigma_U=\tau$ adds to the field at $y\in\Lambda\setminus U^a$
the term
\[
 \beta_c\sum_{x\in U^a:\,|x-y|=a}\tau_x .
\]
It increases with $\tau$, and $e^{\Phi_a(f_a)}$ is increasing in the
exterior spins. Thus FKG \citep{FKG1971} bounds
\eqref{sp:local_lattice_density} by its values at the two constant configurations,
\[
 g_{f,a}(-)\le g_{f,a}(\tau)\le g_{f,a}(+),
\]
where $-$ and $+$ assign $-1$ and $+1$, respectively, to every site of $U^a$.

\noindent\textbf{(ii) Comparison with fixed boundary spins.}
Let $P_{V,a}^{\pm}$ denote the zero-field Ising laws on $V^a$ with spins on
$\Lambda\setminus V^a$ fixed to $\pm1$. For both $q=0$ and $q=f$, the conditional law inside $V^a$ given the
exterior spins has zero field. We bound the probabilities of the two
constant configurations on $U^a$ by replacing the exterior spins by
$+1$ or $-1$. Since $\{\sigma_U\equiv+1\}$ is increasing and
$\{\sigma_U\equiv-1\}$ is decreasing, FKG and averaging over the
exterior spins give
\[
 \begin{aligned}
 P_{V,a}^-(\sigma_U\equiv+1)&\le P_{q,a}^U(\sigma_U\equiv+1)
                       \le P_{V,a}^+(\sigma_U\equiv+1),\\
 P_{V,a}^+(\sigma_U\equiv-1)&\le P_{q,a}^U(\sigma_U\equiv-1)
                       \le P_{V,a}^-(\sigma_U\equiv-1).
 \end{aligned}
\]
At the two extreme configurations,
\[
 g_{f,a}(\pm)
 =\frac{P_{f,a}^U(\sigma_U\equiv\pm1)}
        {P_{0,a}^U(\sigma_U\equiv\pm1)}.
\]
Bounding $g_{f,a}(-)$ from below and $g_{f,a}(+)$ from above, we obtain
from part~\textup{(i)}
\begin{equation}\label{sp:local_boundary_ratio}
 \frac{P_{V,a}^{+}(\sigma_U\equiv-1)}
      {P_{V,a}^{-}(\sigma_U\equiv-1)}
 \le g_{f,a}(\tau)
 \le
 \frac{P_{V,a}^{+}(\sigma_U\equiv+1)}
      {P_{V,a}^{-}(\sigma_U\equiv+1)}.
\end{equation}

\noindent\textbf{(iii) The annular ratio and a separating dual circuit.}
Write $\partial_{\rm in}$ for the sites of $U^a$ adjacent to $V^a\setminus U^a$
and $\partial_{\rm out}$ for the sites outside $V^a$ adjacent to
$V^a\setminus U^a$. Let $E_a$ consist of the nearest-neighbor edges within
$V^a\setminus U^a$ together with the edges from $V^a\setminus U^a$ to
$\partial_{\rm in}\cup\partial_{\rm out}$. With terminal spins fixed to
$s,t\in\{+,-\}$ (writing $\sigma_x$ for the spin at $x\in a\Z^2$), put
\begin{equation}\label{sp:annular_partition}
 Z_{st}=
 \sum_{\substack{\sigma|_{\partial_{\rm in}}=s\\
                 \sigma|_{\partial_{\rm out}}=t}}
 \exp\!\left\{\beta_c\sum_{\{x,y\}\in E_a}\sigma_x\sigma_y\right\},
 \qquad +:=+1,\quad -:=-1,
\end{equation}
where the sum runs over the free spins in $V^a\setminus U^a$.
A global spin flip gives
\[
 Z_{--}=Z_{++},\qquad Z_{-+}=Z_{+-}
\]
and shows that the full partition function on $V^a$ is independent of
the exterior sign. When $\sigma_U\equiv s$, each bond within $U^a$
contributes the same weight for either sign $s$, and no bond connects
$U^a$ to the exterior of $V^a$. Hence for some $C_{U,V,a}>0$ independent
of both signs,
\[
 P^t_{V,a}(\sigma_U\equiv s)=C_{U,V,a}Z_{st},\qquad s,t\in\{+,-\}.
\]
Canceling this factor in \eqref{sp:local_boundary_ratio} leaves
\begin{equation}\label{sp:annular_density_comparison}
 \frac{Z_{+-}}{Z_{++}}\le g_{f,a}(\tau)
 \le\frac{Z_{++}}{Z_{+-}}.
\end{equation}

\begin{figure}[htbp]
 \centering
 {%
\begin{tikzpicture}[
  x=1cm,y=1cm,font=\small,>=stealth,
  boundary/.style={draw=blue!65!black,line width=.8pt},
  dual/.style={draw=red!65!black,line width=.95pt,
               dash pattern=on 3pt off 2pt},
  guide/.style={draw=black!55,line width=.45pt},
  labeltext/.style={font=\footnotesize,inner sep=1.5pt}
]
\path[use as bounding box] (0,-.25) rectangle (9.5,6.3);

\path[fill=orange!16] (.25,.2) rectangle (8.8,6.05);
\begin{scope}[shift={(3.5,3.1)}]
  \path[fill=white] (0,0) circle (2.45);
  \path[fill=gray!18] (0,0) circle (1.05);
  \draw[boundary] (0,0) circle (2.45);
  \draw[black!65,line width=.6pt] (0,0) circle (1.05);

  \foreach \angle in {0,30,...,330} {
    \fill[black!75] ({cos(\angle)},{sin(\angle)}) circle (1.1pt);
    \fill[black!75] ({2.53*cos(\angle)},{2.53*sin(\angle)}) circle (1.1pt);
  }

  \draw[dual]
    (-1.5,-1.45)--(-.5,-1.45)--(-.5,-1.6)--(.8,-1.6)
    --(.8,-1.45)--(1.5,-1.45)--(1.5,-.25)--(1.65,-.25)
    --(1.65,.8)--(1.5,.8)--(1.5,1.5)--(.45,1.5)
    --(.45,1.65)--(-.7,1.65)--(-.7,1.5)--(-1.5,1.5)
    --(-1.5,.4)--(-1.65,.4)--(-1.65,-.7)--(-1.5,-.7)--cycle;

  \node at (0,.17) {$U$};
  \node[labeltext] at (0,-.30) {fixed spin $s$};
  \node at (0,2.02) {$f=0$};
\end{scope}

\node at (7.2,5.58) {$f\ge0$};
\node[labeltext,anchor=west] at (6.95,4.82) {$\partial V$};
\draw[guide,->] (6.8,4.78)--({3.5+2.45*cos(40)},{3.1+2.45*sin(40)});
\node[labeltext,anchor=west] at (6.6,3.40) {dual circuit};
\draw[guide,->] (6.45,3.39)--(5.15,3.50);
\node[labeltext,anchor=west] at (6.65,1.72) {fixed spin $t$};
\draw[guide,->] (6.5,1.76)--({3.5+2.53*cos(330)},{3.1+2.53*sin(330)});
\node[labeltext] at (4.75,-.05) {schematic, not to scale};
\end{tikzpicture} %
 }
 \caption{The zero-field annular comparison. The inner terminal lies
 in the pinned set $U$, and the outer terminal consists of fixed
 spins outside $V$. A dual circuit in $V\setminus\overline U$
 separates the two sets in the physical graph.}
 \label{fig:zero_field_annulus}
\end{figure}
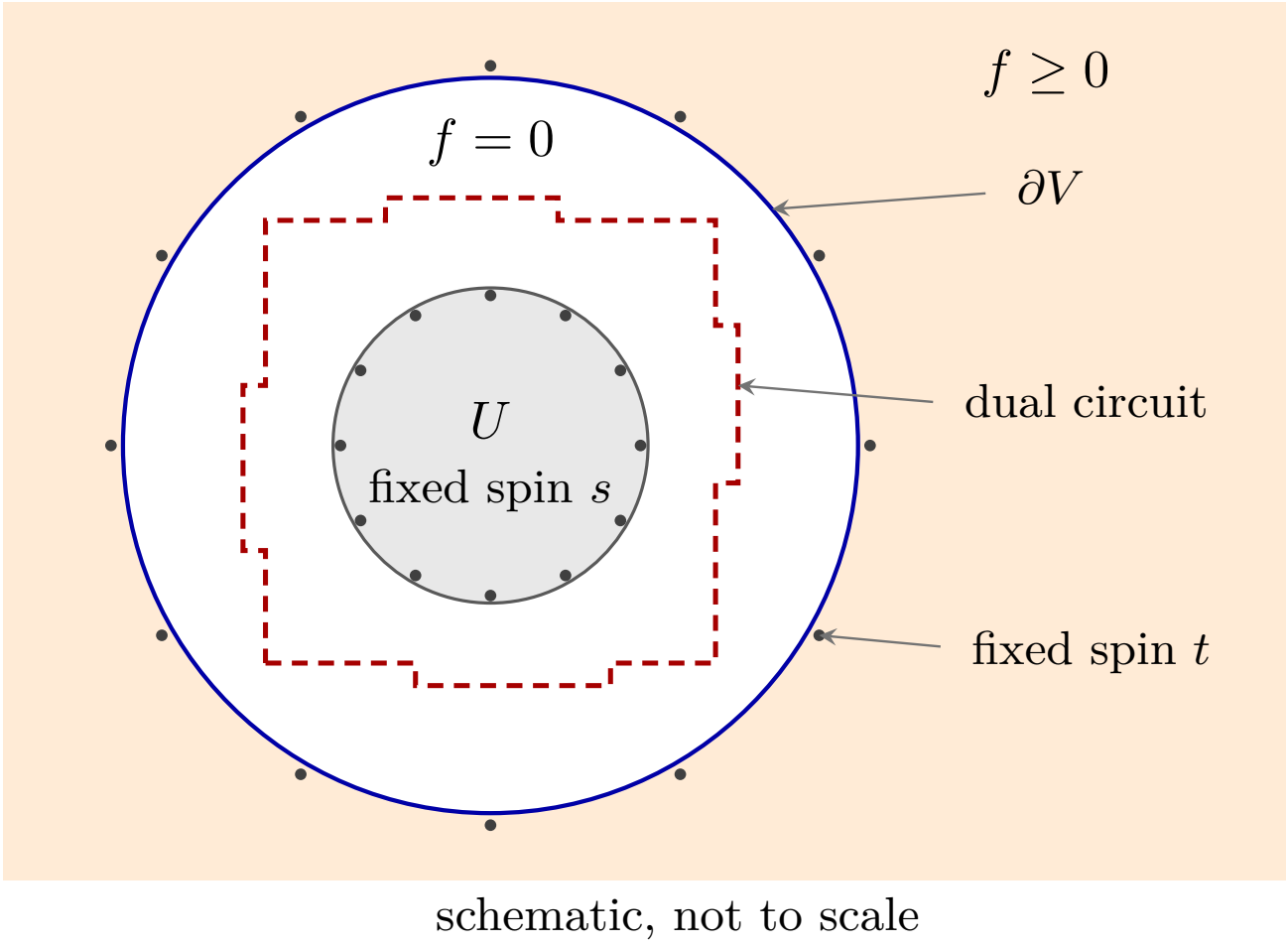

It remains to bound $Z_{+-}/Z_{++}$ from below. Let
$\phi_{\rm ann}^{++}$ be the critical FK law on $E_a$ with both terminal
sets fixed to $+1$. In the Edwards--Sokal expansion \citep{EdwardsSokal1988},
each cluster missing both terminal sets has two possible spins, and each
cluster meeting just one terminal set has one. Let $k$ count the clusters missing both sets. The spin multiplicities are
\[
 2^k\quad\text{for }++,\qquad
 2^k\1_{\{\partial_{\rm in}\not\leftrightarrow\partial_{\rm out}\}}
 \quad\text{for }+- .
\]
Testing connectivity on the physical edges of $E_a$ before identifying
any terminals, we obtain
\begin{equation}\label{sp:annular_disconnection}
 \frac{Z_{+-}}{Z_{++}}
 =\phi_{\rm ann}^{++}
     (\partial_{\rm in}\not\leftrightarrow\partial_{\rm out}).
\end{equation}

To separate the two terminal sets, follow the curve at distance $d/2$
inside $\partial V$ (Figure~\ref{fig:zero_field_annulus}). Place
axis-aligned squares of side $d/8$ with centers equally spaced along
this curve at arclength intervals between $d/64$ and $d/32$. Their
number is $O(r/d)$, and all of them lie in
\[
 \{y\in V:d/4<\operatorname{dist}(y,\partial V)<3d/4\}.
\]
In each square require a vertical dual crossing. For each consecutive
pair, including the last and first squares, require a horizontal dual
crossing of the rectangle spanned by the union of their horizontal
projections and the intersection of their vertical projections.
This rectangle lies in the union of the two squares and its crossing
meets both vertical crossings.

Joining the intersections along the vertical crossings gives a closed
dual walk. Each portion joining consecutive squares can be deformed
to the corresponding arc of the curve within their union, away from $U$.
The walk therefore winds once around $U$ and contains a separating
dual circuit. If $E_1,\ldots,E_N$ are the required crossing events, then
\[
 \bigcap_{j=1}^N E_j\subset
 \{\partial_{\rm in}\not\leftrightarrow\partial_{\rm out}\}.
\]
For each rectangle, enlarge it on all four sides by its shorter
side length, at most $d/8$. The added distance is at most
$\sqrt2\,d/8<d/4$, so the enlarged rectangles lie in the annulus,
also after lattice rounding for small enough $c_0$.
Condition on the edges outside the enlarged rectangle.
The aspect ratios are bounded, so critical RSW for the dual crossings
\citep[Theorems~2--3 and Proposition~2, P5c]{DST} gives
\[
 \phi_{\rm ann}^{++}(E_j\mid\text{edges outside the enlarged rectangle})
 \ge c_\lambda>0 .
\]
Averaging over these edges gives the same bound for $\phi_{\rm ann}^{++}(E_j)$.
Since each $E_j$ is decreasing in the physical bonds, FKG yields
\[
 \frac{Z_{+-}}{Z_{++}}\ge\phi_{\rm ann}^{++}\Bigl(\bigcap_{j=1}^N E_j\Bigr)
 \ge\prod_{j=1}^N\phi_{\rm ann}^{++}(E_j)\ge c>0
\]
uniformly for $a\le c_0\operatorname{dist}(U,\partial V)$, with $c$
depending only on $\lambda$. Substitution in
\eqref{sp:annular_density_comparison} proves
\begin{equation}\label{sp:local_density_bound}
 c\le g_{f,a}(\tau)\le c^{-1}
 \qquad\text{for every }\tau\in\{-1,1\}^{U^a}.
\end{equation}

Summing over configurations in an event $E$ proves the lattice
comparison.

\noindent\textbf{(iv) Passing to the continuum.}
For $u_1,\ldots,u_m\in C_c^\infty(U)$ and a nonnegative bounded continuous
function $F_0$ on $\R^m$, set
\[
 F(\nu)=F_0\bigl(\nu(u_1),\ldots,\nu(u_m)\bigr).
\]
Since $F(\Phi_a|_U)$ depends only on $\sigma_U$, integrating
\eqref{sp:local_density_bound} against this function gives
\[
 c\,\E_{0,a}F(\Phi_a|_U)
 \le\E_{f,a}F(\Phi_a|_U)
 \le c^{-1}\E_{0,a}F(\Phi_a|_U).
\]
This comparison persists as $\Lambda\uparrow a\Z^2$ by uniqueness
of the critical zero-field state. Indeed, at fixed mesh the weight
$e^{\Phi_a(f_a)}$ is bounded and depends on finitely many spins, so
the numerator and denominator of the tilted expectation converge
separately.

We next let $a\downarrow0$. As in the proof of \eqref{sp:weighted_mean_limit},
the Cram\'er--Wold device gives joint convergence for $u_1,\ldots,u_m,f$.
By Section~\ref{app:mean_bounds}\textup{(ii)}, replacing the cell
averages $(u_j)_a$ by site values costs $O(a^{7/8})$. Thus
\[
 \bigl(\Phi_a(u_1),\ldots,\Phi_a(u_m),\Phi_a(f_a)\bigr)
 \Longrightarrow\bigl(\Phi(u_1),\ldots,\Phi(u_m),\Phi(f)\bigr).
\]
By \eqref{model:compact_exponential_bound} with $T=2$ and boundedness
of $F_0$, both $e^{\Phi_a(f_a)}$ and $F(\Phi_a|_U)e^{\Phi_a(f_a)}$ are
uniformly integrable. Since $\E e^{\Phi(f)}>0$, it follows from
\eqref{proof:general_source_mean} that
\[
 \E_{f,a}F(\Phi_a|_U)
 =\frac{\E_{0,a}[F(\Phi_a|_U)e^{\Phi_a(f_a)}]}
         {\E_{0,a}e^{\Phi_a(f_a)}}
 \longrightarrow\int F\,\dd P_f^U .
\]
Taking the corresponding zero-field limit as well, we obtain
\[
 c\int F\,\dd P_0^U\le\int F\,\dd P_f^U\le c^{-1}\int F\,\dd P_0^U.
\]
Regularity of finite measures on $\R^m$ extends $cP_0^U\le P_f^U\le c^{-1}P_0^U$
to every Borel set of the vector $(\Phi(u_1),\ldots,\Phi(u_m))$.
On the space of distributions on $U$, we use the $\sigma$-field
generated by evaluation on $C_c^\infty(U)$. The cylinder sets form a
generating algebra, so the monotone class theorem proves \eqref{sp:RN}
for bounded, compactly supported $f$.

\noindent\textbf{(v) Removing the restrictions on the field.}
For general $f\ge0$ vanishing on $V$, the comparison just proved gives
\[
 c\le \frac{\dd P_{f_n}^U}{\dd P_0^U}\le c^{-1}
 \quad P_0^U\text{-a.s.},\qquad f_n=(f\wedge n)\1_{B_n}.
\]
From any subsequence the densities admit a further subsequence
converging weakly in $L^2(P_0^U)$ to a function $q$, by the uniform
$L^2$ bound $c^{-1}$ and weak compactness. Testing against
indicators, including the constant $1$, gives
\[
 c\le q\le c^{-1},\qquad \int q\,\dd P_0^U=1.
\]
Write $\dd Q=q\,\dd P_0^U$. To show that $Q$ is independent of the
subsequence, we first determine the joint Laplace transforms for
nonnegative tests and nonnegative parameters.

Take $u_j\in C_c^\infty(U)$ with $u_j\ge0$ and $t_j\ge0$. Write
$u=\sum_{j=1}^m t_ju_j$. Since $e^{\Phi_a(u_a)}$ is increasing in the
spins and $f_n\le f_{n+1}$, FKG gives
\[
 \E_{f_n,a} e^{\Phi_a(u_a)}
 \le \E_{f_{n+1},a} e^{\Phi_a(u_a)}.
\]
For $k=n,n+1$, the convergence of the normalizing constants in
the proof of \eqref{sp:weighted_mean_limit} gives
\[
 \E_{f_k,a} e^{\Phi_a(u_a)}
 =\frac{\E_{0,a} e^{\Phi_a((f_k+u)_a)}}
        {\E_{0,a} e^{\Phi_a((f_k)_a)}}
 \longrightarrow\frac{\E e^{\Phi(f_k+u)}}{\E e^{\Phi(f_k)}}.
\]
Taking limits and then applying \eqref{sp:RN} to $f_{n+1}$ yields
\[
 \left\langle e^{\sum_{j=1}^m t_j\Phi(u_j)}\right\rangle_{f_n}
 \le\left\langle e^{\sum_{j=1}^m t_j\Phi(u_j)}\right\rangle_{f_{n+1}}
 \le c^{-1}\E e^{\sum_{j=1}^m t_j\Phi(u_j)}<\infty.
\]
The Laplace transforms therefore converge along the full sequence
for each $t\in[0,\infty)^m$. Since \eqref{model:compact_exponential_bound}
gives $e^{\sum_j t_j\Phi(u_j)}\in L^2(P_0^U)$, weak convergence of the
densities identifies this limit with
$\int e^{\sum_j t_j\Phi(u_j)}\,\dd Q$.

For complex parameters $|z_j|\le T$ we have
$|e^{\sum_j z_j\Phi(u_j)}|\le e^{T\sum_j|\Phi(u_j)|}$.
By $q\le c^{-1}$, H\"older's inequality and
\eqref{model:compact_exponential_bound},
\[
 \int e^{T\sum_j|\Phi(u_j)|}\dd Q
 \le c^{-1}\E e^{T\sum_j|\Phi(u_j)|}
 \le c^{-1}\prod_{j=1}^m
       \bigl(\E e^{mT|\Phi(u_j)|}\bigr)^{1/m}<\infty .
\]
By Morera's theorem and Fubini's theorem,
$(z_1,\ldots,z_m)\mapsto\int e^{\sum_j z_j\Phi(u_j)}\dd Q$ is entire on $\C^m$.
Applying the identity theorem successively in $z_1,\ldots,z_m$
determines the joint Laplace transform on $\C^m$ for all nonnegative smooth
tests.

Now let $u\in C_c^\infty(U)$ be any real test function. Choose
$0\le\chi\in C_c^\infty(U)$ equal to $1$ on $\operatorname{supp}u$, so both
terms on the right of
\[
 u=(u+\|u\|_\infty\chi)-\|u\|_\infty\chi
\]
are nonnegative smooth tests.
At $(z_1,z_2)=(it,-it)$ their joint Laplace transform gives
\[
 \int e^{it\Phi(u+\|u\|_\infty\chi)-it\Phi(\|u\|_\infty\chi)}\,\dd Q
 =\int e^{it\Phi(u)}\,\dd Q,\qquad t\in\R .
\]
By Cram\'er--Wold and the monotone class theorem, these characteristic
functions determine $Q$, so every subsequential limit of the densities defines
the same law $P_f^U$. Thus the full sequence of densities converges
weakly in $L^2(P_0^U)$. Testing against bounded measurable functions
yields $P_{f_n}^U\Longrightarrow P_f^U$, and $c\le q\le c^{-1}$ proves
\eqref{sp:RN}.

Finally, integrating $|F|^p\wedge M$ against $P_f^U\le c^{-1}P_0^U$
and letting $M\uparrow\infty$ by monotone convergence yields
$\E_f|F|^p\le c^{-1}\E|F|^p$.
\end{proof}

\subsection{Proof of the exponential moment bound}
\label{app:source_exponential_moments}

Let $f$ be real, bounded and compactly supported. To prove
\eqref{model:source_exponential_moments}, we first bound the even moments
of $\Phi(f)$ in terms of
\[
 V_f=\iint_{\R^2\times\R^2}
       \frac{|f(z)f(w)|}{|z-w|^{1/4}}\,\dd^2z\,\dd^2w<\infty .
\]

Finiteness follows from the local integrability of $|z-w|^{-1/4}$
and the bounded support of $f$. With $K=\operatorname{supp}f$, take $m=2n$ and
$u_1=\cdots=u_{2n}=f$ in \eqref{sp:zero_mixed_moments}. For
$n\ge1$ we have
\[
 \E[\Phi(f)^{2n}]
 =\int_{K^{2n}}G_{2n}(w_1,\ldots,w_{2n})
                 \prod_{j=1}^{2n} f(w_j)\,\dd^2w_j .
\]
The diagonals have measure zero, so we can apply
\eqref{sp:continuum_pairing} after replacing each $f(w_j)$ by its
absolute value. Thus
\[
 \E[\Phi(f)^{2n}]
 \le \sum_\pi\int_{K^{2n}}
       \prod_{\{i,j\}\in\pi}
       \frac{|f(w_i)f(w_j)|}{|w_i-w_j|^{1/4}}
       \prod_{j=1}^{2n}\dd^2w_j .
\]
For each pairing $\pi$, the integral factors into $n$ copies of $V_f$.
Summing over the $(2n-1)!!$ pairings gives
\[
 \E[\Phi(f)^{2n}]\le (2n-1)!!\,V_f^n .
\]

For $t\ge0$ and $x\in\R$,
\[
 e^{t|x|}\le e^{tx}+e^{-tx}
 =2\sum_{n=0}^\infty\frac{t^{2n}x^{2n}}{(2n)!}.
\]
Taking $x=\Phi(f)$, we may integrate term by term by monotone convergence.
Using the even-moment bound and $(2n-1)!!/(2n)!=1/(2^n n!)$ for $n\ge1$,
we find
\[
 \E e^{t|\Phi(f)|}
 \le 2\sum_{n=0}^{\infty}\frac{t^{2n}\E[\Phi(f)^{2n}]}{(2n)!}
 \le 2\sum_{n=0}^{\infty}\frac{(t^2V_f/2)^n}{n!}
 =2e^{t^2V_f/2},
\]
which proves \eqref{model:source_exponential_moments} with $C_f=V_f/2$.
\hfill\(\square\)

\subsection{Proof of Lemma~\ref{ward:indicator_lemma} and indicator mollification}
\label{app:indicator_measure}

\noindent\textbf{Boundary measure.}
We first identify $\partial\1_D$ and then compute its total variation.
For $\varphi\in C_c^\infty(\R^2)$, substituting
$\partial=(\partial_x-i\partial_y)/2$ in \eqref{ward:indicator_derivative}
gives
\[
 \langle\partial\1_D,\varphi\rangle
 =-\tfrac12\left(\int_D\partial_x\varphi\,\dd^2w
             -i\int_D\partial_y\varphi\,\dd^2w\right).
\]
For bounded $D$, the divergence theorem applied to $(\varphi,0)$ and
$(0,\varphi)$ yields
\[
 \langle\partial\1_D,\varphi\rangle
 =-\tfrac12\int_{\partial D}\varphi(w)(n_x-i n_y)\,\dd\ell(w).
\]
For a wedge, choose $R$ large enough that $B_R$ contains
$\operatorname{supp}\varphi$ and all the removed disks. The same
calculation on $D\cap B_R$ has no contribution from the outer arc
because $\varphi$ vanishes on $\partial B_R$. On each circular boundary the outward normal
of $D$ points into the removed disk.

The boundary has locally finite length, and $|n_x-i n_y|=1$ except at
the finitely many vertices. Thus $\partial\1_D$ is a locally finite
complex measure with
\[
 \partial\1_D=-\tfrac12(n_x-i n_y)\,\dd\ell\big|_{\partial D},
 \qquad
 |\partial\1_D|=\tfrac12\,\dd\ell\big|_{\partial D},
\]
as claimed in \eqref{ward:indicator_measure}.
\hfill\(\square\)

\noindent\textbf{Mollification of indicator fields.}
We also need to pass to the boundary measure from smooth magnetic
fields. For bounded $D$ as in Lemma~\ref{ward:indicator_lemma} and
$h>0$, set
\[
 f=h\1_D,\qquad f_\eta=f*q_\eta,\qquad
 0\le q_\eta\in C_c^\infty(B_\eta),\qquad
 \int_{\R^2} q_\eta(w)\,\dd^2w=1.
\]
Since $\partial f$ is supported on $\partial D$, differentiation of
the convolution gives
\[
 \partial f_\eta(w)=\bigl((\partial f)*q_\eta\bigr)(w)
 =\int_{\partial D}q_\eta(w-u)\,\partial f(\dd u).
\]
For $\psi\in C_c(\R^2)$, set $\check q_\eta(w)=q_\eta(-w)$. By Fubini's theorem,
\[
 \int_{\R^2}\psi(w)\,\partial f_\eta(w)\,\dd^2w
 =\int_{\partial D}(\psi*\check q_\eta)(u)\,\partial f(\dd u).
\]
The support and normalization of $q_\eta$ give
\[
 \|\psi*\check q_\eta-\psi\|_\infty
 \le\sup_{|u-w|\le\eta}|\psi(u)-\psi(w)|\longrightarrow0.
\]
By \eqref{ward:indicator_measure},
$|\partial f|(\partial D)=\tfrac h2\ell(\partial D)<\infty$, so the
boundary integral converges to $\int_{\partial D}\psi(u)\,\partial f(\dd u)$.

For the total variation, $q_\eta\ge0$ and $\int q_\eta=1$ imply
\[
 \int_{\R^2}|\partial f_\eta(w)|\,\dd^2w
 \le\int_{\partial D}\left(\int_{\R^2}q_\eta(w-u)\,\dd^2w\right)|\partial f|(\dd u)
 =|\partial f|(\R^2).
\]
Combining the two estimates, we obtain
\begin{equation}\label{ward:indicator_mollification}
 (\partial f_\eta)\,\dd^2w\rightharpoonup\partial f
 \quad(\eta\downarrow0),\qquad
 \int_{\R^2}|\partial f_\eta(w)|\,\dd^2w
 \le \tfrac h2\,\ell(\partial D).
\end{equation}

\subsection{Proof of Lemma~\ref{geo:stress_input}}
\label{app:geo_stress}
We first construct $T$ from the second angular mode in \eqref{ct:angular}
at zero field and estimate the error when the magnetic field vanishes on
a disk about the observation point. We then integrate the spin Ward identity
against a compactly supported field. Applying the resulting formula to
triangles, with a disk removed for an interior observation point, gives
\eqref{pg:exterior_wedge_ward} and \eqref{pg:interior_filled_ward} in the
limit. To prove \eqref{geo:filled_stress_decay}, we compare the fields in
the punctured wedge and the punctured plane.

\noindent\textbf{(i) The critical fusion limit.}
To compare the angular averages at two radii we reflect spins in the
unit circle. For a single spin we set
\begin{equation}\label{ct:radial_reflection}
 \Theta\sigma(z)=|z|^{-1/4}\sigma(1/\bar z)\ (z\ne0),\qquad
 \Theta\sigma(0)=\sigma(\infty),\qquad
 \sigma(\infty)=\lim_{r\to\infty}r^{1/4}\sigma(r),
\end{equation}
where the limit at infinity is taken inside separated critical zero-field
correlations (and exists by \eqref{model:correlation}).
Extend $\Theta$ antilinearly to finite linear combinations of
separated spin products in $B_1$ by
\[
 \Theta\left(c\prod_j\sigma(z_j)\right)=\bar c\prod_j\Theta\sigma(z_j).
\]
All marks in $(\Theta F)G$ are separated, since the reflected marks lie
outside $\overline B_1$ or at infinity. By the covariance of
\eqref{model:correlation} under $z\mapsto1/\bar z$, the pairing
\begin{equation}\label{ct:radial_structure}
 \langle F,G\rangle_{\rm rad}=\langle(\Theta F)G\rangle_0,
 \qquad \|F\|_{\rm rad}^2=\langle F,F\rangle_{\rm rad},
\end{equation}
defines a Hermitian sesquilinear form on this span.

To prove reflection positivity, take a finite free-boundary lattice box
symmetric about a line bisecting bonds. Let $J$ reflect sites across this
line and conjugate coefficients of spin polynomials
\citep[Theorems~2.1 and~3.1]{FILS1978}. For each crossing bond $\{v,Jv\}$,
\[
 e^{\beta_c\sigma_v\sigma_{Jv}}=\cosh\beta_c
       \sum_{\ell=0}^1(\tanh\beta_c)^\ell\sigma_v^\ell\sigma_{Jv}^\ell.
\]
Let $F$ be supported in one half-box, and write $\E_{\rm half}$ for expectation under
the free law on that half-box. Expand over subsets $E'$ of the crossing bonds,
taking $v$ on the side supporting $F$. The two half-box sums are conjugates, so
\[
 \langle(JF)F\rangle_{\mathrm{box},0,a}=
 \sum_{E'}c_{E'}\left|\E_{\rm half}
    \left[F\prod_{\{v,Jv\}\in E'}\sigma_v\right]\right|^2\ge0 ,
\]
where $c_{E'}\ge0$ includes the normalization. Exhausting the lattice by
symmetric boxes preserves positivity.

Multiplying each lattice spin by $c_{\rm lat}^{-1}a^{-1/8}>0$ and
letting $a\downarrow0$ at separated marks transfers half-plane reflection
positivity to the continuum. To transfer this inequality to the disk, put
$\psi(u)=(u-i)/(u+i)$ and $z=\psi(u)$ for $\Imm u>0$. For $u\ne i$,
\[
 \psi(\bar u)=1/\bar z,\qquad
 |\psi'(\bar u)|=|z|^{-2}|\psi'(u)|.
\]
The transformation rule for spins in \eqref{model:correlation} sends the
two factors $\sigma(u)$ and $\sigma(\bar u)$ to
\[
 |\psi'(u)|^{1/8}\sigma(z),\qquad
 |\psi'(\bar u)|^{1/8}\sigma(1/\bar z)
 =|\psi'(u)|^{1/8}\Theta\sigma(z),
\]
respectively. At $u=i$ the second formula holds by the limit at infinity
in \eqref{ct:radial_reflection}. Absorbing the common positive factors
into the coefficients gives $\langle F,F\rangle_{\rm rad}\ge0$.
Following the Osterwalder--Schrader construction \citep{OS1973,GJ1987}, we
quotient by the null space $\{F:\|F\|_{\rm rad}=0\}$ and complete to obtain
the radial Hilbert space $\mathcal H$.

\noindent\emph{The second angular mode.}
Put $O(z)=|z|^{1/4}\sigma(0)\sigma(z)$ for $0<|z|<1$. By \eqref{ct:angular},
its second angular mode is
\[
 \mathcal S_\varepsilon
 =4\varepsilon^{-2}\int_0^{2\pi}
 e^{-2i\phi}O(\varepsilon e^{i\phi})\,
 \frac{\dd\phi}{2\pi},\qquad 0<\varepsilon<1.
\]
For $u=1/\bar z$, \eqref{ct:radial_reflection} gives
$\Theta O(z)=\sigma(\infty)\sigma(u)$. Taking $k=2$ in
\eqref{model:correlation} yields
\[
 G_4(\infty,u,w,0)
 =\frac{\sqrt{|u|+|w|+|u-w|}}
        {\sqrt2\,(|u|\,|w|\,|u-w|)^{1/4}}.
\]
Multiplying by $|w|^{1/4}$ and setting $\zeta=w/u=\bar zw$ gives
\begin{equation}\label{ct:kernel}
 \langle O(z),O(w)\rangle_{\rm rad}
 =\frac{\sqrt{(1+|\zeta|+|1-\zeta|)/2}}
          {|1-\zeta|^{1/4}}.
\end{equation}
Continuity of the kernel on $|z|=|w|=\varepsilon<1$ implies norm
continuity of $\phi\mapsto O(\varepsilon e^{i\phi})$. Thus
$\mathcal S_\varepsilon$ is a Bochner integral in $\mathcal H$.

To expand this kernel, choose the analytic branches on $|\zeta|<1$
that are positive at $\zeta=0$,
\[
 F_0(\zeta)=(1-\zeta)^{-1/8}
              \sqrt{\frac{1+\sqrt{1-\zeta}}2},\qquad
 F_1(\zeta)=(1-\zeta)^{-1/8}
              \sqrt{\frac2{1+\sqrt{1-\zeta}}}.
\]
For $\xi=\sqrt{1-\zeta}$ we have
\[
 |1+\xi|\,|1-\xi|=|\zeta|,\qquad
 (|1+\xi|+|1-\xi|)^2=2\bigl(1+|1-\zeta|+|\zeta|\bigr).
\]
Substituting into \eqref{ct:kernel} yields
\begin{equation}\label{ct:kernel_expansion}
 \langle O(z),O(w)\rangle_{\rm rad}
 =|F_0(\zeta)|^2+\frac{|\zeta|}{4}|F_1(\zeta)|^2.
\end{equation}

Write $F_0(\zeta)=\sum_{n\ge0}a_n\zeta^n$ and
$F_1(\zeta)=\sum_{n\ge0}b_n\zeta^n$. Their logarithmic derivatives are
\[
 (\log F_j)'(\zeta)
 =\frac{1}{8(1-\zeta)}
   +(-1)^{j+1}\frac{(1-\zeta)^{-1/2}-1}{4\zeta},\qquad j=0,1.
\]
Expanding $(1-\zeta)^{-1/2}$ in its binomial series and integrating gives
\[
 \begin{gathered}
 \log F_0(\zeta)
 =\sum_{n\ge1}\frac{1-2\cdot4^{-n}\binom{2n}{n}}{8n}\zeta^n,\\
 \log F_1(\zeta)
 =\sum_{n\ge1}\frac{1+2\cdot4^{-n}\binom{2n}{n}}{8n}\zeta^n.
 \end{gathered}
\]
Since $4^{-n}\binom{2n}{n}\le1/2$ for $n\ge1$, exponentiating shows that
$a_n,b_n\ge0$ for all $n$, with
\[
 a_0=b_0=1,\qquad a_1=0,\qquad a_2=\frac1{64},\qquad b_2=\frac9{64}.
\]

Because $\zeta^n\bar\zeta^m=\overline{z^n\bar z^m}\,w^n\bar w^m$, the identity
\eqref{ct:kernel_expansion} defines
an isometry from $\operatorname{span}\{O(z):0<|z|<1\}$ into an auxiliary
$\ell^2$ space with orthonormal basis $\{e^0_{nm},e^1_{nm}\}_{n,m\ge0}$ via
\[
 O(z)\longmapsto
 \sum_{n,m\ge0}\sqrt{a_na_m}\,z^n\bar z^m e^0_{nm}
 +\frac{|z|}{2}\sum_{n,m\ge0}\sqrt{b_nb_m}\,z^n\bar z^m e^1_{nm}.
\]
For $z=\varepsilon e^{i\phi}$, the angular integral selects
\[
 \int_0^{2\pi}e^{i(n-m-2)\phi}\,\frac{\dd\phi}{2\pi}
 =\1_{\{n=m+2\}} .
\]
Setting $m=j$ and $n=j+2$ shows that the isometry sends
$\mathcal S_\varepsilon$ to
\[
 \mathcal S_\varepsilon\longmapsto
 4\sum_{j\ge0}\sqrt{a_{j+2}a_j}\,\varepsilon^{2j}e^0_{j+2,j}
 +2\varepsilon\sum_{j\ge0}\sqrt{b_{j+2}b_j}\,\varepsilon^{2j}e^1_{j+2,j},
\]
and taking inner products yields
\begin{equation}\label{ct:error_kernel}
 \begin{aligned}
 \langle \mathcal S_\varepsilon,\mathcal S_\delta\rangle_{\rm rad}
 &=16\sum_{j\ge0}a_{j+2}a_j(\varepsilon\delta)^{2j}
   +4\varepsilon\delta
        \sum_{j\ge0}b_{j+2}b_j(\varepsilon\delta)^{2j}\\
 &=\frac14+\frac9{16}\varepsilon\delta
      +O((\varepsilon\delta)^3),
 \end{aligned}
\end{equation}
where $a_1=0$ removes the term of order $(\varepsilon\delta)^2$.
Applying \eqref{ct:error_kernel} at the three pairs of radii gives
\[
 \begin{aligned}
 \|\mathcal S_\varepsilon-\mathcal S_\delta\|_{\rm rad}^2
 &=\|\mathcal S_\varepsilon\|_{\rm rad}^2
   +\|\mathcal S_\delta\|_{\rm rad}^2
   -2\Ree\langle\mathcal S_\varepsilon,\mathcal S_\delta\rangle_{\rm rad}\\
 &=\frac9{16}(\varepsilon-\delta)^2+O(\varepsilon^6+\delta^6)
 \longrightarrow0\qquad(\varepsilon,\delta\downarrow0).
 \end{aligned}
\]
Thus $T:=\lim_{\varepsilon\downarrow0}\mathcal S_\varepsilon$ exists
in $\mathcal H$. Fixing $\varepsilon$ and letting $\delta\downarrow0$ in \eqref{ct:error_kernel}
yields
\begin{equation}\label{ct:radial_error}
 \|T\|_{\rm rad}^2=\frac14,\qquad
 \langle \mathcal S_\varepsilon,T\rangle_{\rm rad}=\frac14,\qquad
 \|\mathcal S_\varepsilon-T\|_{\rm rad}^2
   =\frac9{16}\varepsilon^2+O(\varepsilon^6),
\end{equation}
and under the isometry above,
\begin{equation}\label{ct:stress_normalization}
 T=\tfrac12e^0_{20},\qquad
 \langle T,O(w)\rangle_{\rm rad}=\frac{w^2}{16}.
\end{equation}

\noindent\emph{Radial dilations.}
We next compare the decay of $T$ and $\mathcal S_{\varepsilon_0}-T$
under dilations.
For a spin monomial
$F=\prod_{j=1}^m\sigma(z_j)$ with distinct $z_j\in B_1\setminus\{0\}$, set
\begin{equation}\label{ct:radial_dilations}
 D_tF=e^{-mt/8}\prod_{j=1}^m\sigma(e^{-t}z_j),\qquad t\ge0.
\end{equation}
Scale covariance gives
\[
 D_tD_s=D_{t+s},\qquad
 \langle D_tF,G\rangle_{\rm rad}=\langle F,D_tG\rangle_{\rm rad}.
\]
In $\|D_tF\|_{\rm rad}^2$, the two prefactors $e^{-mt/8}$ cancel the
$e^{mt/4}$ from reflection. In \eqref{sp:continuum_pairing}, a pairing with $k$
pairs inside the unit circle has exactly $k$ pairs outside. Their scale
factors cancel, and the distances across the circle stay bounded below, since
\[
 (e^{t/4})^k(e^{-t/4})^k=1,\qquad
 |e^t/\bar z_i-e^{-t}z_j|
 \ge \min_i|z_i|^{-1}-\max_j|z_j|>0 .
\]
The remaining factors depend only on the fixed marks, so
$\sup_{t\ge0}\|D_tF\|_{\rm rad}<\infty$ on the span of such products.

By symmetry and the Cauchy--Schwarz inequality,
\[
 \|D_tF\|_{\rm rad}^2
 =\langle F,D_{2t}F\rangle_{\rm rad}
 \le\|F\|_{\rm rad}\|D_{2t}F\|_{\rm rad}.
\]
Iterating $n$ times gives
\[
 \|D_tF\|_{\rm rad}\le \|F\|_{\rm rad}^{1-2^{-n}}
       \bigl(\sup_{s\ge0}\|D_sF\|_{\rm rad}\bigr)^{2^{-n}},
\]
and letting $n\to\infty$ yields $\|D_tF\|_{\rm rad}\le\|F\|_{\rm rad}$.
The contraction bound makes $D_t$ well defined on the quotient.
Continuity of the correlations in \eqref{ct:radial_structure}, including
the limit in \eqref{ct:radial_reflection}, allows a mark to tend to $0$
in radial norm. Thus the span is dense and \eqref{ct:radial_dilations}
extends to products with a mark at $0$.

The same continuity implies
$\|D_tF-F\|_{\rm rad}\to0$ as $t\downarrow0$ on the span. By density
the operators form a strongly continuous semigroup of self-adjoint
contractions on $\mathcal H$, so for a nonnegative self-adjoint $H_0$,
\begin{equation}\label{ct:radial_generator}
 D_t=e^{-tH_0},\qquad H_0\ge0.
\end{equation}

By \eqref{ct:radial_dilations},
$D_tO(z)=e^{-2t/8}|z|^{1/4}\sigma(0)\sigma(e^{-t}z)=O(e^{-t}z)$, and hence
$D_t\mathcal S_{\varepsilon_0}=e^{-2t}\mathcal S_{e^{-t}\varepsilon_0}$ for
$0<\varepsilon_0<1$. Under the isometry above, $D_t$ therefore multiplies the
$e^0_{j+2,j}$ component of $\mathcal S_{\varepsilon_0}$ by $e^{-(2j+2)t}$ and
the $e^1_{j+2,j}$ component by $e^{-(2j+3)t}$. Letting $\varepsilon_0\downarrow0$
gives $D_tT=e^{-2t}T$, while in $V=\mathcal S_{\varepsilon_0}-T$ the
$e^0_{20}$ ($j=0$) term cancels and every surviving term has exponent at least
$3$. By orthogonality,
\begin{equation}\label{ct:radial_spectrum}
 e^{-tH_0}T=e^{-2t}T,\qquad
 \|e^{-tH_0}V\|_{\rm rad}
      \le e^{-3t}\|V\|_{\rm rad},\qquad t\ge0.
\end{equation}

\noindent\textbf{(ii) Uniform fusion under exterior fields.}
Let $f\ge0$ vanish on $B_R(z)$. To estimate the error in replacing
$\langle\mathcal S_\varepsilon(z)\rangle_f$ by $\langle T(z)\rangle_f$,
we translate $z$ to the origin and reflect in $\partial B_{R/2}$. For $w\ne0$,
we have
\[
 \Theta_{R/2}\sigma(w)=\left(\frac{R}{2|w|}\right)^{1/4}
                      \sigma\!\left(\frac{R^2}{4\bar w}\right).
\]
At $w=0$ the limit is $(R/2)^{-1/4}\sigma(\infty)$. We write
$\mathcal H_{R/2}$ for the corresponding radial Hilbert space with norm
$\|\cdot\|_{\rm rad,R/2}$. Writing $[A]_{\rm rad,R/2}$ for the class of a
finite linear combination $A$ of separated spin products in $B_{R/2}$, we
first establish the uniform functional bound
\[
 |\langle A\rangle_f|\le C\|A\|_{\rm rad,R/2}
\]
with $C$ independent of $R$ and $f$.

\noindent\emph{Spin correlations in a compactly supported field.}
For this expansion we allow any bounded, compactly supported real $f$.
Set $Z(\lambda f)=\E e^{\lambda\Phi(f)}$ for $\lambda\in\C$.
At distinct marks $z_1,\ldots,z_m$ we define the correlation for
$Z(\lambda f)\ne0$ by
\begin{equation}\label{model:source_expansion}
 Z(\lambda f)
   \left\langle\prod_{j=1}^m\sigma(z_j)\right\rangle_{\lambda f}
 =\sum_{n\ge0}\frac{\lambda^n}{n!}
     \int_{\R^{2n}} G_{m+n}(z_1,\ldots,z_m,w_1,\ldots,w_n)
               \left(\prod_{k=1}^nf(w_k)\right)\prod_{k=1}^n\dd^2w_k,
\end{equation}
where $G_0=1$ and odd kernels vanish.
To bound this series at marks separated by at least $d>0$, let
$r\le\min(m,n)$ marks pair with integration variables in the continuum pairing
bound \eqref{sp:continuum_pairing}. Then $m-r$ is even and $n-r=2k$. Choosing the $r$
marks, assigning distinct integration variables to them, and pairing the
remaining marks and integration variables separately gives, after dividing by
$n!$,
\[
 \binom mr\frac{n!}{(n-r)!\,n!}(m-r-1)!!(2k-1)!!
 =\frac{\binom mr(m-r-1)!!}{2^k k!},\qquad (-1)!!=1.
\]
The $(m-r)/2$ pairs of marks contribute at most $d^{-(m-r)/8}$, while a mixed
pair and a pair of integration variables are bounded respectively by
\[
 |\lambda|\int_K |f(w)|\,|z_j-w|^{-1/4}\,\dd^2w\le C|\lambda|,
 \qquad |\lambda|^2 V_f,\qquad K=\operatorname{supp} f.
\]
Summing over $k\ge0$ gives $e^{|\lambda|^2 V_f/2}$, and summing over
$0\le r\le m$ bounds the absolute series in \eqref{model:source_expansion} by
\begin{equation}\label{model:source_majorant}
 C(1+|\lambda|)^m e^{C|\lambda|^2},
\end{equation}
uniformly for fixed $m$, common compact support $K$, bounded $\|f\|_\infty$,
and separated marks. In particular, the right-hand side of
\eqref{model:source_expansion} is entire in $\lambda$, even at zeros of
$Z(\lambda f)$.

For any bounded Borel sets $A_1,\ldots,A_m$ (possibly overlapping), choose a
compact set $D$ containing all $A_j$ and $K$. With
$V_{\1_D}=\iint_{D^2}|u-v|^{-1/4}\,\dd^2u\,\dd^2v$, \eqref{sp:continuum_pairing}
bounds the integrated absolute series over
$A_1\times\cdots\times A_m$ by
\[
 \sum_{\substack{n\ge0\\m+n\ {\rm even}}}
 \frac{(|\lambda|\|f\|_\infty)^n}{n!}
 (m+n-1)!!\,V_{\1_D}^{(m+n)/2}<\infty,
\]
since increasing $n$ by $2$ multiplies the summand by
$(|\lambda|\|f\|_\infty)^2 V_{\1_D}(m+n+1)/[(n+1)(n+2)]\to0$.
We may therefore integrate \eqref{model:source_expansion}
term by term over $A_1\times\cdots\times A_m$. For each $n$, the mixed
moment formula \eqref{sp:zero_mixed_moments}, applied to
$\1_{A_1},\ldots,\1_{A_m}$ and $n$ copies of $f$, gives
\[
 \begin{aligned}
 &\E\!\left[\Phi(f)^n\prod_{j=1}^m X_{A_j}\right]\\
 &\quad=\int_{A_1\times\cdots\times A_m}\int_{K^n}
 G_{m+n}(z_1,\ldots,z_m,w_1,\ldots,w_n)
 \prod_{k=1}^n f(w_k)\,\dd^2w_k\prod_{j=1}^m\dd^2z_j .
 \end{aligned}
\]
Multiply by $\lambda^n/n!$ and sum over $n\ge0$.
H\"older's inequality and \eqref{model:source_exponential_moments}
justify summation inside the expectation. Dividing by $Z(\lambda f)\ne0$ yields
\begin{equation}\label{model:source_correlations}
 \int_{A_1\times\cdots\times A_m}
   \left\langle\prod_{j=1}^m\sigma(z_j)\right\rangle_{\lambda f}
                       \prod_{j=1}^m\dd^2z_j
 =\frac{\E[\prod_{j=1}^mX_{A_j}\,e^{\lambda\Phi(f)}]}
        {Z(\lambda f)}.
\end{equation}

To identify the lattice limit, take $ai_j\to z_j$ with
$|z_j-z_k|\ge d>0$ for $j\ne k$. We use $\langle\cdot\rangle_{f,a}$
for the lattice expectation with the site fields in
\eqref{model:lattice_source}. Let $i_a(w)$ be the index of the cell
$ai_a(w)+[0,a)^2$ containing $w$. By the cell average formula, the
coefficient of $\lambda^n/n!$ in the unnormalized lattice expansion is
\[
 \int_{K^n}c_{\rm lat}^{-(m+n)}a^{-(m+n)/8}
 \E_{0,a}\!\left[\prod_{j=1}^m\sigma_{i_j}
                   \prod_{p=1}^n\sigma_{i_a(w_p)}\right]
 \prod_{p=1}^nf(w_p)\,\dd^2w_p .
\]
Fix $0<\eta<d/4$. We omit the configurations with some
$|w_p-z_j|<\eta$ or $|w_p-w_q|<\eta$ for $p\ne q$. In each pairing
from \eqref{model:pairing} only one factor involves $w_p$. Integrating
it first over the omitted disk, as in
Section~\ref{app:mean_bounds}\textup{(iii)}, bounds the total error by
$C_{m,n}\eta^{7/4}$ for fixed $K,d,\|f\|_\infty$. The remaining
marks stay separated for small $a$, so the zero-field kernels converge
uniformly there. Letting $a\downarrow0$ and then $\eta\downarrow0$
proves convergence at each order.

To sum over the orders, the pairing count leading to
\eqref{model:source_majorant} and the lattice bound
\eqref{model:two_point_bound} give a summable majorant, uniform for
small $a$ and $\lambda$ in compact sets. At $\lambda=1$, division by
$\E_{0,a}e^{\Phi_a(f_a)}\to Z(f)>0$ now yields
\begin{equation}\label{model:lattice_spin_limit}
 c_{\rm lat}^{-m}a^{-m/8}
 \left\langle\prod_{j=1}^m\sigma_{i_j}\right\rangle_{f,a}
 \longrightarrow\left\langle\prod_{j=1}^m\sigma(z_j)\right\rangle_f,
 \qquad ai_j\longrightarrow z_j.
\end{equation}
The same disk estimate at $a=0$ shows that
$(z_1,\ldots,z_m)\mapsto\langle\prod_{j=1}^m\sigma(z_j)\rangle_f$ is continuous
at distinct marks.

\begin{figure}[htbp]
 \centering
 {%
\begin{tikzpicture}[
  x=1cm,y=1cm,font=\small,>=stealth,
  boundary/.style={draw=blue!65!black,line width=.8pt},
  reflection/.style={draw=red!65!black,line width=.8pt,dashed},
  guide/.style={draw=black!45,line width=.4pt},
  labeltext/.style={font=\footnotesize,inner sep=1.5pt},
  panel/.style={font=\small,inner sep=2pt}
]
\path[use as bounding box] (-.15,-.35) rectangle (12.55,5.05);

\begin{scope}[shift={(2.35,2.15)}]
  \draw[boundary] (0,0) circle (1.6);
  \draw[reflection] (0,0) circle (.8);
  \path[fill=orange!28,draw=orange!75!black,line width=.5pt]
    plot[domain=20:70,samples=31,variable=\t]
      ({2.4*cos(\t)},{2.4*sin(\t)})
    --plot[domain=70:20,samples=31,variable=\t]
      ({1.95*cos(\t)},{1.95*sin(\t)})--cycle;
  \draw[guide,densely dotted] (0,0)--({2.1*cos(50)},{2.1*sin(50)});
  \fill (0,0) circle (1.2pt);
  \node[labeltext,anchor=north east] at (-.04,-.04) {$0$};
  \fill ({2.1*cos(50)},{2.1*sin(50)}) circle (1.4pt);
  \node[labeltext,anchor=west] at (1.55,1.62) {$w$};
  \node[labeltext,anchor=west] at (1.65,2.32) {example $\operatorname{supp}f$};
  \draw[guide] (1.82,2.25)--(1.75,1.86);
  \node[labeltext] at (0,-1.11) {$f=0$ on $B_R$};
  \draw[guide] (-.56,-.56)--(-1.14,-1.04);
  \node[labeltext,anchor=north east] at (-1.13,-1.03) {$R/2$};
  \draw[guide] (.02,-1.6)--(.65,-1.83);
  \node[labeltext,anchor=west] at (.65,-1.83) {$R$};
\end{scope}
\node[panel] at (2.35,4.88) {(a) Exterior source $f$};

\draw[->,line width=.7pt] (5.03,2.35)--(7.12,2.35);
\node[labeltext,align=center] at (6.08,2.87)
  {reflection in\\$|z|=R/2$};
\node[labeltext] at (6.08,1.87)
  {$\displaystyle w\mapsto\frac{(R/2)^2}{\bar w}$};

\begin{scope}[shift={(9.65,2.15)}]
  \draw[boundary,draw=black!30] (0,0) circle (1.6);
  \draw[reflection] (0,0) circle (.8);
  \draw[boundary] (0,0) circle (.4);
  \path[fill=blue!28,draw=blue!65!black,line width=.5pt]
    plot[domain=20:70,samples=31,variable=\t]
      ({(.64/1.95)*cos(\t)},{(.64/1.95)*sin(\t)})
    --plot[domain=70:20,samples=31,variable=\t]
      ({(.64/2.4)*cos(\t)},{(.64/2.4)*sin(\t)})--cycle;
  \draw[guide,densely dotted] (0,0)--({.8*cos(50)},{.8*sin(50)});
  \fill (0,0) circle (1.2pt);
  \node[labeltext,anchor=north east] at (-.03,-.03) {$0$};
  \fill ({(.64/2.1)*cos(50)},{(.64/2.1)*sin(50)}) circle (1.1pt);
  \draw[guide] ({(.64/2.1)*cos(50)},{(.64/2.1)*sin(50)})
    --(1.08,1.05);
  \node[labeltext,anchor=south] at (1.08,1.07)
    {$\displaystyle\frac{R^2}{4\bar w}$};
  \draw[guide] (-.28,.28)--(-1.16,.78);
  \node[labeltext,anchor=east] at (-1.16,.80) {$B_{R/4}$};
  \node[labeltext] at (0,-1.94)
    {$\operatorname{supp}(\Theta_{R/2}f)\subset\overline B_{R/4}$};
\end{scope}
\node[panel] at (9.65,4.88) {(b) Reflected source $\Theta_{R/2}f$};
\end{tikzpicture} %
 }
 \caption{Reflection in the circle of radius $R/2$ sends an exterior
 field vanishing on $B_R$ into $\overline B_{R/4}$.
 The colored patches show an example compact support and its image.}
 \label{fig:appendix_source_reflection}
\end{figure}
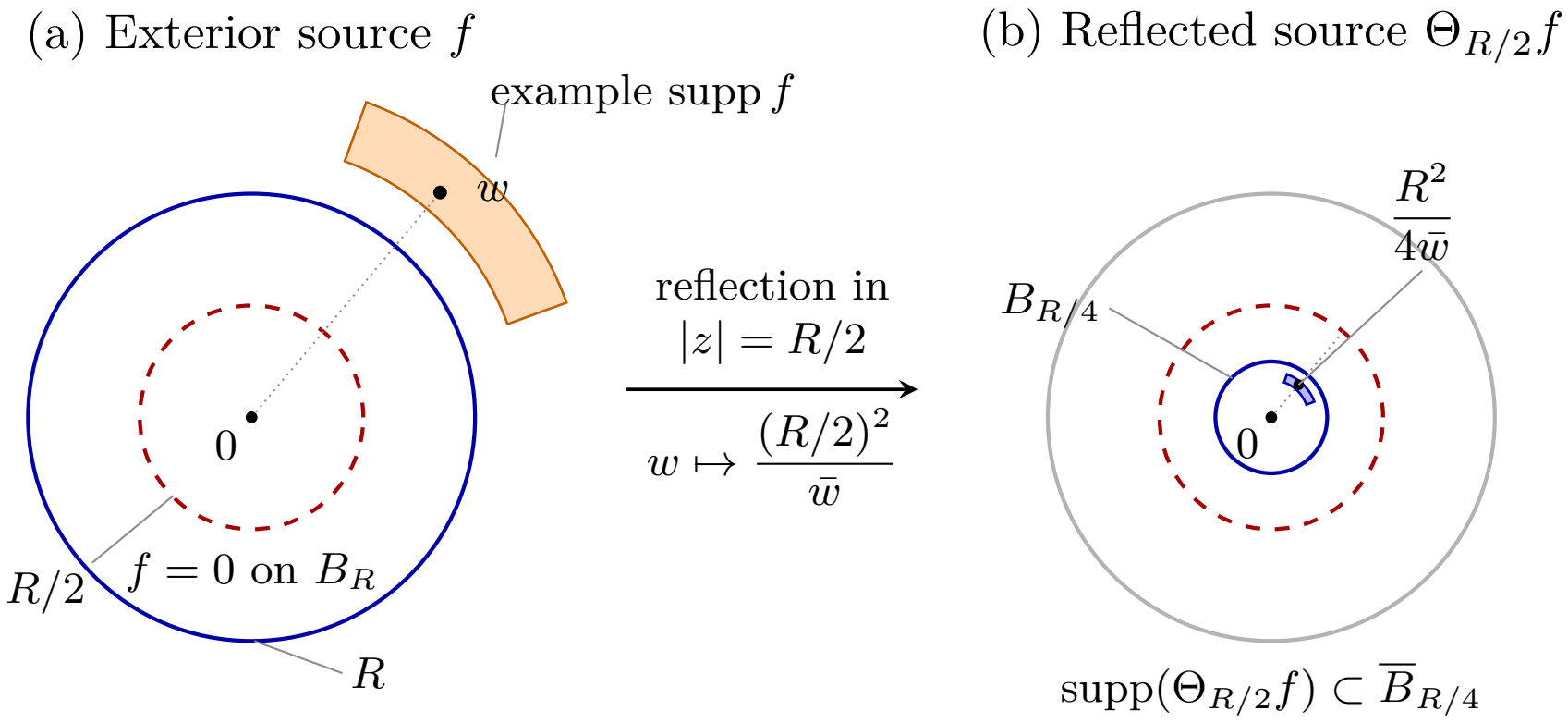

\noindent\emph{The reflected compactly supported field.}
Return to $f\ge0$ bounded and compactly supported with $f=0$ on $B_R$.
Under $w'=R^2/(4\bar w)$, the area Jacobian $(R/(2|w|))^4$ and the reflection
factor $(R/(2|w|))^{-1/4}$ from $\sigma(w')=(R/(2|w|))^{-1/4}\Theta_{R/2}\sigma(w)$
multiply to $(R/(2|w|))^{15/4}$, giving the reflected profile
\[
 (\Theta_{R/2}f)(w)
 =(R/2)^{15/4}|w|^{-15/4}f(R^2/(4\bar w)),\qquad
 \operatorname{supp}(\Theta_{R/2}f)\subset\overline B_{R/4}
\]
(see Figure~\ref{fig:appendix_source_reflection}).
Since $\operatorname{supp}f$ is compact and avoids $B_R$,
$\Theta_{R/2}f$ is bounded and supported in a compact annulus separated from
both $0$ and $\partial B_{R/2}$.
Changing variables term by term in \eqref{model:source_expansion} with $m=0$
and using M\"obius covariance of $G_{2k}$ yields
\[
 Z(\Theta_{R/2}f)=Z(f).
\]

We construct the vector representing $\langle\cdot\rangle_f$ one
Taylor coefficient at a time. For $n\ge1$ and $\eta>0$, put
\[
 v_{n,\eta}
 =\int_{\substack{w_1,\ldots,w_n\in B_{R/2}\\
                   |w_p-w_q|\ge\eta\ (p<q)}}
   \left(\prod_{j=1}^n(\Theta_{R/2}f)(w_j)\right)
   \Bigl[\prod_{j=1}^n\sigma(w_j)\Bigr]_{\rm rad,R/2}\,
   \prod_{j=1}^n\dd^2w_j.
\]
On the support of the integrand the spin product is norm continuous
and bounded by separation of the marks from one another and from
$\partial B_{R/2}$. For $0<\eta'<\eta$, expanding $\|v_{n,\eta'}-v_{n,\eta}\|_{\rm rad,R/2}^2$ by
reflection yields an integral of $G_{2n}$ against $f$ and $\Theta_{R/2}f$
restricted to configurations with at least one close pair ($|w_p-w_q|<\eta$).
Since $f,\Theta_{R/2}f,G_{2n}\ge0$, the pairing and disk estimates above give
\[
 \|v_{n,\eta'}-v_{n,\eta}\|_{\rm rad,R/2}^2\le C_{n,f,R}\eta^{7/4}
 \longrightarrow0\qquad(\eta\downarrow0),
\]
so $v_{n,\eta}$ converges in $\mathcal H_{R/2}$ to a limit denoted
$[\Phi(\Theta_{R/2}f)^n]_{\rm rad,R/2}$ (with $[\Phi(\Theta_{R/2}f)^0]_{\rm rad,R/2}=[1]_{\rm rad,R/2}$).
Passing $\eta\downarrow0$ in the reflected inner products gives
\[
 \bigl\langle[\Phi(\Theta_{R/2}f)^k]_{\rm rad,R/2},
             [\Phi(\Theta_{R/2}f)^\ell]_{\rm rad,R/2}\bigr\rangle_{\rm rad,R/2}
 =\E[\Phi(f)^k\Phi(\Theta_{R/2}f)^\ell]\ge0.
\]
Hence the Taylor partial sums satisfy
\[
 \left\|\sum_{n=N}^{M}
       \frac{[\Phi(\Theta_{R/2}f)^n]_{\rm rad,R/2}}{n!}
          \right\|_{\rm rad,R/2}^2
 \le\sum_{\substack{k,\ell\ge0\\k+\ell\ge2N}}
   \frac{\E[\Phi(f)^k\Phi(\Theta_{R/2}f)^\ell]}{k!\ell!}
 \xrightarrow[N\to\infty]{}0,
\]
because the full double sum equals $Z(f+\Theta_{R/2}f)<\infty$
(by \eqref{model:source_exponential_moments}). Define
\[
 \Psi_f=\frac1{Z(f)}\bigl[e^{\Phi(\Theta_{R/2}f)}\bigr]_{\rm rad,R/2}
 \in\mathcal H_{R/2}.
\]

By reflection, for each separated spin polynomial $A$ in $B_{R/2}$,
\[
 \langle\Psi_f,[A]_{\rm rad,R/2}\rangle_{\rm rad,R/2}=\langle A\rangle_f,\qquad
 \|\Psi_f\|_{\rm rad,R/2}^2
 =\frac{Z(f+\Theta_{R/2}f)}{Z(f)^2}
 =\frac{\E_f\bigl[e^{\Phi(\Theta_{R/2}f)}\bigr]}{Z(f)}.
\]
Set $U=B_{R/3}$ and $V=B_{R/2}$. Since
$\operatorname{supp}(\Theta_{R/2}f)\subset\overline B_{R/4}\subset U$, the
random variable $e^{\Phi(\Theta_{R/2}f)}$ is $U$-measurable. Indeed,
approximating $\Theta_{R/2}f$ in $L^2(U)$ by smooth functions
supported in $U$ gives convergence of the smeared fields in $L^2$
by local integrability of $|u-v|^{-1/4}$. Also $f=0$ on $V$.
Applying the expectation bound in Lemma~\ref{aux:local_law_comparison} (with
radius ratio $2/3$ and $p=1$) together with $Z(\Theta_{R/2}f)=Z(f)$ yields
\[
 \|\Psi_f\|_{\rm rad,R/2}^2
 \le\frac{C\,\E\bigl[e^{\Phi(\Theta_{R/2}f)}\bigr]}{Z(f)}
 =\frac{C\,Z(\Theta_{R/2}f)}{Z(f)}=C,
\]
whence the Cauchy--Schwarz inequality yields
\[
 |\langle A\rangle_f|\le C^{1/2}\|A\|_{\rm rad,R/2}.
\]

Now let $0<\varepsilon<R/8$. Rescaling $B_{R/2}$ to $B_1$
multiplies $\mathcal S_\varepsilon$ by $(R/2)^{-2}$ (from two spin factors
$(R/2)^{-1/4}$ and the normalization $(R/2)^{-7/4}$) and maps the separation to
$2\varepsilon/R<1/4$. Since $(R/2)^{-2}(2\varepsilon/R)=8\varepsilon R^{-3}$,
\eqref{ct:radial_error} yields
\[
 \|T\|_{\rm rad,R/2}=2R^{-2},\qquad
 \|\mathcal S_\varepsilon-T\|_{\rm rad,R/2}\le C\varepsilon R^{-3}.
\]
The pairing with $\Psi_f$ is continuous and linear in its second
argument. By \eqref{ct:angular} and the reflection identity for a spin pair,
\[
 \begin{aligned}
 \langle\Psi_f,\mathcal S_\varepsilon\rangle_{\rm rad,R/2}
 &=4\varepsilon^{-7/4}\int_0^{2\pi}e^{-2i\phi}
   \bigl\langle\Psi_f,[\sigma(0)\sigma(\varepsilon e^{i\phi})]_{\rm rad,R/2}
        \bigr\rangle_{\rm rad,R/2}\frac{\dd\phi}{2\pi}\\
 &=\langle\mathcal S_\varepsilon\rangle_f.
 \end{aligned}
\]
Thus $\langle T\rangle_f:=\langle\Psi_f,T\rangle_{\rm rad,R/2}
=\lim_{\varepsilon\downarrow0}\langle\mathcal S_\varepsilon\rangle_f$.
By the Cauchy--Schwarz inequality and the two norm bounds,
\begin{equation}\label{ct:compact_fusion}
 |\langle \mathcal S_\varepsilon\rangle_f-\langle T\rangle_f|
 \le C\varepsilon R^{-3},\qquad
 |\langle T\rangle_f|\le CR^{-2},
\end{equation}
uniformly in $R$ and in the nonnegative bounded, compactly supported field $f$
vanishing on $B_R$.

\noindent\emph{Exhaustion of a nonnegative field.}
Let $f\ge0$ be locally bounded near distinct marks $z_1,\ldots,z_m$.
We first show that the correlations converge along the truncations
$f_n=(f\wedge n)\1_{B_n}$ in \eqref{proof:field_truncation}.
To compare two bounded, compactly supported fields $0\le u\le v$, set
$u_t=(1-t)u+tv$ for $0\le t\le1$, take disjoint disks $B_\varepsilon(z_j)$, and
put $P_\varepsilon=\prod_{j=1}^m\bigl(X_{B_\varepsilon(z_j)}/|B_\varepsilon(z_j)|\bigr)$.
Differentiating \eqref{proof:general_source_mean} and applying
Lemma~\ref{proof:continuum_gks} yields
\[
 \frac{\dd}{\dd t}\langle P_\varepsilon\rangle_{u_t}
 =\Cov_{u_t}\bigl(P_\varepsilon,\Phi(v-u)\bigr)\ge0 .
\]
Integrating in $t\in[0,1]$, letting $\varepsilon\downarrow0$ in
\eqref{model:source_correlations}, and using continuity at distinct marks shows
that
\[
 \left\langle\prod_{j=1}^m\sigma(z_j)\right\rangle_u
 \le\left\langle\prod_{j=1}^m\sigma(z_j)\right\rangle_v.
\]
Thus the correlations increase along $f_n$.

Choose disjoint squares $U_j$ centered at $z_j$ with
$f_n\le f\le F_j<\infty$ on a neighborhood of $\overline U_j$, and take
$ai_j\to z_j$. Pinning the lattice boundary of each $U_j$ to $+1$ increases
the spin product expectation by GKS and makes the interiors independent by the
domain Markov property, so \eqref{sp:lattice_local_calculation} yields
\[
 0\le \left\langle\prod_{j=1}^m\sigma_{i_j}\right\rangle_{f_n,a}
 \le\prod_{j=1}^m\left\langle\sigma_{i_j}\right\rangle_{U_j,+,F_j,a}
 \le a^{m/8}\prod_{j=1}^m C_{U_j,F_j}.
\]
At fixed $n$, multiplying by $c_{\rm lat}^{-m}a^{-m/8}$ and letting
$a\downarrow0$ via \eqref{model:lattice_spin_limit}
bounds $\langle\prod_{j=1}^m\sigma(z_j)\rangle_{f_n}$ by
$c_{\rm lat}^{-m}\prod_j C_{U_j,F_j}$, independently of $n$. Monotonicity
therefore defines the finite limit
\begin{equation}\label{model:spin_exhaustion}
 \left\langle\prod_{j=1}^m\sigma(z_j)\right\rangle_f
 :=\lim_{n\to\infty}
    \left\langle\prod_{j=1}^m\sigma(z_j)\right\rangle_{f_n}<\infty .
\end{equation}

For any other increasing exhaustion by nonnegative bounded, compactly supported
fields $g_k\uparrow f$, fix $n$. Then $f_n\wedge g_k\uparrow f_n$
pointwise as $k\to\infty$. By \eqref{model:source_majorant} for $f_n$,
dominated convergence applies both to the series in
\eqref{model:source_expansion} and to $Z(f_n\wedge g_k)$.
Writing $S=\prod_{j=1}^m\sigma(z_j)$, we obtain
\[
 \langle S\rangle_{f_n}
 =\lim_{k\to\infty}\langle S\rangle_{f_n\wedge g_k}
 \le\lim_{k\to\infty}\langle S\rangle_{g_k}.
\]
Letting $n\to\infty$ gives $\langle S\rangle_f\le\lim_{k\to\infty}\langle S\rangle_{g_k}$,
and reversing the roles of $f_n$ and $g_k$ (fixing $k$, letting $n\to\infty$ in
$g_k\wedge f_n$, and then $k\to\infty$) proves that the two limits agree.

Now assume that $f$ vanishes on $B_R$.
Each $\langle A\rangle_{f_n}:=\langle\Psi_{f_n},A\rangle_{\rm rad,R/2}$
extends to all $A\in\mathcal H_{R/2}$ with norm at most $C$. Approximating
$A\in\mathcal H_{R/2}$ by separated spin polynomials $A'$, the uniform norm
bound and convergence on $A'$ yield
\[
 \limsup_{n,k\to\infty}
 |\langle A\rangle_{f_n}-\langle A\rangle_{f_k}|
 \le 2C\|A-A'\|_{\rm rad,R/2},
\]
and letting $A'\to A$ shows that
\[
 \langle A\rangle_{f_n}\longrightarrow\langle A\rangle_f,\qquad
 |\langle A\rangle_f|\le C\|A\|_{\rm rad,R/2}.
\]
For fixed $0<\varepsilon<R/8$, pinning the boundaries of disjoint squares of
diameter $\varepsilon/3$ around $0$ and $\varepsilon e^{i\phi}$ inside $B_{R/2}$
bounds $0\le\langle\sigma(0)\sigma(\varepsilon e^{i\phi})\rangle_{f_n}\le C_\varepsilon$
uniformly in $n$ and $\phi$. Dominated convergence in \eqref{ct:angular} thus
identifies the value of the limiting functional on $\mathcal S_\varepsilon$
with the angular average of \eqref{model:spin_exhaustion}. Passing to
$n\to\infty$ in \eqref{ct:compact_fusion} (whose constant $C$ is independent of $n$ and $\varepsilon$) yields
\begin{equation}\label{ct:uniform_fusion}
 |\langle\mathcal S_\varepsilon\rangle_f-\langle T\rangle_f|
 \le C\varepsilon R^{-3},\qquad |\langle T\rangle_f|\le CR^{-2},
\end{equation}
so in particular $\langle T\rangle_f=\lim_{\varepsilon\downarrow0}\langle\mathcal S_\varepsilon\rangle_f$.
By translation invariance, \eqref{ct:uniform_fusion} holds at any $z\in\C$
whenever $f=0$ on $B_R(z)$ and $0<\varepsilon<R/8$.
The limit is the same along any increasing exhaustion $g_k\uparrow f$,
since the two bounded functionals agree on every separated spin polynomial. In particular, taking $A=T(z)$ in the convergence of the
functionals gives
\[
 \lim_{k\to\infty}\langle T(z)\rangle_{g_k}=\langle T(z)\rangle_f.
\]

\noindent\textbf{(iii) The source Ward identity.}
Fix distinct $w_1,\ldots,w_n$ different from $z$ and choose $r>0$
so that $|w_j-z|>r$ for every $j$. Reflecting
$\prod_{j=1}^n\sigma(w_j)$ across $\partial B_r(z)$ defines a vector in the
translated radial Hilbert space $\mathcal H_r(z)$. Pairing it with
$T(z)=\lim_{\eta\downarrow0}\mathcal S_\eta(z)$ in $\mathcal H_r(z)$
(from \eqref{ct:radial_error}) defines
\[
 \left\langle T(z)\prod_{j=1}^n\sigma(w_j)\right\rangle_0
 :=\lim_{\eta\downarrow0}
   \left\langle\mathcal S_\eta(z)\prod_{j=1}^n\sigma(w_j)\right\rangle_0.
\]
We verify that this insertion satisfies the zero-field Ward identity \citep[Eq.~(2.35)]{DFSZ1987}
\begin{equation}\label{ct:spin_ward}
 \left\langle T(z)\prod_{j=1}^n\sigma(w_j)\right\rangle_0
 =\sum_{j=1}^n
 \left\{\frac1{16(z-w_j)^2}
        +\frac1{z-w_j}\partial_{w_j}\right\}G_n(w_1,\ldots,w_n),
\end{equation}
where $\partial=(\partial_x-i\partial_y)/2$.

Both sides vanish for odd $n$. For $n=0$, the two-point function
$|t|^{-1/4}$ has zero second angular mode, so both sides again vanish.
For even $n\ge2$ and $t=\eta e^{i\phi}$, set
\[
 L(t)=|t|^{1/4}G_{n+2}(z,z+t,w_1,\ldots,w_n),\qquad
 W_e=\prod_{1\le i<j\le n}|w_i-w_j|^{e_ie_j/2},\quad e_j\in\{\pm1\}.
\]

Let $p,p'$ be the signs at $z,z+t$ in \eqref{model:correlation}.
The factor involving the distance between the two added marks in
$L(t)^2$ is $|t|^{(1+pp')/2}$. For $p'=-p$, the remaining signs satisfy
$\sum_j e_j=0$, and the factors joining the pair to the other marks are
\[
 \prod_{j=1}^n
 \left|\frac{z+t-w_j}{z-w_j}\right|^{-pe_j/2}
 =\exp\!\left(-\frac p2\sum_j e_j\log\left|1+\frac t{z-w_j}\right|\right).
\]
Summing over $p=\pm1$ produces the hyperbolic cosine below. For $p'=p$,
we have $\sum_j e_j=-2p$. After removing $|t|$, the sum of these terms,
denoted by $D_{\rm eq}(t)$, is real analytic near zero since $z\ne w_j$.
Thus
\[
 L(t)^2=2^{-n/2}\sum_{\sum_j e_j=0}W_e
 \cosh\!\left(\frac12\sum_j e_j
              \log\left|1+\frac{t}{z-w_j}\right|\right)
       +|t|D_{\rm eq}(t).
\]

Put
\[
 B_e=\sum_{j=1}^n\frac{e_j}{z-w_j}.
\]
The argument of $\cosh$ is $\tfrac12\Ree(tB_e)+O(|t|^2)$.
Using $\cosh x=1+x^2/2+O(x^4)$ and taking the square root about
$G_n^2>0$ gives, uniformly in $\phi$,
\[
 L(t)=G_n+\frac{2^{-n/2}}{16G_n}\sum_{\sum_j e_j=0}W_e(\Ree(tB_e))^2
      +|t|\bigl(c_0+c_1|t|+c_2t+\bar c_2\bar t\bigr)+O(|t|^3),
\]
where $|t|(c_0+c_1|t|+c_2t+\bar c_2\bar t)$ (with $c_1|t|^2$ arising
from the $(|t|D_{\rm eq}(0))^2$ term in the square-root expansion) contains
only angular modes $0$ and $\pm1$. Since
\[
 \int_0^{2\pi}e^{-2i\phi}\bigl(\Ree(\eta e^{i\phi}B_e)\bigr)^2\frac{\dd\phi}{2\pi}
 =\frac{\eta^2B_e^2}{4},
\]
multiplication by $4/\eta^2$ in \eqref{ct:angular} leaves only an
$O(\eta)$ error from $O(|t|^3)$. Thus
\begin{equation}\label{ct:spin_ward_sum}
 \left\langle T(z)\prod_{j=1}^n\sigma(w_j)\right\rangle_0
 =\lim_{\eta\downarrow0}\frac4{\eta^2}
       \int_0^{2\pi}e^{-2i\phi}L(\eta e^{i\phi})\frac{\dd\phi}{2\pi}
 =\frac{2^{-n/2}}{16G_n}\sum_{\sum_j e_j=0}W_eB_e^2 .
\end{equation}

To evaluate the right-hand side of \eqref{ct:spin_ward}, use
$\partial_{w_j}G_n=(2G_n)^{-1}\partial_{w_j}(G_n^2)$ together with
\[
 G_n^2=2^{-n/2}\sum_{\sum_j e_j=0}W_e,\qquad
 \partial_{w_j}\log W_e=\frac14\sum_{i\ne j}\frac{e_ie_j}{w_j-w_i},
\]
and combine the $(i,j)$ and $(j,i)$ terms using
\[
 \frac{1}{(z-w_i)(w_i-w_j)}+\frac{1}{(z-w_j)(w_j-w_i)}
 =\frac{(z-w_i)^{-1}-(z-w_j)^{-1}}{w_i-w_j}
 =\frac{1}{(z-w_i)(z-w_j)}.
\]
The result is
\[
 \frac{2^{-n/2}}{16G_n}\sum_{\sum_j e_j=0}W_e
 \left[\sum_{j=1}^n\frac1{(z-w_j)^2}
      +2\sum_{1\le i<j\le n}\frac{e_i e_j}{(z-w_i)(z-w_j)}\right].
\]
Since $e_j^2=1$, the bracket equals $B_e^2$, proving \eqref{ct:spin_ward}.

\noindent\emph{The critical stress two-point function.}
To compute $\langle T(z)T(0)\rangle_0$, we take $n=2$, $w_1=0$ and
$w_2=w$ in \eqref{ct:spin_ward}. Since $G_2(0,w)=|w|^{-1/4}$,
\[
 \left.\partial_{w_1}G_2(w_1,w)\right|_{w_1=0}
 =-\partial_wG_2(0,w)=\frac1{8w}|w|^{-1/4}.
\]
Substitution gives
\[
 |w|^{1/4}\langle T(z)\sigma(0)\sigma(w)\rangle_0
 =\frac1{16z^2}+\frac1{16(z-w)^2}
   +\frac1{8w}\!\left(\frac1z-\frac1{z-w}\right)
 =\frac{w^2}{16z^2(z-w)^2}.
\]
Fix $0<\eta<|z|$ and put $w=\eta e^{i\phi}$.
For the pair at $z$, the $O(\varepsilon)$ error preceding \eqref{ct:spin_ward_sum} is uniform in
$\phi$, since $|w|=\eta$ and $|z-w|\ge |z|-\eta>0$.
We may therefore let $\varepsilon\downarrow0$ inside the angular average
at $0$. By \eqref{ct:angular} and the preceding identity,
\[
 \lim_{\varepsilon\downarrow0}
 \langle\mathcal S_\varepsilon(z)\mathcal S_\eta(0)\rangle_0
 =\frac1{4z^2}\int_0^{2\pi}(z-\eta e^{i\phi})^{-2}\,\frac{\dd\phi}{2\pi}.
\]
The mean-value property of $w\mapsto(z-w)^{-2}$ gives $1/(4z^4)$
for every such $\eta$. Taking the second limit defines
\begin{equation}\label{ct:fused_stress_two_point}
 \langle T(z)T(0)\rangle_0
 :=\lim_{\eta\downarrow0}\lim_{\varepsilon\downarrow0}
    \langle\mathcal S_\varepsilon(z)\mathcal S_\eta(0)\rangle_0
 =\frac1{4z^4},\qquad z\ne0.
\end{equation}

\noindent\emph{Integration against a smooth field.}
Let $f\in C_c^\infty(\R^2)$ be real and vanish on $B_R(z)$, and put
$K=\operatorname{supp}f$. In the construction of $\Psi_f$ in
part~\textup{(ii)}, replacing $f$ by $|f|$ bounds the absolute values
of the inner products of the unnormalized Taylor coefficients. Thus the
series still converges in $\mathcal H_{R/2}(z)$, and $Z(f)>0$.
Since $|z-w_j|\ge R$ on $K^n$, we have $|B_e|\le n/R$, so
\eqref{ct:spin_ward_sum} gives
\[
 \left|\left\langle T(z)\prod_{j=1}^n\sigma(w_j)\right\rangle_0\right|
 \le\frac{n^2}{16R^2}G_n(w_1,\ldots,w_n).
\]
Since
\[
 \sum_{n\ge0}\frac{n^2}{n!}\int_{K^n}G_n(w_1,\ldots,w_n)
   \prod_{j=1}^n|f(w_j)|\dd^2w_j
 =\left.(\lambda\partial_\lambda)^2Z(\lambda|f|)\right|_{\lambda=1}<\infty
\]
by \eqref{model:source_majorant}, we may remove the separation cutoff
in the pairing of each Taylor coefficient with $T(z)$ by dominated
convergence. Summation then gives
\[
 \langle T(z)\rangle_f
 =\frac1{Z(f)}\sum_{n\ge0}\frac1{n!}
   \int_{K^n}
      \left\langle T(z)\prod_{j=1}^n\sigma(w_j)\right\rangle_0
      \prod_{j=1}^nf(w_j)\dd^2w_j.
\]

To integrate by parts in $w_i$ in \eqref{ct:spin_ward}, note first from
\eqref{model:correlation} and the formula for
$\partial_{w_i}\log W_e$ above that
\begin{equation}\label{ct:correlation_derivative}
 |\partial_{w_i}G_n|
 \le\frac{G_n}{8}\sum_{j\ne i}|w_i-w_j|^{-1}.
\end{equation}
In \eqref{sp:continuum_pairing}, multiplying by $|w_i-w_j|^{-1}$ produces one of the
two factors
\[
 |w_i-w_j|^{-5/4},\qquad
 |w_k-w_i|^{-1/4}|w_i-w_j|^{-1}|w_j-w_\ell|^{-1/4},
\]
according as $i,j$ form a pair or have distinct partners $k,\ell$.
In the latter case integrate over $w_k,w_\ell$ first. The remaining
singularities are integrable since
\[
 \int_0^1(r^{-5/4}+r^{-1})r\,\dd r<\infty .
\]

Choose an open disk $B_M$ with $K\Subset B_M$. The function
$w_i\mapsto f(w_i)/(z-w_i)$ extends smoothly by zero across $z$ and
vanishes near $\partial B_M$. Applying the divergence
theorem in $w_i$ on the perforated disk
$B_M\setminus\bigcup_{j\ne i}\overline{B_\eta(w_j)}$ leaves only circular
arcs contained in $\bigcup_{j\ne i}\partial B_\eta(w_j)$, each contributing at
most
\[
 \int_{K^{n-1}}\int_{|w_i-w_j|=\eta}
   \frac{|f(w_i)|}{|z-w_i|}G_n
   \prod_{k\ne i}|f(w_k)|\dd\ell(w_i)\prod_{k\ne i}\dd^2w_k
 \le C_{f,z,n}(\eta^{3/4}+\eta)\longrightarrow0
 \qquad(\eta\downarrow0).
\]
For a paired $i,j$ the bound uses $2\pi\eta\cdot\eta^{-1/4}=O(\eta^{3/4})$, whereas for
distinct partners integrating over them first yields $2\pi\eta\cdot O(1)=O(\eta)$.
Transferring $\partial_{w_i}$ to $f(w_i)/(z-w_i)$ introduces a minus sign, and
combining with the double pole in \eqref{ct:spin_ward} produces
\[
 \frac{f(w)}{16(z-w)^2}-\partial_w\!\left(\frac{f(w)}{z-w}\right)
 =-\frac{15}{16}\frac{f(w)}{(z-w)^2}-\frac{\partial f(w)}{z-w}.
\]

To sum over $n$ inside the integral, fix $u>\|f\|_\infty+\|\partial f\|_\infty$.
Since $|z-w|\ge R$ on $K$, the sum of absolute integrals is bounded by
\[
 C_{f,R}\sum_{n\ge1}\frac{u^{n-1}}{(n-1)!}\int_{K^n}G_n
      \prod_{j=1}^n\dd^2w_j
 \le C_{f,R}\E\bigl[|X_K|e^{u|X_K|}\bigr]<\infty,
\]
where finiteness follows from
$|X_K|e^{u|X_K|}\le e^{(u+1)|X_K|}$ and \eqref{model:source_exponential_moments}.
We may therefore sum under the integral. By symmetry the $n$ equal
terms have total weight $n/n!=1/(n-1)!$. Keeping $w$ fixed and using
\eqref{sp:mean_source_series}, we obtain
\[
 \sum_{n\ge1}\frac1{(n-1)!}\int_{K^{n-1}}
 G_n(w,w_2,\ldots,w_n)\prod_{j=2}^n f(w_j)\dd^2w_j
 =Z(f)\mu_f(w).
\]
Dividing by $Z(f)$ gives
\begin{equation}\label{ct:source_ward}
 \langle T(z)\rangle_f
 =-\frac{15}{16}\int_{\R^2}\frac{f(w)\mu_f(w)}{(z-w)^2}\dd^2w
  -\int_{\R^2}\frac{\mu_f(w)\partial f(w)}{z-w}\dd^2w.
\end{equation}

\noindent\emph{Polygonal indicators and circular holes.}
Suppose $f_k\to f$ in $L^1$ with common compact support and common $L^\infty$
bound. If $\|f_k-f\|_1>0$, split at $r_k=\|f_k-f\|_1^{1/2}$ to obtain
\[
 \sup_{z\in\R^2}\int_{\R^2}|f_k(w)-f(w)|\,|z-w|^{-1/4}\dd^2w
 \le Cr_k^{7/4}+r_k^{-1/4}\|f_k-f\|_1
 \le C\|f_k-f\|_1^{7/8}.
\]
For $\|f_k-f\|_1=0$ the integral vanishes. At each fixed order in
\eqref{model:source_expansion}, write
\[
 \prod_{j=1}^nf_k(w_j)-\prod_{j=1}^nf(w_j)
 =\sum_{\ell=1}^n(f_k-f)(w_\ell)
       \prod_{j<\ell}f_k(w_j)\prod_{j>\ell}f(w_j).
\]
In each pairing of \eqref{sp:continuum_pairing}, integration in $w_\ell$
costs at most $C\|f_k-f\|_1^{7/8}$, uniformly in its partner.
The remaining integrals are bounded uniformly in $k$ for fixed $m,n$
and a fixed lower bound on the mark separation. The majorant \eqref{model:source_majorant} controls the
series tails (including $m=0$, where $Z(\lambda f_k)\to Z(\lambda f)$), and
division yields
\begin{equation}\label{ct:source_L1_convergence}
 \left\langle\prod_{j=1}^m\sigma(z_j)\right\rangle_{\lambda f_k}
 \longrightarrow
 \left\langle\prod_{j=1}^m\sigma(z_j)\right\rangle_{\lambda f}
\end{equation}
locally uniformly for separated marks whenever $Z(\lambda f)\ne0$.

Now take $f=h\1_D$ ($h>0$), where $D$ is a bounded polygon with finitely many
disjoint closed disks removed from its interior and $f=0$ on $B_R(z)$. Let
$f_\eta=f*q_\eta$ ($0<\eta<R/2$) be the mollification in
\eqref{ward:indicator_mollification}, so $f_\eta=0$ on $B_{R/2}(z)$.
Applying \eqref{sp:local_source_average} at each point and using
the preceding $L^1$ estimate for the kernel,
\[
 \|\mu_{f_\eta}-\mu_f\|_\infty\le C\|f_\eta-f\|_1^{7/8}\longrightarrow0
 \qquad(\eta\downarrow0),
\]
whence the bulk integral in \eqref{ct:source_ward} satisfies
\[
 \left|\int_{\R^2}\frac{f_\eta(w)\mu_{f_\eta}(w)-f(w)\mu_f(w)}{(z-w)^2}\dd^2w\right|
 \le\frac4{R^2}\bigl(\|f_\eta\|_1\|\mu_{f_\eta}-\mu_f\|_\infty
                     +\|\mu_f\|_\infty\|f_\eta-f\|_1\bigr)
 \longrightarrow0.
\]
For the boundary integral, the total variation bound in
\eqref{ward:indicator_mollification} gives
\[
 \left|\int_{\R^2}\frac{\mu_{f_\eta}(w)-\mu_f(w)}{z-w}\,
                         \partial f_\eta(w)\,\dd^2w\right|
 \le \frac{2}{R}\|\mu_{f_\eta}-\mu_f\|_\infty
                 \int_{\R^2}|\partial f_\eta(w)|\,\dd^2w\longrightarrow0,
\]
so it remains to treat the fixed mean $\mu_f$. Choose $\chi\in C_c^\infty(\C\setminus\{z\})$
equal to one near $\overline D$, so that $\chi\equiv1$ on
$\operatorname{supp}(\partial f_\eta)$ for all sufficiently small $\eta$.
Since $\mu_f$ is continuous on $\R^2$ by part~\textup{(ii)}, we have
$\chi(w)\mu_f(w)/(z-w)\in C_c(\R^2)$, and testing
\eqref{ward:indicator_mollification} against it yields
\[
 \int_{\R^2}\frac{\mu_f(w)}{z-w}\,\partial f_\eta(w)\,\dd^2w
 \longrightarrow\int_{\partial D}\frac{\mu_f(w)}{z-w}\,\partial f(\dd w).
\]

For the left-hand side of \eqref{ct:source_ward}, fix $0<\varepsilon<R/16$.
By \eqref{ct:source_L1_convergence} with $m=2$, the correlations at
$z,w$ converge uniformly on $|w-z|=\varepsilon$ as $\eta\downarrow0$,
so $\langle\mathcal S_\varepsilon(z)\rangle_{f_\eta}\to
\langle\mathcal S_\varepsilon(z)\rangle_f$. Applying \eqref{ct:uniform_fusion}
with radius $R/2$ to both fields yields
\[
 \limsup_{\eta\downarrow0}
 \bigl|\langle T(z)\rangle_{f_\eta}-\langle T(z)\rangle_f\bigr|
 \le C\varepsilon R^{-3}\xrightarrow[\varepsilon\downarrow0]{}0.
\]
Passing $\eta\downarrow0$ in \eqref{ct:source_ward} and
substituting $-\partial f=\tfrac h2(n_x-in_y)\,\dd\ell$ on $\partial D$ from
\eqref{ward:indicator_measure} therefore gives
\begin{equation}\label{ct:indicator_ward}
 \begin{aligned}
 \langle T(z)\rangle_f
 &=-\frac{15h}{16}\int_D\frac{\mu_f(w)}{(z-w)^2}\,\dd^2w
   -\int_{\partial D}\frac{\mu_f(w)}{z-w}\,\partial f(\dd w)\\
 &=-\frac{15h}{16}\int_D\frac{\mu_f(w)}{(z-w)^2}\,\dd^2w
   +\frac h2\int_{\partial D}\frac{(n_x-in_y)\mu_f(w)}{z-w}\,\dd\ell(w).
 \end{aligned}
\end{equation}

\noindent\textbf{(iv) Filling a field-free hole and triangle exhaustion.}
We first estimate the error in filling a disk, uniformly in the
side lengths of the polygon. By translation we may center the disk
at $0$. For a bounded convex polygon $D$ with at most $N$ sides, take
\[
 B_{2b}\subset D,\qquad 0<b\le1,\qquad 0<\delta<b/4,\qquad
 f=h\1_D,\quad f_\delta=h\1_{D\setminus B_\delta},\quad h>0.
\]
Scaling the integration variables in \eqref{sp:mean_source_series}
and in the expansion of $Z(f)$ by $h^{8/15}$ absorbs the field strength
since $(h^{8/15})^{2-1/8}=h$. The additional spin at $w$ contributes
$(h^{8/15})^{1/8}$, so
\begin{equation}\label{ct:mean_source_scaling}
 \mu_{h\1_D}(w)
 =h^{1/15}\mu_{h^{8/15}D}(h^{8/15}w),
\end{equation}
and similarly for $D\setminus B_\delta$. Each side meets any $B_s(x)$ in
length at most $2s$, so $\ell(\partial D\cap B_s(x))\le2Ns$, a bound
invariant under dilations of $D$. By \eqref{ct:mean_source_scaling} and the proof of
\eqref{sp:holder}, the H\"older constant depends only on $h,N$.
For distances that exceed $1$ after scaling, the bound
$0\le\mu_{h\1_D}\le Bh^{1/15}$ suffices.
For $0<\eta<b$,
\[
 \int_{\eta<|w|<b} w^{-2}\,\dd^2w
 =\int_\eta^b\!\int_0^{2\pi}r^{-1}e^{-2i\phi}\,\dd\phi\,\dd r=0 .
\]
We may therefore subtract $\mu_f(0)$ near the origin and use
\[
 \frac{|\mu_f(w)-\mu_f(0)|}{|w|^2}\le C_{h,N}|w|^{-2+1/7}
 \qquad(0<|w|<b),
\]
so the filled Ward functional at $0$,
\begin{equation}\label{ct:filled}
 \widetilde{\Tcal}_f(0)
 =-\frac{15}{16}\pv\int_D\frac{h\mu_f(w)}{w^2}\dd^2w
   +\int_{\partial D}\frac{\mu_f(w)}w\,\partial f(\dd w),
\end{equation}
is well defined. We next show that it is the limit of
$\langle T(0)\rangle_{f_\delta}$ as $\delta\downarrow0$.
In estimating the error, $C$ depends only on $h,b,N$.

For any $w$, the integral of $|w-v|^{-1/4}$ over $B_\delta$ is at most
its integral over $B_\delta(w)$, equal to $(8\pi/7)\delta^{7/4}$,
while for $|w|\ge2\delta$ (in particular, outside $B_b$ and on $\partial D$,
since $0<\delta<b/4$) we have $|w-v|\ge|w|/2$ on $B_\delta$. Since
$f_\delta\le f$, the pointwise comparison \eqref{sp:local_source_average} yields
\begin{equation}\label{ct:hole_response}
 0\le\mu_f(w)-\mu_{f_\delta}(w)
 \le h\int_{B_\delta}|w-v|^{-1/4}\dd^2v
 \le\begin{cases}
 C\delta^{7/4},&\text{all }w,\\
 C\delta^2|w|^{-1/4},&|w|\ge2\delta.
 \end{cases}
\end{equation}
On the inner circle $w=\delta e^{i\phi}$, the outward normal of
$D\setminus\overline{B_\delta}$ is $-e^{i\phi}$, so
\eqref{ward:indicator_measure} yields
\[
 \partial(f_\delta-f)=\frac h2 e^{-i\phi}\delta\,\dd\phi,\qquad
 w^{-1}\partial(f_\delta-f)=\frac h2 e^{-2i\phi}\dd\phi.
\]
Applying \eqref{ct:indicator_ward} to $D\setminus\overline B_\delta$
at $z=0$ gives
\[
 \langle T(0)\rangle_{f_\delta}
 =-\frac{15}{16}\int_{D\setminus B_\delta}
                    \frac{h\mu_{f_\delta}(w)}{w^2}\dd^2w
  +\int_{\partial D}\frac{\mu_{f_\delta}(w)}w\,\partial f(\dd w)
  +\frac h2\int_0^{2\pi}e^{-2i\phi}
                   \mu_{f_\delta}(\delta e^{i\phi})\dd\phi.
\]
Subtracting \eqref{ct:filled} from this formula for $\langle T(0)\rangle_{f_\delta}$, we obtain
\[
 \begin{aligned}
 \langle T(0)\rangle_{f_\delta}-\widetilde{\Tcal}_f(0)
 ={}&\frac{15}{16}\pv\int_{B_\delta}\frac{h\mu_f(w)}{w^2}\dd^2w
   +\frac{15}{16}\int_{D\setminus B_\delta}
       \frac{h[\mu_f(w)-\mu_{f_\delta}(w)]}{w^2}\dd^2w\\
 &+\int_{\partial D}\frac{\mu_{f_\delta}(w)-\mu_f(w)}w\,\partial f(\dd w)
  +\frac h2\int_0^{2\pi}e^{-2i\phi}
       \mu_{f_\delta}(\delta e^{i\phi})\dd\phi\\
 =:{}&\mathrm{I}_\delta+\mathrm{II}_\delta+\mathrm{III}_\delta+\mathrm{IV}_\delta.
 \end{aligned}
\]

By H\"older continuity and $\int_0^\delta r^{-1+1/7}\,\dd r=7\delta^{1/7}$,
\[
 |\mathrm{I}_\delta|
 =\frac{15h}{16}\left|\int_{B_\delta}
       \frac{\mu_f(w)-\mu_f(0)}{w^2}\dd^2w\right|
 \le C\delta^{1/7}.
\]
Splitting $D\setminus B_\delta$ at $|w|=b$ and applying \eqref{ct:hole_response} gives
\[
 |\mathrm{II}_\delta|
 \le C\delta^{7/4}\int_\delta^b r^{-1}\,\dd r
      +C\delta^2\int_b^\infty r^{-5/4}\,\dd r
 \le C\delta^{7/4}\log(b/\delta)+C\delta^2b^{-1/4}.
\]
On the supporting line of each side, measure signed distance $s$ from
the perpendicular projection of $0$. Since $B_{2b}\subset D$, we have
$|w|^2\ge4b^2+s^2$. Apply \eqref{ct:hole_response} and extend each
nonnegative integral to the full line to obtain
\[
 |\mathrm{III}_\delta|
 \le CN\delta^2\int_\R(4b^2+s^2)^{-5/8}\dd s
 \le C\delta^2.
\]
To estimate $\mathrm{IV}_\delta$, write
\[
 \mu_{f_\delta}(w)
 =[\mu_{f_\delta}(w)-\mu_f(w)]+[\mu_f(w)-\mu_f(0)]+\mu_f(0),
 \qquad w=\delta e^{i\phi}.
\]
Here $\mu_f(0)$ integrates to zero against $e^{-2i\phi}$, while
\eqref{ct:hole_response} and H\"older continuity \eqref{sp:holder} bound the two
bracketed differences by $C\delta^{7/4}$ and $C\delta^{1/7}$, respectively, giving
\[
 |\mathrm{IV}_\delta|\le C\bigl(\delta^{7/4}+\delta^{1/7}\bigr).
\]
Adding the bounds on $\mathrm{I}_\delta,\ldots,\mathrm{IV}_\delta$ yields
\begin{equation}\label{ct:fill_error}
 |\langle T(0)\rangle_{f_\delta}-\widetilde{\Tcal}_f(0)|
 \le C\left[
       \delta^{1/7}+\delta^{7/4}(1+\log(b/\delta))+\delta^2\right]
 \le C\delta^{1/7}.
\end{equation}

\noindent\emph{Exhausting the wedge by triangles.}
Now exhaust $W_\theta$ by the triangles
\[
 D_M=W_\theta\cap\{w:\Ree(e^{-i\theta/2}w)<M\},\qquad M\to\infty.
\]
To control the tails as $M\to\infty$, we subtract the bulk and
flat-boundary means from the two integrals over $D_M$ and $\partial D_M$. For $z\in E_\theta$, testing
\eqref{ward:indicator_derivative} against a smooth function of compact
support equal to $(z-w)^{-1}$ near $\overline{D_M}$ gives
\[
 \int_{\partial D_M}\frac{\partial\1_{D_M}(\dd w)}{z-w}
 =-\int_{D_M}(z-w)^{-2}\,\dd^2w.
\]
For $z\in D_M$ we apply the same formula on
$D_M\setminus\overline{B_\eta(z)}$. The inner circle contributes
$-\tfrac12\int_0^{2\pi}e^{-2i\phi}\dd\phi=0$, so the identity holds
with a principal value as $\eta\downarrow0$. In both cases,
\[
 -\frac{15B}{16}h^{16/15}
 \left[
   \pv\int_{D_M}(z-w)^{-2}\,\dd^2w
   +\int_{\partial D_M}\frac{\partial\1_{D_M}(\dd w)}{z-w}
 \right]=0.
\]
Subtracting this expression from \eqref{ct:indicator_ward} for
$z\in E_\theta$ and from \eqref{ct:filled} translated to $z\in D_M$
gives
\[
 \begin{aligned}
 \begin{cases}
 \langle T(z)\rangle_{h\1_{D_M}}, & z\in E_\theta,\\
 \widetilde{\Tcal}_{h\1_{D_M}}(z), & z\in D_M,
 \end{cases}
 ={}&\frac{15h}{16}\operatorname{pv}\int_{D_M}
      \frac{Bh^{1/15}-\mu_{h\1_{D_M}}(w)}{(z-w)^2}\,\dd^2w\\
 &\qquad+h\int_{\partial D_M}
      \frac{(15B/16)h^{1/15}-\mu_{h\1_{D_M}}(w)}{z-w}\,
      \partial\1_{D_M}(\dd w).
 \end{aligned}
\]

We bound the parts of these integrals outside $B_{M_0}$ uniformly
in $M$. Fix $h>0$ and $t\ge M_0\ge4(1+|z|)$,
so that $|z-w|\ge t/2$ on the shell $B_{2t}\setminus B_t$. Partitioning $D_M$
according to the nearest supporting line, \eqref{ct:mean_source_scaling} and
\eqref{sp:pointwise_screening} bound the bulk deficit at distance $r$ from that
line by $C_he^{-c_hr}$ uniformly in $M$ (since $D_M=MD_1$ is a dilation of the
fixed triangle $D_1$). Because every line segment in $B_{2t}$ has length at
most $4t$, summing over the three sides yields
\[
 \int_{D_M\cap(B_{2t}\setminus B_t)}
   \frac{Bh^{1/15}-\mu_{h\1_{D_M}}(w)}{|z-w|^2}\dd^2w
 \le \frac{4}{t^2}\cdot 3\cdot4t\int_0^\infty C_he^{-c_hr}\dd r
 \le \frac{C_h'}{t}.
\]
On each side of $\partial D_M$, let $s$ be the arclength distance to the
nearer endpoint. Fix $s$ on the open side and let the inward normal distance
tend to zero in \eqref{sp:tangent_bound}. Continuity in \eqref{sp:holder},
the contact value \eqref{sp:contact_value}, and scaling then give, uniformly in
$M$,
\[
 0\le(15B/16)h^{1/15}-\mu_{h\1_{D_M}}(w)
 \le C_{h,\theta}(1+s)^{-2}\log^{15/8}(2+s),
\]
and $|z-w|^{-1}\le2/M_0$ outside $B_{M_0}$. For the area integral
we sum over $t=2^jM_0$, $j\ge0$. For the boundary integral we split
each side at its midpoint and integrate in $s$. The bounds for the
area and for each half-side are, respectively,
\[
 C_h'\sum_{j\ge0}(2^jM_0)^{-1}=\frac{2C_h'}{M_0},\qquad
 \frac{2C_{h,\theta}}{M_0}\int_0^\infty
 \frac{\log^{15/8}(2+s)}{(1+s)^2}\,\dd s<\infty.
\]
Adding the area and six half-side bounds gives
\begin{equation}\label{ct:triangle_absolute_tails}
 \begin{aligned}
 &\int_{D_M\setminus B_{M_0}}
       \frac{Bh^{1/15}-\mu_{h\1_{D_M}}(w)}{|z-w|^2}\dd^2w\\
 &\quad+\int_{\partial D_M\setminus B_{M_0}}
       \frac{|(15B/16)h^{1/15}-\mu_{h\1_{D_M}}(w)|}{|z-w|}\dd\ell(w)
 \le \frac{C_{h,\theta}}{M_0},\qquad M\ge2M_0 .
 \end{aligned}
\end{equation}

\noindent\emph{Exterior observation point.}
Fix $z\in E_\theta$, set $h=1$, and put $d=\operatorname{dist}(z,W_\theta)>0$.
For this exterior point the subtracted Ward formula reads
\[
 \langle T(z)\rangle_{\1_{D_M}}
 =\frac{15}{16}\int_{D_M}\frac{B-\mu_{D_M}(w)}{(z-w)^2}\dd^2w
  +\int_{\partial D_M}\frac{15B/16-\mu_{D_M}(w)}{z-w}\,
       \partial\1_{D_M}(\dd w).
\]
Fix $R\ge4(1+|z|)$. For $M\ge2R$,
\[
 \begin{gathered}
 D_M\cap B_R=W_\theta\cap B_R,\qquad
 (\partial\1_{D_M})\big|_{B_R}=(\partial\1_{W_\theta})\big|_{B_R},\\
 0\le\mu_{D_M}(w)\uparrow\mu_{W_\theta}(w)\le B,\qquad
 |z-w|^{-1}\le d^{-1}\quad(w\in\overline{W_\theta}).
 \end{gathered}
\]
Thus both integrals on $B_R$ converge by dominated convergence.
By \eqref{ct:triangle_absolute_tails} their tails are bounded in
absolute value by $C_\theta/R$, uniformly for $M\ge2R$. Fatou's
lemma, applied on the wedge and on its two rays, gives the same
bound in the limit. Letting $M\to\infty$ and then $R\to\infty$ yields
the right-hand side of \eqref{pg:exterior_wedge_ward}.

The fields $\1_{D_M}\uparrow\1_{W_\theta}$ all vanish on $B_{d/2}(z)$.
The convergence of the radial functionals in part~\textup{(ii)} therefore
gives
\[
 \lim_{M\to\infty}\langle T(z)\rangle_{\1_{D_M}}
 =\langle T(z)\rangle_{\1_{W_\theta}}=\Tcal_\theta(z).
\]
Comparing the limits proves \eqref{pg:exterior_wedge_ward}.

\noindent\emph{Interior observation point.}
Fix $h>0$. For $z\in W_\theta$, fix $0<b\le1$ with $B_{2b}(z)\subset W_\theta$ and
$0<\delta<b/4$. For large $M$, the disk $B_{2b}(z)$ lies in $D_M$.
For $w\in B_b(z)$, subtract the value of the bulk deficit
$Bh^{1/15}-\mu_{h\1_{D_M}}(z)$ at the center. The integral of this constant
against $(z-w)^{-2}$ vanishes on each concentric annulus, and
\[
 \frac{|\mu_{h\1_{D_M}}(z)-\mu_{h\1_{D_M}}(w)|}{|z-w|^2}
 \le C_h|z-w|^{-2+1/7},
\]
which is integrable since $\int_0^b s^{-1+1/7}\dd s=7b^{1/7}$.
Dominated convergence therefore applies on $B_b(z)$.

Fix $M_0\ge4(1+|z|)$. On $B_{M_0}\setminus B_b(z)$ both kernels
are bounded. For large $M$ the triangles and the wedge agree there,
so convergence of the means gives convergence of both integrals.
Outside $B_{M_0}$, \eqref{ct:triangle_absolute_tails} bounds the sum
of the absolute integrals by $C_{h,\theta}/M_0$ for $M\ge2M_0$.
Fatou's lemma gives the same bound for the wedge.

Letting $M\to\infty$ at fixed $M_0$, then $M_0\to\infty$, we obtain
the following limit of $\widetilde{\Tcal}_{h\1_{D_M}}(z)$,
\[
 \begin{aligned}
 \widetilde{\Tcal}_{h\1_{W_\theta}}(z)
 &:=
 \frac{15h}{16}\pv\int_{W_\theta}
      \frac{Bh^{1/15}-\mu_{h\1_{W_\theta}}(w)}{(z-w)^2}\,\dd^2w\\
 &\quad+h\int_{\partial W_\theta}
      \frac{(15B/16)h^{1/15}-\mu_{h\1_{W_\theta}}(w)}{z-w}\,
      \partial\1_{W_\theta}(\dd w).
 \end{aligned}
\]
At fixed $\delta$, all the fields $h\1_{D_M\setminus B_\delta(z)}$
vanish on $B_\delta(z)$. Applying part~\textup{(ii)} to this increasing
exhaustion gives
\[
 \langle T(z)\rangle_{h\1_{D_M\setminus B_\delta(z)}}
 \longrightarrow\langle T(z)\rangle_{h\1_{W_\theta\setminus B_\delta(z)}}.
\]
The error in \eqref{ct:fill_error}, translated to $z$, is uniform
in $M$ and $\theta$ because $N=3$ and $B_{2b}(z)\subset D_M$ for
all large $M$. Passing to the limit in that estimate, we obtain
\begin{equation}\label{ct:wedge_fill_error}
 \left|\langle T(z)\rangle_{h\1_{W_\theta\setminus B_\delta(z)}}
          -\widetilde{\Tcal}_{h\1_{W_\theta}}(z)\right|
 \le C_{h,b}\delta^{1/7}.
\end{equation}
Setting $h=1$ and letting $\delta\downarrow0$ establishes
\eqref{pg:interior_filled_ward}, with
\[
 \widetilde{\Tcal}_\theta(z)
 =\widetilde{\Tcal}_{\1_{W_\theta}}(z)
 =\lim_{\delta\downarrow0}\lim_{M\to\infty}
       \langle T(z)\rangle_{\1_{D_M\setminus B_\delta(z)}}.
\]

\noindent\textbf{(v) Decay inside the wedge.}

Fix $z\in W_\theta$ and set $q=Rz$. For $0<\delta<1/8$ we compare
\[
 0\le f=\1_{W_\theta\setminus B_\delta(q)}
 \le g=\1_{\C\setminus B_\delta(q)}\le1 .
\]
The constants may depend on $z$ and $\theta$.
For large $R$, $\operatorname{dist}(q,\partial W_\theta)>2$, so taking $b=1$ in
\eqref{ct:wedge_fill_error} and applying \eqref{ct:uniform_fusion} on
$B_\delta(q)$ gives, for $0<\varepsilon<\delta/8$,
\[
 |\widetilde{\Tcal}_\theta(q)|
 \le C(\delta^{1/7}+\varepsilon\delta^{-3})
      +|\langle\mathcal S_\varepsilon(q)\rangle_f|.
\]
The field $g$ is rotationally invariant about $q$, so the second angular
mode has mean $\langle\mathcal S_\varepsilon(q)\rangle_g=0$. We first prove
\begin{equation}\label{ct:wedge_angular_screening}
 |\langle\mathcal S_\varepsilon(q)\rangle_f
       -\langle\mathcal S_\varepsilon(q)\rangle_g|
 \le Ce^{-cR}\varepsilon^{-2},
\end{equation}
and then optimize $\varepsilon$ and $\delta$.

\noindent\emph{Comparison across a ghost circuit.}
Fix $0<c_0<\operatorname{dist}(z,\partial W_\theta)$ and take $R$ large enough
that $c_0R/2>\delta$. Put
\[
 \mathcal B=B_{c_0R}(q),\qquad
 \mathcal B^a=\{x\in a\Z^2:x+[0,a)^2\subset\mathcal B\}.
\]
Both fields restrict to $\1_{\mathcal B\setminus B_\delta(q)}$ on
$\mathcal B$. We use their common cell averages on $\mathcal B^a$.
Write $\phi_{\mathcal B,a}$ for the free FK law there, and $+$ for
the spin boundary condition fixing $\partial_{\rm in}\mathcal B^a$
to $+1$ as in Section~\ref{app:magnetic_band}.

Let $G$ be the event of a ghost-vertex circuit surrounding $q$ in
$\mathcal B\setminus B_{c_0R/2}(q)$. All its vertices must connect
to $\mathfrak g$ using only edges of $\mathcal B^a$ and their
incident ghost edges.

Inside the annulus take the four axis-aligned side strips of the square ring
\[
 3c_0R/5\le\|w-q\|_\infty\le 2c_0R/3 ,
\]
where $\|w-q\|_\infty$ is the larger absolute coordinate of $w-q$.
The ring lies inside $\mathcal B\setminus B_{c_0R/2}(q)$ since
\[
 \tfrac12 c_0R<\tfrac35 c_0R\le |w-q|
 \le \tfrac{2\sqrt2}{3}c_0R<c_0R .
\]
Extend each strip across the two adjacent corner squares. The four
longitudinal ghost-vertex crossings meet in these squares and contain
a circuit around $q$. Since the field equals $1$ on the strips,
the union bound and \eqref{sp:strip_crossing} give
\[
 \limsup_{a\downarrow0}\phi_{\mathcal B,a}(G^c)\le CRe^{-cR}\le C'e^{-c'R}.
\]

For a finite set of distinct marks $A\subset B_\delta(q)$ with lattice
approximations $A_a$, let $\mathcal E$ be the event that every non-ghost
cluster contains an even number of marks. The Edwards--Sokal representation gives
\[
 \left\langle\prod_{i\in A_a}\sigma_i\right\rangle_{\mathcal B,\mathrm{free},a}
 =\phi_{\mathcal B,a}(\mathcal E).
\]

On $G$, order the simple ghost-vertex circuits surrounding $q$
in the annulus by inclusion of their enclosed lattice faces. For nested
circuits we take the larger one. Two incomparable circuits must meet at
least twice, since both surround $q$ and a single contact cannot take
one circuit outside the other and back.

Their union stays connected after deletion of any one vertex.
Its outer boundary is therefore a simple circuit enclosing both
interiors. All its vertices belong to the original circuits and connect
to the ghost. The finite family thus has a unique outermost member
$\Gamma$.

For a candidate $\Gamma$, let $D_\Gamma$ be its interior and set
\[
 D_\Gamma^a=(D_\Gamma\cap a\Z^2)\cup\Gamma ,
\]
where $\Gamma$ includes every vertex of the circuit. Keep all edges
with both ends in $D_\Gamma^a$, all ghost edges incident to $D_\Gamma^a$
and the original site fields. Write $\Gamma+$ for pinning exactly $\Gamma$ to $+1$.

Define the event
\[
 E_\Gamma=\bigcap_{v\in\Gamma}\{v\leftrightarrow\mathfrak g\}
\]
in terms of the original open edges. Write $\phi^\Gamma$ for the law
obtained from $\phi_{\mathcal B,a}$ by wiring $\Gamma$ to $\mathfrak g$.
With this wiring, let $F_\Gamma$ be the event that no ghost-vertex circuit
in the annulus strictly encloses $\Gamma$ in the face order.

Every such circuit lies on or outside $\Gamma$, and any path from the
exterior into $D_\Gamma$ first meets $\Gamma$, which is already wired to the
ghost. Thus $F_\Gamma$ is determined by the exterior edges. Moreover, on
$E_\Gamma$ wiring $\Gamma$ to $\mathfrak g$ changes neither the ghost
connections nor the number of non-ghost clusters, so as in
\eqref{sp:crosscut_selection} we have
\[
 \{\Gamma\text{ selected}\}=E_\Gamma\cap F_\Gamma .
\]
Because the FK weights agree up to normalization on $E_\Gamma\cap F_\Gamma$,
whenever this event has positive probability we obtain
\[
 \phi_{\mathcal B,a}(\,\cdot\mid E_\Gamma\cap F_\Gamma)
 =\phi^\Gamma(\,\cdot\mid E_\Gamma\cap F_\Gamma).
\]

In $D_\Gamma^a$ with $\Gamma$ wired to the ghost, consider the event
\[
 \mathcal E_{\rm in}
 =\{\text{each non-ghost cluster contains an even number of marks}\}.
\]
On $\mathcal E_{\rm in}$, merging two non-ghost clusters adds two even numbers
of marks while joining a cluster to the ghost leaves all other non-ghost
clusters unchanged, so $\mathcal E_{\rm in}$ is increasing. For any exterior
configuration $\xi\in F_\Gamma$ with $\phi^\Gamma(E_\Gamma\mid\xi)>0$, since
$E_\Gamma$ is also increasing in the remaining edges, FKG yields (as in
\eqref{sp:crosscut_conditioning})
\[
 \phi^\Gamma(\mathcal E_{\rm in}\mid\xi,E_\Gamma)
 \ge\phi^\Gamma(\mathcal E_{\rm in}\mid\xi).
\]
Since $\Gamma$ is wired to the ghost, the domain Markov property and the
Edwards--Sokal representation identify the right-hand side as
\[
 \phi^\Gamma(\mathcal E_{\rm in}\mid\xi)
 =\left\langle\prod_{i\in A_a}\sigma_i\right\rangle_{D_\Gamma,\Gamma+,a}.
\]
Because all marks lie inside $\Gamma$, we have $\mathcal E_{\rm in}=\mathcal E$
on $E_\Gamma$, and averaging over $\xi$ conditional on $E_\Gamma\cap F_\Gamma$
gives
\[
 \phi_{\mathcal B,a}(\mathcal E\mid\Gamma\text{ selected})
 \ge\left\langle\prod_{i\in A_a}\sigma_i\right\rangle_{D_\Gamma,\Gamma+,a}.
\]
Finally, pinning $\Gamma$ to $+1$ under the plus law on $\mathcal B$, GKS and
the domain Markov property yield
\[
 \left\langle\prod_{i\in A_a}\sigma_i\right\rangle_{D_\Gamma,\Gamma+,a}
 \ge\left\langle\prod_{i\in A_a}\sigma_i\right\rangle_{\mathcal B,+,a}.
\]
Exhaust $f$ and $g$ by $f_M=f\1_{B_M}$ and $g_M=g\1_{B_M}$, taking
$B_M$ to contain $\overline{\mathcal B}$. By \eqref{model:lattice_source},
the fields at all sites of $\mathcal B^a$ agree. Hence
\[
 \left\langle\prod_{i\in A_a}\sigma_i\right\rangle_{f_M,a}
 \ge\left\langle\prod_{i\in A_a}\sigma_i\right\rangle_{\mathcal B,\mathrm{free},a}
 \ge\phi_{\mathcal B,a}(G)
    \left\langle\prod_{i\in A_a}\sigma_i\right\rangle_{\mathcal B,+,a}
 \ge\phi_{\mathcal B,a}(G)
    \left\langle\prod_{i\in A_a}\sigma_i\right\rangle_{g_M,a},
\]
where the three inequalities follow respectively from deleting the
bonds leaving $\mathcal B^a$ by GKS, summing over the selected
circuits on $G$, and pinning $\partial_{\rm in}\mathcal B^a$ to $+1$
under $g_M$ by GKS and the domain Markov property.
For the reverse bound, GKS applies directly since $f_M\le g_M$.
Multiplying by $c_{\rm lat}^{-\#A}a^{-\#A/8}$, letting $a\downarrow0$
at both ends via \eqref{model:lattice_spin_limit}
and the upper bound on $\phi_{\mathcal B,a}(G^c)$, and then letting
$M\uparrow\infty$ via \eqref{model:spin_exhaustion} yields
\begin{equation}\label{ct:relative}
 (1-Ce^{-cR})\left\langle\prod_{v\in A}\sigma(v)\right\rangle_g
 \le\left\langle\prod_{v\in A}\sigma(v)\right\rangle_f
 \le\left\langle\prod_{v\in A}\sigma(v)\right\rangle_g.
\end{equation}

\noindent\emph{The puncture and fusion scales.}
For $0<\varepsilon<\delta/8$, the bound $0\le g\le1$ implies $\mu_g\le B$ by
\eqref{sp:domain_order}. For the connected two-point function
$C_g(u,v):=\langle\sigma(u)\sigma(v)\rangle_g-\mu_g(u)\mu_g(v)$, lattice GHS
gives
\[
 \Cov_{g_M,a}(\sigma_{i_1},\sigma_{i_2})
 \le\E_{0,a}[\sigma_{i_1}\sigma_{i_2}],\qquad
 ai_1\to q+\varepsilon e^{i\phi},\quad ai_2\to q.
\]
Multiplying by $c_{\rm lat}^{-2}a^{-1/4}$ and passing first to $a\downarrow0$
via \eqref{model:lattice_spin_limit} and then to $M\uparrow\infty$ via
\eqref{model:spin_exhaustion} yields
\[
 C_g(q+\varepsilon e^{i\phi},q)\le\varepsilon^{-1/4}.
\]
Adding the product of the two means and using $\varepsilon<1$ gives
\[
 \langle\sigma(q+\varepsilon e^{i\phi})\sigma(q)\rangle_g
 \le\varepsilon^{-1/4}+B^2\le C\varepsilon^{-1/4}.
\]
Applying \eqref{ct:relative} in \eqref{ct:angular} together with
$\langle\mathcal S_\varepsilon(q)\rangle_g=0$ proves
\eqref{ct:wedge_angular_screening} since
\[
 |\langle \mathcal S_\varepsilon(q)\rangle_f|
 =|\langle\mathcal S_\varepsilon(q)\rangle_f-\langle\mathcal S_\varepsilon(q)\rangle_g|
 \le C\varepsilon^{-7/4}e^{-cR}\varepsilon^{-1/4}
 =Ce^{-cR}\varepsilon^{-2}.
\]

With the hole $B_\delta(q)$ fixed, \eqref{ct:uniform_fusion} and
\eqref{ct:wedge_angular_screening} yield
\[
 |\langle T(q)\rangle_f|
 \le C\bigl(\varepsilon\delta^{-3}+e^{-cR}\varepsilon^{-2}\bigr).
\]
Choosing $\varepsilon=\delta e^{-cR/3}$ balances $\varepsilon\delta^{-3}$ with
$e^{-cR}\varepsilon^{-2}$ and satisfies $\varepsilon<\delta/8$ for large $R$, yielding uniformly for
$0<\delta<1/8$
\begin{equation}\label{ct:stress_screen}
 |\langle T(q)\rangle_f|
 \le C\delta^{-2}e^{-cR/3}.
\end{equation}

Now set $\delta=e^{-cR/12}$, so that
\[
 \delta^{1/7}=e^{-cR/84},\qquad
 \delta^{-2}e^{-cR/3}=e^{-cR/6}.
\]
Substitution in \eqref{ct:stress_screen} and \eqref{ct:wedge_fill_error} gives
\[
 R^2|\widetilde{\Tcal}_\theta(Rz)|
 \le CR^2\bigl(e^{-cR/84}+e^{-cR/6}\bigr)
 \longrightarrow0\qquad(R\to\infty).
\]
Taking $z=e^{i\theta/2}$ proves \eqref{geo:filled_stress_decay}
and completes the proof of Lemma~\ref{geo:stress_input}.
\hfill\(\square\)

\subsection{Proofs of Lemmas~\ref{geo:wedge_input} and~\ref{geo:exterior_stress_input}}
\label{app:geo_wedge}
Fix $0<\theta<\pi$ and retain the wedge coordinates in \eqref{pg:wedge_geometry}.

We first bound $\Delta_\theta$ and $\tau_\theta$ in
\eqref{pg:excess}--\eqref{pg:boundary_trace} and use the bound on
$\Delta_\theta$ to compute the principal value limit
\eqref{pg:scaled_bulk_limit}. We then determine the exterior stress
coefficient in \eqref{pg:kappa}.
Constants may depend on $\theta$.

\noindent\textbf{Proof of Lemma~\ref{geo:wedge_input}.}

\noindent\emph{(i) The excess tail.}
By reflection across the bisector, it suffices to consider
$0<\arg w\le\theta/2$, writing $w=s+ir$ with $s>0$ and
$0<r\le s\tan(\theta/2)$, so that $r_1(w)=r\le r_2(w)$ and
\[
 \Delta_\theta(s+ir)=\mu_H(s+ir)-\mu_{W_\theta}(s+ir)-\rho(r_2(s+ir)).
\]

Choose $0<\alpha_\theta<1$ so that
$\alpha_\theta|\cos\theta|<(1-\alpha_\theta/2)\sin\theta$.
For $s>0$ define the open square
\[
 Q_s=\bigl(s-\tfrac12\alpha_\theta s,\,s+\tfrac12\alpha_\theta s\bigr)
     \times(0,\alpha_\theta s).
\]
For $x+iy\in Q_s$,
\[
 \begin{aligned}
  r_1(x+iy)&=y>0,\\
  r_2(x+iy)&=x\sin\theta-y\cos\theta\\
    &>s\bigl((1-\alpha_\theta/2)\sin\theta-\alpha_\theta|\cos\theta|\bigr)>0 .
 \end{aligned}
\]
Thus $Q_s\subset W_\theta\subset H$. The projection of $s+ir$ on the
bottom side is its midpoint, at distance $\alpha_\theta s/2$ from either
endpoint. With $c_{\rm loc}$ the localization constant for a square in
Lemma~\ref{aux:boundary_localization}, choose
\[
 0<c_\theta\le\min\left\{\tfrac12\alpha_\theta,\,
  \tfrac12c_{\rm loc}\alpha_\theta,\,
  1,\,\frac{\sin\theta}{1+|\cos\theta|}\right\}.
\]

For $0<r\le c_\theta s$, we have $r\le\frac12\alpha_\theta s<\alpha_\theta s$
(so $s+ir\in Q_s$) and the choice of $c_\theta$ gives
\[
 r_2(s+ir)=s\sin\theta-r\cos\theta
 \ge s(\sin\theta-c_\theta|\cos\theta|)\ge c_\theta s .
\]
By \eqref{sp:domain_order} for $Q_s\subset W_\theta\subset H$,
\[
 0\le\mu_H(s+ir)-\mu_{W_\theta}(s+ir)\le\mu_H(s+ir)-\mu_{Q_s}(s+ir).
\]
Since $r\le c_{\rm loc}\alpha_\theta s/2$, we may apply
\eqref{sp:tangent_bound} to $Q_s$ with endpoint distance
$\alpha_\theta s/2$. For $s\ge2$ this gives
\[
 \mu_H(s+ir)-\mu_{Q_s}(s+ir)
 \le C(1+\alpha_\theta s/2)^{-2}\log^{15/8}(2+\alpha_\theta s/2)
 \le C_\theta s^{-2}(\log s)^{15/8}.
\]
Also $\operatorname{dist}(s+ir,W_\theta^c)=r$, so by
\eqref{sp:pointwise_screening},
\[
 \mu_H(s+ir)-\mu_{W_\theta}(s+ir)
 \le B-\mu_{W_\theta}(s+ir)\le Ce^{-cr}.
\]
Taking the smaller bound and applying \eqref{sp:rho_decay} at
$r_2\ge c_\theta s$, we obtain for $s\ge2$
\begin{equation}\label{pg:wedge_local_comparison}
 \begin{gathered}
 0\le\mu_H(s+ir)-\mu_{W_\theta}(s+ir)
 \le C_\theta\min\{e^{-cr},s^{-2}(\log s)^{15/8}\},\\
 \rho(r_2(s+ir))\le C_\theta e^{-c c_\theta s},
 \qquad 0<r\le c_\theta s.
 \end{gathered}
\end{equation}

For $s\ge2$, set $r_*=3c^{-1}\log s$, so $e^{-cr_*}=s^{-3}$.
In \eqref{pg:wedge_local_comparison} we use the bound in $s$ for
$r\le r_*$ and the exponential bound for $r>r_*$. Enlarging each
integration range gives
\[
 \begin{aligned}
 \int_0^{c_\theta s}|\Delta_\theta(s+ir)|\dd r
 &\le C_\theta\!\left(\int_0^{r_*}s^{-2}(\log s)^{15/8}\dd r
      +\int_{r_*}^\infty e^{-cr}\dd r+se^{-cc_\theta s}\right)\\
 &\le C_\theta\bigl(r_*s^{-2}(\log s)^{15/8}+c^{-1}s^{-3}+se^{-cc_\theta s}\bigr)
 \le C_\theta s^{-2}(\log s)^{23/8}.
 \end{aligned}
\]
In the deep interior $r>c_\theta s$, we have
$|w|\le s+r\le(1+c_\theta^{-1})r\le2r/c_\theta$, so
\[
 \min\{r_1(w),r_2(w)\}=r\ge\frac12 c_\theta|w|,\qquad
 |\Delta_\theta(w)|\le C_\theta e^{-cc_\theta|w|/2}
\]
by \eqref{sp:pointwise_screening} and \eqref{sp:rho_decay}. When
$r\le c_\theta s\le s$ and $|w|>T\ge4$, we have $s>T/2\ge2$.
We integrate over $r\le c_\theta s$ using the bound on the integral
in $r$, and over $r>c_\theta s$ using
\[
 \int_{|w|>T}e^{-cc_\theta|w|/2}\,\dd^2w
 =2\pi\int_T^\infty t e^{-cc_\theta t/2}\dd t
 \le C_\theta e^{-cc_\theta T/4}.
\]
Doubling by reflection across the bisector yields
\[
 \int_{W_\theta\setminus B_T}|\Delta_\theta(w)|\dd^2w
 \le C_\theta\int_{T/2}^{\infty}s^{-2}(\log s)^{23/8}\dd s
      +C_\theta e^{-c c_\theta T/4}
 \le C_\theta T^{-1}(\log T)^{23/8},
\]
while $|\Delta_\theta|\le3B$ ensures integrability on $W_\theta\cap B_4$,
proving \eqref{pg:corner_tail}.

\noindent\emph{(ii) The boundary deficit.}
By \eqref{sp:holder} and \eqref{sp:contact_value}, for $s>0$,
\[
 \lim_{r\downarrow0}\bigl[\mu_H(s+ir)-\mu_{W_\theta}(s+ir)\bigr]
 =\frac{15B}{16}-\mu_{W_\theta}(s)=\tau_\theta(s).
\]
Taking $r\downarrow0$ in the first bound of \eqref{pg:wedge_local_comparison} gives
\[
 0\le\tau_\theta(s)\le C_\theta s^{-2}(\log s)^{15/8},\qquad s\ge2.
\]
Since $0\le\tau_\theta\le 15B/16$ on $(0,2)$ by \eqref{sp:domain_order}, we obtain
\[
 0\le\tau_\theta(s)\le C_\theta(1+s)^{-2}\log^{15/8}(2+s),\qquad s>0.
\]
Moreover, translating $s$ to $0$ yields
\[
 W_\theta-s=\{w:\Imm w>0,\ -\Imm(e^{-i\theta}w)>-s\sin\theta\},
\]
so $W_\theta-s\subset W_\theta-t$ for $0<s<t$ since $\sin\theta>0$.
By translation invariance and \eqref{sp:domain_order},
\[
 \mu_{W_\theta}(s)=\mu_{W_\theta-s}(0)\le\mu_{W_\theta-t}(0)=\mu_{W_\theta}(t)
 \qquad(0<s<t),
\]
so $\tau_\theta$ is nonincreasing, proving \eqref{pg:tau_bound}.

\noindent\emph{(iii) The scaled principal value.}
Fix $z\in W_\theta$ and $0<b<\operatorname{dist}(z,\partial W_\theta)/2$.
We show that the integral over $B_{bR}(Rz)$ is $o(R^{-2})$ and apply
dominated convergence on its complement. Inside the disk,
$\operatorname{dist}(w,\partial W_\theta)\ge bR$, so
\eqref{sp:pointwise_screening} and \eqref{sp:rho_decay} bound all three
terms of \eqref{pg:excess} exponentially in $R$. For $|w-Rz|\le1$ we
also apply \eqref{sp:holder} to the wedge and the two supporting
half-planes. With constants depending on $z,b,\theta$, we obtain
\[
 \begin{gathered}
 \sup_{B_{bR}(Rz)}|\Delta_\theta|\le Ce^{-cR},\\
 |\Delta_\theta(w)-\Delta_\theta(Rz)|
 \le C\min\{e^{-cR},|w-Rz|^{1/7}\},\qquad w\in B_{bR}(Rz).
 \end{gathered}
\]
Writing $w=Rz+re^{i\phi}$, we have, for every $0<\delta<bR$,
\[
 \int_{\delta<|w-Rz|<bR}(Rz-w)^{-2}\,\dd^2w
 =\int_\delta^{bR}\!\int_0^{2\pi}r^{-1}e^{-2i\phi}\,\dd\phi\,\dd r=0.
\]
We subtract $\Delta_\theta(Rz)$ before letting $\delta\downarrow0$.
For large $R$ we split at $r_*=e^{-7cR}<bR$, where
$r_*^{1/7}=e^{-cR}$. Then
\[
 \begin{aligned}
 \left|\pv\int_{B_{bR}(Rz)}\frac{\Delta_\theta(w)}{(Rz-w)^2}\dd^2w\right|
 &=\left|\int_{B_{bR}(Rz)}\frac{\Delta_\theta(w)-\Delta_\theta(Rz)}{(Rz-w)^2}\dd^2w\right|\\
 &\le C\int_0^{r_*}r^{-1+1/7}\,\dd r+
          Ce^{-cR}\int_{r_*}^{bR}r^{-1}\,\dd r\\
 &\le Ce^{-cR}\bigl(7+7cR+\log(bR)\bigr)=o(R^{-2}).
 \end{aligned}
\]
For fixed $w$, we have
$|z-w/R|\to|z|\ge\operatorname{dist}(z,\partial W_\theta)>2b$.
Thus the scaled kernel outside the disk satisfies
\[
 \left|\1_{\{|Rz-w|\ge bR\}}\frac{R^2}{(Rz-w)^2}\right|\le b^{-2},\qquad
 \1_{\{|Rz-w|\ge bR\}}\frac{R^2}{(Rz-w)^2}\longrightarrow\frac1{z^2},
\]
so dominated convergence with $\Delta_\theta\in L^1(W_\theta)$ yields
\[
 R^2\int_{W_\theta\setminus B_{bR}(Rz)}\frac{\Delta_\theta(w)}{(Rz-w)^2}\dd^2w
 \longrightarrow\frac1{z^2}\int_{W_\theta}\Delta_\theta(w)\dd^2w.
\]
Adding the disk contribution $R^2o(R^{-2})=o(1)$ proves
\eqref{pg:scaled_bulk_limit} and completes the proof of Lemma~\ref{geo:wedge_input}.
\hfill\(\square\)

\noindent\textbf{Proof of Lemma~\ref{geo:exterior_stress_input}.}

Fix $z\in E_\theta$ and $0<\eta<\operatorname{dist}(z,W_\theta)/8$.
In \eqref{ct:angular}, the spin pair scales by $R^{-1/4}$, the normalization by $R^{-7/4}$, and
the magnetic field by $R^{2-1/8}=R^{15/8}$. Applying this scaling
to compact truncations of the field and then using
\eqref{model:spin_exhaustion} and $R^{-1}W_\theta=W_\theta$, we obtain
\[
 R^2\langle\mathcal S_{R\eta}(Rz)\rangle_{\1_{W_\theta}}
 =\langle\mathcal S_\eta(z)\rangle_{R^{15/8}\1_{W_\theta}} .
\]
At fixed $R$ let $\eta\downarrow0$ using \eqref{ct:uniform_fusion} to obtain
\[
 R^2\Tcal_\theta(Rz)=\langle T(z)\rangle_{h\1_{W_\theta}},
 \qquad h=R^{15/8},\quad z\in E_\theta .
\]
We first let $h\to\infty$ with two fixed spins in $E_\theta$. We
will show that their correlation tends to the critical zero-field
correlation in $E_\theta$ with $+1$ spins on both rays. We can then
apply \eqref{ct:uniform_fusion} at $z$ to determine the stress limit.

\noindent\emph{(i) Comparison in a finite box.}
Fix distinct $z_1,z_2\in E_\theta$ with disjoint observation disks in
$E_\theta$. Choose an axis-aligned rectangle $Q_0$ centered at $0$,
containing both disks in its interior, with integer width-to-height ratio
greater than $|\cot\theta|$. In $Q_L=LQ_0$ the two wedge rays then exit
through the right side $I_1$ and the top side $I_2$, away from the corners.
For large $L$ and small $\varepsilon\ge0$, set
\[
 W_{\theta,\varepsilon}
   =\{w\in W_\theta:r_1(w)>\varepsilon,\ r_2(w)>\varepsilon\},\qquad
 D_{\varepsilon,L}
   =Q_L\setminus\overline{W_{\theta,\varepsilon}},
\]
so $D_{0,L}=Q_L\cap E_\theta$. As in Section~\ref{app:magnetic_band},
take $Q_L^a=\{x\in a\Z^2:x+[0,a)^2\subset Q_L\}$.
For the two zero-field comparisons only, group consecutive rows and columns
of $Q_L^a$ in twos, with a final group of three if necessary. Set
\[
 D_{\varepsilon,L}^a
 =\bigcup\left\{B:\ B\text{ is a resulting block of sites},\
        \bigcup_{x\in B}(x+[0,a)^2)\subset D_{\varepsilon,L}\right\}.
\]
Using these blocks avoids single-edge exterior connections near the wedge tip.
Under the $+$ condition we pin all exterior neighbors of $D_{\varepsilon,L}^a$
to $+1$, whereas under $\mathrm{mix}$ we pin only those in $Q_L^a$ and omit
bonds leaving $Q_L^a$. The corresponding continuum boundary conditions are
\begin{equation}\label{pg:exterior_boundary_conditions}
 \begin{array}{c|cc}
  &\partial W_{\theta,\varepsilon}\cap Q_L
  &\partial Q_L\cap\partial D_{\varepsilon,L}\\ \hline
  +&\sigma_i=+1&\sigma_i=+1\\
  \mathrm{mix}&\sigma_i=+1&\mathrm{free}
 \end{array}
\end{equation}
where $\varepsilon=0$ gives the original wedge rays. For $ai_j\to z_j$ write
\[
 \langle\sigma(z_1)\sigma(z_2)\rangle_{D_{\varepsilon,L};+}
 =\lim_{a\downarrow0}c_{\rm lat}^{-2}a^{-1/4}
   \langle\sigma_{i_1}\sigma_{i_2}\rangle_{D_{\varepsilon,L};+,a},
\]
and similarly for $\mathrm{mix}$. We include the field in the subscript
when it is nonzero. We will use the $+$ law on $D_{0,L}^a$ for the
upper bound and the mixed law on $D_{2\varepsilon,L}^a$ for the lower
bound.

Fix a small $\varepsilon>0$, extend $r_1,r_2$ to the plane by
\eqref{pg:wedge_geometry}, and set $m=\min(r_1,r_2)$. Since each $r_j$ has unit
gradient, we have
\[
 |m(w)-m(v)|\le\max_{j=1,2}|r_j(w)-r_j(v)|\le |w-v|.
\]
Subdivide the height of $Q_L$ into equal segments of length
$\varepsilon/16\le s\le\varepsilon/8$. Since the aspect ratio of
$Q_L$ is an integer, closed squares of side $s$ tile $\overline{Q_L}$.
We follow the two segments of $\{m=3\varepsilon/2\}\cap\overline{Q_L}$
from $I_1$ to $I_2$. Whenever successive squares meet only at a vertex,
we insert a square containing that vertex and sharing a side with each. Every square in the
resulting chain meets the level set, so each point $w$ in their union satisfies
\[
 |m(w)-3\varepsilon/2|\le\sqrt2\,s<\varepsilon/4.
\]
We require ghost-vertex crossings in both directions within each square and in
the long direction across the union of each successive pair. Writing
$\mathcal R_j$ for these rectangles (counting each square once per direction),
we define
\begin{equation}\label{pg:exterior_corridor_setup}
 \begin{gathered}
  \mathcal R_j\subset \overline{Q_L}\cap
  \bigl(W_{\theta,\varepsilon}\setminus\overline{W_{\theta,2\varepsilon}}\bigr),
  \qquad \operatorname{width}(\mathcal R_j)=s,\\
  G=\bigcap_j\{\mathcal R_j\text{ has a ghost-vertex crossing}
  \text{ in the specified direction}\}.
 \end{gathered}
\end{equation}
For each crossing in \eqref{pg:exterior_corridor_setup}, we
confine the ghost connections to the physical edges of its rectangle and the
incident ghost edges, rounding each grid line once (and using the extreme rows
and columns of $Q_L^a$ for the outer boundaries).

Set $\varepsilon_*=15\varepsilon/8$. Because rounding shifts each side by $O(a)$
and every lattice cell has diameter $\sqrt2\,a$, the Lipschitz bound yields,
for small $a$ and every point $y$ in every such cell,
\[
 |m(y)-3\varepsilon/2|\le\sqrt2\,s+O(a)<\varepsilon/4,\qquad
 \varepsilon<m(y)<\varepsilon_* .
\]
In particular, the field equals $h$ throughout each cell.

On $G$, the two perpendicular crossings in each square meet at a lattice
vertex, and the longitudinal crossing of each adjacent pair meets a transverse
crossing in both squares. Joining the crossings along the chain produces
a ghost-vertex path from $I_1$ to $I_2$.
Let $\phi_{a,h}$ be the free-boundary FK law in $Q_L$ with magnetic
field $h\1_{W_\theta}$. After dilation by $h^{8/15}$, the mesh is $ah^{8/15}$
and the lattice field in each rectangle is
\[
 c_{\rm lat}^{-1}ha^{15/8}=c_{\rm lat}^{-1}(ah^{8/15})^{15/8}.
\]
Condition on the edges outside each rectangle and apply
\eqref{sp:strip_crossing} with $h_{\rm lat}=c_{\rm lat}^{-1}$,
width $s h^{8/15}$ and length at most $2s h^{8/15}$. At fixed
$(\theta,L,\varepsilon)$ the chain is finite, so a union bound yields,
for large $h$,
\begin{equation}\label{pg:corridor_failure}
 \limsup_{a\downarrow0}\phi_{a,h}(G^c)
 \le C_{\theta,L,\varepsilon}h^{8/15}
                         e^{-c_\theta\varepsilon h^{8/15}}.
\end{equation}

\begin{figure}[htbp]
 \centering
 {%
\begin{tikzpicture}[x=1.15cm,y=1.15cm,font=\small,>=stealth]
 \path[use as bounding box] (-2.65,-2.9) rectangle (2.75,2.8);
 \fill[blue!3] (-2.5,-2.5) rectangle (2.5,2.5);
 \fill[orange!14] (0,0) rectangle (2.5,2.5);
 \fill[red!12] (.35,2.5)--(.35,.35)--(2.5,.35)
   --(2.5,.70)--(.70,.70)--(.70,2.5)--cycle;
 \draw[black!65] (-2.5,-2.5) rectangle (2.5,2.5);
 \draw[blue!65!black,thick] (0,2.5)--(0,0)--(2.5,0);
 \draw[black!45,dashed] (.35,2.5)--(.35,.35)--(2.5,.35);
 \draw[black!45,dashed] (.70,2.5)--(.70,.70)--(2.5,.70);
 \draw[red!70!black,very thick] (.52,2.5)--(.55,1.8)
   --(.49,1.3)--(.55,.83)--(.52,.52)--(.91,.49)
   --(1.3,.55)--(1.8,.50)--(2.5,.52);
 \node[anchor=north west] at (-2.36,2.36) {$Q_L$};
 \node at (-1.35,1.55) {$D_{0,L}$};
 \node at (1.65,1.75) {$W_\theta$};
 \node[font=\footnotesize] at (1.65,1.38) {$h\1_{W_\theta}=h$};
 \node[red!70!black,anchor=south] at (1.77,.82) {$\Gamma$};
 \draw[red!70!black,->] (1.77,.82)--(1.77,.55);
 \node[anchor=north east,font=\footnotesize] at (-.07,-.07) {$0$};
 \node[anchor=north,font=\footnotesize] at (.35,-.08) {$\varepsilon$};
 \node[anchor=north,font=\footnotesize] at (.83,-.08) {$2\varepsilon$};
 \draw[black!45] (.70,0)--(.83,-.08);
 \draw[blue!55!black,dashed] (-.85,.48) circle (.24);
 \draw[blue!55!black,dashed] (.80,-.90) circle (.24);
 \fill (-.85,.48) circle (1.2pt);
 \fill (.80,-.90) circle (1.2pt);
 \node[anchor=east] at (-1.15,.48) {$z_1$};
 \node[anchor=west] at (1.10,-.90) {$z_2$};
 \node[font=\footnotesize] at (0,-2.73) {free outer boundary};
\end{tikzpicture} %
 }
 \caption{The exterior comparison, illustrated with $\theta=\pi/2$.
 The corridor lies between the two offset wedges
 $W_{\theta,\varepsilon}$ and $W_{\theta,2\varepsilon}$.
 The ghost-connected crosscut $\Gamma$ separates $z_1,z_2$ from
 the rays bounding $W_{\theta,2\varepsilon}$.
 The outer boundary of $Q_L$ is free.}
 \label{fig:appendix_exterior_corridor}
\end{figure}
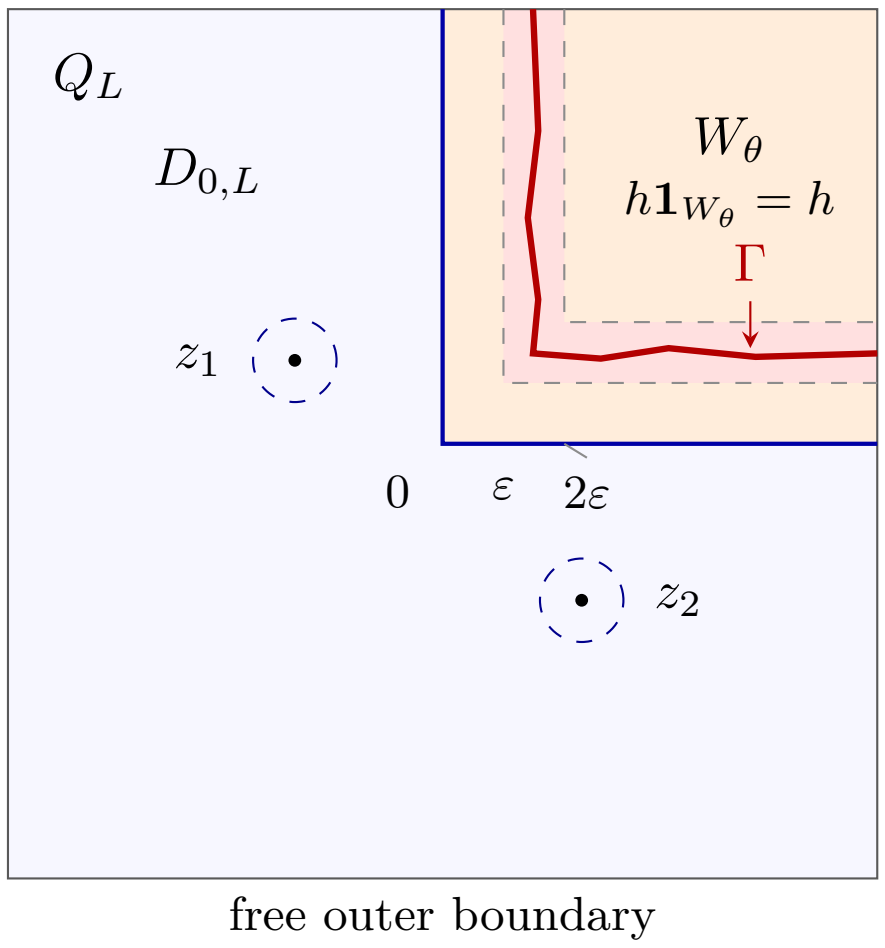

In the lattice rectangle $\operatorname{conv}(Q_L^a)$, write $I_1,I_2$
for the sides corresponding to the two exit sides of $Q_L$. By the
choice of aspect ratio, $\{m>\varepsilon\}$ misses the left and bottom
sides for small $a$. On $G$, take the part of the joined path between
its last visit to $I_1$ before its first hit of $I_2$ and that first
hit. Erasing loops leaves a simple crosscut meeting the boundary only
at its endpoints.

We select a simple crosscut $\Gamma$ satisfying
\[
 \Gamma\subset\{\varepsilon<m\le\varepsilon_*\},\qquad
 \Gamma:I_1\longleftrightarrow I_2,\qquad
 x\leftrightarrow\mathfrak g\text{ in }Q_L^a
 \quad\text{for every vertex }x\in\Gamma .
\]
The first condition applies also to the line segments between vertices.
We order the candidates by inclusion of the faces on the side of $0$. The outer boundary of the
union of two such regions uses only edges of the two crosscuts away
from the box boundary, so the resulting crosscut satisfies the same
restriction. We may therefore select the outermost member as in
\eqref{sp:crosscut_selection} whenever the family is nonempty. The
joined crossings supply a candidate on $G$, so
\[
 \sum_\Gamma\phi_{a,h}(\Gamma\ \text{selected})\ge\phi_{a,h}(G).
\]
Write $D_\Gamma^a$ for the lattice component on the side of the two marks,
with $\Gamma$ adjoined. We claim $D_\Gamma^a\subset D_{2\varepsilon,L}^a$.
The set
\[
 \operatorname{conv}(Q_L^a)\cap\{m>\varepsilon_*\}
 =\operatorname{conv}(Q_L^a)\cap\bigcap_{j=1}^2\{r_j>\varepsilon_*\}
\]
is convex, misses $\Gamma$ and meets the boundary arc on the wedge side.
For large $L$, a fixed polygonal path in $E_\theta\cap Q_L$ joins $z_1$ to
$z_2$. Its positive distance from the boundary allows a nearest-neighbor
approximation joining $ai_1$ to $ai_2$ in $E_\theta\cap Q_L^a$ for small $a$.
Since $m(tai_1)=t\,m(ai_1)\le0$ for $0\le t\le1$, both marks lie on the
side of $\Gamma$ containing $0$.

The boundary points with
$m>\varepsilon_*$ lie on the arc through the top right corner.
Indeed, on each of $I_1,I_2$ the set $\{m>\varepsilon_*\}$ is an interval
containing that corner and the endpoint of $\Gamma$ has
$m\le\varepsilon_*$. Consequently $\Gamma$ separates both marks from $\{m>\varepsilon_*\}$
in the lattice rectangle, and $m(x)\le\varepsilon_*$ on $D_\Gamma^a$.

For $x\in D_\Gamma^a$ and $x'\in Q_L^a$ with $|x'-x|\le a$, every
cell in the block of $x'$ lies within $3\sqrt2\,a$ of $x'$. Thus
\[
 m(y)\le m(x)+|x'-x|+|y-x'|
 \le\varepsilon_*+(1+3\sqrt2)a<2\varepsilon
\]
at every point $y$ of those cells for small $a$. Hence $x'\in D_{2\varepsilon,L}^a$.
In particular, $D_\Gamma^a\subset D_{2\varepsilon,L}^a$ and no site of
$D_\Gamma^a$ borders a pinned exterior site in the mixed law
(Figure~\ref{fig:appendix_exterior_corridor}).

Set $S=\sigma_{i_1}\sigma_{i_2}$ and take $f_M=h\1_{W_\theta\cap B_M}$
with $B_M$ containing $Q_L$ and its unit neighborhood. By the Edwards--Sokal representation,
\[
 \langle S\rangle_{Q_L,\mathrm{free},h\1_{W_\theta},a}
 =\phi_{a,h}(ai_1\leftrightarrow ai_2),
\]
where the path may pass through the ghost. In
\eqref{sp:crosscut_conditioning} take the increasing event that the two
marks connect inside $D_\Gamma^a$ with $\Gamma$ wired to the ghost.
On the selection event every vertex of $\Gamma$ already connects to
the ghost, so the connection inside implies a connection in the
original graph. Deleting exterior bonds and fields by GKS and then
summing the conditional lower bound over selected crosscuts gives
\[
 \begin{aligned}
 \langle S\rangle_{f_M,a}
 &\ge \langle S\rangle_{Q_L,\mathrm{free},h\1_{W_\theta},a}\\
 &\ge \sum_\Gamma\phi_{a,h}(\Gamma\ \text{selected})\,
  \langle S\rangle_{D_\Gamma;\,\Gamma+,\,\mathrm{outer\ free},\,h\1_{W_\theta},a}.
 \end{aligned}
\]
For each selected $\Gamma$,
\[
 \langle S\rangle_{D_\Gamma;\,\Gamma+,\,\mathrm{outer\ free},\,h\1_{W_\theta},a}
 \ge \langle S\rangle_{D_\Gamma;\,\Gamma+,\,\mathrm{outer\ free},a}
 \ge \langle S\rangle_{D_{2\varepsilon,L};\mathrm{mix},a}.
\]
The first inequality follows by removing the field via GKS.
For the second, pin $\Gamma$ to $+1$ in the mixed law by GKS.
The pins on $\Gamma$ separate the marks from the fixed wedge boundary,
and the outer arc remains free. The domain Markov property therefore
gives the zero-field law on $D_\Gamma^a$ above.

Since $\sum_\Gamma\phi_{a,h}(\Gamma\text{ selected})\ge1-\phi_{a,h}(G^c)$,
this proves the lower bound below. For the upper bound we pin all
exterior neighbors of $D_{0,L}^a$ to $+1$ in the full-plane law.
This increases the correlation by GKS and leaves a zero-field model
inside, since every retained cell lies in $E_\theta$. Thus
\begin{equation}\label{pg:lattice_sandwich}
 \begin{aligned}
 \bigl(1-\phi_{a,h}(G^c)\bigr)
   \langle\sigma_{i_1}\sigma_{i_2}\rangle_{D_{2\varepsilon,L};\mathrm{mix},a}
 &\le\langle\sigma_{i_1}\sigma_{i_2}\rangle_{f_M,a}\\
 &\le\langle\sigma_{i_1}\sigma_{i_2}\rangle_{D_{0,L};+,a}.
 \end{aligned}
\end{equation}

To control the contribution from $G^c$ after rescaling, choose a
square centered at $z_j$ in each observation disk. For small $a$ the
squares contain the respective $ai_j$. Pinning their boundaries to
$+1$ in the mixed law increases the correlation and makes the interiors
independent. By \eqref{sp:lattice_local_calculation}
each mean is $O(a^{1/8})$ with constant independent of $h,M$. Hence
\[
 0\le\langle\sigma_{i_1}\sigma_{i_2}\rangle_{D_{2\varepsilon,L};\mathrm{mix},a}
 \le Ca^{1/4},\qquad
 c_{\rm lat}^{-2}a^{-1/4}\phi_{a,h}(G^c)
 \langle\sigma_{i_1}\sigma_{i_2}\rangle_{D_{2\varepsilon,L};\mathrm{mix},a}
 \le C\phi_{a,h}(G^c).
\]

We verify the approximation in
\citet[Section~2.1 and Definition~3.1]{CHIprimary} as $a\downarrow0$ at
fixed $L$ and $t\in\{0,2\varepsilon\}$. By \eqref{pg:wedge_geometry},
\[
 D_{t,L}=Q_L\cap\{x+iy:y<t\ \text{or}\ x<(t+y\cos\theta)/\sin\theta\}.
\]
For each fixed $y$ the horizontal section starts at the left edge.
This property persists when we retain only whole blocks. Since the
width-to-height ratio exceeds $|\cot\theta|$, every row contains a
common vertical strip of positive width for small $a$. Thus
$D_{t,L}^a$ is connected. Its dual boundary consists of a staircase on
the right and the remaining parts of the four sides, forming a single
simple loop.

Extending the block grid beyond $Q_L^a$, each omitted block in $Q_L^a$ connects
to the exterior on the right, so the complement is also connected. Every edge
within an omitted block lies on a lattice square in that block, while for an
edge joining two omitted blocks, shifting it one lattice step along their
common side (which spans at least two rows or columns) produces an opposite
edge of a lattice square in the complement.

If $x\in D_{t,L}^a$ has a neighbor $x'\in Q_L^a\setminus D_{t,L}^a$, then some
cell of the omitted block containing $x'$ meets $\overline{W_{\theta,t}}$ at a
point $y$, giving
\[
 \operatorname{dist}(x,\partial W_{\theta,t})
 \le |x-x'|+|x'-y|\le(1+3\sqrt2)a.
\]
Conversely, every compact subset of $D_{t,L}$ eventually lies inside
the polygon bounded by the dual loop, since a block has diameter
$O(a)$. The staircase follows the two wedge sides, and transversality
places its endpoints on $I_1,I_2$ within $O_\theta(a)$ of the limiting
junctions. This gives Carath\'eodory convergence with one fixed and
one free arc for $\mathrm{mix}$ and the entire boundary fixed for $+$.

Now multiply \eqref{pg:lattice_sandwich} by $c_{\rm lat}^{-2}a^{-1/4}$ and let
$a\downarrow0$ at fixed $h,M$. The two zero-field correlations converge by
\citet[Theorem~1.3]{CHIprimary} and the correlation in field $f_M$ by
\eqref{model:lattice_spin_limit}. For the prefactor in the lower
bound, \eqref{pg:corridor_failure} gives, for large $h$,
\[
 \liminf_{a\downarrow0}\bigl(1-\phi_{a,h}(G^c)\bigr)
 \ge 1-C_{\theta,L,\varepsilon}h^{8/15}e^{-c_\theta\varepsilon h^{8/15}}.
\]
Since this lower bound is independent of $M$, letting $M\uparrow\infty$ in the
correlation with field $f_M$ via \eqref{model:spin_exhaustion} yields
\[
 \begin{aligned}
 &\bigl(1-C_{\theta,L,\varepsilon}h^{8/15}e^{-c_\theta\varepsilon h^{8/15}}\bigr)
   \langle\sigma(z_1)\sigma(z_2)\rangle_{D_{2\varepsilon,L};\mathrm{mix}}\\
 &\qquad\le \langle\sigma(z_1)\sigma(z_2)\rangle_{h\1_{W_\theta}}
 \le \langle\sigma(z_1)\sigma(z_2)\rangle_{D_{0,L};+}.
 \end{aligned}
\]
The middle term increases with $h$ by GKS and has a finite upper
bound independent of $h$. The prefactor on the left tends to $1$,
so letting $h\to\infty$ yields
\[
 \langle\sigma(z_1)\sigma(z_2)\rangle_{D_{2\varepsilon,L};\mathrm{mix}}
 \le \lim_{h\to\infty}\langle\sigma(z_1)\sigma(z_2)\rangle_{h\1_{W_\theta}}
 \le \langle\sigma(z_1)\sigma(z_2)\rangle_{D_{0,L};+}.
\]

With $L$ still fixed let $\varepsilon\downarrow0$. The Jordan polygons
$\partial D_{2\varepsilon,L}$ converge uniformly to $\partial D_{0,L}$ under
affine side parametrizations, and the two junctions of the fixed and free arcs
converge with the vertices. Rad\'o's theorem and continuity of the mixed
two-spin formula \citep[Theorem~7.1, Eq.~(7.3)]{CHIprimary} now yield
\begin{equation}\label{pg:finite_L}
 \langle\sigma(z_1)\sigma(z_2)\rangle_{D_{0,L};\mathrm{mix}}
 \le\lim_{h\to\infty}
          \langle\sigma(z_1)\sigma(z_2)\rangle_{h\1_{W_\theta}}
 \le\langle\sigma(z_1)\sigma(z_2)\rangle_{D_{0,L};+}.
\end{equation}

\noindent\emph{(ii) Removing the outer boundary.}
Let $\omega_j$ denote the harmonic measure of
$\partial D_{0,L}\cap\partial Q_L$ in $D_{0,L}$ from $z_j$. The conformal map
\begin{equation}\label{pg:exterior_power_map}
 F(z)=(e^{-i\theta}z)^{\pi/\vartheta},\qquad
 0<\arg(e^{-i\theta}z)<\vartheta,
\end{equation}
sends $E_\theta$ onto $H$ and $\partial D_{0,L}\cap\partial Q_L$ outside the
half-disk $H\cap B_{\rho}$, where
$\rho=c_0L^{\pi/\vartheta}$ with $c_0=\operatorname{dist}(0,\partial Q_0)^{\pi/\vartheta}>0$,
so reaching the outer arc requires first hitting the
semicircle of radius $\rho$ before the real axis.

The map $u\mapsto(\rho+u)/(\rho-u)$ sends the diameter and semicircle
to the two axes of the first quadrant. For $|u|\le\rho/2$,
\[
 \omega_{H\cap B_\rho}(u,H\cap\partial B_\rho)
 =\frac2\pi\arg\frac{\rho+u}{\rho-u}
 \le C\,\frac{\Imm u}{\rho}.
\]
For $z_1,z_2$ in a fixed compact $K\subset E_\theta$, we have
$\sup_K|F|\le\rho/2$ for all large $L$, so taking $u=F(z_j)$ gives
\[
 \omega_j\le
   \omega_{H\cap B_\rho}\bigl(F(z_j),H\cap\partial B_\rho\bigr)
   \le C\,\Imm F(z_j)L^{-\pi/\vartheta}.
\]

Map $D_{0,L}$ conformally onto $H$ by $\psi_L$ so that the free outer arc
maps to a bounded real interval. Write
\[
 u_j=\psi_L(z_j),\qquad
 b=\frac{|u_1-u_2|}{|u_1-\bar u_2|}\in(0,1).
\]
The angle subtended by the free interval at $u_j$ is $\pi\omega_j$.
Put $\alpha_j=\pi\omega_j/2$. As in \eqref{sp:mixed_ratio}, the
conformal factors cancel in the ratio of the mixed and all-plus
correlations. In the two-spin formula of
\citet[Theorem~7.1, Eq.~(7.3)]{CHIprimary}, the terms with opposite
signs at the marks carry weight $b^{-1/2}$ and those with equal signs
carry weight $b^{1/2}$. Pairing conjugate terms gives
\[
 \frac{b^{-1/2}\cos(\alpha_1-\alpha_2)+b^{1/2}\cos(\alpha_1+\alpha_2)}
      {b^{-1/2}+b^{1/2}}
\]
for the squared ratio. Thus, in the notation of
\citet[Eqs.~(2.30) and~(2.35)]{BE2021},
\[
 \left(\frac{\langle\sigma(z_1)\sigma(z_2)\rangle_{D_{0,L};\mathrm{mix}}}
             {\langle\sigma(z_1)\sigma(z_2)\rangle_{D_{0,L};+}}\right)^2
 =\frac{\cos(\pi(\omega_1-\omega_2)/2)
         +b\cos(\pi(\omega_1+\omega_2)/2)}{1+b}.
\]

By GKS, pinning the free arc to $+1$ increases the correlation, so the
unsquared ratio $x$ belongs to $[0,1]$. Using $1-x\le1-x^2$ and
$1-\cos t\le t^2/2$ yields, for distinct $z_1,z_2\in K$,
\begin{equation}\label{pg:remote_arc}
 0\le1-
   \frac{\langle\sigma(z_1)\sigma(z_2)\rangle_{D_{0,L};\mathrm{mix}}}
        {\langle\sigma(z_1)\sigma(z_2)\rangle_{D_{0,L};+}}
 \le\frac{\pi^2}{8}(\omega_1+\omega_2)^2
 =O_K(L^{-2\pi/\vartheta}).
\end{equation}

As $L\to\infty$, Carath\'eodory's kernel theorem for $D_{0,L}\uparrow E_\theta$
and conformal covariance give
\[
 \langle\sigma(z_1)\sigma(z_2)\rangle_{D_{0,L};+}
 \longrightarrow
 \langle\sigma(z_1)\sigma(z_2)\rangle_{E_\theta;+},
\]
so letting $L\to\infty$ in \eqref{pg:finite_L} via \eqref{pg:remote_arc} proves
\begin{equation}\label{pg:two_spin_limit}
 \langle\sigma(z_1)\sigma(z_2)\rangle_{h\1_{W_\theta}}
 \longrightarrow
 \langle\sigma(z_1)\sigma(z_2)\rangle_{E_\theta;+},
 \qquad h\to\infty.
\end{equation}

\noindent\emph{(iii) Fusion and the stress coefficient.}
Set $d=\frac12\operatorname{dist}(z,\partial E_\theta)$ and take
$0<\eta<d/8$. In \eqref{pg:two_spin_limit} we take $z_1=z$ and
$z_2=z+\eta e^{i\phi}$. At fixed $\eta$ the correlations increase to
a bounded function of $\phi$ since the marks stay separated and away
from the boundary. Dominated convergence in \eqref{ct:angular} gives
\[
 \langle\mathcal S_\eta(z)\rangle_{h\1_{W_\theta}}
 \longrightarrow\langle\mathcal S_\eta(z)\rangle_{E_\theta;+}
 \qquad(h\to\infty),
\]
while \eqref{ct:uniform_fusion} on $B_d(z)$ yields
\[
 \bigl|\langle T(z)-\mathcal S_\eta(z)\rangle_{h\1_{W_\theta}}\bigr|
 \le C\eta d^{-3}.
\]
Taking the upper limit in the error bound at fixed $\eta$ yields
\begin{equation}\label{pg:exterior_fusion_error}
 \limsup_{h\to\infty}
 \left|\langle T(z)\rangle_{h\1_{W_\theta}}
       -\langle\mathcal S_\eta(z)\rangle_{E_\theta;+}\right|\le C_z\eta .
\end{equation}

To compute $\lim_{\eta\downarrow0}\langle\mathcal S_\eta(z)\rangle_{D;+}$ for a
conformal map $F:D\to H$, set $b=b(u,v)=|u-v|/|u-\bar v|$ on $H$.
By \citet[Eqs.~(1.4)--(1.5)]{CHIspin},
\[
 |u-v|^{1/4}\langle\sigma(u)\sigma(v)\rangle_{H;+}
 =(1+b)^{1/2}(1-b^2)^{-1/8}.
\]
The quadratic terms cancel since
\[
 (1+b)^{1/2}=1+\tfrac b2-\tfrac{b^2}8+O(b^3),\qquad
 (1-b^2)^{-1/8}=1+\tfrac{b^2}8+O(b^4),
\]
so $|u-v|^{1/4}\langle\sigma(u)\sigma(v)\rangle_{H;+}=1+\tfrac12 b+O(b^3)$.
For $t=\eta e^{i\phi}$, $u=F(z)$ and $v=F(z+t)$, conformal covariance gives
\[
 |t|^{1/4}\langle\sigma(z)\sigma(z+t)\rangle_{D;+}
 = |u-v|^{1/4}\langle\sigma(u)\sigma(v)\rangle_{H;+}
   \left|\frac{t^2F'(z)F'(z+t)}{(v-u)^2}\right|^{1/8}.
\]
Since $F'(z)\ne0$ and $u\in H$,
\[
 \frac{b(u,v)}{|t|}
 =\frac{|(F(z+t)-F(z))/t|}{|u-\bar v|}
\]
extends smoothly as a real function of $t\in\C$ across $t=0$.
Hence $b=O_z(|t|)$ and the half-plane factor has only angular modes
$0,\pm1$ through second order,
\[
 |u-v|^{1/4}\langle\sigma(u)\sigma(v)\rangle_{H;+}
 =1+|t|(\alpha_0+\alpha_1t+\bar\alpha_1\bar t)+O_z(|t|^3).
\]

For the derivative factor, put $A=F''(z)/F'(z)$ and
$B_3=F^{(3)}(z)/F'(z)$. Taylor expansion gives
\[
 \frac{t^2 F'(z)F'(z+t)}{(F(z+t)-F(z))^2}
 =\frac{1+At+B_3t^2/2+O_z(|t|^3)}
        {(1+At/2+B_3t^2/6+O_z(|t|^3))^2}.
\]
The linear terms cancel, and the quadratic coefficient is
$B_3/6-A^2/4$. In terms of the Schwarzian derivative,
\[
 \frac{t^2 F'(z)F'(z+t)}{(F(z+t)-F(z))^2}
 =1+\frac{\{F,z\}}6t^2+O(|t|^3),\qquad
 \{F,z\}=\frac{F^{(3)}(z)}{F'(z)}
       -\frac32\left(\frac{F''(z)}{F'(z)}\right)^2 ,
\]
so $|1+x|^{1/8}=1+\Ree(x)/8+O(|x|^2)$ yields
\[
 |t|^{1/4}\langle\sigma(z)\sigma(z+t)\rangle_{D;+}
 =1+|t|(\alpha_0+\alpha_1t+\bar\alpha_1\bar t)
   +\frac1{48}\Ree(\{F,z\}t^2)+O_z(|t|^3).
\]
The second angular average annihilates modes $0,\pm1$. For the remaining term,
\[
 e^{-2i\phi}\Ree\bigl(\{F,z\}\eta^2e^{2i\phi}\bigr)
 =\frac{\eta^2}{2}\bigl(\{F,z\}+e^{-4i\phi}\overline{\{F,z\}}\bigr).
\]
Only the first summand survives integration. Thus
\[
 \int_0^{2\pi} e^{-2i\phi}\eta^{1/4}
 \langle\sigma(z)\sigma(z+\eta e^{i\phi})\rangle_{D;+}
 \frac{\dd\phi}{2\pi}
 =\frac{\eta^2}{96}\{F,z\}+O_z(\eta^3),
\]
and multiplication by $4/\eta^2$ in \eqref{ct:angular} yields
$\langle\mathcal S_\eta(z)\rangle_{D;+}=\{F,z\}/24+O_z(\eta)$.
Letting $\eta\downarrow0$ gives, in agreement with \citet{CP},
\[
 \lim_{\eta\downarrow0}\langle\mathcal S_\eta(z)\rangle_{D;+}
 =\frac{\{F,z\}}{24}.
\]

Taking $D=E_\theta$ with $F(z)=(e^{-i\theta}z)^{\pi/\vartheta}$ from
\eqref{pg:exterior_power_map}, we have
\[
 \{F,z\}=\frac{1-\pi^2/\vartheta^2}{2z^2},
\]
and letting $\eta\downarrow0$ in \eqref{pg:exterior_fusion_error} yields
\[
 \lim_{h\to\infty}\langle T(z)\rangle_{h\1_{W_\theta}}
 =\frac{\{F,z\}}{24}
 =\frac{1-\pi^2/\vartheta^2}{48z^2}=\frac{\kappa_\vartheta}{z^2}.
\]
Setting $h=R^{15/8}$ gives $R^2\Tcal_\theta(Rz)\to\kappa_\vartheta/z^2$,
completing the proof of Lemma~\ref{geo:exterior_stress_input}.
\hfill\(\square\)

\subsection{Proof of Lemma~\ref{geo:tauberian_input}}
\label{app:geo_tauberian}
Fix $0<\theta<\pi$. By assumption,
\begin{equation}\label{pg:tauberian_average}
 \ell=\lim_{R\to\infty}\frac1R\int_0^\infty
 \frac{s^2\tau_\theta(s)}
      {1+2(s/R)\cos(\theta/2)+(s/R)^2}\dd s.
\end{equation}
We first bound $s^2\tau_\theta(s)$ and use Wiener's Tauberian theorem
to compute its averages on intervals $[aR,bR]$. Monotonicity of
$\tau_\theta$ then determines the pointwise limit.

\noindent\textbf{(i) The convolution in logarithmic coordinates.}
For $R/2\le s\le R$, monotonicity and $\tau_\theta\ge0$ give
\[
 s^2\tau_\theta(s)\ge\frac{R^2\tau_\theta(R)}{4},\qquad
 1+2(s/R)\cos(\theta/2)+(s/R)^2\le(1+s/R)^2\le4,
\]
so restricting the integral in \eqref{pg:tauberian_average} to
$[R/2,R]$ gives, for all large $R$,
\[
 \frac{R^2\tau_\theta(R)}{32}
 \le\frac1R\int_{R/2}^R
 \frac{s^2\tau_\theta(s)}
      {1+2(s/R)\cos(\theta/2)+(s/R)^2}\dd s
 \le\ell+1.
\]
For bounded $R$, monotonicity and boundedness of $\tau_\theta$ near zero
also bound $R^2\tau_\theta(R)$. Hence
\[
 \sup_{R>0}R^2\tau_\theta(R)<\infty.
\]

Define
\begin{equation}\label{pg:tauberian_profiles}
 \begin{gathered}
 F(x)=e^{2x}\tau_\theta(e^x),\qquad x\in\R,\qquad F\in L^\infty(\R),\\
 h_\theta(v)=\frac{e^v}{1+2e^v\cos(\theta/2)+e^{2v}},
       \qquad v\in\R,
 \end{gathered}
\end{equation}
where $h_\theta$ is even and integrable since
\[
 0<h_\theta(v)=\frac1{2(\cosh v+\cos(\theta/2))}\le e^{-|v|}.
\]
With $x=\log R$, $s=Re^v$ and $\dd s/R=e^v\,\dd v$,
\eqref{pg:tauberian_average} becomes
\begin{equation}\label{pg:tauberian_convolution}
 \int_\R F(x+v)h_\theta(v)\dd v\longrightarrow\ell,
 \qquad x=\log R\to\infty.
\end{equation}

\noindent\textbf{(ii) From the weighted average to interval averages.}
To apply Wiener's theorem, we check that
$\widehat h_\theta(\xi)=\int_\R e^{i\xi v}h_\theta(v)\dd v$ has no real zeros.
Put $\alpha=\theta/2\in(0,\pi/2)$ and write
\[
 \frac{1}{1+2u\cos\alpha+u^2}
 =\frac{1}{2i\sin\alpha}
   \left(\frac{1}{u+e^{-i\alpha}}-\frac{1}{u+e^{i\alpha}}\right).
\]
For $0<\Ree z<1$ and $b>0$, the substitution $u=bt$ and the beta
integral give
\[
 \int_0^\infty\frac{u^{z-1}}{u+b}\dd u
 = b^{z-1}\int_0^\infty\frac{t^{z-1}}{1+t}\dd t
 =\frac{\pi b^{z-1}}{\sin(\pi z)}.
\]
Both sides are analytic in $b$ off $(-\infty,0]$, with the principal
branch for $b^{z-1}$. We may therefore take $b=e^{-i\alpha}$ and
$b=e^{i\alpha}$ in the two fractions. For $0<\Ree z<1$ we obtain
\[
 \int_0^\infty\frac{u^{z-1}}{1+2u\cos\alpha+u^2}\dd u
 =\frac{\pi}{2i\sin\alpha}\,
  \frac{e^{-i(z-1)\alpha}-e^{i(z-1)\alpha}}{\sin(\pi z)}
 =\frac{\pi\sin((1-z)\alpha)}{\sin\alpha\,\sin(\pi z)}.
\]
The integrand is $O(u^{\Ree z-1})$ at $0$ and $O(u^{\Ree z-3})$
at infinity. Thus the integral is analytic on $0<\Ree z<2$. The only
possible pole on the right in this strip is removable, since
\[
 \lim_{z\to1}\frac{\pi\sin((1-z)\alpha)}{\sin\alpha\,\sin(\pi z)}
 =\frac{\alpha}{\sin\alpha}.
\]
The identity thus extends to the whole strip. Taking $z=1+i\xi$ and $u=e^v$ yields
\begin{equation}\label{pg:tauberian_fourier}
 \begin{gathered}
 \widehat h_\theta(\xi)
 =\int_0^\infty
       \frac{u^{i\xi}}{1+2u\cos(\theta/2)+u^2}\dd u
  =\frac{\pi\sinh(\theta\xi/2)}
          {\sin(\theta/2)\sinh(\pi\xi)},\qquad \xi\ne0,\\
 \widehat h_\theta(0)
 =\lim_{\xi\to0}\frac{\pi\sinh(\theta\xi/2)}{\sin(\theta/2)\sinh(\pi\xi)}
 =\frac{\theta}{2\sin(\theta/2)},
 \end{gathered}
\end{equation}
so $\widehat h_\theta(\xi)>0$ for every $\xi\in\R$.

For each fixed $t$, a change of variables in \eqref{pg:tauberian_convolution} shows that
\[
 \int_\R F(x+v)h_\theta(v-t)\,\dd v
 =\int_\R F(x+t+v)h_\theta(v)\,\dd v\longrightarrow\ell .
\]
Every translate has integral $\widehat h_\theta(0)$. By linearity,
for each finite linear combination $k$ of translates of $h_\theta$,
\begin{equation}\label{pg:tauberian_test_limit}
 \int_\R F(x+v)k(v)\dd v
 \longrightarrow
 \frac{\ell}{\widehat h_\theta(0)}\int_\R k(v)\dd v,
 \qquad x\to\infty.
\end{equation}
By Wiener's $L^1$ Tauberian theorem \citep{Wiener,Korevaar2004}, these linear
combinations are dense in $L^1(\R)$ because $\widehat h_\theta$ has no real zeros.
For $k\in L^1(\R)$, choose such combinations $k_n$ with
$\|k-k_n\|_1\to0$. Applying \eqref{pg:tauberian_test_limit} to $k_n$
and bounding the integrals against $k-k_n$, we obtain
\[
 \begin{aligned}
 &\limsup_{x\to\infty}
 \left|\int_\R F(x+v)k(v)\,\dd v
      -\frac{\ell}{\widehat h_\theta(0)}\int_\R k(v)\,\dd v\right|\\
 &\qquad\le\left(\|F\|_\infty+\frac{|\ell|}{\widehat h_\theta(0)}\right)
 \|k-k_n\|_1 .
 \end{aligned}
\]
Letting $n\to\infty$ proves \eqref{pg:tauberian_test_limit} for $k$.

For $0<a<b$, take $k(v)=e^v\1_{[\log a,\log b]}(v)$, so that
$\int_\R k(v)\,\dd v=b-a$. Set $x=\log R$ in \eqref{pg:tauberian_test_limit}.
With $s=Re^v$ and $e^v\,\dd v=\dd s/R$, we obtain
\begin{equation}\label{pg:tauberian_interval}
 \frac1R\int_{aR}^{bR}s^2\tau_\theta(s)\dd s
 =\int_{\log a}^{\log b}F(\log R+v)e^v\dd v
 \longrightarrow\frac{\ell}{\widehat h_\theta(0)}(b-a).
\end{equation}

\noindent\textbf{(iii) From interval averages to the pointwise limit.}
Fix $\lambda>1$. Because $\tau_\theta$ is nonincreasing, we have
\[
 \tau_\theta(s)\le\tau_\theta(R)\quad(R\le s\le\lambda R),\qquad
 \tau_\theta(s)\ge\tau_\theta(R)\quad(R/\lambda\le s\le R),
\]
so integrating against $s^2\,\dd s$ gives a lower bound from $[R,\lambda R]$
and an upper bound from $[R/\lambda,R]$,
\begin{equation}\label{pg:tauberian_squeeze}
 R^2\frac{\int_R^{\lambda R}s^2\tau_\theta(s)\dd s}
              {\int_R^{\lambda R}s^2\dd s}
 \le R^2\tau_\theta(R)
 \le R^2\frac{\int_{R/\lambda}^{R}s^2\tau_\theta(s)\dd s}
              {\int_{R/\lambda}^{R}s^2\dd s}.
\end{equation}
For $0<a<b$, \eqref{pg:tauberian_interval} gives
\[
 R^2\frac{\int_{aR}^{bR}s^2\tau_\theta(s)\dd s}
          {\int_{aR}^{bR}s^2\dd s}
 =\frac{3}{b^3-a^3}\,\frac1R\int_{aR}^{bR}s^2\tau_\theta(s)\dd s
 \longrightarrow\frac{3}{b^2+ab+a^2}\frac{\ell}{\widehat h_\theta(0)}.
\]
Taking $(a,b)=(1,\lambda)$ and $(\lambda^{-1},1)$ on the two sides
of \eqref{pg:tauberian_squeeze}, we obtain
\[
 \frac3{\lambda^2+\lambda+1}\frac{\ell}{\widehat h_\theta(0)}
 \le\liminf_{R\to\infty}R^2\tau_\theta(R)
 \le\limsup_{R\to\infty}R^2\tau_\theta(R)
 \le\frac{3\lambda^2}{\lambda^2+\lambda+1}\frac{\ell}{\widehat h_\theta(0)}.
\]
Letting $\lambda\downarrow1$ and substituting \eqref{pg:tauberian_fourier} at $\xi=0$ proves
\[
 \lim_{R\to\infty}R^2\tau_\theta(R)
 =\frac{\ell}{\widehat h_\theta(0)}
 =\frac{2\ell\sin(\theta/2)}{\theta}.
\]
\hfill\(\square\)

\subsection{Proof of Lemma~\ref{sm:source_joint_continuity}}
\label{app:source_joint_continuity}
We first vary the field with the observation points fixed, and then
vary the points at a fixed field. Fix $s\in[\alpha,\beta]$ and
$z,w\in\C$ with $z\ne w$. For $s'\in[\alpha,\beta]$, the fields
$f+s'g$ have a common compact support and a uniform $L^\infty$ bound.
Moreover,
\[
 \|(f+s'g)-(f+sg)\|_1=|s'-s|\|g\|_1\longrightarrow0
 \quad(s'\to s),\qquad Z(f+sg)=\E e^{\Phi(f+sg)}>0.
\]
Taking $\lambda=1$ and $m=1$ in \eqref{ct:source_L1_convergence}
gives $\mu_{f+s'g}\to\mu_{f+sg}$ locally uniformly. By continuity of
the mean in \eqref{sp:mean_source_series} at the fixed field $f+sg$,
\[
 \begin{aligned}
 |\mu_{f+s'g}(z')-\mu_{f+sg}(z)|
 &\le |\mu_{f+s'g}(z')-\mu_{f+sg}(z')|\\
 &\quad+|\mu_{f+sg}(z')-\mu_{f+sg}(z)|
 \longrightarrow0 \qquad ((z',s')\to(z,s)).
 \end{aligned}
\]

For two spins, take
\[
 z'\in B_{|z-w|/4}(z),\qquad w'\in B_{|z-w|/4}(w).
\]
The closures of these disks are separated by $|z-w|/2$. We write
\[
 \begin{aligned}
 &\langle\sigma(z')\sigma(w')\rangle_{f+s'g}
     -\langle\sigma(z)\sigma(w)\rangle_{f+sg}\\
 &\quad=\bigl[\langle\sigma(z')\sigma(w')\rangle_{f+s'g}
           -\langle\sigma(z')\sigma(w')\rangle_{f+sg}\bigr]\\
 &\qquad+\bigl[\langle\sigma(z')\sigma(w')\rangle_{f+sg}
           -\langle\sigma(z)\sigma(w)\rangle_{f+sg}\bigr].
 \end{aligned}
\]
By \eqref{ct:source_L1_convergence} with $\lambda=1$ and $m=2$,
the first bracket tends to zero uniformly on these disks as $s'\to s$.
The second tends to zero as $(z',w')\to(z,w)$ by continuity of the
two-spin kernel off the diagonal, proved in
Section~\ref{app:mean_bounds}\textup{(iii)} under \emph{Two fixed spins}
for \eqref{sm:two_spin_windows}.
Since both means are jointly continuous, subtracting their product as
in \eqref{model:source_kernels} gives
\[
 \lim_{(z',w',s')\to(z,w,s)} C_{f+s'g}(z',w')=C_{f+sg}(z,w),
 \qquad z\ne w .
\]
\hfill\(\square\)

\subsection{Proof of Lemma~\ref{geo:circle_input}}
\label{app:geo_circle}

We first check the spin factor in \eqref{sm:insertionfactor}, including
the boundary point $r=0$. We then prove the derivative bounds in
\eqref{sm:ampbound}, identify the first derivative with the total
covariance in $H$, and estimate its weighted tails.

\noindent\textbf{The spin factor.}
Since $F_k(z)=z/(1-ikz/2)$ in \eqref{sm:circlemap} satisfies
$F_k'(z)=(1-ikz/2)^{-2}$, we have away from the pole
\[
 |F_k(z)-F_k(w)|^2=|F_k'(z)F_k'(w)|\,|z-w|^2.
\]
For odd $m$, $G_m\equiv0$ by spin-flip symmetry.
For even $m$, each term of \eqref{model:correlation} has
$\sum_{j=1}^m e_j=0$, so $\sum_{\ell\ne j}e_je_\ell=-e_j^2=-1$. Thus
\[
 \prod_{1\le j<\ell\le m}|F_k'(z_j)F_k'(z_\ell)|^{e_je_\ell/4}
 =\prod_{j=1}^m|F_k'(z_j)|^{-1/4}.
\]
Taking square roots gives
\begin{equation}\label{model:circle_spin_covariance}
 G_m(F_k(z_1),\ldots,F_k(z_m))
 =\prod_{j=1}^m|F_k'(z_j)|^{-1/8}G_m(z_1,\ldots,z_m).
\end{equation}

For a bounded field $f$ compactly supported in $D_k$,
$F_k^{-1}(\operatorname{supp}f)$ is compact in $H$ and avoids any pole.
In \eqref{model:source_expansion}, set $w_j=F_k(u_j)$ at each
integration point. By \eqref{model:circle_spin_covariance} the spin
factor and the area Jacobian combine to give
$|F_k'(u_j)|^{-1/8}|F_k'(u_j)|^2=|F_k'(u_j)|^{15/8}$. Taking $m=0$ yields
\[
 Z(f)=Z\bigl((f\circ F_k)|F_k'|^{15/8}\bigr).
\]
Taking $m=1$ leaves the additional factor $|F_k'(z)|^{-1/8}$ at the
fixed spin. Dividing by the common partition function, we obtain
\begin{equation}\label{model:circle_source_covariance}
 \mu_f(F_k(z))
 =|F_k'(z)|^{-1/8}
     \mu_{(f\circ F_k)|F_k'|^{15/8}}(z).
\end{equation}

Write $h_k=|F_k'|^{15/8}$ as in \eqref{sm:pullbacksource} and assume
$r\ge0$ and $|kr|\le1/2$. Then
\[
 w_r:=F_k^{-1}(ir)=\frac{ir}{1-kr/2},\qquad
 |F_k'(w_r)|^{-1/8}=(1-kr/2)^{-1/4}.
\]
The field $h_k$ is bounded near $w_r$. Indeed, $F_0$ is the identity
and for $k>0$ the pole $-2i/k$ lies in $-H$. For $k<0$ the pole lies in
$H$, but
\[
 \Imm w_r=\frac{r}{1+|k|r/2}\le\frac1{2|k|}<\frac2{|k|}.
\]
For every compact $K\subset D_k$ the two means in
\eqref{model:circle_source_covariance} with $f=\1_K$ are continuous
at $z=0$ by Lemma~\ref{sm:source_joint_continuity}. As $K\uparrow D_k$,
the preimages exhaust $H$ except possibly for the pole, a null set.
We set the field to zero at this single point.
By the exhaustion argument for \eqref{model:spin_exhaustion} with $m=1$,
\[
 \mu_K(ir)\uparrow\mu_{D_k}(ir),\qquad
 \mu_{h_k\1_{F_k^{-1}(K)}}(w_r)\uparrow\mu_{h_k\1_H}(w_r).
\]
This proves \eqref{sm:insertionfactor} also at $r=0$.

\noindent\textbf{(i) Amplitude response and mean derivatives.}
For $h>0$, dilate $H$ by $\lambda=h^{8/15}$. As in
\eqref{ct:mean_source_scaling}, the field strength becomes
$h\lambda^{-15/8}=1$ and the spin factor is $\lambda^{1/8}=h^{1/15}$.
Applying the scaling first to bounded rectangles increasing to $H$
and then passing to the limit by \eqref{model:spin_exhaustion} gives
\[
 \mu_{h\1_H}(ir)=h^{1/15}\mu_H(ih^{8/15}r),
\]
which proves \eqref{sm:ampscaling}.

To estimate the derivatives in $h$, we first bound the spin mean for
complex $h$ with $\Ree h>0$ by its value at $h=1$. Take a finite
free-boundary subgraph $\Lambda\subset a\Z^2$ and $0\le f\le1$, and write
$\E_{\Lambda,hf,a}$ and $Z_{\Lambda,hf,a}$ for its expectation and partition
function. For $0<\eta\le1$, the field $f+\eta$ has strictly positive
cell averages, so
\[
 \big|e^{-2h\,h_j^{(a)}(f+\eta)}\big|<1
 \quad(aj\in\Lambda,\ \Ree h>0).
\]
Fix $aj\in\Lambda$ and let $Z_\pm$ be the partition
sums for this modified field with $\sigma_{j}=\pm1$
and the field factor at $j$ omitted.
Holding the fields away from $j$ fixed, for any $0<|w|<1$ choose
the field $\xi$ at $j$ with $e^{-2\xi}=w$. Then $\Ree\xi>0$, so
\citet[Theorem~8.1(a)]{BB} give
\[
 e^\xi Z_++e^{-\xi}Z_-\ne0,\qquad Z_++wZ_-\ne0 .
\]
To include $w=0$, fix $\sigma_j=+1$ and delete $j$, so that the effective field
at each remaining site $ai$ becomes
\[
 \begin{cases}
 h\,h_i^{(a)}(f+\eta)+\beta_c,&ai\text{ adjacent to }aj\text{ in }\Lambda,\\
 h\,h_i^{(a)}(f+\eta),&\text{otherwise}.
 \end{cases}
\]
Since both values have positive real part, the same theorem yields $Z_+\ne0$.
When $Z_-\ne0$, the root $-Z_+/Z_-$ lies outside the open unit disk, giving
$|Z_-/Z_+|\le1$ (which also holds trivially when $Z_-=0$). Restoring the field
at $j$ for the source $f+\eta$, we put
\[
 h_j=h\,h_j^{(a)}(f+\eta),\qquad
 \zeta=e^{-2h_j}Z_-/Z_+ .
\]
Then $|\zeta|<1$ and
\[
 \E_{\Lambda,h(f+\eta),a}[\sigma_{j}]=\frac{1-\zeta}{1+\zeta},\qquad
 \Ree\E_{\Lambda,h(f+\eta),a}[\sigma_{j}]=\frac{1-|\zeta|^2}{|1+\zeta|^2}>0.
\]

As $\eta\downarrow0$ the finite-volume partition sums converge locally uniformly.
The limit is positive at $h=1$, so Hurwitz's theorem implies
$Z_{\Lambda,hf,a}\ne0$ for $\Ree h>0$. The holomorphic function
$g(h)=\E_{\Lambda,hf,a}[\sigma_{j}]$
thus satisfies $\Ree g(h)\ge0$ on $\{\Ree h>0\}$, with $g(1)\ge0$ real.
If $g(1)=0$, the minimum principle gives $\Ree g\equiv0$, and holomorphy implies
$g\equiv g(1)=0$. If $g(1)>0$, write $h=(1+\xi)/(1-\xi)$ for
$|\xi|<1$. The function
\[
 \xi\longmapsto\frac{g(h)-g(1)}{g(h)+g(1)}
\]
vanishes at $0$ and has modulus at most one since $\Ree g(h)\ge0$.
Schwarz's lemma gives
\[
 |g(h)|-g(1)\le|g(h)-g(1)|
 \le|\xi|\,|g(h)+g(1)|\le|\xi|\bigl(|g(h)|+g(1)\bigr).
\]
Thus in both cases
\[
 \xi=\frac{h-1}{h+1},\qquad
 |g(h)|\le\frac{1+|\xi|}{1-|\xi|}g(1).
\]

At the real field strength $h=1$, GKS and $0\le f\le1$ bound the
finite-volume mean by the full-plane mean in the unit field.
Combining Lemma~\ref{aux:mean_bounds} with the Schwarz bound above, we obtain
for each compact $K\Subset\{\Ree h>0\}$
\[
 \sup_{h\in K}c_{\rm lat}^{-1}a^{-1/8}\bigl|\E_{\Lambda,hf,a}[\sigma_{j}]\bigr|
 \le C_Kc_{\rm lat}^{-1}a^{-1/8}\E_{\Lambda,f,a}[\sigma_{j}]
 \le C'_K,
\]
uniformly in $(\Lambda,a,j,f)$.

Fix $r\ge0$. For real $h>0$, take $f=\1_{H\cap B_R}$
and $aj_a\in\Lambda$ with
$aj_a\to ir$. Passing successively to
$\Lambda\uparrow a\Z^2$, $a\downarrow0$ (by \eqref{sp:lattice_mean_limit}), and
$R\to\infty$ (by \eqref{sp:pointwise_source_exhaustion}) yields
\[
 c_{\rm lat}^{-1}a^{-1/8}\E_{\Lambda,hf,a}[\sigma_{j_a}]
 \xrightarrow[\Lambda\uparrow a\Z^2]{}
 c_{\rm lat}^{-1}a^{-1/8}\E_{hf,a}[\sigma_{j_a}]
 \xrightarrow[a\downarrow0]{}\mu_{h\1_{H\cap B_R}}(ir)
 \xrightarrow[R\to\infty]{}\mu_{h\1_H}(ir).
\]
At each step the uniform bound $C'_K$ yields a normal family by Montel's
theorem, and the values on $(0,\infty)$ determine the holomorphic limit by the
identity theorem. For $I\Subset(0,\infty)$ choose $\delta>0$ so that
the closed $\delta$-neighborhood $K$ of $I$ lies in $\{\Ree h>0\}$.
For $h\in I$ the closed disk $|\zeta-h|\le\delta$ lies in $K$,
where the holomorphic limit is bounded by $C'_K$ for every $r\ge0$.
Cauchy's integral formula \citep[Chapter~2, Corollary~4.2]{SteinShakarchi2003}
gives
\[
 \partial_h^j\mu_{h\1_H}(ir)
 =\frac{j!}{2\pi i}\int_{|\zeta-h|=\delta}
       \frac{\mu_{\zeta\1_H}(ir)}{(\zeta-h)^{j+1}}\dd\zeta .
\]
The circle has length $2\pi\delta$ and the denominator has modulus
$\delta^{j+1}$. Taking the supremum over $h$ and $r$ gives
\[
 \sup_{h\in I,\,r\ge0}|\partial_h^j\mu_{h\1_H}(ir)|
 \le j!\,\delta^{-j}C'_K,\qquad j\ge0.
\]
This proves \eqref{sm:ampbound}.

To identify the first derivative as an integral, exhaust the half-plane by the boxes
\begin{equation}\label{sm:response_boxes}
 Q_R=(-R,R)\times(0,2R),\qquad
 H\cap B_R\subset Q_R\subset H\cap B_{\sqrt5R}.
\end{equation}
Fix $R>0$, $h>0$, $0<\lambda<h/2$, and $N>\sqrt5R$. We first
vary the field on $Q_R$ alone. Set
\[
 \varphi_N(s)=\mu_{h\1_{H\cap B_N}+s\1_{Q_R}}(ir),\qquad |s|\le\lambda .
\]
Since $Q_R\subset H\cap B_N$, the field remains nonnegative for
$|s|\le h/2$. Thus the interval $[-\lambda,\lambda]$ lies in the
interior of the parameter range in \eqref{model:linear_response}, and
\[
 \varphi_N'(s)=\int_{Q_R}C_{h\1_{H\cap B_N}+s\1_{Q_R}}(ir,w)\dd^2w.
\]
To apply \eqref{sp:integrated_source_derivatives} with a nonnegative
parameter, write
\[
 h\1_{H\cap B_N}+s\1_{Q_R}
 =\underbrace{h\1_{H\cap B_N}-\lambda\1_{Q_R}}_{\ge0}
  +\underbrace{(s+\lambda)}_{\ge0}\1_{Q_R}.
\]
Applying GHS to normalized indicators of disjoint disks about $ir$
and $w$, then shrinking the disks by Lemma~\ref{sm:source_joint_continuity},
shows that the covariance in the integral is nonincreasing in $s$
for $w\ne ir$. Thus $\varphi_N'$ is
nonincreasing on $[-\lambda,\lambda]$, and
\[
 \frac{\varphi_N(\lambda)-\varphi_N(0)}{\lambda}
 \le\varphi_N'(0)
 \le\frac{\varphi_N(0)-\varphi_N(-\lambda)}{\lambda}.
\]

At fixed $R$ and $s$, the field increases to $h\1_H+s\1_{Q_R}$
as $N\to\infty$. Applying \eqref{model:spin_exhaustion} with $m=1,2$
in \eqref{model:source_kernels}, we have
\[
 \begin{aligned}
 \varphi_N(s)&\longrightarrow\mu_{h\1_H+s\1_{Q_R}}(ir),\\
 C_{h\1_{H\cap B_N}}(ir,w)&\longrightarrow C_{h\1_H}(ir,w),\qquad w\ne ir.
 \end{aligned}
\]
By GKS and GHS, $0\le C_{h\1_{H\cap B_N}}(ir,w)\le|ir-w|^{-1/4}$.
The upper bound is integrable on $Q_R$, so dominated convergence gives
$\varphi_N'(0)\to\int_{Q_R}C_{h\1_H}(ir,w)\dd^2w$.
For the upper difference quotient, use
$h\1_H-\lambda\1_{Q_R}\ge(h-\lambda)\1_H$ and monotonicity of the mean. Hence
\[
 \frac{\mu_{h\1_H+\lambda\1_{Q_R}}(ir)-\mu_{h\1_H}(ir)}{\lambda}
 \le\int_{Q_R}C_{h\1_H}(ir,w)\dd^2w
 \le\frac{\mu_{h\1_H}(ir)-\mu_{(h-\lambda)\1_H}(ir)}{\lambda}.
\]
For the lower difference quotient, \eqref{sm:response_boxes} gives
\[
 (h+\lambda)\1_{H\cap B_R}
 \le h\1_H+\lambda\1_{Q_R}\le(h+\lambda)\1_H.
\]
By monotonicity and \eqref{sp:pointwise_source_exhaustion},
$\mu_{h\1_H+\lambda\1_{Q_R}}(ir)\to\mu_{(h+\lambda)\1_H}(ir)$ as $R\to\infty$.
Since the covariance is nonnegative and $Q_R\uparrow H$, the integral
converges by monotone convergence. Thus
\[
 \frac{\mu_{(h+\lambda)\1_H}(ir)-\mu_{h\1_H}(ir)}{\lambda}
 \le\int_HC_{h\1_H}(ir,w)\dd^2w
 \le\frac{\mu_{h\1_H}(ir)-\mu_{(h-\lambda)\1_H}(ir)}{\lambda}.
\]
The two difference quotients tend to $\partial_h\mu_{h\1_H}(ir)$ as $\lambda\downarrow0$,
which proves \eqref{sm:ampresponse}.

Finally, setting $h=r^{15/8}$ at height $1$ in \eqref{sm:ampscaling} gives
\[
 \mu_H(ir)=r^{-1/8}\mu_{r^{15/8}\1_H}(i)\in C^\infty(0,\infty).
\]
For $r,h>0$, differentiating \eqref{sm:ampscaling} in $h$ and $r$
gives
\[
 15h\partial_h\mu_{h\1_H}(ir)=(1+8r\partial_r)\mu_{h\1_H}(ir).
\]
Applying $15h\partial_h-15$ to both sides and commuting the $h$ and
$r$ derivatives, we use
\[
 (h\partial_h)^2-h\partial_h=h^2\partial_h^2,\qquad
 (1+8r\partial_r)(8r\partial_r-14)
 =64r^2\partial_r^2-40r\partial_r-14.
\]
It follows that
\[
 225h^2\partial_h^2\mu_{h\1_H}(ir)
 =(64r^2\partial_r^2-40r\partial_r-14)\mu_{h\1_H}(ir).
\]
Set $h=1$ in both identities and substitute $\mu_H(ir)=B-\rho(r)$. Then
\[
 \begin{gathered}
 -r\rho'(r)=\frac{15}{8}\left.\partial_h\mu_{h\1_H}(ir)\right|_{h=1}-\frac18\mu_H(ir),\\
 -64r^2\rho''(r)=225\left.\partial_h^2\mu_{h\1_H}(ir)\right|_{h=1}-40r\rho'(r)+14\mu_H(ir),
 \end{gathered}
\]
so \eqref{sm:ampbound} and $0\le\mu_H(ir)\le B$ yield
\[
 \begin{gathered}
 \sup_{r>0}\bigl(|r\rho'(r)|+|r^2\rho''(r)|\bigr)<\infty,\\
 |r^2\rho'(r)|=r|r\rho'(r)|\longrightarrow0\quad(r\downarrow0),
 \end{gathered}
\]
proving \eqref{sm:weighted_derivatives}.

\noindent\textbf{(ii) Weighted covariances.}
Fix $h\in I\Subset(0,\infty)$ and $0\le r\le R/2$. We bound the covariance
outside $Q_R$ by comparing the means for the fields $h\1_{Q_R}$ and $h\1_H$.
Set $h_0:=\min I$ and $h_1:=\max I$, let $c,w_0$ be the constants
from Lemma~\ref{aux:magnetic_band_general} for $(h_0,h_1)$, and choose $C_0>0$
with $cC_0\ge3$. In the coordinates $u+iv=ir-z$, use a flat band of
half-length $R/10$ and width $C_0\log R$. For
large $R$ its geometry satisfies
\[
 \begin{gathered}
 V=\{|u|<R/10,\ -3C_0\log R<v<2R/5\},\\
 \mathcal B=\{|u|\le R/10,\ -2C_0\log R\le v\le-C_0\log R\},\\
 (ir-V)\cap H\subset Q_R,\qquad ir-\mathcal B\subset Q_R.
 \end{gathered}
\]
The two fields agree on $ir-V$, equal $h\ge h_0$ on
$ir-\mathcal B$, and are everywhere bounded by $h_1$.
For large $R$, $R/10\ge20C_0\log R$ and $C_0\log R\ge w_0$.
Applying \eqref{sp:curved_bound} at the origin in the new coordinates
and using $Re^{-cC_0\log R}\le R^{-2}$, we obtain
\[
 0\le\mu_{h\1_H}(ir)-\mu_{h\1_{Q_R}}(ir)
 \le C\bigl((C_0\log R)^{15/8}(R/10)^{-2}+(R/10)e^{-cC_0\log R}\bigr)
 \le CR^{-2}\log^{15/8}(2+R).
\]
For bounded $R$, \eqref{sm:ampbound} (with $j=0$) and monotonicity give the
same bound after enlarging $C$, hence
\begin{equation}\label{sm:boxcomparison}
 0\le\mu_{h\1_H}(ir)-\mu_{h\1_{Q_R}}(ir)
 \le CR^{-2}\log^{15/8}(2+R),\qquad R>0,\quad 0\le r\le R/2.
\end{equation}

Interpolate linearly along
$f_s=h\1_{Q_R}+sh\1_{(H\cap B_N)\setminus Q_R}$ ($0\le s\le1$)
with $N>\sqrt5R$. By GHS the covariance is smallest at $s=1$.
Integrating \eqref{model:linear_response} therefore gives
\[
 \begin{aligned}
 \mu_{h\1_{H\cap B_N}}(ir)-\mu_{h\1_{Q_R}}(ir)
 &=h\int_0^1\int_{(H\cap B_N)\setminus Q_R}C_{f_s}(ir,w)\dd^2w\,\dd s\\
 &\ge h\int_{(H\cap B_N)\setminus Q_R}
       C_{h\1_{H\cap B_N}}(ir,w)\dd^2w .
 \end{aligned}
\]
Extend the integrand on the last line by zero to $H\setminus Q_R$.
It is nonnegative and converges to $C_{h\1_H}(ir,w)$ for $w\ne ir$
by part~\textup{(i)}. Fatou's lemma and the pointwise limit of the means give
\[
 h\int_{H\setminus Q_R}C_{h\1_H}(ir,w)\dd^2w
 \le\mu_{h\1_H}(ir)-\mu_{h\1_{Q_R}}(ir).
\]
Dividing by $h\ge\min I>0$ and applying \eqref{sm:boxcomparison} yields
\[
 \int_{H\setminus Q_R}C_{h\1_H}(ir,w)\dd^2w
 \le CR^{-2}\log^{15/8}(2+R).
\]

Take $b=2\sqrt5$ (independent of $I$). For
$T\ge b(1+r)$ and $R=T/\sqrt5$ we have $r\le R/2$ and
$Q_R\subset H\cap B_T$. It follows that
\[
 \int_{H\cap\{|w|>T\}}C_{h\1_H}(ir,w)\dd^2w
 \le CT^{-2}\log^{15/8}(2+T).
\]
Decomposing $\{|w|>T\}$ into dyadic annuli $2^jT<|w|\le2^{j+1}T$ ($j\ge0$) and
applying this unweighted tail bound at radius $2^jT$ on each annulus yields
\[
 \begin{aligned}
 \int_{H\cap\{|w|>T\}}|w|C_{h\1_H}(ir,w)\dd^2w
 &\le\sum_{j\ge0}2^{j+1}T\int_{H\cap\{|w|>2^jT\}}C_{h\1_H}(ir,w)\dd^2w\\
 &\le C\sum_{j\ge0}(2^jT)^{-1}\log^{15/8}(2+2^jT)
 \le CT^{-1}\log^{15/8}(2+T),
 \end{aligned}
\]
where the last step uses
$\log(2+2^jT)\le\log(2+T)+j\log2\le(1+j)\log(2+T)$ and
$\sum_{j\ge0}2^{-j}(1+j)^{15/8}<\infty$.
This proves the first bound in \eqref{sm:tailfirst} with $p=15/8$.

For the tail about $ir$, take $C_1=2b=4\sqrt5$ and $T\ge C_1(1+r)$.
If $|w-ir|>T$, then $r\le T/2$, $|w|>T/2$ and $|w-ir|\le2|w|$. Since $T/2\ge b(1+r)$,
\[
 \begin{aligned}
 &\int_{H\cap\{|w-ir|>T\}}|w-ir|C_{h\1_H}(ir,w)\dd^2w\\
 &\qquad\le2\int_{H\cap\{|w|>T/2\}}|w|C_{h\1_H}(ir,w)\dd^2w\\
 &\qquad\le CT^{-1}\log^{15/8}(2+T),
 \end{aligned}
\]
proving the shifted tail bound in \eqref{sm:tailfirst}.

For the truncated second moment, \eqref{sm:ampresponse} and \eqref{sm:ampbound}
give
\[
 \begin{aligned}
  \int_{H\cap B_{b(1+r)}}|w|^2C_{h\1_H}(ir,w)\dd^2w&\le b^2(1+r)^2\,\partial_h\mu_{h\1_H}(ir)\\
 &\le C(1+r)^2,
 \end{aligned}
\]
which already gives \eqref{sm:truncatedsecond} for $T\le b(1+r)$.
For $T>b(1+r)$, cover $B_T\setminus B_{b(1+r)}$ by the annuli
$s_j<|w|\le2s_j$ with $s_j=2^jb(1+r)\le T$. Each annulus contributes at most
\[
 4s_j^2\int_{H\cap\{|w|>s_j\}}C_{h\1_H}(ir,w)\dd^2w\le C\log^{15/8}(2+T),
\]
and there are at most $C\log(2+T)$ such annuli, so summing gives
\[
 \int_{H\cap B_T}|w|^2C_{h\1_H}(ir,w)\dd^2w
 \le C(1+r)^2+C\log^{23/8}(2+T),
\]
which proves \eqref{sm:truncatedsecond}.
\hfill\(\square\)

\subsection{Proof of Lemma~\ref{geo:source_remainder}}
\label{app:geo_source_remainder}

Fix $A>0$ and set $q=(1-kr/2)^{-1}$. We first expand
$\mu_{h_k\1_H}(ir)-\mu_H(ir)$ at the original height $r$. To use
this expansion at height $qr$ in \eqref{sm:insertionfactor}, we
then estimate $k[J(qr)-J(r)]$. All estimates are uniform for
$0\le r\le A\log(1/|k|)$ as $k\to0$ through nonzero values.
We use \eqref{sm:tailfirst} and \eqref{sm:truncatedsecond} with
$I=[1/2,2]$ and $p=15/8$, as proved in
Section~\ref{app:geo_circle}\textup{(ii)}.

\noindent\textbf{(i) The linear response and its quadratic error.}
The Taylor expansion in \eqref{sm:pullbacksource} requires a bound
on $|kw|$. With $Q_R$ as in \eqref{sm:response_boxes}, choose
$c_0\in(0,1/5]$ small enough that
\[
 |kw|\le\sqrt5c_0\le\tfrac12,\qquad
 |h_k(w)-1|<\tfrac12,\qquad w\in\overline{Q_{c_0/|k|}}.
\]
Let $C_1$ be the threshold in \eqref{sm:tailfirst} for $I=[1/2,2]$. Take
\[
 C_1(1+r)\le T\le c_0/(2|k|),\qquad Q_T\subset Q_{c_0/|k|},
\]
and set
\begin{equation}\label{sm:source_cutoffs}
 \bar h_k=1+(h_k-1)\1_{Q_{c_0/|k|}},\qquad
 d_{k,T}=(h_k-1)\1_{Q_T}.
\end{equation}
Thus $\bar h_k$ agrees with $h_k$ on the larger box and $1+d_{k,T}$
agrees with $h_k$ on the smaller one. We add and subtract the two
truncated means and the linear response to $d_{k,T}$ at height $r$,
\begin{equation}\label{sm:source_four_terms}
\begin{aligned}
  &\mu_{h_k\1_H}(ir)-\mu_H(ir)+\tfrac{15}{8}kJ(r)\\
 &\quad=\left[\mu_{(1+d_{k,T})\1_H}(ir)-\mu_H(ir)
              -\int_H d_{k,T}(w)C_{\1_H}(ir,w)\,\dd^2w\right]\\
 &\qquad+\left[\int_H d_{k,T}(w)C_{\1_H}(ir,w)\,\dd^2w+\tfrac{15}{8}kJ(r)\right]\\
 &\qquad+\bigl[\mu_{h_k\1_H}(ir)-\mu_{\bar h_k\1_H}(ir)\bigr]\\
 &\qquad+\bigl[\mu_{\bar h_k\1_H}(ir)-\mu_{(1+d_{k,T})\1_H}(ir)\bigr]\\
 &\quad=:\mathrm{I}+\mathrm{II}+\mathrm{III}+\mathrm{IV}.
\end{aligned}
\end{equation}

\noindent\emph{Term $\mathrm{I}$.}
By \eqref{sm:pullbacksource},
\[
 \begin{gathered}
 \varepsilon:=\|d_{k,T}\|_\infty<\frac12,\qquad
 \varepsilon\le C|k|T,\\
 (1-\varepsilon)\1_H\le(1+\lambda d_{k,T})\1_H\le(1+\varepsilon)\1_H
 \qquad(0\le\lambda\le1).
 \end{gathered}
\]
Fix $k,T$ and take $N>\sqrt5T$ (so $Q_T\subset H\cap B_N$ by
\eqref{sm:response_boxes}). Applying \eqref{model:linear_response} to
$(1+\lambda d_{k,T})\1_{H\cap B_N}$, integrating over
$0\le\lambda\le1$, and subtracting the linear term at $\lambda=0$ gives
\[
 \begin{aligned}
 &\mu_{(1+d_{k,T})\1_{H\cap B_N}}(ir)-\mu_{\1_{H\cap B_N}}(ir)
   -\int_H d_{k,T}(w)C_{\1_{H\cap B_N}}(ir,w)\,\dd^2w\\
 &\qquad=\int_0^1\!\int_H d_{k,T}(w)
         \bigl[C_{(1+\lambda d_{k,T})\1_{H\cap B_N}}(ir,w)
              -C_{\1_{H\cap B_N}}(ir,w)\bigr]\,\dd^2w\,\dd\lambda.
 \end{aligned}
\]
Because $0\le C_f(ir,w)\le|ir-w|^{-1/4}$ by GKS and GHS, the integrand is
bounded in absolute value by $2\varepsilon\1_{Q_T}(w)|ir-w|^{-1/4}$, which is
integrable on $[0,1]\times H$. Passing $N\to\infty$ via
\eqref{model:source_kernels}, \eqref{model:spin_exhaustion},
\eqref{sp:pointwise_source_exhaustion}, and dominated convergence yields
\begin{equation}\label{sm:truncated_source_response}
 \mathrm{I}=\int_0^1\!\int_H d_{k,T}(w)
       [C_{(1+\lambda d_{k,T})\1_H}(ir,w)-C_{\1_H}(ir,w)]\,\dd^2w\,\dd\lambda.
\end{equation}
The increment $d_{k,T}$ may have either sign. We compare both
$(1+\lambda d_{k,T})\1_H$ and $\1_H$ with the same lower and upper
fields $(1\pm\varepsilon)\1_H$. GHS on $H\cap B_N$ and passage to the
limit as above give, for $w\ne ir$,
\[
 |C_{(1+\lambda d_{k,T})\1_H}(ir,w)-C_{\1_H}(ir,w)|
 \le C_{(1-\varepsilon)\1_H}(ir,w)-C_{(1+\varepsilon)\1_H}(ir,w).
\]
We integrate the right-hand side over $H$ by \eqref{sm:ampresponse}.
Since $[1-\varepsilon,1+\varepsilon]\subset[1/2,3/2]\subset I$,
\eqref{sm:ampbound} with $j=2$ yields
\[
 \begin{aligned}
 \int_H(C_{(1-\varepsilon)\1_H}-C_{(1+\varepsilon)\1_H})(ir,w)\,\dd^2w
 &=\left.\partial_h\mu_{h\1_H}(ir)\right|_{h=1-\varepsilon}
   -\left.\partial_h\mu_{h\1_H}(ir)\right|_{h=1+\varepsilon}\\
 &\le2\varepsilon\sup_{h\in[1/2,3/2]}|\partial_h^2\mu_{h\1_H}(ir)|
 \le C\varepsilon,
 \end{aligned}
\]
and multiplying by $\|d_{k,T}\|_\infty=\varepsilon$ in
\eqref{sm:truncated_source_response} gives
\begin{equation}\label{sm:linearize}
 |\mathrm{I}|\le C\varepsilon^2\le Ck^2T^2.
\end{equation}

\noindent\emph{Term $\mathrm{II}$.}
With $w=u+iv$, the definition of $J(r)$ in
\eqref{sm:weighted_covariance} gives
\[
 \mathrm{II}=\int_H
 \bigl[d_{k,T}(w)+\tfrac{15}{8}kv\bigr]C_{\1_H}(ir,w)\,\dd^2w.
\]
On $Q_T$ the linear term cancels by \eqref{sm:pullbacksource}.
Outside $Q_T$, $d_{k,T}=0$ and $0<v\le|w|$. Thus
\[
 \bigl|d_{k,T}(w)+\tfrac{15}{8}kv\bigr|\le
 \begin{cases}
 Ck^2|w|^2,&w\in Q_T,\\
 \tfrac{15}{8}|k|\,|w|,&w\in H\setminus Q_T.
 \end{cases}
\]
Using \eqref{sm:truncatedsecond} on $Q_T\subset B_{\sqrt5T}$
(with $\log(2+\sqrt5T)\le C\log(2+T)$) and \eqref{sm:tailfirst} on
$H\setminus Q_T\subset\{|w|\ge T\}$ (both inclusions from
\eqref{sm:response_boxes}), we obtain
\begin{equation}\label{sm:linear_source_error}
 \begin{aligned}
 |\mathrm{II}|
 &\le Ck^2\int_{Q_T}|w|^2C_{\1_H}(ir,w)\,\dd^2w
      +C|k|\int_{H\setminus Q_T}|w|C_{\1_H}(ir,w)\,\dd^2w\\
 &\le Ck^2\bigl\{(1+r)^2+\log^{p+1}(2+T)\bigr\}
       +C|k|T^{-1}\log^p(2+T).
 \end{aligned}
\end{equation}

\noindent\textbf{(ii) Restoring the full field and choosing the cutoff.}

\noindent\emph{Term $\mathrm{III}$.}
Let $c,w_0$ be the constants in Lemma~\ref{aux:magnetic_band_general}
for $(h_0,h_1)=(1/2,2)$, choose $C_0>0$ with $cC_0\ge3$, and set
\[
 R_k=\frac{c_0}{10|k|},\qquad \ell_k=C_0\log(1/|k|).
\]
In the coordinates $u+iv=ir-z$, take $\gamma=0$, $R=R_k$ and
band width $\ell_k$ in Lemma~\ref{aux:magnetic_band_general}. For small $|k|$,
$R_k\ge20\ell_k$ and $\ell_k\ge w_0$. The sets $ir-V$ and
$ir-\mathcal B$ have horizontal half-width $R_k$, and their vertical
ranges are
\[
 (r-4R_k,r+3\ell_k),\qquad [r+\ell_k,r+2\ell_k],
\]
respectively. Since $r+3\ell_k\le(A+3C_0)\log(1/|k|)<2c_0/|k|$,
\[
 (ir-V)\cap H\subset Q_{c_0/|k|},\qquad
 ir-\mathcal B\subset Q_{c_0/|k|}.
\]
By the choice of $c_0$, $1/2\le h_k\le2$ on $Q_{c_0/|k|}$.
For $k<0$ the pole $2i/|k|$ lies outside $Q_{c_0/|k|}$ since $c_0\le1/5$.
Because $h_k\1_H$ and $\bar h_k\1_H$
agree on $Q_{c_0/|k|}$ and vanish on $H^c$, they agree on $ir-V$ and are at
least $1/2$ on $ir-\mathcal B$. Moreover, since
$r+4\le A\log(1/|k|)+4=o(|k|^{-1})$,
\[
 B_4(ir)\cap H\subset Q_{c_0/|k|},\qquad
 0\le h_k\1_H,\ \bar h_k\1_H\le2\quad\text{on }B_4(ir),
\]
and $B_4(ir)$ contains the $3$-neighborhood of the unit square centered at $ir$.
The two terms in \eqref{sp:curved_bound} satisfy
\[
 \ell_k^{15/8}R_k^{-2}\le Ck^2\log^{15/8}(1/|k|),\qquad
 R_ke^{-c\ell_k}\le C|k|^{cC_0-1}\le Ck^2 .
\]
Applying Lemma~\ref{aux:magnetic_band_general} and using $p\ge15/8$ yields
\begin{equation}\label{sm:macrocut}
 |\mathrm{III}|=|\mu_{h_k\1_H}(ir)-\mu_{\bar h_k\1_H}(ir)|
 \le Ck^2\log^p(1/|k|).
\end{equation}

\noindent\emph{Term $\mathrm{IV}$.}
By \eqref{sm:pullbacksource},
\[
 |\bar h_k-1-d_{k,T}|\le C|k|\,|w|\,\1_{Q_{c_0/|k|}\setminus Q_T}.
\]
Fix $k,T$ and truncate both fields in $\mathrm{IV}$ to $B_N$,
where $N>\sqrt5c_0/|k|$. Along the linear interpolation
$f_s=\bigl(1+d_{k,T}+s(\bar h_k-1-d_{k,T})\bigr)\1_{H\cap B_N}$ ($0\le s\le1$),
the difference $\bar h_k-1-d_{k,T}$ is supported on
$Q_{c_0/|k|}\setminus Q_T\subset H\cap B_N$ and $f_s\ge\frac12\1_{H\cap B_N}$.
Taking absolute values after integrating \eqref{model:linear_response},
then using GHS to compare $f_s$ with $\frac12\1_{H\cap B_N}$, gives
\[
 \begin{aligned}
 &\left|\mu_{\bar h_k\1_{H\cap B_N}}(ir)
       -\mu_{(1+d_{k,T})\1_{H\cap B_N}}(ir)\right|\\
 &\qquad\le\int_0^1\!\int_{Q_{c_0/|k|}\setminus Q_T}
   |\bar h_k-1-d_{k,T}|\,C_{f_s}(ir,w)\,\dd^2w\,\dd s\\
 &\qquad\le C|k|\int_{Q_{c_0/|k|}\setminus Q_T}
 |w|\,C_{\frac12\1_{H\cap B_N}}(ir,w)\,\dd^2w .
 \end{aligned}
\]
As in the proof of \eqref{sm:truncated_source_response}, the means
converge at $ir$ and the covariances at every $w\ne ir$ as
$N\to\infty$.
For fixed $k,T$ the function $|w|\,|ir-w|^{-1/4}$ is integrable on
$Q_{c_0/|k|}\setminus Q_T$ and dominates the final integrand. We pass
to the limit by dominated convergence, enlarge the domain to
$H\cap\{|w|\ge T\}$ by \eqref{sm:response_boxes}, and apply
\eqref{sm:tailfirst} at field strength $1/2$. This gives
\begin{equation}\label{sm:mesocut}
 \begin{aligned}
  |\mathrm{IV}|&=|\mu_{\bar h_k\1_H}(ir)-\mu_{(1+d_{k,T})\1_H}(ir)|\\
 &\le C|k|\int_{H\cap\{|w|\ge T\}}|w|C_{\frac12\1_H}(ir,w)\,\dd^2w\\
 &\le C|k|T^{-1}\log^p(2+T).
 \end{aligned}
\end{equation}

To combine $\mathrm I$ through $\mathrm{IV}$, use $C_1(1+r)\le T$ and
$|k|T\le c_0/2$ (whence $k^2\le\frac{c_0}{2}|k|T^{-1}$ and
$\log(2+T)\le C\log(1/|k|)$) in \eqref{sm:linear_source_error} and
\eqref{sm:macrocut}. In particular,
\[
 \begin{aligned}
 k^2(1+r)^2&\le Ck^2T^2,\\
 k^2\bigl[\log^{p+1}(2+T)+\log^p(1/|k|)\bigr]
 &\le C|k|T^{-1}\log^{p+1}(1/|k|).
 \end{aligned}
\]
Substituting \eqref{sm:linearize}--\eqref{sm:mesocut} into
\eqref{sm:source_four_terms}
with $M=p+1=23/8$ yields
\begin{equation}\label{geo:source_remainder_bound}
 \left|\mu_{h_k\1_H}(ir)-\mu_H(ir)+\frac{15}{8}kJ(r)\right|
 \le C\left[k^2T^2+|k|T^{-1}\log^M(1/|k|)\right].
\end{equation}
Equating the two powers in \eqref{geo:source_remainder_bound},
$k^2T^2=|k|T^{-1}$, gives $T^3=|k|^{-1}$. Hence
\[
 T=|k|^{-1/3},\qquad k^2T^2=|k|T^{-1}=|k|^{4/3}.
\]
Both cutoff constraints hold uniformly for small $|k|$ since
\[
 C_1(1+r)|k|^{1/3}\le C_1(1+A\log(1/|k|))|k|^{1/3}\longrightarrow0,
 \qquad |k|T=|k|^{2/3}<c_0/2.
\]
Thus \eqref{geo:source_remainder_bound} gives
\begin{equation}\label{sm:fixedinsertion}
 \mu_{h_k\1_H}(ir)
 =\mu_H(ir)-\frac{15}{8}kJ(r)
      +O_A\!\left(|k|^{4/3}\log^M(1/|k|)\right).
\end{equation}

\noindent\textbf{(iii) Moving the observation point.}
The case $r=0$ follows from \eqref{sm:fixedinsertion} since $qr=0$.
For $r>0$ we estimate $k[J(qr)-J(r)]$.
For small $|k|$, set
\[
 h=q^{15/8}=(1-kr/2)^{-15/8}\in[1/2,2],\qquad
 h^{8/15}r=qr,\qquad 0<\delta:=|h-1|\asymp|k|r\longrightarrow0.
\]
For $w\ne ir$, applying the dilation $z\mapsto h^{8/15}z$ in
\eqref{model:source_expansion} with field $h\1_{H\cap B_N}$ multiplies both the
two-spin expectation and the product of the means by
$(h^{8/15})^{2/8}=h^{2/15}$. Subtracting the two gives
\[
 C_{h\1_{H\cap B_N}}(ir,w)
 =h^{2/15}C_{\1_{H\cap B_{h^{8/15}N}}}(ih^{8/15}r,h^{8/15}w).
\]
Letting $N\to\infty$ via \eqref{model:spin_exhaustion} and
\eqref{sp:pointwise_source_exhaustion} then yields
\[
 C_{h\1_H}(ir,w)=h^{2/15}C_{\1_H}(ih^{8/15}r,h^{8/15}w).
\]
In the first height moment we set $w'=h^{8/15}w$. The height and area
then contribute $v=h^{-8/15}\Imm w'$ and
$\dd^2w=h^{-16/15}\dd^2w'$. The product of the three factors is
$h^{2/15}h^{-8/15}h^{-16/15}=h^{-22/15}$, so
\begin{equation}\label{sm:J_scaling}
 \int_H v\, C_{h\1_H}(ir,w)\,\dd^2w
 =h^{-22/15}J(h^{8/15}r).
\end{equation}

For $1/2\le s\le s'\le2$, GHS gives $C_{s\1_H}\ge C_{s'\1_H}$.
Take $T\ge C_1(1+r)$. Using $v\le T$ on $H\cap B_T$, extending
the integral of the nonnegative difference to $H$, and applying
\eqref{sm:ampresponse} and \eqref{sm:ampbound}, we obtain
\[
 \begin{aligned}
 \int_{H\cap B_T}v(C_{s\1_H}-C_{s'\1_H})(ir,w)\,\dd^2w
 &\le T\int_H(C_{s\1_H}-C_{s'\1_H})(ir,w)\,\dd^2w\\
 &=T\left(\left.\partial_b\mu_{b\1_H}(ir)\right|_{b=s}
                -\left.\partial_b\mu_{b\1_H}(ir)\right|_{b=s'}\right)\\
 &=-T\int_s^{s'}\partial_b^2\mu_{b\1_H}(ir)\,\dd b
 \le CT|s-s'|.
 \end{aligned}
\]
On $H\setminus B_T$ the absolute covariance difference is at
most $C_{\frac12\1_H}$, so adding its
contribution via \eqref{sm:tailfirst} yields, for either ordering of
$s,s'\in[1/2,2]$,
\begin{equation}\label{sm:Jcontinuity}
 \int_H v|C_{s\1_H}(ir,w)-C_{s'\1_H}(ir,w)|\,\dd^2w
 \le CT|s-s'|+CT^{-1}\log^p(2+T).
\end{equation}

Since $qr=h^{8/15}r$, \eqref{sm:J_scaling} reads
$J(qr)=h^{22/15}\int_H vC_{h\1_H}(ir,w)\,\dd^2w$, and subtracting
$J(r)=\int_H vC_{\1_H}(ir,w)\,\dd^2w$ produces
\[
 J(qr)-J(r)
 =h^{22/15}\int_H v\,[C_{h\1_H}(ir,w)-C_{\1_H}(ir,w)]\,\dd^2w
  +(h^{22/15}-1)J(r).
\]
To apply \eqref{sm:Jcontinuity} with $\{s,s'\}=\{h,1\}$, we now
choose $T=\delta^{-1/2}$, so $T\delta=T^{-1}=\delta^{1/2}$.
This choice satisfies $T\ge C_1(1+r)$ for all small $|k|$ since
\[
 \delta(1+r)^2\le C|k|r(1+r)^2
 \le C_A|k|\log^3(1/|k|)\longrightarrow0.
\]
Using $|h^{22/15}-1|\le C\delta$ and
$J(r)\le C(1+r)$ from \eqref{sm:weighted_covariance}, we obtain
\[
 |J(qr)-J(r)|\le C\delta^{1/2}\log^p(2+\delta^{-1})+C\delta(1+r).
\]

For $0<r\le1$, use $\delta\asymp|k|r$ to write
\[
 \log(2+\delta^{-1})\le C+\log(1/|k|)+|\log r|,\qquad
 \sup_{0<r\le1}r^{1/2}(1+|\log r|)^p<\infty,
\]
while for $1\le r\le A\log(1/|k|)$ we have
$\log(2+\delta^{-1})\le C\log(1/|k|)$. Multiplying by $|k|$ yields, uniformly
across both ranges,
\begin{equation}\label{geo:source_shift_bound}
 \bigl|k[J(qr)-J(r)]\bigr|
 \le C\left[
      |k|^{3/2}(1+r)^{1/2}\log^M(1/|k|)
           +k^2(1+r)^2\right].
\end{equation}
After division by $|k|^{4/3}$, the right-hand side is at most
\[
 C_A|k|^{1/6}\log^{M+1/2}(1/|k|)
 +C_A|k|^{2/3}\log^2(1/|k|)\longrightarrow0,
\]
so $k[J(qr)-J(r)]=o_A(|k|^{4/3})$.

For small $|k|$ we have $0\le qr\le2A\log(1/|k|)$.
Applying \eqref{sm:fixedinsertion} at $qr$ with $2A$ in place of $A$
gives
\[
 \mu_{h_k\1_H}(iqr)=\mu_H(iqr)-\frac{15}{8}kJ(qr)
      +O_A\!\left(|k|^{4/3}\log^M(1/|k|)\right).
\]
Replacing $kJ(qr)$ by $kJ(r)$ via \eqref{geo:source_shift_bound} establishes
\[
 \mu_{h_k\1_H}(iqr)=\mu_H(iqr)-\frac{15}{8}kJ(r)
      +O_A\!\left(|k|^{4/3}\log^M(1/|k|)\right),
\]
proving \eqref{geo:source_combined_bound} and completing the proof of
Lemma~\ref{geo:source_remainder}.
\hfill\(\square\)

\subsection{Proofs of Lemmas~\ref{sm:homogeneous_identification} and~\ref{sm:homogeneous_scaling}}
\label{app:homogeneous_field}
Fix $h>0$. As in Section~\ref{proof:curvature_flux}, $\Phi^{h/c_{\rm lat}}$
denotes the full-plane magnetization field of \citet{CGN2} at parameter
$h/c_{\rm lat}$. Write $h_\ell=h\1_{B_\ell}$ for $\ell>0$.

\noindent\textbf{Proof of Lemma~\ref{sm:homogeneous_identification}.}
We first prove the joint convergence \eqref{sm:homogeneous_joint_law}
and the moment limit \eqref{sm:disk_polynomial_moments}. The first and
second moments then identify the mean and covariance in
\eqref{proof:whole_plane_mean} and \eqref{proof:whole_plane_covariance}.

\noindent\emph{(i) Comparing the two fields on the lattice.}
For $0\le g\in C_c^\infty(\R^2)$, our first goal is to prove
\begin{equation}\label{sm:homogeneous_laplace}
 \lim_{\ell\to\infty}
 \big\langle e^{\Phi(g)}\big\rangle_{h\1_{B_\ell}}
 =\E\exp\!\big[c_{\rm lat}^{-1}\Phi^{h/c_{\rm lat}}(g)\big].
\end{equation}
We compare the lattice expectations at mesh $a$, let $a\downarrow0$
at fixed $\ell$, and then let $\ell\to\infty$.

Use the cell averages $f_a(aj)$ in \eqref{model:lattice_source}.
For a bounded nonnegative $f$, write $\E_{f,a}$ for the full-plane lattice
expectation with site fields $c_{\rm lat}^{-1}a^{15/8}f_a(aj)$.
Here $f=h$ denotes the constant field. For compactly supported $f$,
the change of measure is given by \eqref{sp:tilted_lattice_law}.

Take $\ell$ large enough that $\operatorname{supp}g\subset B_{\ell/2}$.
For $0\le s\le1$, we compare the effect of adding $h-h_\ell$ to
$h_\ell+sg$ with that of adding it to zero.

Write $\E_{f,a}^{V}$ for expectation in a finite box $V$ with free
boundary conditions. The derivative of a spin mean with respect to a
site field is a covariance. By GKS it is nonnegative, and by GHS it is
nonincreasing in each nonnegative site field
\citep[Eq.~(2.8) and Theorem~2, Eq.~(2.10)]{GHS1970}. Hence
\[
 0\le
 \frac{\dd}{\dd t}\E^{V}_{h_\ell+sg+t(h-h_\ell),a}[\sigma_j]
 \le\frac{\dd}{\dd t}\E^{V}_{t(h-h_\ell),a}[\sigma_j],
 \qquad 0\le t\le1.
\]
Integrate over $0\le t\le1$ and use $\E^{V}_{0,a}[\sigma_j]=0$ by
spin-flip symmetry. Letting $V$ increase to the whole lattice gives
\begin{equation}\label{sm:disk_field_spin_increment}
 0\le\E_{h+sg,a}[\sigma_j]-\E_{h_\ell+sg,a}[\sigma_j]
 \le\E_{h-h_\ell,a}[\sigma_j].
\end{equation}
If $g_a(aj)>0$, the cell at $aj$ meets $B_{\ell/2}$. For small enough $a$,
every cell meeting $aj+[-\ell/4,\ell/4]^2$ lies in $B_\ell$, since
\[
 |aj|+\sqrt{2}\,\ell/4+\sqrt{2}\,a
 \le \ell/2+\sqrt{2}\,\ell/4+2\sqrt{2}\,a<\ell .
\]
The field $h-h_\ell$ therefore vanishes throughout the square.
Fixing plus spins on its boundary gives an upper bound on the mean at $aj$.
After rescaling by $4/\ell$, the critical one-arm bound
\citep[Lemma~2.3, p.~1382]{CJN} yields
\begin{equation}\label{sm:exterior_field_one_arm}
 \E_{h-h_\ell,a}[\sigma_j]\le C(a/\ell)^{1/8}.
\end{equation}

For bounded nonnegative $f$ and $g$ with $g$ compactly supported,
tilting by $e^{s\Phi_a(g_a)}$ adds $s h_j^{(a)}(g)$ to only finitely
many site fields, by \eqref{model:lattice_source}. The tilted law
therefore corresponds to $f+sg$ even when $f$ is constant.
Differentiating the log moment generating function gives, for $s\ge0$,
\begin{equation}\label{sm:lattice_log_mgf_derivative}
 \frac{\dd}{\dd s}\log\E_{f,a}e^{s\Phi_a(g_a)}
 =c_{\rm lat}^{-1}a^{15/8}\sum_j g_a(aj)\E_{f+sg,a}[\sigma_j].
\end{equation}
For our smooth $g\ge0$, subtract \eqref{sm:lattice_log_mgf_derivative}
at $f=h_\ell$ from the same identity at $f=h$ and integrate over
$0\le s\le1$. We obtain
\[
 \log\frac{\E_{h,a}e^{\Phi_a(g_a)}}{\E_{h_\ell,a}e^{\Phi_a(g_a)}}
 =c_{\rm lat}^{-1}a^{15/8}\sum_j g_a(aj)
    \int_0^1\bigl(\E_{h+sg,a}[\sigma_j]-\E_{h_\ell+sg,a}[\sigma_j]\bigr)\dd s .
\]
For each $j$ with $g_a(aj)>0$, \eqref{sm:disk_field_spin_increment}
and \eqref{sm:exterior_field_one_arm} bound the integrand by $C(a/\ell)^{1/8}$.
Since $g_a\ge0$ and $a^{15/8}a^{1/8}=a^2$, we obtain
\begin{equation}\label{sm:disk_log_ratio}
\begin{aligned}
 0\le\log\frac{\E_{h,a}e^{\Phi_a(g_a)}}{\E_{h_\ell,a}e^{\Phi_a(g_a)}}
 &\le C a^{15/8}(a/\ell)^{1/8}\sum_j g_a(aj)\\
 &=C\ell^{-1/8}\sum_j\int_{aj+[0,a)^2}g(x)\,\dd^2x\\
 &=C\ell^{-1/8}\|g\|_1.
\end{aligned}
\end{equation}
Here $a^2g_a(aj)$ is the integral of $g$ over the cell at $aj$,
and the cells partition $\R^2$.

\noindent\emph{(ii) The two lattice limits at fixed $\ell$.}
For both limits, $\ell>0$ is arbitrary and $g\in C_c^\infty(\R^2)$
may have either sign. Under the constant field,
each site has field $a^{15/8}(h/c_{\rm lat})$.
By \citet[Theorem~1.4]{CGN2}, under $\E_{h,a}$,
\[
 \Phi_a(g)=c_{\rm lat}^{-1}\!\left(a^{15/8}\sum_j g(aj)\sigma_j\right)
 \ \Longrightarrow\ c_{\rm lat}^{-1}\Phi^{h/c_{\rm lat}}(g).
\]
Only $O_g(a^{-2})$ cells meet $\operatorname{supp}g$. Since $|\sigma_j|=1$,
\[
\begin{aligned}
 |g_a(aj)-g(aj)|
 &\le a^{-2}\int_{aj+[0,a)^2}|g(x)-g(aj)|\dd^2x
 \le \sqrt{2}\,a\|\nabla g\|_\infty,\\
 |\Phi_a(g_a)-\Phi_a(g)|
 &\le c_{\rm lat}^{-1}a^{15/8}\sum_j|g_a(aj)-g(aj)|
 \le C_g a^{15/8}a^{-2}a=C_g a^{7/8}.
\end{aligned}
\]
Hence
\begin{equation}\label{sm:homogeneous_test_limit}
 \Phi_a(g_a)\Longrightarrow c_{\rm lat}^{-1}\Phi^{h/c_{\rm lat}}(g)
 \qquad\text{under }\E_{h,a}\text{ as }a\downarrow0.
\end{equation}

For the disk field, the weight in \eqref{sp:tilted_lattice_law} involves
$\Phi_a((h_\ell)_a)$, where
\[
 (h_\ell)_a(aj)=h\,\frac{|B_\ell\cap(aj+[0,a)^2)|}{a^2}.
\]
Fix $\alpha,\beta\in\R$. Since $\ell$ is fixed, $f=\alpha g+\beta h_\ell$
is bounded and compactly supported, and its cell averages satisfy
\[
 (\alpha g+\beta h_\ell)_a(aj)=\alpha g_a(aj)+\beta(h_\ell)_a(aj).
\]
The zero-field convergence in Appendix~\ref{app:field_sources}\textup{(ii)}
applied to $f=\alpha g+\beta h_\ell$ gives, under $\E_{0,a}$,
\[
\begin{aligned}
 \alpha\Phi_a(g_a)+\beta\Phi_a((h_\ell)_a)
 &=\Phi_a\bigl((\alpha g+\beta h_\ell)_a\bigr)\\
 &\xrightarrow[a\downarrow0]{\rm law}\Phi(\alpha g+\beta h_\ell)
 =\alpha\Phi(g)+\beta\Phi(h_\ell).
\end{aligned}
\]
Since this holds for every $(\alpha,\beta)\in\R^2$, the Cram\'er--Wold theorem gives
\[
 \bigl(\Phi_a(g_a),\Phi_a((h_\ell)_a)\bigr)
 \ \Longrightarrow\ \bigl(\Phi(g),\Phi(h_\ell)\bigr).
\]
To control the weight, use the logarithmic derivative in
\eqref{sm:lattice_log_mgf_derivative} with initial field $0$ and test $h_\ell$.
In a fixed square containing $B_{\ell+1}$ in its interior,
Lemma~\ref{aux:mean_bounds} gives $\E_{s h_\ell,a}[\sigma_j]\le C_{\ell,h}a^{1/8}$
on the cells meeting $B_\ell$, uniformly for $0\le s\le2$. Hence
\[
 \log\E_{0,a}e^{2\Phi_a((h_\ell)_a)}
 =c_{\rm lat}^{-1}a^{15/8}\sum_j(h_\ell)_a(aj)
   \int_0^2\E_{s h_\ell,a}[\sigma_j]\dd s
 \le C_{\ell,h}\|h_\ell\|_1 .
\]
Thus $e^{\Phi_a((h_\ell)_a)}$ is uniformly integrable as $a\downarrow0$.
For any bounded continuous $F$, joint convergence now allows us to
pass to the limit in the numerator and denominator of \eqref{sp:tilted_lattice_law}. Thus
\begin{equation}\label{sm:disk_test_limit}
\begin{aligned}
 \E_{h_\ell,a}\!\left[F(\Phi_a(g_a))\right]
 &=\frac{\E_{0,a}\!\left[F(\Phi_a(g_a))e^{\Phi_a((h_\ell)_a)}\right]}
         {\E_{0,a}e^{\Phi_a((h_\ell)_a)}}\\
 &\xrightarrow[a\downarrow0]{}
 \frac{\E\!\left[F(\Phi(g))e^{\Phi(h_\ell)}\right]}{\E e^{\Phi(h_\ell)}}
 =\big\langle F(\Phi(g))\big\rangle_{h_\ell}.
\end{aligned}
\end{equation}
The last equality is \eqref{proof:general_source_mean} with $f=h_\ell$.
Applying \eqref{sm:disk_test_limit} to every real linear combination
of finitely many tests gives their joint convergence by the
Cram\'er--Wold theorem.

\noindent\emph{(iii) Exponential moments uniform in $\ell$.}
Passing to the limit in \eqref{sm:disk_log_ratio} requires the unbounded
test $F(x)=e^x$.
For $g\ge0$ we need a uniform bound on
\[
 \E_{f,a}\big[(e^{\Phi_a(g_a)})^2\big]=\E_{f,a}e^{2\Phi_a(g_a)},
 \qquad f\in\{h_\ell,h\}.
\]
We allow any exponent $t>0$ to cover the polynomial moments as well.
Since $0\le h_\ell\le h$, for $f\in\{0,h_\ell,h\}$ and $0\le s\le t$,
\[
 0\le c_{\rm lat}^{-1}a^{15/8}(f+sg)_a(aj)
 \le c_{\rm lat}^{-1}(h+t\|g\|_\infty)a^{15/8}.
\]
Fix a square containing a neighborhood of $\operatorname{supp}g$.
For sufficiently small $a$, every site with $g_a(aj)>0$ lies a fixed positive
distance from its boundary. Lemma~\ref{aux:mean_bounds} therefore gives
\[
 0\le \E_{f+sg,a}[\sigma_j]\le C_{g,h,t}a^{1/8}
 \qquad\text{whenever }g_a(aj)>0 .
\]
Integrating the logarithmic derivative as in \eqref{sm:lattice_log_mgf_derivative}, we obtain
\[
\begin{aligned}
 \log\E_{f,a}e^{t\Phi_a(g_a)}
 &=c_{\rm lat}^{-1}a^{15/8}\sum_j g_a(aj)
     \int_0^t\E_{f+sg,a}[\sigma_j]\dd s\\
 &\le C_{g,h,t}a^{15/8}a^{1/8}\sum_j g_a(aj)
 =C_{g,h,t}\|g\|_1.
\end{aligned}
\]
The bound is independent of $\ell$ because the square is fixed by $g$
and $a^2\sum_jg_a(aj)=\|g\|_1$.
For the negative exponent, spin monotonicity and zero-field spin-flip
symmetry give, in turn,
\[
 \E_{f,a}e^{-t\Phi_a(g_a)}
 \le \E_{0,a}e^{-t\Phi_a(g_a)}
 =\E_{0,a}e^{t\Phi_a(g_a)}
 \le \exp\!\big(C_{g,h,t}\|g\|_1\big).
\]
The last inequality uses the positive exponent estimate at $f=0$.
Since $e^{t|x|}\le e^{tx}+e^{-tx}$, we have
\begin{equation}\label{sm:uniform_lattice_exp_moment}
 \sup_{\ell>0}\max_{f\in\{0,h_\ell,h\}}
 \E_{f,a}e^{t|\Phi_a(g_a)|}\le 2\exp\!\big(C_{g,h,t}\|g\|_1\big)
\end{equation}
for all sufficiently small $a$. Taking $t=2$ gives uniform integrability
of $e^{\Phi_a(g_a)}$ under both laws.

We can now let $a\downarrow0$ in \eqref{sm:disk_log_ratio}.
For fixed $\ell$ with $\operatorname{supp}g\subset B_{\ell/2}$, the limits
\eqref{sm:homogeneous_test_limit} and \eqref{sm:disk_test_limit} yield
\[
 0\le\log\frac{\E\exp\!\big[c_{\rm lat}^{-1}\Phi^{h/c_{\rm lat}}(g)\big]}{\langle e^{\Phi(g)}\rangle_{h_\ell}}
 \le C\ell^{-1/8}\|g\|_1 .
\]
Letting $\ell\to\infty$ proves \eqref{sm:homogeneous_laplace}.

To transfer \eqref{sm:uniform_lattice_exp_moment} to the two continuum
laws, fix $t,\ell,M>0$. Apply \eqref{sm:disk_test_limit} and
\eqref{sm:homogeneous_test_limit} to $F(x)=\min\{e^{t|x|},M\}$. Then
\[
\begin{aligned}
 \big\langle\min\{e^{t|\Phi(g)|},M\}\big\rangle_{h_\ell}
 &=\lim_{a\downarrow0}\E_{h_\ell,a}\min\{e^{t|\Phi_a(g_a)|},M\},\\
 \E\min\{e^{t c_{\rm lat}^{-1}|\Phi^{h/c_{\rm lat}}(g)|},M\}
 &=\lim_{a\downarrow0}\E_{h,a}\min\{e^{t|\Phi_a(g_a)|},M\}.
\end{aligned}
\]
For $f\in\{h_\ell,h\}$, truncation gives
\[
 \lim_{a\downarrow0}\E_{f,a}\min\{e^{t|\Phi_a(g_a)|},M\}
 \le \liminf_{a\downarrow0}\E_{f,a}e^{t|\Phi_a(g_a)|}.
\]
Letting $M\uparrow\infty$ and using monotone convergence gives
\[
\begin{aligned}
 \big\langle e^{t|\Phi(g)|}\big\rangle_{h_\ell}
 &\le \liminf_{a\downarrow0}\E_{h_\ell,a}e^{t|\Phi_a(g_a)|},\\
 \E e^{t c_{\rm lat}^{-1}|\Phi^{h/c_{\rm lat}}(g)|}
 &\le \liminf_{a\downarrow0}\E_{h,a}e^{t|\Phi_a(g_a)|}.
\end{aligned}
\]
By \eqref{sm:uniform_lattice_exp_moment}, both right-hand sides
are bounded by $2\exp(C_{g,h,t}\|g\|_1)$ for every $\ell>0$.

For a real $g\in C_c^\infty(\R^2)$, take $0\le\chi\in C_c^\infty(\R^2)$
equal to one on $\operatorname{supp}g$ and write
\[
 g=\underbrace{(g+\|g\|_\infty\chi)}_{\ge0}
   -\underbrace{\|g\|_\infty\chi}_{\ge0}.
\]
By linearity, the triangle inequality and Cauchy--Schwarz,
\[
\begin{aligned}
 \big\langle e^{t|\Phi(g)|}\big\rangle_{h_\ell}
 &\le \left\langle e^{t|\Phi(g+\|g\|_\infty\chi)|}
                   e^{t|\Phi(\|g\|_\infty\chi)|}\right\rangle_{h_\ell}\\
 &\le \left\langle e^{2t|\Phi(g+\|g\|_\infty\chi)|}\right\rangle_{h_\ell}^{1/2}
      \left\langle e^{2t|\Phi(\|g\|_\infty\chi)|}\right\rangle_{h_\ell}^{1/2}.
\end{aligned}
\]
Both factors are bounded uniformly in $\ell$ by the estimates at $2t$
for nonnegative tests. Applying the same argument to
$c_{\rm lat}^{-1}\Phi^{h/c_{\rm lat}}$ gives, for every real test $g$,
\begin{equation}\label{sm:continuum_test_exp_moments}
 \sup_{\ell>0}\big\langle e^{t|\Phi(g)|}\big\rangle_{h_\ell}<\infty,
 \qquad \E e^{t c_{\rm lat}^{-1}|\Phi^{h/c_{\rm lat}}(g)|}<\infty,\qquad t>0 .
\end{equation}

\noindent\emph{(iv) Joint convergence and polynomial moments.}
Fix $0\le g_1,\ldots,g_m\in C_c^\infty(\R^2)$. By the union bound,
Markov's inequality and \eqref{sm:continuum_test_exp_moments},
\[
 \sup_{\ell>0}\big\langle\1_{\{\max_{1\le j\le m}|\Phi(g_j)|>R\}}\big\rangle_{h_\ell}
 \le e^{-R}\sum_{j=1}^m\sup_{\ell>0}\big\langle e^{|\Phi(g_j)|}\big\rangle_{h_\ell}
 \xrightarrow[R\to\infty]{}0 .
\]
The joint laws of $(\Phi(g_j))_{j=1}^m$ under the disk fields are
therefore tight. Let $Y=(Y_1,\ldots,Y_m)$ have the limit law along any
convergent subsequence with $\ell_k\to\infty$. For $t>0$ and $1\le j\le m$,
\[
 \E e^{t|Y_j|}
 =\lim_{M\to\infty}\lim_{k\to\infty}
   \big\langle\min\{e^{t|\Phi(g_j)|},M\}\big\rangle_{h_{\ell_k}}
 \le\sup_{\ell>0}\big\langle e^{t|\Phi(g_j)|}\big\rangle_{h_\ell}<\infty ,
\]
where weak convergence applies at fixed $M$, followed by monotone convergence
as $M\to\infty$.

For $t_1,\ldots,t_m\ge0$, put $g=\sum_{j=1}^m t_jg_j$. By
\eqref{sm:continuum_test_exp_moments},
\[
 \sup_{\ell>0}\left\langle
   \left(e^{\sum_{j=1}^m t_j\Phi(g_j)}\right)^2\right\rangle_{h_\ell}
 \le\sup_{\ell>0}\big\langle e^{2|\Phi(g)|}\big\rangle_{h_\ell}<\infty .
\]
Uniform integrability of $e^{\Phi(g)}$ allows us to take expectations
along $\ell_k$. Using \eqref{sm:homogeneous_laplace} for the nonnegative
test $g$, we obtain
\[
 \begin{aligned}
 \E\exp\!\left(\sum_{j=1}^m t_jY_j\right)
 &=\lim_{k\to\infty}\big\langle e^{\Phi(g)}\big\rangle_{h_{\ell_k}}\\
 &=\E\exp\!\left(c_{\rm lat}^{-1}
              \sum_{j=1}^m t_j\Phi^{h/c_{\rm lat}}(g_j)\right).
 \end{aligned}
\]

For complex arguments we need a bound on the absolute value of each
integrand. By H\"older's inequality, for $t>0$,
\[
 \E\exp\!\left(t\sum_{j=1}^m|Y_j|\right)
 \le\prod_{j=1}^m\big(\E e^{mt|Y_j|}\big)^{1/m}<\infty.
\]
The same estimate holds for $c_{\rm lat}^{-1}\Phi^{h/c_{\rm lat}}(g_j)$
by \eqref{sm:continuum_test_exp_moments}. On $\max_j|z_j|\le t$,
\[
 \left|e^{\sum_j z_j Y_j}\right|\le e^{t\sum_j|Y_j|},
\]
and the corresponding bound holds for the field pairings. Hence the two transforms
\[
 z\longmapsto \E e^{\sum_{j=1}^m z_jY_j},
 \qquad
 z\longmapsto \E\exp\!\left(c_{\rm lat}^{-1}
             \sum_{j=1}^m z_j\Phi^{h/c_{\rm lat}}(g_j)\right)
\]
are entire in $z=(z_1,\ldots,z_m)\in\C^m$. They agree for
$z=(t_1,\ldots,t_m)\in(0,\infty)^m$, so the one-variable identity
theorem applied in each coordinate extends the equality to $\C^m$.%
\footnote{Fix $t_2,\ldots,t_m>0$. As entire
functions of $z_1$, the two transforms agree at $z_1=1+1/n$ for every
$n\ge1$. These points converge to $1\in\C$, so the transforms agree for all
$z_1\in\C$ by \citet[Chapter~2, Corollary~4.9, p.~52]{SteinShakarchi2003}.
Keeping this $z_1$ fixed, repeat the argument successively in $z_2,\ldots,z_m$.}
Taking $z\in i\R^m$ identifies the characteristic functions. Every
subsequential limit has the same law, so tightness proves
\eqref{sm:homogeneous_joint_law} for nonnegative tests.

For real $g_1,\ldots,g_m$, choose $0\le\chi\in C_c^\infty(\R^2)$ with
$\chi=1$ on $\bigcup_{j=1}^m\operatorname{supp}g_j$. Then
\[
 g_j=\underbrace{(g_j+\|g_j\|_\infty\chi)}_{\ge0}
     -\underbrace{\|g_j\|_\infty\chi}_{\ge0},
 \qquad 1\le j\le m .
\]
Apply the joint convergence for these $2m$ nonnegative tests to the
continuous map $(x_j,y_j)_{j=1}^m\mapsto(x_j-y_j)_{j=1}^m$.
Linearity gives \eqref{sm:homogeneous_joint_law} for real tests.

For any polynomial $P$ on $\R^m$, $|P(x)|^2e^{-\sum_j|x_j|}$ is bounded.
H\"older's inequality and \eqref{sm:continuum_test_exp_moments} with $t=m$ give
\[
\begin{aligned}
 &\sup_{\ell>0}\big\langle |P(\Phi(g_1),\ldots,\Phi(g_m))|^2\big\rangle_{h_\ell}\\
 &\quad\le
 \sup_{x\in\R^m}\!\left(|P(x)|^2 e^{-\sum_{j=1}^m|x_j|}\right)
 \prod_{j=1}^m\left(\sup_{\ell>0}
       \big\langle e^{m|\Phi(g_j)|}\big\rangle_{h_\ell}\right)^{1/m}<\infty.
\end{aligned}
\]
The polynomial evaluations converge in law by
\eqref{sm:homogeneous_joint_law} and continuity of $P$.
Their bounded second moments give uniform integrability, proving
\eqref{sm:disk_polynomial_moments}.

\noindent\emph{(v) Translation invariance and continuity.}
For fixed $z\ne w$ and $\ell>|w|$, the translated disk satisfies
\[
 B_{\ell-|w|}\subset B_\ell(-w)\subset B_{\ell+|w|}.
\]
Translation invariance of the zero-field law in
\eqref{proof:general_source_mean} gives the equalities below.
For the inequalities, integrate \eqref{sp:integrated_source_derivatives}
along each nonnegative field increment. Apply the comparison to
normalized indicators of small disks and shrink the disks using
Lemma~\ref{sm:source_joint_continuity}. The mean increases with the field
and the covariance decreases, so
\[
\begin{aligned}
 \mu_{h_{\ell-|w|}}(0)
 &\le \mu_{h\1_{B_\ell(-w)}}(0)=\mu_{h_\ell}(w)
 \le \mu_{h_{\ell+|w|}}(0),\\
 C_{h_{\ell+|w|}}(z-w,0)
 &\le C_{h\1_{B_\ell(-w)}}(z-w,0)=C_{h_\ell}(z,w)
 \le C_{h_{\ell-|w|}}(z-w,0).
\end{aligned}
\]

For $\ell\ge h$, the truncation in \eqref{proof:field_truncation} is
$h_\ell$. To bound the increasing limit of $\mu_{h_\ell}(0)$, choose
$0\le g\in C_c^\infty(B_1)$ with $\int_{\R^2}g(z)\dd^2z=1$.
For $\ell>1$ and $z\in B_1$, the disk comparison gives
\[
 \mu_{h_{\ell-1}}(0)\le\mu_{h_{\ell-|z|}}(0)\le\mu_{h_\ell}(z).
\]
We extend \eqref{proof:general_source_mean} from indicators to smooth
tests by linearity and uniform approximation. For simple functions $g_n$
converging uniformly to $g$ with common compact support, the two-point
bound preceding \eqref{proof:general_source_mean} gives
$\|\Phi(g_n-g)\|_2\to0$. At fixed $\ell$, Cauchy--Schwarz and
\eqref{model:source_exponential_moments} yield
\[
 \left|\langle\Phi(g_n-g)\rangle_{h_\ell}\right|
 \le \frac{\|\Phi(g_n-g)\|_2(\E e^{2\Phi(h_\ell)})^{1/2}}
          {\E e^{\Phi(h_\ell)}}\longrightarrow0 .
\]
The integrals against $\mu_{h_\ell}$ converge by continuity on the common
compact support. Integrating the disk comparison against $g$ and applying
\eqref{sm:disk_polynomial_moments} with $P(u)=u$, we obtain
\[
 \mu_{h_{\ell-1}}(0)
 \le\int_{\R^2}g(z)\mu_{h_\ell}(z)\dd^2z
 =\langle\Phi(g)\rangle_{h_\ell}
 \longrightarrow c_{\rm lat}^{-1}\E\Phi^{h/c_{\rm lat}}(g)<\infty .
\]

Thus $\mu_{h_\ell}(0)$ increases to a finite limit. For $z\ne w$,
the bound following Lemma~\ref{sm:source_joint_continuity} gives
\[
 0\le C_{h_{\ell'}}(z,w)\le C_{h_\ell}(z,w)\le |z-w|^{-1/4},
 \qquad \ell'\ge\ell,
\]
where the middle inequality follows from the same field comparison.
For fixed $w$, replacing $\ell$ by $\ell\pm|w|$ leaves both limits
unchanged. The two disk comparisons therefore yield
\[
\begin{aligned}
 0\le\mu_{h_\ell}(w)&\uparrow
 \mu_{h\1_{\R^2}}(w)=\mu_{h\1_{\R^2}}(0)<\infty,\\
 C_{h_\ell}(z,w)&\downarrow
 {\inf_{\ell'>0} C_{h_{\ell'}}(z,w)
 =\inf_{\ell'>0} C_{h_{\ell'}}(z-w,0)}.
\end{aligned}
\]
Write $C_{h\1_{\R^2}}(z,w)$ for this disk limit. As the infimum of
continuous covariances it is upper semicontinuous off the diagonal.
For lower semicontinuity, we express the two-spin expectation as a
supremum.

Fix $0<\ell<\ell'$ and disks $U_1,U_2$. For $f=h_\ell+s(h_{\ell'}-h_\ell)$,
\[
 \frac{\dd}{\dd s}\langle X_{U_1}X_{U_2}\rangle_f
 =\Cov_f\!\left(X_{U_1}X_{U_2},\Phi(h_{\ell'}-h_\ell)\right)\ge0,
 \qquad 0\le s\le1,
\]
where the equality follows from \eqref{proof:general_source_mean} and the inequality
from Lemma~\ref{proof:continuum_gks} since $h_{\ell'}-h_\ell\ge0$. Integrating in $s$ gives
\[
 \langle X_{U_1}X_{U_2}\rangle_{h_\ell}
 \le \langle X_{U_1}X_{U_2}\rangle_{h_{\ell'}} .
\]
For each of the two fixed fields, Lemma~\ref{sm:source_joint_continuity}
and \eqref{model:source_kernels} give continuity of the two-spin expectation at $z\ne w$.
Divide by $|U_1||U_2|$, use \eqref{sm:two_spin_windows}, and shrink the disks
to $z$ and $w$, respectively. Then
\[
 \langle\sigma(z)\sigma(w)\rangle_{h_\ell}
 \le \langle\sigma(z)\sigma(w)\rangle_{h_{\ell'}} .
\]
Let $\ell\to\infty$ with $z\ne w$ fixed. The two-spin expectation
increases to its supremum and both means tend to $\mu_{h\1_{\R^2}}(0)$.
By \eqref{model:source_kernels},
\[
 C_{h\1_{\R^2}}(z,w)=\inf_\ell C_{h_\ell}(z,w)
 =\sup_\ell\langle\sigma(z)\sigma(w)\rangle_{h_\ell}
   -\mu_{h\1_{\R^2}}(0)^2 .
\]
For fixed $\ell$, continuity of the two-spin expectation implies
\[
\begin{aligned}
 &\langle\sigma(z)\sigma(w)\rangle_{h_\ell}-\mu_{h\1_{\R^2}}(0)^2\\
 &\quad=\lim_{(z',w')\to(z,w)}
 \bigl(\langle\sigma(z')\sigma(w')\rangle_{h_\ell}-\mu_{h\1_{\R^2}}(0)^2\bigr)
 \le \liminf_{(z',w')\to(z,w)}C_{h\1_{\R^2}}(z',w').
\end{aligned}
\]
Taking the supremum over $\ell$ on the left gives
\[
 C_{h\1_{\R^2}}(z,w)
 \le \liminf_{(z',w')\to(z,w)}C_{h\1_{\R^2}}(z',w').
\]
This proves lower semicontinuity and hence continuity off the diagonal.

\noindent\emph{(vi) The integral identities.}
For any real $g\in C_c^\infty(\R^2)$, take $P(u)=u$ in
\eqref{sm:disk_polynomial_moments}. Then
\[
\begin{aligned}
 c_{\rm lat}^{-1}\E\Phi^{h/c_{\rm lat}}(g)
 &=\lim_{\ell\to\infty}\langle\Phi(g)\rangle_{h_\ell}
  =\lim_{\ell\to\infty}\int_{\R^2}g(z)\mu_{h_\ell}(z)\dd^2z\\
 &=\mu_{h\1_{\R^2}}(0)\int_{\R^2}g(z)\dd^2z ,
\end{aligned}
\]
where the second equality uses the mean density in
\eqref{proof:general_source_mean} and the last follows by dominated convergence
since $|g(z)\mu_{h_\ell}(z)|\le |g(z)|\mu_{h\1_{\R^2}}(0)$.
This proves \eqref{proof:whole_plane_mean}.

For real $g_1,g_2\in C_c^\infty(\R^2)$, first fix $\ell$. We claim that
\[
 \begin{aligned}
  &\iint_{\R^2\times\R^2} g_1(z)g_2(w)C_{h_\ell}(z,w)\dd^2z\,\dd^2w\\
  &\qquad=\langle\Phi(g_1)\Phi(g_2)\rangle_{h_\ell}
         -\langle\Phi(g_1)\rangle_{h_\ell}\langle\Phi(g_2)\rangle_{h_\ell}.
 \end{aligned}
\]
For simple functions this follows from \eqref{proof:general_source_mean},
\eqref{sm:two_spin_windows} and \eqref{model:source_kernels}. Approximate
one test at a time as in part~\textup{(v)}, keeping the other test $f$
fixed. Since $|x|^4\le 4!e^{|x|}$, \eqref{model:source_exponential_moments}
at $t=1$ for $f$ and at $t=4$ for $h_\ell$ gives
\[
 \E\!\left[|\Phi(f)|^2e^{2\Phi(h_\ell)}\right]
 \le \big(\E|\Phi(f)|^4\big)^{1/2}
      \big(\E e^{4\Phi(h_\ell)}\big)^{1/2}<\infty .
\]
Thus the $L^2$ convergence of the approximating
pairings also gives convergence of their expectations against
$\Phi(f)e^{\Phi(h_\ell)}$. On the integral side, the kernel bound
$0\le C_{h_\ell}(z,w)\le |z-w|^{-1/4}$ is locally integrable since
\[
 \int_{|w-z|<1}|w-z|^{-1/4}\dd^2w
 =2\pi\int_0^1r^{3/4}\dd r=\frac{8\pi}{7}.
\]
Dominated convergence on the common compact supports proves the
claimed identity for smooth tests.

For the mixed moment and the two means, apply
\eqref{sm:disk_polynomial_moments} with $P(u_1,u_2)$ equal to
$u_1u_2$, $u_1$ and $u_2$, respectively. It follows that
\[
 \Cov_{h_\ell}\big(\Phi(g_1),\Phi(g_2)\big)
 \longrightarrow c_{\rm lat}^{-2}
 \Cov\big(\Phi^{h/c_{\rm lat}}(g_1),\Phi^{h/c_{\rm lat}}(g_2)\big).
\]
On the integral side, part~\textup{(v)} gives
\[
\begin{aligned}
 C_{h_\ell}(z,w)&\downarrow C_{h\1_{\R^2}}(z,w) \qquad (z\ne w),\\
 |g_1(z)g_2(w)C_{h_\ell}(z,w)|
 &\le \frac{|g_1(z)g_2(w)|}{|z-w|^{1/4}}\in L^1(\R^2\times\R^2).
\end{aligned}
\]
Dominated convergence therefore yields
\[
 \iint_{\R^2\times\R^2}g_1(z)g_2(w)C_{h\1_{\R^2}}(z,w)\dd^2z\,\dd^2w
   =c_{\rm lat}^{-2}\Cov\big(\Phi^{h/c_{\rm lat}}(g_1),\Phi^{h/c_{\rm lat}}(g_2)\big).
\]
This proves \eqref{proof:whole_plane_covariance} and completes the proof
of Lemma~\ref{sm:homogeneous_identification}.\hfill\(\square\)

\goodbreak
\noindent\textbf{Proof of Lemma~\ref{sm:homogeneous_scaling}.}
We apply the scaling law for the homogeneous field to
\eqref{proof:whole_plane_mean} and \eqref{proof:whole_plane_covariance}.
In the notation of \citet[Theorem~4.2 and the integral identity on p.~1397]{CJN},
we have, as random distributions,
\[
 \Phi^{\lambda^{15/8}h_0}(x)
 \overset{\rm law}{=}\lambda^{1/8}\Phi^{h_0}(\lambda x),
 \qquad \lambda,h_0>0.
\]
In our normalization the unit field corresponds to $h_0=1/c_{\rm lat}$.
To obtain the field of strength $h>0$, choose $\lambda$ so that
\[
 \lambda^{15/8}h_0=\frac{h}{c_{\rm lat}}
 \quad\Longleftrightarrow\quad \lambda=h^{8/15}.
\]
Pair the two fields with a real test $g\in C_c^\infty(\R^2)$ and
change variables from $x$ to $y=\lambda x$. With the integrals
understood as distributional pairings, we obtain
\begin{equation}\label{sm:homogeneous_pairing_scaling}
\begin{aligned}
 c_{\rm lat}^{-1}\Phi^{h/c_{\rm lat}}(g)
 &=c_{\rm lat}^{-1}\int_{\R^2}
   \Phi^{h/c_{\rm lat}}(x)g(x)\,\dd^2x\\
 &\overset{\rm law}{=}\lambda^{1/8}c_{\rm lat}^{-1}\int_{\R^2}
   \Phi^{1/c_{\rm lat}}(\lambda x)g(x)\,\dd^2x\\
 &=\lambda^{1/8-2}c_{\rm lat}^{-1}\int_{\R^2}
   \Phi^{1/c_{\rm lat}}(y)g(y/\lambda)\,\dd^2y\\
 &=\lambda^{1/8-2}c_{\rm lat}^{-1}
   \Phi^{1/c_{\rm lat}}\bigl(g(\cdot/\lambda)\bigr),
\end{aligned}
\end{equation}
where $\dd^2x=\lambda^{-2}\dd^2y$. The equality in law holds jointly
for any finite collection of tests.

\noindent\emph{(i) The mean.}
Choose $g$ with $\int_{\R^2}g(x)\dd^2x=1$. Take expectations in
\eqref{sm:homogeneous_pairing_scaling} and apply \eqref{proof:whole_plane_mean}
to $g$ at strength $h$ and to $g(\cdot/\lambda)$ at strength $1$. Then
\[
\begin{aligned}
 \mu_{h\1_{\R^2}}(0)
 &=\lambda^{1/8-2}\mu_{\R^2}(0)
   \int_{\R^2}g(y/\lambda)\dd^2y\\
 &=\lambda^{1/8-2}B\lambda^2=B\lambda^{1/8},
\end{aligned}
\]
where $\mu_{\R^2}(0)=B$ by \eqref{main:flat_profile} and
$\dd^2y=\lambda^2\dd^2x$. Translation invariance from
Lemma~\ref{sm:homogeneous_identification} now gives
\[
 \mu_{h\1_{\R^2}}(z)=\mu_{h\1_{\R^2}}(0)
 =B\lambda^{1/8}=B(h^{8/15})^{1/8}=Bh^{1/15}.
\]
This proves \eqref{model:homogeneous_mean_scaling}. The exponent agrees
with that obtained by \citet[Proposition~3.1]{CEDP} for the mean
magnetization per unit area in a square under the full-plane law.

\noindent\emph{(ii) The covariance.}
For real $g_1,g_2\in C_c^\infty(\R^2)$, apply
\eqref{sm:homogeneous_pairing_scaling} jointly to the two tests in
\eqref{proof:whole_plane_covariance}. Each pairing contributes a factor
$\lambda^{1/8-2}$, so
\[
\begin{aligned}
 &\iint_{\R^2\times\R^2}g_1(z)g_2(w)C_{h\1_{\R^2}}(z,w)\dd^2z\,\dd^2w\\
 &\quad=\lambda^{1/4-4}c_{\rm lat}^{-2}
 \Cov\Bigl(\Phi^{1/c_{\rm lat}}\bigl(g_1(\cdot/\lambda)\bigr),
           \Phi^{1/c_{\rm lat}}\bigl(g_2(\cdot/\lambda)\bigr)\Bigr).
\end{aligned}
\]
Use \eqref{proof:whole_plane_covariance} at $h=1$ for the rescaled tests.
Under $(x,y)=(\lambda z,\lambda w)$ the factor becomes
\[
 (\lambda^{1/8-2})^2\lambda^4=\lambda^{1/4-4}\lambda^4=\lambda^{1/4}.
\]
Consequently,
\[
\begin{aligned}
 &\iint_{\R^2\times\R^2}g_1(z)g_2(w)C_{h\1_{\R^2}}(z,w)\dd^2z\,\dd^2w\\
 &\quad=\lambda^{1/4-4}\iint_{\R^2\times\R^2}
 g_1(x/\lambda)g_2(y/\lambda)C_{\1_{\R^2}}(x,y)\dd^2x\,\dd^2y\\
 &\quad=\lambda^{1/4}\iint_{\R^2\times\R^2}
 g_1(z)g_2(w)C_{\1_{\R^2}}(\lambda z,\lambda w)\dd^2z\,\dd^2w.
\end{aligned}
\]

To recover the kernels at $z\ne w$, take $0<\varepsilon<|z-w|/4$ and choose
nonnegative $g_1,g_2\in C_c^\infty(\R^2)$ with
\[
 \int_{\R^2}g_1(x)\dd^2x=\int_{\R^2}g_2(y)\dd^2y=1,\qquad
 \operatorname{supp}g_1\subset B_\varepsilon(z),\quad
 \operatorname{supp}g_2\subset B_\varepsilon(w).
\]
The two kernels have the same average against $g_1(x)g_2(y)$.
Subtracting this common average from their values at $(z,w)$
and applying the triangle inequality gives
\[
\begin{aligned}
 &\left|C_{h\1_{\R^2}}(z,w)-\lambda^{1/4}C_{\1_{\R^2}}(\lambda z,\lambda w)\right|\\
 &\quad\le
 \sup_{x\in B_\varepsilon(z),\,y\in B_\varepsilon(w)}
 \big|C_{h\1_{\R^2}}(z,w)-C_{h\1_{\R^2}}(x,y)\big|\\
 &\qquad+\lambda^{1/4}
 \sup_{x\in B_\varepsilon(z),\,y\in B_\varepsilon(w)}
 \big|C_{\1_{\R^2}}(\lambda x,\lambda y)-C_{\1_{\R^2}}(\lambda z,\lambda w)\big|.
\end{aligned}
\]
The two disks are disjoint. For fixed $\lambda>0$, continuity off the
diagonal in Lemma~\ref{sm:homogeneous_identification} makes both suprema
tend to zero as $\varepsilon\downarrow0$. Thus
\[
 C_{h\1_{\R^2}}(z,w)=\lambda^{1/4}C_{\1_{\R^2}}(\lambda z,\lambda w)
 =h^{2/15}C_{\1_{\R^2}}\bigl(h^{8/15}z,h^{8/15}w\bigr),
\]
since $\lambda^{1/4}=(h^{8/15})^{1/4}=h^{2/15}$.
This proves \eqref{model:homogeneous_covariance_scaling}.\hfill\(\square\)

\subsection{Proof of Lemma~\ref{geo:bulk_covariance_comparison}}
\label{app:bulk_covariance_comparison}
We first prove the pointwise comparison. To estimate the first moment
in \eqref{sm:Efirst}, we compute the total covariance in the unit
field on the plane, then bound the integral of the covariance
difference over $H$ before inserting the weight $|w-ir|$.

Fix $r\ge0$, $w\in H\setminus\{ir\}$ and $N>0$. Take nonnegative smooth
tests $u,v$ of mass one supported in disjoint disks about $ir$ and
$w$, respectively. We take the disks in the full plane, including
when $r=0$. By GKS and by GHS in \eqref{sp:integrated_source_derivatives}
with $f=\1_{H\cap B_N}$ and $g=\1_{B_N\setminus H}$,
\[
 0\le\Cov_{\1_{B_N}}\bigl(\Phi(u),\Phi(v)\bigr)
 \le\Cov_{\1_{H\cap B_N}}\bigl(\Phi(u),\Phi(v)\bigr).
\]
At fixed $N$, shrinking the disks and using
Lemma~\ref{sm:source_joint_continuity} yields
\[
 0\le C_{\1_{B_N}}(ir,w)\le C_{\1_{H\cap B_N}}(ir,w).
\]
In \eqref{model:source_kernels} we let $N\to\infty$ using
\eqref{model:spin_exhaustion} for the two-spin expectations and
\eqref{sp:pointwise_source_exhaustion} for the means. For the field on
$B_N$ this is the disk limit of Lemma~\ref{sm:homogeneous_identification}
with $h=1$ and $\ell=N$. We obtain
\begin{equation}\label{sm:covariance_difference}
 \begin{gathered}
 E_r(w):=C_{\1_H}(ir,w)-C_{\1_{\R^2}}(ir,w),\\
 0\le E_r(w)\le C_{\1_H}(ir,w),
 \qquad r\ge0,\quad w\in H\setminus\{ir\}.
 \end{gathered}
\end{equation}

\noindent\textbf{(i) The homogeneous response.}
For $L>N>0$ and $0<\delta\le1/2$, integrating \eqref{model:linear_response}
along $\1_{B_L}+t\delta\1_{B_N}$ on $0\le t\le1$ gives
\[
 \frac{\mu_{\1_{B_L}+\delta\1_{B_N}}(0)-\mu_{\1_{B_L}}(0)}{\delta}
 =\int_0^1\!\int_{B_N}
 C_{\1_{B_L}+t\delta\1_{B_N}}(0,w)\,\dd^2w\,\dd t.
\]
Since $L>N$ ensures
$\1_{B_L}\le\1_{B_L}+t\delta\1_{B_N}\le(1+\delta)\1_{B_L}$,
GHS implies
\[
 \int_{B_N}C_{(1+\delta)\1_{B_L}}(0,w)\,\dd^2w
 \le\frac{\mu_{\1_{B_L}+\delta\1_{B_N}}(0)-\mu_{\1_{B_L}}(0)}{\delta}
 \le\int_{B_N}C_{\1_{B_L}}(0,w)\,\dd^2w.
\]
We first let $L\to\infty$ at fixed $N,\delta$. By
Lemma~\ref{sm:homogeneous_identification}, for $h=1$ and $h=1+\delta$,
\[
 0\le C_{h\1_{B_L}}(0,w)\le |w|^{-1/4},\qquad
 C_{h\1_{B_L}}(0,w)\longrightarrow C_{h\1_{\R^2}}(0,w)
 \quad(w\ne0),
\]
where the upper bound follows from GHS. Since $|w|^{-1/4}$ is
integrable on $B_N$, dominated convergence applies to both integrals.
The two means converge by \eqref{sp:pointwise_source_exhaustion}, and
$\mu_{\1_{\R^2}}(0)=B$ by \eqref{main:flat_profile}. Thus
\[
 \int_{B_N}C_{(1+\delta)\1_{\R^2}}(0,w)\,\dd^2w
 \le\frac{\mu_{\1_{\R^2}+\delta\1_{B_N}}(0)-B}{\delta}
 \le\int_{B_N}C_{\1_{\R^2}}(0,w)\,\dd^2w.
\]

To compare the two integrals as $N\to\infty$, we use
\eqref{model:homogeneous_covariance_scaling} at $h=1+\delta$,
\[
 C_{(1+\delta)\1_{\R^2}}(0,w)
 =(1+\delta)^{2/15}C_{\1_{\R^2}}(0,(1+\delta)^{8/15}w).
\]
The substitution $w'=(1+\delta)^{8/15}w$ contributes the area factor
$(1+\delta)^{-16/15}$, and \eqref{sp:bulk_cov} ensures integrability.
Hence
\[
 \int_{\R^2}C_{(1+\delta)\1_{\R^2}}(0,w)\,\dd^2w
 =(1+\delta)^{-14/15}\int_{\R^2}C_{\1_{\R^2}}(0,w)\,\dd^2w<\infty.
\]
To pass to the limit in the numerator, compare the three fields
\[
 (1+\delta)\1_{B_N}\le\1_{\R^2}+\delta\1_{B_N}
 \le(1+\delta)\1_{\R^2}.
\]
Lemma~\ref{proof:continuum_gks} and exhaustion order the corresponding
means at $0$. By \eqref{sp:pointwise_source_exhaustion} and
\eqref{model:homogeneous_mean_scaling},
\[
 \mu_{(1+\delta)\1_{B_N}}(0)
 \longrightarrow \mu_{(1+\delta)\1_{\R^2}}(0)=B(1+\delta)^{1/15},
\]
so the middle mean has the same limit. Monotone convergence in the
two covariance integrals on $B_N\uparrow\R^2$ now yields
\[
 (1+\delta)^{-14/15}\int_{\R^2}C_{\1_{\R^2}}(0,w)\,\dd^2w
 \le\frac{B[(1+\delta)^{1/15}-1]}{\delta}
 \le\int_{\R^2}C_{\1_{\R^2}}(0,w)\,\dd^2w.
\]
Letting $\delta\downarrow0$ proves
\begin{equation}\label{sm:homogeneous_response}
 \int_{\R^2}C_{\1_{\R^2}}(0,w)\,\dd^2w=\frac B{15}.
\end{equation}

\noindent\textbf{(ii) The unweighted covariance difference.}
For $r\ge0$ and $1/2\le h\le3/2$, \eqref{sm:ampscaling} and
\eqref{main:flat_deficit_profile} give
\begin{equation}\label{sm:amplitude_gap}
 \Delta_r(h):=\mu_{h\1_H}(ir)-Bh^{1/15}
 =-h^{1/15}\rho(h^{8/15}r).
\end{equation}
By translation invariance of $C_{\1_{\R^2}}$ and \eqref{sm:homogeneous_response},
\[
 \int_H C_{\1_{\R^2}}(ir,w)\,\dd^2w
 =\frac B{15}-\int_{H^c}C_{\1_{\R^2}}(ir,w)\,\dd^2w.
\]
Integrating \eqref{sm:covariance_difference} over $H$, we use
\eqref{sm:ampresponse} at $h=1$ for the half-plane covariance and the
preceding identity for the whole-plane covariance. Thus
\[
 \int_H E_r(w)\,\dd^2w
 =\left.\partial_h\mu_{h\1_H}(ir)\right|_{h=1}
  -\left(\frac B{15}-\int_{H^c}C_{\1_{\R^2}}(ir,w)\,\dd^2w\right).
\]
Since $\left.\partial_h(Bh^{1/15})\right|_{h=1}=B/15$,
\eqref{sm:amplitude_gap} gives
\[
 \int_H E_r(w)\,\dd^2w
 =\Delta_r'(1)+\int_{H^c}C_{\1_{\R^2}}(ir,w)\,\dd^2w.
\]

Let $c>0$ be the smaller decay rate in \eqref{sp:rho_decay} and
\eqref{sp:bulk_cov}, and put $c_0=2^{-8/15}c$. On $h\in[1/2,3/2]$,
\eqref{sp:rho_decay} and \eqref{sm:ampbound} imply
\[
 |\Delta_r(h)|=h^{1/15}\rho(h^{8/15}r)\le Ce^{-c_0r},\qquad
 \sup_{1/2\le h\le3/2}|\Delta_r''(h)|\le C.
\]
For $0<\delta\le1/4$, Taylor's formula around $h=1$ yields
\[
 |\Delta_r'(1)|
 \le\frac{|\Delta_r(1+\delta)|+|\Delta_r(1)|}{\delta}
       +\frac\delta2\sup_{1/2\le h\le3/2}|\Delta_r''(h)|
 \le C(e^{-c_0r}/\delta+\delta),
\]
so taking $\delta=\tfrac14 e^{-c_0r/2}$
bounds $|\Delta_r'(1)|\le Ce^{-c_0r/2}$. On $H^c$, every $w$ satisfies
$|w-ir|\ge r$, so polar coordinates $s=|w-ir|$ in \eqref{sp:bulk_cov} show that
\[
 \int_{H^c}C_{\1_{\R^2}}(ir,w)\,\dd^2w
 \le 2\pi C\int_r^\infty s^{3/4}e^{-cs}\,\dd s
 \le 2\pi Ce^{-cr/2}\int_0^\infty s^{3/4}e^{-cs/2}\,\dd s
 \le C'e^{-cr/2}.
\]
Adding the two estimates and setting $c_1=c_0/2<c/2$ (with
$E_r\ge0$) yields
\begin{equation}\label{sm:unweighted_covariance_comparison}
 0\le\int_HE_r(w)\,\dd^2w\le Ce^{-c_1r},\qquad r\ge0.
\end{equation}

\noindent\textbf{(iii) The first moment.}
Let $C_1$ and $p$ be the threshold and logarithmic exponent in
\eqref{sm:tailfirst} for $h=1$. We split the integral at radius
$T\ge C_1(1+r)$ about $ir$. Inside the disk we bound the weight by $T$
and use \eqref{sm:unweighted_covariance_comparison}. Outside the disk
we use $E_r(w)\le C_{\1_H}(ir,w)$ and the second estimate in
\eqref{sm:tailfirst}. This gives
\begin{equation}\label{sm:covariance_interpolation}
 \begin{aligned}
 \int_H|w-ir|E_r(w)\,\dd^2w
 &\le T\int_HE_r(w)\,\dd^2w
      +\int_{H\cap\{|w-ir|>T\}}|w-ir|C_{\1_H}(ir,w)\,\dd^2w\\
 &\le CTe^{-c_1r}+CT^{-1}\log^p(2+T).
 \end{aligned}
\end{equation}
Choosing
\[
 T=C_1(1+r)e^{c_1r/2}\ge C_1(1+r),\qquad
 \log(2+T)\le C(1+r),
\]
yields
\[
 \int_H|w-ir|E_r(w)\,\dd^2w
 \le C\bigl[(1+r)+(1+r)^{p-1}\bigr]e^{-c_1r/2}
 \le Ce^{-c_1r/4},
\]
which proves \eqref{sm:Efirst}.
\hfill\(\square\)

\subsection{Proof of Lemma~\ref{geo:magnetic_stress}}
\label{app:geo_magnetic_stress}

We first prove the limits \eqref{mag:stress_spin_limit} and
\eqref{mag:stress_pair_limit}. We work locally, with a magnetic field
equal to $h$ in a disk about each angular pair. We estimate the effect of
the field inside the disk in radial norm, then bound the pairing with the
insertions outside it. We use these estimates to derive the Ward identities
and to control the correlations at large and small distances.

Let $\mathcal H$ be the radial Hilbert space of \eqref{ct:radial_structure}
and $H_0$ the generator in \eqref{ct:radial_generator}.
We use $\|\cdot\|$ for the vector and operator norms on $\mathcal H$,
$\|\cdot\|_{\mathcal F}$ for the corresponding norms on the Fock space
$\mathcal F$ constructed below, and $\|\cdot\|_2$ for the Euclidean norm
on vectors indexed by spin rows.

Rotations preserve \eqref{ct:radial_structure} and act unitarily on
$\mathcal H$. For a product of separated spins, continuity of the
reflected correlations implies norm continuity under rotation.
Since these products span a dense subspace, the rotation group is
strongly continuous on $\mathcal H$. By Stone's theorem its
self-adjoint generator $P_0$ satisfies
\begin{equation}\label{mag:radial_rotation}
 e^{i\alpha P_0}\prod_{j=1}^m\sigma(z_j)
 =\prod_{j=1}^m\sigma(e^{i\alpha}z_j),\qquad \alpha\in\R.
\end{equation}

\noindent\textbf{(i) The critical radial generators.}
At the origin, the change of angle $\phi\mapsto\phi+\alpha$ in
\eqref{ct:angular} yields
\[
 e^{i\alpha P_0}\mathcal S_\varepsilon
 =e^{2i\alpha}\mathcal S_\varepsilon .
\]
A radial magnetic field preserves $\ker(P_0-2)$ but can mix vectors
in this subspace. We therefore need a bound on the whole subspace.
In the coordinates $z=e^{t+i\theta}$ the annulus $1/2<|z|<1$ is a
cylinder of circumference $2\pi$ and length $\log 2$. By
\eqref{ct:radial_generator}, propagation across this cylinder at zero
field is $2^{-H_0}$. We will prove
\[
 H_0\ge |P_0|,
 \qquad
 \|2^{-H_0}v\|\le \tfrac14\|v\|\quad(v\in\ker(P_0-2)).
\]
We first compare energy and momentum in the limiting cylinder spectrum.
To transfer the comparison to $\mathcal H$, we then identify radial
inner products with limits of cylinder correlations.

\noindent\emph{The cylinder spectrum.}
Fix $N\in2\N$ and let $a_N=2\pi/N$.
For spin rows $\xi,\eta\in\{-1,1\}^N$ indexed modulo $N$, splitting each horizontal
bond weight equally between adjacent steps gives the symmetrized transfer matrix
\[
 W_N(\xi,\eta)=\exp\!\left\{\beta_c\sum_{j=1}^N
 \left(\tfrac12\xi_j\xi_{j+1}+\xi_j\eta_j+\tfrac12\eta_j\eta_{j+1}\right)\right\},
 \qquad V_N=\frac{W_N}{\lambda_{\max}(W_N)} .
\]
To define the generator of $V_N$, write
\[
 W_N=D_N K_N^{\otimes N}D_N,\qquad
 D_N(\xi,\xi)=\exp\!\left(\tfrac{\beta_c}{2}\sum_j\xi_j\xi_{j+1}\right),
 \qquad K_N=(e^{\beta_c uv})_{u,v=\pm1},
\]
where $D_N$ is diagonal. The eigenvalues of $K_N$ are
$2\cosh\beta_c$ and $2\sinh\beta_c$. Both are positive, so $V_N$ is
positive definite and has a self-adjoint logarithm. By Perron--Frobenius
its largest eigenvalue $1$ is simple with a positive eigenvector
$\psi_N$. With $\|v\|_2^2=\sum_\eta|v(\eta)|^2$, we take
\[
 \begin{gathered}
 H_N=-a_N^{-1}\log V_N\ge0,\\
 V_N\psi_N=\psi_N,\qquad H_N\psi_N=0,\qquad \|\psi_N\|_2=1.
 \end{gathered}
\]
For fixed $N$, the transfer matrix varies continuously with $\beta$
on each joint sector of translations and spin reversal. Letting
$\beta\downarrow\beta_c$ from the low-temperature side in
\citet[Section~2, Eqs.~(9)--(13)]{IL} therefore gives the critical
occupation energies, counted with multiplicity.

By \citet[Section~4, Eqs.~(33)--(34)]{BL}, the Neveu--Schwarz
and Ramond mode sets are
\[
 \mathrm{NS}=(\Z+\tfrac12)\cap(-N/2,N/2),\qquad
 \mathrm R=\Z\cap(-N/2,N/2],
\]
and each occupation number is $0$ or $1$. We use even total occupation
in both sectors. In $\mathrm R$ this fixes the occupation of the zero
mode once the nonzero modes are specified. At criticality the zero mode
has zero energy and momentum.

Write $e_N(r)$ for the energy of mode $r$ and $d_N$ for the Ramond
vacuum energy minus the Neveu--Schwarz vacuum energy.
The vacuum energy in each sector is
$-\tfrac12\sum_r e_N(r)$ up to a common constant. Since
$1/(2a_N)=N/(4\pi)$,
\[
 \begin{gathered}
 \omega(q)=2\operatorname{arsinh}|\sin(q/2)|,\qquad
 e_N(r)=a_N^{-1}\omega(a_Nr),\\
 d_N=\frac{N}{4\pi}
   \left[\sum_{r\in\mathrm{NS}}\omega(a_Nr)
          -\sum_{r\in\mathrm R}\omega(a_Nr)\right].
 \end{gathered}
\]
Relative to the $\mathrm{NS}$ vacuum, the energy of an occupation state is
\[
 \begin{cases}
 \displaystyle\sum_{\rm occ}e_N(r), & \mathrm{NS},\\[2pt]
 \displaystyle d_N+\sum_{\rm occ}e_N(r), & \mathrm R .
 \end{cases}
\]

To evaluate $d_N$, we restrict the even function $\omega$ to $[0,\pi]$, where
$\omega(q)=2\operatorname{arsinh}(\sin(q/2))$ is smooth and satisfies
\[
 \omega'(0+)=1,\qquad \omega'(\pi)=0,\qquad
 \omega'''(0+)=-\frac12,\qquad \omega'''(\pi)=0.
\]
For $k\in\Z\setminus\{0\}$, two integrations by parts give
\[
 \widehat\omega(k)
 =\frac1\pi\int_0^\pi\omega(q)\cos(kq)\dd q
 =-\frac1{\pi k^2}-\frac1{\pi k^2}\int_0^\pi\omega''(q)\cos(kq)\dd q .
\]
Since $\sin(kq)$ vanishes at $0$ and $\pi$ and $\omega^{(4)}$ is bounded on $[0,\pi]$,
two further integrations by parts yield
\[
 \int_0^\pi\omega''(q)\cos(kq)\dd q
 =\left[\frac{\omega'''(q)\cos(kq)}{k^2}\right]_0^\pi
  -\frac1{k^2}\int_0^\pi\omega^{(4)}(q)\cos(kq)\dd q
  =O(k^{-2}),
\]
where the endpoint contribution equals $1/(2k^2)$. Hence
\[
 \widehat\omega(k)=-\frac1{\pi k^2}+O(k^{-4}).
\]
The Fourier series is absolutely convergent. On the two grids,
orthogonality gives
\[
 \sum_{r\in\mathrm R} e^{ika_N r}=N\1_{\{N\mid k\}},\qquad
 \sum_{r\in\mathrm{NS}} e^{ika_N r}
 =e^{ik\pi/N}N\1_{\{N\mid k\}} .
\]
For $k=jN$ the difference of the multipliers is $(-1)^j-1$, so only
odd $j$ contribute to $d_N$. Since $\sum_{j\in2\Z+1}j^{-2}=\pi^2/4$,
\[
 \sum_{r\in\mathrm{NS}}\omega(a_Nr)-\sum_{r\in\mathrm R}\omega(a_Nr)
 =-2N\sum_{j\in2\Z+1}\widehat\omega(jN)
 =\frac\pi{2N}+O(N^{-3}).
\]
Multiplying by $N/(4\pi)$, we find
\[
 d_N=\frac18+O(N^{-2}).
\]
In particular, $d_N>0$ for large $N$. The empty $\mathrm{NS}$ state
then has the unique lowest energy, so we take it to be $\psi_N$.

For fixed $r$, the limit of $e_N(r)$ follows from $\omega'(0+)=1$.
For a lower bound valid on both grids, we use
\[
 \omega'(q)=\frac{\cos(q/2)}{\sqrt{1+\sin^2(q/2)}}\quad(0<q<\pi).
\]
This derivative is decreasing, so $\omega(q)\ge q\,\omega(\pi)/\pi$
for $0\le q\le\pi$. As $|a_Nr|\le\pi$, we obtain
\[
 e_N(r)\longrightarrow|r|\quad(r\text{ fixed}),\qquad
 e_N(r)\ge c_*|r|,\quad c_*:=\frac{2\operatorname{arsinh}1}{\pi}\in(0,1).
\]
Let $\mathcal F$ be the Hilbert direct sum of the two limiting
occupation spaces. Their orthonormal bases are indexed by finite even
subsets of $\Z+\tfrac12$ and $\Z$, respectively. We embed the row space
in $\mathcal F$ by matching the occupation labels of an orthonormal
basis of joint eigenvectors of $H_N$ and the lattice shift.
In this basis define the diagonal operators $\widehat H,\widehat P$
by their eigenvalues
\[
 (\widehat H,\widehat P)=
 \begin{cases}
 (\sum_{\rm occ}|r|,\ \sum_{\rm occ}r),&\text{in }\mathrm{NS},\\
 (\tfrac18+\sum_{\rm occ}|r|,\ \sum_{\rm occ}r),&\text{in }\mathrm R.
 \end{cases}
\]
Since $|\sum_{\rm occ}r|\le\sum_{\rm occ}|r|$ in both sectors, it follows that
$\widehat H\ge|\widehat P|$ in the sense of quadratic forms on $\mathcal F$.

\noindent\emph{Limits of the heat operators and shifts.}
Let $\Pi_E$ project onto the occupations with $\sum_{\rm occ}|r|\le E$.
This projection has finite rank. We extend $e^{-tH_N}$ by zero off
the embedded row space. Since the heat operators are diagonal, the
lower bound $e_N(r)\ge c_*|r|$ controls their norms on the complement
of $\operatorname{ran}\Pi_E$. For the trace we can drop the parity
constraint and sum over the occupations of each mode separately.
Thus for $t>0$,
\begin{equation}\label{mag:source_heat_bounds}
 \begin{gathered}
 \|e^{-tH_N}-e^{-t\widehat H}\|_{\mathcal F}
 \le\|\Pi_E(e^{-tH_N}-e^{-t\widehat H})\Pi_E\|_{\mathcal F}
          +C_te^{-tc_*E},\\
 \sup_N\Tr e^{-tH_N}
 \le C_t\prod_{r\in\N}(1+e^{-tc_*r})^2
             \prod_{r\in\N-1/2}(1+e^{-tc_*r})^2<\infty,
 \end{gathered}
\end{equation}
where the squares account for both signs of each nonzero mode.
The constant $C_t$ absorbs the sum over sectors, the zero mode,
$e^{-td_N}$ and the finitely many exceptional $N$.

For fixed $E$ all labels in $\operatorname{ran}\Pi_E$ occur for large $N$,
and their energies converge. The first line of \eqref{mag:source_heat_bounds}
therefore gives
\[
 \limsup_{N\to\infty}\|e^{-tH_N}-e^{-t\widehat H}\|_{\mathcal F}
 \le C_te^{-tc_*E}\xrightarrow[E\to\infty]{}0 .
\]
Every nonzero mode satisfies $|r|\ge1/2$. Thus for large $N$ the
energy of any nonvacuum state is at least $\min\{d_N,c_*/2\}$.
Since $d_N\to1/8$, we have proved
\[
 \|e^{-tH_N}-e^{-t\widehat H}\|_{\mathcal F}\longrightarrow0,\qquad
 \liminf_{N\to\infty}\inf(\operatorname{spec}H_N\setminus\{0\})>0.
\]

For a shift $T_{N,\ell}$ by $\ell$ sites, label a mode of phase $e^{-iq}$
by $a_Nr\equiv-q\pmod{2\pi}$ as in \citet[Section~2, Remark~2]{IL}.
If $\ell a_N\to\alpha$, the phase of a fixed occupation state satisfies
\[
 e^{i\ell a_N\sum_{\rm occ}r}\longrightarrow
 e^{i\alpha\sum_{\rm occ}r}.
\]
Extending the shifts by zero off the row space, we have
$\|T_{N,\ell}\|_{\mathcal F}\le1$. Convergence on the occupation basis
therefore gives strong convergence to $e^{i\alpha\widehat P}$.

\noindent\emph{Spin correlations on the cylinder.}
We next identify the limits of the spin matrix elements. We first
obtain compactness after inserting a positive heat time on either side
of each spin. We then compute the vacuum correlations by letting the
temporal period of a torus tend to infinity.

For a row $\eta$ let $\eta_0$ be its spin at site $0$. We use the
rescaled spin operator
\[
 (\mathsf S_Nu)(\eta)
       =c_{\rm lat}^{-1}a_N^{-1/8}\eta_0u(\eta),
\]
and use the shift convention
\[
 \mathsf S_N(\theta)=T_{N,\ell}\mathsf S_N T_{N,\ell}^{*},
 \qquad |\ell a_N-\theta|\le a_N/2 .
\]
Here the planar spin normalization \citep{CHIspin,CHIprimary} (see also \citet{WMTB1976}) is
\begin{equation}\label{model:canonical_field}
 c_{\rm lat}=2^{5/48}e^{\frac32\zeta'(-1)},
\end{equation}
where $\zeta$ denotes the Riemann zeta function. After a rotation by $\pi/4$, the
diagonal lattice has mesh $a_N/\sqrt2$, and since
\[
 (2^{1/6}e^{3\zeta'(-1)/2})^{-1}(a_N/\sqrt2)^{-1/8}
 =c_{\rm lat}^{-1}a_N^{-1/8},
\]
this convention matches \citet[Theorem~13]{BI}.

Consider a critical torus with temporal period at least $L_0>0$.
For two sites $x,y$ farther apart than a fixed multiple of $a_N$, take
disjoint squares centered at these sites with common side $\ell$
comparable to $\min\{\operatorname{dist}_{\rm torus}(x,y),1,L_0\}$.
Pinning their boundaries to $+1$ increases the two-spin expectation by
GKS and makes the interiors independent. By
\citet[Theorem~1.2]{CHIspin} the product of the pinned means is at most
\[
 C(a_N/\ell)^{1/8}(a_N/\ell)^{1/8}=C(a_N/\ell)^{1/4}.
\]
At distances of order $a_N$ or less we use $|\sigma_i\sigma_j|\le1$.
Hence
\begin{equation}\label{mag:source_torus_kernel}
 0\le c_{\rm lat}^{-2}a_N^{-1/4}
         \langle\sigma_{x/a_N}\sigma_{y/a_N}\rangle
 \le C\bigl[(\operatorname{dist}_{\rm torus}(x,y)+a_N)^{-1/4}+1\bigr],
\end{equation}
uniformly for temporal periods $\ge L_0$.

For $s/a_N\in\N$ the rescaled two-spin correlation at separation $s$
on the torus of period $2s$ is
\[
 \frac{\Tr(e^{-sH_N}\mathsf S_Ne^{-sH_N}\mathsf S_N)}
      {\Tr e^{-2sH_N}}
 =\frac{\|e^{-sH_N/2}\mathsf S_Ne^{-sH_N/2}\|_{\rm HS}^2}
       {\Tr e^{-2sH_N}} .
\]
For fixed $t>0$, choose $s=a_N\lfloor2t/a_N\rfloor$.
Since $0\le 2t-s<a_N$, the extra heat factors are contractions and
\[
 \|e^{-tH_N}\mathsf S_Ne^{-tH_N}\|_{\rm HS}
 \le\|e^{-sH_N/2}\mathsf S_Ne^{-sH_N/2}\|_{\rm HS},
 \qquad \|A\|_{\rm HS}^2=\Tr(A^*A).
\]
For large $N$ we have $s\ge t$. By \eqref{mag:source_torus_kernel}
the correlation is bounded by $C_t$, and by \eqref{mag:source_heat_bounds}
so is the trace in its denominator. It follows that
\begin{equation}\label{mag:source_hs_tail}
 \begin{gathered}
 \|e^{-tH_N}\mathsf S_Ne^{-tH_N}\|_{\rm HS}^2
 =\Tr(e^{-2tH_N}\mathsf S_Ne^{-2tH_N}\mathsf S_N)\le C_t,\\
 \|(1-\Pi_E)e^{-2tH_N}\mathsf S_Ne^{-2tH_N}\|_{\rm HS}
 +\|e^{-2tH_N}\mathsf S_Ne^{-2tH_N}(1-\Pi_E)\|_{\rm HS}
 \le C_te^{-tc_*E},
 \end{gathered}
\end{equation}
where the second inequality follows by factoring $e^{-2tH_N}=e^{-tH_N}e^{-tH_N}$ and
bounding $\|(1-\Pi_E)e^{-tH_N}\|_{\mathcal F}\le C_te^{-tc_*E}$.

For $s,t>0$ and $\theta\in\R$, put
\[
 A_N(s,t,\theta)=e^{-sH_N}\mathsf S_N(\theta)e^{-tH_N},
 \qquad \tau=\tfrac14\min\{s,t\}.
\]
The shifts commute with $H_N$ and $\Pi_E$. By \eqref{mag:source_hs_tail},
$\|A_N(s,t,\theta)\|_{\rm HS}\le C_\tau$.
A diagonal extraction gives a single subsequence on which
$\Pi_E A_N(s,t,\theta)\Pi_E$ converges for all positive integers $E$,
positive rational $s,t$ and rational $\theta$. We keep this subsequence
when constructing the embedding of $\mathcal H$ in $\mathcal F$.

To remove the rationality restriction, let $\ell,\ell'$ be nearest
lattice shifts for $\theta,\theta'$. On $\operatorname{ran}\Pi_E$ the
absolute momentum is at most $E$, so
\[
 \|(T_{N,\ell}-T_{N,\ell'})\Pi_E\|_{\mathcal F}
 \le E(|\theta-\theta'|+a_N),
 \qquad
 \|(e^{-sH_N}-e^{-s'H_N})\Pi_E\|_{\mathcal F}
 \le CE|s-s'|.
\]
The second bound uses $e_N(r)\le |r|$ and boundedness of $d_N$.
For $s',t'\ge\tau$, factor out $A_N(\tau,\tau,0)$ between the heat
operators and shifts. Applying the last two estimates to the remaining
factors gives
\[
 \begin{aligned}
 &\|\Pi_E(A_N(s,t,\theta)-A_N(s',t',\theta'))\Pi_E\|_{\rm HS}\\
 &\qquad\le C_\tau E(|s-s'|+|t-t'|+|\theta-\theta'|+a_N).
 \end{aligned}
\]
Approximation by rational parameters proves convergence of each
compression even when the parameters vary with $N$ and tend to
$s,t>0$ and $\theta\in\R$.

If $s_N\to s$ and $t_N\to t$, then $s_N,t_N\ge2\tau$ for large $N$.
For any such times, write
$A_N-\Pi_E A_N\Pi_E=(1-\Pi_E)A_N+\Pi_E A_N(1-\Pi_E)$.
Factoring off the excess heat times and applying
\eqref{mag:source_hs_tail} at time $\tau$ gives
\[
 \|A_N(s,t,\theta)-\Pi_E A_N(s,t,\theta)\Pi_E\|_{\rm HS}
 \le C_\tau e^{-\tau c_*E}.
\]
Letting $E\to\infty$ proves Hilbert--Schmidt convergence of $A_N(s,t,\theta)$
for all $s,t>0$ and $\theta\in\R$ along the subsequence.

We now compute the vacuum limit along the full sequence of meshes.
Fix insertion times $t_1<\cdots<t_m$ and $t_0>0$. For a sufficiently
large temporal period $L$, set
\[
 \begin{gathered}
 s:=2t_0+t_m-t_1<L,\\
 \mathcal O_N=e^{-t_0H_N}\mathsf S_N(\theta_m)
 e^{-(t_m-t_{m-1})H_N}\cdots \mathsf S_N(\theta_1)e^{-t_0H_N}.
 \end{gathered}
\]
We round times and periods to lattice rows and keep the same notation.
Splitting each positive time gap between its two neighboring spins
and applying \eqref{mag:source_hs_tail} gives
$\sup_N\|\mathcal O_N\|_{\mathcal F}<\infty$, independently of $L$.

To compare the torus and vacuum correlations, fix $0<s_0<L-s$.
By the spectral gap, for large $N$ every nonvacuum energy $\lambda$
satisfies
\[
 e^{-(L-s)\lambda}\le e^{-c(L-s-s_0)}e^{-s_0\lambda},
 \qquad c>0 .
\]
Separating the vacuum in each trace and using
$\sup_N\Tr e^{-s_0H_N}<\infty$ from \eqref{mag:source_heat_bounds}, we find
\[
 \begin{gathered}
 |\Tr(e^{-(L-s)H_N}\mathcal O_N)
       -\langle\psi_N,\mathcal O_N\psi_N\rangle|
 \le Ce^{-c(L-s-s_0)}\Tr e^{-s_0H_N},\\
 \Tr e^{-LH_N}=1+O(e^{-c(L-s_0)}).
 \end{gathered}
\]
Since $\|\mathcal O_N\|_{\mathcal F}$ is uniformly bounded,
\[
 \left|\frac{\Tr(e^{-(L-s)H_N}\mathcal O_N)}{\Tr(e^{-LH_N})}
       -\langle\psi_N,\mathcal O_N\psi_N\rangle\right|
 \le Ce^{-c(L-s-s_0)} .
\]
For fixed $L$, \citet[Theorem~13]{BI} identify the limit of the trace
ratio as the continuum torus correlation of period $L$. Comparing two
meshes with this same limit, we obtain
\[
 \limsup_{N,N'\to\infty}
 \bigl|\langle\psi_N,\mathcal O_N\psi_N\rangle
       -\langle\psi_{N'},\mathcal O_{N'}\psi_{N'}\rangle\bigr|
 \le 2Ce^{-c(L-s-s_0)} .
\]
Letting $L\to\infty$ proves convergence of the full sequence of vacuum
matrix elements. Taking $N\to\infty$ in the trace estimate shows that
the torus correlation tends to the same limit as $L\to\infty$.

It remains to evaluate the limit as $L\to\infty$. Set
$v_j=\theta_j-it_j$ and $z_j=e^{iv_j}=e^{t_j+i\theta_j}$.
For odd $m$ both correlations vanish by spin reversal. For even $m$,
\citet[Corollary~27, Eqs.~(4.3) and~(4.10)]{BI} express the continuum
torus correlation as a sum of four terms involving the Jacobi functions
$\vartheta_{\nu,L}(v)=\vartheta_\nu(v/2\mid iL/(2\pi))$.
Their nome is $e^{-L/2}$, so the Fourier expansions give
\[
 \frac{\vartheta_{1,L}(v)}{\vartheta'_{1,L}(0)}\longrightarrow2\sin(v/2),
 \qquad(\vartheta_{1,L},\vartheta_{2,L},\vartheta_{3,L},\vartheta_{4,L})(v)
 \longrightarrow(0,0,1,1).
\]
Thus only the two equal terms $\nu=3,4$ survive, and their multiplicity cancels
$\sum_{\nu=2}^4|\vartheta_{\nu,L}(0)|\to2$, leaving
\[
 2^{-m/4}\left(\sum_{\sum_j e_j=0}
     \prod_{j<k}|2\sin((v_j-v_k)/2)|^{e_je_k/2}\right)^{1/2},
 \qquad e_j\in\{-1,1\}.
\]
For each neutral choice of signs,
\[
 |2\sin((v_j-v_k)/2)|=\frac{|z_j-z_k|}{|z_jz_k|^{1/2}},\qquad
 \sum_{k\ne j}e_je_k=-1,
\]
where the second identity uses $e_j^2=1$. Consequently
\[
 \prod_{j<k}|z_j z_k|^{-e_je_k/4}
 =\prod_{j} |z_j|^{-\sum_{k\ne j}e_je_k/4}
 =\prod_{j}|z_j|^{1/4}.
\]
We write $\langle\cdot\rangle_{\mathrm{vac},N}$ for the stationary
cylinder law determined by $(V_N,\psi_N)$. Taking the square root and
using \eqref{model:correlation}, we obtain for distinct insertion times
\[
 \lim_{N\to\infty} c_{\rm lat}^{-m}a_N^{-m/8}
    \left\langle\prod_{j=1}^m\sigma(t_j,\theta_j)
                       \right\rangle_{\mathrm{vac},N}
 =\prod_{j=1}^m|z_j|^{1/8}\,G_m(z_1,\ldots,z_m).
\]

\noindent\emph{Identification with radial states.}
A product of spins inside the unit disk determines a vector in
$\mathcal H$, which we call a cap vector. For
$u=[\prod_{j=1}^m\sigma(z_j)]_{\rm rad}$ with
$z_j=e^{t_j+i\theta_j}$ and $t_1<\cdots<t_m<0$, set
\[
 \begin{aligned}
 u_N={}&\left(\prod_{j=1}^m|z_j|^{-1/8}\right)
          e^{t_mH_N}\mathsf S_N(\theta_m)\\
 &\quad\times e^{-(t_m-t_{m-1})H_N}\mathsf S_N(\theta_{m-1})
       \cdots e^{-(t_2-t_1)H_N}\mathsf S_N(\theta_1)\psi_N.
 \end{aligned}
\]
For the empty product we use $\psi_N$. Otherwise choose $\tau>0$
with $2\tau<-t_m$ and
$2\tau<t_{j+1}-t_j$ for $j<m$. Since $e^{-\tau H_N}\psi_N=\psi_N$,
we can group the heat factors on both sides of each spin as
\[
 e^{-\tau H_N}\mathsf S_N(\theta_j)e^{-\tau H_N}
 =A_N(\tau,\tau,\theta_j).
\]
The remaining heat times are $-t_m-\tau$ and $t_{j+1}-t_j-2\tau$,
all positive. Thus \eqref{mag:source_heat_bounds} and the Hilbert--Schmidt
convergence after \eqref{mag:source_hs_tail} give convergence of $u_N$
along the chosen subsequence, with $\psi_N$ the empty $\mathrm{NS}$ state.

To use the lattice correlation limit, let $\widetilde u_N$ be the same
vector with $t_j$ replaced by $t_{j,N}\in a_N\Z$,
$|t_{j,N}-t_j|\le a_N$. With the same $\tau$, all remaining heat times
are bounded below by some $c>0$ for large $N$. For $s,s'\ge c$,
\[
 \|e^{-sH_N}-e^{-s'H_N}\|_{\mathcal F}
 \le |s-s'|\sup_{\lambda\ge0}\lambda e^{-c\lambda}.
\]
The scalar prefactor changes by $O(a_N)$. Replacing one heat factor
at a time and using $\|A_N(\tau,\tau,\theta_j)\|_{\rm HS}\le C_\tau$ gives
\[
 \|\widetilde u_N-u_N\|_{\mathcal F}=O(a_N).
\]

For a second cap $v=[\prod_{k=1}^n\sigma(w_k)]_{\rm rad}$ define
$v_N$ in the same way. We may compute the limiting inner product
using the rounded times. Taking the adjoint in the first entry sends
$t_j$ to $-t_j$ and leaves $\theta_j$ fixed, so the point corresponding
to $z_j$ is $e^{-t_j+i\theta_j}=1/\bar z_j$.
The factors in the vacuum limit therefore combine as
\[
 |z_j|^{-1/8}|1/\bar z_j|^{1/8}=|z_j|^{-1/4},\qquad
 |w_k|^{-1/8}|w_k|^{1/8}=1 .
\]
These are precisely the weights in \eqref{ct:radial_reflection}. Hence
\[
 \lim_{N\to\infty}\langle u_N,v_N\rangle_{\mathcal F}
 =\langle u,v\rangle_{\rm rad}.
\]
By continuity of reflected correlations, we may approximate separated
marks by marks with distinct nonzero radii in radial norm.
The caps used above thus span a dense subspace. On this span the
subsequential limit $u\mapsto\lim_Nu_N$ preserves inner products.
It descends through the null space and extends to an isometry
$\iota:\mathcal H\hookrightarrow\mathcal F$.

Under the radial dilation \eqref{ct:radial_dilations}, the prefactor satisfies
\[
 e^{-mt/8}\prod_{j=1}^m|e^{-t}z_j|^{-1/8}=\prod_{j=1}^m|z_j|^{-1/8}.
\]
All intermediate gaps are unchanged, and the leftmost heat factor
acquires $e^{-tH_N}$. For a rotation by $\alpha$, choose $\ell$ with
$|\ell a_N-\alpha|\le a_N/2$. The angles obtained by shifting all spins
by $\ell$ sites differ from the rounded rotated angles by $O(a_N)$.
By convergence of $A_N$ for varying angles, the difference tends to
zero in Hilbert--Schmidt norm for each regularized spin. Passing to the
limit first on the dense span and then on $\mathcal H$, we obtain
\[
 \iota e^{-tH_0}=e^{-t\widehat H}\iota,\qquad
 \iota e^{i\alpha P_0}=e^{i\alpha\widehat P}\iota.
\]
The closed image $\iota(\mathcal H)$ is invariant under each
self-adjoint heat operator and under rotations of both signs. It
therefore reduces the spectral projections of $\widehat H$ and
$\widehat P$. The diagonal operators have commuting spectral projections,
and their restrictions inherit both commutation and the form inequality
$\widehat H\ge|\widehat P|$. In particular, on $\ker(P_0-2)$ the
spectrum of $H_0$ lies in $[2,\infty)$. Thus, with $|P_0|=(P_0^2)^{1/2}$,
\begin{equation}\label{mag:source_energy}
 H_0\ge|P_0|,\qquad
 \|2^{-H_0}|_{\ker(P_0-2)}\|\le\frac14.
\end{equation}
We use the same embedding $\iota$ to compare lattice and continuum
operators in a magnetic field.

\noindent\textbf{(ii) Source operators and cap vectors.}
Fix $b>1$ and let $f$ be a bounded, possibly complex, function on
$b^{-1}<|z|<1$. We construct the operator $U_{gf}$ that propagates
a cap vector across this annulus in the magnetic field $gf$.
For $g\in\C$ with $|g|\le R$ we will prove
\[
 \|U_{gf}-b^{-H_0}\|\le C_R|g|,\qquad
 \|U_{gf}|_{\ker(P_0-2)}\|\le b^{-2}+C_R|g|\quad(f\text{ radial}).
\]
The constants are uniform for a common bound on $\|f\|_\infty$ and
for $b$ in a compact subset of $(1,\infty)$. We first prove the
perturbation estimate on finite cylinders and then identify the
limiting operator. The second bound will follow from the spectral
comparison in \eqref{mag:source_energy}.

In cylinder coordinates $z=e^{t+i\theta}$ the annulus corresponds to
$-\log b<t<0$. The area element contributes $e^{2t}$ and each plane
spin contributes $|z|^{-1/8}$, so the cylinder profile is
\[
 e^{2t}|z|^{-1/8}f(e^{t+i\theta})=e^{15t/8}f(e^{t+i\theta}).
\]

\noindent\emph{Finite-cylinder bounds.}
We use $s=t+\log b$ to measure distance from the inner circle.
The lattice rows have coordinates $s=ja_N$ for $0\le j\le k_N$,
where $k_N=\lfloor(\log b)/a_N\rfloor$. We take $N$ large enough
that $k_N\ge1$. Let $\PP_{\xi,\eta}$ be the critical zero-field
law on this slab with input row $\eta$ at $j=0$ and output row $\xi$
at $j=k_N$. We list the output first, as in a matrix entry, and
write $\PP_+$ for the law with both rows fixed to $+1$.

Put $D=[0,\log b)\times[0,2\pi)$ and
$\varphi(s,\theta)=e^{15t/8}f(e^{t+i\theta})$ with $t=s-\log b$.
We start with $0\le\varphi\le M_0$. For $i=(j,\ell)$ with
$0\le j\le k_N$ and $0\le\ell<N$, set
\[
 C_i=a_Ni+[0,a_N)^2,\qquad
 a_N^2\varphi_N(a_Ni)=\int_{C_i\cap D}\varphi(y)\,\dd^2y .
\]
Both pinned rows enter the sums. On the last row,
$|C_i\cap D|=a_N(\log b-k_Na_N)$, so the weight already accounts for
the remaining width.
For $a_N\le\delta\le1$, set
\[
 \begin{gathered}
 M_N=c_{\rm lat}^{-1}a_N^{15/8}
                         \sum_{j=0}^{k_N}\sum_{\ell=0}^{N-1} \varphi_N(a_Ni)\sigma_i,\\
 M_{N,\delta}=c_{\rm lat}^{-1}a_N^{15/8}
 \sum_{\operatorname{dist}(a_Ni,\,\mathrm{terminal\ rows})\le\delta}
                         \varphi_N(a_Ni)\sigma_i.
 \end{gathered}
\]
Normalizing the transfer matrix by the zero-field Perron eigenvalue
at each step, we obtain
\[
 \begin{gathered}
  U_{0,N}=V_N^{k_N},\\
 U_{gf,N}(\xi,\eta)=U_{0,N}(\xi,\eta)\,\E_{\xi,\eta}e^{gM_N}.
 \end{gathered}
\]
To control $U_{gf,N}$ uniformly in $(\xi,\eta)$, we bound the conditional exponential
moments of $M_N$ and $M_{N,\delta}$.

To estimate the mean and variance under $\PP_+$, embed the slab in
a critical torus of temporal period at least $\max\{2\log b,2\}$
and pin the terminal rows to $+1$. Let $d_i$ be the distance from
$a_Ni$ to these rows. For $d_i>4a_N$ we can pin the boundary of a
square centered at $a_Ni$ with side comparable to $\min\{d_i,1\}$
inside the slab. By GKS this increases $\E_+\sigma_i$, so we may
apply \citet[Theorem~1.2]{CHIspin} in the square. For $d_i\le4a_N$
we use $|\sigma_i|\le1$.

For the covariance, regard the pinned rows as the limit of positive
fields on the two rows. GKS gives the lower bound, and removing
these fields increases the covariance by GHS. The resulting
zero-field covariance is the torus two-point function. Thus
\[
 \begin{gathered}
 c_{\rm lat}^{-1}a_N^{-1/8}\E_+\sigma_i
 \le C\bigl[(d_i+a_N)^{-1/8}+1\bigr],\\
 0\le\Cov_+(\sigma_i,\sigma_j)
 \le\langle\sigma_i\sigma_j\rangle_{\mathrm{torus},0}.
 \end{gathered}
\]

There are at most $2N$ sites at each distance $ja_N$ from the
terminal rows. Since $Na_N=2\pi$ and $\delta\ge a_N$, their contribution
to the strip mean is bounded by a constant times
\[
 a_N\sum_{j=0}^{\lfloor\delta/a_N\rfloor}\bigl(((j+1)a_N)^{-1/8}+1\bigr)
 \le \int_0^{\delta+a_N}(r^{-1/8}+1)\,\dd r\le C\delta^{7/8}.
\]
In particular, the two terminal rows contribute $O(a_N^{7/8})$.
For the variance, take $z\in C_i\cap D$ and $w\in C_j\cap D$.
In the periodic distance, $|z-w|\le |a_Ni-a_Nj|+2\sqrt2a_N$.
Thus \eqref{mag:source_torus_kernel} bounds the rescaled covariance
by $C(|z-w|^{-1/4}+1)$. The cells in the strip lie within
$\delta+a_N$ of the terminal rows, so
\[
 \Var_+(M_{N,\delta})
 \le C M_0^2\!
 \int_{\substack{z\in D\\ \operatorname{dist}(z,\mathrm{terminal\ rows})
                         \le\delta+a_N}}\!
 \int_D (|z-w|^{-1/4}+1)\,\dd^2w\,\dd^2z
 \le C M_0^2\delta .
\]
The same sum and integral over the entire slab bound the mean and
variance of $M_N$. Collecting these estimates, we have
\[
 \begin{gathered}
 0\le\E_+M_N\le C_{M_0},\qquad \Var_+(M_N)\le C_{M_0},\\
 \E_+M_{N,\delta}\le C\delta^{7/8},\qquad
 \Var_+(M_{N,\delta})\le C\delta,
 \qquad a_N\le\delta\le1.
 \end{gathered}
\]

For $s\ge0$, the GHS inequality gives
\[
 \frac{\dd^2}{\dd s^2}\log\E_+e^{sM_N}
     =\Var_{+,s}(M_N)\le\Var_+(M_N),
\]
where $\Var_{+,s}$ denotes variance under the tilt $e^{sM_N}$ with $+1$ terminal rows.
Integrating twice from $s=0$ gives
\[
 \log\E_+e^{sM_N}
 \le s\E_+M_N+\tfrac12s^2\Var_+(M_N)
 \le C_{M_0}(s+s^2).
\]
Boundary monotonicity bounds the positive exponential and the upper
tail by their values under $\PP_+$. Spin reversal gives the same
bounds for the negative exponential and the lower tail. Consequently
\[
 \E_{\xi,\eta}e^{\pm sM_N}\le\E_+e^{sM_N},\qquad
 \PP_{\xi,\eta}(|M_{N,\delta}|>u)\le2\PP_+(M_{N,\delta}>u)
 \quad (u\ge0).
\]
Using $e^{s|x|}\le e^{sx}+e^{-sx}$ and integrating the tail bound
against $2u\,\dd u$, we obtain
\[
 \begin{gathered}
 \E_{\xi,\eta}e^{s|M_N|}\le 2\E_+e^{sM_N},\\
 \E_{\xi,\eta}M_{N,\delta}^2
 =\int_0^\infty 2u\,\PP_{\xi,\eta}(|M_{N,\delta}|>u)\dd u
 \le 2\E_+[(M_{N,\delta})_+^2]
 \le 2\E_+ M_{N,\delta}^2
 \le C(\delta+\delta^{7/4}).
 \end{gathered}
\]
Applying the Cauchy--Schwarz inequality to $|M_{N,\delta}|e^{s|M_N|}$ and using the
exponential bound at $2s$, we obtain for all $s\ge0$
\begin{equation}\label{mag:source_conditional_moments}
 \begin{gathered}
 \sup_{\xi,\eta}\E_{\xi,\eta}e^{s|M_N|}
 \le2e^{C_{M_0}(s+s^2)},\\
 \sup_{\xi,\eta}\E_{\xi,\eta}M_{N,\delta}^2
 \le C\delta,\\
 \sup_{\xi,\eta}
 \E_{\xi,\eta}[|M_{N,\delta}|e^{s|M_N|}]
 \le C_s\delta^{1/2}.
 \end{gathered}
\end{equation}

\noindent\emph{Removing the field near the terminal rows.}
We set the field to zero in both terminal strips before joining two
slabs, so no shared row is counted twice. To estimate the error, we use
\[
 e^{gM_N}-e^{g(M_N-M_{N,\delta})}
 =g\int_0^1 M_{N,\delta}e^{g(M_N-uM_{N,\delta})}\dd u .
\]
For $0\le u\le1$ the coefficients in $M_N-uM_{N,\delta}$ still come
from a profile in $[0,M_0]$. For $|g|\le R$, Cauchy--Schwarz and
\eqref{mag:source_conditional_moments} imply
\begin{equation}\label{mag:source_strip_removal}
 \begin{aligned}
 \left|\E_{\xi,\eta}\!\left[e^{gM_N}
          -e^{g(M_N-M_{N,\delta})}\right]\right|
 &\le |g|\int_0^1
  \big(\E_{\xi,\eta}M_{N,\delta}^2\big)^{1/2}
  \big(\E_{\xi,\eta}e^{2R|M_N-uM_{N,\delta}|}\big)^{1/2}\dd u\\
 &\le C_R\delta^{1/2}.
 \end{aligned}
\end{equation}
Let $U_{gf,N}^{(\delta)}$ denote the matrix with $M_N$ replaced by
$M_N-M_{N,\delta}$. For a vector $v$ on spin rows, put $|v|(\eta)=|v(\eta)|$.
By \eqref{mag:source_strip_removal}, the nonnegative entries of $U_{0,N}$, and
$\|U_{0,N}\|_{2\to2}\le1$,
\begin{equation}\label{mag:source_strip_op}
 \big|[(U_{gf,N}-U_{gf,N}^{(\delta)})v](\xi)\big|
 \le C_R\delta^{1/2}(U_{0,N}|v|)(\xi),\qquad
 \|U_{gf,N}-U_{gf,N}^{(\delta)}\|_{2\to2}\le C_R\delta^{1/2}.
\end{equation}

For the full slab,
\[
 |e^{gM_N}-1|\le |g||M_N|e^{R|M_N|}\le|g|e^{(R+1)|M_N|}.
\]
Applying \eqref{mag:source_conditional_moments} at $R+1$ and using
the same entrywise comparison, we find
\begin{equation}\label{mag:lattice_operator_bound}
 \begin{gathered}
 |(U_{gf,N}-U_{0,N})(\xi,\eta)|\le C_R|g|U_{0,N}(\xi,\eta),\\
 \|(U_{gf,N}-U_{0,N})v\|_2
 \le C_R|g|\|U_{0,N}|v|\|_2
 \le C_R|g|\|v\|_2.
 \end{gathered}
\end{equation}
For a complex profile, split its real and imaginary parts into positive and
negative parts, writing $M_N^{(j)}$ ($1\le j\le4$) for the four corresponding
sums. H\"older's inequality gives
\[
 \E_{\xi,\eta}e^{s|M_N|}
 \le\prod_{j=1}^4\bigl(\E_{\xi,\eta}e^{4s|M_N^{(j)}|}\bigr)^{1/4},
\]
and the same decomposition applies to $M_N-uM_{N,\delta}$, while
the triangle inequality in $L^2$ bounds the strip sum by the four strip norms.
Thus \eqref{mag:source_strip_removal}--\eqref{mag:lattice_operator_bound}
also hold for bounded complex profiles.

\noindent\emph{Limits of the cylinder correlations in a magnetic field.}
For fixed $N$ the torus law converges to the cylinder vacuum as the
temporal period tends to infinity. The constant in
\eqref{mag:source_torus_kernel} is uniform in that period, so the
same bound holds in the vacuum. To use it in the expansion of
$e^{gM_N}$, write $y^{(a_N)}=a_Ni$ for $y\in C_i$. Then
\[
 M_N=c_{\rm lat}^{-1}a_N^{-1/8}
       \int_D\varphi(y)\sigma(y^{(a_N)})\,\dd^2y ,
\]
since each cell contributes $a_N^2\varphi_N(a_Ni)$ to the profile integral.
Fix $m$ marks $x_j$ with pairwise time differences at least $d>0$.
We round their coordinates to lattice sites, allowing any rounding
error of order $a_N$. In the vacuum expectation of the $m$ rescaled
spins times $e^{gM_N}$, the term of order $n$ is
\[
 \frac{g^n c_{\rm lat}^{-(m+n)}a_N^{-(m+n)/8}}{n!}
 \int_{D^n}\!
   \left\langle\prod_{j=1}^m\sigma(x_j^{(a_N)})
               \prod_{k=1}^n\sigma(y_k^{(a_N)})\right\rangle_{\mathrm{vac},N}
   \prod_{k=1}^n\varphi(y_k)\,\dd^2y_k .
\]
For even $m+n$, let $K_n^{(N)}$ be the majorant obtained by applying
the pairing bound \eqref{model:pairing} on the torus and then taking
the vacuum limit. For odd $m+n$ the coefficient is zero. By
\eqref{mag:source_torus_kernel} and the cell comparison above, each
squared pair kernel has at worst an integrable singularity
$|x-y|^{-1/2}$. Pairs of marks are uniformly separated in time.
Since different pairs involve disjoint variables, Fubini's theorem
and Cauchy--Schwarz give
\[
 \sup_N\|K_n^{(N)}\|_{L^2(D^n)}\le C_n,
 \qquad
 \int_E|K_n^{(N)}|\le\|K_n^{(N)}\|_2|E|^{1/2}\le C_n|E|^{1/2}
\]
for every measurable $E\subset D^n$. Let $E$ be a neighborhood
of all equalities of times involving an integration variable.
Off $E$ the majorant is bounded and the correlation converges by
part~\textup{(i)}. Dominated convergence off $E$, followed by
$|E|\downarrow0$, proves convergence of the coefficient.

To sum over $n$, let $r$ of the $n$ integrated points pair with marks and write
$n-r=2k$. Each pair involving an integrated point has a bounded integral by
\eqref{mag:source_torus_kernel}, while the remaining marks contribute a factor
bounded in terms of $m,d$. As in \eqref{model:source_majorant}, the sum of
absolute values for $|g|\le R$ is bounded uniformly in $N$ by
\[
 C_{m,d}\sum_{r=0}^m\binom mr(CR)^r
       \sum_{k\ge0}\frac{(CR)^{2k}}{2^kk!}
 = C_{m,d}(1+CR)^m e^{(CR)^2/2},
\]
so the unnormalized correlations converge locally uniformly in $g$.

\noindent\emph{Radial vectors in a magnetic field.}
We next construct the corresponding vectors in $\mathcal H$, allowing a
bounded field $f$ on $B_1$ to extend to the origin. In the reflected
integral put $u=1/\bar w$. The area element contributes $|w|^{-4}$
and \eqref{ct:radial_reflection} contributes $|w|^{1/4}$. Thus the
exterior profile is
\[
 f^\Theta(w)=|w|^{-15/4}\overline{f(1/\bar w)},\qquad |w|>1.
\]
Since $f^\Theta\in L^1\cap L^\infty$ decays as $O(|w|^{-15/4})$, splitting at $|z-w|=1$
shows that
\[
 \sup_{z\in\C}\int|f^\Theta(w)|\,|z-w|^{-1/4}\dd^2w<\infty,\qquad
 \iint|f^\Theta(z)f^\Theta(w)|\,|z-w|^{-1/4}\dd^2z\dd^2w<\infty.
\]
Furthermore, for every $M\ge2$,
\begin{equation}\label{mag:reflected_source_tails}
 \begin{gathered}
 \|f^\Theta\1_{\{|w|>M\}}\|_1\le CM^{-7/4},\qquad
 \|f^\Theta\1_{\{|w|>M\}}\|_\infty\le CM^{-15/4},\\
 \sup_{|z|\ge2}|z|^{1/4}\int_{|w|>M}
       |f^\Theta(w)||z-w|^{-1/4}\dd^2w\le CM^{-7/4}.
 \end{gathered}
\end{equation}
The $L^1$ and $L^\infty$ bounds in \eqref{mag:reflected_source_tails}
follow directly from
\[
 2\pi\int_M^\infty r^{-15/4}r\,\dd r=\frac{8\pi}{7}M^{-7/4},
 \qquad \sup_{r>M}r^{-15/4}=M^{-15/4}.
\]
For the weighted integral in \eqref{mag:reflected_source_tails}, whenever
$|w|<|z|/2$ or $|w|>2|z|$ we have $|z|^{1/4}|z-w|^{-1/4}\le 2^{1/4}$, so both
regions are controlled by the $L^1$ bound. On the remaining annulus
$|z|/2\le |w|\le 2|z|$ with $|w|>M$, we have
\[
 |z|\ge M/2,\qquad |f^\Theta(w)|\le C|z|^{-15/4},
 \qquad |w-z|\le 3|z|.
\]
Substituting $u=w-z$ bounds the contribution of this annulus by
\[
 C|z|^{1/4-15/4}\int_{|u|\le3|z|}|u|^{-1/4}\dd^2u
 \le C|z|^{-7/4}\le C'M^{-7/4}.
\]

Let $v=[\mathcal O]_{\rm rad}$, where $\mathcal O$ is a product of
separated spins in $B_1$, possibly the empty product. We call such a
vector a \emph{primary cap}. For $n\ge1$ and $\varepsilon>0$ define
\[
 v_{n,\varepsilon}
 =\int_{\Omega_\varepsilon}
   \left(\prod_{j=1}^n f(u_j)\right)
   \Bigl[\mathcal O\prod_{j=1}^n\sigma(u_j)\Bigr]_{\rm rad}\,
   \prod_{j=1}^n\dd^2u_j,
\]
where $\Omega_\varepsilon$ is the set of tuples $(u_1,\ldots,u_n)$ satisfying
\[
 \varepsilon<|u_j|<1-\varepsilon,\qquad
 |u_j-u_k|>\varepsilon\ (j\ne k),\qquad
 |u_j-x|>\varepsilon\quad(x\text{ a mark of }\mathcal O).
\]
On each cutoff set the vector in the integrand is continuous in
the marks and uniformly bounded in norm. To remove the cutoff, take
$0<\varepsilon'<\varepsilon$ and expand
$\|v_{n,\varepsilon'}-v_{n,\varepsilon}\|^2$ by
\eqref{ct:radial_structure}. Each tuple in the difference has at
least one point excluded at scale $\varepsilon$.

Under reflection, $|u|<1/M$ becomes $|w|>M$. If such a point
pairs with another integration variable, its contribution is
$O(M^{-7/4})$ by the $L^1$ bound in \eqref{mag:reflected_source_tails}
and the bounded potential of the other profile. For a pair with a
reflected mark $z$ tending to infinity we use the last bound in
\eqref{mag:reflected_source_tails}, which includes the reflection
weight $|z|^{1/4}$. For bounded marks the same order follows by
splitting at $|z-w|=1$ and using the first two bounds there.

For fixed $M\ge2$ let $E$ consist of the remaining excluded tuples,
with all reflected points in $|w|\le M$. The boundary strips, small
disks and collision neighborhoods have total volume tending to zero
as $\varepsilon\downarrow0$. Since the squared pair kernels are
integrable on this bounded region, Cauchy--Schwarz gives
\[
 \|v_{n,\varepsilon'}-v_{n,\varepsilon}\|^2
 \le C_{n,M}|E|^{1/2}+C_n M^{-7/4}.
\]
Letting $\varepsilon\downarrow0$ and then $M\to\infty$ proves that
$v_{n,\varepsilon}$ is Cauchy in radial norm. Write
$v_n=[\mathcal O\Phi(f)^n]_{\rm rad}$ for its limit and $v_0=v$.

To sum the vector series, take absolute values in the reflected
inner products. At total degree $k$ the weights $1/(j!(k-j)!)$
sum to $2^k/k!$. Applying the pair count in \eqref{model:source_majorant}
with the two profiles $|f|$ and $|f^\Theta|$ gives, for each $R>0$,
\[
 \sum_{j,n\ge0}\frac{R^{j+n}}{j!\,n!}
       |\langle v_j,v_n\rangle_{\rm rad}|<\infty .
\]
In particular, the diagonal terms at $2R$ and Cauchy--Schwarz imply
\[
 \sum_{n\ge0}\frac{R^n}{n!}\|v_n\|
 \le\left(\sum_{n\ge0}4^{-n}\right)^{1/2}
    \left(\sum_{n\ge0}\frac{(2R)^{2n}}{(n!)^2}\|v_n\|^2\right)^{1/2}
 <\infty .
\]
Thus we obtain an entire vector
\[
 v(g)=\sum_{n\ge0}\frac{g^n}{n!}
                   [\mathcal O\Phi(f)^n]_{\rm rad},
\]
and the preceding series bound at $2R$ gives
\[
 \sup_{|\zeta|\le2R}\|v(\zeta)\|
 \le \sum_{n\ge0}\frac{(2R)^n}{n!}\|v_n\|=:A_{2R}<\infty .
\]
For $|g|\le R$ the disk $|\zeta-g|\le R$ lies in $|\zeta|\le2R$.
For each unit vector $w\in\mathcal H$, Cauchy's inequality
\citep[Chapter~2, Corollary~4.3]{SteinShakarchi2003} for the entire
function $\zeta\mapsto\langle w,v(\zeta)\rangle_{\rm rad}$ gives
\[
 |\langle w,v'(g)\rangle_{\rm rad}|
 \le R^{-1}\sup_{|\zeta-g|=R}|\langle w,v(\zeta)\rangle_{\rm rad}|
 \le A_{2R}/R .
\]
Taking the supremum over $w$ gives $\|v'(g)\|\le A_{2R}/R$.
Integrating along the segment from $0$ to $g$ yields, for $|g|\le R$,
\begin{equation}\label{mag:source_cap_analyticity}
 \|v(g)-v(0)\|\le C_{R,v,f}|g|,
\end{equation}
uniformly for separated marks in a compact subset of $B_1$ with a
common positive lower bound on their mutual distances. This includes
angular averages at fixed separation.

To verify norm continuity in the marks, consider the two squared norms and the
mixed inner product. First discard $|w|>M$, then remove small
neighborhoods of the limiting marks and the diagonals. Off these sets
the reflected kernels in \eqref{model:correlation} are continuous,
including at a mark reflected to infinity by \eqref{ct:radial_reflection}.
The discarded integrals tend uniformly to zero by the bounds just proved.

\noindent\emph{The limiting annular operators.}
For a bounded $f$ supported in $b^{-1}<|z|<1$ and
a primary cap $v=[\mathcal O]_{\rm rad}$, first set
\[
 U_{gf}v=[e^{g\Phi(f)}D_{\log b}\mathcal O]_{\rm rad},
 \qquad f=0\text{ off }\{b^{-1}<|z|<1\},
\]
where $D_t$ is the dilation in \eqref{ct:radial_dilations}, so that $U_0=b^{-H_0}$.
To transfer the finite-cylinder bound, we prove convergence of both
matrix elements and squared norms. Extend $U_{gf,N}$ by zero off
the row space in $\mathcal F$. For $v,w$ in the span of primary
caps with distinct finite times in each product, take the approximants
$v_N,w_N$ from part~\textup{(i)}. We may use their rounded versions
by \eqref{mag:lattice_operator_bound}. Since their norms are bounded,
\eqref{mag:source_strip_op} yields
\[
 |\langle w_N,(U_{gf,N}-U_{gf,N}^{(\delta)})v_N\rangle_{\mathcal F}|
 \le C_{R,v,w}\delta^{1/2}.
\]
For the squared norm, the reflected slab carries the conjugate field, and
\eqref{mag:source_strip_op}--\eqref{mag:lattice_operator_bound} yield
\[
 \bigl|\|U_{gf,N}v_N\|_{\mathcal F}^2-\|U_{gf,N}^{(\delta)}v_N\|_{\mathcal F}^2\bigr|
 \le\bigl(\|U_{gf,N}v_N\|_{\mathcal F}+\|U_{gf,N}^{(\delta)}v_N\|_{\mathcal F}\bigr)
    \|(U_{gf,N}-U_{gf,N}^{(\delta)})v_N\|_{\mathcal F}
 \le C_{R,v}\delta^{1/2}.
\]
Fix $0<\delta<\min\{1,(\log b)/2\}$ and set
$f^{(\delta)}=f\1_{\{b^{-1}e^\delta<|z|<e^{-\delta}\}}$.
The indicator of the retained cells converges almost everywhere on $D$
to $\1_{\{\delta<s<\log b-\delta\}}$. The input marks are shifted by
$-k_Na_N\to-\log b$ relative to the output circle. In the vacuum
limit the factors for each input mark $x$ therefore combine to
$|x|^{-1/8}|x/b|^{1/8}=b^{-1/8}$, as in $D_{\log b}$.
The output marks carry the reflection weights in
\eqref{ct:radial_reflection}. The uniform $L^2$ bound on $K_n^{(N)}$ permits integration at
each order, and the summable pairing bound permits summation over $n$.
Thus
\[
 \langle w_N,U_{gf,N}^{(\delta)}v_N\rangle_{\mathcal F}
 \longrightarrow\langle w,U_{gf^{(\delta)}}v\rangle_{\rm rad}.
\]

For the squared norm the two slabs share the output row $\xi$, so
\[
 \|U_{gf,N}^{(\delta)}v_N\|_{\mathcal F}^2
 =\sum_\xi\left|\sum_\eta U_{gf,N}^{(\delta)}(\xi,\eta)v_N(\eta)\right|^2.
\]
The field vanishes near the common row, and in the conjugate factor reflection
sends row $j$ to $2k_N-j$, so in the limit the reflected cylinder profile at
$0<t<\log b$ is
\[
 e^{-15t/8}\overline{(gf^{(\delta)})(e^{-t+i\theta})}
 =e^{15t/8}(gf^{(\delta)})^\Theta(e^{t+i\theta}).
\]
At total degree $n$ the two exponential series contribute the factor
$\sum_{j=0}^n1/(j!(n-j)!)=2^n/n!$. The pairing bound on the doubled
slab is therefore summable. For $v=[\mathcal O]_{\rm rad}$ we obtain
\[
 \lim_{N\to\infty}\|U_{gf,N}^{(\delta)}v_N\|_{\mathcal F}^2
 =\left\langle(\Theta D_{\log b}\mathcal O)(D_{\log b}\mathcal O)
   e^{\Phi(gf^{(\delta)}+(gf^{(\delta)})^\Theta)}\right\rangle_0 .
\]
By \eqref{ct:radial_structure}, the right-hand side equals
$\|U_{gf^{(\delta)}}v\|_{\rm rad}^2$, with the same calculation applying to each
cross term in a finite sum. Letting $\delta\downarrow0$ in the strip bounds and
in the absolutely convergent continuum series yields
\[
 \begin{gathered}
 \langle w_N,U_{gf,N}v_N\rangle_{\mathcal F}\longrightarrow
       \langle w,U_{gf}v\rangle_{\rm rad},\\
 \|U_{gf,N}v_N\|_{\mathcal F}^2\longrightarrow\|U_{gf}v\|^2.
 \end{gathered}
\]
By \eqref{mag:lattice_operator_bound},
$\|U_{gf}v\|\le(1+C_R|g|)\|v\|$. Thus $U_{gf}$ respects the null space
and extends by density to $\mathcal H$. The formula on primary caps
persists for coincident radii or a mark at $0$ by continuity of the
reflected series at separated marks.

It remains to show convergence in $\mathcal F$ along the subsequence
defining $\iota$. We only know the limits of the matrix elements
against vectors in $\iota(\mathcal H)$. To compute the cross term
with $\iota U_{gf}v$, approximate $U_{gf}v$ by a finite sum $w$ of
primary caps with distinct finite times. Since $w_N\to\iota w$ and
$\sup_N\|U_{gf,N}v_N\|_{\mathcal F}<\infty$,
\[
 \limsup_{N\to\infty}|\langle\iota U_{gf}v-w_N,U_{gf,N}v_N\rangle_{\mathcal F}|
 \le C_{R,v}\|U_{gf}v-w\|.
\]
Letting $w\to U_{gf}v$ after taking the matrix element limit yields
\[
 \|U_{gf,N}v_N-\iota U_{gf}v\|_{\mathcal F}^2
 =\|U_{gf,N}v_N\|_{\mathcal F}^2+\|U_{gf}v\|^2
      -2\Ree\langle\iota U_{gf}v,U_{gf,N}v_N\rangle_{\mathcal F}
 \longrightarrow0.
\]
As $v_N\to\iota v$, the uniform bound \eqref{mag:lattice_operator_bound}
and density imply
\[
 U_{gf,N}\iota v\longrightarrow\iota U_{gf}v
 \qquad(v\in\mathcal H).
\]
By induction, the same conclusion holds for any fixed finite product
of these operators. The continuum matrix elements determine $U_{gf}$
independently of the chosen subsequence.

For primary caps the matrix elements are entire in $g$. On
$|g|\le R$ their absolute values are bounded by $C_R\|v\|\|w\|$.
{For $R>0$, Cauchy's integral formula
\citep[Chapter~2, Corollary~4.2]{SteinShakarchi2003} gives the coefficient
of $g^n$ in $\langle w,U_{gf}v\rangle_{\rm rad}$ as
\[
 b_n(w,v)=\frac{1}{2\pi i}\int_{|\zeta|=R}
       \frac{\langle w,U_{\zeta f}v\rangle_{\rm rad}}{\zeta^{n+1}}\dd\zeta .
\]
This defines a sesquilinear form on the dense span, with
\[
 |b_n(w,v)|\le\frac{2\pi R}{2\pi R^{n+1}}C_R\|v\|\|w\|
 =C_R R^{-n}\|v\|\|w\|.
\]} The Riesz
representation theorem gives an operator $U^{[n]}_f$ for this coefficient,
with $\|U^{[n]}_f\|\le C_R R^{-n}$. Hence
$U_{gf}=\sum_{n\ge0}g^n U^{[n]}_f$ in operator norm for $|g|<R$.
Since $R$ was arbitrary, $g\mapsto U_{gf}$ is entire.

For radial $f$ on $1/2<|z|<1$, write $U_g=U_{gf}$. Rotating the integration
variables leaves the profile unchanged, so $U_g$ commutes with rotations and
preserves $\ker(P_0-2)$. Passing \eqref{mag:lattice_operator_bound} to the limit
and applying \eqref{mag:source_energy} on this subspace yields
\begin{equation}\label{mag:source_operator_bounds}
 \begin{gathered}
 U_0=2^{-H_0},\qquad
 e^{i\alpha P_0}U_g=U_ge^{i\alpha P_0},\\
 \|U_g-U_0\|\le C_R|g|,\qquad
 \|U_g|_{\ker(P_0-2)}\|\le\frac14+C_R|g|,
 \qquad |g|\le R.
 \end{gathered}
\end{equation}
For general radius ratio $b>1$, $2^{-H_0}$ and $1/4$ are replaced by $b^{-H_0}$ and
$b^{-2}$, with constants uniform for $b$ in compact subsets of $(1,\infty)$ and common
profile bounds.

\noindent\textbf{(iii) Normalized pairings across two caps.}
The bound in part~\textup{(ii)} depends on the field on the entire
annulus. For two separated disks carrying vectors $v,w$, we need a
bound on their pairing after division by the partition function.
We will show that it suffices to bound the nonnegative exterior field
in disjoint collars of the two circles. We first compare the normalized
transfer matrices on the cylinder and then map the two disks to
concentric circles.

\noindent\emph{The two collars on the cylinder.}
Let $\PP_0$ be the stationary cylinder law in part~\textup{(i)}.
Take disjoint collars about the terminal rows of the slab. We start
with a bounded nonnegative field $f$ on the slab, zero in both
collars. We may shrink the collars slightly so that all cells based
in them have zero weight for large $N$. Let $\PP_f$ be the tilt of
$\PP_0$ by $e^{M_N}$ and put
\[
 Z_{f,N}=\E_0e^{M_N},\qquad
 L(\xi,\eta)=\E_0(e^{M_N}\mid\text{terminal rows }\xi,\eta)=\E_{\xi,\eta}e^{M_N}.
\]
Since $\PP_0(\xi,\eta)=\psi_N(\xi)U_{0,N}(\xi,\eta)\psi_N(\eta)$ and the exterior vacuum
weights are unchanged by the slab tilt, conditioning on $(\xi,\eta)$ gives
\[
 \frac{U_{f,N}(\xi,\eta)}{Z_{f,N}U_{0,N}(\xi,\eta)}
 =\frac{\PP_f(\xi,\eta)}{\PP_0(\xi,\eta)}
 =\frac{L(\xi,\eta)}{Z_{f,N}},\qquad Z_{f,N}=\E_0 L(\xi,\eta).
\]
Writing $+$ and $-$ for the constant $+1$ and $-1$ rows, FKG (boundary monotonicity) implies
\[
 L(\xi,\eta),\,Z_{f,N}\in[L(-,-),L(+,+)],\qquad
 \frac{L(-,-)}{L(+,+)}\le\frac{L(\xi,\eta)}{Z_{f,N}}
 \le\frac{L(+,+)}{L(-,-)} .
\]
It therefore suffices to bound $L(+,+)/L(-,-)$ uniformly in $f$.

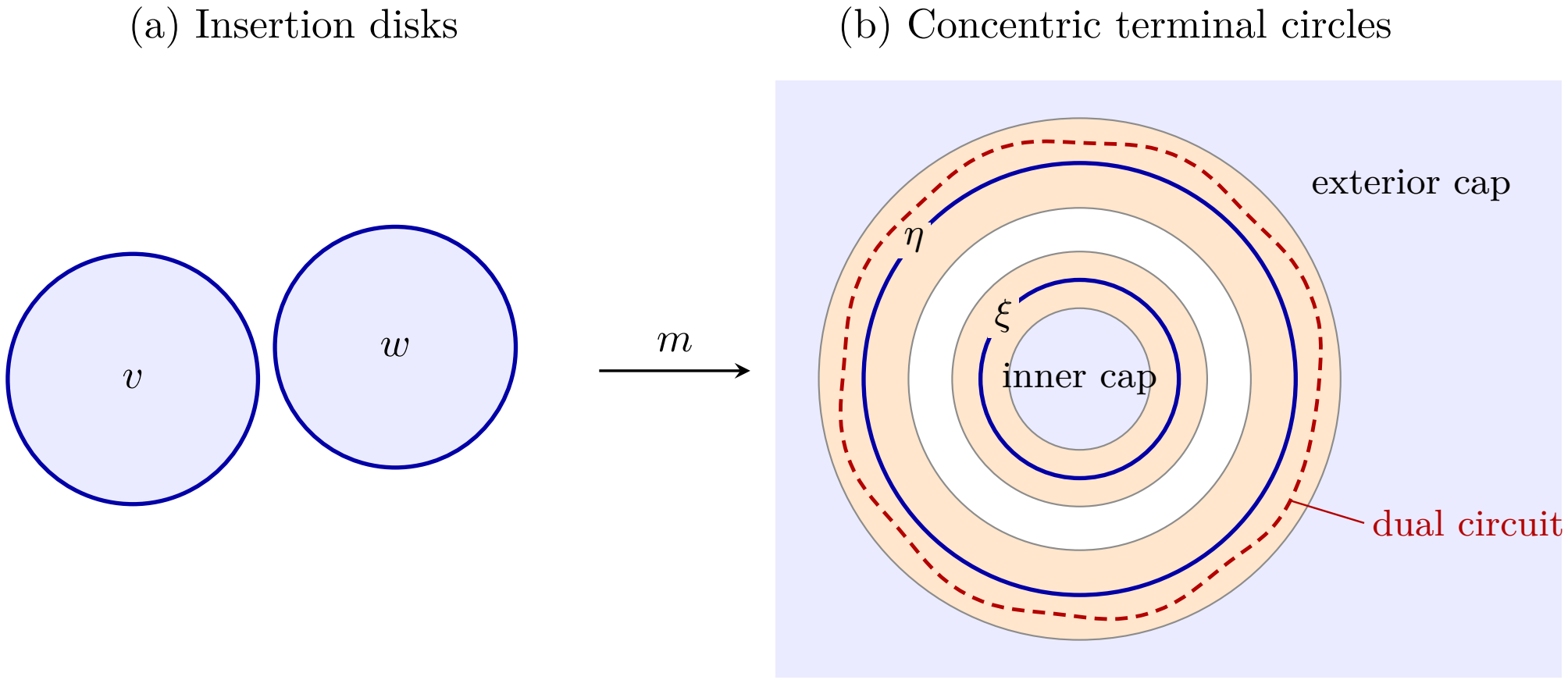
\begin{figure}[htbp]
 \centering
 {%
\begin{tikzpicture}[
  x=1cm,y=1cm,font=\small,>=stealth,
  terminal/.style={draw=blue!65!black,line width=1pt},
  edge/.style={draw=black!45,line width=.4pt},
  dual/.style={draw=red!70!black,line width=.9pt,densely dashed},
  labeltext/.style={font=\footnotesize,inner sep=1.5pt}
]
\node at (2.46,2.98) {(a) Insertion disks};
\node at (9.42,2.98) {(b) Concentric terminal circles};

\draw[terminal,fill=blue!8] (1.10,0) circle (1.06);
\pgfmathsetmacro{\SecondCapX}{1.10+sqrt(1.06^2+1.02^2+
  1.06*1.02*(1.83/.84+.84/1.83)-.27^2)}
\draw[terminal,fill=blue!8] (\SecondCapX,.27) circle (1.02);
\node at (1.10,0) {$v$};
\node at (\SecondCapX,.27) {$w$};
\draw[->,line width=.65pt] (5.05,.07)--(6.33,.07);
\node[above] at (5.69,.10) {$m$};

\begin{scope}[shift={(9.12,0)}]
  \fill[blue!8] (-2.58,-2.53) rectangle (4.08,2.53);
  \fill[white] (0,0) circle (1.83);
  \fill[blue!8] (0,0) circle (.84);
  \foreach \inner/\outer in {.60/1.08,1.45/2.21}{
    \path[fill=orange!20,even odd rule]
      (0,0) circle (\outer) (0,0) circle (\inner);
    \draw[edge] (0,0) circle (\inner);
    \draw[edge] (0,0) circle (\outer);
  }
  \draw[terminal] (0,0) circle (.84);
  \draw[terminal] (0,0) circle (1.83);
  \node[labeltext,fill=orange!20] at (140:.84) {$\xi$};
  \node[labeltext,fill=orange!20] at (140:1.83) {$\eta$};
  \node[labeltext] at (0,0) {inner cap};
  \node[labeltext] at (2.81,1.64) {exterior cap};

  \draw[dual] plot[smooth cycle,tension=.7] coordinates {
    (0:2.03) (22:2.08) (44:1.99) (66:2.06) (88:2.00) (110:2.07)
    (132:2.01) (154:2.05) (176:2.00) (198:2.07) (220:1.99)
    (242:2.06) (264:2.00) (286:2.07) (308:2.00) (330:2.06)};
  \draw[red!70!black,line width=.45pt] (330:2.06)--(2.41,-1.22);
  \node[labeltext,text=red!70!black,anchor=west] at (2.42,-1.22)
    {dual circuit};
\end{scope}
\end{tikzpicture} %
 }
 \caption{The M\"obius map $m$ sends the disk carrying $v$ to the inner cap
 and the disk carrying $w$ to the exterior of the outer circle.
 The terminal rows $\xi,\eta$ split the two shaded collars into four
 half-collars. The dashed curve is a dual circuit in one half-collar.}
 \label{fig:two_cap_collars}
\end{figure}

Each terminal circle divides its collar into two half-collars
(Figure~\ref{fig:two_cap_collars}(b)). We need a dual circuit in
each half-collar, with probability bounded below independently of
the mesh. In the half of each such region nearest the terminal row,
choose a narrower band a positive distance from both edges. Cover
the band around the cylinder by overlapping rectangles, including
one across the periodic seam. Their number and aspect ratios depend
only on the collar.

In the periodic lift, take longitudinal dual crossings of the rectangles
and transverse dual crossings of their overlaps. The transverse crossings
join successive longitudinal crossings, so the intersection of these
decreasing events $E_j$ forces a winding dual circuit. By critical RSW
each crossing probability is bounded below uniformly in the mesh. Indeed, we can
condition outside a slightly larger rectangle and use wired boundary
conditions for a lower bound on the dual crossing probability.

Let $Z_{st}$ be the zero-field partition sum of a half-collar with
end rows fixed to $s,t\in\{+,-\}$ and let $\phi_{\rm collar}^{++}$
be the FK bond law with both ends pinned to $+1$. By
\eqref{sp:annular_partition}--\eqref{sp:annular_disconnection} and
FKG for the events $E_j$, there is a common $c>0$ such that
\[
 \frac{Z_{+-}}{Z_{++}}
 =\phi_{\rm collar}^{++}
   (\partial_{\rm in}\not\leftrightarrow\partial_{\rm out})
 \ge\phi_{\rm collar}^{++}\Bigl(\bigcap_j E_j\Bigr)
 \ge\prod_j\phi_{\rm collar}^{++}(E_j)
 \ge c>0
\]
for all sufficiently large $N$.

Conditioning on all spins outside the two collars leaves independent
zero-field systems inside. By FKG, increasing the boundary spins of
the collar about $\xi$ increases the probability of $\{\xi=+\}$
and decreases that of $\{\xi=-\}$. The ratio is therefore largest
for all-plus boundary spins.

With the terminal row fixed, the two half-collars are independent.
Let the superscripts $(1),(2)$ distinguish their partition sums,
with the bonds along the terminal row counted separately. Those bonds
contribute $e^{\beta_c N}$ for either sign of the row. Hence
\[
 \frac{\PP_f(\xi=+\mid\mathrm{exterior})}
      {\PP_f(\xi=-\mid\mathrm{exterior})}
 \le\frac{e^{\beta_c N}Z_{++}^{(1)}Z_{++}^{(2)}}
                      {e^{\beta_c N}Z_{+-}^{(1)}Z_{+-}^{(2)}}
 \le c^{-2}.
\]
The same bound holds for $\eta$. Conditional independence lets us
multiply the two bounds before averaging over the exterior spins.
Thus
\[
 \begin{aligned}
 \PP_f(+,+\mid\mathrm{exterior})&\le c^{-4}\PP_f(-,-\mid\mathrm{exterior}),\\
 \PP_f(+,+)&\le c^{-4}\PP_f(-,-).
 \end{aligned}
\]
Since $\PP_0(+,+)=\PP_0(-,-)$ by spin reversal, the identity
$\PP_f/\PP_0=L/Z_{f,N}$ on terminal rows yields
\begin{equation}\label{mag:terminal_kernel_comparison}
 \frac{L(+,+)}{L(-,-)}\le c^{-4},\qquad
 c^4\le \frac{U_{f,N}(\xi,\eta)}{Z_{f,N}U_{0,N}(\xi,\eta)}\le c^{-4}.
\end{equation}
Since $U_{0,N}$ is a contraction with nonnegative entries,
\eqref{mag:terminal_kernel_comparison} implies
\[
 \frac{|\langle w,U_{f,N}v\rangle|}{Z_{f,N}}
 \le c^{-4}\langle|w|,U_{0,N}|v|\rangle
 \le C\|v\|_2\|w\|_2.
\]
The same estimate holds for $U_{f,N}^*$ by interchanging $v,w$. In Figure~\ref{fig:two_cap_collars} the inner row is
labeled $\xi$ and the outer row $\eta$. With the output listed first,
the entry for outward propagation in that figure is
$U_{f,N}(\eta,\xi)$.

\noindent\emph{A bounded field in the collars.}
Now let $0\le f\le M_0$ on the two half-collars inside the slab.
We cut each of these half-collars at the row nearest its midpoint
and assign the cut row to the middle region. Let $f_{\rm mid}$
denote the field after this cut. For the first and last cut rows
$j_1,j_2$, its weights in the notation of part~\textup{(ii)} are
\[
 \varphi_{N,{\rm mid}}(a_Ni)=\varphi_N(a_Ni)\1_{\{j_1\le j\le j_2\}},
 \qquad i=(j,\ell).
\]
For large $N$ the deleted cells lie in the prescribed half-collars.
The zero-field neighborhoods still contain the rectangles used in the
RSW estimate. Thus \eqref{mag:terminal_kernel_comparison} applies to
$f_{\rm mid}$ with the same $c$.

Under $\PP_0$ we condition on the terminal rows and all spins in
the middle region. The two pieces where the field was removed are
then independent zero-field slabs with fixed boundary spins.
For the weighted magnetization $M_{\rm col}$ of either piece,
\eqref{mag:source_conditional_moments} gives
$\E_{\rm cond}e^{\pm M_{\rm col}}\le C_{M_0}$. By Cauchy--Schwarz,
\[
 1=\bigl(\E_{\rm cond}[e^{\frac12 M_{\rm col}}e^{-\frac12 M_{\rm col}}]\bigr)^2
 \le\E_{\rm cond}[e^{M_{\rm col}}]\,\E_{\rm cond}[e^{-M_{\rm col}}],
\]
whence, uniformly in the boundary spins,
\[
 C_{M_0}^{-1}\le\E_{\rm cond}[e^{M_{\rm col}}]\le C_{M_0}.
\]
The weight of $f_{\rm mid}$ is fixed under this conditioning.
Multiplying the estimates for the two pieces and averaging first
with the terminal rows fixed and then under $\PP_0$, we obtain
\[
 C_{M_0}^{-2}\le
 \frac{U_{f,N}(\xi,\eta)}{U_{f_{\rm mid},N}(\xi,\eta)}
 \le C_{M_0}^{2},\qquad
 C_{M_0}^{-2}\le\frac{Z_{f,N}}{Z_{f_{\rm mid},N}}\le C_{M_0}^{2}.
\]
Dividing the first ratio by the second contributes a factor between
$C_{M_0}^{-4}$ and $C_{M_0}^4$, so \eqref{mag:terminal_kernel_comparison} for
$f_{\rm mid}$ gives
\[
 c^4 C_{M_0}^{-4}\le\frac{U_{f,N}(\xi,\eta)}
 {Z_{f,N}U_{0,N}(\xi,\eta)}\le c^{-4}C_{M_0}^4.
\]

\noindent\emph{M\"obius transformation of the caps.}
For fixed bounded $f\ge0$, part~\textup{(ii)} gives convergence of
the matrix elements between any two fixed cap vectors. Taking both
vectors equal to the vacuum gives
\[
 Z_{f,N}=\langle\psi_N,U_{f,N}\psi_N\rangle\longrightarrow Z(f)>0 .
\]
Dividing by $Z_{f,N}$ and passing the entrywise estimate through the
matrix element bound, we obtain
\[
 \frac{|\langle w,U_fv\rangle_{\rm rad}|}{Z(f)}
 \le c^{-4}C_{M_0}^4\|v\|\|w\| .
\]
Here $f$ is written in the annular coordinates of part~\textup{(ii)}.

For separated disks $D_1,D_2$, choose a M\"obius map $m$ as in
Figure~\ref{fig:two_cap_collars}, with
\[
 m(D_1)=B_{1/b},\qquad m(D_2)=(\C\cup\{\infty\})\setminus\overline{B_1},
 \qquad b>1 .
\]
Write $J_D$ for inversion in $\partial D$, $\Theta_D$ for the antilinear
spin reflection and $\|\cdot\|_D$ for the radial norm on either side of
the circle, with the side specified by $D$. The circle reflections satisfy
$mJ_Dm^{-1}=J_{m(D)}$. On spin products avoiding the pole of $m$ and its
reflection, the chain rule in \eqref{ct:radial_reflection} gives
\[
 V_m\sigma(x)=|m'(x)|^{1/8}\sigma(m(x)),\qquad
 \Theta_{m(D)}V_m=V_m\Theta_D,
\]
and M\"obius covariance of critical spin correlations yields
\[
 \|V_m v\|_{m(D)}^2
 =\langle(\Theta_{m(D)}V_m v)V_m v\rangle_0
 =\langle(\Theta_Dv)v\rangle_0=\|v\|_D^2.
\]
The inverse map induces the inverse isometry on a dense subspace.
Thus $V_m$ is unitary. For the exterior field, suppose first that
$f\ge0$ is bounded, compactly supported and zero in $D_1\cup D_2$.
Under $y=m(x)$ the area element contributes $|(m^{-1})'(y)|^2$
and the spin contributes $|(m^{-1})'(y)|^{-1/8}$. Hence the
transformed field is
\[
 \widetilde f=(f\circ m^{-1})|(m^{-1})'|^{15/8}.
\]
The pole of $m$ lies in $D_2$, so $\widetilde f$ vanishes near
infinity. Since $f$ has compact support, $\widetilde f$ also vanishes
near the pole $m(\infty)$ of $m^{-1}$. In particular, $\widetilde f$
is bounded.

Choose the concentric collars so that their inverse images lie in the
given collars. On the concentric collars $|(m^{-1})'|$ is bounded in
terms of the geometry alone, so only a local bound on $f$ is needed there.
By M\"obius covariance in each term of \eqref{model:source_expansion},
\[
 Z(\widetilde f)=Z(f).
\]

For spin polynomials $v,w$ supported in $D_1,D_2$, respectively,
the two insertions in the original plane give the bilinear form
\[
 \mathcal B_f(v,w)=\langle v\,w\,e^{\Phi(f)}\rangle_0 .
\]
To write it as an inner product, transport both insertions by $m$.
Rescale the inner disk to unit radius and reflect the exterior insertion
in the unit circle. The resulting unit-disk vectors are
\[
 \widehat v=V_{bm}v,\qquad
 \widehat w=\Theta_{B_1}V_mw,\qquad
 \|\widehat v\|=\|v\|_{D_1},\qquad \|\widehat w\|=\|w\|_{D_2}.
\]
Here $bm$ denotes $x\mapsto b\,m(x)$. By \eqref{ct:radial_dilations},
$D_{\log b}\widehat v=V_mv$. Since $\Theta_{B_1}^2=I$,
\eqref{ct:radial_structure} yields
\[
 \begin{aligned}
 \langle\widehat w,U_{\widetilde f}\widehat v\rangle_{\rm rad}
   &=\big\langle(\Theta_{B_1}\widehat w)\,
               e^{\Phi(\widetilde f)}D_{\log b}\widehat v\big\rangle_0\\
   &=\big\langle(V_mw)\,e^{\Phi(\widetilde f)}(V_mv)\big\rangle_0
    =\mathcal B_f(v,w).
 \end{aligned}
\]
Both $w\mapsto\widehat w$ and the first entry of the inner product
are antilinear. Thus the matrix element is bilinear in $v,w$. The concentric estimate therefore
extends $\mathcal B_f$ continuously to both cap spaces and yields
\begin{equation}\label{mag:normalized_pairing}
 \frac{|\mathcal B_f(v,w)|}{Z(f)}
 \le C\|v\|_{D_1}\|w\|_{D_2},
\end{equation}
where $C$ is uniform on compact families of separated disks with
fixed collar widths and a common collar bound.

If $f$ also acts in $D_1\cup D_2$, we include its restriction to each
disk in the corresponding cap vector. This leaves the exterior field
$f_{\rm ext}=f\1_{(D_1\cup D_2)^c}$. By GKS,
$Z(f_{\rm ext})\le Z(f)$, so \eqref{mag:normalized_pairing} implies
\[
 \frac{|\mathcal B_{f_{\rm ext}}(v,w)|}{Z(f)}
 \le C\frac{Z(f_{\rm ext})}{Z(f)}\|v\|_{D_1}\|w\|_{D_2}
 \le C\|v\|_{D_1}\|w\|_{D_2}.
\]

Finally, for an arbitrary nonnegative exterior field $f$ with the
same collar bound, we use the truncations
$f_n=(f\wedge n)\1_{B_n}$ from \eqref{proof:field_truncation} and set
\[
 \mathcal P_n(v,w)=\frac{\mathcal B_{f_n}(v,w)}{Z(f_n)}.
\]
For spin monomials with unit coefficients, GKS makes
$\mathcal P_n$ nondecreasing in $n$, and \eqref{mag:normalized_pairing} bounds
it uniformly. Convergence on finite linear combinations $v_k,w_k$ follows by
bilinearity. Choosing $v_k\to v$ and $w_k\to w$ in their cap norms,
we have uniformly in $n$ that
\[
 |\mathcal P_n(v,w)-\mathcal P_n(v_k,w_k)|
 \le C\bigl(\|v-v_k\|_{D_1}\|w\|_{D_2}+\|v_k\|_{D_1}\|w-w_k\|_{D_2}\bigr).
\]
The same estimate with $m$ in place of $n$ yields
\[
 \begin{aligned}
 &\limsup_{m,n\to\infty}|\mathcal P_m(v,w)-\mathcal P_n(v,w)|\\
 &\qquad\le 2C\bigl(\|v-v_k\|_{D_1}\|w\|_{D_2}
                       +\|v_k\|_{D_1}\|w-w_k\|_{D_2}\bigr)
 \xrightarrow[k\to\infty]{}0 .
 \end{aligned}
\]
Thus the normalized pairing has a limit for all $v,w$, with the
same bound as in \eqref{mag:normalized_pairing}.

\noindent\textbf{(iv) Magnetic fusion.}
We now prove that the angular pair converges in radial norm in
a constant magnetic field. We first treat dyadic separations, then
make the error uniform in the starting separation. The bound in
\eqref{mag:normalized_pairing} will transfer this convergence to
correlations with a second angular pair. For additional spins we
also need a version of that bound with marked points.

\noindent\emph{Fusion across dyadic annuli.}
By \eqref{ct:radial_spectrum}, $H_0T=2T$. The angular pair in
\eqref{ct:angular} transforms by $e^{2i\alpha}$ under
\eqref{mag:radial_rotation}. Its radial limit $T$ has the same
rotation weight. Recalling \eqref{ct:radial_error}, we obtain
\begin{equation}\label{mag:critical_stress_state}
 H_0T=2T,\qquad P_0T=2T,\qquad \|T\|^2=\frac14,
\end{equation}
so \eqref{mag:source_energy} and \eqref{mag:critical_stress_state} imply
\[
 \|4\,2^{-H_0}v\|\le\|v\| \quad(P_0v=2v),\qquad 4\,2^{-H_0}T=T.
\]
For $0<\delta<1/4$ the constant field $g$ on $B_1$ gives the
unnormalized vector
\[
 P_\delta(g)=[\mathcal S_\delta(0)e^{gX_{B_1}}]_{\rm rad}.
\]
Since the field is radial, $P_\delta(g)\in\ker(P_0-2)$. To control
its zero-field component, put $V_\delta=P_\delta(0)-T$.
By \eqref{ct:radial_error}, $\|V_\delta\|\le C\delta$.
For $0\le\lambda<3$ let $\1_{[0,\lambda]}(H_0)$ be the spectral
projection of $H_0$ on $[0,\lambda]$. The spectral theorem and
\eqref{ct:radial_spectrum} give, for $t>0$,
\[
 \|\1_{[0,\lambda]}(H_0)V_\delta\|
 \le e^{\lambda t}\|e^{-tH_0}V_\delta\|
 \le e^{-(3-\lambda)t}\|V_\delta\|.
\]
Letting $t\to\infty$ and then $\lambda\uparrow3$ excludes $[0,3)$ from the
spectral support of $V_\delta$. Together with \eqref{mag:source_cap_analyticity}
we obtain
\begin{equation}\label{mag:magnetic_core}
 \begin{gathered}
 \|P_\delta(g)-P_\delta(0)\|\le C_{R,\delta}|g|,
 \qquad |g|\le R,\\
 P_\delta(0)=T+V_\delta,\qquad
 V_\delta\in\1_{[3,\infty)}(H_0)\mathcal H,
 \end{gathered}
\end{equation}
uniformly for $\delta$ in compact subsets of $(0,1/4)$.

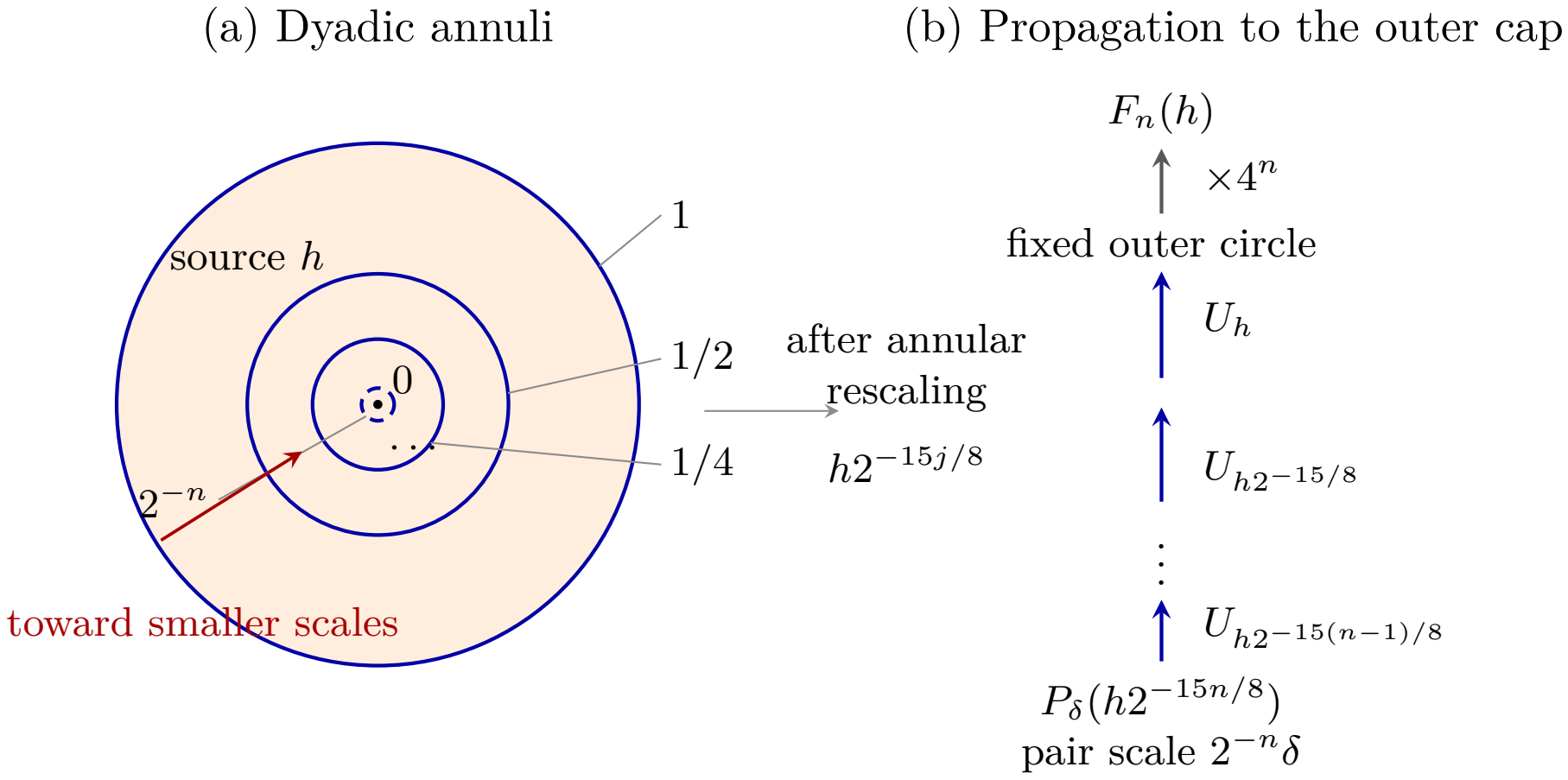
\begin{figure}[htbp]
 \centering
 {%
\begin{tikzpicture}[
  x=1cm,y=1cm,font=\small,>=stealth,
  boundary/.style={draw=blue!65!black,line width=.8pt},
  guide/.style={draw=black!45,line width=.4pt},
  flow/.style={->,draw=blue!65!black,line width=.8pt},
  rescalingarrow/.style={->,draw=red!65!black,line width=.7pt},
  labeltext/.style={font=\footnotesize,inner sep=1.5pt},
  panel/.style={font=\small,inner sep=2pt},
  state/.style={font=\footnotesize,align=center,fill=white,inner sep=3pt}
]
\path[use as bounding box] (-.1,-.4) rectangle (12.7,5.7);

\begin{scope}[shift={(2.55,2.55)}]
  \path[fill=orange!13] (0,0) circle (2);
  \draw[boundary] (0,0) circle (2);
  \draw[boundary] (0,0) circle (1);
  \draw[boundary] (0,0) circle (.5);
  \draw[boundary,densely dashed] (0,0) circle (.125);
  \fill (0,0) circle (1pt);
  \node[labeltext,anchor=south west] at (.05,.03) {$0$};
  \node[labeltext] at (-1.00,1.14) {source $h$};
  \draw[guide] ({2*cos(32)},{2*sin(32)})--(2.17,1.45);
  \node[labeltext,anchor=west] at (2.18,1.45) {$1$};
  \draw[guide] ({cos(5)},{sin(5)})--(2.17,.35);
  \node[labeltext,anchor=west] at (2.18,.35) {$1/2$};
  \draw[guide] ({.5*cos(-36)},{.5*sin(-36)})--(2.17,-.46);
  \node[labeltext,anchor=west] at (2.18,-.46) {$1/4$};
  \draw[guide] (-.09,-.09)--(-1.22,-.73);
  \node[labeltext,anchor=east] at (-1.23,-.73) {$2^{-n}$};
  \node[labeltext] at (.30,-.34) {$\cdots$};
  \draw[rescalingarrow] (-1.66,-1.04)--(-.58,-.36);
  \node[labeltext,align=center,text=red!65!black] at (-1.34,-1.66)
    {toward smaller scales};
\end{scope}
\node[panel] at (2.55,5.42) {(a) Dyadic annuli};

\node[panel] at (9.10,5.42) {(b) Propagation to the outer cap};
\node[state] (Core) at (8.55,.10)
  {$P_\delta(h2^{-15n/8})$\\pair scale $2^{-n}\delta$};
\node[state] (Dots) at (8.55,1.43) {$\vdots$};
\node[state] (AfterOne) at (8.55,2.64) {};
\node[state] (Outer) at (8.55,3.79) {fixed outer circle};
\node[state] (Fused) at (8.55,4.78) {$F_n(h)$};
\draw[flow] (Core.north)--(Dots.south);
\node[labeltext,anchor=west] at (8.81,.84)
  {$U_{h2^{-15(n-1)/8}}$};
\draw[flow] (Dots.north)--(AfterOne.south);
\node[labeltext,anchor=west] at (8.81,2.04) {$U_{h2^{-15/8}}$};
\draw[flow] (AfterOne.north)--(Outer.south);
\node[labeltext,anchor=west] at (8.81,3.20) {$U_h$};
\draw[flow,draw=black!65] (Outer.north)--(Fused.south);
\node[labeltext,anchor=west] at (8.81,4.29) {$\times4^n$};
\node[labeltext,align=center] at (6.60,2.83)
  {after annular\\rescaling};
\node[labeltext,align=center] at (6.60,2.10)
  {$h2^{-15j/8}$};
\draw[guide,->] (5.05,2.50)--(6.08,2.50);
\end{tikzpicture} %
 }
 \caption{Rescaling the $j$th annulus to $1/2<|w|<1$ changes the
 field from $h$ to $h2^{-15j/8}$. Some intermediate annuli are omitted.
 In $\mathcal U_n(h)$ the operator for the innermost annulus acts first.
 Each step contributes a factor $4$ in \eqref{mag:magnetic_pair_cap}.}
 \label{fig:appendix_magnetic_annuli}
\end{figure}

To propagate $P_\delta(g)$ across an annulus, we first record the
scaling of a general bounded field $q$ supported in $B_1$. Fix $b>1$
and a bounded $f$ supported in $b^{-1}<|w|<1$.
By \eqref{ct:angular} and \eqref{ct:radial_dilations}, the two spins
contribute $b^{-1/4}$ and the angular prefactor contributes $b^{-7/4}$.
For each integrated spin we substitute $z=bw$. Thus
\[
 D_{\log b}\mathcal S_\delta=b^{-2}\mathcal S_{\delta/b},\qquad
 D_{\log b}\Phi(q)=b^{2-1/8}\Phi(q(b\,\cdot)).
\]
Apply these identities to each term of the cutoff expansion of
$\mathcal S_\delta e^{\Phi(q)}$. Since $\|U_{gf}\|\le1+C_R|g|$ for $|g|\le R$,
we may pass to the limit in radial norm. By absolute convergence
in part~\textup{(ii)}, we can multiply the two exponential series to obtain
\begin{equation}\label{mag:annular_source_scaling}
 b^2 U_{gf}[\mathcal S_\delta e^{\Phi(q)}]_{\rm rad}
 =[\mathcal S_{\delta/b}
    e^{b^{15/8}\Phi(q(b\,\cdot))+g\Phi(f)}]_{\rm rad}.
\end{equation}
Take $b=2$, $q=h2^{-15/8}\1_{B_1}$, $g=h$ and
$f=\1_{B_1\setminus B_{1/2}}$, writing $U_h=U_{hf}$. Both regions
now carry field $h$, so
\[
 4U_hP_\delta(h2^{-15/8})
 =[\mathcal S_{\delta/2}e^{hX_{B_{1/2}}+hX_{B_1\setminus B_{1/2}}}]_{\rm rad}
 =P_{\delta/2}(h).
\]
On $2^{-(j+1)}<|z|<2^{-j}$ the substitution $z=2^{-j}w$ changes
$h$ to $h2^{-15j/8}$. Iterating the identity for $P_{\delta/2}(h)$ gives
\begin{equation}\label{mag:magnetic_pair_cap}
 \begin{gathered}
 \mathcal U_n(h)=U_hU_{h2^{-15/8}}\cdots
                     U_{h2^{-15(n-1)/8}},\qquad
 \mathcal U_0(h)=I,\\
  F_n(h)=P_{2^{-n}\delta}(h)=4^n\mathcal U_n(h)P_\delta(h2^{-15n/8}),
 \end{gathered}
\end{equation}
where the rightmost factor acts first
(Figure~\ref{fig:appendix_magnetic_annuli}).

To control the factor $4^n$, we restrict every annular operator to
$\ker(P_0-2)$. For $|h|\le R$, \eqref{mag:source_operator_bounds}
bounds the $k$th factor by $4^{-1}(1+4C_R R2^{-15k/8})$.
Using $1+x\le e^x$ and $\sum_{k\ge0}2^{-15k/8}<\infty$, we obtain for every $j\ge0$
\begin{equation}\label{mag:productbound}
 \|\mathcal U_j(h)|_{\ker(P_0-2)}\|
 \le4^{-j}\prod_{0\le k<j}(1+4C_RR2^{-15k/8})
 \le C'_R4^{-j}.
\end{equation}
Put $A_n(h)=4^n\mathcal U_n(h)T$. We prove that $A_n(h)$ converges
and that $F_n(h)-A_n(h)$ tends to zero. Substitution of
\eqref{mag:magnetic_core} in \eqref{mag:magnetic_pair_cap} yields
\[
 F_n(h)=A_n(h)
   +4^n\mathcal U_n(h)\bigl[P_\delta(h2^{-15n/8})-P_\delta(0)\bigr]
   +4^n\mathcal U_n(h)V_\delta.
\]
Since $\mathcal U_{n+1}(h)=\mathcal U_n(h)U_{h2^{-15n/8}}$, $4U_0T=T$,
and $(U_{h2^{-15n/8}}-U_0)T\in\ker(P_0-2)$, we obtain from
\eqref{mag:source_operator_bounds} and \eqref{mag:productbound} that
\[
 \begin{gathered}
 A_{n+1}(h)-A_n(h)
 =4^{n+1}\mathcal U_n(h)(U_{h2^{-15n/8}}-U_0)T,\\
 \|A_{n+1}(h)-A_n(h)\|\le C''_R|h|2^{-15n/8}.
 \end{gathered}
\]
Each $A_n$ is entire by part~\textup{(ii)}. Summing the differences
from $n$ to infinity gives uniform convergence on $|h|\le R$.
The limit $A(h)$ is therefore entire, and since $4U_0T=T$,
\begin{equation}\label{mag:stress_cap_limit}
 A(h)=\lim_{n\to\infty}A_n(h),\qquad
 \|A_n(h)-A(h)\|\le C_R|h|2^{-15n/8},\qquad A(0)=T.
\end{equation}

For the term containing $P_\delta(h2^{-15n/8})-P_\delta(0)$,
apply \eqref{mag:magnetic_core} and \eqref{mag:productbound} to obtain
\[
 4^n\bigl\|\mathcal U_n(h)\bigl[P_\delta(h2^{-15n/8})-P_\delta(0)\bigr]\bigr\|
 \le C_{R,\delta}|h|2^{-15n/8}.
\]
For $4^n\mathcal U_n(h)V_\delta$, we separate the zero-field
contribution by the telescoping identity
\[
 \mathcal U_n(h)-U_0^n
 =\sum_{j=0}^{n-1}\mathcal U_j(h)
      (U_{h2^{-15j/8}}-U_0)U_0^{n-1-j}.
\]
Because $V_\delta\in\1_{[3,\infty)}(H_0)\mathcal H$, the critical propagation satisfies
\[
 \|U_0^{n-1-j}V_\delta\|\le8^{-(n-1-j)}\|V_\delta\|.
\]
Since $(U_{h2^{-15j/8}}-U_0)U_0^{n-1-j}V_\delta$ still belongs to
$\ker(P_0-2)$, \eqref{mag:source_operator_bounds} and \eqref{mag:productbound}
bound the $j$th summand after multiplication by $4^n$ by
\[
 C_{R,\delta}|h|4^n4^{-j}2^{-15j/8}8^{-(n-1-j)}
 =8C_{R,\delta}|h|2^{-n}2^{-7j/8}.
\]
We sum over $j$ and add the zero-field term $4^n U_0^nV_\delta$.
Substituting these estimates and \eqref{mag:stress_cap_limit} into
the decomposition of $F_n(h)$, we obtain
\begin{equation}\label{mag:fusion}
 \begin{gathered}
 4^n\|(\mathcal U_n(h)-U_0^n)V_\delta\|
 \le C_{R,\delta}|h|2^{-n}
                  \sum_{j=0}^{n-1}2^{-7j/8},\\
 4^n\|U_0^nV_\delta\|\le2^{-n}\|V_\delta\|,\\
 \|F_n(h)-A(h)\|
 \le C_{R,\delta}(2^{-15n/8}+2^{-n})
 \le C_{R,\delta}2^{-n}.
 \end{gathered}
\end{equation}
Every small separation $\varepsilon\in(0,1/8]$ has the unique dyadic representation
\[
 \varepsilon=2^{-n}\delta,\qquad \frac1{16}<\delta\le\frac18.
\]
The bounds in \eqref{mag:magnetic_core} are uniform on
$[1/16,1/8]$, so we can take the same constant in \eqref{mag:fusion}
throughout this interval. Since $A(h)$ is independent of $\delta$,
\[
 \|F_n(h)-A(h)\|\le C_R2^{-n}
 =C_R\varepsilon/\delta\le16C_R\varepsilon .
\]
For a disk $D_1=B_r(z)$ we identify its radial space with
$\mathcal H$ by $x\mapsto(x-z)/r$. If $\varepsilon/r=2^{-n}\delta$,
the angular pair and its limit in the field $h$ on $D_1$ become
\[
 v_\varepsilon
 =[\mathcal S_\varepsilon(z)e^{hX_{D_1}}]_{{\rm rad},D_1}
 =r^{-2}F_n(hr^{15/8}),\qquad
 v=r^{-2}A(hr^{15/8}).
\]
We denote the limiting insertion by $T_h(z)$. For $|h|r^{15/8}\le R$,
\[
 \|v_\varepsilon-v\|_{D_1}\le C_R r^{-2}(\varepsilon/r),
 \qquad 0<\varepsilon\le r/8 .
\]

\noindent\emph{Fusion inside spin and stress correlations.}
Let $S=\prod_{j=1}^k\sigma(w_j)$ at distinct points outside the
closures of two separated disks $D_1=B_r(z)$ and $D_2$.
Choose the collars in part~\textup{(iii)} away from the marks.
We first take $f\ge0$ bounded and compactly supported with
$f\equiv h$ on $D_1$. For spin polynomials $v,w$, put
\[
 f_{\rm ext}=f\1_{(D_1\cup D_2)^c},\qquad
 \mathcal B_{f_{\rm ext}}^S(v,w)
 =\langle v\,w\,S\,e^{\Phi(f_{\rm ext})}\rangle_0 .
\]
We use the M\"obius map $m$ from part~\textup{(iii)}.
Around the cylinder images of $w_j$ choose squares $Q_j$ such that
the concentric squares $2Q_j$ of twice the side length are disjoint
and avoid both collars and the image of infinity. Their inverse
images in the plane are
\[
 \widetilde Q_j=\{m^{-1}(e^{s-\log b+i\theta}):(s,\theta)\in 2Q_j\}.
\]
Assume $f\le M_0$ on $D_2$, the collars and the sets $\widetilde Q_j$.
In the cylinder coordinates of part~\textup{(ii)}, the field is
\[
 \varphi(s,\theta)=e^{15t/8}\widetilde f_{\rm ext}(e^{t+i\theta}),
 \qquad t=s-\log b .
\]
The derivatives in the change of coordinates are bounded on the
chosen neighborhoods. Increasing $M_0$ if necessary, we have
$0\le\varphi\le M_0$ on each $2Q_j$. For large $N$ every cell
meeting $Q_j$ lies in $2Q_j$, so $0\le\varphi_N\le M_0$ there.
The factor converting the cylinder spins to the plane spins,
\[
 \prod_{j=1}^k\left(\frac{|m'(w_j)|}{|m(w_j)|}\right)^{1/8},
\]
is bounded on compact separated configurations.

Given the spins outside $\bigcup_jQ_j$ (inducing boundary
configuration $\tau$ on each $\partial Q_j$), the interiors are independent.
For sites $a_N i_j$ approaching the corresponding cylinder marks, comparison
with constant-sign boundary conditions, spin reversal, and
\eqref{sp:lattice_local_calculation} give
\[
 c_{\rm lat}^{-1}a_N^{-1/8}
 \big|\E_{Q_j}^{\tau,\varphi_N}\sigma_{i_j}\big|
 \le c_{\rm lat}^{-1}a_N^{-1/8}\E_{Q_j}^{+,M_0}\sigma_{i_j}\le C_{Q_j,M_0}.
\]
Let $U_{\widetilde f_{\rm ext},N}^S$ be the slab transfer kernel
for the transformed field, weighted by
$c_{\rm lat}^{-k}a_N^{-k/8}\prod_{j=1}^k\sigma_{i_j}$.
Conditional independence and the bound in each $Q_j$ yield
\[
 |U_{\widetilde f_{\rm ext},N}^S(\xi,\eta)|
 \le\Bigl(\prod_{j=1}^k C_{Q_j,M_0}\Bigr)
           U_{\widetilde f_{\rm ext},N}(\xi,\eta).
\]
Part~\textup{(iii)} therefore gives, for any row vectors $v_N,w_N$,
\[
 \frac{|\langle w_N,U_{\widetilde f_{\rm ext},N}^Sv_N\rangle|}
      {Z_{\widetilde f_{\rm ext},N}}
 \le C\|v_N\|_2\|w_N\|_2 .
\]
First take distinct cylinder times for the $k$ marks and finite
sums of spin products for $\widehat v,\widehat w$, with distinct
finite times in each product. Using the approximants of
part~\textup{(ii)}, we pass to the limit with the $k$ additional
marks. Restoring the spin factors gives $\mathcal B_{f_{\rm ext}}^S(v,w)$
in the numerator.

If some times coincide, we first prove the continuum bound for
nearby marks with distinct times inside the same squares. The
constants are uniform there. We then move the marks back using
continuity off the diagonals in
\eqref{model:source_expansion}--\eqref{model:source_majorant}.
By density, for all cap vectors we obtain
\begin{equation}\label{mag:marked_pairing}
 \frac{|\mathcal B_{f_{\rm ext}}^S(v,w)|}{Z(f_{\rm ext})}
 \le C\|v\|_{D_1}\|w\|_{D_2}.
\end{equation}
For general $f_{\rm ext}\ge0$ with the same local bounds, the normalized
form is the limit under truncation, as in part~\textup{(iii)}.

For fusion at a single point we use the second disk without marks.
Its vector is $w_{D_2}(f)=[e^{\Phi(f\1_{D_2})}]_{\rm rad,D_2}$.
Put $g=f\1_{D_2}$ and $G=M_0\1_{D_2}$. Reflection in $\partial D_2$
preserves the order of these profiles, so
$0\le\Theta_{D_2}g\le\Theta_{D_2}G$. By \eqref{ct:radial_structure}
and positivity of the zero-field spin kernels,
\[
 \|w_{D_2}(f)\|_{\rm rad,D_2}^2
 =Z(g+\Theta_{D_2}g)
 \le Z(G+\Theta_{D_2}G)=\|w_{D_2}(G)\|_{\rm rad,D_2}^2<\infty .
\]
Indeed, truncate the reflected profiles at a finite radius in their nonnegative
moment expansions and use \eqref{mag:reflected_source_tails} in unit-disk
coordinates to remove the truncation, as in the construction of
\eqref{mag:source_cap_analyticity}. The upper bound depends only on $M_0$ and
the radius of $D_2$. On compact separated configurations the disks and collars
can be chosen with uniformly positive radii and gaps by a finite cover.

For $f$ bounded and compactly supported, the three source series
for $f\1_{D_1}$, $f\1_{D_2}$ and $f_{\rm ext}$ converge absolutely.
Multiplying them at fixed $\varepsilon$ gives
\[
 \langle\mathcal S_\varepsilon(z)S\rangle_f
 =\frac{\mathcal B_{f_{\rm ext}}^S(v_\varepsilon,w_{D_2}(f))}{Z(f)} .
\]
For $f\equiv h$ on $D_1$ and $\varepsilon/r=2^{-n}\delta$
with $1/16<\delta\le1/8$, the distance from $v_\varepsilon$ to its
limit is $r^{-2}\|F_n(hr^{15/8})-A(hr^{15/8})\|$.
Applying \eqref{mag:marked_pairing} to the difference and using
$Z(f_{\rm ext})\le Z(f)$ gives
\[
 \left|\langle(\mathcal S_\varepsilon(z)-T_h(z))S\rangle_f\right|
 \le C\,\frac{Z(f_{\rm ext})}{Z(f)}\,
 r^{-2}\|F_n(hr^{15/8})-A(hr^{15/8})\|\,\|w_{D_2}(f)\|_{\rm rad,D_2}.
\]
Using \eqref{mag:fusion} and the bound on $w_{D_2}(f)$ yields
\begin{equation}\label{mag:magnetic_fusion_error}
 \left|\left\langle
   (\mathcal S_\varepsilon(z)-T_h(z))\prod_{j=1}^k\sigma(w_j)
    \right\rangle_f\right|\le C\varepsilon
\end{equation}
uniformly for compact separated configurations with the preceding
local bounds and $f\equiv h$ on a fixed disk about $z$.
The constant is independent of $f$ outside the disks, the collars
and $\bigcup_j\widetilde Q_j$.

For a second stress insertion at $z'$, take $D_2=B_{r'}(z')$
with $f\equiv h'\ge0$ on $D_2$. Let $w_\delta,w$ be its pair and
limit vectors. In the original coordinates the pairing is bilinear,
so the two angular weights in \eqref{ct:angular} have product
$e^{-2i\phi}e^{-2i\theta}$. Comparing the pairs one at a time, we obtain
\[
 \mathcal B_{f_{\rm ext}}(v_\varepsilon,w_\delta)
        -\mathcal B_{f_{\rm ext}}(v,w)
 =\mathcal B_{f_{\rm ext}}(v_\varepsilon-v,w_\delta)
   +\mathcal B_{f_{\rm ext}}(v,w_\delta-w).
\]
Divide by $Z(f)$ and apply \eqref{mag:normalized_pairing} to both terms
on the right, using $Z(f_{\rm ext})\le Z(f)$. By \eqref{mag:fusion} on
each disk, we obtain
\[
 \begin{aligned}
 &\left|\langle\mathcal S_\varepsilon(z)\mathcal S_\delta(z')\rangle_f
            -\langle T_h(z)T_{h'}(z')\rangle_f\right|\\
 &\qquad\le C\bigl(\|v_\varepsilon-v\|\,\|w_\delta\|
               +\|v\|\,\|w_\delta-w\|\bigr)
  \le C(\varepsilon+\delta).
 \end{aligned}
\]

To remove the compact support and global bound on $f$, we use
\eqref{proof:field_truncation}, keeping the disks, collars and marked
squares fixed. For large truncation radii the field on the disks
is unchanged. Both fusion bounds are independent of the truncation.

At fixed positive separations, \eqref{model:spin_exhaustion} gives
convergence of the spin products. Pinning disjoint small squares
about their marks to $+1$ bounds the products uniformly in the angles
by \eqref{sp:lattice_local_calculation}. Thus dominated convergence
applies to each angular integral. For the two-pair limit, comparing
two approximations before removing the truncation and then passing
to the limit gives
\[
 \begin{aligned}
 &\big|\langle\mathcal S_\varepsilon(z)\mathcal S_\delta(z')\rangle_f
 -\langle\mathcal S_{\varepsilon'}(z)\mathcal S_{\delta'}(z')\rangle_f\big|\\
 &\qquad\le C(\varepsilon+\delta+\varepsilon'+\delta').
 \end{aligned}
\]
The same argument with $S$ gives $C(\varepsilon+\varepsilon')$.
These Cauchy estimates prove existence of both limits and preserve
the error bounds in the full law. In particular, taking
$f=h\1_{\R^2}$ proves \eqref{mag:stress_spin_limit} and
\eqref{mag:stress_pair_limit}.

For correlations in the homogeneous field, we rotate the arguments
and substitute $\phi=\theta+\alpha$ in \eqref{ct:angular}.
By rotation invariance of the spin correlations the only change is
\[
 e^{-2i\phi}\dd\phi=e^{-2i\alpha}e^{-2i\theta}\dd\theta .
\]
Each angular average therefore contributes $e^{-2i\alpha}$.
Passing to the limits gives \eqref{mag:stress_spin_rotation} and
\eqref{mag:stress_pair_rotation}. For one insertion, translation
invariance and the rotation with $\alpha=\pi/2$ give
\[
 \langle T_h(z)\rangle_{h\1_{\R^2}}
 =\langle T_h(iz)\rangle_{h\1_{\R^2}}
 =-\langle T_h(z)\rangle_{h\1_{\R^2}},
 \qquad \langle T_h(z)\rangle_{h\1_{\R^2}}=0 .
\]

On each compact subset of $\C\setminus\{0\}$ the same pinned-square
bounds apply uniformly at fixed sufficiently small separations.
The approximating correlations are measurable by truncation.
The uniform errors $O(\varepsilon)$ and $O(\varepsilon+\delta)$
therefore imply local boundedness and measurability of both limits,
which proves \eqref{mag:local_integrability}.

\noindent\textbf{(v) The magnetic Ward identities.}
Fix a smooth compactly supported field $f\ge0$ equal to $h>0$
near $z$. The critical Ward identity \eqref{ct:source_ward} requires
the field to vanish near $z$. We first remove the field in a small
disk, then take the radius to zero on both sides of that identity.
We repeat the argument with marked spins before passing to the
homogeneous field.

Choose a radial cutoff $\chi\in C_c^\infty(\C)$ with
\begin{equation}\label{mag:source_hole}
 \begin{gathered}
 0\le\chi\le1,\qquad \chi=1\text{ on }B_{1/2},\quad
 \chi=0\text{ on }B_1^c,\\
 \chi_r(v)=\chi((v-z)/r),\qquad
 f_r=f(1-\chi_r),\qquad
 \|\nabla\chi_r\|_\infty\le C/r.
 \end{gathered}
\end{equation}

For smooth compactly supported $g\ge0$, we first check that
$\mu_g(v)=\langle\sigma(v)\rangle_g$ is smooth. Translation covariance
gives
\[
 Z(g)\mu_g(v+u)=Z(g(\cdot+u))\mu_{g(\cdot+u)}(v),
 \qquad Z(g(\cdot+u))=Z(g)>0 .
\]
In the series \eqref{model:source_expansion} on the right,
differentiation in $u$ acts only on the translated profiles.
For $u$ in a compact set, derivatives of any fixed order $k$ are
bounded by the same pairing series with a larger profile bound
and an extra factor $O((1+n)^k)$ at order $n$.
This series still converges by \eqref{model:source_majorant}.

For the double pole at $z$, the constant $g(z)\mu_g(z)$ integrates
to zero on each circle. The difference
$g(v)\mu_g(v)-g(z)\mu_g(z)=O(|v-z|)$ is locally integrable against
$(z-v)^{-2}$. We can therefore define
\begin{equation}\label{mag:Wardfunctional}
 W_g(z)=-\frac{15}{16}\operatorname{pv}\!\int
       \frac{g(v)\mu_g(v)}{(z-v)^2}\,\dd^2v
       -\int\frac{\partial_v g(v)\mu_g(v)}{z-v}\,\dd^2v ,
\end{equation}
where the principal value uses the domains $\C\setminus B_\delta(z)$ as
$\delta\downarrow0$.
Since $f_r=0$ on $B_{r/2}(z)$, \eqref{ct:source_ward} gives
\[
 \langle T(z)\rangle_{f_r}=W_{f_r}(z)\qquad(\text{small }r>0).
\]
It remains to show that
\[
 \langle T(z)\rangle_{f_r}\longrightarrow\langle T_h(z)\rangle_f,\qquad
 W_{f_r}(z)\longrightarrow W_f(z)\qquad(r\downarrow0).
\]

\noindent\emph{Limit of $\langle T(z)\rangle_{f_r}$.}
Choose $0<r_1\le1$ with $f\equiv h$ on $B_{r_1}(z)$ and take
$0<r<r_1/2$. We compare the two stress vectors on the fixed
circle $\partial B_{r_1}(z)$. The field changes in the inner disk
$B_{r/2}(z)$ and in the adjacent annulus. Beyond radius $r$ both
vectors propagate through the same field.

In $B_{r/2}(z)$ the fields are $h$ and $0$, respectively.
After rescaling to unit radius, \eqref{mag:stress_cap_limit} at $n=0$
gives
\begin{equation}\label{mag:hole}
 \|A(h(r/2)^{15/8})-T\|\le C_h r^{15/8},\qquad A(0)=T.
\end{equation}
On $r/2<|v-z|<r$, set $v=z+rw$. Let
$\widetilde U_f,\widetilde U_{f_r}$ be the operators on
$1/2<|w|<1$ with amplitude $hr^{15/8}$ and profiles $1$ and
$1-\chi(w)$, respectively. Comparing each operator with $2^{-H_0}$
in \eqref{mag:source_operator_bounds}, we obtain
\[
 \|\widetilde U_f\|\le C_h,\qquad
 \|\widetilde U_f-\widetilde U_{f_r}\|\le C_h r^{15/8}.
\]
To estimate the common operator $\mathcal U$ on
$r<|v-z|<r_1$, write $r_1/r=2^m b$ with $m\ge0$ an integer and
$2\le b<4$. The outer $m$ dyadic annuli contribute at most
$C_{h,r_1}4^{-m}$ on $\ker(P_0-2)$ by \eqref{mag:productbound}.
On $r<|v-z|<br$ the rescaled field is $h(br)^{15/8}$. Applying
\eqref{mag:source_operator_bounds} with ratio $b$, we find
\[
 \|\mathcal U|_{\ker(P_0-2)}\|
 \le C_{h,r_1}4^{-m}\bigl(b^{-2}+C_{h,r_1}(br)^{15/8}\bigr)
 \le C'_{h,r_1}(r/r_1)^2.
\]
Applying \eqref{mag:annular_source_scaling} successively from radius $r/2$ to
$r_1$ and passing to the angular limit via \eqref{mag:fusion}, we express the
unnormalized stress vectors on $\partial B_{r_1}(z)$ as
\[
 \begin{aligned}
 \Psi^{\rm out}(f)&=(r/2)^{-2}\mathcal U\widetilde U_f A(h(r/2)^{15/8}),\\
  \Psi^{\rm out}(f_r)&=(r/2)^{-2}\mathcal U\widetilde U_{f_r}T.
 \end{aligned}
\]
Inserting $(r/2)^{-2}\mathcal U\widetilde U_f T$ between the two
vectors separates the changes in the disk and the annulus. Thus
\[
 \Psi^{\rm out}(f)-\Psi^{\rm out}(f_r)
 =(r/2)^{-2}\mathcal U
    \bigl[\widetilde U_f\{A(h(r/2)^{15/8})-T\}
             +(\widetilde U_f-\widetilde U_{f_r})T\bigr].
\]
The fields are radial on $B_{r_1}(z)$, so both terms in brackets lie
in $\ker(P_0-2)$. The contraction for $\mathcal U$ cancels the
singular factor $(r/2)^{-2}$. By \eqref{mag:hole} and the estimates
for the two annular operators,
\[
 \|\Psi^{\rm out}(f)-\Psi^{\rm out}(f_r)\|
 \le C_{h,r_1}(r/2)^{-2}(r/r_1)^2r^{15/8}
 =\frac{4C_{h,r_1}}{r_1^2}\,r^{15/8}.
\]

To compare the normalizations, put $f_{r,t}=f_r+t(f-f_r)$, $0\le t\le1$. Since
$f-f_r=f\chi_r\ge0$, applying the first identity in
\eqref{sp:integrated_source_derivatives} with test $f\chi_r$ along this
interpolation gives
\[
 0\le\langle\Phi(f\chi_r)\rangle_{f_{r,t}}
 \le\langle\Phi(f\chi_r)\rangle_f
 \le\pi r^2\|f\|_\infty\sup_{B_{r_1}(z)}\mu_f.
\]
The supremum is finite by continuity, and integrating
$\frac{\dd}{\dd t}\log Z(f_{r,t})=\langle\Phi(f\chi_r)\rangle_{f_{r,t}}$
from $0$ to $1$ yields
\begin{equation}\label{mag:hole_partition}
 0\le\log\frac{Z(f)}{Z(f_r)}
 =\int_0^1\!\int f(v)\chi_r(v)
             \mu_{f_{r,t}}(v)\,\dd^2v\,\dd t
 \le Cr^2.
\end{equation}
To evaluate both vectors against the same exterior insertion,
choose a second disk disjoint from $B_{r_1}(z)$ and with closure
outside $\operatorname{supp}f$. Its vector is $1$ for both fields.
For $f_{\rm out}=f\1_{B_{r_1}(z)^c}$, GKS gives
$Z(f)\ge Z(f_r)\ge Z(f_{\rm out})$. Subtracting the pairings at
the common denominator $Z(f)$, we obtain
\[
 \begin{aligned}
 \langle T(z)\rangle_{f_r}-\langle T_h(z)\rangle_f
 &=\frac{\mathcal B_{f_{\rm out}}
              (\Psi^{\rm out}(f_r)-\Psi^{\rm out}(f),1)}{Z(f)}\\
 &\quad+\left(1-\frac{Z(f_r)}{Z(f)}\right)\langle T(z)\rangle_{f_r}.
 \end{aligned}
\]
The mean in the second term is uniformly bounded. Indeed, by
\eqref{mag:normalized_pairing} and the norm estimate on
$\partial B_{r_1}(z)$,
\[
 |\langle T(z)\rangle_{f_r}|
 \le C\frac{Z(f_{\rm out})}{Z(f_r)}\,\|\Psi^{\rm out}(f_r)\|
 \le C\bigl(\|\Psi^{\rm out}(f)\|+C_{h,r_1}r^{15/8}\bigr).
\]
Here $\Psi^{\rm out}(f)=r_1^{-2}A(hr_1^{15/8})$ is independent of $r$.
By \eqref{mag:hole_partition},
\[
 0\le1-\frac{Z(f_r)}{Z(f)}\le\log\frac{Z(f)}{Z(f_r)}\le Cr^2 .
\]
Applying \eqref{mag:normalized_pairing} to the vector difference in
the first term bounds it by $C_f r^{15/8}$. Adding the two bounds,
we obtain
\begin{equation}\label{mag:stress_hole_limit}
 |\langle T(z)\rangle_{f_r}-\langle T_h(z)\rangle_f|
 \le C_f(r^{15/8}+r^2).
\end{equation}
For additional separated spins, choose both disks away from their
marks and use \eqref{mag:marked_pairing} in place of
\eqref{mag:normalized_pairing}. The constants are uniform on compact
separated sets of marks. Hence integrating against smooth tests with
pairwise disjoint supports away from the disks preserves the
$O(r^{15/8})$ error.

\noindent\emph{Limit of the Ward integrals.}
In $W_{f_r}$ replace only $\mu_{f_r}$ by $\mu_f$ and denote
the resulting integral by $\widetilde W_{f_r}$. Then
\[
 W_{f_r}(z)-W_f(z)
 =\bigl[W_{f_r}(z)-\widetilde W_{f_r}(z)\bigr]
  +\bigl[\widetilde W_{f_r}(z)-W_f(z)\bigr]
 =:\mathrm{I}_r+\mathrm{II}_r.
\]
For $\mathrm I_r$ we use \eqref{sp:local_source_average} with the
two fields $f,f_r$. Their difference is $h\chi_r$, supported in
$\overline B_r(z)$. If $|v-z|\le2r$, the integration disk lies
in $B_{3r}(v)$. Otherwise $|v-u|\ge|v-z|/2$ throughout $B_r(z)$.
Thus
\begin{equation}\label{mag:holeresponse}
 \begin{aligned}
 |\mu_f(v)-\mu_{f_r}(v)|
  &\le h\int_{B_r(z)}|v-u|^{-1/4}\,\dd^2u\\
  &\le\begin{cases}
  Cr^{7/4},&|v-z|\le2r,\\
  Cr^2|v-z|^{-1/4},&|v-z|>2r.
 \end{cases}
 \end{aligned}
\end{equation}
Take $R_0\ge1$ such that $\operatorname{supp} f\subset B_{R_0}(z)$.
Since $f_r$ vanishes for $s=|v-z|<r/2$, we can split the double-pole
integral at $s=2r$ and use the two bounds in \eqref{mag:holeresponse},
\[
 \int\frac{f_r(v)|\mu_{f_r}(v)-\mu_f(v)|}{|z-v|^2}\,\dd^2v
 \le Cr^{7/4}\int_{r/2}^{2r}s^{-1}\,\dd s
       +C_f r^2\int_{2r}^{R_0}s^{-5/4}\,\dd s
 \le C_f r^{7/4}.
\]
In the simple-pole term, because $\partial_v f=0$ on $B_r(z)$,
\[
 \partial_v f_r=(1-\chi_r)\partial_v f-f\partial_v\chi_r
 =\partial_v f-f\partial_v\chi_r.
\]
On $\operatorname{supp}\partial_v f$ we have $|v-z|\ge r_1$, so for $2r<r_1$
the second case of \eqref{mag:holeresponse} implies
\[
 \int\frac{|\partial_v f(v)|}{|z-v|}|\mu_{f_r}(v)-\mu_f(v)|\,\dd^2v
 \le C_{f,r_1}r^2.
\]
Since $\operatorname{supp}(\partial_v\chi_r)\subset\{r/2\le|v-z|\le r\}$
and $|\partial_v\chi_r|\le C/r$ there, the first case of \eqref{mag:holeresponse}
bounds
\[
 \int\frac{|f(v)\partial_v\chi_r(v)|}{|z-v|}
      |\mu_{f_r}(v)-\mu_f(v)|\,\dd^2v
 \le C_f r^{7/4}\frac1r\int_{r/2}^{r}\dd s
 \le C_f r^{7/4}.
\]
Combining the two simple-pole bounds with the double-pole estimate shows that
$|\mathrm{I}_r|\le C_f r^{7/4}$.

In $\mathrm{II}_r$, $f\equiv h$ on $B_r(z)$, so
\[
 \mathrm{II}_r=\widetilde W_{f_r}(z)-W_f(z)
 =\frac{15h}{16}\operatorname{pv}\!\int
       \frac{\chi_r(v)\mu_f(v)}{(z-v)^2}\,\dd^2v
 +h\int\frac{\partial_v\chi_r(v)\mu_f(v)}{z-v}\,\dd^2v .
\]
Write $v=z+se^{i\theta}$. Radiality implies
$\partial_v\chi_r(v)=\tfrac12e^{-i\theta}\partial_s\chi_r(z+se^{i\theta})$,
so both kernels carry the angular factor $e^{-2i\theta}$. Since
\[
 \mu_f(z+u)=\mu_f(z)+\nabla\mu_f(z)\cdot u+O(|u|^2),\qquad
 \int_0^{2\pi}e^{-2i\theta}(1,\cos\theta,\sin\theta)\,\dd\theta=(0,0,0),
\]
the constant and linear terms integrate to zero on each circle $|v-z|=s$. Using
$|\chi_r|\le1$ on $B_r(z)$ and $|\partial_v\chi_r|\le C/r$ on $\{r/2\le|v-z|\le r\}$,
the double and simple poles contribute, respectively, at most
\[
 C_f\int_0^r s^{-2}s^2s\,\dd s\le C_f r^2,\qquad
 \frac{C_f}{r}\int_{r/2}^r s^{-1}s^2s\,\dd s\le C_f r^2 .
\]
Adding the estimates for $\mathrm{I}_r$ and $\mathrm{II}_r$, we find
\[
 |W_{f_r}(z)-W_f(z)|\le C_f(r^{7/4}+r^2).
\]
We can now let $r\downarrow0$ in $\langle T(z)\rangle_{f_r}=W_{f_r}(z)$.
By \eqref{mag:stress_hole_limit} the result is
\begin{equation}\label{mag:filled_ward_functional}
 \langle T_h(z)\rangle_f=W_f(z).
\end{equation}

\noindent\emph{Ward identity with marked spins.}
To differentiate a Ward identity in the presence of other spins, we
need the analogue of \eqref{mag:filled_ward_functional} with these
spins inserted. We first test in the marked variables. For distinct
$w_j\ne z$ choose real $\psi_j\in C_c^\infty(\C)$ supported in
pairwise disjoint neighborhoods of $w_j$ away from $z$. Set
\[
 S=\prod_{j=1}^m\sigma(w_j),\qquad P=\prod_{j=1}^m\Phi(\psi_j),\qquad
 g=f_r+\sum_{j=1}^m t_j\psi_j .
\]
Take $0<r_1\le1$ with $f=h$ on $\overline B_{r_1}(z)$ and this
disk disjoint from the test supports. For $0<r<r_1/2$, $g$ vanishes on $B_{r/2}(z)$ for all real $t_j$.

The product $P$ tests $S$ against $\prod_j\psi_j(w_j)$.
To insert $P$ without differentiating the normalizing factor, we
multiply \eqref{ct:source_ward} for the real field $g$ by $Z(g)$
and take the coefficient of $t_1\cdots t_m$.
For $|t_j|\le1$, put $u=|f_r|+\sum_j|\psi_j|$.
On $\operatorname{supp}u$ the distance from $z$ is at least $r/2$.
By \eqref{ct:spin_ward_sum} the absolute stress series is bounded by
\[
 \frac{1}{16(r/2)^2}
 \sum_{n\ge0}\frac{n^2}{n!}\E[\Phi(u)^n]
 =\left.\frac{(\lambda\partial_\lambda)^2 Z(\lambda u)}{4r^2}
   \right|_{\lambda=1}<\infty .
\]
We may therefore extract the coefficient term by term. On the
left, each test occurs once in the exponential expansion, so
\[
 [t_1\cdots t_m]\bigl(Z(g)\langle T(z)\rangle_g\bigr)
 =Z(f_r)\langle T(z)P\rangle_{f_r}.
\]

On the right, \eqref{model:source_majorant} with the majorant $u$
bounds the series for $Z(g)\mu_g(v)$ uniformly on $\operatorname{supp}u$,
where $|z-v|\ge r/2$. The terms with all $m$ factors from the exponential use
\[
 [t_1\cdots t_m]\bigl(Z(g)\mu_g(v)\bigr)
 =Z(f_r)\langle\sigma(v)P\rangle_{f_r}
\]
and leave $f_r$ and $\partial_v f_r$ in the two integrals.
If $t_j$ instead comes from $g(v)$ or $\partial_v g(v)$, only the
other $m-1$ tests come from the exponential. Writing $w=w_j$ for
the integration variable in this term, the factor multiplying the
spin correlation is
\[
 -\frac{15\psi_j(w)}{16(z-w)^2}-\frac{\partial_w\psi_j(w)}{z-w}
 =\frac{\psi_j(w)}{16(z-w)^2}
   -\partial_w\!\left(\frac{\psi_j(w)}{z-w}\right).
\]
When paired with $\langle S\rangle_{f_r}$, the last derivative
acts by \eqref{ward:distribution_derivative} as
$(z-w_j)^{-1}\partial_{w_j}$ on the correlation. After division by
$Z(f_r)$ we obtain, as distributions in the marked variables,
\begin{align}
 \langle T(z)S\rangle_{f_r}
 ={}&\sum_{j=1}^m\left\{\frac1{16(z-w_j)^2}
        +\frac1{z-w_j}\partial_{w_j}\right\}\langle S\rangle_{f_r}
 \label{ct:spectator_ward}\\
 &-\frac{15}{16}\int
       \frac{f_r(v)\langle\sigma(v)S\rangle_{f_r}}{(z-v)^2}\,\dd^2v
   -\int\frac{\langle\sigma(v)S\rangle_{f_r}}{z-v}
                                     \partial_v f_r(v)\,\dd^2v .
 \nonumber
\end{align}

To let $r\downarrow0$ in the two integrals, we need the analogue
of \eqref{mag:holeresponse} with $P$ inserted. Along the interpolation
$f_{r,t}$ in \eqref{mag:hole_partition} we have $f-f_r=h\chi_r$, so
\[
 \frac{\dd}{\dd t}\langle\sigma(v)P\rangle_{f_{r,t}}
 =\int_{B_r(z)}h\chi_r(u)
       \Cov_{f_{r,t}}\bigl(\sigma(v)P,\sigma(u)\bigr)\,\dd^2u.
\]
In the majorant \eqref{sp:continuum_pairing}, pairing $u$ with $v$
contributes $|u-v|^{-1/4}$. Otherwise each of these marks pairs
with a variable integrated against a bounded profile. Summing as in
\eqref{model:source_majorant} and using $Z(f_{r,t})\ge1$ gives
\[
 |\langle\sigma(v)P\sigma(u)\rangle_{f_{r,t}}|
  \le C_P(1+|u-v|^{-1/4}),\qquad
  |\langle\sigma(v)P\rangle_{f_{r,t}}\langle\sigma(u)\rangle_{f_{r,t}}|
  \le C_P ,
\]
and integrating in $t\in[0,1]$ implies
\[
 |\langle\sigma(v)P\rangle_f
      -\langle\sigma(v)P\rangle_{f_r}|
 \le C_P\int_{B_r(z)}(|v-u|^{-1/4}+1)\,\dd^2u.
\]
In $\mathrm{I}_r$ and $\mathrm{II}_r$, replace $\mu_g(v)$ by
$\langle\sigma(v)P\rangle_g$ for $g=f_r,f$. Write $\mathrm{I}_r(P)$
and $\mathrm{II}_r(P)$ for the resulting differences.
As in \eqref{mag:holeresponse}, with $s=|v-z|$,
\[
 |\langle\sigma(v)P\rangle_f-\langle\sigma(v)P\rangle_{f_r}|
 \le C_P
 \begin{cases}
 r^{7/4},&s\le2r,\\
 r^2(s^{-1/4}+1),&s>2r .
 \end{cases}
\]
For $\mathrm{I}_r(P)$, split the double pole at $s=2r$.
In the simple pole, $\partial_v\chi_r$ is supported on $r/2\le s\le r$
and $\partial_v f$ on $s\ge r_1$. On $2r<s\le R_0$ we have
$1+s^{-1/4}\le (1+R_0^{1/4})s^{-1/4}$. Hence
\[
 \begin{aligned}
 |\mathrm{I}_r(P)|
 &\le C_P\left(r^{7/4}\int_{r/2}^{2r}s^{-1}\,\dd s
            +r^2\int_{2r}^{R_0}s^{-5/4}\,\dd s\right)\\
 &\quad+C_P\left(\frac{r^{7/4}}r\int_{r/2}^r\dd s+r^2\right)
 \le C_P r^{7/4}.
 \end{aligned}
\]
For $\mathrm{II}_r(P)$, translate $f$ and all $\psi_j$ together.
Differentiating the translated tests and field in \eqref{model:source_expansion}
as for $\mu_f$ gives smoothness near $z$. The constant and linear Taylor
terms vanish under the angular integral, so
\[
 \left|\int_0^{2\pi}e^{-2i\theta}
    \langle\sigma(z+se^{i\theta})P\rangle_f\,\dd\theta\right|
 \le C_Ps^2.
\]
Substitution in the two integrals defining $\mathrm{II}_r(P)$ yields
\[
 |\mathrm{II}_r(P)|
 \le C_P\left(\int_0^r s\,\dd s+\frac1r\int_{r/2}^r s^2\,\dd s\right)
 \le C_P r^2 .
\]

It remains to pass to the limit in the sum and the left-hand side
of \eqref{ct:spectator_ward}. In the $j$th summand the test at $w_j$
is
\[
 \frac{\psi_j(w_j)}{16(z-w_j)^2}
 -\partial_{w_j}\!\left(\frac{\psi_j(w_j)}{z-w_j}\right),
\]
supported on $|w_j-z|\ge r_1$. Since $\|f_r-f\|_1\le\pi h r^2$,
\eqref{ct:source_L1_convergence} gives convergence of the tested
spin correlation. On the left we use \eqref{mag:stress_hole_limit}
with the marked tests. Together with the estimates for
$\mathrm I_r(P)$ and $\mathrm{II}_r(P)$ this proves, in the sense
of distributions in the marks,
\begin{equation}\label{ct:spectator_ward_filled}
 \begin{aligned}
 \langle T_h(z)S\rangle_f
 ={}&\sum_{j=1}^m\left\{\frac{1}{16(z-w_j)^2}
        +\frac1{z-w_j}\partial_{w_j}\right\}\langle S\rangle_f\\
 &-\frac{15}{16}\operatorname{pv}\int
      \frac{f(v)\langle\sigma(v)S\rangle_f}{(z-v)^2}\,\dd^2v
   -\int\frac{\langle\sigma(v)S\rangle_f\,\partial_v f(v)}{z-v}\,\dd^2v .
 \end{aligned}
\end{equation}

We now apply $\bar\partial_z$ away from the marks in the open set
$\operatorname{int}\{f=h\}$. To justify differentiation, first keep
the tests in the marked variables fixed and let $z$ range over a
compact subset of this open set disjoint from their supports. The
preceding estimates hold uniformly there with a common $r_1>0$.
In particular the principal value in \eqref{ct:spectator_ward_filled}
is the convolution with $\operatorname{pv}(1/z^2)$ after testing in
the marked variables.

The kernels $(z-w_j)^{-1}$ and $(z-w_j)^{-2}$ in the sum are holomorphic
in $z$ on this set. So is the simple-pole integral, since
$\partial_v f$ vanishes in a neighborhood of the set. For the double
pole we differentiate $\partial(1/z)=-\operatorname{pv}(1/z^2)$
and use the Cauchy kernel identity. Thus
\[
 \bar\partial(1/z)=\pi\delta_0,\qquad
 \bar\partial\,\operatorname{pv}(1/z^2)=-\pi\partial\delta_0 .
\]
Convolving the second identity with $f\langle\sigma(\cdot)S\rangle_f$
after testing in the marks gives
\[
 \bar\partial_z\!\left(-\frac{15}{16}\operatorname{pv}\int
   \frac{f(v)\langle\sigma(v)S\rangle_f}{(z-v)^2}\,\dd^2v\right)
 =\frac{15\pi}{16}\partial_z\bigl(f(z)\langle\sigma(z)S\rangle_f\bigr).
\]
Since $f\equiv h$ near $z$, we obtain
\begin{equation}\label{mag:local_magnetic_ward}
 \bar\partial_z\langle T_h(z)S\rangle_f
 =\frac{15\pi h}{16}\,
             \partial_z\langle\sigma(z)S\rangle_f,
 \qquad z\in\operatorname{int}\{f=h\}\setminus\{w_1,\ldots,w_m\}.
\end{equation}
Fix $\varphi\in C_c^\infty(\operatorname{int}\{f=h\})$ with support disjoint
from the marks, and choose disjoint compact neighborhoods of the marks avoiding
$\operatorname{supp}\varphi$. Testing \eqref{mag:local_magnetic_ward} in $z$
moves both derivatives onto $\varphi$ and cancels the two minus signs, so the
identity in the marked variables reads
\[
 \int\langle T_h(z)S\rangle_f\,\bar\partial\varphi(z)\,\dd^2z
 =\frac{15\pi h}{16}\int\langle\sigma(z)S\rangle_f\,\partial\varphi(z)\,\dd^2z .
\]
On these compact separated sets, \eqref{model:source_expansion}
gives continuity of the spin correlations and, for sufficiently small
fixed $\varepsilon$, of $\langle\mathcal S_\varepsilon(z)S\rangle_f$.
By \eqref{mag:magnetic_fusion_error} these angular averages converge
uniformly to $\langle T_h(z)S\rangle_f$. Thus both integrals are
continuous in the marks. Taking each $\psi_j$ to approximate
$\delta_{w_j}$ proves \eqref{mag:local_magnetic_ward} distributionally
in $z$ for every fixed tuple of distinct marks.

\noindent\emph{Passage to the homogeneous field.}
Choose smooth compactly supported profiles $0\le f^{(N)}\uparrow h$
with $f^{(N)}\equiv h$ on $B_N$. For fixed distinct marks
$w_1,\ldots,w_m$ take
$\varphi\in C_c^\infty(\C\setminus\{w_1,\ldots,w_m\})$.
We pass to the limit in the two tested integrals separately.

For the stress integral, choose $\rho>0$ such that
$4\rho<\min_j\operatorname{dist}(\operatorname{supp}\varphi,w_j)$
(any $\rho>0$ if $m=0$). Around $z$ take $D_0(z)=B_\rho(z)$ and
around $w_j$ take disjoint disks $D_j$ of radius less than $\rho$.
For large $N$, $\operatorname{supp}\varphi\subset B_{N-\rho}$, so
$f^{(N)}\equiv h$ on $D_0(z)$ for every $z\in\operatorname{supp}\varphi$.

Fix $0<\varepsilon\le\rho/8$. The two squares of side $\varepsilon/4$
centered at $z$ and $z+\varepsilon e^{i\phi}$ are disjoint and lie
in $D_0(z)$, since
\[
 2\frac{\sqrt2\,\varepsilon}{8}<\varepsilon,\qquad
 \varepsilon+\frac{\sqrt2\,\varepsilon}{8}<\rho.
\]
Choose a square about each $w_j$ inside $D_j$. At fixed lattice mesh, pinning
the boundaries to $+1$ bounds the spin product by the product of the pinned
means (via GKS and conditional independence), and after normalization each
factor is bounded by \eqref{sp:lattice_local_calculation}, uniformly in
$N$, $\phi$, and $z\in\operatorname{supp}\varphi$. Passing to the
continuum at fixed $N$ yields
\[
 0\le\langle\sigma(z)\sigma(z+\varepsilon e^{i\phi})S\rangle_{f^{(N)}}
 \le C_{\varepsilon,S,\rho,h}.
\]
As $N\to\infty$, \eqref{model:spin_exhaustion} applies to this fixed set of
distinct spins, so dominated convergence at fixed $\varepsilon$ gives
\[
 \int\bar\partial\varphi(z)\langle\mathcal S_\varepsilon(z)S\rangle_{f^{(N)}}\,\dd^2z
 \longrightarrow
 \int\bar\partial\varphi(z)\langle\mathcal S_\varepsilon(z)S\rangle_{h\1_{\R^2}}\,\dd^2z.
\]
Combining this with \eqref{mag:magnetic_fusion_error} under both $f^{(N)}$ and
$h\1_{\R^2}$ yields
\[
 \limsup_{N\to\infty}\left|\int\bar\partial\varphi(z)
   \bigl[\langle T_h(z)S\rangle_{f^{(N)}}-\langle T_h(z)S\rangle_{h\1_{\R^2}}\bigr]
      \,\dd^2z\right|\le 2C\|\bar\partial\varphi\|_1\varepsilon .
\]
Letting $\varepsilon\downarrow0$ proves convergence of the stress integral.

For the spin integral, the inequalities $h\1_{B_N}\le f^{(N)}\le h\1_{\R^2}$
and \eqref{model:spin_exhaustion} give pointwise convergence, while pinning one
square inside each of $D_0(z),D_1,\ldots,D_m$ gives, by
\eqref{sp:lattice_local_calculation},
\[
 0\le\langle\sigma(z)S\rangle_{f^{(N)}}\le C_{S,\rho,h},
 \qquad z\in\operatorname{supp}\varphi ,
\]
independently of $z$ by translation of the first square. Dominated convergence
against $\partial\varphi$ establishes \eqref{mag:local_magnetic_ward}
distributionally in the homogeneous field.

By \eqref{model:source_kernels}, translation invariance and
\eqref{model:homogeneous_mean_scaling},
\[
 \langle\sigma(z)\sigma(0)\rangle_{h\1_{\R^2}}
 =C_{h\1_{\R^2}}(z,0)+B^2 h^{2/15}.
\]
The last term is constant in $z$. Thus \eqref{mag:local_magnetic_ward}
with $S=\sigma(0)$ proves \eqref{mag:wardspin},
\[
 \bar\partial\langle T_h(z)\sigma(0)\rangle_{h\1_{\R^2}}
 =\frac{15\pi h}{16}\partial C_{h\1_{\R^2}}(z,0),
 \qquad z\ne0.
\]
For \eqref{mag:wardstress}, fix
$\varphi\in C_c^\infty(\C\setminus\{0\})$ and take $\varepsilon$
smaller than half the distance from its support to $0$. Testing
\eqref{mag:local_magnetic_ward} with $S=\sigma(0)\sigma(\varepsilon e^{i\theta})$
and averaging in $\theta$ as in \eqref{ct:angular}, we obtain
\[
 \begin{aligned}
 &\int\langle T_h(z)\mathcal S_\varepsilon(0)\rangle_{h\1_{\R^2}}\,
              \bar\partial\varphi(z)\,\dd^2z\\
 &\qquad=\frac{15\pi h}{16}
 \int\langle\sigma(z)\mathcal S_\varepsilon(0)\rangle_{h\1_{\R^2}}\,
              \partial\varphi(z)\,\dd^2z .
 \end{aligned}
\]
For fixed $\varepsilon$ the marks are separated uniformly in
$\theta$, so the bounds in part~\textup{(iv)} justify the averaging.
Uniformly on $\operatorname{supp}\varphi$ as $\varepsilon\downarrow0$,
\[
 \langle T_h(z)\mathcal S_\varepsilon(0)\rangle_{h\1_{\R^2}}
 \longrightarrow\langle T_h(z)T_h(0)\rangle_{h\1_{\R^2}},\qquad
 \langle\sigma(z)\mathcal S_\varepsilon(0)\rangle_{h\1_{\R^2}}
 \longrightarrow\langle\sigma(z)T_h(0)\rangle_{h\1_{\R^2}}.
\]
For the first limit we let the separation at $z$ go to zero in
the two-pair estimate of part~\textup{(iv)}, leaving an error
$O(\varepsilon)$ at the origin. The second limit follows from
\eqref{mag:magnetic_fusion_error} with one marked spin. Passing to
the limit in the tested identity proves \eqref{mag:wardstress},
\[
 \bar\partial\langle T_h(z)T_h(0)\rangle_{h\1_{\R^2}}
 =\frac{15\pi h}{16}\,\partial\langle\sigma(z)T_h(0)\rangle_{h\1_{\R^2}},
 \qquad z\ne0.
\]

\noindent\textbf{(vi) The endpoint estimates.}
We prove the large-separation bound \eqref{mag:stressmass} from
exponential decay in the reflection Hilbert space. At short distances
we use scaling to reduce \eqref{mag:UVlimit} to a zero-field limit
at unit separation.

\noindent\emph{Large distances.}
Fix $h>0$. We first transfer the decay of the spin covariance to
bounded Lipschitz functions of finitely many smeared spins. This
will give a spectral gap in the Osterwalder--Schrader space. To use
it for the point spin and the stress, we will compare the norm in
that space with the radial norm on a disk.

For nonnegative smooth tests, the variables $\Phi(f_i)$ are
associated in the homogeneous field. Indeed, for bounded continuous
increasing functions of these variables, the lattice FKG inequality
passes first to a disk field by \eqref{sm:disk_test_limit} applied
jointly to the tests, and then to the homogeneous field by
\eqref{sm:homogeneous_joint_law}. Joint convergence in the first
step follows by applying the one-test limit to all linear combinations.

Let $X=(X_1,\ldots,X_n)$ and $Y=(Y_1,\ldots,Y_k)$ be jointly
associated square-integrable variables. For real functions $F,G$
with coordinatewise Lipschitz constants $a_i,b_j$, we claim that
\begin{equation}\label{mag:association}
 |\Cov_{h\1_{\R^2}}(F(X),G(Y))|
 \le\sum_{i,j}a_ib_j\Cov_{h\1_{\R^2}}(X_i,Y_j).
\end{equation}
Put $L_X(x)=\sum_i a_i x_i$ and $L_Y(y)=\sum_j b_j y_j$. For $s=\pm1$, the
functions $L_X\pm F$ and $L_Y\pm sG$ are coordinatewise nondecreasing, and
truncating to $[-M,M]$ preserves this property. Applying association to the
truncated variables and letting $M\to\infty$ in $L^2$ gives
\[
 \begin{aligned}
 0&\le \tfrac12\bigl[\Cov_{h\1_{\R^2}}(L_X(X)+F(X),L_Y(Y)+sG(Y))
                    +\Cov_{h\1_{\R^2}}(L_X(X)-F(X),L_Y(Y)-sG(Y))\bigr]\\
  &=\Cov_{h\1_{\R^2}}(L_X(X),L_Y(Y))+s\Cov_{h\1_{\R^2}}(F(X),G(Y)).
 \end{aligned}
\]
Taking $s=1$ and $s=-1$ proves \eqref{mag:association}.

Let $e_1=(1,0)$. For bounded Lipschitz $F,G$, real tests
$f_i,g_j\in C_c^\infty(\C)$, and $t\ge0$, set
\[
 F_0=F(\Phi(f_1),\ldots,\Phi(f_n)),\qquad
 G_t=G(\Phi(g_1(\cdot-te_1)),\ldots,\Phi(g_k(\cdot-te_1))).
\]
First suppose the tests are nonnegative. We apply \eqref{mag:association}
and express each covariance by \eqref{proof:whole_plane_covariance}.
For signed tests we write $f_i=f_i^+-f_i^-$ and $g_j=g_j^+-g_j^-$.
Each of the two new coordinates has the same Lipschitz constant
as the original one. We may mollify the positive and negative parts
with a nonnegative smooth kernel before applying the inequality.
Uniform convergence on a common compact set gives $L^2$ convergence
of the pairings by \eqref{proof:whole_plane_mean},
\eqref{proof:whole_plane_covariance} and local integrability of
$|x-y|^{-1/4}$.

Adding the contributions of both signs replaces $f_i,g_j$ by
$|f_i|,|g_j|$ in the covariance integral. On the fixed supports,
$|x-y-te_1|\ge t-|x-y|$, so \eqref{sp:bulk_cov} gives exponential
decay for large $t$. For bounded $t$ we use local integrability at
$x=y+te_1$. Thus, with $m_h'>0$ depending only on $h$,
\begin{equation}\label{mag:cylinder_decay}
 \begin{aligned}
 |\Cov_{h\1_{\R^2}}(F_0,G_t)|
 &\le\sum_{i,j}a_ib_j
       \iint |f_i(x)g_j(y)|C_{h\1_{\R^2}}(x,y+te_1)\,\dd^2x\,\dd^2y\\
 &\le C_{F,G}e^{-m_h't},
 \end{aligned}
\end{equation}
where the constant also depends on the tests. For complex bounded
Lipschitz functions we apply the decay estimate to their real and
imaginary parts.

\noindent\emph{Reflection positivity and the spectral gap.}
Let $\Theta_{\mathrm{OS}}$ reflect $z$ to $-\bar z$ and conjugate
coefficients. To prove reflection positivity in the homogeneous
field, we first take $f_L=h\1_{B_L}$. On the lattice we use the
reflection-symmetric site weights $c_{\rm lat}^{-1}a^{15/8} f_L(ai)$.
They differ from the cell-average weights only within distance
$\sqrt2a$ of $\partial B_L$. Those cells have total area $O_L(a)$.
In the second moment, summing first over the other site by
\eqref{model:two_point_bound} and then over the affected cells gives
\[
 \E_{0,a}\big|\Phi_a(f_L)-\Phi_a((f_L)_a)\big|^2
 \le C_{L,h} a .
\]
The bound \eqref{model:compact_exponential_bound} applies to
$(f_L)_a$. Its proof by pairings also applies to $f_L(ai)$ and
to any convex combination of the two sets of weights. For a bounded
continuous cylinder observable $F$, integrating the exponential
along this segment and applying Cauchy--Schwarz yields
\[
 \begin{aligned}
 &\bigl|\E_{0,a}\bigl[F\bigl(e^{\Phi_a(f_L)}-e^{\Phi_a((f_L)_a)}\bigr)\bigr]\bigr|\\
 &\qquad\le\|F\|_\infty
    \bigl(\E_{0,a}\bigl|\Phi_a(f_L)-\Phi_a((f_L)_a)\bigr|^2\bigr)^{1/2}
    \sup_{0\le\theta\le1}
    \bigl(\E_{0,a}e^{2\theta\Phi_a(f_L)+2(1-\theta)\Phi_a((f_L)_a)}\bigr)^{1/2}
 \longrightarrow0,
 \end{aligned}
\]
so the two tilts have the same limit on bounded continuous
cylinder observables.

At fixed $L$ the nearest-neighbor couplings are ferromagnetic and
the point weights are invariant under reflection across $\Ree z=0$.
Thus lattice reflection positivity applies
\citep[Theorems~2.1 and~3.1]{FILS1978}.
Let $F$ be a bounded Lipschitz function of the pairings with
real $g_1,\ldots,g_m\in C_c^\infty(\{\Ree z>0\})$.
We evaluate these tests at the lattice sites so their reflections
are exactly $g_j(-\bar z)$. Replacing each test by its cell averages
changes its pairing by at most $C_g a^{15/8}a^{-2}a=O_g(a^{7/8})$.

By extension by zero, the $m$ tests and their $m$ reflections are smooth
on $\R^2$. The product $(\Theta_{\mathrm{OS}}F)F$ is a bounded
continuous function of their pairings. Using the comparison of
weights for this product and for the normalizing constant, we may
apply \eqref{sm:disk_test_limit} jointly and obtain, as $a\downarrow0$,
\[
 \big\langle(\Theta_{\mathrm{OS}}F)F\big\rangle_{f_L}\ge0 .
\]
Now apply \eqref{sm:homogeneous_joint_law} in
Lemma~\ref{sm:homogeneous_identification} with $\ell=L$ to all $2m$
tests simultaneously. Their pairings under $f_L$ converge jointly in
law to the corresponding pairings with
$c_{\rm lat}^{-1}\Phi^{h/c_{\rm lat}}$. Applying this convergence to
the bounded continuous function above gives
\[
 0\le \lim_{L\to\infty}
 \big\langle(\Theta_{\mathrm{OS}}F)F\big\rangle_{h\1_{B_L}}
 =\big\langle(\Theta_{\mathrm{OS}}F)F\big\rangle_{h\1_{\R^2}} .
\]
We quotient the bounded Lipschitz cylinder functions supported in
$\{\Ree z>0\}$ by the null space of this form and take the Hilbert
space completion \citep[Section~4]{OS1973}. Write $[F]$ for the
class of $F$. By Cauchy--Schwarz and reflection invariance,
\[
 \langle[F],[G]\rangle_{\mathrm{OS},h}
 =\langle(\Theta_{\mathrm{OS}}F)G\rangle_{h\1_{\R^2}},\qquad
 \|[F]\|_{\mathrm{OS},h}^2\le\langle|F|^2\rangle_{h\1_{\R^2}} .
\]
Let $\tau_tF$ shift each test in $F$ by $te_1$, $t\ge0$. Reflection and
translation invariance give
\[
 \langle[\tau_t F],[G]\rangle_{\mathrm{OS},h}
 =\langle[F],[\tau_t G]\rangle_{\mathrm{OS},h}.
\]
Taking $G=\tau_t F$ and applying the Cauchy--Schwarz inequality yields
\[
 \|[\tau_t F]\|_{\mathrm{OS},h}^2
 \le\|[F]\|_{\mathrm{OS},h}\|[\tau_{2t} F]\|_{\mathrm{OS},h}.
\]
Iterating $m$ times and using the $L^2$ bound at time $2^mt$, we obtain
\[
 \|[\tau_t F]\|_{\mathrm{OS},h}
 \le \|[F]\|_{\mathrm{OS},h}^{1-2^{-m}}
 \langle |F|^2\rangle_{h\1_{\R^2}}^{2^{-m-1}}.
\]
Letting $m\to\infty$ proves contractivity. In particular, translation
preserves the null space and extends to the Hilbert space completion.
To check strong continuity, take a real smooth compactly supported
test $u$. Translation leaves the mean of $\Phi(u)$ unchanged.
For $0<t<1$, \eqref{proof:whole_plane_covariance} and
\eqref{sp:bulk_cov} yield
\[
 \begin{aligned}
 &\Var_{h\1_{\R^2}}\bigl(\Phi(u(\cdot-te_1))-\Phi(u)\bigr)\\
 &\quad=\iint(u(x-te_1)-u(x))(u(y-te_1)-u(y))C_{h\1_{\R^2}}(x,y)\,\dd^2x\,\dd^2y\\
 &\quad\le C_{u,h}\|u(\cdot-te_1)-u\|_\infty^2\longrightarrow0
 \qquad(t\downarrow0).
 \end{aligned}
\]
The Lipschitz bound on $F$ therefore yields
$\tau_t F\to F$ in $L^2$, and hence $[\tau_t F]\to[F]$ in the
reflection norm. Contractivity extends strong continuity to the
completion. The resulting self-adjoint contraction semigroup has
the form
\[
 e^{-tH_h^{\mathrm{OS}}}[F]=[\tau_tF],\qquad H_h^{\mathrm{OS}}\ge0,
 \qquad \langle[1],[F]\rangle_{\mathrm{OS},h}=\langle F\rangle_{h\1_{\R^2}}.
\]

Since $[1]$ is fixed by the semigroup, its orthogonal complement
is invariant. Subtracting the mean from the dense class of bounded
Lipschitz cylinder functions gives a dense class in $[1]^\perp$.
For such a centered vector $v=[F]$, \eqref{mag:cylinder_decay}
applied to $\Theta_{\mathrm{OS}}F$ and $\tau_t F$ gives
\[
 0\le\langle v,e^{-tH_h^{\mathrm{OS}}}v\rangle_{\mathrm{OS},h}
   =\langle(\Theta_{\mathrm{OS}}F)\tau_tF\rangle_{h\1_{\R^2}}
   \le C_ve^{-m_h't}.
\]
For every $0\le\lambda<m_h'$, the spectral theorem implies
\[
 \|\1_{[0,\lambda]}(H_h^{\mathrm{OS}})v\|_{\mathrm{OS},h}^2
 \le e^{\lambda t}\langle v,e^{-tH_h^{\mathrm{OS}}}v\rangle_{\mathrm{OS},h}
 \le C_ve^{-(m_h'-\lambda)t}\longrightarrow0\qquad(t\to\infty).
\]
The projections are bounded, so they vanish on all of $[1]^\perp$.
Letting $\lambda\uparrow m_h'$ excludes the interval $[0,m_h')$
from the spectrum there. Hence
\begin{equation}\label{mag:OS_gap}
 \left\|e^{-tH_h^{\mathrm{OS}}}\big|_{[1]^\perp}\right\|
 \le e^{-m_h't},\qquad t\ge0.
\end{equation}

\noindent\emph{Comparison with the radial norm.}
We will represent $\sigma(1)$ and $T_h(1)$ in the reflection space.
First we prove the norm comparison for polynomials in smeared spins.
Let $D=B_{1/3}(1)$ and $D^*=B_{1/3}(-1)$. For $L>2$, put
$f_L=h\1_{B_L}$ and $f_{\rm ext}=f_L\1_{(D\cup D^*)^c}$.
Given real tests $g_1,\ldots,g_m\in C_c^\infty(D)$, write
$U=(\Phi(g_1),\ldots,\Phi(g_m))$. For a polynomial $F$ in $U$, set
\[
 v(F)=[e^{hX_D}F]_{{\rm rad},D},\qquad
 \Theta_{\mathrm{OS}}v(F)=[e^{hX_{D^*}}\Theta_{\mathrm{OS}}F]_{{\rm rad},D^*}.
\]
These vectors exist even for overlapping test supports.
Indeed, in the construction in part~\textup{(ii)} we may replace
$h\1_D$ by $h\1_D+\sum_j t_jg_j$. The same absolute majorant holds
on every bounded set of complex parameters $t_j$. Extracting the
coefficients and multiplying by the corresponding factorials
constructs each monomial in $U$.

Line reflection sends $D$ to $D^*$ and intertwines their circle
reflections. Hence $\|\Theta_{\mathrm{OS}}v(F)\|_{D^*}=\|v(F)\|_D$
by \eqref{ct:radial_structure}. Writing $\|\cdot\|_{\rm rad}=\|\cdot\|_D$,
we apply \eqref{mag:normalized_pairing} to $D^*,D$ and use
$Z(f_{\rm ext})\le Z(f_L)$. Expanding the two cap vectors term by
term as in \eqref{sp:zero_mixed_moments}, we obtain
\[
 \begin{aligned}
 \big|\langle(\Theta_{\mathrm{OS}}F)F\rangle_{f_L}\big|
 &=\frac{|\mathcal B_{f_{\rm ext}}(\Theta_{\mathrm{OS}}v(F),v(F))|}{Z(f_L)}\\
 &\le C\,\frac{Z(f_{\rm ext})}{Z(f_L)}\,\|v(F)\|_{\rm rad}^2
 \le C\|v(F)\|_{\rm rad}^2 .
 \end{aligned}
\]

We next extend the reflection inner product to these polynomials.
By \eqref{sm:disk_polynomial_moments} applied to $|F|^2$ and
$(\Theta_{\mathrm{OS}}F)F$, both expectations have finite limits
in the homogeneous field. For $M>0$, we approximate $F$ by
\[
 F_M=F\,\min\{1,\max\{0,2-|U|/M\}\}.
\]
Because $F$ and its gradient are bounded on $|U|\le 2M$ while the cutoff is
Lipschitz and vanishes for $|U|\ge 2M$, each $F_M$ is a bounded Lipschitz
function of $U$. Moreover, $F_M=F$ on $|U|\le M$, so
\[
 \langle |F_M-F|^2\rangle_{h\1_{\R^2}}
 \le\langle |F|^2\1_{\{|U|>M\}}\rangle_{h\1_{\R^2}}
 \longrightarrow0 .
\]
By the OS norm bound for $F_N-F_M$,
\[
 \|[F_N]-[F_M]\|_{\mathrm{OS},h}^2
 \le\langle |F_N-F_M|^2\rangle_{h\1_{\R^2}}\longrightarrow0
 \qquad(M,N\to\infty).
\]
Thus $[F]:=\lim_{M\to\infty}[F_M]$ exists. The same norm bound
applied to differences of two approximating sequences proves
independence of the $L^2$ approximation. Reflection and translation
are isometries in $L^2$. By Cauchy--Schwarz we obtain
\[
 \|[F]\|_{\mathrm{OS},h}^2
 =\lim_{M\to\infty}\langle(\Theta_{\mathrm{OS}}F_M)F_M\rangle_{h\1_{\R^2}}
 =\langle(\Theta_{\mathrm{OS}}F)F\rangle_{h\1_{\R^2}} .
\]
The same argument in the two entries gives, for polynomials $F,G$
and $t\ge0$,
\[
 \langle[F],e^{-tH_h^{\mathrm{OS}}}[G]\rangle_{\mathrm{OS},h}
 =\langle(\Theta_{\mathrm{OS}}F)\tau_tG\rangle_{h\1_{\R^2}} .
\]
Taking $G=F$ and $t=0$ and using \eqref{sm:disk_polynomial_moments}
in the finite-disk estimate, we conclude that
\[
 \|[F]\|_{\mathrm{OS},h}^2
 =\lim_{L\to\infty}\langle(\Theta_{\mathrm{OS}}F)F\rangle_{f_L}
 \le C\|v(F)\|_{\rm rad}^2 .
\]

\noindent\emph{From polynomials to angular averages.}
Take $0\le q_1\in C_c^\infty(B_1)$ with $\int_{\R^2}q_1\,\dd^2z=1$.
For $\mathcal O=\sigma(1)$ or $\mathcal S_\varepsilon(1)$, define
$\mathcal O_\eta$ by replacing each spin $\sigma(w)$ by
$\Phi(q_\eta(\cdot-w))$, where
\[
 q_\eta(z)=\eta^{-2}q_1(z/\eta),\qquad 0<\eta<1/3 .
\]
For the pair, fix $0<\varepsilon<1/8$ and $0<\eta<\varepsilon/4$.
To pass from polynomials to the angular integral in \eqref{ct:angular},
we need continuity in $L^2$ and in the radial norm. Write
\[
 q=q_\eta(\cdot-1),\qquad
 F_\phi=\Phi(q)\Phi\bigl(q(\cdot-\varepsilon e^{i\phi})\bigr).
\]
For two angles $\phi,\phi'$, the difference has the form
\[
 F_\phi-F_{\phi'}=\Phi(q)\Phi(d),\qquad
 d=q(\cdot-\varepsilon e^{i\phi})-q(\cdot-\varepsilon e^{i\phi'}).
\]

For the $L^2$ estimate, choose $0\le\chi\in C_c^\infty(D)$ equal to $1$
on $|z-1|\le\varepsilon+\eta$. Since $\|d\|_\infty\chi\pm d\ge0$,
Lemma~\ref{proof:continuum_gks} applied in the field $f_L=h\1_{B_L}$ gives
\[
 0\le
 \big\langle\Phi(q)^2
 \Phi(\|d\|_\infty\chi+d)\Phi(\|d\|_\infty\chi-d)\big\rangle_{f_L}.
\]
Expanding the product and letting $L\to\infty$ by the polynomial moment
convergence in \eqref{sm:disk_polynomial_moments}, we obtain
\[
 \langle|F_\phi-F_{\phi'}|^2\rangle_{h\1_{\R^2}}
 \le \|d\|_\infty^2
      \langle\Phi(q)^2\Phi(\chi)^2\rangle_{h\1_{\R^2}} .
\]
The fourth moment on the right is finite and independent of both
angles. Moreover, the same bound with a uniform constant holds
under $f_L$ for all $L>2$, since
$\langle\Phi(q)^2\Phi(\chi)^2\rangle_{f_L}$ is nondecreasing by GKS
and converges by \eqref{sm:disk_polynomial_moments}.

For the radial norm, the two supports lie in a compact subset of $D$ and
\[
 |x-y|\ge\varepsilon-2\eta>\varepsilon/2
 \qquad(x\in\operatorname{supp}q,\ y\in\operatorname{supp}d).
\]
After rescaling $D$ to $B_1$, the field strength is $h\,3^{-15/8}$.
For these separated points, \eqref{ct:radial_structure} bounds the
zero-field norm uniformly, with the center reflected to infinity as in
\eqref{ct:radial_reflection}. Combining this bound with
\eqref{mag:source_cap_analyticity} for the change from zero field gives
\[
 \big\|[e^{hX_D}\sigma(x)\sigma(y)]_{{\rm rad},D}\big\|_{\rm rad}
 \le C_{h,\varepsilon}.
\]
Integrating in $x,y$ in the absolutely convergent expansion of
part~\textup{(ii)} and using $\int_D q=1$, we obtain
\[
 \|v(F_\phi-F_{\phi'})\|_{\rm rad}
 \le C_{h,\varepsilon}\|q\|_1\|d\|_1
 \le C_{h,\varepsilon}|D|\,\|d\|_\infty .
\]

Let $P_n$ be Riemann sums for the smeared pair in \eqref{ct:angular}
with mesh tending to zero, including the angular weight and
normalization. Since $\|d\|_\infty\to0$ as $\phi'\to\phi$, the
integrand is continuous in both norms. Thus $P_n\to\mathcal O_\eta$
in $L^2$ and $v(\mathcal O_\eta)=\lim_n v(P_n)$ exists in radial norm.
Since the reflection norm is bounded by the $L^2$ norm, the
$L^2$ limit defines $[\mathcal O_\eta]=\lim_n[P_n]$ and
\[
 \|[P_n]-[\mathcal O_\eta]\|_{\mathrm{OS},h}^2
 \le\langle|P_n-\mathcal O_\eta|^2\rangle_{h\1_{\R^2}}\longrightarrow0 .
\]
Passing to the limit in the polynomial estimate for $P_n$ proves the
bound for the angular pair. For a single smeared spin it applies directly.
Thus, for both choices of $\mathcal O$,
\[
 \|[\mathcal O_\eta]\|_{\mathrm{OS},h}\le C\|v(\mathcal O_\eta)\|_{\rm rad}.
\]
Applying the same bound to differences of Riemann sums gives the
comparison for differences of mollifications, also for two different
pair separations.

\noindent\emph{Removing the mollifier.}
Write $v_\eta=v(\mathcal O_\eta)$. We show that its squared norm
and the mixed product $\langle v_\eta,v_{\eta'}\rangle$ have a
common limit.

In unit-disk coordinates, truncate the reflected field $\Theta_D(h\1_D)$
at radius $M\ge2$ and fix the order $n$ in \eqref{model:source_expansion}.
In $B_M^n$ remove a neighborhood $E$
of the diagonals and of all configurations in which a variable meets
a limiting mark. We may take the same $E$ for all angles. Indeed,
the moving marks and their reflections trace circles of planar
measure zero, while the center of $D$ reflects to infinity under
\eqref{ct:radial_reflection}.

Let $K_n$ denote the majorant from \eqref{sp:continuum_pairing}
for the order-$n$ integrand, including the reflection weights.
For fixed $\varepsilon$ the marks stay separated. In each pairing
every integration variable occurs in a single factor, and
\[
 \int_{|w-z|\le 1}|w-z|^{-1/2}\dd^2w
 =2\pi\int_0^1 r^{1/2}\dd r=\frac{4\pi}{3}.
\]
For a reflected mark $z$ with $|z|>2M$ in unit-disk coordinates, we have
$|z|^{1/4}|z-w|^{-1/4}\le 2^{1/4}$ for $|w|\le M$. Thus the
$L^2$ estimate of part~\textup{(ii)} and Cauchy--Schwarz give,
uniformly in the angles and for small $\eta,\eta'$,
\[
 \int_E |K_n|\le \|K_n\|_{L^2(\mathrm{source\ variables})}|E|^{1/2}
               \le C_{n,\varepsilon,M}|E|^{1/2}.
\]

With $n,M,E$ fixed, only the reflection of the central mark can
escape to infinity. Write $z$ for its position and $e$ for its
charge in a term of \eqref{model:correlation}. The remaining charges
satisfy $\sum_j e_j=-e$. Hence on $B_M^n\setminus E$,
\[
 \prod_j |z-w_j|^{e e_j/2}
 =|z|^{-1/2}(1+o(1))\qquad (|z|\to\infty)
\]
uniformly for the remaining bounded points $w_j$. Upon taking the square root,
the factor $|z|^{-1/4}$ cancels the reflection weight $|z|^{1/4}$ in
\eqref{ct:radial_reflection}. The weighted kernels therefore extend
continuously to the limiting marks off $E$. Since each translated
$q_\eta$ has mass one, both squared norms and the mixed inner product
have the same limit at this order on $B_M^n\setminus E$.

We now let $|E|\downarrow0$ by the $C_{n,\varepsilon,M}|E|^{1/2}$
bound, then $M\to\infty$ by \eqref{mag:reflected_source_tails}.
The summable majorant of part~\textup{(ii)} allows passage to the
limit in the series over $n$. For some finite $\ell$ this gives
\[
 \|v_\eta\|^2,\quad\|v_{\eta'}\|^2,\quad
 \Ree\langle v_\eta,v_{\eta'}\rangle\ \longrightarrow\ \ell .
\]
Consequently,
\[
 \|v_\eta-v_{\eta'}\|^2
 =\|v_\eta\|^2+\|v_{\eta'}\|^2-2\Ree\langle v_\eta,v_{\eta'}\rangle
 \longrightarrow \ell+\ell-2\ell=0 .
\]
The norm comparison now yields
\[
 \|[\mathcal O_\eta]-[\mathcal O_{\eta'}]\|_{\mathrm{OS},h}
 \le C\|v(\mathcal O_\eta)-v(\mathcal O_{\eta'})\|_{\rm rad}
 \longrightarrow0\qquad(\eta,\eta'\downarrow0),
\]
so the point spin and the angular pair at fixed separation define
vectors in the reflection space. The same radial calculation
identifies their radial limits with the cap vectors of the original
insertions. Thus, for $0<\varepsilon,\delta\le(1/3)/8=1/24$, the
norm comparison for differences and \eqref{mag:fusion} imply
\[
 \|[\mathcal S_\varepsilon(1)]-[\mathcal S_\delta(1)]\|_{\mathrm{OS},h}
 \le C\|v(\mathcal S_\varepsilon(1))-v(\mathcal S_\delta(1))\|_{\rm rad}
 \le C_h(\varepsilon+\delta).
\]

\noindent\emph{Identification of the matrix elements.}
Fix $t\ge0$ and take $F,G$ from $1,\sigma(1),\mathcal S_\varepsilon(1)$,
allowing different fixed positive separations in the two entries.
Write $F_\eta,G_\eta$ for the mollifications, leaving $1$ unchanged.
For $L>t+2$, the field $f_L$ equals $h$ on $D^*$ and $D+te_1$.

At fixed $\eta$, the moment limit \eqref{sm:disk_polynomial_moments}
applies directly to Riemann sums in the two entries. The $L^2$
approximation by these sums is uniform in $L>t+2$. Indeed, the
fourth-moment estimate above applies also to the reflected and
translated tests, by GKS and the same moment limit. The norms of
the sums are uniformly bounded for fixed $\eta$ by the corresponding
moment with both test functions replaced by smooth nonnegative
majorants. Thus Cauchy--Schwarz passes the moment limit to the
angular integrals, giving
\[
 \lim_{L\to\infty}
 \langle(\Theta_{\mathrm{OS}}F_\eta)\tau_tG_\eta\rangle_{f_L}
 =\langle[F_\eta],e^{-tH_h^{\mathrm{OS}}}[G_\eta]\rangle_{\mathrm{OS},h}.
\]

For fixed $L$, continuity off the diagonals recovers the point
correlations as $\eta\downarrow0$. To see that the error is uniform
in $L$, let $v(F),v(G)$ denote the radial limits of
$v(F_\eta),v(G_\eta)$. For the disks $D^*$ and $D+te_1$ use
\[
 f_{\rm ext}=f_L\1_{(D^*\cup(D+te_1))^c},\qquad
 Z(f_{\rm ext})/Z(f_L)\le1.
\]
The collars are fixed and $0\le f_{\rm ext}\le h$ there.
Applying \eqref{mag:normalized_pairing} to the difference in each
entry separately gives
\[
 \begin{aligned}
 &\big|\langle(\Theta_{\mathrm{OS}}F_\eta)\tau_tG_\eta\rangle_{f_L}
       -\langle(\Theta_{\mathrm{OS}}F)\tau_tG\rangle_{f_L}\big|\\
 &\quad\le C_{h,t}\big(\|v(F_\eta)-v(F)\|\|v(G_\eta)\|
                 +\|v(F)\|\|v(G_\eta)-v(G)\|\big),
 \end{aligned}
\]
where the right-hand side tends to zero independently of $L>t+2$.
For the point insertions, \eqref{model:spin_exhaustion} and the
angular bounds of part~\textup{(iv)} give convergence as $L\to\infty$.
The uniform error therefore permits interchange of the two limits,
\[
 \begin{aligned}
 \langle[F],e^{-tH_h^{\mathrm{OS}}}[G]\rangle_{\mathrm{OS},h}
 &=\lim_{\eta\downarrow0}\lim_{L\to\infty}
      \langle(\Theta_{\mathrm{OS}}F_\eta)\tau_tG_\eta\rangle_{f_L}\\
 &=\lim_{L\to\infty}\lim_{\eta\downarrow0}
      \langle(\Theta_{\mathrm{OS}}F_\eta)\tau_tG_\eta\rangle_{f_L}\\
 &=\langle(\Theta_{\mathrm{OS}}F)\tau_tG\rangle_{h\1_{\R^2}} .
 \end{aligned}
\]
With $F=1$ this also identifies the vacuum means.
The rotation by $\pi/2$ in part~\textup{(iv)} gives
$\langle T_h\rangle_{h\1_{\R^2}}=0$, while
\eqref{model:homogeneous_mean_scaling} gives
$\langle\sigma\rangle_{h\1_{\R^2}}=Bh^{1/15}$. Thus the vectors
\[
 v_T=\lim_{\varepsilon\downarrow0}[\mathcal S_\varepsilon(1)],\qquad
 v_\sigma=[\sigma(1)-Bh^{1/15}]
\]
both lie in $[1]^\perp$. To identify the limits of their matrix
elements, note that $\Theta_{\mathrm{OS}}$ maps
$\sigma(1)-Bh^{1/15}$ to $\sigma(-1)-Bh^{1/15}$. For the pair,
$\overline{e^{-2i\phi}}=e^{-2i(\pi-\phi)}$, so substituting
$\phi\mapsto\pi-\phi$ in \eqref{ct:angular} gives
$\Theta_{\mathrm{OS}}\mathcal S_\varepsilon(1)=\mathcal S_\varepsilon(-1)$.
We now let the pair separations tend to zero by part~\textup{(iv)}
and translate $-1,1+t$ by $1$. Since the stress has zero mean,
\[
 \begin{aligned}
 \langle T_h(t+2)\sigma(0)\rangle_{h\1_{\R^2}}
 &=\langle v_\sigma,e^{-tH_h^{\mathrm{OS}}}v_T\rangle_{\mathrm{OS},h},\\
 \langle T_h(t+2)T_h(0)\rangle_{h\1_{\R^2}}
 &=\langle v_T,e^{-tH_h^{\mathrm{OS}}}v_T\rangle_{\mathrm{OS},h}.
 \end{aligned}
\]
Applying \eqref{mag:OS_gap} to both matrix elements yields
\[
 \begin{aligned}
 &|\langle T_h(t+2)T_h(0)\rangle_{h\1_{\R^2}}|
       +|\langle T_h(t+2)\sigma(0)\rangle_{h\1_{\R^2}}|\\
 &\qquad\le
   \bigl(\|v_T\|_{\mathrm{OS},h}^2
          +\|v_T\|_{\mathrm{OS},h}\|v_\sigma\|_{\mathrm{OS},h}\bigr)
                  e^{-m_h't},\qquad t\ge0,
 \end{aligned}
\]
and rotation covariance establishes \eqref{mag:stressmass} in all directions.

\noindent\emph{Short distances.}
We now prove \eqref{mag:UVlimit}. Under $z=rw$, each spin contributes
$r^{-1/8}$ and the area element contributes $r^2$. By
\eqref{model:source_expansion}, first for disk fields and then by
\eqref{model:spin_exhaustion}, the field on the unit scale is
$g=hr^{15/8}$. In \eqref{ct:angular} the two spins and the angular
normalization contribute $r^{-1/4}r^{-7/4}=r^{-2}$. Hence
\[
 \begin{aligned}
 &r^4\langle\mathcal S_\varepsilon(r)\mathcal S_\delta(0)\rangle_{h\1_{\R^2}}\\
 &\qquad=\langle\mathcal S_{\varepsilon/r}(1)
                \mathcal S_{\delta/r}(0)\rangle_{g\1_{\R^2}} .
 \end{aligned}
\]
Letting $\varepsilon,\delta\downarrow0$ at fixed $r>0$, we obtain
\begin{equation}\label{mag:stress_exact_scaling}
 r^4\langle T_h(r)T_h(0)\rangle_{h\1_{\R^2}}
 =\langle T_{hr^{15/8}}(1)T_{hr^{15/8}}(0)\rangle_{hr^{15/8}\1_{\R^2}} .
\end{equation}
It remains to let $g\downarrow0$ at unit separation. We first do
this for two angular pairs at fixed positive separations, then use
the fusion error uniformly in $g$.

Fix $g_0>0$ and $0<\varepsilon,\delta<1/4$. Put
\[
 \boldsymbol z=(1,1+\varepsilon e^{i\theta},0,\delta e^{i\phi}),
 \qquad \theta,\phi\in[0,2\pi].
\]
To control the four-spin correlation uniformly in $(\theta,\phi)$,
we prove that for every $R>2$ and $0\le g\le g_0$,
\begin{equation}\label{mag:four_spin_disk_error}
 0\le\left\langle\prod_{j=1}^4\sigma(z_j)\right\rangle_{g\1_{\R^2}}-G_4(\boldsymbol z)
 \le C_{R,\varepsilon,\delta,g_0}g+C_{\varepsilon,\delta}R^{-1}.
\end{equation}

\noindent\emph{Four-spin comparison in a finite disk.}
On the lattice of mesh $a$, write $\E_{\Lambda,\eta,g,a}$ for the expectation in $\Lambda$
with boundary spins $\eta$ and magnetic weight $e^{gX_{\Lambda,a}}$, where
\[
 X_{\Lambda,a}=c_{\rm lat}^{-1}a^{15/8}\sum_{i:\,ai\in\Lambda}\sigma_i
\]
as in \eqref{pos:square_mass}, and write $\E_{f,a}$ for the full-plane expectation in field $f$.
We first estimate the change from field $0$ to field $g$ inside
$B_R$ with plus boundary conditions. Choose disjoint squares
$Q_1,\ldots,Q_4\Subset B_R$ centered at the marks, with common side
$\min(\varepsilon,\delta)/8$, and let $ai_j\to z_j$. Conditioning
on the spins outside the squares makes their interiors independent.
For each square $Q$, boundary monotonicity and spin reversal give
\[
 |\E_{Q,\eta,0,a}[\sigma_i e^{gX_{Q,a}}]|
 =\E_{Q,\eta,0,a}[e^{gX_{Q,a}}]\,|\E_{Q,\eta,g,a}\sigma_i|
 \le\E_{Q,+,0,a}[e^{gX_{Q,a}}]\,\E_{Q,+,g,a}\sigma_i.
\]
For the last factor we use \eqref{sp:lattice_covariance_comparison}
to integrate the derivative in $g$ and \citet{CHIspin} to bound the
zero-field mean at the center. Thus
\[
 c_{\rm lat}^{-1}a^{-1/8}\E_{Q,+,g,a}\sigma_i
 \le c_{\rm lat}^{-1}a^{-1/8}\E_{Q,+,0,a}\sigma_i
        +Cg\int_Q(|ai-y|+a)^{-1/4}\,\dd^2y
 \le C_{Q,g_0}
\]
for $0\le g\le g_0$.

To estimate the exponential factor, take $\Lambda=Q$ or $B_R$.
Each layer $ja\le\operatorname{dist}(ai,\partial\Lambda)<(j+1)a$
contains at most $C_\Lambda/a$ sites. Pinning a square inside
$\Lambda$ as in part~\textup{(ii)} gives
$\E_{\Lambda,+,0,a}\sigma_i\le C(j+1)^{-1/8}$, using
$|\sigma_i|\le1$ in the first few layers. Consequently
\[
 \E_{\Lambda,+,0,a}X_{\Lambda,a}
 \le C_\Lambda a\sum_{0\le j\le\operatorname{diam}(\Lambda)/a}
     ((j+1)a)^{-1/8}\le C'_\Lambda.
\]
For the variance, removing the boundary field by GHS as in
\eqref{sp:lattice_covariance_comparison} and applying \eqref{model:two_point_bound}
gives
\[
 \Var_{\Lambda,+,0,a}(X_{\Lambda,a})
 \le C a^4\sum_{ai,aj\in\Lambda}(|ai-aj|+a)^{-1/4}\le C_\Lambda.
\]
By GHS, for $s\ge0$,
\[
 \frac{\dd^2}{\dd s^2}\log\E_{\Lambda,+,0,a}e^{sX_{\Lambda,a}}
 \le\Var_{\Lambda,+,0,a}(X_{\Lambda,a}).
\]
Integrating twice from $s=0$ and using the mean bound yields
\[
 \E_{Q,+,0,a}e^{gX_{Q,a}}\le C_{Q,g_0},\qquad
 \E_{B_R,+,0,a}e^{g_0X_{B_R,a}}\le C_{R,g_0}.
\]
We now split $X_{B_R,a}$ into the four square contributions and
the contribution of their complement. Conditioning on the complement
and using the preceding bounds in the four squares gives the first
inequality below. For the second, GKS allows us to restore the
missing nonnegative field and increase $g$ to $g_0$. Thus
\begin{equation}\label{mag:disk_source_majorant}
 \begin{aligned}
 &c_{\rm lat}^{-4}a^{-1/2}
   \left|\E_{B_R,+,0,a}
          \left[\prod_{j=1}^4\sigma_{i_j}e^{gX_{B_R,a}}\right]\right|\\
 &\qquad\le C\,
       \E_{B_R,+,0,a}e^{gX_{B_R\setminus\cup_jQ_j,a}}
 \le C_{R,\varepsilon,\delta,g_0},\qquad 0\le g\le g_0.
 \end{aligned}
\end{equation}

Define
\[
 N_a(g):=\E_{B_R,+,0,a}\!\left[\prod_{j=1}^4\sigma_{i_j}e^{gX_{B_R,a}}\right],
 \qquad
 Z_a(g):=\E_{B_R,+,0,a}e^{gX_{B_R,a}}.
\]
The Taylor coefficients of $N_a$ and $Z_a$ are nonnegative by
GKS, and $Z_a(0)=1$. GKS also implies that the normalized expectation
$N_a(g)/Z_a(g)$ is nondecreasing. Since $Z_a(g)\ge1$ for $g\ge0$,
\[
 0\le\frac{N_a(g)}{Z_a(g)}-N_a(0)\le N_a(g)-N_a(0).
\]
For $n\ge1$ and $0\le g\le g_0$ we have
$g^n\le (g/g_0)g_0^n$. Applying this to the nonconstant terms gives
\[
 N_a(g)-N_a(0)\le(g/g_0)\bigl[N_a(g_0)-N_a(0)\bigr].
\]
Multiplying by $c_{\rm lat}^{-4}a^{-1/2}$ and using
\eqref{mag:disk_source_majorant} at $g_0$, we obtain
\begin{equation}\label{mag:finite_disk_field_continuity}
 \begin{aligned}
 0&\le c_{\rm lat}^{-4}a^{-1/2}
   \left[\E_{B_R,+,g,a}\prod_{j=1}^4\sigma_{i_j}
           -\E_{B_R,+,0,a}\prod_{j=1}^4\sigma_{i_j}\right]\\
 &\le c_{\rm lat}^{-4}a^{-1/2}\bigl(N_a(g)-N_a(0)\bigr)\\
 &\le C_{R,\varepsilon,\delta,g_0}g,\qquad 0\le g\le g_0.
 \end{aligned}
\end{equation}

To compare with the full plane, fix $R'>R$ and take
$\sqrt2a<R'-R$. Every cell based in $B_R$ lies in $B_{R'}$,
so the average of $g\1_{B_{R'}}$ on it equals $g$. Pinning the
exterior neighbors of $B_R$ to $+1$ increases the four-spin
expectation by GKS. Applying \eqref{mag:finite_disk_field_continuity}
inside $B_R$, we get
\[
 \begin{aligned}
 0&\le c_{\rm lat}^{-4}a^{-1/2}
       \left[\E_{g\1_{B_{R'}},a}\prod_{j=1}^4\sigma_{i_j}
                    -\E_{0,a}\prod_{j=1}^4\sigma_{i_j}\right]\\
 &\le c_{\rm lat}^{-4}a^{-1/2}
       \left[\E_{B_R,+,0,a}\prod_{j=1}^4\sigma_{i_j}
                    -\E_{0,a}\prod_{j=1}^4\sigma_{i_j}\right]
       +C_{R,\varepsilon,\delta,g_0}g.
 \end{aligned}
\]
For fixed $R'$ we take $a\downarrow0$ using
\eqref{model:lattice_spin_limit} in the plane and
\citet{CHIspin} in the zero-field disk with plus boundary.
Let $G_{R,4}^+$ denote the latter four-spin function.
The upper bound is independent of $R'$, so we may then let
$R'\to\infty$ by \eqref{model:spin_exhaustion} with $m=4$. This gives
\[
 0\le\left\langle\prod_{j=1}^4\sigma(z_j)\right\rangle_{g\1_{\R^2}}
                      -G_4(\boldsymbol z)
 \le G_{R,4}^{+}(\boldsymbol z)-G_4(\boldsymbol z)
                    +C_{R,\varepsilon,\delta,g_0}g.
\]

It remains to estimate the zero-field boundary correction. In
the critical disk formula \citep[(1.4)--(1.6)]{CHIspin} the factors
depending on $R$ satisfy, uniformly in $(\theta,\phi)$,
\[
 \frac{R}{R^2-|z_i|^2}=\frac{1+O(R^{-2})}{R},\qquad
 \left|\frac{R(z_i-z_j)}{R^2-z_i\bar z_j}\right|
 =\frac{|z_i-z_j|}{R}\bigl(1+O(R^{-2})\bigr).
\]
For each $\boldsymbol e\in\{\pm1\}^4$ the power of $R$ in the
squared correlation is
\[
 -1-\tfrac12\sum_{i<j}e_ie_j
 =-\tfrac14\Bigl(\sum_i e_i\Bigr)^2 .
\]
Consequently
\[
 (G_{R,4}^{+}(\boldsymbol z))^2
 =\frac14\{1+O_{\varepsilon,\delta}(R^{-2})\}
   \sum_{\boldsymbol e\in\{\pm1\}^4}
    R^{-(\sum_i e_i)^2/4}
    \prod_{i<j}|z_i-z_j|^{e_ie_j/2}.
\]
By \eqref{model:correlation} the terms with $\sum_i e_i=0$
reproduce $G_4(\boldsymbol z)^2$. The remaining terms have factors
$R^{-1}$ or $R^{-4}$. On this compact family of separated marks,
$G_4$ is continuous and strictly positive. Dividing the difference
of the squares by $G_{R,4}^++G_4$, we obtain
\[
 \sup_{\boldsymbol z}|G_{R,4}^+(\boldsymbol z)-G_4(\boldsymbol z)|
 \le C_{\varepsilon,\delta}R^{-1},
\]
which proves \eqref{mag:four_spin_disk_error}. With $\varepsilon,\delta$ fixed,
letting $g\downarrow0$ for each $R$ and then sending $R\to\infty$ yields
\begin{equation}\label{mag:four_spin_source_limit}
 0\le\limsup_{g\downarrow0}\sup_{\boldsymbol z}
       \left\{\left\langle\prod_{j=1}^4\sigma(z_j)\right\rangle_{g\1_{\R^2}}
                         -G_4(\boldsymbol z)\right\}
 \le C_{\varepsilon,\delta}R^{-1}\xrightarrow[R\to\infty]{}0.
\end{equation}

\noindent\emph{The limit at unit separation.}
For fixed $\varepsilon,\delta$ the absolute integral of the two
angular weights is finite. Thus the uniform convergence in
\eqref{mag:four_spin_source_limit} and \eqref{ct:angular} imply
\[
 \langle\mathcal S_\varepsilon(1)\mathcal S_\delta(0)\rangle_{g\1_{\R^2}}
 \longrightarrow
 \langle\mathcal S_\varepsilon(1)\mathcal S_\delta(0)\rangle_0
 \qquad(g\downarrow0).
\]
Take the disks $B_{1/3}(1)$ and $B_{1/3}(0)$.
For $0<\varepsilon,\delta\le1/24$, both separations are at most
$1/8$ of the disk radius. By \eqref{mag:normalized_pairing} and
\eqref{mag:fusion},
\[
 \sup_{0\le g\le g_0}
 \left|\langle\mathcal S_\varepsilon(1)\mathcal S_\delta(0)\rangle_{g\1_{\R^2}}
          -\langle T_g(1)T_g(0)\rangle_{g\1_{\R^2}}\right|
 \le C_{g_0}(\varepsilon+\delta).
\]
At $g=0$ the joint limit therefore equals the iterated limit $1/4$
in \eqref{ct:fused_stress_two_point}. We insert the angular pairs
at field $g$ and at zero field between the two stress correlations.
The two fusion errors are bounded by $C(\varepsilon+\delta)$ in
total, so
\[
 \begin{aligned}
 \left|\langle T_g(1)T_g(0)\rangle_{g\1_{\R^2}}-\tfrac14\right|
 &\le C(\varepsilon+\delta)\\
 &\quad+\left|\langle\mathcal S_\varepsilon(1)\mathcal S_\delta(0)\rangle_{g\1_{\R^2}}
   -\langle\mathcal S_\varepsilon(1)\mathcal S_\delta(0)\rangle_0\right|.
 \end{aligned}
\]
Letting first $g\downarrow0$ at fixed $\varepsilon,\delta$ and then
$\varepsilon,\delta\downarrow0$ yields
\begin{equation}\label{mag:stress_source_zero}
 \limsup_{g\downarrow0}
   \left|\langle T_g(1)T_g(0)\rangle_{g\1_{\R^2}}-\frac14\right|
 \le C(\varepsilon+\delta),\qquad
 \lim_{g\downarrow0}\langle T_g(1)T_g(0)\rangle_{g\1_{\R^2}}=\frac14.
\end{equation}
Substituting $g=hr^{15/8}$ into \eqref{mag:stress_exact_scaling}
proves \eqref{mag:UVlimit}. In particular, at $h=1$ the two endpoint
values used in the radial Ward identities are
\[
 \lim_{r\downarrow0}r^4\langle T_1(r)T_1(0)\rangle_{\1_{\R^2}}=\frac14,
 \qquad
 \lim_{r\to\infty}r^4\langle T_1(r)T_1(0)\rangle_{\1_{\R^2}}=0 ,
\]
where the second limit follows from \eqref{mag:stressmass}.
This completes the proof of Lemma~\ref{geo:magnetic_stress}.
\hfill\(\square\)

\subsection{Proof of Lemma~\ref{an:regular-variation}}
\label{app:complex_growth}
Fix $\Omega$ and suppress its subscript. Recall the transforms $M,K$ from
\eqref{main:transforms}, the coefficient $a>0$ from \eqref{main:coefficients},
and the zeros $\pm i r_j$ from \eqref{an:ising-LY}.
The product \eqref{an:ising-LY} expresses $K$ in terms of these zeros.
We first use its growth on the positive axis to determine their limiting
counting measure. The extension to the imaginary axis will require a
separate bound near the zeros.

\noindent\textbf{(i) The scaled zero measure.}
Count the positive ordinates $r_j$ with multiplicity and write $N(R)=\#\{j:r_j\le R\}$. By \eqref{an:ising-LY}
and \eqref{main:K}, for all large $R$ we have
\[
 N(R)\log2\le\sum_{r_j\le R}\log(1+R^2/r_j^2)
             \le K(R)\le CR^{16/15}.
\]
Since $M(0)=1$, $N(R)=0$ for all sufficiently small $R$. Increasing
$C$ if necessary, we obtain
\begin{equation}\label{an:zero-bound}
 N(R)\le CR^{16/15},\qquad R>0.
\end{equation}
Rescale the zero locations and their counting measure by setting
\begin{equation}\label{an:scaled_zero_measure}
 \nu_R=R^{-16/15}\sum_j\delta_{r_j/R},\qquad
 F_R(s):=\nu_R((0,s])=R^{-16/15}N(Rs)\le Cs^{16/15}.
\end{equation}
Thus $\sup_{R>0}\nu_R([b,d])\le Cd^{16/15}$ for $0<b<d$,
so the measures are vaguely precompact on $(0,\infty)$.

To integrate $\log(1+z^2/s^2)$ against a vague limit, we need uniform
bounds near $0$ and $\infty$. For $0<\varepsilon<1/2$ and $T>2$,
Stieltjes integration by parts gives
\[
 \begin{gathered}
 \int_{(0,\varepsilon]}(1-\log s)\,\dd\nu_R(s)
 =(1-\log\varepsilon)F_R(\varepsilon)+\int_0^\varepsilon F_R(s)s^{-1}\,\dd s,\\
 \int_{(T,\infty)}s^{-2}\,\dd\nu_R(s)
 =-T^{-2}F_R(T)+2\int_T^\infty F_R(s)s^{-3}\,\dd s .
 \end{gathered}
\]
Indeed, \eqref{an:scaled_zero_measure} implies
\[
 \begin{gathered}
 (1-\log s)F_R(s)=O\bigl(s^{16/15}(1-\log s)\bigr)\to0\quad(s\downarrow0),\\
 s^{-2}F_R(s)=O(s^{-14/15})\to0\quad(s\to\infty).
 \end{gathered}
\]
In the remaining integrals we use
\[
 \int_0^\varepsilon\frac{F_R(s)}s\,\dd s
 \le C\int_0^\varepsilon s^{1/15}\,\dd s,\qquad
 \int_T^\infty\frac{F_R(s)}{s^3}\,\dd s
 \le C\int_T^\infty s^{-29/15}\,\dd s.
\]
Thus, restricting the first estimate to the open interval $(0,\varepsilon)$,
we obtain
\begin{gather}
 \int_{(0,\varepsilon)}(1+|\log s|)\,\dd\nu_R(s)
 \le C\varepsilon^{16/15}(1+|\log\varepsilon|),
       \qquad 0<\varepsilon<\tfrac12,\label{an:small-zero}\\
 \int_{(T,\infty)}s^{-2}\,\dd\nu_R(s)
 \le CT^{-14/15},\qquad T>2.\label{an:large-zero}
\end{gather}
Let $R_n\to\infty$ with $\nu_{R_n}\to\nu$ vaguely. Both estimates hold
for $\nu$ by lower semicontinuity on the two open intervals.
For $z>0$, the product \eqref{an:ising-LY} gives
\[
 R_n^{-16/15}K(R_nz)=\int_0^\infty\log(1+z^2/s^2)\,\dd\nu_{R_n}(s).
\]
Fix $0<\varepsilon<1/2$ and $T>2$, and choose
$\chi_{\varepsilon,T}\in C_c((0,\infty))$ with $0\le\chi_{\varepsilon,T}\le1$,
equal to one on $[\varepsilon,T]$, and supported in $(\varepsilon/2,2T)$.
Since $\log(1+z^2/s^2)\le C_z(1+|\log s|)$ on $(0,\varepsilon)$
and $\log(1+z^2/s^2)\le z^2s^{-2}$ on $(T,\infty)$,
\eqref{an:small-zero}--\eqref{an:large-zero} give
\[
 \int_0^\infty(1-\chi_{\varepsilon,T}(s))\log(1+z^2/s^2)\,\dd\nu_{R_n}(s)
 \le C_z\bigl[\varepsilon^{16/15}(1+|\log\varepsilon|)+T^{-14/15}\bigr],
\]
and the same bound holds with $\nu$ in place of $\nu_{R_n}$.
At fixed $\varepsilon,T$, the integral with the cutoff
$\chi_{\varepsilon,T}$ converges by vague convergence. Letting
$\varepsilon\downarrow0$ and $T\to\infty$ removes the cutoff. The
positive-axis asymptotic \eqref{main:K} then gives
\begin{equation}\label{an:positive_zero_integral}
 \int_0^\infty\log(1+z^2/s^2)\,\dd\nu(s)
 =\lim_{n\to\infty}R_n^{-16/15}K(R_nz)
 =\frac{15a}{16}z^{16/15},\qquad z>0.
\end{equation}

To identify $\nu$, we differentiate the logarithmic kernel with respect
to $z$. On any compact interval $I\Subset(0,\infty)$,
\[
 0<\frac{\partial}{\partial z}\log(1+z^2/s^2)
 =\frac{2z}{z^2+s^2}\le C_I\min\{1,s^{-2}\},\qquad z\in I.
\]
The majorant is $\nu$-integrable by
\eqref{an:small-zero}--\eqref{an:large-zero}. Differentiating
\eqref{an:positive_zero_integral} and dividing by $2z$ yields
\begin{equation}\label{an:stieltjes}
 \int_0^\infty(z^2+s^2)^{-1}\,\dd\nu(s)
 =\frac a2z^{-14/15},\qquad z>0.
\end{equation}
We show that \eqref{an:stieltjes} determines $\nu$ uniquely.
For $z>0$ with $|1-z^2|<1$, the geometric expansion
\[
 \frac{1}{z^2+s^2}
 =\frac{1}{1+s^2}\sum_{n\ge0}
    \left(\frac{1-z^2}{1+s^2}\right)^n
\]
has the absolute bound
\[
 \sum_{n\ge0}\frac{|1-z^2|^n}{(1+s^2)^{n+1}}
 \le\frac{(1+s^2)^{-1}}{1-|1-z^2|}.
\]
By \eqref{an:stieltjes} at $z=1$, the integral of $(1+s^2)^{-1}$
is $a/2$. Hence we may integrate term by term to obtain
\[
 \int_0^\infty(z^2+s^2)^{-1}\,\dd\nu(s)
 =\sum_{n\ge0}(1-z^2)^n
       \int_0^\infty(1+s^2)^{-n-1}\,\dd\nu(s).
\]
The coefficients are the moments of the image of the finite measure
$(1+s^2)^{-1}\dd\nu(s)$ under $x=(1+s^2)^{-1}$. By polynomial density
in $C([0,1])$, these moments determine that image measure. The map is
one-to-one with continuous inverse on $(0,1)$, and the weight is
positive, so they also determine $\nu$.

We now verify \eqref{an:stieltjes} for the measure
\begin{equation}\label{an:limiting_zero_measure}
 \dd\nu_*(s)=\frac{a\sin(8\pi/15)}{\pi}s^{1/15}\,\dd s.
\end{equation}
The substitutions $s=zu$ and $v=u^2$ give
\[
 \int_0^\infty\frac{s^{1/15}}{z^2+s^2}\,\dd s
 =\frac{z^{-14/15}}{2}\int_0^\infty\frac{v^{8/15-1}}{1+v}\,\dd v .
\]
We evaluate the last integral by the beta integral formula and
Euler's reflection formula,
\[
 \int_0^\infty\frac{v^{8/15-1}}{1+v}\,\dd v
 =\Gamma(8/15)\Gamma(7/15)=\frac{\pi}{\sin(8\pi/15)}.
\]
Using the density in \eqref{an:limiting_zero_measure}, we obtain
\[
 \int_0^\infty\frac{\dd\nu_*(s)}{z^2+s^2}
 =\frac{a\sin(8\pi/15)}{\pi}\frac{\pi z^{-14/15}}{2\sin(8\pi/15)}
 =\frac a2z^{-14/15}.
\]
By uniqueness, every vague subsequential limit equals $\nu_*$.
Together with vague precompactness this proves $\nu_R\to\nu=\nu_*$
vaguely.
In particular, since $\nu(\{1\})=0$ and \eqref{an:small-zero} bounds the mass
near $0$ uniformly,
\begin{equation}\label{an:zero-count}
 R^{-16/15}N(R)=\nu_R((0,1])
 \longrightarrow\nu((0,1])
 =\frac{15a\sin(8\pi/15)}{16\pi}
\end{equation}
(compare also the Valiron--Titchmarsh theorem applied to $w\mapsto M(\sqrt w)$ in
\citet[Theorem~7.2.2]{BGT1987}).

\noindent\textbf{(ii) Complex growth and derivatives.}
If $\Ree z>0$, then $z^2$ can be real only when $z$ is positive real.
Thus $1+z^2/s^2\notin(-\infty,0]$ for $s>0$. We take the analytic
branches of $K$ and $\log(1+z^2/s^2)$ that are real on the positive
axis. By \eqref{an:ising-LY}, for $t>0$,
\begin{equation}\label{an:complex_zero_integral}
 t^{-16/15}K(tz)
 =\int_0^\infty\log(1+z^2/s^2)\,\dd\nu_t(s).
\end{equation}
On any compact set $K_0\subset\{\Ree z>0\}$, the endpoint bounds are
\[
 \sup_{z\in K_0}|\log(1+z^2/s^2)|\le
 \begin{cases}
 C_{K_0}(1+|\log s|),&0<s<1/2,\\
  C_{K_0}s^{-2},&s>2.
 \end{cases}
\]
For small $s$ the first bound follows by writing the logarithm as
$\log(s^2+z^2)-2\log s$, and for large $s$ the second follows by
expansion at $1$. On the remaining compact intervals both bounds follow
from continuity.

Fix $0<\varepsilon<1/2$ and $T>2$. Since $\nu$ has no atoms at either
endpoint, vague convergence gives convergence of the integrals over
$[\varepsilon,T]$ for each $z\in K_0$. The kernel is uniformly
continuous on $K_0\times[\varepsilon,T]$. Given $\delta>0$, choose a
finite net in $K_0$ so that replacing $z$ by a nearest net point $z'$
changes the kernel by at most $\delta$ throughout $[\varepsilon,T]$.
By \eqref{an:scaled_zero_measure},
\[
 \left|\int_{[\varepsilon,T]}
 \left[\log(1+z^2/s^2)-\log(1+(z')^2/s^2)\right]\dd(\nu_t-\nu)(s)\right|
 \le \delta(\nu_t+\nu)([\varepsilon,T])\le C\delta T^{16/15}.
\]
Letting $t\to\infty$ at the finitely many chosen points and then
$\delta\downarrow0$ proves uniform convergence on $K_0$ for this
interval of integration. By \eqref{an:small-zero}--\eqref{an:large-zero}
the two omitted integrals tend to zero uniformly as
$\varepsilon\downarrow0$ and $T\to\infty$. Thus, locally uniformly
in $\Ree z>0$,
\begin{equation}\label{an:limiting_complex_zero_integral}
 \begin{aligned}
 t^{-16/15}K(tz)
 &\longrightarrow\frac{a\sin(8\pi/15)}{\pi}
       \int_0^\infty\log(1+z^2/s^2)s^{1/15}\,\dd s\\
 &=\frac{15a}{16}z^{16/15},
 \end{aligned}
\end{equation}
where the equality follows from \eqref{an:positive_zero_integral} by
analytic continuation with $|\arg z|<\pi/2$. This proves \eqref{an:complex-growth}.

To deduce \eqref{an:derivatives} from \eqref{an:complex-growth}, put
\[
 E_t(z)=t^{-16/15}K(tz)-\frac{15a}{16}z^{16/15}.
\]
The closed disk $|\zeta-1|\le3/4$ lies in the right half-plane,
where $E_t$ is analytic. For $|z-1|\le1/2$ and each integer $j\ge0$,
Cauchy's integral formula \citep[Chapter~2, Corollary~4.2]{SteinShakarchi2003}
gives
\[
 E_t^{(j)}(z)=\frac{j!}{2\pi i}
 \int_{|\zeta-1|=3/4}\frac{E_t(\zeta)}{(\zeta-z)^{j+1}}\dd\zeta .
\]
Since $|\zeta-z|\ge3/4-1/2=1/4$ on the circle, we have
\[
 \sup_{|z-1|\le1/2}|E_t^{(j)}(z)|
 \le \frac{j!\,(3/4)}{(1/4)^{j+1}}\sup_{|\zeta-1|=3/4}|E_t(\zeta)|
 \longrightarrow0
\]
by the uniform convergence in \eqref{an:complex-growth} on this circle. By the chain rule,
\[
 \frac{\dd^j}{\dd z^j}\bigl[t^{-16/15}K(tz)\bigr]
 =t^{j-16/15}K^{(j)}(tz).
\]
Taking $j=2,3$ at $z=1$ and $j=4$ throughout $|z-1|\le1/2$, we obtain
\[
 \begin{gathered}
 t^{14/15}K''(t)\longrightarrow\frac a{15},\qquad
 K^{(3)}(t)=O(t^{-29/15}),\\
 \sup_{|z-t|\le t/2}|K^{(4)}(z)|=O(t^{-44/15}).
 \end{gathered}
\]
This proves \eqref{an:derivatives}.

\noindent\textbf{(iii) The uniform angular upper bound.}
It remains to prove \eqref{an:indicator}. For $0\le\theta\le\pi/2$ set
$g_\theta(s)=\log|1+e^{2i\theta}/s^2|$. By \eqref{an:ising-LY},
\[
 R^{-16/15}\log|M(Re^{i\theta})|
       =\int_0^\infty g_\theta(s)\,\dd\nu_R(s),
\]
with both sides equal to $-\infty$ at a zero of $M$. When $\theta=\pi/2$,
the kernel is singular at $s=1$. We first evaluate its integral against
$\nu$ and then compare this integral with the one against $\nu_R$.

Uniformly in $0\le\theta\le\pi/2$,
\[
 |g_\theta(s)|\le
 \begin{cases}
 2|\log s|+Cs^2,&0<s<1/2,\\
 Cs^{-2},&s>2.
 \end{cases}
\]
For $s>0$, the reverse triangle inequality implies
$|1+e^{2i\theta}/s^2|\ge |1-s^{-2}|$, with $|1-s^{-2}|\ge3/4$ outside $(1/2,2)$.
On $[1/2,2]$ we have $|1+e^{2i\theta}/s^2|\le 1+s^{-2}\le5$ and
\[
 |1-s^{-2}|=|s-1|\frac{1+s}{s^2}\ge\frac34|s-1|,\qquad
 |g_\theta(s)|\le C+|\log|s-1||\quad(s\ne1).
\]
These bounds give a common $\nu$-integrable majorant by
\eqref{an:limiting_zero_measure}. For $\theta<\pi/2$, we evaluate the
integral by taking real parts of \eqref{an:limiting_complex_zero_integral}
at $z=e^{i\theta}$. Dominated convergence extends the result to
$\theta=\pi/2$. Thus
\[
 \int_0^\infty g_\theta(s)\,\dd\nu(s)
 =\frac{15a}{16}\cos\frac{16\theta}{15},
 \qquad 0\le\theta\le\frac\pi2.
\]

The measure $\nu_R$ may have an atom at $s=1$. For $L\ge1$ replace
$g_\theta$ on $[\varepsilon,T]$ by $\max\{g_\theta,-L\}$, where
$0<\varepsilon<1/2$ and $T>2$. This increases the integral against
$\nu_R$, so
\[
 \begin{aligned}
 \int_0^\infty g_\theta\,\dd\nu_R-\int_0^\infty g_\theta\,\dd\nu
  &\le\int_{[\varepsilon,T]}\max\{g_\theta,-L\}\,\dd(\nu_R-\nu)\\
  &\quad+\int_{[\varepsilon,T]}\bigl(\max\{g_\theta,-L\}-g_\theta\bigr)\,\dd\nu\\
  &\quad+\int_{(0,\varepsilon)\cup(T,\infty)}|g_\theta|\,\dd(\nu_R+\nu).
 \end{aligned}
\]
For the first integral, the truncated kernel is continuous on
$[\varepsilon,T]\times[0,\pi/2]$ (with value $-L$ at the singularity), so as in
part~\textup{(ii)} a finite net in $\theta$ yields
\[
 \sup_{0\le\theta\le\pi/2}
 \left|\int_{[\varepsilon,T]}
        \max\{g_\theta(s),-L\}\,\dd(\nu_R-\nu)(s)\right|
 \longrightarrow0\qquad(R\to\infty).
\]
For the second integral, $g_\theta(s)\ge\log(3/4)>-1\ge-L$
outside $(1/2,2)$. Within that interval the reverse triangle inequality
shows that, wherever $g_\theta(s)<-L$,
\[
 \tfrac34|s-1|\le |1-s^{-2}|
 \le |1+e^{2i\theta}/s^2|<e^{-L}.
\]
There $0\le\max\{g_\theta(s),-L\}-g_\theta(s)\le|g_\theta(s)|$, and since the
density of $\nu$ in \eqref{an:limiting_zero_measure} is bounded on $[1/2,2]$,
we obtain
\[
 \sup_{0\le\theta\le\pi/2}\int_0^\infty
        \bigl(\max\{g_\theta(s),-L\}-g_\theta(s)\bigr)\,\dd\nu(s)
 \le C\int_{|s-1|\le (4/3)e^{-L}}(1+|\log|s-1||)\,\dd s
 \le C(1+L)e^{-L}.
\]
For the third integral, use \eqref{an:small-zero}--\eqref{an:large-zero}
with the endpoint bounds for $g_\theta$. Combining the three estimates and
letting $R\to\infty$ at fixed $\varepsilon,T,L$ yields
\[
 \begin{aligned}
 &\limsup_{R\to\infty}\sup_{0\le\theta\le\pi/2}
 \left\{R^{-16/15}\log|M(Re^{i\theta})|
                    -\frac{15a}{16}\cos\frac{16\theta}{15}\right\}\\
 &\qquad\le C\bigl[
    \varepsilon^{16/15}(1+|\log\varepsilon|)
          +T^{-14/15}+(1+L)e^{-L}\bigr].
 \end{aligned}
\]
Letting $\varepsilon\downarrow0$, $T\to\infty$, and $L\to\infty$ proves
\eqref{an:indicator}.
\hfill\(\square\)

\subsection{Proof of Lemma~\ref{pos:mixed-cluster}}
\label{app:conditional_fourier}

Fix an open square $Q$, mesh $a>0$, and exterior boundary spins
$\eta$. Under the critical zero-field Edwards--Sokal coupling, let $\omega$
denote the FK edge configuration and $\PP,\E$ the joint law and expectation.
The mass of a cluster $C$ in $Q$ is
\[
 A_C=c_{\rm lat}^{-1}a^{15/8}\#(C\cap Q).
\]
Every cluster meeting a fixed boundary spin inherits its sign. We call
the remaining clusters \emph{free}. Given $\omega$, their signs
$\tau_C$ are independent and uniform on $\{-1,1\}$. Write $X_{\rm fixed}$
for the sum of the signed masses of clusters meeting a fixed spin.
By \eqref{pos:square_mass} and conditional independence,
\[
 \begin{gathered}
 X_{Q,a}=X_{\rm fixed}+\sum_{C\text{ free}}\tau_C A_C,\\
 \E[e^{iuX_{Q,a}}\mid\omega]
   =e^{iuX_{\rm fixed}}\prod_{C\text{ free}}\cos(uA_C).
 \end{gathered}
\]
Each free cluster with $|u|A_C$ in a fixed compact subinterval of
$(0,\pi/2)$ supplies a factor of modulus bounded away from $1$.
To prove \eqref{pos:uniform-characteristic}, we first bound from below
the conditional probability of finding such a cluster in one small
square. We then iterate this bound over at least $c_Q|u|^{16/15}$
disjoint squares in $Q$.

\noindent\textbf{(i) The cluster mass and the conditional FK law.}
Take an axis-aligned square $Q_\varepsilon\Subset Q$ of side
$0<\varepsilon<\operatorname{side}(Q)/10$ with center in
$(2\varepsilon,2\varepsilon)+a\Z^2$. An edge is local if both endpoints
lie in $Q_\varepsilon$. Write $\partial Q_\varepsilon$ for the lattice sites
in $Q_\varepsilon$ with a neighbor outside, and put
\[
 \mathcal F_\varepsilon
 =\sigma(\omega_e:e\text{ has an endpoint outside }Q_\varepsilon).
\]
The open edges recorded by $\mathcal F_\varepsilon$ determine the
exterior connections among the boundary sites. Together with $\eta$,
they also determine which sites inherit a fixed sign.

To fix the mass scale, place $Q_\varepsilon$ at the center of an
auxiliary square of side $4\varepsilon$. Its lower-left corner lies in
$a\Z^2$. Translating that corner to the origin and rescaling to unit
side gives
\[
 \text{mesh}=\frac a{4\varepsilon},\qquad
 \text{side of the image of }Q_{\varepsilon/4}
      =\frac{\varepsilon/4}{4\varepsilon}=\frac1{16}.
\]
Here $Q_{\varepsilon/4}$ is concentric with $Q_\varepsilon$.
For the ordinary critical FK law, \citet[Lemma~3.1]{CGN2} give a
positive lower bound, uniform in the exterior edges, on the probability
of a cluster inside this fixed inner square that misses its boundary
and has mass comparable to $(1/16)^{15/8}$. In our normalization the
corresponding scale is
\[
 c_{\rm lat}^{-1}(4\varepsilon)^{15/8}(1/16)^{15/8}
 =c_{\rm lat}^{-1}4^{-15/8}\varepsilon^{15/8}.
\]
Choose $C_*>1$ to absorb $c_{\rm lat}^{-1}4^{-15/8}$ and the constants
in that lemma. Let $G$ be the event that some cluster $C$ of local
open edges misses $\partial Q_\varepsilon$ and satisfies
\begin{equation}\label{pos:cluster-mass}
 C_*^{-1}\varepsilon^{15/8}\le A_C\le C_*\varepsilon^{15/8}.
\end{equation}

We now determine how fixed exterior spins affect the local edge law.
Given $\mathcal F_\varepsilon$, identify boundary sites connected by
nonlocal open edges, and merge classes carrying the same fixed sign.
Let $\pi$ be the resulting partition and let $k\in\{0,1,2\}$ be the
number of classes carrying a fixed sign.

Write $\phi^\pi$ for the ordinary critical $q=2$ FK law on local edges
with wiring $\pi$. If both fixed signs are present, their classes must
remain disconnected in the wired graph. Thus the event of compatibility
with the prescribed spins is
\[
 E_{\rm comp}=
 \begin{cases}
  \{+\not\leftrightarrow-\},&\text{if }k=2,\\
  \text{all local edge configurations},&\text{if }k\le1.
 \end{cases}
\]
Closing all local edges is compatible with any admissible exterior
configuration, so $\phi^\pi(E_{\rm comp})>0$.

Clusters entirely outside $Q_\varepsilon$ contribute a factor depending
only on $\mathcal F_\varepsilon$, which cancels upon conditioning. In
the local graph with wiring $\pi$, let $k^\pi$ count all clusters and
$k_{\rm free}$ those with a free sign. On $E_{\rm comp}$ exactly $k$
clusters have prescribed signs. Hence
\[
 k_{\rm free}=k^\pi-k,\qquad 2^{k_{\rm free}}=2^{-k}2^{k^\pi}.
\]
The factor $2^{-k}$ is independent of the local edges. Canceling it
in the conditional probability of a local edge event $E$, we obtain
\[
 \PP(E\mid\mathcal F_\varepsilon)
 =\frac{\phi^\pi(E\cap E_{\rm comp})}{\phi^\pi(E_{\rm comp})}
 =\phi^\pi(E\mid E_{\rm comp}).
\]
Conditioning on the decreasing event $E_{\rm comp}$ decreases the
probability of every increasing event by FKG. Wiring all boundary
sites together increases these probabilities. Thus
\begin{equation}\label{pos:colored_domination}
 \phi^\pi(\,\cdot\mid E_{\rm comp})\preceq\phi^\pi
                              \preceq\phi^{\rm wired},
\end{equation}
where $\phi^{\rm wired}$ identifies all sites of $\partial Q_\varepsilon$
and $\preceq$ denotes stochastic domination.

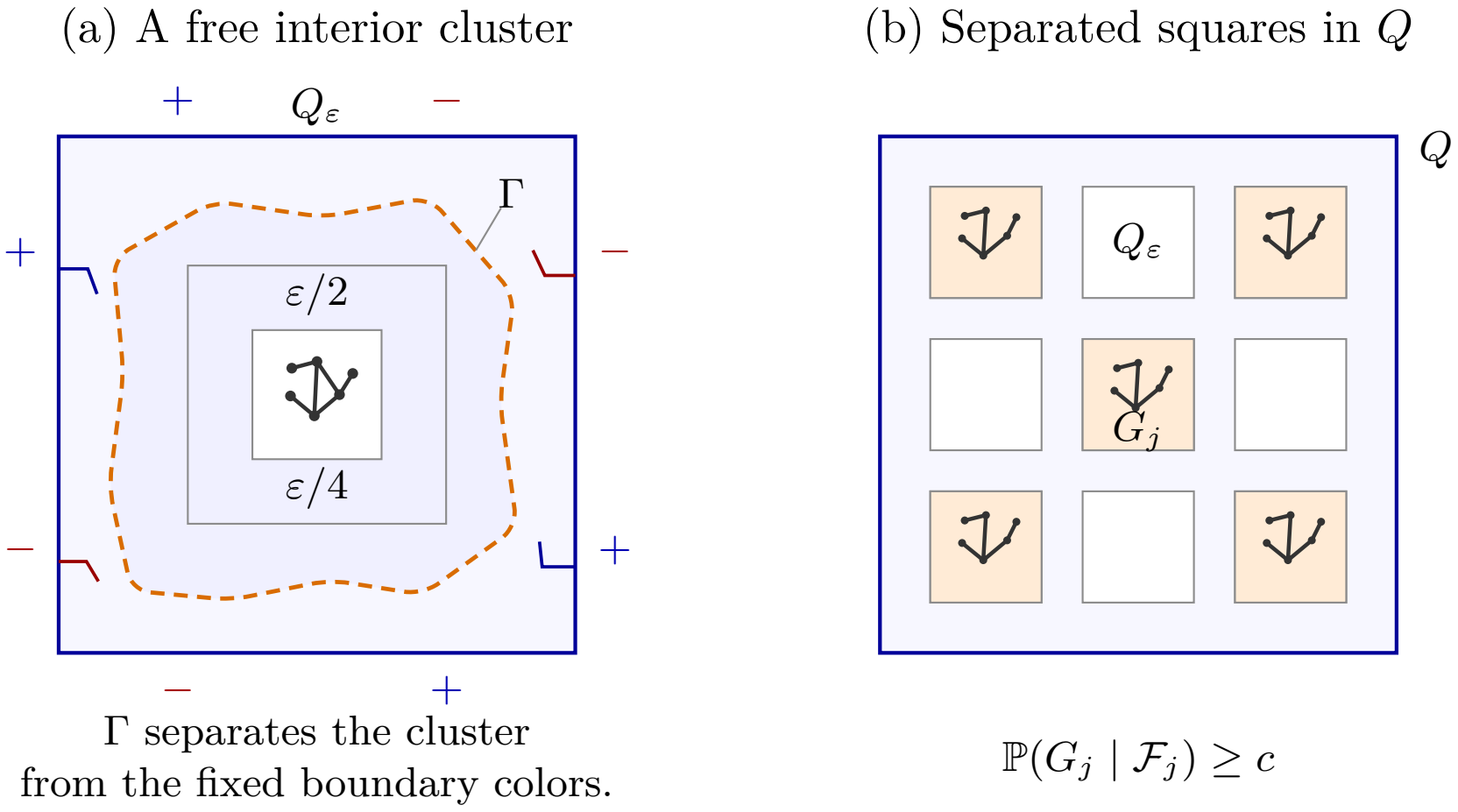
\begin{figure}[htbp]
 \centering
 {%
\begin{tikzpicture}[
  x=1cm,y=1cm,font=\small,>=stealth,
  boundary/.style={draw=blue!60!black,line width=.8pt},
  guide/.style={draw=black!45,line width=.4pt},
  dual/.style={draw=orange!85!black,line width=.9pt,
               dash pattern=on 3pt off 2pt,rounded corners=4pt},
  cluster/.style={draw=black!80,line width=.85pt,line cap=round,line join=round},
  labeltext/.style={font=\footnotesize,inner sep=1.5pt},
  panel/.style={font=\small,inner sep=2pt}
]
\path[use as bounding box] (-.4,-.95) rectangle (11.2,5.45);

\path[fill=blue!3] (.45,.45) rectangle (4.35,4.35);
\draw[boundary] (.45,.45) rectangle (4.35,4.35);
\node[panel] at (2.4,5.15) {(a) A free interior cluster};
\node[labeltext,fill=white] at (2.4,4.57) {$Q_\varepsilon$};
\node[labeltext,text=blue!70!black] at (.16,3.48) {$+$};
\node[labeltext,text=red!65!black] at (.16,1.23) {$-$};
\node[labeltext,text=red!65!black] at (4.65,3.48) {$-$};
\node[labeltext,text=blue!70!black] at (4.65,1.23) {$+$};
\node[labeltext,text=blue!70!black] at (1.35,4.62) {$+$};
\node[labeltext,text=red!65!black] at (3.38,4.62) {$-$};
\node[labeltext,text=red!65!black] at (1.35,.17) {$-$};
\node[labeltext,text=blue!70!black] at (3.38,.17) {$+$};

\draw[draw=blue!60!black,line width=.7pt]
  (.45,3.35)--(.67,3.35)--(.74,3.16);
\draw[draw=red!60!black,line width=.7pt]
  (.45,1.14)--(.66,1.14)--(.75,.99);
\draw[draw=red!60!black,line width=.7pt]
  (4.35,3.30)--(4.12,3.30)--(4.03,3.49);
\draw[draw=blue!60!black,line width=.7pt]
  (4.35,1.10)--(4.10,1.10)--(4.08,1.29);

\path[fill=blue!6,rounded corners=4pt]
  (1.00,.92)--(.83,1.70)--(.94,2.55)--(.86,3.43)
  --(1.62,3.86)--(2.45,3.74)--(3.25,3.89)--(3.89,3.15)
  --(3.78,2.35)--(3.91,1.40)--(3.20,.89)--(2.50,1.00)
  --(1.75,.85)--cycle;
\draw[dual]
  (1.00,.92)--(.83,1.70)--(.94,2.55)--(.86,3.43)
  --(1.62,3.86)--(2.45,3.74)--(3.25,3.89)--(3.89,3.15)
  --(3.78,2.35)--(3.91,1.40)--(3.20,.89)--(2.50,1.00)
  --(1.75,.85)--cycle;
\node[labeltext,fill=blue!3] at (3.87,3.92) {$\Gamma$};
\draw[guide] (3.79,3.81)--(3.60,3.49);

\draw[guide] (1.425,1.425) rectangle (3.375,3.375);
\draw[guide,fill=white] (1.9125,1.9125) rectangle (2.8875,2.8875);
\node[labeltext,anchor=north] at (2.4,3.375) {$\varepsilon/2$};
\node[labeltext,anchor=north] at (2.4,1.9125) {$\varepsilon/4$};
\draw[cluster]
  (2.20,2.39)--(2.38,2.24)--(2.57,2.40)--(2.67,2.56)
  (2.38,2.24)--(2.40,2.65)--(2.21,2.60)
  (2.40,2.65)--(2.57,2.40);
\foreach \cx/\cy in {2.20/2.39,2.38/2.24,2.57/2.40,2.67/2.56,2.40/2.65,2.21/2.60}
  \fill[black!80] (\cx,\cy) circle (1.15pt);
\node[labeltext,align=center] at (2.4,-.36)
  {$\Gamma$ separates the cluster\\from the fixed boundary colors.};

\path[fill=blue!3] (6.65,.45) rectangle (10.55,4.35);
\draw[boundary] (6.65,.45) rectangle (10.55,4.35);
\node[panel] at (8.6,5.15) {(b) Separated squares in $Q$};
\node[labeltext,anchor=west] at (10.66,4.25) {$Q$};
\foreach \cx in {7.45,8.60,9.75}
  \foreach \cy in {1.25,2.40,3.55}
    \draw[guide,fill=white] ({\cx-.42},{\cy-.42})
                              rectangle ({\cx+.42},{\cy+.42});

\foreach \cx/\cy in {7.45/3.55,9.75/3.55,8.60/2.40,7.45/1.25,9.75/1.25}{
  \path[fill=orange!16] ({\cx-.42},{\cy-.42})
                         rectangle ({\cx+.42},{\cy+.42});
  \draw[guide] ({\cx-.42},{\cy-.42})
                 rectangle ({\cx+.42},{\cy+.42});
  \begin{scope}[shift={(\cx,\cy)}]
    \draw[cluster]
      (-.18,.03)--(-.02,-.10)--(.16,.05)--(.23,.19)
      (-.02,-.10)--(.00,.24)--(-.16,.20);
    \foreach \px/\py in {-.18/.03,-.02/-.10,.16/.05,.23/.19,.00/.24,-.16/.20}
      \fill[black!80] (\px,\py) circle (.85pt);
  \end{scope}
}
\node[labeltext] at (8.6,2.12) {$G_j$};
\node[labeltext] at (8.6,3.55) {$Q_\varepsilon$};
\node[labeltext] at (8.6,-.36) {$\PP(G_j\mid\mathcal F_j)\ge c$};
\end{tikzpicture} %
 }
 \caption{(a) A dual circuit crossing closed primal edges around the square of side $\varepsilon/2$
 separates the inner square of side $\varepsilon/4$ from the fixed spins.
 (b) Shading marks the squares where $G$ occurs. In square $j$ we
 denote this event by $G_j$ and record the exterior edges in $\mathcal F_j$.}
 \label{fig:appendix_conditional_clusters}
\end{figure}

\noindent\textbf{(ii) Isolating a free interior cluster.}
Take concentric squares $Q_{\varepsilon/4}\subset Q_{\varepsilon/2}
\subset Q_\varepsilon$ of sides $\varepsilon/4,\varepsilon/2,\varepsilon$,
as in Figure~\ref{fig:appendix_conditional_clusters}(a).
Let $E_{\rm cir}$ be the event that a dual circuit in
$Q_\varepsilon\setminus Q_{\varepsilon/2}$ surrounds $Q_{\varepsilon/2}$
and crosses only closed local edges.

Opening edges can create a cluster satisfying \eqref{pos:cluster-mass},
but can also enlarge it beyond the upper bound or connect it to the
boundary. Thus $G$ is not monotone. We therefore
apply \eqref{pos:colored_domination} to the decreasing event
$E_{\rm cir}$, as in \citet[Remark~3.2]{CGN2}. This gives
\[
 \PP(E_{\rm cir}\mid\mathcal F_\varepsilon)
 =\phi^\pi(E_{\rm cir}\mid E_{\rm comp})
 \ge\phi^{\rm wired}(E_{\rm cir}).
\]
Under $\phi^{\rm wired}$ the dual edges crossing closed primal edges
form a critical FK model with free dual boundary. Center a square annulus
at the dual site nearest the center of $Q_\varepsilon$ and take, in lattice
units, the inner and outer radii
\[
 \left\lceil\frac{5\varepsilon}{16a}\right\rceil,\qquad
 \left\lfloor\frac{7\varepsilon}{16a}\right\rfloor .
\]
For small $a/\varepsilon$ the annulus lies in
$Q_\varepsilon\setminus Q_{\varepsilon/2}$ and the ratio of the inner
radius to the outer radius is at most $4/5$. Its inner square contains
$Q_{\varepsilon/2}$, so an open dual circuit around that square implies
$E_{\rm cir}$.
The induced boundary condition dominates free boundary conditions, so
\citet[Corollary~5.1]{DCHN} give
\[
 \phi^{\rm wired}(E_{\rm cir})\ge c_1>0
 \qquad\text{for all sufficiently small }a/\varepsilon .
\]
This lower bound is independent of $\eta$.

To apply the ordinary FK estimate inside the circuit, we condition on
the edges outside the square of side $\varepsilon/4$. For small
$a/\varepsilon$ every edge crossed by the circuit is outside this square.
Hence
\[
 \mathcal F_\varepsilon\subset\mathcal F_{\varepsilon/4},\qquad
 E_{\rm cir}\in\mathcal F_{\varepsilon/4}.
\]
On $E_{\rm cir}$, a path from a fixed spin to $Q_{\varepsilon/4}$ would
have to use a closed edge. Thus none of the induced boundary classes of
$Q_{\varepsilon/4}$ has a fixed sign. The conditional law calculation
in part~\textup{(i)} does not use the position of the center. With
$k=0$, any local edge event $E$ in this square therefore satisfies
\[
 \PP(E\mid\mathcal F_{\varepsilon/4})=\phi^\pi(E)
 \quad\text{on }E_{\rm cir},\quad\PP\text{-a.s.},
\]
where $\pi$ is the wiring induced by the exterior edges of this square.

Let $G_{\rm in}$ be the event that a cluster in $Q_{\varepsilon/4}$
misses $\partial Q_{\varepsilon/4}$ and satisfies \eqref{pos:cluster-mass}.
Such a cluster cannot leave $Q_{\varepsilon/4}$, so $G_{\rm in}\subset G$.

On $E_{\rm cir}$ all exterior connections defining $\pi$ stay inside
$Q_\varepsilon$. We can realize the same wiring in the auxiliary
square of side $4\varepsilon$ by retaining the states of all edges in
$Q_\varepsilon$ recorded by $\mathcal F_{\varepsilon/4}$, including
those across the inner boundary, and closing all other exterior edges. Applying
\citet[Lemma~3.1]{CGN2} at the scale computed in part~\textup{(i)} yields
\[
 \PP(G_{\rm in}\mid\mathcal F_{\varepsilon/4})\ge c_2>0
 \qquad\text{on }E_{\rm cir},\quad\PP\text{-a.s.}
\]
Conditioning first on $\mathcal F_{\varepsilon/4}$ and then on
$\mathcal F_\varepsilon$, and applying the bound for $E_{\rm cir}$, we obtain
\begin{equation}\label{pos:local_cluster_bound}
 \begin{aligned}
 \PP(G\mid\mathcal F_\varepsilon)
 &\ge \E\!\left[\1_{E_{\rm cir}}\PP(G_{\rm in}\mid\mathcal F_{\varepsilon/4})
             \mid\mathcal F_\varepsilon\right]\\
 &\ge c_2\,\PP(E_{\rm cir}\mid\mathcal F_\varepsilon)\ge c_1c_2=:c>0
 \end{aligned}
\end{equation}
for all sufficiently small $a/\varepsilon$. The constant $c$ is
independent of $\varepsilon$, the exterior edges and $\eta$.

\noindent\textbf{(iii) Free signs and Fourier decay.}
Fix an axis-aligned square $Q'\Subset Q$. Following
\citet[Section~3]{CGN2}, choose the side length so that
\[
 \varepsilon=(C_*|u|)^{-8/15},\qquad
 |u|\varepsilon^{15/8}=1/C_*.
\]
Take $u_0>0$ large enough that $\varepsilon<\operatorname{side}(Q')/10$
for $|u|\ge u_0$. Fix such a frequency $u$. Multiplying
\eqref{pos:cluster-mass} by $|u|$ gives
\[
 0<C_*^{-2}\le|u|A_C\le1<\frac\pi2,\qquad
 |\cos(uA_C)|\le\kappa:=\cos(C_*^{-2})<1.
\]
To meet the lattice condition in part~\textup{(i)}, choose centers
on the grid $(2\varepsilon,2\varepsilon)+s_a\Z^2$, where
\[
 s_a=a\left\lceil\frac{5\varepsilon}{4a}\right\rceil,\qquad
 \frac{5\varepsilon}4\le s_a\le\frac{3\varepsilon}2
 \quad(a\le\varepsilon/4).
\]
Keep all squares $Q^{(1)},\ldots,Q^{(N)}$ of side $\varepsilon$
whose closures lie in $Q'$ (Figure~\ref{fig:appendix_conditional_clusters}(b)).
Their gaps are at least $\varepsilon/4$. Along each axis there are
at least $(\operatorname{side}(Q')-\varepsilon)/s_a-1$ available centers.
Since $\varepsilon<\operatorname{side}(Q')/10$,
\[
 N\ge c_Q\varepsilon^{-2}=c_Q(C_*|u|)^{16/15}.
\]

Write $G_j$ and $\mathcal F_j$ for $G$ and $\mathcal F_\varepsilon$ in $Q^{(j)}$.
At fixed $u$ the rescaled inner square in part~\textup{(i)} is the
same for every $j$. Thus a single mesh threshold suffices in
\eqref{pos:local_cluster_bound}. Since $G_i$ depends only on the local
edges in $Q^{(i)}$, for all sufficiently small $a$ we have
\begin{equation}\label{pos:conditional_cluster_probability}
 \PP(G_j\mid\mathcal F_j)\ge c,\qquad
 G_i\in\mathcal F_j\quad(i\ne j).
\end{equation}
A cluster counted by $G_j$ misses $\partial Q^{(j)}$, so it cannot reach another
square or a fixed spin. Each successful square thus supplies a distinct factor
of modulus at most $\kappa$, while all other cosines have modulus at most $1$
and $|e^{iuX_{\rm fixed}}|=1$. Averaging the conditional product yields
\[
 \left|\E_Q^\eta e^{iuX_{Q,a}}\right|
 \le\E\bigl|\E[e^{iuX_{Q,a}}\mid\omega]\bigr|
 =\E\prod_{C\text{ free}}|\cos(uA_C)|
 \le\E\prod_{j=1}^N\kappa^{\1_{G_j}}.
\]

By the first bound in \eqref{pos:conditional_cluster_probability},
\[
 \E[\kappa^{\1_{G_j}}\mid\mathcal F_j]
 =1-(1-\kappa)\PP(G_j\mid\mathcal F_j)
 \le1-c(1-\kappa).
\]
By the second assertion in \eqref{pos:conditional_cluster_probability},
$\prod_{i=j+1}^N\kappa^{\1_{G_i}}$ is $\mathcal F_j$-measurable (with the empty
product equal to $1$), so conditioning on $\mathcal F_j$ gives
\[
 \begin{aligned}
 \E\prod_{i=j}^N\kappa^{\1_{G_i}}
 &=\E\!\left[\E[\kappa^{\1_{G_j}}\mid\mathcal F_j]
            \prod_{i=j+1}^N\kappa^{\1_{G_i}}\right]\\
 &\le [1-c(1-\kappa)]\,\E\prod_{i=j+1}^N\kappa^{\1_{G_i}}.
 \end{aligned}
\]
We can therefore iterate without assuming independence of the events
$G_j$. Using the lower bound on $N$ and setting
$c'_Q=c(1-\kappa)c_QC_*^{16/15}>0$, we obtain
\[
 \E\prod_{j=1}^N\kappa^{\1_{G_j}}
 \le [1-c(1-\kappa)]^N
 \le e^{-c(1-\kappa)N}
 \le e^{-c'_Q|u|^{16/15}}.
\]
For each fixed $|u|\ge u_0$, the upper bound holds for
$0<a<a_0(u)$ with $a_0(u)$ independent of $\eta$. Therefore
\[
 \limsup_{a\downarrow0}\sup_\eta
 \left|\E_Q^\eta e^{iuX_{Q,a}}\right|
 \le e^{-c'_Q|u|^{16/15}},\qquad |u|\ge u_0,
\]
proving \eqref{pos:uniform-characteristic}.
\hfill\(\square\)
\medskip

\noindent\textbf{Funding.}\quad
Shao Q.M. was partially supported by 2025JC09A021, National Nature Science
Foundation of China NSFC 12031005 and Shenzhen Outstanding Talents Training
Fund, China. Liu S.H. was partially supported by the Fundamental Research
Funds for the Central Universities DUT25RC(3)133. Zhang Z.S. was partially supported by National Nature Science
Foundation of China NSFC 12301183.

\medskip
\noindent\textbf{AI Statement.}\quad
The authors used ChatGPT and Codex (OpenAI) for mathematical discussions
and calculations. In particular, Codex helped
justify the extension of the Osterwalder--Schrader norm bound to polynomial
observables and check how the logarithmic term and the tilted variance in
the saddle-point analysis determine the power of $|x|$ in the limiting
density. The authors also used these tools to improve the exposition of
proofs and check notation, references, and mathematical derivations.
Gemini (Google) assisted with language editing and LaTeX formatting.
The authors take full responsibility for the content of the manuscript.

\end{document}